\documentclass[11pt,a4paper]{amsart}
\usepackage[margin=16mm,footskip=20pt]{geometry}
\usepackage[T1]{fontenc}
\usepackage{amsmath,amssymb,amsthm,mathtools,graphicx}
\usepackage{txfonts}
\usepackage[final]{microtype}
\usepackage{mleftright}
\mleftright
\usepackage[hidelinks]{hyperref}
\hypersetup{pdftitle={Colliding Euler vortex rings and optimal vorticity growth},
pdfsubject={Optimal vorticity growth for axisymmetric Euler flows without swirl},
pdfauthor={Manuel del Pino, Rowan Juneman, Monica Musso, Juncheng Wei},
bookmarksnumbered=true,bookmarksdepth=3}
\numberwithin{equation}{section}
\newtheorem{theorem}{Theorem}[section]
\newtheorem{proposition}[theorem]{Proposition}
\newtheorem{lemma}[theorem]{Lemma}
\newtheorem{corollary}[theorem]{Corollary}
\newtheorem{remark}[theorem]{Remark}
\allowdisplaybreaks[1]
\makeatletter
\renewcommand{\subsection}{\@startsection{subsection}{2}\z@
  {-2.0ex plus -.5ex minus -.2ex}{.65ex plus .15ex}{\normalfont\bfseries}}
\makeatother
\title[Colliding Euler vortex rings]{Colliding Euler vortex rings\\ and optimal vorticity growth}

\author[M. del Pino]{Manuel del Pino}
\address{Manuel del Pino, Department of Mathematical Sciences, University of Bath, Bath BA2 7AY, United Kingdom}
\email{mdp59@bath.ac.uk}

\author[R.~Juneman]{Rowan Juneman}
\address{Rowan Juneman, Department of Mathematics, Chinese University of Hong Kong, Shatin, New Territories, Hong Kong}
\email{rowanjuneman@cuhk.edu.hk}

\author[M. Musso]{Monica Musso}
\address{Monica Musso, Department of Mathematical Sciences, University of Bath, Bath BA2 7AY, United Kingdom}
\email{mm2683@bath.ac.uk}

\author[J.C. Wei]{Juncheng Wei}
\address{Juncheng Wei, Department of Mathematics, Chinese University of Hong Kong, Shatin, New Territories, Hong Kong}
\email{wei@math.cuhk.edu.hk}

\begin{document}
\begin{abstract}
We construct a pair of initially separated counter-rotating vortex rings
for the axisymmetric Euler equations without swirl whose vorticity maximum
grows at the optimal rate $t^{4/3}$ as $t\to\infty$. The ring radius grows as
$t^{4/3}$ and the core width decays as $t^{-1}$, rigorously verifying a
scenario proposed by Childress, Gilbert and Valiant~\cite{CGV}. After
rescaling by the width, the core of each ring converges to a lobe of a
Sadovskii dipole. The proof uses an inner--outer gluing scheme developed in
earlier work on concentrated vortex dynamics.
\end{abstract}
\maketitle

\section{Introduction}\label{sec:introduction}

\subsection{Vortex stretching in axisymmetric flows}
A basic question for the three-dimensional incompressible Euler equations
is how fast vortex stretching can amplify the vorticity. In this paper we
study this problem in the simplest setting in which stretching occurs while
solutions remain global, namely the case of axisymmetric flows without
swirl. We write $u=u^r e_r+u^z e_z$ in cylindrical coordinates
$(r,\theta,z)$, set $\omega=\partial_r u^z-\partial_z u^r$, so that the
vorticity vector is $-\omega e_\theta$, and let $q=\omega/r$ be the relative
vorticity. The axisymmetric Euler equations then take the form
\begin{equation}\label{intro:transport}
 q_t+u^r q_r+u^z q_z=0,\qquad
 \partial_r(ru^r)+\partial_z(ru^z)=0 .
\end{equation}
Thus the relative vorticity is transported, while $\omega=rq$ grows when
vorticity is carried away from the axis. Global well-posedness for this
class goes back to Ukhovskii and Yudovich~\cite{UY}; see
also~\cite{Danchin,SaintRaymond} for data with bounded vorticity.

A vortex patch is a bounded region of the half-plane $\{(r,z):r>0\}$ on
which $q$ is constant. We consider two patches related by reflection
across $z=0$, with $q=1$ on the upper patch, $q=-1$ on the lower patch and
$q=0$ elsewhere. Rotated about the $z$-axis, these patches sweep out solid
tori: a pair of vortex rings, with the patches as their cross sections.

Our main result constructs vortex rings of this form which approach each
other along the axis,
as in a head-on collision, but never touch. Each ring develops a head and
a long, thin wake. Near $z=0$ the two heads form a counter-rotating pair
(a dipole) which moves towards larger $r$. The rings expand for all time
with radii of order $t^{4/3}$, leading to optimal growth of the vorticity.
The proof also provides precise asymptotics for the shape of the head and
wake, including the leading-order fluid volume shed by each ring.

\subsection{Bounds on vorticity growth}
For axisymmetric flows without swirl, Lim and Jeong~\cite{LJ} proved the upper bound
\begin{equation*}
  \left \lVert \omega \left\lparen t \right\rparen \right \rVert_{\infty} \leq C \left\lparen 1 + t \right\rparen^{4/3},
    \qquad t \geq 0
\end{equation*}
for vorticity growth, assuming the initial vorticity is compactly supported and
\begin{math} q \end{math} is bounded.
The exponent \begin{math} 4/3 \end{math} has long been conjectured to be optimal:
Childress~\cite{Childress} obtained this rate formally using a variational approach and
stated its expected optimality, while Childress, Gilbert and Valiant~\cite{CGV} proposed a
mechanism for this growth based on expanding vortex rings undergoing an asymptotic head-on
collision. In the computations of~\cite{SLF} one can see a long, thin wake left behind the head
of such rings, with the head itself resembling a lobe of a Sadovskii dipole.

For vorticity of one sign (still in the axisymmetric case), it is known~\cite{MMarch} that the outer
radius of the vorticity support increases by at most
\begin{math} O \left\lparen t^{1/4} \log \left\lparen e + t \right\rparen \right\rparen \end{math}.
Without a sign condition, the inequality in~\cite{FS} gives an upper bound of order
\begin{math} t^{2} \end{math}. For data of noncompact support the exponent
\begin{math} 3/2 \end{math} was obtained in~\cite{LJ}. Under other assumptions at infinity,
both~\cite{EY} and~\cite{SWZ} give the exponent \begin{math} 4/3 \end{math}.

In our sign convention, if the vorticity is odd in \begin{math} z \end{math} and nonnegative for
\begin{math} z > 0 \end{math}, the radial moment
\begin{equation*}
  \mathcal{P}_{2} \left\lparen t \right\rparen = \int_{\mathbb{R}}\int_{0}^{\infty} r^{2} \left \lvert \omega
    \left\lparen r, z, t \right\rparen \right \rvert\,dr\,dz
\end{equation*}
is strictly increasing and unbounded~\cite{CJ}. Moreover, for vortex patches conservation of volume gives
\begin{equation*}
  \mathcal{P}_{2} \left\lparen t \right\rparen \leq \left \lVert \omega \left\lparen t \right\rparen \right \rVert_{\infty}^{2}
  \int_{\mathbb{R}}\int_{0}^{\infty} \left \lvert q \left\lparen r, z, 0 \right\rparen \right \rvert\,r\,dr\,dz.
\end{equation*}
Thus a lower bound for the moment gives one for the maximum of the vorticity.
Table~\ref{tab:bounds} lists the known lower bounds on \begin{math} \mathcal{P}_{2} \end{math}
under these symmetry and sign assumptions~\cite{CFQ,CJ,EY,GMT}, together with the corresponding
lower bounds on \begin{math} \left \lVert \omega \left\lparen t \right\rparen \right \rVert_{\infty} \end{math} for patches.
The strongest~\cite{CFQ} gives growth faster than
\begin{math} t^{3/4} \left\lparen \log t \right\rparen^{-5/4} \end{math} for all large times, improving to
linear growth on most of each interval \begin{math} \left\lbrack T, 2T \right\rbrack \end{math}.

For smooth compactly supported data with the same symmetry and sign, it was also shown
in~\cite{EY} that \begin{math} \limsup_{t \to \infty} t^{-1/4} \left \lVert \omega \left\lparen t \right\rparen
\right \rVert_{L^{p}} > 0 \end{math} for \begin{math} 1 \leq p \leq \infty \end{math}.
The upper bound \begin{math} \mathcal{P}_{2} \left\lparen t \right\rparen \lesssim \left\lparen 1 + t \right\rparen^{2} \end{math}
in~\cite[Theorem~1.1]{EY} holds also for bounded compactly supported patches.

\begin{table}[tbp]
\centering
\small
\renewcommand{\arraystretch}{1.25}
\begin{tabular*}{\linewidth}{@{\extracolsep{\fill}}lll@{}}
\hline
Reference & \begin{math} \mathcal{P}_{2} \left\lparen t \right\rparen \end{math} &
\begin{math} \left \lVert \omega \left\lparen t \right\rparen \right \rVert_{\infty} \end{math} for patches\\
\hline
\cite{CJ} & \begin{math} \gtrsim t^{2/15 - \varepsilon} \end{math}
   & \begin{math} \gtrsim t^{1/15 - \varepsilon} \end{math}\\
\cite{GMT} & \begin{math} \gtrsim t^{3/4 - \varepsilon} \end{math}
   & \begin{math} \gtrsim t^{3/8 - \varepsilon} \end{math}\\
\cite{EY} & \begin{math} \gtrsim t/\log t \end{math}
   & \begin{math} \gtrsim \left\lparen t/\log t \right\rparen^{1/2} \end{math}\\
\cite{CFQ} & \begin{math} \gg t^{3/2} \left\lparen \log t \right\rparen^{-5/2} \end{math}
   & \begin{math} \gg t^{3/4} \left\lparen \log t \right\rparen^{-5/4} \end{math}\\
   & & \begin{math} \gtrsim t \end{math} on most of \begin{math} \left\lbrack T, 2T \right\rbrack \end{math}\\
\hline
Our solution & \begin{math} \sim t^{2} \end{math} &
\begin{math} \sim t^{4/3} \end{math} for all \begin{math} t \geq 1 \end{math}\\
\hline
\end{tabular*}
\caption{Lower bounds for large times. For patches the estimates on
\begin{math} \mathcal{P}_{2} \end{math} give bounds on the radius by conservation of volume. Here
\begin{math} \varepsilon > 0 \end{math} is arbitrary.}
\label{tab:bounds}
\end{table}

\subsection{The Sadovskii dipole}
The Sadovskii dipole~\cite{Sadovskii} consists of two planar patches of opposite vorticities
which touch along a segment and translate with constant speed. Numerical evidence for this flow goes back to
Pierrehumbert~\cite{Pierrehumbert}, while for the shape and speed of the pair we refer to~\cite{ST}. Existence was proved
in~\cite{CJS,HT}.

A variational construction of the Sadovskii patch and of related smooth dipoles is given
in~\cite{ACJSW}.
It consists in maximizing the energy under constraints and also gives orbital stability
and bounds on the speed of propagation. For the stability of the Lamb dipole see~\cite{AC}.

\begin{figure}[!t]
\centering
\includegraphics[width=\textwidth]{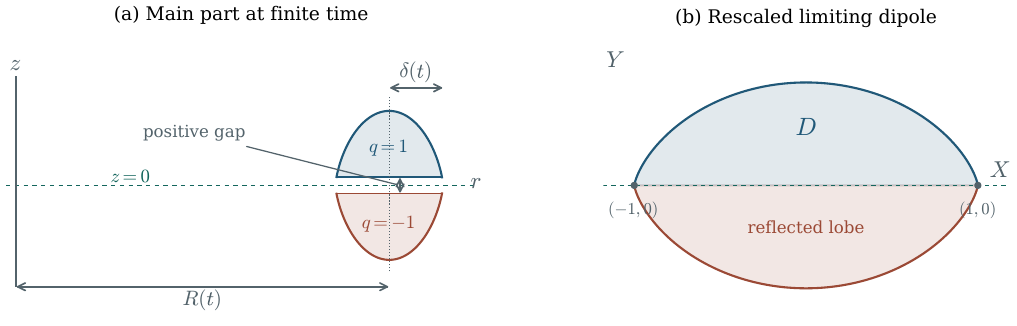}
\caption{(a) Meridional sections at finite time, drawn schematically with the
gap enlarged. (b) The limiting lobe \begin{math} D \end{math} meets its reflection
on \begin{math} Y = 0 \end{math}. Its curved boundary joins \begin{math} \left\lparen -1, 0 \right\rparen \end{math}
to \begin{math} \left\lparen 1, 0 \right\rparen \end{math} and is drawn from the approximation in~\cite{DMW}.}
\label{fig:rings-limit}
\end{figure}

We use the normalized profile of~\cite[Proposition~1.1]{DMW}, constructed by the method
of~\cite{HT}. We denote the upper lobe by \begin{math} D \end{math}, its speed by
\begin{math} c_{*} > 0 \end{math} and its impulse by
\begin{math} I_{*} = \int_{D} Y\,dX\,dY \end{math}. The vorticity in
\begin{math} D \end{math} is one. In the translating frame the free arc of
\begin{math} \partial D \end{math} is a streamline. The speed vanishes only at the endpoints of
the common segment, the \emph{contact points} \begin{math} \left\lparen -1, 0 \right\rparen \end{math} at the
rear and \begin{math} \left\lparen 1, 0 \right\rparen \end{math} at the front (Figure~\ref{fig:rings-limit}).

\subsection{Main result}
Our main result constructs a patch solution whose head in
\begin{math} \left\lbrace z > 0 \right\rbrace \end{math} is close to \begin{math} D \end{math} scaled by
\begin{math} \delta \left\lparen t \right\rparen \end{math} and centered at distance
\begin{math} R \left\lparen t \right\rparen \end{math} from the axis, with \begin{math} R \end{math} and
\begin{math} \delta \end{math} fixed by \eqref{intro:fit} below. With
\begin{math} A = r^{2}/2 \end{math} and \begin{math} h = \delta/R \end{math} we set
\begin{equation}
  \label{intro:coordinates}
  X = \frac{A - R^{2}/2}{R \delta}, \qquad Y = \frac{z}{\delta}, \qquad
  r = R \sqrt{1 + 2hX}.
\end{equation}
Thus \begin{math} X = \left\lparen r - R \right\rparen/\delta + O \left\lparen h \right\rparen \end{math} for bounded
\begin{math} X \end{math}, and \begin{math} r\,dr\,dz = R \delta^{2}\,dX\,dY \end{math} exactly.
Fix \begin{math} d_{*} > 1 \end{math} sufficiently large as in Lemma~\ref{lem:wakeinventory}. The
section \begin{math} X = -d_{*} \end{math} divides the upper patch into the \emph{body} on its
right and the \emph{wake} on its left. Denoting by \begin{math} f_{B} \end{math} the indicator of
the body, we determine \begin{math} R, \delta \end{math} by
\begin{equation}
  \label{intro:fit}
  \int Yf_{B}\,dX\,dY = I_{*}, \qquad \int XYf_{B}\,dX\,dY = 0.
\end{equation}
In the original variables these two equations take the form
\begin{equation*}
  R^{2} = \frac{\int_{B} r^{2}\,z\,r\,dr\,dz}{\int_{B} z\,r\,dr\,dz}, \qquad
  \delta^{3} = \frac{1}{I_{*} R}\int_{B} z\,r\,dr\,dz.
\end{equation*}
Thus \begin{math} R^{2} \end{math} is a weighted average of \begin{math} r^{2} \end{math} on the
body \begin{math} B \end{math}. Both equations are implicit since the section moves with
\begin{math} R, \delta \end{math}.

We write \begin{math} A \sim B \end{math} for \begin{math} cB \leq A \leq CB \end{math} with
positive constants independent of the small parameter. A \emph{collar} is a narrow neighborhood of
a curve or section. For instance, the collar of width \begin{math} \ell \end{math} just inside the
body is \begin{math} - d_{*} < X < -d_{*} + \ell \end{math}.
\begin{theorem}\label{thm:main}
There exists a bounded open set \begin{math} \Omega_{0}^{+} \end{math} with the following
properties. Its boundary is an embedded \begin{math} H^{4} \end{math} curve and its closure is
contained in \begin{math} \left\lbrace r > 0, z > 0 \right\rbrace \end{math}. Let
\begin{math} \Omega_{0}^{-} \end{math} be its reflection across \begin{math} z = 0 \end{math}. The
axisymmetric Euler flow without swirl starting from \begin{math} q \left\lparen \cdot , 0 \right\rparen =
\mathbf{1}_{\Omega_{0}^{+}} - \mathbf{1}_{\Omega_{0}^{-}} \end{math} is global. It carries
\begin{math} \Omega_{0}^{\pm} \end{math} to \begin{math} \Omega^{\pm} \left\lparen t \right\rparen \end{math}
and satisfies
\begin{equation}
  \label{intro:patch}
  q = \mathbf{1}_{\Omega^{+} \left\lparen t \right\rparen} - \mathbf{1}_{\Omega^{-} \left\lparen t \right\rparen},
  \qquad \Omega^{-} \left\lparen t \right\rparen = \left\lbrace \left\lparen r, -z \right\rparen: \left\lparen r, z \right\rparen \in \Omega^{+}
    \left\lparen t \right\rparen \right\rbrace.
\end{equation}
For every finite \begin{math} t \geq 0 \end{math} the two patches have
\begin{math} H^{4} \end{math} boundaries. Their closures are compact, disjoint and at positive
distance from the axis.

\smallskip
\noindent\textup{(i) The head.}
For the fixed section \begin{math} X = -d_{*} \end{math}, the scales in \eqref{intro:fit} satisfy,
for some \begin{math} C_{*} > 0 \end{math},
\begin{align}
  R \left\lparen t \right\rparen &= C_{*} t^{4/3} \left\lparen 1 + o \left\lparen 1 \right\rparen \right\rparen, \label{intro:radius}\\
  \delta \left\lparen t \right\rparen &= \frac{4}{3c_{*} t} \left\lparen 1 + o \left\lparen 1 \right\rparen \right\rparen
  \qquad \left\lparen t \to \infty \right\rparen.\label{intro:width}
\end{align}
In the corresponding coordinates,
\begin{equation}
  \label{intro:profile}
  f_{B} \left\lparen \cdot , t \right\rparen \longrightarrow \mathbf{1}_{D}
  \quad\text{in } L^{1} \left\lparen \left\lbrace Y > 0 \right\rbrace \right\rparen \qquad \left\lparen t \to \infty \right\rparen.
\end{equation}
\smallskip
\noindent\textup{(ii) The wake.}
Every particle initially behind \begin{math} X = -d_{*} \end{math} or crossing it into the wake
remains behind it. Let
\begin{equation*}
  d = \frac{1 - r/R}{h} = \frac{1 - \sqrt{1 + 2hX}}{h}
\end{equation*}
be the radial distance behind the ring in units of \begin{math} \delta \end{math}. For large
\begin{math} t \end{math} the upper wake lies in
\begin{equation}
  \label{intro:wake}
  0 < Y \leq C \min \left\lbrace \sqrt{h}\,d^{2}, d \right\rbrace.
\end{equation}
The reflected estimate holds for the lower wake.

\smallskip
\noindent\textup{(iii) Volume loss.}
For each fixed \begin{math} \gamma > 1 \end{math}, the volume entering the upper wake between
\begin{math} t \end{math} and \begin{math} \gamma t \end{math}, per unit azimuthal angle, is
\begin{equation*}
  \frac{16 C_{*} \left \lvert D \right \rvert}{9c_{*}^{2}}
  \left\lparen 1 - \gamma^{-2/3} \right\rparen t^{-2/3} + o \left\lparen t^{-2/3} \right\rparen.
\end{equation*}
In particular the volume of the body tends to zero like \begin{math} t^{-2/3} \end{math}.
\end{theorem}

\begin{corollary}\label{cor:stretching}
The solution of Theorem~\ref{thm:main} has the following properties.
\begin{enumerate}
\item[\textup{(i)}] For some \begin{math} 0 < c < C \end{math} and all \begin{math} t \geq 0 \end{math},
\begin{math} c \left\lparen 1 + t \right\rparen^{4/3} \leq \left \lVert \omega \left\lparen t \right\rparen \right \rVert_{\infty}
\leq C \left\lparen 1 + t \right\rparen^{4/3} \end{math}.
\item[\textup{(ii)}] The distance between \begin{math} \Omega^{+} \left\lparen t \right\rparen \end{math}
and \begin{math} \Omega^{-} \left\lparen t \right\rparen \end{math} is positive at each finite time and is
\begin{math} o \left\lparen t^{-1} \right\rparen \end{math} as \begin{math} t \to \infty \end{math}.
\item[\textup{(iii)}] \begin{math} \mathcal{P}_{2} \left\lparen t \right\rparen \sim t^{2} \end{math} for
large \begin{math} t \end{math}.
\end{enumerate}
\end{corollary}
\begin{proof}
(i) By \eqref{intro:fit}, \begin{math} R^{2} \end{math} is bounded by the essential supremum of
\begin{math} r^{2} \end{math} on the body. Hence \begin{math} R \left\lparen t \right\rparen \leq \left \lVert
\omega \left\lparen t \right\rparen \right \rVert_{\infty} \leq C \left\lparen 1 + t \right\rparen^{4/3} \end{math}
by~\cite[Theorem~1.1]{LJ}. The result follows using \eqref{intro:radius} for large \begin{math} t \end{math} and
separation from the axis on compact time intervals.

(ii) For any \begin{math} \varepsilon > 0 \end{math} the set
\begin{math} D \cap \left\lbrace Y < \varepsilon \right\rbrace \end{math} has positive area. By
\eqref{intro:profile} the upper body intersects
\begin{math} 0 < z < \varepsilon \delta \left\lparen t \right\rparen \end{math} for all large
\begin{math} t \end{math}. Reflection and \eqref{intro:width} give
\begin{equation*}
  \limsup_{t \to \infty} t\,\operatorname{dist} \left\lparen \Omega^{+} \left\lparen t \right\rparen, \Omega^{-}
    \left\lparen t \right\rparen \right\rparen
  \leq \frac{8 \varepsilon}{3c_{*}}.
\end{equation*}
Then let \begin{math} \varepsilon\downarrow0 \end{math} and use disjointness at finite times.

(iii) Even though their volumes tend to zero, the heads suffice for the lower bound. On a fixed
rectangle \begin{math} K \end{math} containing both lobes,
\begin{math} r^{2} = R^{2} \left\lparen 1 + 2hX \right\rparen \end{math} gives
\begin{equation*}
  \mathcal{P}_{2} \left\lparen t \right\rparen \geq
  2R^{3} \delta^{2}\int_{K \cap \left\lbrace Y > 0 \right\rbrace} \left\lparen 1 + 2hX \right\rparen f_{B}\,dX\,dY
  = 2R^{3} \delta^{2}\bigl(\left \lvert D \right \rvert + o \left\lparen 1 \right\rparen\bigr).
\end{equation*}
The lower bound follows from \eqref{intro:radius}--\eqref{intro:width}. The initial patches are
bounded and compactly supported away from the axis, so the upper bound follows
from~\cite[Theorem~1.1]{EY}.
\end{proof}

\begin{figure}[tbp]
\centering
\includegraphics[width=0.92\textwidth]{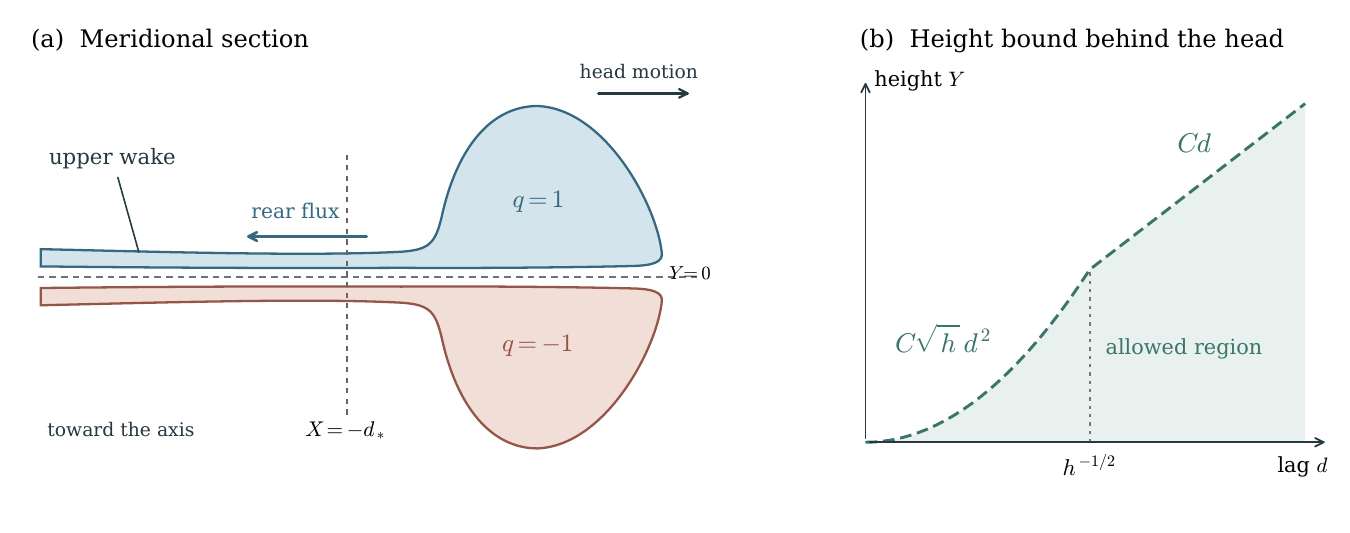}
\caption{(a) The head moves towards larger radii. In its frame the upper
patch crosses \begin{math} X = -d_{*} \end{math} to the left into the wake. The gap at
\begin{math} Y = 0 \end{math}
is enlarged. (b) The shaded region allowed by \eqref{intro:wake}
need only be partly occupied. The bound changes from quadratic to
linear at \begin{math} d = h^{-1/2} \end{math}.}
\label{fig:body-wake}
\end{figure}

At the section the upper edge of the wake has height of order \begin{math} h \end{math}, or
\begin{math} \delta^{2}/R \end{math} in physical variables. The two bounds in \eqref{intro:wake}
agree at \begin{math} R - r = \sqrt{R \delta} \end{math}. Figure~\ref{fig:body-wake} shows the
region allowed by these estimates.
\subsection{Why the head must lose volume}
Consider a dipole of width \begin{math} \delta \end{math} and vorticity of magnitude
\begin{math} R \end{math}. Its speed and the energy of the upper head per unit angle are
approximately
\begin{equation*}
  \dot{R} \approx c_{*} R \delta, \qquad
  E_{\mathrm{head}} \approx R^{3} \delta^{4} \mathcal{K}_{0} \left\lparen \mathbf{1}_{D} \right\rparen.
\end{equation*}
If the energy of the wake and its interaction with the head are small, conservation of energy
gives \begin{math} \delta R^{3/4} \approx \kappa > 0 \end{math}. Thus
\begin{equation*}
  \frac{d}{dt} R^{3/4} \approx \frac{3}{4} c_{*} \kappa, \qquad
  R \left\lparen t \right\rparen \approx C_{*} t^{4/3}, \qquad
  \delta \left\lparen t \right\rparen \approx \frac{4}{3c_{*} t}, \qquad
  C_{*} = \left\lparen \frac{3}{4} c_{*} \kappa \right\rparen^{4/3}.
\end{equation*}
The volume per unit angle \begin{math} R \delta^{2} \left \lvert D \right \rvert \end{math} then
decays like \begin{math} 16C_{*} \left \lvert D \right \rvert t^{-2/3}/ \left\lparen 9c_{*}^{2} \right\rparen \end{math}.
Nearly all the fluid must leave the head, as proposed in~\cite{CGV}. We prove convergence of
\begin{math} \delta R^{3/4} \end{math} using the first height moment in
Section~\ref{sec:bodyrates}.

\subsection{The construction}
For the reference patch of Proposition~\ref{r84:reference} with small parameter
\begin{math} h = \delta/R \end{math}, the flux of fluid out of the head through
\begin{math} X = -d_{*} \end{math} is
\begin{equation*}
  J_{h} = \tfrac{1}{2} c_{*} \left \lvert D \right \rvert h + O \left\lparen h^{2} L^{N} \right\rparen, \qquad L =
    \log \left\lparen e/h \right\rparen.
\end{equation*}
As in the inner--outer gluing of~\cite{DDMPspiral,DDMP,DDMW,DDMWleap}, the position \begin{math} R \end{math} and size
\begin{math} \delta \end{math} of the head are determined together with the solution, but here we must also follow the boundary as it passes into the wake. Near the section a small amount of fluid can give a large second derivative of the
velocity. We therefore continue the upper edge across \begin{math} X = -d_{*} \end{math}, matching
its height and slope, so that the difference from the actual edge has two vanishing traces. This
gives a bound on the second velocity derivative up to the section,
see~\eqref{revwake:mainfield}.

At the front the boundary turns upwards very close to \begin{math} Y = 0 \end{math}, and since the
normal derivative of the velocity jumps across a boundary, two derivatives along a graph crossing a
nearby boundary could produce a singular term. This is dealt with by observing that in the contour
integral the jumps from moving the source and the point of evaluation cancel
(Proposition~\ref{front:estimate}).

Fixing the two moments rules out a translation and a change of scale. It is less clear
whether the head can oscillate about the dipole. In Theorem~\ref{spectral:radiation}
we use the concavity of the free arc to exclude all eigenfunctions of the linearized
operator on the constrained space. This allows us to start with a single initial patch,
independently of how long we want to follow the rings.

\subsection{Related work}
Head-on collisions of vortex rings have been studied extensively in experiments and computations.
As two counter-rotating rings approach each other they expand and become thinner~\cite{McKeown}.
The head and the long wake behind are clearly visible in~\cite{ChuRings}.
The film \emph{From Rings to Smoke}~\cite{McKeownFilm} shows
how filaments form around the rings before they break up. For reconnection see~\cite{LN}.

For a single thin ring, concentration at the Kelvin--Hicks speed and linear stretching of
the support were proved in~\cite{GJZ}. For several rings of distinct radii on fixed time
intervals we refer to~\cite{BCM}, and for leapfrogging rings to~\cite{DDMWleap}.
The Cauchy problem for a ring and the vanishing viscosity limit are studied in~\cite{FS,GS}.

The loss of fluid at the rear of Hill's vortex was described in~\cite{MM}.
Hill's vortex is orbitally stable~\cite{ChoiHill}, yet thin filaments can form near
it~\cite{CJfil}. A similar phenomenon occurs at the rear of the planar Lamb
dipole~\cite{CJlamb}. For planar vorticity odd in both variables, the stability result
in~\cite{CJY} applies both to concentrated quadrupoles and to two oppositely signed Lamb
dipoles moving apart. In our problem the outward motion itself increases
\begin{math} \left \lvert \omega \right \rvert = r \left \lvert q \right \rvert \end{math}.

The rate \begin{math} t^{4/3} \end{math} is optimal for bounded \begin{math} q \end{math}. If
\begin{math} q \end{math} is unbounded near the axis, the vorticity can grow faster. Upper bounds
depending on the growth of \begin{math} q \end{math} there are given in~\cite{EgBeyond}, and a
perturbation of Hill's vortex with bounded vorticity whose maximum grows exponentially has recently
been constructed in~\cite{EgExp}. In that example the growth takes place near the axis, and not by expansion to large
\begin{math} r \end{math} as in our problem.

The small gap at \begin{math} z = 0 \end{math} raises the question of how fast two patches can approach one another.
In the plane, Denisov~\cite{Denisov} constructed two
patches approaching at a double exponential rate in an imposed velocity field.
For the Euler equation in the disk, Kiselev and \v{S}ver\'ak~\cite{KS} proved double exponential
growth of the vorticity gradient near a stagnation point on the boundary.
The same rate is attained by smooth solutions in the half-plane~\cite{ZlatosHalfPlane}.
For two patches of opposite signs related by reflection in a diameter of the disk, the
curvature can grow at a double exponential rate~\cite[Theorem~1.6]{KL}.
For growth of the vorticity gradient in axisymmetric flows without swirl see~\cite{Do}.

The paper is organized as follows. After the sketch in Section~\ref{sec:scheme} we construct the reference patch using the linearized
dipole (Section~\ref{sec:reference}). Sections~\ref{sec:material} and~\ref{sec:coupled} treat the
gap and the moving boundary. In Section~\ref{sec:completion} we estimate the wake, determine the
scales and choose the initial data. The estimates at the section, the rear exits and the front are
completed in Appendices~\ref{rev:release}--\ref{rev:front}.

\mleftrightrestore
\section{Sketch of the proof}\label{sec:scheme}

The proof of Theorem~\ref{thm:main} is based on a perturbation argument around the Sadovskii dipole,
in coordinates that move and scale with the upper ring. We show that perturbations of the free arc decay
as they move towards the rear, control the boundary near the contact points, and follow the shed fluid
to determine \begin{math}R\end{math} and \begin{math}\delta\end{math}. By
Proposition~\ref{prop:continuation} these estimates hold on every interval
\begin{math} \mathopen{}\mathclose{ \left\lbrack \tau_{0}, T \right\rbrack } \end{math} for the same
initial patch, and Theorem~\ref{thm:main} follows by letting \begin{math} T \to \infty \end{math} and
integrating.

In the coordinates \eqref{intro:coordinates} of the upper ring we write
\begin{equation*}
  f \mathopen{}\mathclose{ \left\lparen X, Y, \tau \right\rparen } = q \mathopen{}\mathclose{ \left\lparen r,
    z, t \right\rparen }, \qquad
  f = \widetilde{S} + \varphi, \qquad
  \widetilde{S} = F_{ h \mathopen{}\mathclose{ \left\lparen \tau \right\rparen } }.
\end{equation*}
Here \begin{math} d \tau = R\,dt \end{math} and a prime denotes differentiation in
\begin{math}\tau\end{math}.
The bound \begin{math} R \leq \mathopen{}\mathclose{ \left\lVert \omega
\mathopen{}\mathclose{ \left\lparen t \right\rparen }
\right\rVert }_{\infty} \end{math} and~\cite[Theorem~1.1]{LJ} give finite
\begin{math}\tau\end{math} on bounded intervals of physical time.
We extend
\begin{math}f\end{math} by odd reflection.

We obtain \begin{math} F_{h} = \mathbf{1}_{D_{h}} \end{math} by correcting the planar lobe
\begin{math} S = \mathbf{1}_{D} \end{math} for curvature and leaving an opening at the rear.
The support of
\begin{math}\varphi\end{math} includes the wake and need not have small area.

\subsection{From the Euler equation to the moving frame}

The choice of \begin{math}X\end{math} in \eqref{intro:coordinates} makes volume a constant multiple of
area at each time.
To see what this gives in the transport equation, let \begin{math}\Psi\end{math} be
the Stokes stream function.
In \begin{math} \mathopen{}\mathclose{ \left\lparen r, z \right\rparen } \end{math} we have
\begin{equation*}
  ru^{r} = \Psi_{z}, \qquad ru^{z} = - \Psi_{r}, \qquad
  - \partial_{r} \mathopen{}\mathclose{ \left\lparen r^{-1}\Psi_{r} \right\rparen } - r^{-1}\Psi_{ zz } = rq.
\end{equation*}
By symmetry \begin{math} \Psi = 0 \end{math} on \begin{math} z = 0 \end{math}.
The condition of
regularity at \begin{math} r = 0 \end{math} is
\begin{math} \Psi = O \mathopen{}\mathclose{ \left\lparen r^{2} \right\rparen } \end{math}~\cite{FS,LJ}. Putting
\begin{math} A = r^{2}/2 \end{math}, we have \begin{math} \partial_{r} = r\partial_{A} \end{math}.
A particle thus satisfies \begin{math} \dot{A} = \Psi_{z} \end{math},
\begin{math} \dot{z} = - \Psi_{A} \end{math}, and the equations become
\begin{equation*}
  q_{t} + \mathopen{}\mathclose{ \left\lbrack q, \Psi \right\rbrack }_{ A, z } = 0, \qquad
  - \Psi_{ AA } - \mathopen{}\mathclose{ \left\lparen 2A \right\rparen }^{-1}\Psi_{ zz } = q, \qquad
  \mathopen{}\mathclose{ \left\lbrack u, w \right\rbrack }_{ A, z } = u_{A} w_{z} - u_{z} w_{A}.
\end{equation*}
Write \begin{math} \Psi = G_{\mathrm{phys}} q \end{math} for the regular finite-energy solution.
We now change from \begin{math} \mathopen{}\mathclose{ \left\lparen A, z, t \right\rparen } \end{math} to
\begin{math} \mathopen{}\mathclose{ \left\lparen X, Y, \tau \right\rparen } \end{math} by
\begin{equation*}
  \begin{gathered}
  A = \tfrac{1}{2} R^{2} + R \delta X, \qquad z = \delta Y, \qquad
  \frac{d \tau}{dt} = R, \\
  h = \frac{\delta}{R}, \qquad
  x = \frac{r - R}{\delta}, \qquad \mu = \frac{r}{R} = 1 + hx = \sqrt{1 + 2hX}.
  \end{gathered}
\end{equation*}
In these variables, \begin{math} X = x + \tfrac{1}{2} hx^{2} \end{math} and
\begin{math} r\,dr\,dz = R \delta^{2}\,dX\,dY \end{math}.
In particular, \begin{math} \partial_{A}
  = \mathopen{}\mathclose{ \left\lparen R \delta \right\rparen }^{-1}\partial_{X} \end{math} and
\begin{math} \partial_{z} = \delta^{-1}\partial_{Y} \end{math} at fixed time.
If \begin{math} w
\mathopen{}\mathclose{ \left\lparen A, z, t \right\rparen } = c \mathopen{}\mathclose{ \left\lparen X, Y, \tau
\right\rparen } \end{math}, substitution
in the elliptic
equation gives \begin{math} G_{\mathrm{phys}} w = R^{2} \delta^{2} \mathcal{G}_{h} c \end{math},
where
\begin{equation}
  \label{refpatch:ringoperator}
  \mathopen{}\mathclose{ \left\lparen - \partial_{ XX } - \mu^{-2}\partial_{ YY } \right\rparen }
    \mathcal{G}_{h} c = c,
  \qquad X > - \frac{1}{2h}, \quad Y > 0,
\end{equation}
with \begin{math} \mathcal{G}_{h} c = 0 \end{math} on \begin{math} Y = 0 \end{math} and
\begin{math} \mathcal{G}_{h} c = O \mathopen{}\mathclose{ \left\lparen 1 + 2hX \right\rparen } \end{math} at
the radial axis
\begin{math} X = - 1/ \mathopen{}\mathclose{ \left\lparen 2h \right\rparen } \end{math}.

Write \begin{math} \mathopen{}\mathclose{ \left\lbrack u, w \right\rbrack } = u_{X} w_{Y} - u_{Y} w_{X}
\end{math} and put
\begin{equation*}
  v = \frac{R^{\prime}}{\delta}, \qquad \lambda = - \frac{\delta^{\prime}}{\delta},
  \qquad \beta = 2 \lambda - hv.
\end{equation*}
At fixed \begin{math} \mathopen{}\mathclose{ \left\lparen A, z \right\rparen } \end{math} we have
\begin{math} X^{\prime} = - v +
\lparen \lambda
  - hv \rparen X \end{math} and
\begin{math} Y^{\prime} = \lambda Y \end{math}.
Denote this velocity by \begin{math}V_{\mathrm{fr}}\end{math}.
Since \begin{math} R^{-1} \lbrack q, \Psi \rbrack_{ A, z } = \lbrack f, \psi_{f} \rbrack \end{math} with
\begin{math} \psi_{f} = G_{h} f \end{math},
the transport equation becomes \begin{math} f_{\tau} + V_{f} \cdot \nabla f = 0 \end{math}, where
\begin{equation}
  \label{refpatch:field}
  V_{f} = \mathopen{}\mathclose{ \left\lparen \partial_{Y} \mathcal{G}_{h} f - v +
    \mathopen{}\mathclose{ \left\lparen \lambda - hv \right\rparen } X, \;
  - \partial_{X} \mathcal{G}_{h} f + \lambda Y \right\rparen }, \qquad
  \operatorname{div} V_{f} = \beta : = 2 \lambda - hv.
\end{equation}
We denote the horizontal and vertical components by \begin{math}V_{f}^{X}\end{math} and
\begin{math}V_{f}^{Y}\end{math}.
Notice also that
\begin{math} h^{\prime} = - h \mathopen{}\mathclose{ \left\lparen \lambda + hv \right\rparen } \end{math}. Writing
\begin{math} \widetilde{\psi} = \mathcal{G}_{h} \widetilde{S} \end{math} and
\begin{math} \chi = \mathcal{G}_{h} \varphi \end{math}, we substitute
\begin{math} f = \widetilde{S} + \varphi \end{math} in the transport equation and obtain
\begin{equation}
  \label{guide:physical}
  \begin{aligned}
  \varphi_{\tau} + V_{\mathrm{fr}} \cdot \nabla \varphi
  + \mathopen{}\mathclose{ \left\lbrack \varphi, \widetilde{\psi} \right\rbrack } +
    \mathopen{}\mathclose{ \left\lbrack \widetilde{S}, \chi \right\rbrack }
  & = -\mathcal{R}_{\widetilde{S}} - \mathopen{}\mathclose{ \left\lbrack \varphi, \chi \right\rbrack }, \\
  \mathcal{R}_{\widetilde{S}}
  & = \partial_{\tau} \widetilde{S} + V_{\mathrm{fr}} \cdot \nabla \widetilde{S}
  + \mathopen{}\mathclose{ \left\lbrack \widetilde{S}, \widetilde{\psi} \right\rbrack }.
  \end{aligned}
\end{equation}
On a free arc \begin{math}\mathcal{R}_{\widetilde{S}}\end{math} is the prescribed normal speed
minus the induced one, times arclength measure.
We understand \begin{math}
\mathopen{}\mathclose{ \left\lbrack u, w \right\rbrack } =
\operatorname{div} \mathopen{}\mathclose{ \left\lparen u \nabla^{\perp} w \right\rparen } \end{math} in
distributions, with
\begin{math} \nabla^{\perp} w = \mathopen{}\mathclose{ \left\lparen w_{Y}, - w_{X} \right\rparen } \end{math}.

The kinetic energy in the upper half-space per unit azimuthal angle is
\begin{math} R^{3} \delta^{4} \mathcal{K}_{h} \mathopen{}\mathclose{ \left\lparen f \right\rparen } \end{math}, where
\begin{equation*}
  \mathcal{K}_{h} \mathopen{}\mathclose{ \left\lparen f \right\rparen } = \frac{1}{2} \int f\psi_{f}\,dX\,dY
  = \frac{1}{2} \int \mathopen{}\mathclose{ \left\lparen \mathopen{}\mathclose{ \left\lparen \psi_{f}
    \right\rparen }_{X}^{2} + \mu^{-2}
  \mathopen{}\mathclose{ \left\lparen \psi_{f} \right\rparen }_{Y}^{2} \right\rparen } \,dX\,dY,
  \qquad \frac{\delta \mathcal{K}_{h}}{\delta f} = \psi_{f}.
\end{equation*}
To see why the planar profile needs a correction, take \begin{math} S = \mathbf{1}_{D} \end{math}.
For the Dirichlet inverse \begin{math} G_{0} = \mathopen{}\mathclose{ \left\lparen - \Delta
\right\rparen }^{-1} \end{math} on the upper
half-plane we have \begin{math} \mathopen{}\mathclose{ \left\lbrack S, G_{0} S - c_{*} Y \right\rbrack } = 0
\end{math}. Hence
\begin{equation}
  \label{guide:curvature}
  \mathcal{R}_{S} = \mathopen{}\mathclose{ \left\lbrack S, \mathopen{}\mathclose{ \left\lparen
    \mathcal{G}_{h} - G_{0} \right\rparen } S \right\rbrack }
  + \mathopen{}\mathclose{ \left\lparen V_{\mathrm{fr}} + c_{*} e_{X} \right\rparen } \cdot \nabla S.
\end{equation}
The correction for curvature and the change of frame in
Proposition~\ref{refpatch:reference} make the velocity tangent to the
reference arc through \begin{math} X = - d_{*} \end{math}.
For the evolving patch we have to
account for the fluid crossing this section.
Testing the equation on
the body with a function \begin{math}p\end{math} independent of time gives
\begin{equation*}
  \frac{d}{d \tau} \int p f_{B}
  = \int f_{B} \mathopen{}\mathclose{ \left\lparen V_{f} \cdot \nabla p + \beta p \right\rparen } -
    \mathcal{J} \mathopen{}\mathclose{ \left\lparen p
    \right\rparen }, \qquad
  \mathcal{J} \mathopen{}\mathclose{ \left\lparen p \right\rparen } = \int_{ X = - d_{*} } p f_{B}
    \mathopen{}\mathclose{ \left\lparen - V_{f}^{X}
    \right\rparen } \,dY.
\end{equation*}
In particular \begin{math} J \mathopen{}\mathclose{ \left\lparen \tau \right\rparen } =
\mathcal{J}\mathopen{}\mathclose{ \left\lparen 1 \right\rparen } \end{math}
is the area flux, so the volume lost per unit angle is \begin{math} R \delta^{2}J\,d \tau \end{math}.
Write \begin{math} f_{w} = f\mathbf{1}_{X < - d_{*}} \end{math} and \begin{math} U \mathopen{}\mathclose{
\left\lbrack b
\right\rbrack } = \nabla^{\perp}\mathcal{G}_{h}b \end{math}.
For the body and wake contributions put
\begin{equation*}
  S_{p} = \int f_{B}\, U \mathopen{}\mathclose{ \left\lbrack f_{B} \right\rbrack } \cdot \nabla p, \qquad
  W_{p} = \int f_{B}\, V_{w} \cdot \nabla p, \qquad V_{w} = U \mathopen{}\mathclose{ \left\lbrack f_{w}
    \right\rbrack }.
\end{equation*}
The moments of \begin{math}Y\end{math} and \begin{math}XY\end{math} are constant.
Inserting the frame
velocity and using \eqref{intro:fit} we get
\begin{equation}\label{wake:fit}
\begin{aligned}
  0 & = \lparen 3 \lambda - hv \rparen I_{*} + S_{Y} + W_{Y}-\mathcal{J} \lparen Y \rparen, \\
  0 & = - vI_{*} + S_{ XY } + W_{ XY }-\mathcal{J} \lparen XY \rparen.
\end{aligned}
\end{equation}
Since \begin{math} \mathcal{J} \mathopen{}\mathclose{ \left\lparen XY \right\rparen } = - d_{*}\mathcal{J}
\mathopen{}\mathclose{ \left\lparen Y
\right\rparen } \end{math}, adding \begin{math}d_{*}\end{math} times the
first equation to the second cancels the flux.
The other equation still
contains \begin{math}V_{f}^{X}\end{math} at the section, so we solve for \begin{math} v, \lambda \end{math} together.

\subsection{The inner and outer equations}\label{guide:gluing}

To compute \begin{math}W_{p}\end{math} we need the velocity up to the section.
Cutting the displacement off there would give an endpoint term when
differentiating the velocity.
We continue the upper edge into the wake and write
\begin{equation*}
  \varphi = \eta_{B} \phi_{\mathrm{in}} + \phi_{\mathrm{out}}.
\end{equation*}
On the body \begin{math} \phi_{\mathrm{in}} = g = f_{B} - F_{h} \end{math} and \begin{math}
\phi_{\mathrm{out}} = 0 \end{math}.
In the coordinate \begin{math} y = - X - d_{*} \end{math} let \begin{math}u\end{math} be the vertical displacement of
the upper edge for \begin{math} - 2\ell_{o} < y < 0 \end{math}.
We continue it by
\begin{equation*}
  \mathopen{}\mathclose{ \left\lparen \mathcal{E}_{\mathrm{out}} u \right\rparen }
    \mathopen{}\mathclose{ \left\lparen y \right\rparen } =
  \chi_{\mathrm{out}} \mathopen{}\mathclose{ \left\lparen y \right\rparen }
    \mathopen{}\mathclose{ \left\lbrace 3u \mathopen{}\mathclose{ \left\lparen - y \right\rparen } - 2u
    \mathopen{}\mathclose{ \left\lparen - 2y \right\rparen } \right\rbrace },
  \qquad 0 < y < \ell_{o}.
\end{equation*}
Here \begin{math}\chi_{\mathrm{out}}\end{math} is smooth, one on \begin{math}
\mathopen{}\mathclose{ \left\lbrack 0, \ell_{o}/2
\right\rbrack } \end{math} and zero for
\begin{math} y \geq \ell_{o} \end{math}.
The coefficients give the same height and slope at zero,
since \begin{math} 3 - 2 = 1 \end{math} and \begin{math} - 3 + 4 = 1 \end{math}.
In this collar
\begin{math}\phi_{\mathrm{in}}\end{math} is the signed strip between the continued and reference
edges (Subsection~\ref{head:section}).
Extend it by zero and take
\begin{math} \eta_{B} = 1 \end{math} for \begin{math} y \leq \ell_{o} \end{math},
\begin{math} \eta_{B} = 0 \end{math} for \begin{math}y\geq2\ell_{o}\end{math}.

We group the terms in \eqref{guide:physical} containing the outer
velocity.
On the open body \begin{math} \widetilde{S} + \phi_{\mathrm{in}} = f_{B} \end{math}, and the
inner equation becomes
\begin{align*}
  \mathopen{}\mathclose{ \left\lparen \phi_{\mathrm{in}} \right\rparen }_{\tau}
  + V_{\widetilde{S}} \cdot \nabla\phi_{\mathrm{in}}
  + U \lbrack \eta_{B}\phi_{\mathrm{in}} \rbrack \cdot \nabla f_{B}
  & = -\mathcal{R}_{\widetilde{S}} - U \lbrack \phi_{\mathrm{out}} \rbrack \cdot \nabla f_{B}, \\
  \mathcal{R}_{\widetilde{S}}
  & = h^{\prime}\partial_{h}F_{h} + V_{\widetilde{S}} \cdot \nabla \widetilde{S}.
\end{align*}
Thus the only contribution of the outer correction here is the normal
velocity it induces on the moving boundary.
To find it we follow the
particles in the wake.
With \begin{math} D_{\tau} = \partial_{\tau} + V_{f} \cdot \nabla \end{math}
the outer equation is
\begin{equation*}
  D_{\tau}\phi_{\mathrm{out}} = - D_{\tau} \widetilde{S}
  - \eta_{B} D_{\tau}\phi_{\mathrm{in}}
  - \mathopen{}\mathclose{ \left\lparen D_{\tau}\eta_{B} \right\rparen } \phi_{\mathrm{in}}.
\end{equation*}
The last product vanishes since \begin{math} D_{\tau}\eta_{B} = - V_{f}^{X}\partial_{y}\eta_{B} \end{math}
is supported where \begin{math} \phi_{\mathrm{in}} = 0 \end{math}.
Differentiating \begin{math}\chi_{\mathrm{out}}\end{math}
in \begin{math}D_{\tau}\phi_{\mathrm{in}}\end{math} gives the commutator estimated in
Subsection~\ref{head:section}.

A particle crosses the section at most once (Lemma~\ref{lem:wakeinventory}).
Following it backwards to the section or to the initial wake gives \begin{math}f\end{math}.
Subtracting \begin{math} \widetilde{S} + \eta_{B}\phi_{\mathrm{in}} \end{math} and applying \begin{math}U\end{math}
gives \eqref{glue:wake-map}.
In \eqref{wake:crossing-identity} the weight
\begin{math} - V_{f}^{X} \end{math} accounts for the speed at crossing.

Farther back we use the height and first moment of the wake
(Lemma~\ref{lem:wakeheight}).
Near the section the difference
\begin{math} d = g_{w} - \widehat{g} \end{math} between the outgoing and continued edges has
\begin{math} d \mathopen{}\mathclose{ \left\lparen 0 \right\rparen } = d^{\prime}
\mathopen{}\mathclose{ \left\lparen 0 \right\rparen } = 0 \end{math}. Hence
\begin{equation}\label{guide:joined}
  d \mathopen{}\mathclose{ \left\lparen y \right\rparen } = \int_{0}^{y} \mathopen{}\mathclose{ \left\lparen y
    - s \right\rparen } d^{ \prime \prime }
    \mathopen{}\mathclose{ \left\lparen s \right\rparen } \,ds, \qquad
  \mathopen{}\mathclose{ \left\lvert d \mathopen{}\mathclose{ \left\lparen y \right\rparen } \right\rvert }
    \leq \frac{y^{ 3/2 }}{\sqrt{3}}\, \mathopen{}\mathclose{ \left\lVert d^{ \prime \prime } \right\rVert
      }_{L^{2} \mathopen{}\mathclose{ \left\lparen 0, y \right\rparen } }.
\end{equation}
These two integrations compensate for the two derivatives of the kernel
in the space-time \begin{math}L^{2}\end{math} estimate of Proposition~\ref{revwake:prop:field}.

\subsection{Why the free arc has no oscillatory modes}\label{guide:free}
In the planar limit the inner equation describes the motion of the free
arc \begin{math}\Gamma\end{math}.
We compute the variation of the stream function there.
Write \begin{math} \psi_{*} = G_{0} S - c_{*} Y \end{math} and choose as parameter the time
\begin{math}\sigma\end{math} along this steady flow,
\begin{equation*}
  Z_{\sigma} = \nabla^{\perp}\psi_{*} \mathopen{}\mathclose{ \left\lparen Z \right\rparen }, \qquad Z =
    \mathopen{}\mathclose{ \left\lparen X, y
    \right\rparen }, \qquad X
  \mathopen{}\mathclose{ \left\lparen 0 \right\rparen } = 0.
\end{equation*}
Here \begin{math}X\end{math} is odd, \begin{math}y\end{math} is even, and the endpoints
correspond to \begin{math} \sigma = \pm \infty \end{math}.
Since \begin{math} Q = \mathopen{}\mathclose{ \left\lvert
Z_{\sigma} \right\rvert } = - \partial_{n}\psi_{*} > 0 \end{math} and
\begin{math} d \ell = Q\,d \sigma \end{math}, a normal displacement \begin{math}\eta\end{math}
sweeps out to first order the signed area \begin{math} p\,d \sigma \end{math},
\begin{math} p = Q \eta \end{math}.
The variation of the stream function at a fixed point of
\begin{math}\Gamma\end{math} is \begin{math}Kp\end{math}, where
\begin{equation*}
  \mathopen{}\mathclose{ \left\lparen Kp \right\rparen } \mathopen{}\mathclose{ \left\lparen \sigma
    \right\rparen } = \int_{\mathbb{R}} G \mathopen{}\mathclose{ \left\lparen Z
    \mathopen{}\mathclose{ \left\lparen \sigma \right\rparen }, Z
  \mathopen{}\mathclose{ \left\lparen \sigma^{\prime} \right\rparen } \right\rparen } p
    \mathopen{}\mathclose{ \left\lparen \sigma^{\prime}
    \right\rparen } \,d \sigma^{\prime},
  \qquad
  G \mathopen{}\mathclose{ \left\lparen P, P^{\prime} \right\rparen } = \frac{1}{2 \pi} \log
    \frac{\mathopen{}\mathclose{ \left\lvert P -
  P'^{*} \right\rvert } }{\mathopen{}\mathclose{ \left\lvert P - P^{\prime} \right\rvert } },
\end{equation*}
and \begin{math}P'^{*}\end{math} denotes reflection across \begin{math} Y = 0 \end{math}. Moving
the observation point by \begin{math} \eta n \end{math} as well, we obtain
\begin{equation*}
  Kp + \eta\partial_{n}\psi_{*} = Kp - p = - Mp, \qquad M = 1 - K.
\end{equation*}
Its tangential derivative gives the linearized equation
\begin{math} p_{\tau} = - \partial_{\sigma} Mp \end{math} before imposing the two moments.

To first order the two moments in \eqref{intro:fit} require \begin{math}p\end{math} to belong to
\begin{equation*}
  \mathcal{X} = \mathopen{}\mathclose{ \left\lbrace p: \mathopen{}\mathclose{ \left\langle y, p
    \right\rangle } = \mathopen{}\mathclose{ \left\langle \zeta, p \right\rangle } =
  0 \right\rbrace },
  \qquad \zeta = Xy.
\end{equation*}
Translation gives \begin{math} m = Qn_{X} = y_{\sigma} \end{math} and \begin{math} Mm = 0 \end{math}
(Proposition~\ref{spectral:static}).
Hence \begin{math} \int y^{\prime}Mp = 0 \end{math} and the first moment
is preserved.
As \begin{math} \int ym = 0 \end{math} and \begin{math} \int\zeta m = I_{*} \end{math}, we can
preserve the second
by subtracting a multiple of \begin{math}m\end{math}.
On \begin{math} H^{1} \lparen \mathbb{R} \rparen
  \cap \mathcal{X} \end{math} this gives
\begin{equation}\label{guide:constrainedB}
  Bp = - \partial_{\sigma} M p
  - \frac{m}{I_{*}}\int_{\mathbb{R}}\zeta^{\prime} M p\,d \sigma.
\end{equation}
By Proposition~\ref{spectral:static}, \begin{math} M \end{math} is strictly positive on \begin{math}
\mathcal{X} \end{math}.
Here we use the computer-assisted nondegeneracy result
in~\cite[Theorem~1]{DMW}. By Lemma~\ref{spectral:group}, \begin{math} B \end{math} is skew-adjoint
for the product \begin{math} \lparen u, w\rparen_{E} = \int u\,\overline{Mw}\,d \sigma \end{math}. An oscillation would
conserve this energy. Suppose then that \begin{math} Bp = i\omega p \end{math} for some real \begin{math}
\omega \neq 0 \end{math}.

The projection term in \eqref{guide:constrainedB} drops out on applying \begin{math}M\end{math}, since
\begin{math} Mm = 0 \end{math}.
Writing \begin{math} H = Mp \end{math}, we obtain \begin{math} MH^{\prime}
  = - i\omega H \end{math}, where the prime denotes differentiation in \begin{math}\sigma\end{math}. We
pair this equation with \begin{math} - \mathopen{}\mathclose{ \left\lparen y^{\prime}/y \right\rparen } H
\end{math} and take real parts. The
right hand side vanishes.
On the left we use \eqref{spectral:rigidity} with a cutoff near the contacts.
Removing the cutoff and applying Fatou's lemma, we find that the integral of
\begin{equation*}
  \mathopen{}\mathclose{ \left\lvert \,\frac{H \mathopen{}\mathclose{ \left\lparen s \right\rparen } }{y
    \mathopen{}\mathclose{ \left\lparen s \right\rparen } } - \frac{H
    \mathopen{}\mathclose{ \left\lparen t \right\rparen } }{y \mathopen{}\mathclose{ \left\lparen t
      \right\rparen } }\,\right\rvert }^{2}
\end{equation*}
against a nonnegative kernel vanishes.
The sign comes from comparing two points as their heights vary in
the same ratio, using the concavity of the half-width as a function of height
(Lemma~\ref{spectral:concavity}).
For points on opposite branches the kernel is strictly positive, so
\begin{math}H/y\end{math} is constant on the entire arc.
The derivative of the height is the translation
mode, so \begin{math} MH^{\prime} = 0 \end{math}.
At a nonzero frequency this forces \begin{math} H = 0
\end{math} and hence \begin{math} p = 0 \end{math}.

At frequency zero the kernel of \begin{math}B\end{math} on the full space is spanned by translation and
dilation.
Let \begin{math}P_{c}\end{math} project onto \begin{math}\mathcal{X}\end{math} along these
two directions. A solution of \begin{math} p_{\tau} = Bp + \ell \end{math} satisfies
\begin{equation*}
  P_{c}p \mathopen{}\mathclose{ \left\lparen \tau \right\rparen } = e^{\mathopen{}\mathclose{ \left\lparen
    \tau - \tau_{0} \right\rparen } B} P_{c} p \mathopen{}\mathclose{ \left\lparen
\tau_{0} \right\rparen }
  + \int_{\tau_{0}}^{\tau} e^{ \mathopen{}\mathclose{ \left\lparen \tau - s \right\rparen } B } P_{c} \ell
    \mathopen{}\mathclose{ \left\lparen s
    \right\rparen } \,ds,
\end{equation*}
with no oscillatory amplitude to adjust.
We measure decay in \begin{math} L^{2}
\mathopen{}\mathclose{ \left\lparen e^{ -2b
\sigma }\,d \sigma \right\rparen } \end{math} with \begin{math} b > 0 \end{math} small.
Since the weight
decreases along the flow, decay in
this norm is compatible with conservation of energy.
In Theorem~\ref{spectral:radiation} we use the
absence of eigenfunctions on \begin{math}\mathcal{X}\end{math} to rule out poles of the weighted
resolvent on the imaginary axis and deduce exponential decay of \begin{math} e^{ sB }P_{c} \end{math} for
\begin{math} s \geq 0 \end{math}. Proposition~\ref{spectral:lyapunov} allows for a change in transport
speed.

\subsection{From the free arc to the moving boundary}\label{guide:boundary}

\begin{figure}[hbp]
\centering
\noindent\includegraphics[pagebox=cropbox]{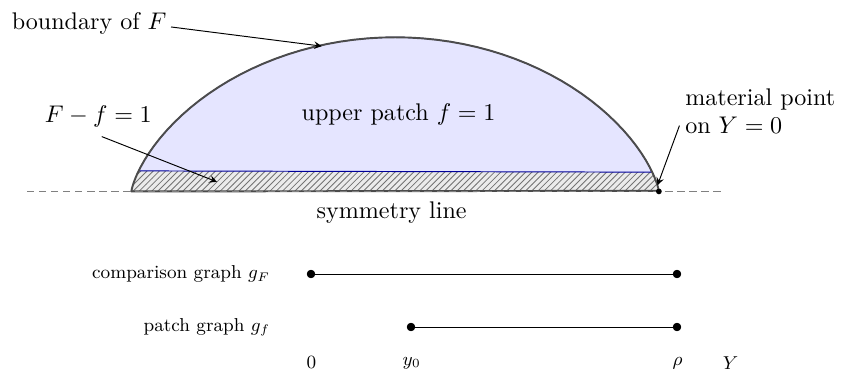}\par
\caption{The hatched set is \begin{math} F \setminus f \end{math}.
The marked point on
\begin{math} Y = 0 \end{math} moves with the flow. Below, height \begin{math}Y\end{math} runs
horizontally.
The graphs extend to \begin{math}\rho\end{math}, starting at zero for \begin{math}F\end{math} and at
the exit \begin{math} y_{0} > 0 \end{math} for the upper branch of \begin{math}f\end{math}. The
outline follows
\cite{DMW}, with the gap enlarged.}
\label{fig:comparison-set}
\end{figure}

The estimate for \begin{math}p\end{math} alone gives little information about the displacement
\begin{math} \eta = p/Q \end{math} near either contact, where \begin{math}1/Q\end{math} is unbounded. At
the front the lower edge turns upwards at a distance of order \begin{math}r_{c}\end{math} from the
symmetry line.
To see how much fluid from the gap gets past the turn, we fill the gap initially and
transport the enlarged set \begin{math}F\end{math} with the velocity of \begin{math}f\end{math}. The
returning fluid then lies between the two upper edges, as in Figure~\ref{fig:comparison-set}.

Away from the contacts it is convenient to use area.
With \begin{math} ds = d \ell/Q \end{math}, let
\begin{math}\phi\,ds\end{math} be the signed area between the moving and reference arcs. Thus
\begin{math} \phi = Q \eta \end{math} to first order.
Denote by \begin{math} \mathcal{N}_{h}
\mathopen{}\mathclose{ \left\lparen
\phi \right\rparen } \end{math} the internal normal velocity in this variable relative to \begin{math} \phi
= 0 \end{math}.
Along with \begin{math}\phi\end{math} we estimate
\begin{equation}\label{guide:states}
  w = \mathcal{N}_{h} \mathopen{}\mathclose{ \left\lparen \phi \right\rparen }, \qquad A = D_{\phi}
    \mathcal{N}_{h} \mathopen{}\mathclose{ \left\lparen
    \phi \right\rparen }, \qquad z = Aw.
\end{equation}
Since the transport speed on the main arc is bounded away from zero, \begin{math}z\end{math} controls
one derivative of \begin{math}w\end{math} and hence two of \begin{math}\phi\end{math}.
At the turn we
change the graph projection.
For \begin{math} g \mapsto Tg \end{math} the chain rule gives
\begin{equation*}
  \widetilde{w} = DT_{g} w, \qquad \widetilde{z} = DT_{g} z + D^{2} T_{g}
    \mathopen{}\mathclose{ \left\lbrack w, w \right\rbrack }.
\end{equation*}
The quadratic term ensures that the second derivatives match at the join.

Starting at \begin{math} Y = \rho \sim \sqrt{h} \end{math} we follow the main arc \begin{math}H\end{math},
the rear arc \begin{math}C\end{math} and the outgoing strip \begin{math}O\end{math}
(Figure~\ref{fig:contour-pieces}).
The data at \begin{math} Y = \rho \end{math} cannot be prescribed
independently.
They depend on the velocity that \begin{math}H\end{math} induces at the front. By
estimating the slopes separately from the common horizontal translation we gain a factor \begin{math}
\mathopen{}\mathclose{ \left\lparen \log \mathopen{}\mathclose{ \left\lparen e/\rho \right\rparen }
\right\rparen }^{ -1/2 } \end{math} in this
dependence (Proposition~\ref{front:estimate}).

\subsection{Scales and continuation}\label{sec:bootstrap-summary}

We start with \begin{math} \delta_{0}R_{0}^{ 3/4 } = 1 \end{math}.
Closing the tail beyond the section
leaves \eqref{intro:fit} unchanged.
To restore the moments after opening
the gap we use a horizontal translation and a stretch, both localized
away from the contacts.

For the scales and the wake energy our provisional bounds are
\begin{math} v_{0} \leq v \leq v_{1} \end{math}, \begin{math} 0 \leq \lambda \leq Ch \end{math},
\begin{math} \mathopen{}\mathclose{ \left\lvert \log \mathopen{}\mathclose{ \left\lparen \delta R^{ 3/4 }
\right\rparen } \right\rvert } \leq \eta
\end{math} and \begin{math} E_{w} \leq e_{0} \end{math}, where
\begin{math} E_{w} = R^{3} \delta^{4} \mathcal{K}_{h} \mathopen{}\mathclose{ \left\lparen f_{w}
\right\rparen } \end{math} is the
energy of the upper wake per
unit angle.
Since \begin{math} \mathopen{}\mathclose{ \left\lparen 1/h \right\rparen }^{\prime} = v +
\lambda/h \end{math}, we
have \begin{math} h \sim \mathopen{}\mathclose{ \left\lparen 1 + \tau \right\rparen }^{-1} \end{math}.
With \begin{math} L_{s} = \log \mathopen{}\mathclose{ \left\lparen e/s \right\rparen } \end{math} and
\begin{math} L_{c} =
L_{r_{c}} \end{math}, the four lengths in
the construction satisfy
\begin{equation}
  \label{boot:scales}
  r_{c} \ll r_{J} \ll \rho \ll b_{h} \ll 1.
\end{equation}
The turn takes place at height \begin{math}r_{c}\end{math}.
To fix the two intermediate scales we use
the leading flux \begin{math} J_{0} = \mathopen{}\mathclose{ \left\lparen 2 \lambda
\mathopen{}\mathclose{ \left\lparen h \right\rparen } - hc_{*}
\right\rparen } \mathopen{}\mathclose{ \left\lvert D \right\rvert } \end{math} of the reference patch. We
choose \begin{math}
r_{J}^{2}L_{r_{J}}/\pi = J_{0} \end{math} at the rear and \begin{math} \rho = \gamma \sqrt{J_{0}}
\end{math} at the front, with \begin{math} \gamma > 0 \end{math} small.
Thus \begin{math} r_{J} \sim
\sqrt{h/L_{h}} \end{math} and \begin{math} \rho \sim \sqrt{h} \end{math}.
Beyond the outflow section we
need to control the curvature of the continued strip only up to a distance \begin{math} b_{h} = \exp
\mathopen{}\mathclose{ \left\lparen - \sqrt{L_{h}} \right\rparen } \end{math}.

Of the flux leaving the rear we allow at most \begin{math}J/4\end{math} to come back.
We assume
\begin{math} b \leq h^{N_{\mathrm{gap}}} \end{math} on the outer passage, \begin{math} L_{c} \leq h^{-2}
\end{math}, polynomial bounds in \begin{math}L_{c}\end{math} for the divided norms below and through the
turn, and the two collar bounds of Lemma~\ref{lem:gapenergy}. Proposition~\ref{mat:passage} improves the
bounds through order four.
The gain for the returning flux comes from the exponent \begin{math}1/2\end{math} in the width estimate
\eqref{mat:cohort}.
By Lemma~\ref{mat:rear-return} only \begin{math} o
\mathopen{}\mathclose{ \left\lparen J \right\rparen } \end{math} returns.

On every interval \begin{math}I\end{math} of rescaled length at most one, the bounds for
the energy and currents and for the spatial derivatives are, respectively,
\begin{equation*}
  \mathcal{Y}_{E} \mathopen{}\mathclose{ \left\lparen I \right\rparen } \leq hL_{h}^{-B_{C}}, \qquad
  \mathcal{Y}_{G} \mathopen{}\mathclose{ \left\lparen I \right\rparen } \leq hL_{h}^{-B_{G}}, \qquad B_{C} > B_{G}.
\end{equation*}
The second bound includes the outgoing strip.
For its curvature see
Lemma~\ref{lem:releasecurvature}.
Write \begin{math} \mathcal{X} \mathopen{}\mathclose{ \left\lparen I
\right\rparen } \end{math} for the sum
of the \begin{math} L^{\infty} \mathopen{}\mathclose{ \left\lparen I;L^{2}_{W} \right\rparen } \end{math}
norms of \begin{math}
\phi, w, z \end{math} on \begin{math} H \cup C \cup O \end{math}
(Subsection~\ref{head:recovery}).
The front norm \begin{math} \mathcal{G}
\mathopen{}\mathclose{ \left\lparen I \right\rparen } \end{math} of
Proposition~\ref{front:estimate} measures the fluxes at \begin{math} Y = \rho \end{math} and the
velocity induced on \begin{math}H\end{math}.

With \begin{math} L = L_{h} \end{math}, \begin{math} s = hL^{-B_{C}} \end{math} and \begin{math} D
\mathopen{}\mathclose{ \left\lparen L \right\rparen } \end{math} as in Proposition~\ref{lem:mainbound},
we take the suprema up to the time under consideration,
\begin{equation*}
  Y_{T} = \sup_{I} \frac{\mathcal{X} \mathopen{}\mathclose{ \left\lparen I \right\rparen } + \mathcal{Y}_{E}
    \mathopen{}\mathclose{ \left\lparen I
    \right\rparen } }{s}, \qquad
  F_{T} = \sup_{I} \frac{D \mathopen{}\mathclose{ \left\lparen L \right\rparen } \mathcal{G}
    \mathopen{}\mathclose{ \left\lparen I \right\rparen } }{s}.
\end{equation*}
At the rear, the trajectory \begin{math}A_{R}\end{math} on the symmetry line separates
fluid going into the wake from fluid going towards the front
(Figure~\ref{fig:rear-routes}).
We specify its position at the final time.

\begin{proposition}\label{prop:continuation}
For \begin{math} h_{0} = h \mathopen{}\mathclose{ \left\lparen \tau_{0} \right\rparen } \end{math}
sufficiently small, take the initial patch,
exponents and front slope bounds of Subsection~\ref{sec:parameter-choice}.

\noindent\textup{(i)} Up to the first exit from the above bounds,
\begin{align}
  F_{T} & \leq \epsilon_{\mathrm{err}} + \theta_{0} Y_{T}, \label{selection:front}\\
  Y_{T} & \leq \epsilon_{\mathrm{err}} + C F_{T} + \theta_{0} Y_{T}, \label{selection:head}
\end{align}
with \begin{math} \epsilon_{\mathrm{err}}, \theta_{0} \to 0 \end{math} as
\begin{math} h_{0} \to 0 \end{math} uniformly in \begin{math}T\end{math}.
In particular,
\begin{math} Y_{T} < 1/2 \end{math}, \begin{math} \mathcal{Y}_{G} <
\tfrac{1}{2} hL^{ - B_{G} } \end{math}, \begin{math} \mathopen{}\mathclose{ \left\lvert \log
\mathopen{}\mathclose{ \left\lparen \delta R^{ 3/4
} \right\rparen } \right\rvert } <
\eta/2 \end{math} and \begin{math} E_{w} < e_{0}/2 \end{math}.

\noindent\textup{(ii)} For every \begin{math} T > \tau_{0} \end{math} the same initial patch gives
a solution satisfying all these bounds on \begin{math} \mathopen{}\mathclose{ \left\lbrack \tau_{0}, T
\right\rbrack } \end{math}, with a rear
trajectory satisfying \eqref{mat:rear-inverse} and \begin{math} A_{R} \mathopen{}\mathclose{ \left\lparen T
\right\rparen } = - 1 \end{math}.
\end{proposition}

To see why (i) closes the estimates, insert \eqref{selection:front}
in \eqref{selection:head}.
The coefficient of \begin{math}Y_{T}\end{math} is then
\begin{math} \mathopen{}\mathclose{ \left\lparen 1 + C \right\rparen } \theta_{0} \end{math}.
In particular
we need smallness in
only one direction.
It comes from the gain at the front, since
\begin{math} D \mathopen{}\mathclose{ \left\lparen L \right\rparen } L^{ -1/2 } = L^{ 8\pi b - 1/2 }
\mathopen{}\mathclose{ \left\lparen 1 + \log L
\right\rparen }^{m}\to0 \end{math} for our choice \begin{math} 8\pi b < 1/4 \end{math}.

For (ii) we solve backwards for \begin{math}A_{R}\end{math}.
The initial lower edge is flat
above all possible \begin{math} A_{R} \mathopen{}\mathclose{ \left\lparen \tau_{0} \right\rparen }
\end{math}.
Only this trajectory has to be
obtained by passage to the limit as \begin{math} T \to \infty \end{math}.

Finally, \eqref{wake:fit} and the estimates in Lemma~\ref{lem:rates}
give \begin{math} v \to c_{*} \end{math} and \begin{math} \mathopen{}\mathclose{ \left\lparen \log
\mathopen{}\mathclose{ \left\lparen \delta R^{ 3/4 }
\right\rparen } \right\rparen }^{\prime} = \tfrac{3}{4} hv - \lambda \in L^{1} \mathopen{}\mathclose{
\left\lparen d \tau
\right\rparen } \end{math}.
Thus \begin{math} \delta R^{ 3/4 } \to \kappa > 0 \end{math}.
In physical time
\begin{math} \frac{d}{dt}R^{ 3/4 } = \tfrac{3}{4} v \delta R^{ 3/4 } \to \tfrac{3}{4} c_{*}\kappa \end{math},
which gives \eqref{intro:radius} and \eqref{intro:width}.
The body
converges in area to the planar lobe.
Since \begin{math} \mathopen{}\mathclose{ \left\lvert \omega
\right\rvert } = r \end{math}
on the rings
and the wake stays behind the section, the vorticity maximum is
\begin{math} R + O \mathopen{}\mathclose{ \left\lparen \delta \right\rparen } \end{math}.

\setlength{\parskip}{0pt}
\setlength{\abovedisplayskip}{3.4pt plus 2pt minus 1pt}
\setlength{\belowdisplayskip}{3.4pt plus 2pt minus 1pt}
\setlength{\jot}{2.6pt}

\section{The linearized dipole and the reference patch}\label{sec:reference}

To estimate the moving boundary we need a reference arc for each small
\begin{math}h\end{math} and a decay estimate for displacements along it.
We first prove
weighted decay on the planar arc (Theorem~\ref{spectral:radiation}) and
treat a change in the transport speed (Proposition~\ref{spectral:lyapunov}).
We then construct \begin{math}F_{h}\end{math} and compute its outgoing flux
(Proposition~\ref{refpatch:reference}).
Both arguments involve integrals
over curves which may meet.

\subsection{Estimates for boundary integrals}\label{prelim:section}

In a variation of the velocity the point of evaluation moves with the boundary.
We need bounds for the Cauchy integral which are uniform as two curves approach.

\begin{lemma}\label{prelim:cauchy}
In coordinates obtained by a common rotation, let \begin{math} \gamma_{k}
\mathopen{}\mathclose{ \left\lparen y \right\rparen } = g_{k}
\mathopen{}\mathclose{ \left\lparen y \right\rparen } + iy \end{math}, \begin{math} k = i, f \end{math}, be two
\begin{math} C^{ 1, \alpha } \end{math} graphs on a unit chart, with bounded Lipschitz slopes and
\begin{math} 0 < \alpha < 1/2 \end{math}.
For \begin{math}a\end{math} supported in an interval
\begin{math}I\end{math} we set
\begin{equation*}
  C_{ if } a \mathopen{}\mathclose{ \left\lparen y \right\rparen } = \int_{I} \frac{a
    \mathopen{}\mathclose{ \left\lparen s \right\rparen } }{\gamma_{i}
    \mathopen{}\mathclose{ \left\lparen y \right\rparen } -
  \gamma_{f} \mathopen{}\mathclose{ \left\lparen s \right\rparen } }\,ds.
\end{equation*}
All estimates are local on \begin{math}I^{\prime}\end{math} compactly contained in
\begin{math}I\end{math}, with cutoffs supported in \begin{math}I\end{math}.
For a graph paired with itself we take principal values.
For the
exterior trace and the derivative formulas on two graphs we require
\begin{math} g_{i} \geq g_{f} \end{math} throughout the enlarged chart, or the reverse inequality.
We approach every point of contact from the indicated side, also on
an interval of coincidence.
In the image term we reflect the source.
\begin{enumerate}
\item[\textup{(i)}] \emph{Weighted bounds and derivative transfer.}
For \begin{math} 1 < p < \infty \end{math} and \begin{math} w \in A_{p} \end{math} (Muckenhoupt),
\begin{math} C_{ if } \end{math} is bounded on \begin{math} L^{p} \mathopen{}\mathclose{ \left\lparen w
\right\rparen } \end{math}
uniformly in the distance between the graphs.
This holds for the direct and exterior operators
and, in height coordinates, for reflection across \begin{math} Y = 0 \end{math} with
\begin{math}w\end{math} extended evenly from \begin{math} \mathopen{}\mathclose{ \left\lparen 0, \infty
\right\rparen } \end{math}.
For \begin{math} Ta = \mathopen{}\mathclose{ \left\lparen a/\gamma_{f}^{\prime} \right\rparen }^{\prime}
\end{math} we have
\begin{equation*}
  \mathopen{}\mathclose{ \left\lparen C_{ if } a \right\rparen }^{\prime} = \gamma_{i}^{\prime} C_{ if }
    \mathopen{}\mathclose{ \left\lparen Ta \right\rparen }.
\end{equation*}
For smooth graphs the estimates obtained by differentiation up to order
\begin{math} k \leq 3 \end{math} are linear in \begin{math} \mathopen{}\mathclose{ \left\lVert a \right\rVert }_{ H^{k}
\mathopen{}\mathclose{ \left\lparen I \right\rparen } } \end{math} and \begin{math}
\mathopen{}\mathclose{ \left\lVert \gamma_{i} \right\rVert }_{ H^{ k + 1 }
\mathopen{}\mathclose{ \left\lparen I \right\rparen } } + \mathopen{}\mathclose{ \left\lVert \gamma_{f}
\right\rVert }_{ H^{ k + 1 } \mathopen{}\mathclose{ \left\lparen I
\right\rparen } } \end{math},
with coefficients depending only on lower norms.
In particular, for the localized density
\begin{math} a = 1 \end{math},
\begin{equation*}
  \mathopen{}\mathclose{ \left\lVert \partial_{y}^{k} C_{ if } 1 \right\rVert }_{ L^{2}
    \mathopen{}\mathclose{ \left\lparen I^{\prime} \right\rparen } }
  \leq C_{k} \mathopen{}\mathclose{ \left\lparen 1 + \mathopen{}\mathclose{ \left\lVert \gamma_{i}
    \right\rVert }_{ H^{ k + 1 } \mathopen{}\mathclose{ \left\lparen I \right\rparen } } +
  \mathopen{}\mathclose{ \left\lVert \gamma_{f} \right\rVert }_{ H^{ k + 1 }
    \mathopen{}\mathclose{ \left\lparen I \right\rparen } } \right\rparen },
    \qquad 1 \leq k \leq 3,
\end{equation*}
where \begin{math}C_{k}\end{math} depends on the Lipschitz bounds and chart margins, and at most
polynomially on the lower \begin{math}H^{k}\end{math} norms.
On a single graph
\begin{math} C_{ ff } \end{math} and its two traces are bounded from
\begin{math} C^{\alpha} \mathopen{}\mathclose{ \left\lparen I \right\rparen } \end{math} to
\begin{math} C^{\alpha} \mathopen{}\mathclose{ \left\lparen I^{\prime} \right\rparen } \end{math}.
\item[\textup{(ii)}] \emph{Logarithmic supremum bound.} Suppose
\begin{math} a \mathopen{}\mathclose{ \left\lparen s \right\rparen } \,ds =
\mathopen{}\mathclose{ \left\lparen q_{0} + u \mathopen{}\mathclose{ \left\lparen s \right\rparen }
\right\rparen } \,d \gamma_{f}
\mathopen{}\mathclose{ \left\lparen s \right\rparen } \end{math} on the chart (with the localization understood). Here
\begin{math}q_{0}\end{math} is a constant with
\begin{math} \mathopen{}\mathclose{ \left\lvert q_{0} \right\rvert } \leq C \end{math},
\begin{math} \mathopen{}\mathclose{ \left\lVert u \right\rVert }_{\infty} \leq m \leq C \end{math}, and
\begin{math} \mathopen{}\mathclose{ \left\lbrack u \right\rbrack }_{ C^{\alpha} } \leq M_{1} \end{math}. Then
\begin{equation*}
  \mathopen{}\mathclose{ \left\lVert C_{ if } a \right\rVert }_{ L^{\infty}
    \mathopen{}\mathclose{ \left\lparen I^{\prime} \right\rparen } } \leq C_{\alpha}
  \mathopen{}\mathclose{ \left\lbrace 1 + m \log \mathopen{}\mathclose{ \left\lparen e + M_{1} \right\rparen }
    \right\rbrace }.
\end{equation*}
\item[\textup{(iii)}] \emph{Cutoff commutator.} For a smooth cutoff \begin{math}\chi\end{math} at
scale \begin{math}\rho\end{math} satisfying \begin{math} \mathopen{}\mathclose{ \left\lvert \chi^{
\mathopen{}\mathclose{ \left\lparen j \right\rparen } }
\right\rvert } \leq C_{j} \rho^{ - j } \end{math} (\begin{math} j = 1, 2 \end{math}), integrating by
parts in the source gives
\begin{equation*}
  \mathopen{}\mathclose{ \left\lVert \mathopen{}\mathclose{ \left\lbrack \chi, C_{ if } \right\rbrack } a^{
    \prime \prime } \right\rVert }_{2} \leq C \rho^{-1}
  \mathopen{}\mathclose{ \left\lVert a^{\prime} \right\rVert }_{2}
\end{equation*}
on the localized chart, with \begin{math}C\end{math} depending only on the scaled
\begin{math} C^{ 1, \alpha } \end{math} controls of the graphs and uniform down to coincidence.
\end{enumerate}
\end{lemma}
\begin{proof}
Fix \begin{math}y\end{math} and let \begin{math} D = \gamma_{i} \mathopen{}\mathclose{ \left\lparen y \right\rparen } -
\gamma_{f} \mathopen{}\mathclose{ \left\lparen s \right\rparen } \end{math},
\begin{math} e_{y} = \mathopen{}\mathclose{ \left\lvert g_{i} \mathopen{}\mathclose{ \left\lparen y
\right\rparen } - g_{f} \mathopen{}\mathclose{ \left\lparen y
\right\rparen } \right\rvert } \end{math}.
Since the imaginary part of \begin{math}D\end{math} is \begin{math} y - s \end{math}, we have
\begin{equation*}
  \mathopen{}\mathclose{ \left\lvert y - s \right\rvert } \leq \mathopen{}\mathclose{ \left\lvert D
    \right\rvert }, \qquad
  e_{y} \leq \mathopen{}\mathclose{ \left\lvert D \right\rvert } +
  \mathopen{}\mathclose{ \left\lVert g_{f}^{\prime} \right\rVert }_{\infty} \mathopen{}\mathclose{ \left\lvert
    y - s \right\rvert }.
\end{equation*}
Thus \begin{math} \mathopen{}\mathclose{ \left\lvert D \right\rvert } \sim e_{y} +
\mathopen{}\mathclose{ \left\lvert y - s \right\rvert } \end{math}
with constants independent of the distance between the graphs.

Suppose first that \begin{math} e_{y} > 0 \end{math}.
We compare \begin{math} C_{ if }a
\mathopen{}\mathclose{ \left\lparen y
\right\rparen } \end{math} with the integral
on the source graph truncated at \begin{math} \mathopen{}\mathclose{ \left\lvert y - s \right\rvert } =
e_{y} \end{math}.
In the interval left out of the latter integral we get at most
\begin{equation*}
  \frac{C}{e_{y}}\int_{\mathopen{}\mathclose{ \left\lvert y - s \right\rvert } < e_{y}}
  \mathopen{}\mathclose{ \left\lvert a \mathopen{}\mathclose{ \left\lparen s \right\rparen } \right\rvert } \,ds.
\end{equation*}
In the rest of the integral we use
\begin{equation*}
  \frac{1}{D} - \frac{1}{\gamma_{f} \mathopen{}\mathclose{ \left\lparen y \right\rparen } - \gamma_{f}
    \mathopen{}\mathclose{ \left\lparen s \right\rparen } }
  = \frac{g_{f} \mathopen{}\mathclose{ \left\lparen y \right\rparen } - g_{i}
    \mathopen{}\mathclose{ \left\lparen y \right\rparen } }{D \mathopen{}\mathclose{ \left\lparen
    \gamma_{f} \mathopen{}\mathclose{ \left\lparen y \right\rparen } - \gamma_{f}
      \mathopen{}\mathclose{ \left\lparen s \right\rparen } \right\rparen } }.
\end{equation*}
For \begin{math} 2^{j}e_{y} \leq \mathopen{}\mathclose{ \left\lvert s - y \right\rvert } < 2^{ j + 1 }e_{y} \end{math},
\begin{math} j \geq 0 \end{math}, the resulting error is at most
\begin{equation*}
  C 2^{ -j } \frac{1}{2^{ j + 1 }e_{y}}
  \int_{\mathopen{}\mathclose{ \left\lvert y - s \right\rvert } < 2^{ j + 1 }e_{y}}
  \mathopen{}\mathclose{ \left\lvert a \mathopen{}\mathclose{ \left\lparen s \right\rparen } \right\rvert } \,ds.
\end{equation*}
The sum is bounded by a constant times the Hardy--Littlewood maximal
function of \begin{math}a\end{math} at \begin{math}y\end{math}.
If \begin{math} e_{y} = 0 \end{math},
the exterior trace differs from
the principal value by a multiple of \begin{math} a \mathopen{}\mathclose{ \left\lparen y \right\rparen }
/\gamma_{f}^{\prime}
\mathopen{}\mathclose{ \left\lparen y \right\rparen } \end{math}.
The weighted bound now follows from~\cite{CMM} and the estimates for
maximal truncations in~\cite{CF,Hyt,Stein}.
For the reflected source
the denominator has modulus at least \begin{math} y + s \end{math}.
We can thus use the Hilbert
transform of \begin{math} \mathopen{}\mathclose{ \left\lvert a \right\rvert } \end{math} reflected onto the
negative axis.

For two ordered graphs displace the target by a constant distance
towards the chosen side.
For the principal value on a single graph
take the mean of the two limits.
In both cases we use
\begin{equation*}
  \partial_{y} \frac{1}{D}
  = - \frac{\gamma_{i}^{\prime} \mathopen{}\mathclose{ \left\lparen y \right\rparen } }{\gamma_{f}^{\prime}
    \mathopen{}\mathclose{ \left\lparen s \right\rparen } }
  \partial_{s} \frac{1}{D}
\end{equation*}
and integrate by parts in \begin{math}s\end{math}.
At a join the endpoint terms have
opposite signs and the same trace of \begin{math}a/\gamma_{f}^{\prime}\end{math}.
Taking the limit
in distributions gives the formula, by the uniform bound just proved.
One must keep the same side on the whole chart, since changing sides
at a crossing would differentiate the jump as well.
Iteration and one-dimensional Gagliardo--Nirenberg interpolation
gives (i).
For example the term \begin{math} \mathopen{}\mathclose{ \left\lparen g_{f}^{ \prime\prime }
\right\rparen }^{3} \end{math} at
order three has \begin{math}L^{2}\end{math} norm bounded by \begin{math} C \mathopen{}\mathclose{ \left\lVert
g_{f}^{\prime} \right\rVert }_{\infty}^{2} \mathopen{}\mathclose{ \left\lparen
\mathopen{}\mathclose{ \left\lVert g_{f}^{ \mathopen{}\mathclose{ \left\lparen 4
\right\rparen } } \right\rVert }_{2}
  + \mathopen{}\mathclose{ \left\lVert g_{f}^{\prime} \right\rVert }_{\infty} \right\rparen } \end{math}.
For the
\begin{math}C^{\alpha}\end{math} estimate subtract the value of
\begin{math}a/\gamma_{f}^{\prime}\end{math} at the target and integrate the constant part using
the logarithmic primitive.

To prove (ii) write \begin{math} u \mathopen{}\mathclose{ \left\lparen s \right\rparen } = u
\mathopen{}\mathclose{ \left\lparen y \right\rparen } + u
\mathopen{}\mathclose{ \left\lparen s \right\rparen } - u \mathopen{}\mathclose{ \left\lparen y \right\rparen }
\end{math}.
The integral of
\begin{math} \mathopen{}\mathclose{ \left\lparen q_{0} + u \mathopen{}\mathclose{ \left\lparen y
\right\rparen } \right\rparen } \,d\gamma_{f}/D
\end{math} is bounded, as is seen by evaluating the
logarithm at the two endpoints.
If \begin{math} m = 0 \end{math} or \begin{math} M_{1} = 0 \end{math} we are done.
Otherwise, put \begin{math} r_{0} = \min \mathopen{}\mathclose{ \left\lbrace1,
\mathopen{}\mathclose{ \left\lparen 2m/M_{1} \right\rparen }^{ 1/\alpha
} \right\rbrace } \end{math}.
The remaining integral is bounded in absolute value by
\begin{equation*}
  C \mathopen{}\mathclose{ \left\lparen M_{1}\int_{0}^{r_{0}} r^{ \alpha - 1 }\,dr
  + 2m\int_{r_{0}}^{1} \frac{dr}{r} \right\rparen }
  \leq C_{\alpha}m \mathopen{}\mathclose{ \left\lparen1 + \log \mathopen{}\mathclose{ \left\lparen e +
    M_{1}/m \right\rparen } \right\rparen }.
\end{equation*}
This gives (ii) since \begin{math}m\end{math} and \begin{math} m \mathopen{}\mathclose{ \left\lvert \log m
\right\rvert }
\end{math} are bounded.

For (iii) we take \begin{math} \rho = 1 \end{math}.
To see the cancellation in the derivative
of the kernel, write
\begin{align*}
  D^{2}\partial_{s} \frac{\chi \mathopen{}\mathclose{ \left\lparen y \right\rparen } - \chi
    \mathopen{}\mathclose{ \left\lparen s \right\rparen } }{D}
  & = \mathopen{}\mathclose{ \left\lparen \chi \mathopen{}\mathclose{ \left\lparen y \right\rparen } - \chi
    \mathopen{}\mathclose{ \left\lparen s \right\rparen } -
    \chi^{\prime} \mathopen{}\mathclose{ \left\lparen s \right\rparen } \mathopen{}\mathclose{ \left\lparen y
      - s \right\rparen } \right\rparen }
    \gamma_{f}^{\prime} \mathopen{}\mathclose{ \left\lparen s \right\rparen } \\
  &\quad - \chi^{\prime} \mathopen{}\mathclose{ \left\lparen s \right\rparen }
    \mathopen{}\mathclose{ \left\lparen \gamma_{f} \mathopen{}\mathclose{ \left\lparen y
    \right\rparen } - \gamma_{f} \mathopen{}\mathclose{ \left\lparen s \right\rparen } - \gamma_{f}^{\prime}
      \mathopen{}\mathclose{ \left\lparen s
    \right\rparen } \mathopen{}\mathclose{ \left\lparen y - s \right\rparen } \right\rparen } \\
  &\quad - \chi^{\prime} \mathopen{}\mathclose{ \left\lparen s \right\rparen }
    \mathopen{}\mathclose{ \left\lparen g_{i} \mathopen{}\mathclose{ \left\lparen y \right\rparen }
    - g_{f} \mathopen{}\mathclose{ \left\lparen y \right\rparen } \right\rparen }.
\end{align*}
By Taylor's formula and the lower bound on \begin{math} \mathopen{}\mathclose{ \left\lvert D \right\rvert }
\end{math} we obtain
\begin{equation*}
  \mathopen{}\mathclose{ \left\lvert \partial_{s} \frac{\chi \mathopen{}\mathclose{ \left\lparen y
    \right\rparen } - \chi \mathopen{}\mathclose{ \left\lparen s
    \right\rparen } }{D} \right\rvert }
  \leq C \mathopen{}\mathclose{ \left\lparen 1 + \mathopen{}\mathclose{ \left\lbrack g_{f}^{\prime}
    \right\rbrack }_{ C^{\alpha} } \mathopen{}\mathclose{ \left\lvert y -
  s \right\rvert }^{ \alpha - 1 }
  + \frac{e_{y}}{\mathopen{}\mathclose{ \left\lparen y - s \right\rparen }^{2} + e_{y}^{2}} \right\rparen }.
\end{equation*}
The first two kernels are integrable and the maximal function controls the last one.
For the image
the bound is \begin{math} C/\mathopen{}\mathclose{ \left\lparen y + s \right\rparen } \end{math} as above.
The jump commutes with
\begin{math}\chi\end{math}.
Integrating by parts once in \begin{math}s\end{math} and restoring
the scale gives~(iii).
\end{proof}

At contact the highest derivative of the density may converge only weakly.
We shall therefore need
strong convergence of the adjoints.
\begin{lemma}\label{prelim:exterior-limit}
In a common compact chart let \begin{math} g_{F} \geq g_{f} \end{math} and
\begin{math} \gamma_{ F, \eta } = g_{F} + \eta + iy \end{math}. As
\begin{math} \eta \downarrow0 \end{math} the localized Cauchy operators from
\begin{math}f\end{math} to \begin{math} \gamma_{ F, \eta } \end{math} and their adjoints
converge strongly in \begin{math}L^{2}\end{math} to the exterior operator and its adjoint. This
holds also with smooth multipliers on either graph, and after tangential transfer when the highest
derivative is paired with a fixed test.
The charts may vary on a fixed finite time interval with
uniform margins and \begin{math} C^{ 1, \alpha } \end{math} bounds.
\end{lemma}
\begin{proof}
Write \begin{math} b = g_{F} - g_{f} \end{math} and take first a smooth density.
In the integral at
\begin{math}y\end{math}
we subtract the value of the density at \begin{math}y\end{math}.
This leaves a bounded integrand
since the imaginary part of the denominator is \begin{math} y - s \end{math}.
In the term with
constant density we replace \begin{math}\gamma_{f}\end{math} by its tangent.
In fact,
\begin{align*}
  \gamma_{ F, \eta } \mathopen{}\mathclose{ \left\lparen y \right\rparen } - \gamma_{f}
    \mathopen{}\mathclose{ \left\lparen s \right\rparen }
  & = b \mathopen{}\mathclose{ \left\lparen y \right\rparen } + \eta + \gamma_{f}
    \mathopen{}\mathclose{ \left\lparen y \right\rparen } - \gamma_{f}
    \mathopen{}\mathclose{ \left\lparen s \right\rparen } \\
  & = b \mathopen{}\mathclose{ \left\lparen y \right\rparen } + \eta + \gamma_{f}^{\prime}
    \mathopen{}\mathclose{ \left\lparen y \right\rparen }
    \mathopen{}\mathclose{ \left\lparen y - s \right\rparen }
  + O \mathopen{}\mathclose{ \left\lparen \mathopen{}\mathclose{ \left\lvert y - s \right\rvert }^{ 1 + \alpha
    } \right\rparen }.
\end{align*}
For either denominator, its modulus controls \begin{math} \mathopen{}\mathclose{ \left\lvert y - s
\right\rvert } \end{math}
and hence also \begin{math} b \mathopen{}\mathclose{ \left\lparen y \right\rparen } + \eta \end{math}, by the
bound on the slope.
The reciprocal
therefore changes by at most
\begin{equation*}
  \frac{C \mathopen{}\mathclose{ \left\lvert y - s \right\rvert }^{ 1 + \alpha }}
  {\mathopen{}\mathclose{ \left\lparen b \mathopen{}\mathclose{ \left\lparen y \right\rparen } + \eta +
    \mathopen{}\mathclose{ \left\lvert y - s \right\rvert } \right\rparen }^{2}}
  \leq C \mathopen{}\mathclose{ \left\lvert y - s \right\rvert }^{ \alpha - 1 }.
\end{equation*}
It remains to integrate along the tangent.
On the chart interval
\begin{math} \mathopen{}\mathclose{ \left\lbrack s_{-}, s_{+} \right\rbrack } \end{math} we get
\begin{equation*}
  \int_{s_{-}}^{s_{+}}
  \frac{ds}{b \mathopen{}\mathclose{ \left\lparen y \right\rparen } + \eta + \gamma_{f}^{\prime}
    \mathopen{}\mathclose{ \left\lparen y \right\rparen }
    \mathopen{}\mathclose{ \left\lparen y - s \right\rparen } }
  = - \frac{1}{\gamma_{f}^{\prime} \mathopen{}\mathclose{ \left\lparen y \right\rparen } }
  \mathopen{}\mathclose{ \left\lbrack \log \mathopen{}\mathclose{ \left\lparen b
    \mathopen{}\mathclose{ \left\lparen y \right\rparen } + \eta + \gamma_{f}^{\prime}
    \mathopen{}\mathclose{ \left\lparen y \right\rparen } \mathopen{}\mathclose{ \left\lparen y - s
      \right\rparen } \right\rparen } \right\rbrack }_{s_{-}}^{s_{+}}.
\end{equation*}
We take the logarithm continuously along the segment.
For \begin{math}y\end{math} in a compact
subinterval the two endpoints stay away from zero.
The expression is bounded
and, where \begin{math} b \mathopen{}\mathclose{ \left\lparen y \right\rparen } = 0 \end{math}, letting
\begin{math}\eta\downarrow0\end{math} gives the exterior value.

For the adjoint we fix \begin{math}s\end{math} and expand the target graph at \begin{math}s\end{math}.
Before complex conjugation the linear denominator is now
\begin{equation*}
  b \mathopen{}\mathclose{ \left\lparen s \right\rparen } + \eta + \gamma_{F}^{\prime}
    \mathopen{}\mathclose{ \left\lparen s \right\rparen }
    \mathopen{}\mathclose{ \left\lparen y - s \right\rparen }.
\end{equation*}
At an interior zero of \begin{math}b\end{math} we have \begin{math} b^{\prime} \mathopen{}\mathclose{ \left\lparen s
\right\rparen } = 0 \end{math} since \begin{math} b \geq 0 \end{math},
so the two tangent lines agree there.
The preceding estimates apply
also to this integral.
Smooth factors can be included in the density.
For the reflected term the integral of \begin{math} C/\mathopen{}\mathclose{ \left\lparen y + s
\right\rparen } \end{math} has at
most a logarithmic
singularity at the endpoint and is thus square integrable.

By dominated convergence we get strong convergence for smooth densities,
also on a finite time interval with the stated uniform bounds.
Lemma~\ref{prelim:cauchy} allows us to pass by density to all of \begin{math}L^{2}\end{math}.
Taking limits in the duality identity shows that the two limits are adjoints.
In particular, if \begin{math} a_{\eta}\rightharpoonup a \end{math} after transferring derivatives,
then for a fixed test \begin{math}\xi\end{math} we have
\begin{align*}
  \mathopen{}\mathclose{ \left\langle C_{ F, \eta }a_{\eta}, \xi \right\rangle }
  - \mathopen{}\mathclose{ \left\langle a, C_{ F, 0 }^{*} \xi \right\rangle }
  & = \mathopen{}\mathclose{ \left\langle a_{\eta}, \mathopen{}\mathclose{ \left\lparen C_{ F, \eta }^{*} -
    C_{ F, 0 }^{*} \right\rparen } \xi \right\rangle }
  + \mathopen{}\mathclose{ \left\langle a_{\eta} - a, C_{ F, 0 }^{*} \xi \right\rangle }.
\end{align*}
The first term tends to zero by strong convergence of the adjoints and
boundedness of \begin{math}a_{\eta}\end{math}, the second by weak convergence.
Here \begin{math}0\end{math} denotes
the exterior trace.
\end{proof}

At the joins between arcs we use Schur's test~\cite[Theorem~5.2]{HalmosSunder} and, for variables
\begin{math} u, v > 0 \end{math} measuring distance from a common endpoint, its consequence
Hilbert's integral inequality
\begin{equation*}
  \mathopen{}\mathclose{ \left\lVert \int_{0}^{\infty} \frac{a \mathopen{}\mathclose{ \left\lparen v
    \right\rparen } }{u + v}\,dv \right\rVert }_{
    L^{2} \mathopen{}\mathclose{ \left\lparen 0,
  \infty;\,du \right\rparen } }
  \leq \pi \mathopen{}\mathclose{ \left\lVert a \right\rVert }_{ L^{2} \mathopen{}\mathclose{ \left\lparen 0,
    \infty \right\rparen } },
\end{equation*}
extending the density by zero on finite arcs.

Near a contact point we use reflection to estimate the interaction between arcs at different
heights.

\begin{lemma}\label{prelim:shells}
Let \begin{math} G \mathopen{}\mathclose{ \left\lparen P, Q \right\rparen } =
\mathopen{}\mathclose{ \left\lparen 4 \pi \right\rparen }^{-1} \log
\frac{\mathopen{}\mathclose{ \left\lparen X - Z
\right\rparen }^{2} + \mathopen{}\mathclose{ \left\lparen Y + S
\right\rparen }^{2}}{\mathopen{}\mathclose{ \left\lparen X - Z \right\rparen }^{2} +
\mathopen{}\mathclose{ \left\lparen Y - S \right\rparen }^{2}} \end{math}
be the half-plane Green function for \begin{math} P = \mathopen{}\mathclose{ \left\lparen X, Y
\right\rparen } \end{math} and
\begin{math} Q = \mathopen{}\mathclose{ \left\lparen Z, S \right\rparen } \end{math} in a contact chart
\begin{math} \mathopen{}\mathclose{ \left\lvert X \right\rvert } \leq mY \end{math},
\begin{math} \mathopen{}\mathclose{ \left\lvert Z \right\rvert } \leq mS \end{math}. \begin{enumerate}
\renewcommand{\labelenumi}{\textup{(\roman{enumi})}} \item On
separated heights (\begin{math} S < Y/2 \end{math} or \begin{math} S > 2Y \end{math}),
\begin{equation*}
  0 \leq G \mathopen{}\mathclose{ \left\lparen P, Q \right\rparen } \leq C_{m} \min
    \mathopen{}\mathclose{ \left\lbrace S/Y, \,Y/S \right\rbrace },
\end{equation*}
and every scaled derivative \begin{math} \mathopen{}\mathclose{ \left\lparen Y \partial_{P}
\right\rparen }^{j} \mathopen{}\mathclose{ \left\lparen S \partial_{Q}
\right\rparen }^{k} G \end{math} satisfies the same bound.
On comparable heights
\begin{math} Y/2 \leq S \leq 2Y \end{math}, we have \begin{math} G \mathopen{}\mathclose{ \left\lparen P, Q
\right\rparen } \leq C_{m}
\mathopen{}\mathclose{ \left\lparen 1 + \log^{+} \mathopen{}\mathclose{ \left\lparen Y/
\mathopen{}\mathclose{ \left\lvert Y - S \right\rvert } \right\rparen }
\right\rparen } \end{math}. \item
Let \begin{math} K \mathopen{}\mathclose{ \left\lparen P, Q \right\rparen } = \nabla_{P}^{\perp} G
\mathopen{}\mathclose{ \left\lparen P, Q
\right\rparen } \end{math} and
let \begin{math}\chi\end{math} be a smooth cutoff with \begin{math} \chi = 0 \end{math} on
\begin{math} \mathopen{}\mathclose{ \left\lbrack 0, 2 \right\rbrack } \end{math} and \begin{math} \chi = 1
\end{math} on
\begin{math} \mathopen{}\mathclose{ \left\lbrack 4, \infty \right\rparen } \end{math}.
Then the kernel
obtained by subtracting the
constant and
linear terms in \begin{math}P\end{math},
\begin{equation*}
  \mathcal{K} \mathopen{}\mathclose{ \left\lparen P, Y;Z, S \right\rparen } = K
    \mathopen{}\mathclose{ \left\lparen P, Q \right\rparen } - K
    \mathopen{}\mathclose{ \left\lparen 0, Q \right\rparen } - \chi
  \mathopen{}\mathclose{ \left\lparen S/Y \right\rparen } D_{P} K \mathopen{}\mathclose{ \left\lparen 0, Q
    \right\rparen } P,
\end{equation*}
satisfies, on \begin{math} S < Y/4 \end{math} or \begin{math} S > 4Y \end{math} and for any fixed
number of scaled source and target derivatives,
\begin{equation}
  \label{upper:kernel}
  \mathopen{}\mathclose{ \left\lvert \frac{S^{2}}{Y} \mathcal{K} \mathopen{}\mathclose{ \left\lparen P, Y;Z,
    S \right\rparen } \right\rvert }
  \leq C_{m} \min \mathopen{}\mathclose{ \left\lbrace Y/S, \,S/Y \right\rbrace }.
\end{equation}
\end{enumerate}
\end{lemma}

\begin{proof}
For comparable heights we leave the logarithm in (i) as it stands.
In the other case we apply \begin{math}
\log \mathopen{}\mathclose{ \left\lparen 1 + u \right\rparen } \leq u \end{math} to \begin{math} u = 4YS/
\mathopen{}\mathclose{ \left\lbrack
\mathopen{}\mathclose{ \left\lparen X   - Z \right\rparen }^{2} + \mathopen{}\mathclose{ \left\lparen Y - S
\right\rparen }^{2} \right\rbrack }
\end{math}.
In (ii) the point of the subtraction is seen when \begin{math} S > 4Y \end{math}. Taylor's
formula then gives \begin{math} \mathopen{}\mathclose{ \left\lvert \mathcal{K} \right\rvert } \leq C_{m} Y^{2}/S^{3}
\end{math}.
When \begin{math} S < Y/4 \end{math} we estimate the two terms separately by reflection,
obtaining \begin{math} \mathopen{}\mathclose{ \left\lvert K \mathopen{}\mathclose{ \left\lparen P, Q
\right\rparen } \right\rvert } \leq C_{m} S/Y^{2}
\end{math} and \begin{math} \mathopen{}\mathclose{ \left\lvert K \mathopen{}\mathclose{ \left\lparen 0, Q
\right\rparen } \right\rvert } \leq C_{m}/S
\end{math}.
For scaled derivatives the same proof applies after rescaling \begin{math} K
\mathopen{}\mathclose{ \left\lparen P,
Q \right\rparen } \end{math} at the larger height and \begin{math} K \mathopen{}\mathclose{ \left\lparen 0, Q
\right\rparen }
\end{math} at height \begin{math}S\end{math}.
\end{proof}

We next estimate the normal velocity due to the missing strip
\begin{math} 0 < Y < b \mathopen{}\mathclose{ \left\lparen s \right\rparen } \end{math} along the symmetry
line.
We use the same
calculation on the lower boundary in Section~\ref{sec:material} and at the two rear exits in
Appendix~\ref{rev:rear}.

\begin{lemma}\label{prelim:thingap}
Let \begin{math} 0 < Y < b \mathopen{}\mathclose{ \left\lparen s \right\rparen } \end{math} be a planar
subgraph on an interval
\begin{math}I\end{math} with height \begin{math} b \leq B \end{math}, and let
\begin{math} N_{b} = v_{b} - b_{x} u_{b} \end{math} denote its self-induced normal velocity on
\begin{math} Y = b \mathopen{}\mathclose{ \left\lparen x \right\rparen } \end{math} (integrated over the full
subgraph, with vanishing
height at any finite exterior endpoint; on an interior chart of a joined graph, adjacent segments
are summed before integrating by parts).
Setting \begin{math} z = x - s \end{math} and
\begin{math} \Phi_{z} \mathopen{}\mathclose{ \left\lparen H \right\rparen } = \log
\mathopen{}\mathclose{ \left\lparen 1 + H^{2}/z^{2} \right\rparen }
\end{math}, we have
\begin{equation}
  \label{mat:normal-kernel}
  \begin{split}
  4 \pi N_{b} \mathopen{}\mathclose{ \left\lparen x \right\rparen } = {}&\int\bigl \lbrack
    \mathopen{}\mathclose{ \left\lparen b_{s} \mathopen{}\mathclose{ \left\lparen s
    \right\rparen } - b_{x}
  \mathopen{}\mathclose{ \left\lparen x \right\rparen } \right\rparen } \Phi_{z}
    \mathopen{}\mathclose{ \left\lparen b \mathopen{}\mathclose{ \left\lparen x \right\rparen } - b
    \mathopen{}\mathclose{ \left\lparen s \right\rparen } \right\rparen } \\
  &\hspace{7mm} - \mathopen{}\mathclose{ \left\lparen b_{s} \mathopen{}\mathclose{ \left\lparen s
    \right\rparen } + b_{x} \mathopen{}\mathclose{ \left\lparen x \right\rparen }
    \right\rparen } \Phi_{z} \mathopen{}\mathclose{ \left\lparen b
  \mathopen{}\mathclose{ \left\lparen x \right\rparen } + b \mathopen{}\mathclose{ \left\lparen s
    \right\rparen } \right\rparen }
  + 2b_{x} \mathopen{}\mathclose{ \left\lparen x \right\rparen } \Phi_{z} \mathopen{}\mathclose{ \left\lparen
    b \mathopen{}\mathclose{ \left\lparen x \right\rparen }
    \right\rparen } \bigr \rbrack \,ds.
  \end{split}
\end{equation}
Its linearization on \begin{math} b^{ \mathopen{}\mathclose{ \left\lparen j \right\rparen } } \end{math}
(\begin{math} 1 \leq j
\leq 4 \end{math})
contains the transport term \begin{math} - u_{b} b^{ \mathopen{}\mathclose{ \left\lparen j + 1
\right\rparen } } \end{math}. After
dividing by \begin{math} b \mathopen{}\mathclose{ \left\lparen x \right\rparen } \end{math}, the principal
integral operator acting on
\begin{math} b^{ \mathopen{}\mathclose{ \left\lparen j \right\rparen } }/b \end{math} is
\begin{equation*}
  T_{b} p \mathopen{}\mathclose{ \left\lparen x \right\rparen } = \frac{1}{2 \pi} \operatorname{pv}\!\int
  \mathopen{}\mathclose{ \left\lparen \frac{1}{z} - \frac{z}{z^{2} + 4b \mathopen{}\mathclose{ \left\lparen x
    \right\rparen }^{2}} \right\rparen } p
    \mathopen{}\mathclose{ \left\lparen x - z \right\rparen } \,dz,
\end{equation*}
which is uniformly bounded on \begin{math}L^{2}\end{math} and obeys \begin{math} \mathopen{}\mathclose{ \left\lVert
\mathopen{}\mathclose{ \left\lbrack \chi, T_{b} \right\rbrack } p \right\rVert }_{2} \leq C B
\mathopen{}\mathclose{ \left\lVert \chi^{\prime} \right\rVert }_{\infty}
\mathopen{}\mathclose{ \left\lVert p \right\rVert }_{2} \end{math} for any Lipschitz cutoff \begin{math}\chi\end{math}.
On a chart of scale \begin{math}\ell\end{math}, set
\begin{math} p_{k} = \ell^{k} b^{ \mathopen{}\mathclose{ \left\lparen k \right\rparen } }/b \end{math} and
\begin{math} \eta = B/\ell \leq C \end{math}, and assume
\begin{math} \mathopen{}\mathclose{ \left\lvert p_{k} \right\rvert } \leq M \end{math} for
\begin{math} 1 \leq k \leq 3 \end{math} on the enlarged chart in addition.
Then for
\begin{math} 2 \leq j \leq 4 \end{math}, the nonlinear remainder \begin{math} R_{j} =
\partial_{x}^{j} N_{b} - DN_{b} \mathopen{}\mathclose{ \left\lbrack b^{ \mathopen{}\mathclose{ \left\lparen j
\right\rparen } } \right\rbrack } \end{math} satisfies
\begin{equation*}
  \mathopen{}\mathclose{ \left\lVert \ell^{j} R_{j}/b \right\rVert }_{2} \leq C_{j} \eta
    \mathopen{}\mathclose{ \left\lparen 1 + M \right\rparen }^{ C_{j} }
  \mathopen{}\mathclose{ \left\lparen 1 + \mathopen{}\mathclose{ \left\lVert p_{j}
  \right\rVert }_{2} \right\rparen },
\end{equation*}
where the norms are taken with respect to \begin{math}dx/\ell\end{math} (target in the interior
of the chart, input over the source; separated volume fields are estimated at their distance from
the target).
\end{lemma}
\begin{proof}
Integrating \begin{math}G_{Y}\end{math} in the source height and \begin{math}G_{X}\end{math}
by parts along the joined graph gives \eqref{mat:normal-kernel}.
We rescale lengths and velocities
so that \begin{math} \ell = 1 \end{math}.
First fix \begin{math}x\end{math}, write
\begin{math} B_{x} = b \mathopen{}\mathclose{ \left\lparen x \right\rparen } \end{math} and
\begin{math} S = b \mathopen{}\mathclose{ \left\lparen x - z \right\rparen } \end{math}, and choose
\begin{math} w = c \mathopen{}\mathclose{ \left\lparen 1 + M \right\rparen }^{-2} \end{math} within the chart
margin. Integrating
\begin{math} \mathopen{}\mathclose{ \left\lparen \log b \right\rparen }^{\prime} \end{math} gives
\begin{math} \mathopen{}\mathclose{ \left\lvert S/B_{x} - 1
\right\rvert } \leq CM \mathopen{}\mathclose{ \left\lvert z \right\rvert } \end{math} on
\begin{math} \mathopen{}\mathclose{ \left\lvert z \right\rvert } < 2w \end{math}.

\emph{Step 1.
Linearization and principal operator.} Varying the boundary stream function in the
direction \begin{math} q = b^{ \mathopen{}\mathclose{ \left\lparen j \right\rparen } } \end{math} gives the
evaluation term
\begin{math} u_{b} q \end{math} plus the layer of density \begin{math}q\end{math}, and the
negative tangential derivative gives \begin{math} - u_{b} q^{\prime} - u_{b}^{\prime} q \end{math}
together with the kernel
\begin{math} \mathopen{}\mathclose{ \left\lparen 2 \pi \right\rparen }^{-1} K_{b}
\mathopen{}\mathclose{ \left\lparen x, s \right\rparen } \end{math} acting on
\begin{math}q/S\end{math}, \begin{math} s = x - z \end{math}, where
\begin{equation}
  \label{rear:kernel}
  K_{b} \mathopen{}\mathclose{ \left\lparen x, s \right\rparen } = \frac{S}{B_{x}} \mathopen{}\mathclose{ \left\lbrace
  \frac{z + b^{\prime} \mathopen{}\mathclose{ \left\lparen x \right\rparen }
    \mathopen{}\mathclose{ \left\lparen B_{x} - S \right\rparen } }{z^{2} +
    \mathopen{}\mathclose{ \left\lparen B_{x} - S \right\rparen }^{2}}
  - \frac{z + b^{\prime} \mathopen{}\mathclose{ \left\lparen x \right\rparen }
    \mathopen{}\mathclose{ \left\lparen B_{x} + S \right\rparen } }{z^{2} +
    \mathopen{}\mathclose{ \left\lparen B_{x} +
  S \right\rparen }^{2}} \right\rbrace }.
\end{equation}
On \begin{math} \mathopen{}\mathclose{ \left\lvert z \right\rvert } < 2w \end{math}, replacing the first fraction by
\begin{math}1/z\end{math}, \begin{math} B_{x} + S \end{math} by \begin{math}2B_{x}\end{math}
and \begin{math}S/B_{x}\end{math} by one, and dropping the slope term, costs a kernel dominated
by \begin{math} CMB_{x}^{2}/\mathopen{}\mathclose{ \left\lparen z^{2} + B_{x}^{2} \right\rparen } \end{math}, hence by
\begin{math} CMB_{x} \mathcal{M} p \mathopen{}\mathclose{ \left\lparen x \right\rparen } \end{math} with
\begin{math}\mathcal{M}\end{math} the maximal operator; on
\begin{math} \mathopen{}\mathclose{ \left\lvert z \right\rvert } \geq w \end{math} the combined fractions give operator
norm \begin{math} C \eta^{2} \mathopen{}\mathclose{ \left\lparen 1 + M \right\rparen }^{C} \end{math}.

\smallskip
In terms of the Hilbert transform \begin{math}H\end{math} and the Poisson kernel
\begin{math}P_{t}\end{math}, the principal operator is simply \begin{math} T_{b} p
\mathopen{}\mathclose{ \left\lparen x
\right\rparen } = \tfrac{1}{2} \mathopen{}\mathclose{ \left\lparen Hp \mathopen{}\mathclose{ \left\lparen x
\right\rparen } - \mathopen{}\mathclose{ \left\lparen P_{ 2b
  \mathopen{}\mathclose{ \left\lparen x \right\rparen } }*Hp \right\rparen }
    \mathopen{}\mathclose{ \left\lparen x \right\rparen } \right\rparen } \end{math},
which is uniformly bounded on \begin{math}L^{2}\end{math} by the Poisson maximal theorem. Since
its kernel \begin{math} K_{ b \mathopen{}\mathclose{ \left\lparen x \right\rparen } } \end{math} satisfies
\begin{math} \mathopen{}\mathclose{ \left\lvert
zK_{ b \mathopen{}\mathclose{ \left\lparen x \right\rparen } } \mathopen{}\mathclose{ \left\lparen z
\right\rparen } \right\rvert } \leq
CB^{2}/\mathopen{}\mathclose{ \left\lparen z^{2} + 4B^{2} \right\rparen } \end{math},
integrating in \begin{math}z\end{math} yields the commutator bound.

\emph{Step 2.
Nonlinear remainders.} Differentiating \eqref{mat:normal-kernel} at fixed
\begin{math}z\end{math} and subtracting
\begin{math} DN_{b} \mathopen{}\mathclose{ \left\lbrack b^{ \mathopen{}\mathclose{ \left\lparen j
\right\rparen } } \right\rbrack } \end{math}, the image
terms satisfy
\begin{math} \mathopen{}\mathclose{ \left\lvert \Phi_{z}^{ \mathopen{}\mathclose{ \left\lparen n
\right\rparen } } \mathopen{}\mathclose{ \left\lparen H \right\rparen }
\right\rvert } \leq C_{n}
B_{x}^{ 1 - n } B_{x}/\mathopen{}\mathclose{ \left\lparen z^{2} + B_{x}^{2} \right\rparen } \end{math} on
\begin{math} \mathopen{}\mathclose{ \left\lvert z \right\rvert } < 2w \end{math}, the derivatives of height and slope
through order three are \begin{math} O \mathopen{}\mathclose{ \left\lparen
\mathopen{}\mathclose{ \left\lparen 1 + M \right\rparen } B_{x}
\right\rparen } \end{math}, and
at most one fourth derivative appears, so after division by \begin{math}B_{x}\end{math} each
term is \begin{math}B_{x}\end{math} times a Poisson majorant; in the direct term \begin{math}
\mathopen{}\mathclose{ \left\lvert
\Phi_{z}^{ \mathopen{}\mathclose{ \left\lparen n \right\rparen } } \right\rvert } \leq C_{n}
\mathopen{}\mathclose{ \left\lvert z \right\rvert }^{ - n } \end{math}
and divided differences are averages of the next derivative. Outside
\begin{math} \mathopen{}\mathclose{ \left\lvert z \right\rvert } < 2w \end{math}, differentiating the separated volume
field before restricting to the graph uses odd reflection: for sources of height at most
\begin{math}H\end{math} at horizontal distance at least \begin{math}w\end{math}, integrating
the difference of the two image kernels in height and horizontal distance (and using oddness in
the target height for the vertical component) yields
\begin{equation}
  \label{rear:far}
  w^{ k - 1 } \mathopen{}\mathclose{ \left\lvert \partial_{x}^{k} u^{x} \mathopen{}\mathclose{ \left\lparen
    x, Y \right\rparen } \right\rvert } +
  w^{k} \mathopen{}\mathclose{ \left\lvert \partial_{x}^{k} u^{y} \mathopen{}\mathclose{ \left\lparen x, Y
    \right\rparen } \right\rvert } /Y \leq C_{k}
  \mathopen{}\mathclose{ \left\lparen H/w \right\rparen }^{2}, \qquad Y > 0.
\end{equation}
Applying the maximal theorem and restoring the scale \begin{math}\ell\end{math} completes the
proof.
\end{proof}

The weight for the slope at the front vanishes at \begin{math} Y = 0 \end{math}.
Its logarithmic
factor is kept constant below \begin{math}r_{c}\end{math}.
We check that the weighted estimates
just proved are uniform as \begin{math} r_{c} \to 0 \end{math}.
\begin{lemma}\label{front:cauchy}
The direct, reflected, and active-to-passive Cauchy operators are uniformly bounded on
\begin{math}L^{2}\end{math} and \begin{math}L^{4}\end{math} with respect to the weight
\begin{math} R^{ 1 - 2 \varepsilon } L_{ \max \mathopen{}\mathclose{ \left\lparen r_{c}, R \right\rparen } }
\end{math}, where
\begin{math} 0 < \varepsilon < 1/2 \end{math},
\begin{math} L_{d} = \log \mathopen{}\mathclose{ \left\lparen e/d \right\rparen } \end{math}, and
\begin{math}r_{c}\end{math} is the
smallest chart scale.
On the upper branches \begin{math}R\end{math} denotes height.
In the front
transition region it denotes \begin{math} r_{c} + \mathopen{}\mathclose{ \left\lvert s \right\rvert } \end{math}, with
\begin{math}s\end{math} a length coordinate on the chart.
The active branch starts at
\begin{math} y_{0} \sim r_{c} \end{math} and the chart ends at \begin{math}\rho\end{math}, with
constants uniform as \begin{math} r_{c} \downarrow 0 \end{math}.
\end{lemma}
\begin{proof}
Let \begin{math} a = 1 - 2 \varepsilon \end{math},
\begin{math} \Lambda_{d} = L_{ \max \mathopen{}\mathclose{ \left\lparen r_{c}, d \right\rparen } } \end{math} and
\begin{math} w \mathopen{}\mathclose{ \left\lparen d \right\rparen } = d^{a} \Lambda_{d} \end{math}. For
\begin{math} p = 2, 4 \end{math} we have \begin{math} - 1 < a < p - 1 \end{math}.
Summing over the
dyadic subintervals of \begin{math} \mathopen{}\mathclose{ \left\lparen 0, d \right\rparen } \end{math} gives
\begin{equation*}
  \int_{0}^{d} w \sim d^{ 1 + a } \Lambda_{d}, \qquad
  \int_{0}^{d} w^{ - 1/ \mathopen{}\mathclose{ \left\lparen p - 1 \right\rparen } } \sim
  d^{ 1 - a/ \mathopen{}\mathclose{ \left\lparen p - 1 \right\rparen } } \Lambda_{d}^{ - 1/
    \mathopen{}\mathclose{ \left\lparen p - 1 \right\rparen } }.
\end{equation*}
Multiplying the first average by the \begin{math} \mathopen{}\mathclose{ \left\lparen p - 1 \right\rparen }
\end{math}st power of
the second cancels both the powers of \begin{math}d\end{math} and the logarithms.
On intervals of length
less than their distance from zero, the weight is comparable to a constant.
The same \begin{math}A_{p}\end{math} bound holds for the even extension and with \begin{math} r_{c} +
\mathopen{}\mathclose{ \left\lvert s \right\rvert }
\end{math} in the transition region.
The estimates on the same graph, on an exterior graph and on the
reflected graph now follow from Lemma~\ref{prelim:cauchy}(i) and \cite{CF,CMM,Hyt,Stein}.

For \begin{math} Y < cr_{c} \end{math} on the passive graph and
\begin{math} S \gtrsim r_{c} \end{math} on the active graph the kernel is bounded by
\begin{math}C/S\end{math}. H\"older's inequality gives an operator norm at most a constant times
\begin{equation*}
  \mathopen{}\mathclose{ \left\lparen \int_{0}^{ cr_{c} } w \right\rparen }^{ 1/p }
  \mathopen{}\mathclose{ \left\lparen \int_{ y_{0} }^{\rho}
  S^{ - p^{\prime} } w \mathopen{}\mathclose{ \left\lparen S \right\rparen }^{ - 1/
    \mathopen{}\mathclose{ \left\lparen p - 1 \right\rparen } }\,dS
    \right\rparen }^{ 1/p^{\prime} }
  \leq C \mathopen{}\mathclose{ \left\lparen r_{c}^{ \mathopen{}\mathclose{ \left\lparen 1 + a \right\rparen }
    /p } L_{c}^{ 1/p } \right\rparen }
  \mathopen{}\mathclose{ \left\lparen r_{c}^{ - \mathopen{}\mathclose{ \left\lparen 1 + a \right\rparen } /p }
    L_{c}^{ - 1/p } \right\rparen } = C.
\end{equation*}
Here \begin{math} p^{\prime} = p/ \mathopen{}\mathclose{ \left\lparen p - 1 \right\rparen } \end{math}. In
the flow-time coordinate
\begin{math} ds_{i} = dY/Q_{i} \end{math} write \begin{math} v_{i} = Q_{i} u_{i} \end{math}. The
transformed operator is \begin{math} v_{f} \mapsto Q_{i} C_{ if } \mathopen{}\mathclose{ \left\lparen
v_{f}/Q_{f} \right\rparen } \end{math}.
Since
\begin{equation*}
  \mathopen{}\mathclose{ \left\lVert W_{ i, p } v_{i} \right\rVert }_{ L^{p}
    \mathopen{}\mathclose{ \left\lparen ds_{i} \right\rparen } }^{p}
  = \int \mathopen{}\mathclose{ \left\lvert u_{i} \right\rvert }^{p} Q_{i}^{ p - 1 } W_{ i, p }^{p}\,dY,
\end{equation*}
the spatial weight \begin{math}m_{i}\end{math} corresponds to
\begin{math} Q_{i} W_{ i, 2 }^{2} = m_{i} \end{math} for \begin{math} p = 2 \end{math} and
\begin{math} Q_{i}^{3} W_{ i, 4 }^{4} = m_{i} \end{math} for \begin{math} p = 4 \end{math}.
\end{proof}

\subsection{The Sadovskii dipole and its linearized evolution}
\label{spectral:section}

After fixing the two moments, the quadratic form of the stationary problem
gives a conserved norm.
To rule out oscillations we will also use the strict
concavity of the half-width of the dipole.

We use \begin{math}K\end{math}, \begin{math} M = 1 - K \end{math} and the flow time
\begin{math}\sigma\end{math} of Section~\ref{sec:scheme}, and write
\begin{math} I = I_{*} \end{math}, \begin{math} \psi = G_{0} S - c_{*} Y \end{math}.
In the
notation of~\cite{DMW}, \begin{math} Q = - \partial_{n} \psi = - q_{f} \end{math}.
For a normal
displacement \begin{math}\eta\end{math} set \begin{math} u = Q \eta \end{math}. Then
\begin{equation*}
  \mathopen{}\mathclose{ \left\langle u, Mu \right\rangle }
  = \int_{\Gamma} Q \eta^{2}\,d \ell
  - \iint_{ \Gamma \times \Gamma } G \eta \eta^{\prime}\,d \ell\,d \ell^{\prime}
  = \mathcal{Q}_{f} \mathopen{}\mathclose{ \left\lbrack \eta \right\rbrack }.
\end{equation*}
Indeed, \begin{math} d \sigma = d \ell/Q \end{math}, so the map \begin{math} u \mapsto u/\sqrt{Q}
  =
\sqrt{Q}\,\eta \end{math}
is an isometry of \begin{math} L^{2} \mathopen{}\mathclose{ \left\lparen d \sigma \right\rparen } \end{math} onto
\begin{math} L^{2} \mathopen{}\mathclose{ \left\lparen d \ell \right\rparen } \end{math}.
In the latter space
the kernel of
\begin{math}K\end{math} is \begin{math} G \mathopen{}\mathclose{ \left\lparen P, P^{\prime} \right\rparen } /\sqrt{Q
\mathopen{}\mathclose{ \left\lparen P \right\rparen }
Q \mathopen{}\mathclose{ \left\lparen P^{\prime} \right\rparen } } \end{math}, as in \cite[(4.22),
Proposition~4.2]{DMW}. This
identifies the quadratic form to which we apply the nondegeneracy theorem of~\cite{DMW}.

For the variational problem, a construction in terms of the stream
function is given in~\cite{HTvar}.
For a patch maximizing the energy,
the free arc has strictly positive curvature by~\cite{QSW}.
Here we use the coercivity at fixed impulse for the profile chosen
above.
We need no identification of this profile with a maximizer.

\begin{proposition}\label{spectral:static}
The operator \begin{math}K\end{math} is compact and self-adjoint on
\begin{math} L^{2} \mathopen{}\mathclose{ \left\lparen d \sigma \right\rparen } \end{math}.
Let \begin{math}
m = y_{\sigma} \end{math}
and \begin{math} d = QZ \cdot n \end{math}. Then
\begin{equation}
  \label{spectral:shapeids}
  Mm = 0, \qquad Md = - c_{*} y, \qquad
  \mathopen{}\mathclose{ \left\langle y, d \right\rangle } = 3I, \qquad \mathopen{}\mathclose{ \left\langle y,
    m \right\rangle } = 0.
\end{equation}
The odd function \begin{math} \zeta = Xy \end{math} satisfies
\begin{math} \mathopen{}\mathclose{ \left\langle \zeta, m \right\rangle } = I \end{math}.
For some
\begin{math} c_{\mathrm{gap}} > 0 \end{math} we have
\begin{equation*}
  \mathopen{}\mathclose{ \left\langle u, Mu \right\rangle } \geq c_{\mathrm{gap}}
    \mathopen{}\mathclose{ \left\lVert u \right\rVert }_{2}^{2}
  \qquad\text{on } \mathcal{X} = \mathopen{}\mathclose{ \left\lbrace u \in L^{2}
    \mathopen{}\mathclose{ \left\lparen d \sigma \right\rparen }:
  \mathopen{}\mathclose{ \left\langle y, u \right\rangle } = \mathopen{}\mathclose{ \left\langle \zeta, u
    \right\rangle } = 0 \right\rbrace }.
\end{equation*}
\end{proposition}
\begin{proof}
The isometry and the compactness result just cited give the first assertion.
Translation and
dilation give \begin{math} Mm = 0 \end{math} and \begin{math} Md = - c_{*} y \end{math} by
\cite[Corollary~5.2 and (5.15)--(5.16)]{DMW}.
The latter sign comes from
\begin{math} M = I - K \end{math} after conjugation.
The divergence theorem gives
\begin{math} \mathopen{}\mathclose{ \left\langle y, d \right\rangle } = 3I \end{math} and
\begin{math} \mathopen{}\mathclose{ \left\langle \zeta, m \right\rangle } = I \end{math}, while \begin{math}
\mathopen{}\mathclose{ \left\langle
y, m \right\rangle } = \int y y_{\sigma}\,d \sigma = 0 \end{math}.

For even \begin{math}u\end{math} the impulse constraint is
\begin{math} \mathopen{}\mathclose{ \left\langle y, u \right\rangle } = \int_{\Gamma} Y \eta\,d \ell = 0 \end{math}.
Here it suffices to have the positive lower bound on a subspace of
codimension one in the even space, as in
\cite[Corollary~8.2 and
Section~8.2]{DMW}. Indeed, \begin{math}d\end{math} lies outside
any such subspace since \begin{math} \mathopen{}\mathclose{ \left\langle Md, d \right\rangle } = - 3c_{*} I \end{math}.
Choose \begin{math}t\end{math} so that \begin{math} u + td \end{math} belongs to it. Then
\begin{equation*}
  \langle Mu, u \rangle
  = \langle M \lparen u + td \rparen, u + td \rangle + 3c_{*} I t^{2}
  \geq c\big \lparen \mathopen{}\mathclose{ \left\lVert u + td \right\rVert }_{2}^{2} + t^{2}\big \rparen
    \geq c^{\prime} \mathopen{}\mathclose{ \left\lVert u \right\rVert }_{2}^{2},
\end{equation*}
where we used \begin{math} \mathopen{}\mathclose{ \left\langle Md, u \right\rangle } = 0 \end{math}.
On odd functions the form is
nonnegative with kernel \begin{math} \mathbb{R} m \end{math} by~\cite[Theorem~1 and
Corollary~5.2]{DMW}, hence coercive on \begin{math}m^{\perp}\end{math} by compactness of
\begin{math}K\end{math}.
For odd \begin{math} u = v + \alpha m \in \mathcal{X} \end{math},
\begin{math} v \perp m \end{math}, we have
\begin{equation*}
  \alpha = - \mathopen{}\mathclose{ \left\langle \zeta, v \right\rangle } /I, \qquad
  \mathopen{}\mathclose{ \left\langle u, Mu \right\rangle } = \mathopen{}\mathclose{ \left\langle v, Mv
    \right\rangle } \geq c
  \mathopen{}\mathclose{ \left\lVert v \right\rVert }_{2}^{2}
  \geq c^{\prime} \mathopen{}\mathclose{ \left\lVert u \right\rVert }_{2}^{2}.
\end{equation*}
The two parity subspaces are orthogonal and invariant under \begin{math}M\end{math}.
\end{proof}

\subsubsection{The free arc near its endpoints}
The travel time to either contact is infinite.
To estimate the weighted kernel
we relate this time to height.
In the interior \begin{math} q_{f} < 0 \end{math} by
\cite[Section~4.3]{DMW}, so the log-Lipschitz bound on the velocity gives
\begin{math} C^{ 1, \alpha } \end{math} regularity of
\begin{math} \mathopen{}\mathclose{ \left\lbrace \psi = 0 \right\rbrace } \end{math} locally on
\begin{math}\Gamma\end{math},
\begin{math} 0 < \alpha < 1 \end{math}.
Up to sign and a smooth term,
\begin{math} \nabla G_{0} S \end{math} is a logarithmic layer with density the unit normal. Its
tangential derivative is a Cauchy integral.
Thus the velocity on a smaller arc is
\begin{math} C^{ 1, \alpha } \end{math} by Lemma~\ref{prelim:cauchy}(i).
Dividing by its length
gives the unit tangent, up to sign.
This proves \begin{math} C^{ 2, \alpha } \end{math}
regularity.
Repeating on nested arcs gives \begin{math} C^{ k + 1, \alpha } \end{math} for each
fixed \begin{math}k\end{math}, as in Step~1 of Lemma~\ref{spectral:contact}.

At a contact point \begin{math} \mathopen{}\mathclose{ \left\lparen X_{c}, 0 \right\rparen } \end{math} use
the inward horizontal
coordinate \begin{math} \xi = X + 1 \end{math} at the rear and \begin{math} \xi = 1 - X \end{math}
at the front.
Write the boundary as \begin{math} \xi = q \mathopen{}\mathclose{ \left\lparen Y
\right\rparen } \end{math} in either
chart. By~\cite[(4.12)]{DMW}, \begin{math}Y\end{math} is comparable to \begin{math} \mathopen{}\mathclose{ \left\lvert
q \mathopen{}\mathclose{ \left\lparen Y \right\rparen } \right\rvert } \log \mathopen{}\mathclose{ \left\lparen
e/ \mathopen{}\mathclose{ \left\lvert q \mathopen{}\mathclose{ \left\lparen Y
\right\rparen } \right\rvert }
\right\rparen } \end{math}, whence \begin{math} \mathopen{}\mathclose{ \left\lvert q
\mathopen{}\mathclose{ \left\lparen Y \right\rparen } \right\rvert } \leq CY/\log
\mathopen{}\mathclose{ \left\lparen e/Y \right\rparen } \end{math}.

\begin{lemma}\label{spectral:contact}
Set \begin{math} L = \log \mathopen{}\mathclose{ \left\lparen 1/Y \right\rparen } \end{math} near either
touching point. Then
\begin{equation*}
  \mathopen{}\mathclose{ \left\lvert q^{\prime} \right\rvert } + \mathopen{}\mathclose{ \left\lvert Yq^{
    \prime \prime } \right\rvert } +
  \mathopen{}\mathclose{ \left\lvert Y^{2} q^{ \prime \prime \prime } \right\rvert } \leq C/L, \qquad
    \mathopen{}\mathclose{ \left\lvert
  q - Yq^{\prime} \right\rvert } + Y^{2} \mathopen{}\mathclose{ \left\lvert q^{ \prime \prime } \right\rvert }
    \leq CY/L^{2}.
\end{equation*}
At each endpoint, use the local time \begin{math}\sigma_{P}\end{math} increasing toward that
endpoint.
In terms of the single oriented time on \begin{math}\Gamma\end{math}, it is
\begin{math} \sigma_{P} = \sigma \end{math} at the rear and
\begin{math} \sigma_{P} = - \sigma \end{math} at the front, up to additive constants. Then
\begin{equation*}
  L_{ \sigma_{P} } = \ell_{\mathrm{tr}} \mathopen{}\mathclose{ \left\lparen L \right\rparen } =
    \frac{\psi_{\xi} \mathopen{}\mathclose{ \left\lparen q
  \mathopen{}\mathclose{ \left\lparen Y \right\rparen }, Y \right\rparen } }{Y}
  = \frac{L}{\pi} + O \mathopen{}\mathclose{ \left\lparen 1 \right\rparen }, \qquad
  \mathopen{}\mathclose{ \left\lvert \mathopen{}\mathclose{ \left\lparen \ell_{\mathrm{tr}} \right\rparen
    }_{L} \right\rvert } +
  \mathopen{}\mathclose{ \left\lvert \mathopen{}\mathclose{ \left\lparen \ell_{\mathrm{tr}} \right\rparen }_{ LL }
  \right\rvert } \leq C.
\end{equation*}
In particular, \begin{math} \mathopen{}\mathclose{ \left\lvert \sigma \right\rvert } = \pi \log L + O
\mathopen{}\mathclose{ \left\lparen 1
\right\rparen } \end{math}
at both ends of \begin{math}\Gamma\end{math}.
\end{lemma}
\begin{proof}
\emph{Step 1.
Leading potential and \begin{math} C^{ k, \alpha } \end{math} graph bounds.}
Subtracting the vanishing velocity at the contact point and applying the annular expansion
of~\cite[Lemma~1.2]{Denisov} (see also \cite[Lemma~3.1]{KS}) to \begin{math}D\end{math} and its
reflection shows that the vertical quadrant contributes \begin{math} \pi^{-1} \xi Y \log
\mathopen{}\mathclose{ \left\lparen 1/
\mathopen{}\mathclose{ \left\lvert \mathopen{}\mathclose{ \left\lparen \xi, Y \right\rparen } \right\rvert }
\right\rparen } \end{math} to
\begin{math}\psi\end{math} (since \begin{math} \Delta \mathopen{}\mathclose{ \left\lparen \xi Y \log
\mathopen{}\mathclose{ \left\lvert \mathopen{}\mathclose{ \left\lparen \xi,
Y \right\rparen } \right\rvert } \right\rparen } = 2 \sin 2 \theta \end{math} in this chart).
On each shell of
radius \begin{math}r\end{math}, the deviation from the quadrant has angular aperture
\begin{math} O \mathopen{}\mathclose{ \left\lparen L_{r}^{-1} \right\rparen } \end{math} (\begin{math} L_{r}
= \log \mathopen{}\mathclose{ \left\lparen
1/r \right\rparen } \end{math}),
and oddness removes diagonal terms, so the far-shell error integrates against
\begin{math} dr/ \mathopen{}\mathclose{ \left\lparen rL_{r}^{2} \right\rparen } \end{math}.

Let \begin{math} q_{r} \mathopen{}\mathclose{ \left\lparen s \right\rparen } = q
\mathopen{}\mathclose{ \left\lparen rs \right\rparen } /r \end{math}. We
work in a fixed neighborhood of \begin{math} \mathopen{}\mathclose{ \left\lparen 0, 1 \right\rparen }
\end{math} and write
\begin{equation*}
  R_{r} \mathopen{}\mathclose{ \left\lparen \xi, Y \right\rparen } = r^{-2}\psi
    \mathopen{}\mathclose{ \left\lparen r \xi, rY \right\rparen } -
    \frac{L_{r}}{\pi} \xi Y,
  \qquad
  \frac{L_{r}}{\pi}s q_{r} \mathopen{}\mathclose{ \left\lparen s \right\rparen } + R_{r}
    \mathopen{}\mathclose{ \left\lparen q_{r} \mathopen{}\mathclose{ \left\lparen s
    \right\rparen }, s \right\rparen } = 0.
\end{equation*}
By the preceding estimate \begin{math}R_{r}\end{math} is bounded there.
Its Laplacian is
bounded as well.
Interior \begin{math} W^{ 2, p } \end{math} estimates, with \begin{math}p\end{math}
large, give a uniform
\begin{math} C^{ 1, \alpha } \end{math} bound in a smaller neighborhood.
We have
\begin{equation*}
  \mathopen{}\mathclose{ \left\lbrack \frac{L_{r}}{\pi}s + \partial_{\xi}R_{r}
    \mathopen{}\mathclose{ \left\lparen q_{r} \mathopen{}\mathclose{ \left\lparen s
    \right\rparen }, s \right\rparen } \right\rbrack } q_{r}^{\prime} \mathopen{}\mathclose{ \left\lparen s
      \right\rparen }
  = - \frac{L_{r}}{\pi}q_{r} \mathopen{}\mathclose{ \left\lparen s \right\rparen } - \partial_{Y}R_{r}
    \mathopen{}\mathclose{ \left\lparen q_{r}
    \mathopen{}\mathclose{ \left\lparen s \right\rparen }, s \right\rparen }.
\end{equation*}
On a fixed interval about \begin{math}1\end{math} the coefficient of \begin{math}q_{r}^{\prime}\end{math}
exceeds \begin{math}cL_{r}\end{math}.
Boundedness of \begin{math}L_{r}q_{r}\end{math}
therefore gives a bound for \begin{math}L_{r}q_{r}^{\prime}\end{math}, and taking differences in the
same equation yields \begin{math} \mathopen{}\mathclose{ \left\lVert q_{r} \right\rVert }_{C^{ 1, \alpha }}
\leq C/L_{r} \end{math}.

For higher derivatives we write \begin{math} \nabla R_{r} \end{math} on the graph as a smooth function
plus a logarithmic single layer whose density is linear in \begin{math} \mathopen{}\mathclose{ \left\lparen
1, q_{r}^{\prime}
\right\rparen } \end{math}.
Given a \begin{math} C^{ j, \alpha } \end{math} bound for \begin{math}q_{r}\end{math},
Lemma~\ref{prelim:cauchy}(i) controls \begin{math}j\end{math} tangential derivatives of
\begin{math} \nabla R_{r} \end{math} on a smaller interval.
Differentiating the equation for \begin{math}q_{r}\end{math} a further \begin{math}j\end{math} times gives
\begin{equation*}
  \mathopen{}\mathclose{ \left\lbrack \pi^{-1} L_{r} s + \mathopen{}\mathclose{ \left\lparen \partial_{\xi}
    R_{r} \right\rparen } \mathopen{}\mathclose{ \left\lparen q_{r},
  s \right\rparen } \right\rbrack } q_{r}^{ \mathopen{}\mathclose{ \left\lparen j + 1 \right\rparen } } =
  F_{j}, \qquad
  \mathopen{}\mathclose{ \left\lVert F_{j} \right\rVert }_{ C^{\alpha} } \leq C_{j}
    \mathopen{}\mathclose{ \left\lparen 1 + L_{r}
  \mathopen{}\mathclose{ \left\lVert q_{r} \right\rVert }_{ C^{ j, \alpha } } \right\rparen },
\end{equation*}
with the same coefficient on the left at every step.
Induction gives \begin{math}
\mathopen{}\mathclose{ \left\lVert q_{r} \right\rVert }_{C^{ k, \alpha }} \leq C_{k}/L_{r} \end{math} for
each fixed \begin{math}k\end{math}.

Write \begin{math} A \mathopen{}\mathclose{ \left\lparen Y \right\rparen } = \psi_{\xi}
\mathopen{}\mathclose{ \left\lparen q \mathopen{}\mathclose{ \left\lparen Y
\right\rparen }, Y \right\rparen } \end{math}.
To estimate its derivatives we keep \begin{math}r\end{math}
fixed and differentiate
\begin{equation*}
  \frac{A \mathopen{}\mathclose{ \left\lparen rs \right\rparen } }{r} = \frac{L_{r}}{\pi}s +
    \partial_{\xi}R_{r} \mathopen{}\mathclose{ \left\lparen
    q_{r} \mathopen{}\mathclose{ \left\lparen s \right\rparen }, s \right\rparen }
\end{equation*}
at \begin{math} s = 1 \end{math}.
We obtain \begin{math} A \mathopen{}\mathclose{ \left\lparen Y
\right\rparen } = YL/\pi + O
\mathopen{}\mathclose{ \left\lparen Y \right\rparen } \end{math}, \begin{math} A^{\prime}
\mathopen{}\mathclose{ \left\lparen Y \right\rparen } = L/\pi +
O \mathopen{}\mathclose{ \left\lparen 1 \right\rparen } \end{math}
and \begin{math} \mathopen{}\mathclose{ \left\lvert A^{ \prime\prime } \mathopen{}\mathclose{ \left\lparen Y
\right\rparen } \right\rvert } \leq C/Y \end{math}.
Since \begin{math} \partial_{L} = - Y\partial_{Y} \end{math} and \begin{math} \ell_{\mathrm{tr}} = A/Y \end{math},
\begin{equation*}
  \mathopen{}\mathclose{ \left\lparen \ell_{\mathrm{tr}} \right\rparen }_{L} = \ell_{\mathrm{tr}} - A^{\prime},
  \qquad
  \mathopen{}\mathclose{ \left\lparen \ell_{\mathrm{tr}} \right\rparen }_{ LL } =
    \mathopen{}\mathclose{ \left\lparen \ell_{\mathrm{tr}} \right\rparen }_{L} + YA^{ \prime\prime }.
\end{equation*}
Finally \begin{math} 1/\ell_{\mathrm{tr}} = \pi/L + O \mathopen{}\mathclose{ \left\lparen L^{-2}
\right\rparen } \end{math}. The
error is integrable
at infinity and we obtain \begin{math} \mathopen{}\mathclose{ \left\lvert \sigma \right\rvert } = \pi \log L
+ O \mathopen{}\mathclose{ \left\lparen 1
\right\rparen } \end{math}.

\emph{Step 2.
Improved curvature bound.} Let \begin{math} u = d - X_{c} m \end{math} be the
dilation about the contact point \begin{math}X_{c}\end{math}.
Then \begin{math} u = Ku - c_{*} Y
  = \pm \mathopen{}\mathclose{ \left\lvert A \right\rvert } \mathopen{}\mathclose{ \left\lparen q -
    Yq^{\prime} \right\rparen } \end{math} satisfies
\begin{math} \mathopen{}\mathclose{ \left\lvert u \right\rvert } + Y \mathopen{}\mathclose{ \left\lvert
u^{\prime} \right\rvert } \leq CY^{2} \end{math}.
Setting \begin{math} a = \int \partial_{Y} G \mathopen{}\mathclose{ \left\lparen
\mathopen{}\mathclose{ \left\lparen X_{c}, 0 \right\rparen }, Z
\right\rparen } u\,d \sigma \end{math},
we split \begin{math} Ku - aY \end{math} into the height ranges \begin{math} S < Y/2 \end{math},
\begin{math} S \sim Y \end{math}, and \begin{math} S > 2Y \end{math}. Applying
Lemma~\ref{prelim:shells}(i) and Lemma~\ref{prelim:cauchy}(i), and retaining the quadratic Taylor
term \begin{math} Yq \mathopen{}\mathclose{ \left\lparen Y \right\rparen } \partial_{ \xi Y } G
\mathopen{}\mathclose{ \left\lparen \mathopen{}\mathclose{ \left\lparen X_{c},
0 \right\rparen }, Z
\right\rparen } \end{math} for \begin{math} S > 2Y \end{math} (whose coefficient integrates against
\begin{math} dS/ \mathopen{}\mathclose{ \left\lparen SL_{S}^{2} \right\rparen } \end{math}), gives
\begin{math} \mathopen{}\mathclose{ \left\lvert Ku - aY
\right\rvert } + Y \mathopen{}\mathclose{ \left\lvert \partial_{Y} \mathopen{}\mathclose{ \left\lparen Ku - aY
\right\rparen } \right\rvert } \leq
CY^{2}/L \end{math}.
Since \begin{math} u/Y \to 0 \end{math}, we must have \begin{math} a = c_{*} \end{math}; dividing
by \begin{math} \mathopen{}\mathclose{ \left\lvert A \right\rvert } \sim YL \end{math} yields the sharper estimates on
\begin{math} q - Yq^{\prime} \end{math} and \begin{math} Y^{2} q^{ \prime \prime } \end{math}.
\end{proof}

In the measure \begin{math} dL/\ell_{\mathrm{tr}} \mathopen{}\mathclose{ \left\lparen L \right\rparen }
\end{math}, the model kernel
and its derivative are
\begin{equation*}
  K_{\mathrm{flat}} \mathopen{}\mathclose{ \left\lparen L, L^{\prime} \right\rparen } = \frac{1}{2 \pi} \log
    \coth \frac{\mathopen{}\mathclose{ \left\lvert L -
  L^{\prime} \right\rvert } }{2},
  \qquad \partial_{\sigma} K_{\mathrm{flat}} = \ell_{\mathrm{tr}} \mathopen{}\mathclose{ \left\lparen L
    \right\rparen } F \mathopen{}\mathclose{ \left\lparen L -
  L^{\prime} \right\rparen },
  \quad F \mathopen{}\mathclose{ \left\lparen r \right\rparen } = - \frac{1}{2 \pi \sinh r}.
\end{equation*}
We compare the kernel on the free arc with this one, using Lemma~\ref{spectral:contact}.

\begin{lemma}\label{spectral:kernel}
The operator \begin{math} \partial_{\sigma} K \end{math} is bounded on
\begin{math} L^{2} \mathopen{}\mathclose{ \left\lparen \mathbb{R} \right\rparen } \end{math}, and
\begin{math} e^{ b_{0} \mathopen{}\mathclose{ \left\lvert \sigma \right\rvert } } K \end{math} is Hilbert--Schmidt for
some \begin{math} b_{0} > 0 \end{math}. Moreover, for
\begin{math} \mathopen{}\mathclose{ \left\lvert b \right\rvert } \leq b_{0} \end{math}, the exponentially conjugated
operator \begin{math} e^{ - b \sigma } \mathopen{}\mathclose{ \left\lparen \partial_{\sigma} K
\right\rparen } e^{ b \sigma } \end{math}
differs from \begin{math} \partial_{\sigma} K \end{math} by a Hilbert--Schmidt operator, and its
bounded part \begin{math}C\end{math} obeys
\begin{equation}
  \label{spectral:commutator}
  \mathopen{}\mathclose{ \left\lVert \mathopen{}\mathclose{ \left\lbrack C, a \partial_{\sigma}
    \right\rbrack } \right\rVert }_{ 2 \to 2 }
  \leq C_{\alpha} \mathopen{}\mathclose{ \left\lVert a \right\rVert }_{ C^{ 1, \alpha } }, \qquad 0 < \alpha < 1,
\end{equation}
for every real \begin{math} a \in C_{b}^{ 1, \alpha } \mathopen{}\mathclose{ \left\lparen \mathbb{R}
\right\rparen } \end{math}. Smooth
localized finite-rank operators share the same properties.
\end{lemma}
\begin{proof}
Write \begin{math} \ell = \ell_{\mathrm{tr}} \end{math} and
\begin{math} r = L - L^{\prime} \end{math}.
Conjugation by \begin{math} \ell^{ - 1/2 } \end{math}
gives the kernel \begin{math} \sqrt{\ell \mathopen{}\mathclose{ \left\lparen L \right\rparen } /\ell
\mathopen{}\mathclose{ \left\lparen L^{\prime}
\right\rparen } } F \mathopen{}\mathclose{ \left\lparen
r \right\rparen } \end{math}.
Convolution with \begin{math}F\end{math} is bounded in
\begin{math}L^{2}\end{math}.
The difference satisfies Schur's test
(Subsection~\ref{prelim:section}), since \begin{math} \ell \mathopen{}\mathclose{ \left\lparen L \right\rparen } /\ell
\mathopen{}\mathclose{ \left\lparen L^{\prime}
\right\rparen } - 1 = O \mathopen{}\mathclose{ \left\lparen \mathopen{}\mathclose{ \left\lvert r \right\rvert }
/L \right\rparen } \end{math} near the diagonal and
\begin{math}F\end{math} decays exponentially at infinity.

To prove \eqref{spectral:commutator} put \begin{math} d = \eta - \sigma \end{math}.
An integration
by parts in \begin{math}\eta\end{math} gives for the kernel of
\begin{math} \mathopen{}\mathclose{ \left\lbrack C, a \partial_{\sigma} \right\rbrack } \end{math}
\begin{equation*}
  - a \mathopen{}\mathclose{ \left\lparen \sigma \right\rparen } \mathopen{}\mathclose{ \left\lparen
    k_{\sigma} + k_{\eta} \right\rparen } - a^{\prime}
  \mathopen{}\mathclose{ \left\lparen \eta \right\rparen } \mathopen{}\mathclose{ \left\lparen k + dk_{\eta}
    \right\rparen }
  - \mathopen{}\mathclose{ \left\lparen a \mathopen{}\mathclose{ \left\lparen \eta \right\rparen } - a
    \mathopen{}\mathclose{ \left\lparen \sigma \right\rparen } - da^{\prime}
  \mathopen{}\mathclose{ \left\lparen \eta \right\rparen } \right\rparen } k_{\eta},
\end{equation*}
where the coefficient of \begin{math}k_{\eta}\end{math} in the last term is \begin{math} O
\mathopen{}\mathclose{ \left\lparen \mathopen{}\mathclose{ \left\lVert a \right\rVert }_{ C^{ 1, \alpha } }
\min \mathopen{}\mathclose{ \left\lparen \mathopen{}\mathclose{ \left\lvert d \right\rvert }^{
1 + \alpha }, \mathopen{}\mathclose{ \left\lvert d \right\rvert } \right\rparen } \right\rparen } \end{math}. For
\begin{math} k = \ell \mathopen{}\mathclose{ \left\lparen L \right\rparen } F
\mathopen{}\mathclose{ \left\lparen r \right\rparen } \end{math} the first
two terms have the
same cancellation. Indeed,
\begin{align*}
  \mathopen{}\mathclose{ \left\lparen k_{\sigma} + k_{\eta} \right\rparen } /\ell
    \mathopen{}\mathclose{ \left\lparen L \right\rparen }
  & = \ell_{L} \mathopen{}\mathclose{ \left\lparen L \right\rparen } F \mathopen{}\mathclose{ \left\lparen r
    \right\rparen } + \mathopen{}\mathclose{ \left\lparen \ell
    \mathopen{}\mathclose{ \left\lparen L \right\rparen } - \ell
  \mathopen{}\mathclose{ \left\lparen L^{\prime} \right\rparen } \right\rparen } F^{\prime}
    \mathopen{}\mathclose{ \left\lparen r \right\rparen }, \\
  \mathopen{}\mathclose{ \left\lparen k + dk_{\eta} \right\rparen } /\ell \mathopen{}\mathclose{ \left\lparen
    L \right\rparen } & = F \mathopen{}\mathclose{ \left\lparen r
    \right\rparen } - d \ell
  \mathopen{}\mathclose{ \left\lparen L^{\prime} \right\rparen } F^{\prime}
    \mathopen{}\mathclose{ \left\lparen r \right\rparen }.
\end{align*}
Now \begin{math} \ell \mathopen{}\mathclose{ \left\lparen L \right\rparen } - \ell
\mathopen{}\mathclose{ \left\lparen L^{\prime} \right\rparen } =
\ell_{L} \mathopen{}\mathclose{ \left\lparen L
\right\rparen } r + O \mathopen{}\mathclose{ \left\lparen r^{2} \right\rparen } \end{math}, \begin{math} d
\ell \mathopen{}\mathclose{ \left\lparen
L^{\prime} \right\rparen } = - r
  + O \mathopen{}\mathclose{ \left\lparen r^{2}/L \right\rparen } \end{math} and \begin{math} F
    \mathopen{}\mathclose{ \left\lparen r \right\rparen } +
    rF^{\prime} \mathopen{}\mathclose{ \left\lparen r
\right\rparen } = O \mathopen{}\mathclose{ \left\lparen r \right\rparen } \end{math}.
Thus neither expression
has a pole at
\begin{math} r = 0 \end{math}.
Conjugating by the weight adds locally integrable terms.
Away from
the diagonal the exponential decay of \begin{math}F\end{math} absorbs the polynomial weight
ratios, so that Schur's test applies.

For the curved arc the correction
\begin{equation*}
  R \mathopen{}\mathclose{ \left\lparen L, L^{\prime} \right\rparen } = \frac{1}{4 \pi}
    \log\!\mathopen{}\mathclose{ \left\lparen 1 +
    \frac{\mathopen{}\mathclose{ \left\lparen q \mathopen{}\mathclose{ \left\lparen Y \right\rparen }
  - q \mathopen{}\mathclose{ \left\lparen Y^{\prime} \right\rparen }
    \right\rparen }^{2}}{\mathopen{}\mathclose{ \left\lparen Y + Y^{\prime}
    \right\rparen }^{2}} \right\rparen }
  - \frac{1}{4 \pi} \log\!\mathopen{}\mathclose{ \left\lparen 1 + \frac{\mathopen{}\mathclose{ \left\lparen q
    \mathopen{}\mathclose{ \left\lparen Y \right\rparen } - q
  \mathopen{}\mathclose{ \left\lparen Y^{\prime} \right\rparen }
    \right\rparen }^{2}}{\mathopen{}\mathclose{ \left\lparen Y - Y^{\prime}
    \right\rparen }^{2}} \right\rparen }
\end{equation*}
satisfies \begin{math} \mathopen{}\mathclose{ \left\lvert \partial_{L}^{i} \partial_{ L^{\prime} }^{j} R \right\rvert }
  \leq C \min \mathopen{}\mathclose{ \left\lparen L, L^{\prime} \right\rparen }^{-2}
    \mathopen{}\mathclose{ \left\lparen 1 + \mathopen{}\mathclose{ \left\lvert r \right\rvert } \right\rparen }^{N}
e^{ - c \mathopen{}\mathclose{ \left\lvert r \right\rvert } } \end{math} for \begin{math} i + j \leq 2 \end{math}, and
regular arcs reduce to a localized Hilbert transform. Choosing
\begin{math} 4 \pi b_{0} < 1 \end{math}, the squared weighted kernels of \begin{math}K\end{math}
and \begin{math} e^{ - b \sigma } \mathopen{}\mathclose{ \left\lparen \partial_{\sigma} K \right\rparen } e^{
b \sigma } -
\partial_{\sigma} K \end{math} integrate against \begin{math} L^{ 2 \pi b_{0} - 2 }\,dL \end{math}
and \begin{math} L^{ 4 \pi b_{0} - 2 }\,dL \end{math} on comparable shells (since
\begin{math} e^{ b \mathopen{}\mathclose{ \left\lparen \sigma - \eta \right\rparen } } - 1 \end{math} cancels
the simple pole), with
exponential decay off the diagonal. Finally, for localized \begin{math}H^{1}\end{math}
finite-rank operators, \begin{math} \mathopen{}\mathclose{ \left\lbrack u \otimes v, a \partial
\right\rbrack } f = - u \mathopen{}\mathclose{ \left\langle
av^{\prime} + a^{\prime} v, f \right\rangle } - au^{\prime} \mathopen{}\mathclose{ \left\langle v, f
\right\rangle } \end{math}.
\end{proof}

\subsubsection{The linearized equation}

By \eqref{spectral:shapeids} the projection onto \begin{math}\mathcal{X}\end{math} along translation
and dilation is
\begin{equation*}
  \Pi = 1 - \frac{d \otimes y}{3I} - \frac{m \otimes \zeta}{I}.
\end{equation*}
As \begin{math} Mm = 0 \end{math}, the pairings of \begin{math} - \partial_{\sigma} Mu \end{math} with
\begin{math}y\end{math} and \begin{math}\zeta\end{math}
are \begin{math}0\end{math} and \begin{math} \mathopen{}\mathclose{ \left\langle u, M\zeta^{\prime}
\right\rangle } \end{math}.
Thus the operator in
\eqref{guide:constrainedB} extends to the full space as
\begin{equation}
  \label{spectral:generator}
  B = - \partial_{\sigma} M - \frac{m \otimes M \zeta^{\prime}}{I},
  \qquad \operatorname{Dom} B = H^{1} \mathopen{}\mathclose{ \left\lparen \mathbb{R} \right\rparen }.
\end{equation}
By Lemma~\ref{spectral:contact}, \begin{math} \mathopen{}\mathclose{ \left\lvert \sigma \right\rvert } = \pi \log L + O
\mathopen{}\mathclose{ \left\lparen 1 \right\rparen } \end{math} and \begin{math} y, m, \zeta, d,
\zeta^{\prime} \end{math} and their
first derivatives are \begin{math} O \mathopen{}\mathclose{ \left\lparen e^{ - L } P
\mathopen{}\mathclose{ \left\lparen L \right\rparen }
\right\rparen } \end{math}. Thus
the factors of \begin{math} 1 - \Pi \end{math} belong to \begin{math}H^{1}\end{math} with every
fixed exponential weight. Lemma~\ref{spectral:kernel} applied to \begin{math} M \zeta^{\prime} =
\zeta^{\prime} - K
\zeta^{\prime} \end{math}
gives \begin{math} e^{ \pm b \sigma } M \zeta^{\prime} \in H^{1} \end{math} for
\begin{math} \mathopen{}\mathclose{ \left\lvert b \right\rvert } \leq b_{0} \end{math}.
The projection allows us to extend the conserved norm to the full space.

\begin{lemma}\label{spectral:group}
The operator \begin{math}B\end{math} generates a \begin{math}C_{0}\end{math}-group on
\begin{math} L^{2} \mathopen{}\mathclose{ \left\lparen \mathbb{R} \right\rparen } \end{math} that is unitary
in an equivalent Hilbert
norm, and satisfies
\begin{equation*}
  B \Pi = \Pi B = B, \qquad Bm = Bd = 0.
\end{equation*}
\end{lemma}
\begin{proof}
By Proposition~\ref{spectral:static} the following scalar product gives an equivalent norm on the
whole space,
\begin{equation*}
  \mathopen{}\mathclose{ \left\lparen u, v \right\rparen }_{E} = \mathopen{}\mathclose{ \left\langle \Pi u, M
    \Pi v \right\rangle } +
  \mathopen{}\mathclose{ \left\langle \mathopen{}\mathclose{ \left\lparen 1 - \Pi \right\rparen } u,
    \mathopen{}\mathclose{ \left\lparen 1 - \Pi \right\rparen } v \right\rangle }.
\end{equation*}
The two pairings above give \begin{math} \Pi B = B \end{math}.
Also \begin{math} Bm = 0 \end{math}
and, by \eqref{spectral:shapeids}, \begin{math} \mathopen{}\mathclose{ \left\langle M \zeta^{\prime}, d
\right\rangle } =
c_{*} I \end{math} and \begin{math} - \partial_{\sigma} Md = c_{*} m \end{math}. Hence
\begin{math} Bd = 0 \end{math} and \begin{math} B \Pi = B \end{math}.
It suffices then to check
skew-symmetry on \begin{math}\mathcal{X}\end{math}, where integration by parts and
\begin{math} Mm = 0 \end{math} give \begin{math} \mathopen{}\mathclose{ \left\langle Bu, Mv \right\rangle } =
- \mathopen{}\mathclose{ \left\langle
Mu, Bv \right\rangle } \end{math}.

Since \begin{math} B + \partial_{\sigma} \end{math} is bounded, a Neumann series makes
\begin{math} \lambda - B \end{math} onto for large real \begin{math}\lambda\end{math} of both
signs.
Thus \begin{math}B\end{math} is skew-adjoint in this scalar product and generates a
unitary group.
\end{proof}

\mleftright
\subsubsection{Absence of oscillatory modes and decay along the free arc}
The energy in Lemma~\ref{spectral:group} is conserved. To obtain decay on a fixed part of the arc we first show that
an eigenfunction can only come from translation or dilation.

\begin{theorem}\label{spectral:radiation}
The only eigenvalue of \begin{math} B \end{math} in \begin{math} L^{2}\lparen d \sigma\rparen \end{math} is zero
and \begin{math} \ker B = \operatorname{span}\{m, d\} \end{math}. In particular \begin{math} B \end{math} has no
eigenfunctions in \begin{math} \mathcal{X} \end{math}. Put \begin{math} P_{c} = \Pi \end{math}. For each
\begin{math} 0 < b \leq b_{0}/2 \end{math}, with
\begin{math} b_{0} \end{math} as in Lemma~\ref{spectral:kernel}, there are \begin{math} C, d_{b} > 0 \end{math} such that for
\begin{math} s\ge0 \end{math}
\begin{align}
 \lVert e^{-b \sigma}e^{sB}P_{c} f\rVert_{2}& \leq C e^{-d_{b} s}\lVert e^{-b \sigma}f\rVert_{2},
\label{spectral:forwarddecay}\\
 \lVert e^{ b \sigma}e^{-sB}P_{c} f\rVert_{2}& \leq C e^{-d_{b} s}\lVert e^{ b
\sigma}f\rVert_{2}.\label{spectral:backwarddecay}
\end{align}
\end{theorem}

Write the free arc on the two sides of its highest point as \begin{math} \lparen \pm l\lparen Y\rparen, Y\rparen
\end{math}, \begin{math} 0 < Y < R_{*} = y\lparen 0\rparen \end{math}. We need concavity for the profile
constructed in~\cite[Proposition~1.1]{DMW}.

\begin{lemma}\label{spectral:concavity}
We have \begin{math} l^{\prime \prime}\lparen Y\rparen < 0 \end{math} for \begin{math} 0 < Y < R_{*} \end{math}.
\end{lemma}

\begin{proof}
We follow~\cite[Lemmas~5.1 and~5.2]{QSW}. For our profile we have the second
variation inequality of Proposition~\ref{spectral:static}. We show where it enters the proof.

Put \begin{math} \Phi = \psi + c_{*}Y \end{math}. In the quadrant \begin{math} x, Y > 0 \end{math} horizontal
integration gives
\begin{equation*}
 U = - \psi_{x} = \int_{0}^{R_{*}}\!\big[G\lparen \lparen x, Y\rparen, \lparen l\lparen T\rparen, T\rparen \rparen
- G\lparen \lparen x, Y\rparen, \lparen - l\lparen T\rparen, T\rparen \rparen \big]\,dT > 0.
\end{equation*}
Thus \begin{math} l \end{math} is smooth in the open interval. For \begin{math} W = Y\psi_{x} - x\psi_{Y} +
x\psi/Y \end{math}
the equations in the quadrant are
\begin{equation*}
 - \Delta U = \frac{U}{Q}\,\delta_{\Gamma}, \qquad
 \left\lparen - \Delta + \frac{2}{Y^{2}} \right\rparen W = \frac{W}{Q}\,\delta_{\Gamma} + \frac{x}{Y} \mathbf{1}_{D}.
\end{equation*}
Here \begin{math} \delta_{\Gamma} \end{math} denotes arc length. These identities follow by differentiating
\begin{math} - \Delta\psi = \mathbf{1}_{D} \end{math} and using \begin{math} \nabla\psi = - Qn \end{math} on
\begin{math} \Gamma \end{math}.
On compact subsets of the quadrant \begin{math} U \end{math} is bounded below by a positive constant and
\begin{math} \psi \in W^{2, p}_{\mathrm{loc}} \end{math} for every finite \begin{math} p > 1 \end{math}. Testing
the first equation by
\begin{math} \eta^{2}/U \end{math} gives \begin{math} \int_{\Gamma} \eta^{2}/Q\,d \ell \leq \int|\nabla \eta|^{2}
\end{math} for
smooth tests compactly supported in the quadrant. By density the inequality holds for compactly supported \begin{math}
H^1 \end{math} functions away from \begin{math} Y = 0 \end{math} with zero trace at \begin{math} x = 0 \end{math}, since
\begin{math} Q \end{math} is bounded below on the part of the arc in question. As \begin{math} W = 0 \end{math} on
\begin{math} x = 0 \end{math}, testing the second equation by \begin{math} - \chi^{2}W_{-} \end{math} and applying this
inequality to \begin{math} \chi W_{-} \end{math} gives
\begin{equation*}
 2 \int \frac{\chi^{2} W_{-}^{2}}{Y^{2}} \leq \int W_{-}^{2}|\nabla \chi|^{2}, \qquad W_{-} = \max\{-W, 0\}.
\end{equation*}
On bounded sets \begin{math} W = O\lparen Y^{\alpha}\rparen \end{math} for \begin{math} 1/2 < \alpha < 1
\end{math} by odd reflection and
\begin{math} C^{1, \alpha} \end{math} regularity of \begin{math} \psi \end{math}. At infinity \begin{math} W =
O\lparen 1/r\rparen \end{math} since \begin{math} \Phi = O\lparen Y/r^{2}\rparen \end{math} and \begin{math}
\nabla\Phi = O\lparen r^{-2}\rparen \end{math}, \begin{math} r = |\lparen x, Y\rparen | \end{math}. The cutoffs at
\begin{math} Y = \varepsilon \end{math} and \begin{math} r = N \end{math} thus cost
\begin{math} O_{N}\lparen \varepsilon^{2 \alpha - 1}\rparen \end{math} and \begin{math} O\lparen N^{-2}\rparen
\end{math}, respectively. Letting
\begin{math} \varepsilon\downarrow0 \end{math} and then \begin{math} N \to \infty \end{math} gives \begin{math}
W\ge0 \end{math}. The strong minimum principle applied locally gives \begin{math} W > 0 \end{math} in the
quadrant. On the
right arc \begin{math} W = - A\lparen Y\rparen \lparen Y + ll^{\prime}\rparen \end{math}, where \begin{math}
A\lparen Y\rparen = U\lparen l\lparen Y\rparen, Y\rparen > 0 \end{math}. Hence \begin{math} \lparen l^{2} +
Y^{2}\rparen^{\prime} < 0 \end{math}.

Write \begin{math} G_{\pm} = G\lparen \lparen l\lparen Y\rparen, Y\rparen, \lparen \pm l\lparen T\rparen, T\rparen
\rparen \end{math} and \begin{math} J = \lparen G_{+} + G_{-} \rparen /Y \end{math}. We use
\begin{equation*}
 \lparen T - Y\rparen J_{Y}\lparen Y, T\rparen > 0\quad\lparen T \neq Y\rparen, \qquad \partial_{Y}\lparen G_{-}
/Y\rparen > 0.
\end{equation*}
For the second sign expand \begin{math} 2\pi G_{-} = \operatorname{arctanh}\lparen 2YT/\lparen \lparen l\lparen
Y\rparen + l\lparen T\rparen \rparen^{2} + Y^{2} + T^{2}\rparen \rparen \end{math} since the denominator decreases
with \begin{math} Y \end{math}. For the first sign we use the proof
of~\cite[Appendix~A, (A.1)]{QSW}. Step~I and the slice estimates in Steps~II and~III there use the symmetric
sections \begin{math} \lparen - l\lparen T\rparen, l\lparen T\rparen \rparen \end{math} and \begin{math} \lparen
l^{2} + Y^{2}\rparen^{\prime} < 0 \end{math}.
Step~IV consists of scalar inequalities for the half-plane kernel. The boundary identity used in Steps~II and~V is
\begin{math} \Phi\lparen l\lparen Y\rparen, Y\rparen /Y = c_{*} \end{math}, which holds by stationarity. In
particular, for \begin{math} Y < T \end{math}, if the derivative of \begin{math} G_{+} /Y \end{math} were
nonpositive, (A.6), (A.19), (A.17) and (A.14)
there, with \begin{math} \phi = \Phi/Y \end{math} and \begin{math} c = l\lparen Y\rparen - l\lparen T\rparen
\end{math}, would give
\begin{equation*}
 1 < 4l^{\prime}\phi_{x}\lparen l\lparen Y\rparen, Y\rparen < - l^{\prime} \left\lparen \frac{4\lparen T -
Y\rparen}c + \frac{4T}{3Y} \right\rparen < 1.
\end{equation*}

Put \begin{math} b = l - Yl^{\prime} \end{math}, \begin{math} d \mu = Yb\lparen Y\rparen \,dY \end{math}. On
either branch \begin{math} d = Ab \end{math} and \begin{math} |d \sigma| = |dY|/A \end{math}. For bounded real
\begin{math} v \end{math} take \begin{math} u = d\,v\lparen y\rparen \end{math} and write
\begin{equation*}
 g_{v}\lparen Y\rparen = - \frac{Mu}{Y} = - \frac{Ab}{Y}v\lparen Y\rparen + \int_{0}^{R_{*}} J\lparen Y, T\rparen
b\lparen T\rparen v\lparen T\rparen \,dT.
\end{equation*}
Here \begin{math} u \in L^{2} \end{math} since \begin{math} d \in L^{2} \end{math}, \begin{math} \int b = 2 \int l
< \infty \end{math}, and \begin{math} g_{v} \in L^{1}\lparen d \mu\rparen \end{math} by Cauchy--Schwarz. Since
\begin{math} u \end{math} is even
and \begin{math} \langle u, y\rangle = 2 \int v\,d \mu \end{math}, the fixed-impulse inequality
of~\cite[Corollary~8.2]{DMW}, in the form given by Proposition~\ref{spectral:static}, takes the place
of~\cite[(5.23)]{QSW}. Indeed,
\begin{equation*}
 \int v\,d \mu = 0\quad\Longrightarrow\quad
 \int vg_{v}\,d \mu = - \tfrac{1}{2}\langle u, Mu\rangle\le0.
\end{equation*}
By dilation \begin{math} g_{1} = c_{*} \end{math}. Subtracting \begin{math} v\lparen Y\rparen \end{math} inside
the integral before
differentiating, for \begin{math} v \in C^{1}_{\mathrm{loc}} \end{math} bounded we obtain
\begin{equation*}
 g_{v}^{\prime} = - \frac{Ab}{Y}v^{\prime} + \int_{0}^{R_{*}}J_{Y}\lparen Y, T\rparen b\lparen T\rparen [v\lparen
T\rparen - v\lparen Y\rparen ]\,dT.
\end{equation*}
Locally \begin{math} J + \lparen 2\pi Y\rparen^{-1} \log|Y - T| \end{math} is \begin{math} C^1 \end{math} near the
diagonal, so deletion
of \begin{math} |Y - T| < \varepsilon \end{math} costs \begin{math} O\lparen \varepsilon|\log \varepsilon|\rparen
\end{math} in the
boundary terms. Away from the diagonal \begin{math} b \end{math} is integrable.

For \begin{math} p = 1/b \end{math} horizontal integration gives \begin{math} g_{p} = 2\int_{0}^{R_{*}}G_{-}
/Y\,dT \end{math},
hence \begin{math} g_{p}^{\prime} > 0 \end{math}. The opposite branch is separated from each compact interior
subarc of the right
branch, so differentiation under this integral is immediate. Also \begin{math} p^{\prime} = Yl^{\prime
\prime}/b^{2} \end{math} is integrable.
Indeed, at the wall \begin{math} b\to1 \end{math} and \begin{math} Yl^{\prime \prime} \end{math} is bounded by
Lemma~\ref{spectral:contact}. Near the top, writing \begin{math} Y = f\lparen x\rparen \end{math} gives
\begin{math} p\lparen f\lparen x\rparen \rparen = - f^{\prime}\lparen x\rparen /\lparen f\lparen x\rparen -
xf^{\prime}\lparen x\rparen \rparen \end{math}, a \begin{math} C^1 \end{math} function down to \begin{math} x = 0
\end{math}.
Choose \begin{math} v^{\prime} = \lparen p^{\prime}\rparen_{+} \end{math} with \begin{math} \int v\,d \mu = 0
\end{math}. Both \begin{math} v \end{math}
and \begin{math} v - p \end{math} are nondecreasing. Where \begin{math} v^{\prime} = 0 \end{math} we have
\begin{math} g_{v}^{\prime}\ge0 \end{math}, and where \begin{math} v^{\prime} > 0 \end{math} we have \begin{math}
g_{v}^{\prime} \geq g_{p}^{\prime} > 0 \end{math}. If \begin{math} p^{\prime} > 0 \end{math} anywhere,
\begin{math} v \end{math} and \begin{math} g_{v} \end{math} increase strictly together on an
interval. Integrating \begin{math} \lparen v\lparen Y\rparen - v\lparen T\rparen \rparen \lparen g_{v}\lparen
Y\rparen - g_{v}\lparen T\rparen \rparen \end{math} against \begin{math} d \mu\lparen Y\rparen d \mu\lparen
T\rparen \end{math} then gives \begin{math} \int vg_{v}\,d \mu > 0 \end{math}, a contradiction. Thus \begin{math}
p^{\prime}\le0 \end{math}.
At an interior zero of \begin{math} p^{\prime} \end{math} the derivative formula would imply \begin{math}
g_{p}^{\prime}\le0 \end{math}.
This proves the lemma.
\end{proof}

\begin{proof}[Proof of Theorem~\ref{spectral:radiation}]
Suppose \begin{math} Bw = \lambda w \end{math} and put \begin{math} H = Mw \end{math}. We use the complex pairing linear
in its first argument. Even for a distributional solution \begin{math} w \in L^{2} \end{math}, \eqref{spectral:generator}
gives \begin{math} H \in H^{1} \end{math} and hence \begin{math} w \in H^{1} \end{math} by Lemma~\ref{spectral:kernel}. If
\begin{math} Bw = 0 \end{math} and \begin{math} w \in \mathcal{X} \end{math}, then \begin{math} H^{\prime} = -
\gamma m \end{math} for
a constant \begin{math} \gamma \end{math}, so \begin{math} H = - \gamma y \end{math} since \begin{math} H \in
L^{2} \end{math}. Thus \begin{math} \langle w, Mw\rangle = 0 \end{math} and \begin{math} w = 0 \end{math}.
Lemma~\ref{spectral:group} gives the asserted kernel and reduces the remaining case to \begin{math} \lambda =
i\omega \end{math}, \begin{math} \omega \in \mathbb{R}\setminus\{0\} \end{math}. Applying \begin{math} M
\end{math} to the
equation, we use \begin{math} Mm = 0 \end{math} to eliminate the translation term. This gives
\begin{equation}\label{spectral:modeeq}
 MH^{\prime} = - i\omega H, \qquad H^{\prime} + i\omega H = KH^{\prime}.
\end{equation}

Use \begin{math} s, t \end{math} for the two flow coordinates and abbreviate \begin{math} G\lparen Z\lparen
s\rparen, Z\lparen t\rparen \rparen \end{math} to
\begin{math} G\lparen s, t\rparen \end{math}. Put
\begin{equation*}
 a = - y^{\prime}/y, \qquad \mathcal{R}\lparen s, t\rparen = a\lparen s\rparen \partial_{t}G\lparen s, t\rparen +
a\lparen t\rparen \partial_{s}G\lparen s, t\rparen.
\end{equation*}
For \begin{math} F \in C_{c}^{\infty}\lparen \mathbb{R};\mathbb{C}\rparen \end{math} and \begin{math} h = F/y
\end{math} we claim
\begin{equation}\label{spectral:rigidity}
 - 2\Re \int a\overline F\, M F^{\prime}\,ds
 = \frac{1}{2}\iint \mathcal{R}\lparen s, t\rparen y\lparen s\rparen y\lparen t\rparen |h\lparen t\rparen -
h\lparen s\rparen |^{2}\,ds\,dt.
\end{equation}
Indeed, subtract \begin{math} \int mM\lparen y|h|^{2}\rparen^{\prime} = 0 \end{math} from \begin{math} 2\Re \int
m\overline h\,M\lparen yh\rparen^{\prime} \end{math}. The local terms give \begin{math} \int m^{2}|h|^{2}
\end{math}. Replacing one factor \begin{math} m \end{math}
by \begin{math} Km \end{math} and collecting terms gives
\begin{equation*}
 \iint m\lparen s\rparen G\lparen s, t\rparen \partial_{t}\big[y\lparen t\rparen |h\lparen t\rparen - h\lparen
s\rparen |^{2}\big]\,dt\,ds.
\end{equation*}
The integrals so far converge absolutely by positivity of the kernel and boundedness of \begin{math} K \end{math} on
\begin{math} L^2 \end{math}. Integrate by parts in \begin{math} t \end{math} and interchange \begin{math} s, t
\end{math} in half the integral. At the ends \begin{math} G\lparen s, t\rparen = O_{s}\lparen y\lparen t\rparen
\rparen \end{math}. In arc lengths \begin{math} r, r^{\prime} \end{math} we have \begin{math} |m\lparen s\rparen
|ds \leq dr \end{math}, \begin{math} |\partial_{t}G|dt \leq C\,dr^{\prime}/|r - r^{\prime}| \end{math} and
\begin{math} |h\lparen t\rparen - h\lparen s\rparen | \leq C_{F}|r - r^{\prime}| \end{math}. Indeed the closed arc
is chord--arc by its local
graphs and compactness, and \begin{math} h \end{math} vanishes near the contacts. These bounds justify the integration
across the diagonal.

The kernel \begin{math} \mathcal{R} \end{math} is nonnegative, and strictly positive for points on opposite open
branches. To see this, put \begin{math} Y = y\lparen s\rparen \end{math}, \begin{math} T = y\lparen t\rparen
\end{math} and \begin{math} u = - \log Y \end{math}, \begin{math} v = - \log T \end{math}. Then \begin{math}
\mathcal{R} = a\lparen s\rparen a\lparen t\rparen \lparen \partial_{u} + \partial_{v}\rparen G \end{math}.
Increase \begin{math} u, v \end{math} by \begin{math} \theta \end{math} and dilate both points by
\begin{math} e^{\theta} \end{math}. The heights are restored and the dilation leaves \begin{math} G \end{math}
unchanged. The derivative of the half-width at \begin{math} \theta = 0 \end{math} is \begin{math} b\lparen
Y\rparen = l\lparen Y\rparen - Yl^{\prime}\lparen Y\rparen \end{math}, with \begin{math} b^{\prime} = - Yl^{\prime
\prime} > 0 \end{math} by Lemma~\ref{spectral:concavity}. On one branch the derivative of
squared horizontal distance is \begin{math} 2\lparen l\lparen Y\rparen - l\lparen T\rparen \rparen \lparen
b\lparen Y\rparen - b\lparen T\rparen \rparen \le0 \end{math}. Across branches it is \begin{math} 2\lparen
l\lparen Y\rparen + l\lparen T\rparen \rparen \lparen b\lparen Y\rparen + b\lparen T\rparen \rparen > 0
\end{math}. At fixed heights \begin{math} G \end{math} decreases with this squared distance,
and \begin{math} a\lparen s\rparen a\lparen t\rparen \end{math} changes sign across branches.

We justify taking \begin{math} F = H \end{math}. Near either end let \begin{math} L = - \log y \geq L_{0} > 1 \end{math}. By
Lemma~\ref{spectral:contact}, \begin{math} |a| \asymp L \end{math} and \begin{math} |ds| \asymp |dL|/L \end{math}. Set
\begin{math} \rho = L \end{math} there and \begin{math} \rho = 1 \end{math} elsewhere. We have
\begin{equation}\label{spectral:strongweight}
 \lVert \rho Kf\rVert_{2} \leq C\lVert f\rVert_{2}.
\end{equation}
In fact, for \begin{math} L = - \log y\lparen s\rparen \end{math}, \begin{math} U = - \log y\lparen t\rparen
\end{math} on any pair of ends,
\begin{equation*}
 0 \leq G\lparen s, t\rparen \leq k\lparen L - U\rparen, \qquad k\lparen r\rparen = \lparen 2\pi\rparen^{-1}
\log\coth\lparen |r|/2\rparen.
\end{equation*}
The row and column bounds in Schur's test follow from \begin{math} L/U\le1 + |L - U|/L_{0} \end{math} and
\begin{math} \lparen 1 + |r|\rparen k \in L^{1} \end{math}. For \begin{math} L\ge2L_{0} \end{math} and
\begin{math} t \end{math} in the middle we have
\begin{math} G \leq Ce^{-L} \end{math}, and for bounded output weight we use boundedness of \begin{math} K \end{math}.

Thus \begin{math} g = KH^{\prime} \end{math} satisfies \begin{math} \rho g \in L^{2} \end{math} and \begin{math} g
\in L^{1} \end{math} since \begin{math} \rho^{-1} \in L^{2} \end{math}. Integrating \begin{math} \lparen
e^{i\omega s}H\rparen^{\prime} = e^{i\omega s}g \end{math} from the corresponding end, where \begin{math} H
\end{math} tends to zero, gives
\begin{equation*}
 L|H\lparen s\lparen L\rparen \rparen | \leq C\int_{L}^{\infty} \frac{L}{U}|U g\lparen s\lparen U\rparen \rparen
|\,\frac{dU}{U}.
\end{equation*}
In \begin{math} \log L \end{math} the right side is a one-sided convolution with \begin{math} e^{-r} \end{math},
\begin{math} r > 0 \end{math}. Hence \begin{math} \rho H \in L^{2} \end{math} and \begin{math} aH \in L^{2} \end{math}. By
cutoff and smoothing, take \begin{math} F_{j} \to H \end{math} in \begin{math} H^1 \end{math} with \begin{math}
aF_{j} \to aH \end{math} in \begin{math} L^2 \end{math}. By \eqref{spectral:modeeq} the left side of
\eqref{spectral:rigidity}
tends to zero. Fatou's lemma gives \begin{math} H\lparen s\rparen /y\lparen s\rparen = H\lparen t\rparen /y\lparen
t\rparen \end{math} for almost every opposite pair. Thus
\begin{math} H = Cy \end{math} on both branches, so \begin{math} MH^{\prime} = CMm = 0 \end{math} and
\eqref{spectral:modeeq} yields
\begin{math} H = 0 \end{math}. Equation~\eqref{spectral:generator} now gives \begin{math} w = 0 \end{math}.

It remains to prove the weighted estimates. For the forward bound put \begin{math} W = e^{-b \sigma} \end{math} and write
\begin{math} B = - \partial_{\sigma} + T \end{math}. Lemma~\ref{spectral:kernel} gives a bounded \begin{math} T \end{math}
and a compact \begin{math} C_{b} = WTW^{-1} - T \end{math}. The conjugated operator is \begin{math} B_{b} = B - b
+ C_{b} \end{math}
on \begin{math} H^1 \end{math}. The perturbation series about translations in the two spaces agree term by term after
conjugation, so \begin{math} We^{sB}f = e^{sB_{b}}Wf \end{math} if \begin{math} f, Wf \in L^{2} \end{math}. The factors of
\begin{math} 1 - \Pi \end{math} belong to \begin{math} H^1 \end{math} with either weight. Hence \begin{math}
\Pi_{b} = W\Pi W^{-1} \end{math} is bounded on \begin{math} L^2 \end{math} and commutes with \begin{math}
e^{sB_{b}} \end{math}, first
on compactly supported functions and then by density.

As in~\cite{PW}, factor \begin{math} z - B_{b} = \lparen 1 - C_{b}R\lparen z\rparen \rparen \lparen z + b -
B\rparen \end{math} with \begin{math} R\lparen z\rparen = \lparen z + b - B\rparen^{-1} \end{math}. By
Lemma~\ref{spectral:group}, \begin{math} \lVert R\lparen z\rparen \rVert \leq C/\lparen \Re z + b\rparen
\end{math} for \begin{math} \Re z > - b \end{math}. On \begin{math} \Re z \geq - b/2 \end{math}, both \begin{math}
R\lparen z\rparen \end{math} and its adjoint tend strongly
to zero at infinity, by the resolvent identity on the respective domains and density. Compactness gives
\begin{math} \lVert C_{b}R\lparen z\rparen \rVert \to0 \end{math}. Thus the resolvent is uniformly bounded there
outside a disk. Analytic Fredholm
theory~\cite[Theorem~VI.14]{RS} gives a meromorphic resolvent on \begin{math} \Re z > - b \end{math} with finitely many
poles in \begin{math} \Re z \geq - b/2 \end{math}.

For compactly supported smooth \begin{math} f, g \end{math} and large \begin{math} \Re z \end{math}, the Laplace
transform gives
\begin{equation}\label{spectral:projectedresolvent}
 \langle\lparen z - B_{b}\rparen^{-1}\Pi_{b} f, g\rangle
 = \langle\lparen z - B\rparen^{-1}\Pi W^{-1} f, Wg\rangle.
\end{equation}
The identity continues meromorphically to \begin{math} \Re z > 0 \end{math}, where the right side is analytic. At
\begin{math} z = i\omega + \mu \end{math} it is \begin{math} O_{f, g}\lparen \mu^{-1}\rparen \end{math} and its product with
\begin{math} \mu \end{math} tends to zero as \begin{math} \mu\downarrow0 \end{math}. Indeed, by the spectral theorem
in the energy product, \begin{math} \mu\lparen i\omega + \mu - B\rparen^{-1}\Pi \end{math} converges strongly to
the projection onto
the \begin{math} i\omega \end{math} eigenspace in \begin{math} \mathcal{X} \end{math}, which is zero for every real
\begin{math} \omega \end{math}. A pole of the projected resolvent would be detected by some such pair \begin{math}
f, g \end{math} by density. Thus on \begin{math} \Pi_{b} L^{2} \end{math} the resolvent is regular throughout
\begin{math} \Re z\ge0 \end{math}. It is uniformly bounded on \begin{math} \Re z \geq - d \end{math} for some
\begin{math} 0 < d < b/2 \end{math} by the bound outside the disk and compactness inside. The Gearhart--Pr\"uss
theorem~\cite{Gearhart,Pruss}
gives \begin{math} \lVert e^{sB_{b}}\Pi_{b}\rVert \leq C e^{-d_{b} s} \end{math} for \begin{math} s\ge0
\end{math}. This proves
\eqref{spectral:forwarddecay}. Applying the same argument to \begin{math} -B \end{math} and \begin{math} W^{-1}
\end{math} gives \eqref{spectral:backwarddecay}.
\end{proof}

\noindent\textbf{Remark.} On \begin{math} \mathcal{X} \end{math}, with the scalar product of
Lemma~\ref{spectral:group}, the spectrum of \begin{math} -iB \end{math} is the whole real line and
is purely absolutely continuous. The decay on a fixed part of the arc requires no weight on the
initial data. More precisely, for \begin{math} 0 < b \leq b_{0}/2 \end{math} let
\begin{math} Jf = e^{-b\lvert \sigma\rvert}f \end{math}. Then for every
\begin{math} f \in \mathcal{X} \end{math}
\begin{equation*}
  \int_{\mathbb{R}} \lVert J e^{sB}f\rVert_{2}^{2}\,ds \leq C_{b}\lVert f\rVert_{2}^{2},
  \qquad
  \lVert J e^{sB}f\rVert_{2} \longrightarrow 0
  \quad\text{as } \lvert s\rvert \longrightarrow \infty.
\end{equation*}

We use the same scalar product on \begin{math} \mathcal{X} \end{math} in taking the adjoint of
\begin{math} J:\mathcal{X}\to L^{2} \end{math}. For \begin{math} v=J^{*}g \end{math},
\begin{math} Mv-e^{-b\lvert \sigma\rvert}g \end{math} is a linear combination of
\begin{math} y,\zeta \end{math} with coefficients bounded by \begin{math} C\lVert g\rVert_{2} \end{math}.
Writing \begin{math} v=Mv+Kv \end{math} and using the decay of \begin{math} y,\zeta \end{math}
and Lemma~\ref{spectral:kernel}, we get
\begin{math} \lVert e^{b\lvert \sigma\rvert}v\rVert_{2}\leq C_{b}\lVert g\rVert_{2} \end{math}.
Thus \eqref{spectral:forwarddecay} and \eqref{spectral:backwarddecay} give
\begin{equation*}
  \lVert J e^{sB}J^{*}\rVert_{2\to 2} \leq C_{b}e^{-d_{b}\lvert s\rvert}.
\end{equation*}
This proves the limit on the range of \begin{math} J^{*} \end{math}, which is dense in
\begin{math} \mathcal{X} \end{math} since \begin{math} J \end{math} is one-to-one. By unitarity the
limit holds for all \begin{math} f\in\mathcal{X} \end{math}. For the integral estimate
put \begin{math} \lparen Sf\rparen\lparen s\rparen=Je^{sB}f \end{math} on
\begin{math} [-T,T] \end{math}. The kernel of \begin{math} SS^{*} \end{math} is
\begin{math} Je^{(s-t)B}J^{*} \end{math}, so Young's inequality bounds
\begin{math} \lVert S\rVert^{2}=\lVert SS^{*}\rVert \end{math} independently of \begin{math} T \end{math}.

For \begin{math} f=J^{*}g\ne 0 \end{math} the correlation
\begin{math} \lparen e^{sB}f,f\rparen_{E}=\langle Je^{sB}J^{*}g,g\rangle \end{math}
decays exponentially in both time directions. By Fourier inversion the spectral measure of
\begin{math} f \end{math} for \begin{math} -iB \end{math} has a real analytic density. Its integral is
\begin{math} \lVert f\rVert_{E}^{2}>0 \end{math}, so it cannot vanish on any open interval.
Thus the support is \begin{math} \mathbb{R} \end{math}. The spectral projection of any Lebesgue null set vanishes on
the range of \begin{math} J^{*} \end{math} and hence on \begin{math} \mathcal{X} \end{math}.
\mleftrightrestore
\subsubsection{A perturbation of the transport speed}
On the moving arc the speed in \begin{math}\sigma\end{math} differs slightly from one.
To see why we need more than Theorem~\ref{spectral:radiation}, consider the
two integral formulas for the unperturbed equation.

For \begin{math} u_{\tau} = Bu + P_{c}F \end{math} in \begin{math}\mathcal{X}\end{math},
Duhamel's formula with zero terminal term at
infinity in \eqref{spectral:backwarddecay}, or with initial data at
\begin{math}\tau_{0}\end{math} in \eqref{spectral:forwarddecay}, gives respectively
\begin{align}
  u \mathopen{}\mathclose{ \left\lparen \tau \right\rparen } & = - \int_{\tau}^{\infty} e^{ -
    \mathopen{}\mathclose{ \left\lparen s - \tau
    \right\rparen } B } P_{c} F
  \mathopen{}\mathclose{ \left\lparen s \right\rparen } \,ds, \label{spectral:future}\\
  u \mathopen{}\mathclose{ \left\lparen \tau \right\rparen } & = e^{ \mathopen{}\mathclose{ \left\lparen \tau
    - \tau_{0} \right\rparen } B } P_{c} u_{0}
  + \int_{ \tau_{0} }^{\tau} e^{ \mathopen{}\mathclose{ \left\lparen \tau - s \right\rparen } B } P_{c} F
    \mathopen{}\mathclose{ \left\lparen s \right\rparen } \,ds.
  \label{spectral:causal}
\end{align}
A change of tangential speed contributes
\begin{math} a \mathopen{}\mathclose{ \left\lparen \tau, \sigma \right\rparen } u_{\sigma} \end{math}.
Treating it as a source in
either formula would cost one derivative.
We shall instead estimate its
contribution to the derivative of a quadratic form.
\begin{proposition}\label{spectral:lyapunov}
On the range of \begin{math}P_{c}\end{math} in either weighted space, there exists a bounded
coercive quadratic form \begin{math}E\end{math} for the corresponding stable time direction such
that, if the equation includes an additional term \begin{math} P_{c} \mathopen{}\mathclose{ \left\lparen a
\mathopen{}\mathclose{ \left\lparen \tau, \sigma
\right\rparen } u_{\sigma} + F \right\rparen } \end{math} with \begin{math}a\end{math} real and taken small
enough in \begin{math} L_{\tau}^{\infty} C_{\sigma}^{ 1, \alpha } \end{math}, then
\begin{equation*}
  E^{\prime} \mathopen{}\mathclose{ \left\lparen \tau \right\rparen } + cE \mathopen{}\mathclose{ \left\lparen
    \tau \right\rparen } \leq C \mathopen{}\mathclose{ \left\lVert WF
  \mathopen{}\mathclose{ \left\lparen \tau \right\rparen } \right\rVert }_{2}^{2},
\end{equation*}
where \begin{math}W\end{math} is the corresponding exponential weight.
No time derivative of
\begin{math}a\end{math} is required.
\end{proposition}
\begin{proof}
Take time increasing in the direction of decay and write
\begin{math} Q = WP_{c} W^{-1} \end{math}, \begin{math} P = 1 - Q \end{math}. On
\begin{math}QL^{2}\end{math} we may subtract \begin{math}rP\end{math},
\begin{math} r > 0 \end{math}, from the generator without changing the equation. By
Theorem~\ref{spectral:radiation} the resulting group \begin{math} U \mathopen{}\mathclose{ \left\lparen t
\right\rparen } \end{math}
satisfies \begin{math} \mathopen{}\mathclose{ \left\lVert U \mathopen{}\mathclose{ \left\lparen t
\right\rparen } \right\rVert } \leq Ce^{ - ct } \end{math}
for \begin{math} t \geq 0 \end{math}.
Denote its generator by \begin{math}A\end{math} and put
\begin{equation*}
  A = \nu \partial_{\sigma} + C - b, \qquad \nu = \pm1, \qquad
  H = \int_{0}^{\infty} U \mathopen{}\mathclose{ \left\lparen t \right\rparen }^{*} U
    \mathopen{}\mathclose{ \left\lparen t \right\rparen } \,dt.
\end{equation*}
In fact, for \begin{math} 0 \leq t \leq 1 \end{math} we have
\begin{math} \mathopen{}\mathclose{ \left\lVert f \right\rVert }_{2} \leq C \mathopen{}\mathclose{ \left\lVert
U \mathopen{}\mathclose{ \left\lparen t \right\rparen } f
\right\rVert }_{2} \end{math}
since \begin{math} U \mathopen{}\mathclose{ \left\lparen - t \right\rparen } \end{math} is uniformly bounded
there.
It follows that
\begin{equation*}
  c \mathopen{}\mathclose{ \left\lVert f \right\rVert }_{2}^{2}
  \leq \int_{0}^{1} \mathopen{}\mathclose{ \left\lVert U \mathopen{}\mathclose{ \left\lparen t \right\rparen }
    f \right\rVert }_{2}^{2}\,dt
  \leq \mathopen{}\mathclose{ \left\langle Hf, f \right\rangle }
  \leq C \mathopen{}\mathclose{ \left\lVert f \right\rVert }_{2}^{2} \int_{0}^{\infty} e^{ -2ct }\,dt.
\end{equation*}
This defines \begin{math}H\end{math} by its quadratic form.
The integral over \begin{math} t \geq T \end{math} has
operator norm \begin{math} O \mathopen{}\mathclose{ \left\lparen e^{ -2cT } \right\rparen } \end{math}. For
\begin{math} f \in
\operatorname{Dom} A \end{math} we get
\begin{equation*}
  2 \Re \mathopen{}\mathclose{ \left\langle Af, Hf \right\rangle }
  = \int_{0}^{\infty} \frac{d}{dt} \mathopen{}\mathclose{ \left\lVert U \mathopen{}\mathclose{ \left\lparen t
    \right\rparen } f \right\rVert }_{2}^{2}\,dt
  = - \mathopen{}\mathclose{ \left\lVert f \right\rVert }_{2}^{2}.
\end{equation*}

We want to bound the contribution of the transport term using only \begin{math}
\mathopen{}\mathclose{ \left\lVert f \right\rVert }_{2} \end{math}.
Fix \begin{math}\tau\end{math} and set
\begin{equation*}
  D_{s} = a \mathopen{}\mathclose{ \left\lparen \tau, \sigma + \nu s \right\rparen } \partial_{\sigma}.
\end{equation*}
This translation of the coefficient cancels the unbounded part of the
commutator.
Indeed \begin{math} \partial_{s}D_{s} = \mathopen{}\mathclose{ \left\lbrack
\nu\partial_{\sigma}, D_{s} \right\rbrack } \end{math}
and consequently
\begin{align*}
  \frac{d}{ds} \mathopen{}\mathclose{ \left\lparen U \mathopen{}\mathclose{ \left\lparen t - s \right\rparen }
    D_{s}U \mathopen{}\mathclose{ \left\lparen s \right\rparen } f
    \right\rparen }
  & = U \mathopen{}\mathclose{ \left\lparen t - s \right\rparen } \mathopen{}\mathclose{ \left\lparen
    \partial_{s}D_{s} - \mathopen{}\mathclose{ \left\lbrack A, D_{s}
    \right\rbrack } \right\rparen } U \mathopen{}\mathclose{ \left\lparen s \right\rparen } f\\
  & = - U \mathopen{}\mathclose{ \left\lparen t - s \right\rparen } \mathopen{}\mathclose{ \left\lbrack C,
    D_{s} \right\rbrack } U \mathopen{}\mathclose{ \left\lparen s \right\rparen } f.
\end{align*}
Integrating from \begin{math}0\end{math} to \begin{math}t\end{math} we obtain
\begin{equation*}
  U \mathopen{}\mathclose{ \left\lparen t \right\rparen } D_{0} f = D_{t} U
    \mathopen{}\mathclose{ \left\lparen t \right\rparen } f + \int_{0}^{t} U
    \mathopen{}\mathclose{ \left\lparen t - s \right\rparen } \mathopen{}\mathclose{ \left\lbrack
  C, D_{s} \right\rbrack } U \mathopen{}\mathclose{ \left\lparen s \right\rparen } f\,ds
\end{equation*}
first for regular \begin{math}f\end{math} and then by approximation on \begin{math} \operatorname{Dom} A \end{math}.
Since \begin{math}a\end{math} is real, integration by parts gives
\begin{equation*}
  \Re \mathopen{}\mathclose{ \left\langle D_{t}U \mathopen{}\mathclose{ \left\lparen t \right\rparen } f, U
    \mathopen{}\mathclose{ \left\lparen t \right\rparen } f \right\rangle }
  = - \frac{1}{2} \int a_{\sigma} \mathopen{}\mathclose{ \left\lparen \tau, \sigma + \nu t \right\rparen }
  \mathopen{}\mathclose{ \left\lvert U \mathopen{}\mathclose{ \left\lparen t \right\rparen } f
    \right\rvert }^{2}\,d \sigma.
\end{equation*}
In the remaining scalar product we apply \eqref{spectral:commutator} to \begin{math} U
\mathopen{}\mathclose{ \left\lparen t - s
\right\rparen } \end{math}, \begin{math} U \mathopen{}\mathclose{ \left\lparen s \right\rparen } \end{math}
and \begin{math} U
\mathopen{}\mathclose{ \left\lparen t \right\rparen } \end{math}.
Together they give \begin{math} C e^{-c
\mathopen{}\mathclose{ \left\lparen t - s
\right\rparen } } e^{ -cs } e^{ -ct } = C e^{ -2ct } \end{math}.
This bound is independent of \begin{math}s\end{math}, and integration in this variable contributes only the
length of the interval.
We obtain
\begin{align*}
  \mathopen{}\mathclose{ \left\lvert \Re \mathopen{}\mathclose{ \left\langle a\partial_{\sigma}f, Hf
    \right\rangle } \right\rvert }
  & \leq C \mathopen{}\mathclose{ \left\lVert a \right\rVert }_{ C^{ 1, \alpha } }
  \mathopen{}\mathclose{ \left\lVert f \right\rVert }_{2}^{2}
  \int_{0}^{\infty} \mathopen{}\mathclose{ \left\lparen 1 + t \right\rparen } e^{ -2ct }\,dt\\
  & \leq C \mathopen{}\mathclose{ \left\lVert a \right\rVert }_{ C^{ 1, \alpha } }
  \mathopen{}\mathclose{ \left\lVert f \right\rVert }_{2}^{2}.
\end{align*}
By density this holds for \begin{math} f \in H^{1} \end{math}.

For \begin{math} f = Wu = Qf \end{math} we have
\begin{equation*}
  WP_{c} \mathopen{}\mathclose{ \left\lparen a u_{\sigma} \right\rparen } = a \partial_{\sigma} f - P
    \mathopen{}\mathclose{ \left\lparen a \partial_{\sigma}
  f \right\rparen } - \mathopen{}\mathclose{ \left\lparen \log W \right\rparen }^{\prime} Q
    \mathopen{}\mathclose{ \left\lparen af \right\rparen }.
\end{equation*}
In the term containing \begin{math}P\end{math} we transfer the derivative to the dual factors, which
belong to \begin{math}H^{1}\end{math}.
The last two terms are then each bounded in norm by \begin{math} C
\mathopen{}\mathclose{ \left\lVert a \right\rVert }_{ C^{1} } \mathopen{}\mathclose{ \left\lVert f
\right\rVert }_{2} \end{math}.
Hence for
\begin{math} E = \mathopen{}\mathclose{ \left\langle Hf, f \right\rangle } \end{math} we obtain
\begin{equation*}
  E^{\prime} \leq - \mathopen{}\mathclose{ \left\lparen 1 - C \mathopen{}\mathclose{ \left\lVert a
    \right\rVert }_{ C^{ 1, \alpha } } \right\rparen }
  \mathopen{}\mathclose{ \left\lVert f \right\rVert }_{2}^{2} + C \mathopen{}\mathclose{ \left\lVert f
  \right\rVert }_{2} \mathopen{}\mathclose{ \left\lVert WF \right\rVert }_{2}.
\end{equation*}
Choose \begin{math} \mathopen{}\mathclose{ \left\lVert a \right\rVert }_{ C^{ 1, \alpha } } \end{math} so
small that the coefficient
in parentheses is at least \begin{math}3/4\end{math}.
By Young's inequality the last term is bounded by
\begin{math} \frac{1}{4} \mathopen{}\mathclose{ \left\lVert f \right\rVert }_{2}^{2}
  + C \mathopen{}\mathclose{ \left\lVert WF \right\rVert }_{2}^{2} \end{math}.
We use \begin{math} E \leq C \mathopen{}\mathclose{ \left\lVert f \right\rVert }_{2}^{2} \end{math} to conclude.
\end{proof}

At \begin{math} Y = \rho \end{math}, Lemma~\ref{spectral:contact} gives
\begin{math} W^{ \pm1 } \leq CL^{ \pi b } \end{math} for
\begin{math} W = e^{ - b \sigma } \end{math}.
Each ratio between opposite ends costs
\begin{math} CL^{ 2 \pi b } \end{math}.
We use at most four between the front, main arc and rear.
Taking \begin{math} 0 < b < \min \mathopen{}\mathclose{ \left\lbrace b_{0}/2, 1/
\mathopen{}\mathclose{ \left\lparen 32 \pi \right\rparen }
\right\rbrace } \end{math}
leaves \begin{math} L^{ - 1/2 + 8 \pi b } \leq L^{ - 1/4 } \end{math}.

\subsection{The axisymmetric kernel and the approximate patch}
\label{refpatch:section}

Of the two errors in \eqref{guide:curvature}, the change of kernel alters the
normal velocity and the change of frame forces an outflow.
We must correct
the arc and open the rear at the same time.

To construct \begin{math}F_{h}\end{math} we use the area coordinates
\begin{math} \mathopen{}\mathclose{ \left\lparen X, Y \right\rparen } \end{math} of Section~\ref{sec:scheme},
writing the singular part
of the kernel in \begin{math} x = \mathopen{}\mathclose{ \left\lparen r - R \right\rparen } /\delta \end{math}. For
\begin{math} P = \mathopen{}\mathclose{ \left\lparen X, Y \right\rparen } \end{math} and
\begin{math} P^{\prime} = \mathopen{}\mathclose{ \left\lparen X^{\prime}, Y^{\prime} \right\rparen } \end{math} in
\eqref{refpatch:ringoperator} put
\begin{equation*}
  d_{\pm}^{2} = \mathopen{}\mathclose{ \left\lparen x - x^{\prime} \right\rparen }^{2} +
    \mathopen{}\mathclose{ \left\lparen Y \pm Y^{\prime}
    \right\rparen }^{2}, \quad
  t_{\pm} = h^{2} d_{\pm}^{2}/ \mathopen{}\mathclose{ \left\lparen \mu \mu^{\prime} \right\rparen }, \quad
  F \mathopen{}\mathclose{ \left\lparen t \right\rparen } = \int_{0}^{\pi} \frac{\cos \theta}{\sqrt{t + 2
    \mathopen{}\mathclose{ \left\lparen 1 - \cos
  \theta \right\rparen } }}\,d \theta.
\end{equation*}
The symmetric kernel of \begin{math}\mathcal{G}_{h}\end{math} with respect to
\begin{math}dX^{\prime}\,dY^{\prime}\end{math} is
\begin{equation}
  \label{refpatch:angularkernel}
  G_{h} \mathopen{}\mathclose{ \left\lparen P, P^{\prime} \right\rparen } = \frac{\sqrt{\mu \mu^{\prime}}}{2
    \pi} \mathopen{}\mathclose{ \left\lbrace F
  \mathopen{}\mathclose{ \left\lparen t_{-} \right\rparen } - F \mathopen{}\mathclose{ \left\lparen t_{+}
    \right\rparen } \right\rbrace },
\end{equation}
which reduces to the half-plane Green function \begin{math}G\end{math} when
\begin{math} h = 0 \end{math}.
By the scalar bounds of~\cite[Lemma~3.4]{GMT} and
\cite[Lemma~2.1]{LJ},
\begin{equation*}
  0 < -F^{\prime} \mathopen{}\mathclose{ \left\lparen s \right\rparen }, \qquad
    \mathopen{}\mathclose{ \left\lvert F^{ \mathopen{}\mathclose{ \left\lparen k \right\rparen } }
    \mathopen{}\mathclose{ \left\lparen s \right\rparen } \right\rvert } \leq C_{k} s^{ -k }
      \mathopen{}\mathclose{ \left\lparen 1 + s \right\rparen }^{ -3/2 }
  \qquad \mathopen{}\mathclose{ \left\lparen s > 0, \ k \geq 1 \right\rparen },
\end{equation*}
so for separated points we have \begin{math} F \mathopen{}\mathclose{ \left\lparen t_{-} \right\rparen } - F
\mathopen{}\mathclose{ \left\lparen t_{+}
\right\rparen } =
\mathopen{}\mathclose{ \left\lparen t_{+} - t_{-} \right\rparen } \int_{0}^{1}
\mathopen{}\mathclose{ \left\lbrack - F^{\prime} \mathopen{}\mathclose{ \left\lparen t_{-} +
\theta \mathopen{}\mathclose{ \left\lparen t_{+} -
t_{-} \right\rparen } \right\rparen } \right\rbrack } \,d \theta \end{math} with \begin{math} t_{+} - t_{-} = 4h^{2}
YY^{\prime}/ \mathopen{}\mathclose{ \left\lparen \mu \mu^{\prime} \right\rparen } \end{math}.

\subsubsection{Kernel comparison and derivatives}\label{angular-kernel:section}
The logarithmic singularity of the ring kernel is the same as that of the planar
kernel after a change of horizontal coordinate.
To estimate the remainder, put
\begin{math} \mathcal{R}_{\mathrm{ang}} \lparen t \rparen = F \lparen t \rparen + \tfrac{1}{2} \log t - \lparen
\log 8 - 2 \rparen \end{math}.
Differentiating the convergent series of~\cite[Lemma~3.1]{GS} term by term gives,
for \begin{math} 0 < t \leq 1 \end{math} and a constant \begin{math}c_{1}\end{math},
\begin{equation}
  \label{angular-kernel:expansion}
  \mathcal{R}_{\mathrm{ang}} \mathopen{}\mathclose{ \left\lparen t \right\rparen } = c_{1} t - \tfrac{3}{32}
    t \log t + \mathcal{R}_{2}
  \mathopen{}\mathclose{ \left\lparen t \right\rparen },
\end{equation}
where \begin{math} \mathopen{}\mathclose{ \left\lvert \mathcal{R}_{2}^{ \mathopen{}\mathclose{ \left\lparen j
\right\rparen } } \mathopen{}\mathclose{ \left\lparen t
\right\rparen } \right\rvert }
  \leq C t^{ 2 - j } \log \mathopen{}\mathclose{ \left\lparen e/t \right\rparen } \end{math} for \begin{math}
    j = 0, 1, 2 \end{math}, and
\begin{math} \mathopen{}\mathclose{ \left\lvert \mathcal{R}_{2}^{ \mathopen{}\mathclose{ \left\lparen j
\right\rparen } } \mathopen{}\mathclose{ \left\lparen t
\right\rparen } \right\rvert } \leq
C_{j} t^{ 2 - j } \end{math} for \begin{math} j \geq 3 \end{math}.
In particular, \begin{math}
\mathopen{}\mathclose{ \left\lvert
\mathcal{R}_{\mathrm{ang}}^{\prime} \mathopen{}\mathclose{ \left\lparen t \right\rparen } \right\rvert } \leq
C \log \mathopen{}\mathclose{ \left\lparen
e/t \right\rparen } \end{math}
and \begin{math} \mathopen{}\mathclose{ \left\lvert \mathcal{R}_{\mathrm{ang}}^{
\mathopen{}\mathclose{ \left\lparen j \right\rparen } } \mathopen{}\mathclose{ \left\lparen
t \right\rparen }
\right\rvert } \leq C_{j} t^{ 1 - j } \end{math} for \begin{math} j \geq 2 \end{math}.
We also differentiate the kernel by moving the two points together.
\begin{lemma}\label{refpatch:kernel}
For all points \begin{math} P = \mathopen{}\mathclose{ \left\lparen X, Y \right\rparen } \end{math} and
\begin{math} P^{\prime} = \mathopen{}\mathclose{ \left\lparen X^{\prime}, Y^{\prime} \right\rparen }
\end{math} of the physical
half-plane,
\begin{equation*}
  0 \leq G_{h} \mathopen{}\mathclose{ \left\lparen P, P^{\prime} \right\rparen } \leq \frac{\sqrt{\mu
    \mu^{\prime}}}{4 \pi}
  \log \frac{\mathopen{}\mathclose{ \left\lparen x - x^{\prime} \right\rparen }^{2} +
    \mathopen{}\mathclose{ \left\lparen Y + Y^{\prime}
    \right\rparen }^{2}}{\mathopen{}\mathclose{ \left\lparen x -
  x^{\prime} \right\rparen }^{2} + \mathopen{}\mathclose{ \left\lparen Y - Y^{\prime} \right\rparen }^{2}}.
\end{equation*}
If both radii are at most \begin{math}R\end{math}, the right-hand side is at most \begin{math} \sqrt{\mu
\mu^{\prime}} G \mathopen{}\mathclose{ \left\lparen P, P^{\prime} \right\rparen } \end{math} in canonical coordinates.

For the remaining assertions take both points in a fixed body box and \begin{math}h\end{math}
small, so that \begin{math} \mu, \mu^{\prime} \end{math} are bounded above and away from zero and
\begin{math} t_{\pm} \leq 1 \end{math}. Here
\begin{math} G_{h} = \mathopen{}\mathclose{ \left\lparen 1 + O \mathopen{}\mathclose{ \left\lparen h
\right\rparen } \right\rparen } G \end{math} uniformly up to
\begin{math} Y = 0 \end{math} and the contact points.
Write \begin{math} Q = P^{\prime} \end{math}
with height \begin{math} Z = Y^{\prime} \end{math}, \begin{math} M = \sqrt{\mu
\mu^{\prime}} \end{math} and
\begin{math}Q^{*}\end{math} for the reflection of \begin{math}Q\end{math}.
With distances
\begin{math}d_{\pm}\end{math} in meridional \begin{math} \mathopen{}\mathclose{ \left\lparen x, Y
\right\rparen } \end{math}
coordinates we have
\begin{equation}
  \label{angular-kernel:split}
  G_{h} \mathopen{}\mathclose{ \left\lparen P, Q \right\rparen } = M \mathopen{}\mathclose{ \left\lparen P, Q
    \right\rparen } G^{ \mathopen{}\mathclose{ \left\lparen x
    \right\rparen } } \mathopen{}\mathclose{ \left\lparen P, Q \right\rparen } +
  R_{ \mathrm{ang}, h } \mathopen{}\mathclose{ \left\lparen P, Q \right\rparen },
  \qquad G^{ \mathopen{}\mathclose{ \left\lparen x \right\rparen } } = \frac{1}{4 \pi} \log
    \frac{d_{+}^{2}}{d_{-}^{2}},
\end{equation}
where \begin{math} R_{ \mathrm{ang}, h } = \mathcal{E}_{h} \mathopen{}\mathclose{ \left\lparen P, Q
\right\rparen } - \mathcal{E}_{h}
\mathopen{}\mathclose{ \left\lparen P, Q^{*} \right\rparen } \end{math} and \begin{math} \mathcal{E}_{h} = M
\mathcal{R}_{\mathrm{ang}}
\mathopen{}\mathclose{ \left\lparen h^{2} d_{-}^{2}/M^{2} \right\rparen } /
\mathopen{}\mathclose{ \left\lparen 2 \pi \right\rparen } \end{math}. On
either branch, with
\begin{math}d\end{math} its meridional distance, the spatial derivatives in the canonical chart
satisfy, also after any fixed number of \begin{math} h \partial_{h} \end{math} derivatives,
\begin{equation}
  \label{angular-kernel:derivatives}
  \mathopen{}\mathclose{ \left\lvert \nabla^{k} \mathcal{E}_{h} \right\rvert }
  \leq C_{k} \begin{cases}
  h^{2} d^{ 2 - k } \log \mathopen{}\mathclose{ \left\lparen e/ \mathopen{}\mathclose{ \left\lparen hd
    \right\rparen } \right\rparen }, &0 \leq k \leq 2, \\
  h^{2} d^{ 2 - k }, &k \geq 3.
\end{cases}
\end{equation}
For \begin{math} D = \mathopen{}\mathclose{ \left\lvert x - x^{\prime} \right\rvert } \geq 2 \max
\mathopen{}\mathclose{ \left\lparen Y, Z
\right\rparen } \end{math}
and integers \begin{math} i, j, k \geq 0 \end{math} we have
\begin{equation}
  \label{angular-kernel:wall}
  \mathopen{}\mathclose{ \left\lvert \partial_{ x, x^{\prime} }^{k} \partial_{Y}^{i} \partial_{Z}^{j} R_{
    \mathrm{ang}, h
  } \right\rvert }
  \leq C_{ kij } h^{2}
  \frac{Y^{ \mathopen{}\mathclose{ \left\lparen 1 - i \right\rparen }_{+} } Z^{
    \mathopen{}\mathclose{ \left\lparen 1 - j \right\rparen }_{+} }}{D^{ k
    + \mathopen{}\mathclose{ \left\lparen i -
  1 \right\rparen }_{+} + \mathopen{}\mathclose{ \left\lparen j - 1 \right\rparen }_{+} }}
  \log \frac{e}{hD}.
\end{equation}
Here \begin{math} q_{+} = \max \mathopen{}\mathclose{ \left\lparen q, 0 \right\rparen } \end{math}. The
leading nonsmooth term of the
direct branch is
\begin{equation}
  \label{angular-kernel:principal}
  - \frac{3h^{2}}{64 \pi M \mathopen{}\mathclose{ \left\lparen P, Q \right\rparen } } d_{-}^{2} \log d_{-}^{2}.
\end{equation}
\end{lemma}

\begin{proof}
Setting \begin{math} \Phi = \sqrt{\mu}\,u \end{math} converts \begin{math} - \operatorname{div}
\mathopen{}\mathclose{ \left\lparen \mu^{-1} \nabla \Phi \right\rparen } = \mu f \end{math} into \begin{math}
\mathopen{}\mathclose{ \left\lparen - \Delta + 3h^{2}/
\mathopen{}\mathclose{ \left\lparen 4 \mu^{2} \right\rparen } \right\rparen } u = \mu^{ 3/2 } f \end{math}
with zero boundary value on the
axis.
Positivity and Dirichlet domain monotonicity give the global bound.
Also \begin{math} X -
X^{\prime} = \mathopen{}\mathclose{ \left\lparen x - x^{\prime} \right\rparen } \mathopen{}\mathclose{
\left\lparen \mu +
\mu^{\prime} \right\rparen } /2 \end{math}, so if both radii are at most
\begin{math}R\end{math} the canonical horizontal distance is smaller.

In the fixed box we substitute \eqref{angular-kernel:expansion} into \eqref{refpatch:angularkernel}. The
factor \begin{math}h^{2}/M^{2}\end{math} cancels in the logarithmic difference, giving
\eqref{angular-kernel:split}.
For the direct branch the contribution of \begin{math} t \log t \end{math} is
\begin{equation*}
  - \frac{3h^{2}d_{-}^{2}}{64\pi M}
  \mathopen{}\mathclose{ \left\lparen \log d_{-}^{2} + \log \frac{h^{2}}{M^{2}} \right\rparen }.
\end{equation*}
The second logarithm is smooth in the points.
This gives
\eqref{angular-kernel:principal}.

For the relative error up to the wall it is important to keep the
difference of the two remainders.
Since \begin{math} t_{-} \leq t_{+} \leq Ch^{2} \end{math},
\begin{align*}
  \mathopen{}\mathclose{ \left\lvert \mathcal{R}_{\mathrm{ang}} \mathopen{}\mathclose{ \left\lparen t_{-}
    \right\rparen }
  -\mathcal{R}_{\mathrm{ang}} \mathopen{}\mathclose{ \left\lparen t_{+} \right\rparen } \right\rvert }
  & \leq \sup_{0 < t \leq Ch^{2}}
  t \mathopen{}\mathclose{ \left\lvert \mathcal{R}_{\mathrm{ang}}^{\prime}
    \mathopen{}\mathclose{ \left\lparen t \right\rparen } \right\rvert }
  \int_{t_{-}}^{t_{+}} \frac{dt}{t}\\
  & \leq C h^{2} \log \mathopen{}\mathclose{ \left\lparen e/h \right\rparen } \log \frac{d_{+}^{2}}{d_{-}^{2}}.
\end{align*}
To compare \begin{math} G^{ \mathopen{}\mathclose{ \left\lparen x \right\rparen } } \end{math} with
\begin{math}G\end{math},
write the last logarithm as
\begin{math} \log \mathopen{}\mathclose{ \left\lparen 1 + 4YZ/d_{-}^{2} \right\rparen } \end{math}. Replacing
\begin{math} x -
x^{\prime} \end{math} by \begin{math} X - X^{\prime} \end{math}
changes \begin{math}d_{-}^{2}\end{math} by a relative \begin{math} O \mathopen{}\mathclose{ \left\lparen h
\right\rparen } \end{math}. Since
\begin{math} u/\mathopen{}\mathclose{ \left\lparen 1 + u \right\rparen } \leq \log
\mathopen{}\mathclose{ \left\lparen 1 + u \right\rparen } \end{math}
for \begin{math} u \geq 0 \end{math}, the same relative bound holds
for the logarithm, even as one of the heights tends to zero. Together
with \begin{math} M = 1 + O \mathopen{}\mathclose{ \left\lparen h \right\rparen } \end{math} this gives the comparison.

Apply the chain rule to \begin{math} t = h^{2} d^{2}/M^{2} \end{math}.
In meridional coordinates
\begin{math}d^{2}\end{math} is quadratic, and each derivative of a smooth metric factor costs
\begin{math} O \mathopen{}\mathclose{ \left\lparen h \right\rparen } \end{math}.
The third and higher derivatives of
\begin{math} d^{2} \log d^{2} \end{math} are
\begin{math} O_{k} \mathopen{}\mathclose{ \left\lparen d^{ 2 - k } \right\rparen } \end{math}.
If a
derivative hits a metric factor
instead, the extra factor \begin{math}hd\end{math} absorbs a remaining logarithm.
The canonical
change of coordinates has the same bounds, also under \begin{math} h \partial_{h} \end{math},
since \begin{math} x - x^{\prime} = 2 \mathopen{}\mathclose{ \left\lparen X - X^{\prime} \right\rparen } /
\mathopen{}\mathclose{ \left\lparen \mu +
\mu^{\prime} \right\rparen } \end{math}.
This proves \eqref{angular-kernel:derivatives}.
The difference
vanishes at each wall \begin{math} Y = 0 \end{math} and \begin{math} Z = 0 \end{math}. Integrate
once in each height in which no derivative has been taken, using
\begin{math} d_{\pm} \sim D \end{math} on the resulting segments.
This gives
\eqref{angular-kernel:wall}.
For separated wake points approaching the axis we use the full
difference in \eqref{refpatch:angularkernel} and the scalar bounds following it.
\end{proof}

On rescaled graphs these bounds take the following form.
\begin{remark}\label{rem:ring-lift}
On a graph of size \begin{math}\ell\end{math} about \begin{math}P_{c}\end{math} in a fixed box
away from the axis, freezing the coefficient of \eqref{angular-kernel:split} at
\begin{math} \mu \mathopen{}\mathclose{ \left\lparen P_{c} \right\rparen } \end{math} costs a relative
\begin{math} O \mathopen{}\mathclose{ \left\lparen h \ell \right\rparen } \end{math}, also for scaled
derivatives.
The horizontal
change of variable has the same variation.
At distance \begin{math}\ell\end{math} the angular
remainder is \begin{math} O \mathopen{}\mathclose{ \left\lparen h^{2} \ell^{2} \log
\mathopen{}\mathclose{ \left\lparen e/ \mathopen{}\mathclose{ \left\lparen h \ell
\right\rparen } \right\rparen }
\right\rparen } \end{math}, with derivatives as in \eqref{angular-kernel:derivatives}.

The term \eqref{angular-kernel:principal} gains two derivatives over the logarithm.
Its third
tangential derivative on a \begin{math}C^{3}\end{math} arc is a principal value.
At order four
we integrate the finite part of \begin{math} \mathopen{}\mathclose{ \left\lparen y - s \right\rparen }^{-2}
\end{math} once by parts
and apply Lemma~\ref{prelim:cauchy}(i).
At this order we take both graphs in
\begin{math}H^{4}\end{math} on the enlarged chart.
We retain their fourth derivatives in the
estimate.
For instance, the restriction of a smooth potential to \begin{math} X = g
\mathopen{}\mathclose{ \left\lparen Y
\right\rparen } \end{math}
has the term \begin{math} F_{X}g^{ \mathopen{}\mathclose{ \left\lparen 4 \right\rparen } } \end{math}, with
bounded coefficient.
For separated image
terms \eqref{angular-kernel:wall} retains both height factors.
\end{remark}

To estimate the error on the planar lobe, take \begin{math} S = \mathbf{1}_{D} \end{math} in
\begin{math} \mathopen{}\mathclose{ \left\lparen x, Y \right\rparen } \end{math}.
The factor \begin{math}\mu^{2}\end{math} below
cancels the jump in the
leading source when
we compare the two stream functions across the boundary.
\begin{lemma}\label{refpatch:calibration}
Let \begin{math} L_{h}^{x} = - \Delta + \mathopen{}\mathclose{ \left\lparen h/\mu \right\rparen }
\partial_{x} \end{math} and set
\begin{math} e_{h} = \Phi_{h} \mathopen{}\mathclose{ \left\lbrack S \right\rbrack } - c_{*} Y - \mu^{2} \psi
\end{math}.
On nested
fixed reflected boxes around the main body,
\begin{equation}
  \label{refpatch:calibrated}
  L_{h}^{x} e_{h} = 3h \mu \psi_{x}, \qquad \mathopen{}\mathclose{ \left\lvert e_{h} \right\rvert } \leq ChY,
  \qquad \mathopen{}\mathclose{ \left\lVert e_{h} \right\rVert }_{ C^{ 2, \alpha } } \leq C_{\alpha} h.
\end{equation}
After subtracting the constant horizontal velocity at either contact point, the error in the
normal velocity on the free arc is \begin{math} O \mathopen{}\mathclose{ \left\lparen hY \right\rparen }
\end{math}, and the same bound
holds after one scaled derivative at the evaluation point.
\end{lemma}
\begin{proof}
Direct computation gives \begin{math} L_{h}^{x} \Phi_{h} \mathopen{}\mathclose{ \left\lbrack S
\right\rbrack } = \mu^{2} S \end{math},
\begin{math} L_{h}^{x} Y = 0 \end{math}, and \begin{math} L_{h}^{x} \mathopen{}\mathclose{ \left\lparen
\mu^{2} \psi \right\rparen } =
\mu^{2} S -
3h \mu \psi_{x} \end{math}. Lemma~\ref{refpatch:kernel} and \begin{math} GS \leq CY \end{math}
imply \begin{math} \mathopen{}\mathclose{ \left\lvert e_{h} \right\rvert } \leq ChY \end{math}.
Interior Schauder
estimates yield \eqref{refpatch:calibrated}, as the odd reflection of
\begin{math}\psi_{x}\end{math} is \begin{math}C^{\alpha}\end{math} (\begin{math} \alpha < 1
\end{math})~\cite{KRYZ}.
The \begin{math}C^{2}\end{math} bound gives \begin{math} \mathopen{}\mathclose{ \left\lvert \nabla e_{h}
\mathopen{}\mathclose{ \left\lparen x, Y
\right\rparen } - \nabla e_{h} \mathopen{}\mathclose{ \left\lparen x_{P}, 0 \right\rparen } \right\rvert } \leq
ChY \end{math} (and one scaled
derivative) on \begin{math} \mathopen{}\mathclose{ \left\lvert x - x_{P} \right\rvert } \leq CY/L_{Y}
\end{math}, as the
velocity of \begin{math} \mu^{2} \psi \end{math} is tangent to \begin{math}\Gamma\end{math} and
\begin{math} e_{ h, x } \mathopen{}\mathclose{ \left\lparen x, 0 \right\rparen } = 0 \end{math} by oddness.
\end{proof}

\begin{math} Q = YL_{Y} \mathopen{}\mathclose{ \left\lparen 1 + O \mathopen{}\mathclose{ \left\lparen 1/L_{Y}
\right\rparen } \right\rparen } /\pi \end{math} with
\begin{math} L_{Y} = \log \mathopen{}\mathclose{ \left\lparen e/Y \right\rparen } \end{math} and
\begin{math} X = X_{P} + O \mathopen{}\mathclose{ \left\lparen Y/L_{Y} \right\rparen } \end{math} by
Lemma~\ref{spectral:contact}. We
recall from Proposition~\ref{spectral:static} that
\begin{equation}
  \label{refpatch:gapuse}
  \mathopen{}\mathclose{ \left\langle Mu, u \right\rangle } \geq c \mathopen{}\mathclose{ \left\lVert u
    \right\rVert }_{2}^{2},
  \qquad \mathopen{}\mathclose{ \left\langle Y, u \right\rangle } = \mathopen{}\mathclose{ \left\langle \zeta,
    u \right\rangle } = 0.
\end{equation}
To solve the stationary boundary equation in
\begin{math} C \mathopen{}\mathclose{ \left\lparen \overline{\Gamma} \right\rparen } \end{math}, we invert
\begin{math} M = I - K \end{math} jointly with the two modulation constraints.

\begin{lemma}\label{refpatch:c0inverse}
The operator \begin{math}K\end{math} is compact on
\begin{math} C \mathopen{}\mathclose{ \left\lparen \overline{\Gamma} \right\rparen } \end{math} and satisfies
\begin{equation*}
  \sup_{ P:\,Y \mathopen{}\mathclose{ \left\lparen P \right\rparen } = Y } \int_{\Gamma} G
    \mathopen{}\mathclose{ \left\lparen P, P^{\prime}
    \right\rparen } \,d \sigma
  \mathopen{}\mathclose{ \left\lparen P^{\prime} \right\rparen } \leq C/L_{Y}.
\end{equation*}
The map
\begin{equation*}
  \mathopen{}\mathclose{ \left\lparen u, a, \xi_{\mathrm{st}} \right\rparen } \longmapsto
  \mathopen{}\mathclose{ \left\lparen Mu + aY + \xi_{\mathrm{st}} \zeta, \mathopen{}\mathclose{ \left\langle
    Y, u \right\rangle }, \mathopen{}\mathclose{ \left\langle \zeta,
  u \right\rangle } \right\rparen }
\end{equation*}
is an isomorphism on \begin{math} C \mathopen{}\mathclose{ \left\lparen \overline{\Gamma} \right\rparen }
\times \mathbb{R}^{2} \end{math}.
For zero constraints, its inverse satisfies
\begin{equation}
  \label{refpatch:c0bound}
  \mathopen{}\mathclose{ \left\lVert u \right\rVert }_{\infty} + \mathopen{}\mathclose{ \left\lvert a \right\rvert } +
  \mathopen{}\mathclose{ \left\lvert \xi_{\mathrm{st}} \right\rvert } \leq C \mathopen{}\mathclose{ \left\lVert j
  \right\rVert }_{\infty},
  \quad Mu + aY + \xi_{\mathrm{st}} \zeta = j,
  \quad u \mathopen{}\mathclose{ \left\lparen P_{\mathrm{front/rear}} \right\rparen } = j
    \mathopen{}\mathclose{ \left\lparen P_{\mathrm{front/rear}}
    \right\rparen }.
\end{equation}
The same bound holds after both contacts are truncated at height \begin{math}\rho\end{math},
uniformly as \begin{math} \rho \downarrow 0 \end{math}.
\end{lemma}
\begin{proof}
Integrate the estimate in Lemma~\ref{prelim:shells}(i) against
\begin{math} dS/\mathopen{}\mathclose{ \left\lparen SL_{S} \right\rparen } \end{math}.
We obtain
\begin{equation*}
  \sup_{ Y \mathopen{}\mathclose{ \left\lparen P \right\rparen } = Y }\int_{\Gamma}G
    \mathopen{}\mathclose{ \left\lparen P, P^{\prime} \right\rparen }
    \,d \sigma \mathopen{}\mathclose{ \left\lparen P^{\prime} \right\rparen }
  \leq \frac{C}{L_{Y}}.
\end{equation*}
In particular the functions \begin{math}Ku\end{math}, for \begin{math} \mathopen{}\mathclose{ \left\lVert u
\right\rVert }_{\infty}\leq1 \end{math},
tend uniformly to zero at the two endpoints.
On a closed interior arc
the integral over an arc of radius \begin{math}s\end{math} about the point of evaluation
is \begin{math} O \mathopen{}\mathclose{ \left\lparen s \log \mathopen{}\mathclose{ \left\lparen e/s
\right\rparen } \right\rparen } \end{math} by the
logarithmic singularity.
For the remaining
integral we use continuity away from the diagonal and the vanishing
of the kernel to first order in the source height at the contacts.
This gives equicontinuity, and hence compactness by Arzel\`a--Ascoli.

With \begin{math}I\end{math} in place of \begin{math}M\end{math} the two moment equations determine
\begin{math}a\end{math}
and \begin{math}\xi_{\mathrm{st}}\end{math} by the Gram matrix of \begin{math} Y, \zeta \end{math}.
Thus the full
map is Fredholm of index zero.
For a solution of the homogeneous problem,
\begin{equation*}
  u = Ku - aY - \xi_{\mathrm{st}}\zeta = O \mathopen{}\mathclose{ \left\lparen 1/L_{Y} \right\rparen }.
\end{equation*}
This suffices for \begin{math} u \in L^{2} \mathopen{}\mathclose{ \left\lparen d \sigma \right\rparen }
\end{math} since near each endpoint
\begin{equation*}
  \int_{0}^{s} \frac{dY}{YL_{Y}^{3}} = \frac{1}{2L_{s}^{2}}.
\end{equation*}
Pairing the first equation with \begin{math}u\end{math} gives
\begin{math} \mathopen{}\mathclose{ \left\langle Mu, u \right\rangle } = 0 \end{math} by the two constraints.
Hence \eqref{refpatch:gapuse} gives \begin{math} u = 0 \end{math}, and then
\begin{math} a = \xi_{\mathrm{st}} = 0 \end{math}.
Evaluating the inhomogeneous equation at
the endpoints proves the last assertion of \eqref{refpatch:c0bound}.

The compactness argument above only used a bound on the density.
In particular \begin{math}K\end{math} maps the unit ball of \begin{math}L^{\infty}\end{math} into a relatively
compact subset of \begin{math} C \mathopen{}\mathclose{ \left\lparen \overline{\Gamma} \right\rparen }
\end{math}.
The same Fredholm argument
therefore gives a bounded inverse on \begin{math} L^{\infty} \times \mathbb{R}^{2} \end{math}.
For either a smooth cutoff \begin{math}\chi_{\rho}\end{math} or
\begin{math} \chi_{\rho} = \mathbf{1}_{ \mathopen{}\mathclose{ \left\lbrace Y \geq \rho \right\rbrace } }
\end{math}, the shell estimate gives
\begin{equation*}
  \mathopen{}\mathclose{ \left\lVert K - \chi_{\rho}K\chi_{\rho} \right\rVert }_{L^{\infty} \to L^{\infty}}
  \leq C/L_{\rho}.
\end{equation*}
The omitted parts of the two moments are \begin{math} O \mathopen{}\mathclose{ \left\lparen \rho
\right\rparen } \end{math}.
Thus the norm
of the perturbation tends to zero, and the Neumann series gives
a uniform bound on the inverse.
\end{proof}

Near the front the inverse retains a factor of height up to a logarithmic loss.
Indeed, if \begin{math} \lVert j\rVert_{\infty} \leq Ch \end{math} and
\begin{math} j \mathopen{}\mathclose{ \left\lparen Y \right\rparen } = O \mathopen{}\mathclose{ \left\lparen
hY \right\rparen } \end{math} near the front
contact point
(with the corresponding scaled \begin{math} C^{ 1, \alpha } \end{math} bounds), then the solution
of Lemma~\ref{refpatch:c0inverse} satisfies
\begin{equation}\label{refpatch:heightgain}
  \mathopen{}\mathclose{ \left\lvert u \mathopen{}\mathclose{ \left\lparen Y \right\rparen } \right\rvert } + Y
    \mathopen{}\mathclose{ \left\lvert u_{Y} \mathopen{}\mathclose{ \left\lparen Y
    \right\rparen } \right\rvert }
  \leq C_{p} hY L_{Y}^{p}, \qquad p > 1.
\end{equation}
To see this, separate the integral into the following parts.
On \begin{math} Y < Y_{*} \end{math}, the separated arc, the rear contact, and
\begin{math} aY + \xi_{\mathrm{st}} \zeta \end{math} contribute
\begin{math} O \mathopen{}\mathclose{ \left\lparen hY \right\rparen } \end{math}.
In the norm \begin{math}
\sup \mathopen{}\mathclose{ \left\lvert u
\right\rvert } /
\mathopen{}\mathclose{ \left\lparen YL_{Y}^{p} \right\rparen } \end{math}, Lemma~\ref{prelim:shells}(i) shows that
\begin{math} Y \ll S < Y_{*} \end{math} contributes at most \begin{math} Y \int_{Y}^{ Y_{*} }
L_{S}^{ p - 1 }\,dS/S \leq YL_{Y}^{p}/p \end{math}.
The geometric errors and the other shells
contribute at most \begin{math} C_{p}/L_{ Y_{*} } \end{math}. Choosing
\begin{math} 1/p + C_{p}/L_{ Y_{*} } < 1 \end{math} leads to a contraction agreeing with the
bounded solution.
Applying Lemma~\ref{prelim:cauchy}(i) on nested doubled shells yields the scaled
derivative bound with constant \begin{math}C/L_{Y}\end{math}.

\subsubsection{The stationary boundary}

Positive divergence precludes a closed stationary patch.
We continue the arc past the rear
section, starting with a streamline of prescribed flux \begin{math}J_{0}\end{math}.
Once the arc
is found, the divergence theorem gives its flux \begin{math}J_{h}\end{math}
(Proposition~\ref{refpatch:reference}).

\paragraph{The base curve and its extensions.}
We put \begin{math} L = \log \mathopen{}\mathclose{ \left\lparen e/h \right\rparen } \end{math},
\begin{math} \epsilon_{L} = \log L/L \end{math}, and, for \begin{math}\lambda/h\end{math} in a
small fixed interval about \begin{math}3c_{*}/4\end{math}, set
\begin{equation*}
  \beta_{0} = 2 \lambda - hc_{*}, \qquad J_{0} = \beta_{0} \mathopen{}\mathclose{ \left\lvert D \right\rvert }, \qquad
  \rho = \gamma \sqrt{J_{0}}, \qquad r_{J}^{2} \log \mathopen{}\mathclose{ \left\lparen e/r_{J}
    \right\rparen } /\pi = J_{0}.
\end{equation*}
Fix \begin{math} \gamma > 0 \end{math} small.
Thus \begin{math} \rho \sim \sqrt{h} \end{math} and
\begin{math} r_{J} \sim \sqrt{h/L} \end{math}.
Starting at \begin{math} Y = \rho \end{math} on the
front we follow \begin{math} \partial D \end{math} up to a fixed rear subarc.
There we take the
graph \begin{math} \psi = - J_{0} \chi_{R} \end{math} over \begin{math} \partial D \end{math}, with
\begin{math}\chi_{R}\end{math} increasing smoothly from zero to one, and follow the outgoing
branch of
\begin{equation}
  \label{refpatch:rearlevel}
  \psi = - J_{0}
\end{equation}
for a fixed length \begin{math} 3 \ell \end{math} beyond \begin{math} X = - d_{*} \end{math}.
Indeed, near the rear contact Lemma~\ref{spectral:contact} gives in the angular region
\begin{equation*}
  \mathopen{}\mathclose{ \left\lvert \nabla \psi \right\rvert } \sim \mathopen{}\mathclose{ \left\lparen
    \mathopen{}\mathclose{ \left\lvert X + 1 \right\rvert } +
  Y \right\rparen } L_{ \mathopen{}\mathclose{ \left\lvert X + 1
  \right\rvert } + Y }, \qquad
  \mathopen{}\mathclose{ \left\lvert X + 1 \right\rvert } Y \log \frac{e}{\mathopen{}\mathclose{ \left\lvert X
    + 1 \right\rvert } + Y} \sim J_{0}.
\end{equation*}
We use a different graph on each side of the contact.
Write \begin{math}d\end{math} for the distance to
the contact and \begin{math} L_{d} = \log \mathopen{}\mathclose{ \left\lparen e/d \right\rparen } \end{math}
nearby, extending
the latter as a bounded positive function elsewhere.
On the incoming arc \begin{math} \mathopen{}\mathclose{ \left\lvert
\psi_{X} \right\rvert } \sim YL_{Y} \end{math} allows us to solve for \begin{math}X\end{math}.
On the
outgoing arc \begin{math} \mathopen{}\mathclose{ \left\lvert \psi_{Y} \right\rvert } \sim dL_{d} \end{math}
allows us to solve
for \begin{math}Y\end{math}.
The graphs overlap at fixed angles at distance of order \begin{math}r_{J}\end{math} from the contact.

Farther down the outgoing arc we use the wall kernel formula.
For \begin{math} X < - 1 \end{math} it shows
that \begin{math} \partial_{Y} G_{0} \mathbf{1}_{D} \mathopen{}\mathclose{ \left\lparen X, 0 \right\rparen }
\end{math} increases
strictly to \begin{math}c_{*}\end{math}, so \begin{math} \psi_{Y} \mathopen{}\mathclose{ \left\lparen X, 0
\right\rparen } < 0
\end{math}.
On fixed intervals away from the contact the implicit function theorem now gives the height
\begin{math} J_{0}/ \mathopen{}\mathclose{ \left\lvert \psi_{Y} \mathopen{}\mathclose{ \left\lparen X, 0
\right\rparen } \right\rvert } + O \mathopen{}\mathclose{ \left\lparen
J_{0}^{2} \right\rparen } \end{math}.

We cut \begin{math}\Gamma_{0}\end{math} at distances comparable to \begin{math}\rho\end{math} on
either side of the rear contact.
This divides the curve into the main arc \begin{math}H\end{math}, the
transition \begin{math}C\end{math} and the outgoing arc \begin{math}O\end{math}.
Writing \begin{math} Q
= \mathopen{}\mathclose{ \left\lvert \nabla \psi \right\rvert } \end{math} and \begin{math} ds = d \ell_{
\Gamma_{0} }/Q
\end{math}, we obtain from the two graphs
\begin{equation*}
  T_{H} + T_{O} \leq C \log L, \quad T_{C} \leq C \log L/L,
  \qquad Q_{H} \geq c \rho L, \quad Q_{C} \geq c \rho \sqrt{L}, \quad Q_{O} \sim d L_{d}.
\end{equation*}
On the front streamline \begin{math} X = g_{0} \mathopen{}\mathclose{ \left\lparen Y \right\rparen }
\end{math} we use the projected speed
\begin{equation*}
  Q_{Y} = \mathopen{}\mathclose{ \left\lvert \frac{dY}{ds} \right\rvert }
  = \frac{Q}{\sqrt{1 + \mathopen{}\mathclose{ \left\lparen g_{0}^{\prime} \right\rparen }^{2}}} =
    \mathopen{}\mathclose{ \left\lvert \psi_{X} \right\rvert }.
\end{equation*}
With the positive orientation a horizontal displacement \begin{math}d\end{math} therefore sweeps out
area \begin{math} d\, dY = Q_{Y}d\, ds \end{math}.
Near the front we take horizontal transverse lines. On
\begin{math}O\end{math}, where the height is a function of \begin{math}X\end{math}, we take vertical
ones.
The signed distance \begin{math}\eta\end{math} along each line is measured from
\begin{math}\Gamma_{0}\end{math}, positive inwards.
Integrating the Jacobian of \begin{math}
\mathopen{}\mathclose{ \left\lparen s, \eta
\right\rparen } \end{math} along the line gives our area coordinate.
Writing \begin{math} P
\mathopen{}\mathclose{ \left\lparen
s, \eta \right\rparen } \end{math} for the point on the line, we set
\begin{equation*}
  z \mathopen{}\mathclose{ \left\lparen s, \eta \right\rparen } = \int_{0}^{\eta}
  \mathopen{}\mathclose{ \left\lvert \det \mathopen{}\mathclose{ \left\lparen \partial_{s}P
    \mathopen{}\mathclose{ \left\lparen s, t \right\rparen }, \partial_{t}P
    \mathopen{}\mathclose{ \left\lparen s, t \right\rparen } \right\rparen } \right\rvert } \,dt,
  \qquad u = - z.
\end{equation*}
Then \begin{math} dX\,dY = ds\,dz \end{math} and \begin{math}u\end{math} is positive outwards. Since
\begin{math} \mathopen{}\mathclose{ \left\lvert \partial_{s}P \mathopen{}\mathclose{ \left\lparen s, 0
\right\rparen } \right\rvert } = Q \end{math},
transversality gives
\begin{math} \mathopen{}\mathclose{ \left\lvert \eta \right\rvert } \leq C \mathopen{}\mathclose{ \left\lvert
u \right\rvert } /Q \end{math}
for the displacements considered below.

On the bend the normal displacement is \begin{math} O \mathopen{}\mathclose{ \left\lparen \epsilon_{L}r_{J}
\right\rparen }
\end{math}.
It lies
in a tube of width a fixed small multiple of \begin{math}r_{J}\end{math}.
On the outgoing
side it is \begin{math} O \mathopen{}\mathclose{ \left\lparen
\epsilon_{L}J_{0}/\mathopen{}\mathclose{ \left\lparen dL_{d} \right\rparen }
\right\rparen } \end{math}, smaller than the height
of the base graph.
We can thus interpolate the transverse lines on the
overlaps and use a single coordinate \begin{math} \mathopen{}\mathclose{ \left\lparen s, z \right\rparen }
\end{math} along the curve.
We fix
the integration coordinate at the joins before taking variations.

We close the outgoing base graph down to \begin{math} Y = 0 \end{math} over a fixed interval with
height and slope \begin{math} O \mathopen{}\mathclose{ \left\lparen h \right\rparen } \end{math} beyond its
endpoint.
At that endpoint
extend its height correction by a fifth-order Hestenes/Seeley extension~\cite{Hestenes},
multiplied by a fixed cutoff supported where the base graph has height
\begin{math} \geq ch \end{math}.
At the front use the following fixed extension in the horizontal
projection, with the planar graph as the base.
If \begin{math} d \mathopen{}\mathclose{ \left\lparen Y
\right\rparen } \end{math} is
the horizontal correction at \begin{math} Y \geq \rho \end{math}, set
\begin{math} A_{0} = d \mathopen{}\mathclose{ \left\lparen \rho \right\rparen } \end{math} and
\begin{equation}
  \label{refpatch:front-extension}
  \mathopen{}\mathclose{ \left\lparen \mathcal{E}_{\mathrm{f}} d \right\rparen }
    \mathopen{}\mathclose{ \left\lparen \rho - t \right\rparen }
  = A_{0} + \zeta \mathopen{}\mathclose{ \left\lparen t/\rho \right\rparen } \sum_{ j = 1 }^{6} c_{j}
    \mathopen{}\mathclose{ \left\lbrace d
    \mathopen{}\mathclose{ \left\lparen \rho + jt \right\rparen } -
  A_{0} \right\rbrace },
  \qquad \sum_{ j = 1 }^{6} c_{j} \mathopen{}\mathclose{ \left\lparen - j \right\rparen }^{k} = 1 \quad
    \mathopen{}\mathclose{ \left\lparen 0 \leq k
    \leq 5 \right\rparen }.
\end{equation}
Here \begin{math} \zeta = 1 \end{math} near zero and
\begin{math} \zeta \mathopen{}\mathclose{ \left\lparen s \right\rparen } = 0 \end{math} for \begin{math} s
\geq 1/12 \end{math}. The
reflected arguments are then in the enlarged retained chart.
The moment conditions match the
derivatives through order five for smooth data.
Both extensions are bounded on
\begin{math}C^{0}\end{math} and in the scaled \begin{math} W^{ j, p } \end{math} norms for
\begin{math} 1 \leq j \leq 4 \end{math}, \begin{math} p > 1 \end{math}, and
\begin{math}\mathcal{E}_{\mathrm{f}}\end{math} is also bounded through scaled
\begin{math}H^{5}\end{math}.
We include both extensions in the source indicator
\begin{math} \mathbf{1}_{ D \mathopen{}\mathclose{ \left\lparen u \right\rparen } } \end{math}, so the operator
\eqref{refpatch:front-extension} is fixed before solving for \begin{math}u\end{math}. Its
retained part is \begin{math} D \mathopen{}\mathclose{ \left\lparen u \right\rparen } \cap
\mathopen{}\mathclose{ \left\lbrace X > - d_{*}
\right\rbrace } \end{math}.
The closing part stays strictly beyond the outflow section.
Its residual satisfies
\begin{equation}
  \label{refpatch:outerdefect}
  \mathopen{}\mathclose{ \left\lVert S_{O} \right\rVert }_{\mathrm{TV}} \leq ChL^{N},
  \qquad \mathopen{}\mathclose{ \left\lvert \mathopen{}\mathclose{ \left\langle S_{O}, Y \right\rangle }
    \right\rvert } \leq Ch^{2} L^{N}.
\end{equation}
Indeed its height and slope are \begin{math} O \mathopen{}\mathclose{ \left\lparen hP
\mathopen{}\mathclose{ \left\lparen L \right\rparen }
\right\rparen } \end{math} after
the local graph equation implies the outgoing jets.
The induced field on the separated interior is
\begin{math} O \mathopen{}\mathclose{ \left\lparen h^{2} P \mathopen{}\mathclose{ \left\lparen L
\right\rparen } \right\rparen } \end{math} by reflection.

\paragraph{The nonlinear equation.}
Set \begin{math} a = v - c_{*} \end{math} and \begin{math} \beta = 2 \lambda - hv \end{math}, and
define
\begin{equation*}
  \mathcal{H} \mathopen{}\mathclose{ \left\lparen P \right\rparen } = \mathcal{G}_{h} \mathbf{1}_{ D
    \mathopen{}\mathclose{ \left\lparen u
    \right\rparen } } \mathopen{}\mathclose{ \left\lparen P \right\rparen }
  - vY -
  \mathopen{}\mathclose{ \left\lparen hv/2 + \xi_{\mathrm{st}} \right\rparen } XY,
  \qquad V = \nabla^{\perp} \mathcal{H} + \tfrac{1}{2} \beta P.
\end{equation*}
Let \begin{math} Z_{u} \mathopen{}\mathclose{ \left\lparen s \right\rparen } \end{math} be the area graph and
\begin{math} \Gamma_{u} \mathopen{}\mathclose{ \left\lbrack 0, s \right\rbrack } \end{math} the arc from the
front point on
\begin{math} Y = 0 \end{math}, through the front extension, to
\begin{math} Z_{u} \mathopen{}\mathclose{ \left\lparen s \right\rparen } \end{math}.
We define
\begin{align}
  \mathcal{F}_{ h, \lambda } \mathopen{}\mathclose{ \left\lparen u, a, \xi_{\mathrm{st}} \right\rparen }
  & = \mathopen{}\mathclose{ \left\lparen \mathcal{F}^{ \mathopen{}\mathclose{ \left\lparen 1 \right\rparen }
    } \mathopen{}\mathclose{ \left\lparen s \right\rparen },
    \mathcal{F}^{ \mathopen{}\mathclose{ \left\lparen 2 \right\rparen }
  }, \mathcal{F}^{ \mathopen{}\mathclose{ \left\lparen 3 \right\rparen } } \right\rparen },
  \label{refpatch:nonlinear-map}\\
  \mathcal{F}^{ \mathopen{}\mathclose{ \left\lparen 1 \right\rparen } } \mathopen{}\mathclose{ \left\lparen s
    \right\rparen } & = -\mathcal{H} \mathopen{}\mathclose{ \left\lparen Z_{u}
  \mathopen{}\mathclose{ \left\lparen s \right\rparen } \right\rparen } - \frac{\beta}{2}
  \int_{ \Gamma_{u} \mathopen{}\mathclose{ \left\lbrack 0, s \right\rbrack } }
    \mathopen{}\mathclose{ \left\lparen X\,dY - Y\,dX \right\rparen }, \notag\\
  \mathcal{F}^{ \mathopen{}\mathclose{ \left\lparen 2 \right\rparen } } & = \int_{ D
    \mathopen{}\mathclose{ \left\lparen u \right\rparen } \cap
    \mathopen{}\mathclose{ \left\lbrace X > - d_{*} \right\rbrace } } Y
  - I_{*}, \qquad
  \mathcal{F}^{ \mathopen{}\mathclose{ \left\lparen 3 \right\rparen } } = \int_{ D
    \mathopen{}\mathclose{ \left\lparen u \right\rparen } \cap
    \mathopen{}\mathclose{ \left\lbrace X > - d_{*} \right\rbrace }
  } XY.\notag
\end{align}
The first component is the negative primitive of
\begin{math} \iota_{V} \mathopen{}\mathclose{ \left\lparen dX \wedge dY \right\rparen } \end{math}, with its
value on the symmetry line
zero.
On the front extension evaluate the line integral on the base plus the signed area swept by
the extension.
This defines the same primitive for continuous area graphs.
In the main coordinate
this identity is
\begin{equation}
  \label{refpatch:cartan}
  \alpha_{V}|_{ z = - u } = A \mathopen{}\mathclose{ \left\lparen s, 0 \right\rparen } \,ds + d \mathcal{B}
    \mathopen{}\mathclose{ \left\lparen s, - u
  \mathopen{}\mathclose{ \left\lparen s \right\rparen } \right\rparen } + \beta u
    \mathopen{}\mathclose{ \left\lparen s \right\rparen } \,ds,
  \quad \mathcal{B} \mathopen{}\mathclose{ \left\lparen s, z \right\rparen } = \int_{0}^{z} \alpha_{V}
    \mathopen{}\mathclose{ \left\lparen \partial_{z}
    \right\rparen }
  \mathopen{}\mathclose{ \left\lparen s, w \right\rparen } \,dw,
\end{equation}
where \begin{math} \alpha_{V} = \iota_{V} \mathopen{}\mathclose{ \left\lparen dX \wedge dY \right\rparen }
\end{math} and \begin{math} A
\mathopen{}\mathclose{ \left\lparen s, 0 \right\rparen } = \alpha_{V} \mathopen{}\mathclose{ \left\lparen
\partial_{s} \right\rparen } \mathopen{}\mathclose{ \left\lparen s, 0
\right\rparen } \end{math}. In
particular no derivatives of \begin{math}u\end{math} enter the primitive, and we solve
\begin{math} \mathcal{F}_{ h, \lambda } = 0 \end{math} on \begin{math} H \cup C \cup O \end{math},
with a single continuous graph across the two joins.
Since the primitive vanishes both on the wall
and at the first section, this imposes zero total flux through the front extension.
No separate
equation prescribes the flux at \begin{math} X = - d_{*} \end{math}.

For the contraction take \begin{math}\chi_{H}\end{math} equal to one up to the rear overlap on
\begin{math}H\end{math}, decreasing from one to zero between the incoming heights
\begin{math} 2 \rho \end{math} and \begin{math} 5 \rho/4 \end{math}, and zero thereafter. In
particular the section \begin{math} Y = \rho \end{math} and an enlarged neighborhood of it have
the smaller weight.
Set \begin{math} \varpi = \epsilon_{L} + \mathopen{}\mathclose{ \left\lparen 1 -
\epsilon_{L} \right\rparen } \chi_{H} \end{math}. We
use the Banach space \begin{math} C \mathopen{}\mathclose{ \left\lparen H \cup C \cup O \right\rparen }
\times \mathbb{R}^{2} \end{math}
with norm \begin{math} \mathopen{}\mathclose{ \left\lVert \mathopen{}\mathclose{ \left\lparen u, a, \xi
\right\rparen } \right\rVert }_{*} = \mathopen{}\mathclose{ \left\lVert
u/\varpi \right\rVert }_{\infty}
  + \mathopen{}\mathclose{ \left\lvert a \right\rvert } + \mathopen{}\mathclose{ \left\lvert \xi
    \right\rvert } \end{math}.
Use the same range norm, with its last two entries the two moments.
In particular any solution in
a ball of radius \begin{math} C_{0} h \end{math} has
\begin{equation}
  \label{refpatch:ball}
  \mathopen{}\mathclose{ \left\lVert u_{H} \right\rVert }_{\infty} + \mathopen{}\mathclose{ \left\lvert a
    \right\rvert } +
    \mathopen{}\mathclose{ \left\lvert \xi_{\mathrm{st}} \right\rvert } \leq C_{0} h,
  \quad \mathopen{}\mathclose{ \left\lVert u \right\rVert }_{\infty} \leq C_{0} \epsilon_{L} h
  \quad\text{where } \chi_{H} = 0.
\end{equation}
The part of the rear overlap where \begin{math}\chi_{H}\end{math} varies can use the larger
displacement \begin{math} O \mathopen{}\mathclose{ \left\lparen h/Q \right\rparen } \end{math}; here
\begin{math} Y \sim \rho \end{math} and \begin{math} Q \sim \rho L \end{math}, so this is
\begin{math} o \mathopen{}\mathclose{ \left\lparen r_{J} \right\rparen } \end{math}.

We can now solve for the joined stationary arc.
\begin{lemma}\label{lem:stationary}
For fixed \begin{math} h, \lambda \end{math} as above and \begin{math}C_{0}\end{math}
sufficiently large, \eqref{refpatch:nonlinear-map} has a unique solution in the ball of radius
\begin{math} C_{0} h \end{math} in \begin{math} \mathopen{}\mathclose{ \left\lVert \cdot \right\rVert }_{*} \end{math}.
Its stationary part has a single joined \begin{math} C^{ 1, \alpha } \end{math} free arc. The
linearized equation has a uniformly bounded inverse in this norm.
\end{lemma}
\begin{proof}
The derivative is close to the planar operator on \begin{math}H\end{math} and to the identity on
\begin{math}C\end{math} and \begin{math}O\end{math}.
The largest error comes from
\begin{math}H\end{math} acting on \begin{math}C\end{math}.

\emph{Error of the base curve.} The difference from \begin{math}D\end{math} lies in a disk of
radius \begin{math}Cr_{J}\end{math} and two strips of width at most
\begin{math} Ch/ \mathopen{}\mathclose{ \left\lparen RL_{R} \right\rparen } \end{math}, where \begin{math} R
\geq r_{J} \end{math} is
the height on the upper arm and distance to the contact on the lower arm.
The area changes by
\begin{math} O \mathopen{}\mathclose{ \left\lparen h \log L \right\rparen } \end{math} and the two moments by
\begin{math} O \mathopen{}\mathclose{ \left\lparen h \right\rparen } \end{math}. Lemmas~\ref{prelim:shells}(i)
and~\ref{refpatch:kernel} bound the change of potential by \begin{math}Ch\end{math} on
\begin{math}H\end{math} and by \begin{math}Ch/L\end{math} on \begin{math}C\end{math},
\begin{math}O\end{math} and the incoming overlap at \begin{math} Y \lesssim \rho \end{math},
\begin{math} \chi_{H} < 1 \end{math}.
For the lower strip use \begin{math} \int_{\mathbb{R}} G
\mathopen{}\mathclose{ \left\lparen \mathopen{}\mathclose{ \left\lparen X, Y \right\rparen },
\mathopen{}\mathclose{ \left\lparen X^{\prime}, Y^{\prime} \right\rparen }
\right\rparen } \,dX^{\prime} = \min
\mathopen{}\mathclose{ \left\lparen Y, Y^{\prime} \right\rparen } \end{math}.

At \begin{math} \mathopen{}\mathclose{ \left\lparen u, a, \xi \right\rparen } = 0 \end{math} the curvature
correction from
\begin{math}D\end{math} is \begin{math} O \mathopen{}\mathclose{ \left\lparen hY \right\rparen } \end{math} by
Lemma~\ref{refpatch:calibration}.
Where \begin{math} \chi_{H} < 1 \end{math} we have
\begin{math} \psi = - J_{0} \end{math} and the area primitive is \begin{math}
\mathopen{}\mathclose{ \left\lvert D \right\rvert }
  + O \mathopen{}\mathclose{ \left\lparen \rho + h \log L \right\rparen } \end{math}.
Thus \begin{math} \psi
    + \frac{\beta_{0}}{2} \int
\mathopen{}\mathclose{ \left\lparen X\,dY - Y\,dX \right\rparen } = O \mathopen{}\mathclose{ \left\lparen h
\rho + h^{2}
\log L
\right\rparen } \end{math} and the remaining affine terms are \begin{math} O
\mathopen{}\mathclose{ \left\lparen hY \right\rparen } \end{math}.
Elsewhere on \begin{math}H\end{math} all terms are \begin{math} O \mathopen{}\mathclose{ \left\lparen h
\right\rparen } \end{math}.
The error in the stated norm is at most \begin{math}Ch\end{math}.

\emph{Derivative.} Let \begin{math} K_{u} w \end{math} be the potential at
\begin{math} Z_{u} \mathopen{}\mathclose{ \left\lparen s \right\rparen } \end{math} of the layer
\begin{math} w \mathopen{}\mathclose{ \left\lparen s \right\rparen } \,ds \end{math} and the two layers
induced on the extensions. By
\eqref{refpatch:cartan},
\begin{equation}
  \label{refpatch:stationary-derivative}
  D_{u} \mathcal{F}_{ h, \lambda }^{ \mathopen{}\mathclose{ \left\lparen 1 \right\rparen } }
    \mathopen{}\mathclose{ \left\lbrack w \right\rbrack }
  = V^{s} \mathopen{}\mathclose{ \left\lparen Z_{u} \mathopen{}\mathclose{ \left\lparen s \right\rparen }
    \right\rparen } w \mathopen{}\mathclose{ \left\lparen s
    \right\rparen } - K_{u} w \mathopen{}\mathclose{ \left\lparen s \right\rparen } - \beta
  \int_{ s_{0} }^{s} w \mathopen{}\mathclose{ \left\lparen t \right\rparen } \,dt + B_{F}
    \mathopen{}\mathclose{ \left\lbrack w \right\rbrack }.
\end{equation}
Here \begin{math}s_{0}\end{math} is the first section and
\begin{math} B_{F} \mathopen{}\mathclose{ \left\lbrack w \right\rbrack } \end{math} is \begin{math} - \beta
\end{math} times the signed
area variation of the front extension.
The scalar columns are
\begin{math} Y + O \mathopen{}\mathclose{ \left\lparen h \mathopen{}\mathclose{ \left\lparen 1 + Y
\right\rparen } \right\rparen } \end{math} and
\begin{math}XY\end{math}.
The remaining rows pair the retained layer with
\begin{math}Y\end{math} and \begin{math}XY\end{math}.
Uniform integrability of the logarithm
and transversality at the section extend the formulas from smooth graphs to
\begin{math}C^{0}\end{math}.

The swept area \begin{math} O \mathopen{}\mathclose{ \left\lparen h \log L \right\rparen } \end{math} changes
the velocity by
\begin{math} O \mathopen{}\mathclose{ \left\lparen \sqrt{h \log L} \right\rparen } \end{math}, a relative error
\begin{math} O \mathopen{}\mathclose{ \left\lparen \sqrt{\log L/L} \right\rparen } \end{math} in tangential
speed even at the bend.
Moving the evaluation point adds \begin{math} O \mathopen{}\mathclose{ \left\lparen \epsilon_{L}
\right\rparen } \end{math} there and
\begin{math} o \mathopen{}\mathclose{ \left\lparen 1 \right\rparen } \end{math} elsewhere. In
\begin{math} \mathopen{}\mathclose{ \left\lVert \cdot \right\rVert }_{*} \end{math} the multiplier in
\eqref{refpatch:stationary-derivative} is therefore
\begin{math} 1 + o \mathopen{}\mathclose{ \left\lparen 1 \right\rparen } \end{math}.
The integral and front
area terms have norm
\begin{math} O \mathopen{}\mathclose{ \left\lparen h \log L/\epsilon_{L} \right\rparen } = o
\mathopen{}\mathclose{ \left\lparen 1 \right\rparen } \end{math}.

\emph{Layer bounds and inversion.} Let \begin{math} K_{ ij } \end{math} denote the part of
\begin{math}K_{u}\end{math} with source on \begin{math}j\end{math} and target on
\begin{math}i\end{math}.
In the unweighted supremum norm we claim
\begin{equation}
  \label{refpatch:cross}
  \begin{aligned}
  \mathopen{}\mathclose{ \left\lVert K_{ HC } \right\rVert } & \leq CL^{ - 1/2 }, &
    \mathopen{}\mathclose{ \left\lVert K_{ CH } \right\rVert } & \leq
  CL^{-1}, \\
  \mathopen{}\mathclose{ \left\lVert K_{ HO } \right\rVert } + \mathopen{}\mathclose{ \left\lVert K_{ OH }
    \right\rVert } + \mathopen{}\mathclose{ \left\lVert K_{ OO
  } \right\rVert } & \leq CL^{-2}, &
  \mathopen{}\mathclose{ \left\lVert K_{ CC } \right\rVert } + \mathopen{}\mathclose{ \left\lVert K_{ CO }
    \right\rVert } + \mathopen{}\mathclose{ \left\lVert K_{ OC
  } \right\rVert } & \leq CL^{ - 1/2 }.
  \end{aligned}
\end{equation}
Use Lemma~\ref{prelim:shells}.
For a source on \begin{math}C\end{math} the density of
\begin{math}ds\end{math} is bounded by \begin{math} C/\mathopen{}\mathclose{ \left\lparen \rho \sqrt{L}
\right\rparen } \end{math} on
an arc of length \begin{math} O \mathopen{}\mathclose{ \left\lparen \rho \right\rparen } \end{math}.
This gives
\begin{math} CL^{ - 1/2 } \end{math}.
In the opposite direction, from \begin{math}H\end{math} to
\begin{math}C\end{math}, \begin{math} ds \leq C\,dY/ \mathopen{}\mathclose{ \left\lparen YL_{Y}
\right\rparen } \end{math} gives
\begin{math}C/L\end{math} on summing the comparable and separated heights.

On \begin{math}O\end{math} we have
\begin{math} H \mathopen{}\mathclose{ \left\lparen d \right\rparen } \leq Ch/
\mathopen{}\mathclose{ \left\lparen dL_{d} \right\rparen } \end{math} and
\begin{math} ds \leq C\,dd/ \mathopen{}\mathclose{ \left\lparen dL_{d} \right\rparen } \end{math}. For
\begin{math} D \geq c \rho \end{math} the inequality
\begin{math} \int \log \mathopen{}\mathclose{ \left\lparen 1 + CH \mathopen{}\mathclose{ \left\lparen D
\right\rparen }^{2}/z^{2} \right\rparen } \,dz
\leq CH \mathopen{}\mathclose{ \left\lparen D \right\rparen } \end{math} gives
\begin{math}C/L^{2}\end{math} on \begin{math}O\end{math}.
For a target on
\begin{math}H\end{math} at \begin{math} Y \geq c \rho \end{math} the bound is
\begin{equation*}
  \frac{Ch}{Y} \int_{ c \rho }^{ O \mathopen{}\mathclose{ \left\lparen 1 \right\rparen } } \frac{dd}{d^{2} L_{d}^{2}}
  \leq \frac{Ch}{Y \rho L^{2}} \leq C/L^{2},
\end{equation*}
while in the reverse direction summing \begin{math}CY/Y^{\prime}\end{math} gives
\begin{math} CY/ \mathopen{}\mathclose{ \left\lparen \rho L \right\rparen } \leq C/L^{2} \end{math}. From
\begin{math}O\end{math} to
\begin{math}C\end{math} the near part costs at most
\begin{math} C \rho/ \mathopen{}\mathclose{ \left\lparen \rho L \right\rparen } \end{math}.
This proves
\eqref{refpatch:cross}.
We used
the projected parameter of the base, so the bounds hold on the intermediate graphs.

The front extension has projected displacement at most \begin{math} C \mathopen{}\mathclose{ \left\lVert w
\right\rVert }_{H}/
\mathopen{}\mathclose{ \left\lparen \rho L \right\rparen } \end{math} on \begin{math} Y \leq C \rho
\end{math}.
Its contribution is
\begin{math} O \mathopen{}\mathclose{ \left\lparen L^{-1} \right\rparen } \end{math} near the front and gains
another factor
\begin{math}\rho\end{math} elsewhere.
The terminal extension contributes
\begin{math} O \mathopen{}\mathclose{ \left\lparen h \right\rparen } \end{math}.

Finally \begin{math} K_{ HH } \end{math} converges in norm to the truncated planar layer on the
closed free arc, uniformly on the ball. Indeed, above \begin{math}s_{*}\end{math} the points
converge uniformly and the part within \begin{math}\delta\end{math} of the diagonal costs
\begin{math} C \delta \mathopen{}\mathclose{ \left\lparen 1 + \mathopen{}\mathclose{ \left\lvert \log \delta
\right\rvert } \right\rparen } \end{math}. Below
\begin{math}s_{*}\end{math} the bound is \begin{math} C/L_{ s_{*} } \end{math}. Let
\begin{math} h \to 0 \end{math} and then \begin{math} s_{*} \to 0 \end{math}.

\emph{The inverse in the weighted norm.} As linear reference map we use the identity on the joined
graph minus the truncated planar layer on \begin{math}H\end{math}, with the scalar columns and
moments truncated by the same cutoffs (the rear cutoff being \begin{math}\chi_{H}\end{math}).
This is the augmented operator of Lemma~\ref{refpatch:c0inverse} with end rows and columns
suppressed, up to errors \begin{math} O \mathopen{}\mathclose{ \left\lparen 1/L \right\rparen } \end{math},
and its inverse is bounded
in the weighted norm since every nonidentity term away from the main arc carries the factor
\begin{math} \chi_{H} \leq \varpi \end{math}.
The output weight costs at most
\begin{math}\epsilon_{L}^{-1}\end{math}, so the errors in \eqref{refpatch:cross} acting on data
from \begin{math}H\end{math} are
\begin{equation*}
  H\ \text{to}\ C:\quad \frac{C}{L \epsilon_{L}} = \frac{C}{\log L},
  \qquad
  H\ \text{to}\ O:\quad \frac{C}{L^{2} \epsilon_{L}} = \frac{C}{L \log L},
\end{equation*}
while inputs supported where \begin{math} \chi_{H} = 0 \end{math} carry the compensating factor
\begin{math}\epsilon_{L}\end{math}.
The scalar rows and columns differ by
\begin{math} o \mathopen{}\mathclose{ \left\lparen 1 \right\rparen } \end{math}, by dominated convergence and
\begin{math} O \mathopen{}\mathclose{ \left\lparen
\mathopen{}\mathclose{ \left\lparen \rho + h \right\rparen } /\epsilon_{L} \right\rparen } \end{math}, and
rows in the cutoff transition are
included in the \begin{math}C\end{math} row estimate, since the cutoffs change at incoming
heights comparable to \begin{math}\rho\end{math}.

\emph{Contraction.} Denote the reference map by \begin{math}\mathcal{L}\end{math}.
The preceding
estimates give
\begin{equation*}
  \sup_{ \mathopen{}\mathclose{ \left\lVert z \right\rVert }_{*} \leq C_{0} h }
  \mathopen{}\mathclose{ \left\lVert 1 - \mathcal{L}^{-1} D \mathcal{F}_{ h, \lambda }
    \mathopen{}\mathclose{ \left\lparen z \right\rparen } \right\rVert }_{ *
  \to * } = o \mathopen{}\mathclose{ \left\lparen 1 \right\rparen },
  \qquad \mathopen{}\mathclose{ \left\lVert \mathcal{L}^{-1} \mathcal{F}_{ h, \lambda }
    \mathopen{}\mathclose{ \left\lparen 0 \right\rparen } \right\rVert }_{*} =
  O \mathopen{}\mathclose{ \left\lparen h \right\rparen }.
\end{equation*}
Take \begin{math}C_{0}\end{math} larger than twice the constant in the second estimate and then
\begin{math}h\end{math} small enough that the first norm is less than
\begin{math}1/2\end{math}.
Thus \begin{math} z \mapsto z - \mathcal{L}^{-1} \mathcal{F}_{ h,
\lambda } \mathopen{}\mathclose{ \left\lparen z \right\rparen } \end{math} takes the ball into itself and is
a contraction there. The
same estimate gives the bound for the inverse of the derivative.
The coefficient of transverse
displacement is bounded away from zero.
The implicit function theorem and the
\begin{math} C^{ 1, \alpha } \end{math} regularity of the potential therefore give a
\begin{math} C^{ 1, \alpha } \end{math} graph across both joins.
\end{proof}

We need three derivatives of this graph at outflow to continue the upper edge
into the wake.
On the interval \begin{math} \mathopen{}\mathclose{ \left\lvert x \right\rvert } < 2 \ell
\end{math}, the upper
edge of the stationary solution satisfies
\begin{equation}
  \label{release:stationaryjets}
  \mathopen{}\mathclose{ \left\lVert g \right\rVert }_{ C^{3} } \leq ChP \mathopen{}\mathclose{ \left\lparen L
    \right\rparen }.
\end{equation}
We prove this on a slightly larger interval to include the endpoint.
Along the graph \begin{math} U g^{\prime} = V \end{math} and
\begin{math} \mathopen{}\mathclose{ \left\lvert U \right\rvert } \geq c \end{math}.
The odd reflection gives
\begin{equation*}
  \mathopen{}\mathclose{ \left\lvert V \right\rvert } \leq Cg \log \mathopen{}\mathclose{ \left\lparen e/g
    \right\rparen } \leq ChL,
  \qquad \mathopen{}\mathclose{ \left\lVert g^{\prime} \right\rVert }_{\infty} \leq ChL,
\end{equation*}
since \begin{math} g = O \mathopen{}\mathclose{ \left\lparen h \right\rparen } \end{math}.
Fix \begin{math} p > 2 \end{math}.
We have thus obtained the bound
\begin{math} \mathopen{}\mathclose{ \left\lVert g \right\rVert }_{W^{ k, p }} \leq hP
\mathopen{}\mathclose{ \left\lparen L \right\rparen } \end{math} for
\begin{math} k = 1 \end{math}.
Assume it holds for some \begin{math} 1 \leq k \leq 3 \end{math}.
We first show that on a smaller interval
\begin{equation*}
  \mathopen{}\mathclose{ \left\lVert U^{ \mathopen{}\mathclose{ \left\lparen k \right\rparen } } \right\rVert }_{p}
  + h^{-1} \mathopen{}\mathclose{ \left\lVert V^{ \mathopen{}\mathclose{ \left\lparen k \right\rparen } }
    \right\rVert }_{p} \leq P \mathopen{}\mathclose{ \left\lparen L \right\rparen }.
\end{equation*}
Indeed, integration by parts in the planar potential gives densities
\begin{math} \pm g^{\prime} \end{math} for \begin{math}V\end{math} on the graph and its image,
and bounded densities for \begin{math}U\end{math}.
One differentiation gives a Cauchy integral.
Transfer the other \begin{math} k - 1 \end{math} derivatives by Lemma~\ref{prelim:cauchy}(i),
estimating \begin{math} g^{ \mathopen{}\mathclose{ \left\lparen k \right\rparen } } \end{math} in
\begin{math}L^{p}\end{math} and the lower
derivatives in \begin{math}L^{\infty}\end{math}.
The constants are uniform as the two graphs
approach each other.
For the ring, a horizontal derivative on the principal source factor gives
\begin{math} O \mathopen{}\mathclose{ \left\lparen h \right\rparen } \end{math}. Use
\eqref{angular-kernel:derivatives} for the
remainder.
The distant vertical field vanishes on the wall, so each term in its differentiated
trace contains \begin{math}g\end{math} or one of its derivatives.
Tangential difference
quotients with an interior cutoff justify the calculation on the original
\begin{math} C^{ 1, \alpha } \end{math} graph.

Differentiating \begin{math} Ug^{\prime} = V \end{math} now gives
\begin{equation*}
  U g^{ \mathopen{}\mathclose{ \left\lparen k + 1 \right\rparen } } = V^{ \mathopen{}\mathclose{ \left\lparen
    k \right\rparen } } - U^{ \mathopen{}\mathclose{ \left\lparen k
    \right\rparen } } g^{\prime}
  - \sum_{ j = 1 }^{ k - 1 } \binom{k}{j} U^{ \mathopen{}\mathclose{ \left\lparen j \right\rparen } } g^{
    \mathopen{}\mathclose{ \left\lparen k + 1 - j
    \right\rparen } }.
\end{equation*}
For \begin{math} j < k \end{math}, the preceding estimates give \begin{math}
\mathopen{}\mathclose{ \left\lVert U^{ \lparen j
\rparen } \right\rVert }_{\infty}
  \leq P \mathopen{}\mathclose{ \left\lparen L \right\rparen } \end{math}.
The factor \begin{math} g^{ \mathopen{}\mathclose{ \left\lparen k + 1 - j \right\rparen } } \end{math} in the
sum has at most
\begin{math}k\end{math}
derivatives.
In the product \begin{math} U^{ \mathopen{}\mathclose{ \left\lparen k \right\rparen } }
g^{\prime} \end{math} we use
instead the initial bound
for \begin{math}g^{\prime}\end{math}.
Dividing by \begin{math}U\end{math} we obtain
\begin{math} \mathopen{}\mathclose{ \left\lVert g^{ \mathopen{}\mathclose{ \left\lparen k + 1 \right\rparen }
} \right\rVert }_{p} \leq hP
\mathopen{}\mathclose{ \left\lparen L \right\rparen } \end{math}.
We apply this argument for \begin{math} k = 1, 2, 3 \end{math} on successively smaller intervals.
Since \begin{math} W^{ 4, p } \subset C^{3} \end{math}, this proves \eqref{release:stationaryjets} up to
the artificial endpoint.

\subsubsection{The front correction and the rates}
We determine the contracting speed by testing against height.
For this we
need a more precise estimate of the correction near \begin{math} Y = 0 \end{math}.

On \begin{math} \mathopen{}\mathclose{ \left\lbrack \rho, Y_{*} \right\rbrack } \end{math} the area variable
is the horizontal
displacement times \begin{math} \mathopen{}\mathclose{ \left\lvert dY/ds \right\rvert } \sim YL_{Y} \end{math}. By
\eqref{refpatch:ball} the intermediate displacements are
\begin{math} O \mathopen{}\mathclose{ \left\lparen h/\mathopen{}\mathclose{ \left\lparen YL_{Y}
\right\rparen } \right\rparen } \end{math}. Put
\begin{math} B = \sup_{\rho
  \leq Y \leq Y_{*}} \mathopen{}\mathclose{ \left\lvert u_{H} \right\rvert } /
    \mathopen{}\mathclose{ \left\lparen YL_{Y}^{2} \right\rparen } \end{math}.
Separated arcs, the two scalar terms and the calibrated forcing contribute
\begin{math} O \mathopen{}\mathclose{ \left\lparen hY \right\rparen } \end{math} by reflection and the height moments,
\eqref{refpatch:ball} and the calculation in the proof of Lemma~\ref{ref:annulus}, respectively.
The affine primitive based at the wall changes by at most
\begin{math} ChB\int_{0}^{Y} L_{S}\,dS \end{math} on the local arc.
We treat the extension below
\begin{math}\rho\end{math} separately.

We give the computation of the coefficient of \begin{math}B\end{math}, since it is important that it
be less than one.
For \begin{math} S \geq 2Y \end{math} the kernel is largest when the two horizontal
coordinates coincide.
Its upper bound and the fixed measure of Lemma~\ref{spectral:contact} are,
respectively,
\begin{equation*}
  \frac{1}{2\pi} \log \frac{S + Y}{S - Y}
  = \frac{Y}{\pi S} + O \mathopen{}\mathclose{ \left\lparen \mathopen{}\mathclose{ \left\lparen \frac{Y}{S}
    \right\rparen }^{3} \right\rparen },
  \qquad \pi \mathopen{}\mathclose{ \left\lparen 1 + O \mathopen{}\mathclose{ \left\lparen 1/L_{S}
    \right\rparen } \right\rparen } \frac{dS}{SL_{S}}.
\end{equation*}
Multiplying the two leading terms by \begin{math}BSL_{S}^{2}\end{math} gives
\begin{math}BYL_{S}\,dS/S\end{math}.
The metric contributes a relative error \begin{math} O \mathopen{}\mathclose{ \left\lparen h \right\rparen }
\end{math} and the smooth
reflected term in \eqref{angular-kernel:wall}.
Enlarging the integral of the leading term down to \begin{math}Y\end{math} and dividing by
\begin{math}YL_{Y}^{2}\end{math} we obtain for the coefficient of \begin{math}B\end{math} the upper
bound
\begin{equation*}
  \frac{1 + O \mathopen{}\mathclose{ \left\lparen 1/L_{ Y_{*} } \right\rparen } + o_{h}
    \mathopen{}\mathclose{ \left\lparen 1 \right\rparen } }{L_{Y}^{2}}
  \int_{Y}^{ Y_{*} } L_{S}\,\frac{dS}{S} + \frac{C}{L_{Y}}
  \leq \tfrac{1}{2} + C/L_{ Y_{*} } + o_{h} \mathopen{}\mathclose{ \left\lparen 1 \right\rparen }.
\end{equation*}
The factor \begin{math}1/2\end{math} comes from
\begin{math} 2\int_{Y}^{Y_{*}} L_{S}\,dS/S = L_{Y}^{2} - L_{Y_{*}}^{2} \end{math}.
For the cubic error we have, before division by \begin{math}YL_{Y}^{2}\end{math},
\begin{equation*}
  CBY^{3}\int_{ 2Y }^{Y_{*}} L_{S}\,\frac{dS}{S^{3}}
  \leq CBY^{3}L_{Y}\int_{ 2Y }^{\infty} \frac{dS}{S^{3}}
  \leq CBYL_{Y}
  \qquad \mathopen{}\mathclose{ \left\lparen 2Y < Y_{*} \right\rparen }.
\end{equation*}
For \begin{math} Y/2 < S < 2Y \end{math} the change of variables \begin{math} S = Yt \end{math} gives the same bound
since the logarithm is integrable at \begin{math} t = 1 \end{math}.
For \begin{math} S < Y/2 \end{math} we use the
bound \begin{math}CS/Y\end{math} for the kernel.

The displacement in \eqref{refpatch:front-extension} is at most \begin{math}CBL_{\rho}\end{math}.
Its potential is bounded by \begin{math} CBL_{\rho} \rho^{2}/Y \end{math} for \begin{math} Y \geq \rho \end{math},
using the preceding estimates also for \begin{math}Y\end{math} close to \begin{math}\rho\end{math}. Thus
\begin{equation*}
  \frac{CBL_{\rho} \rho^{2}}{Y^{2}L_{Y}^{2}}
  = \frac{CB}{L_{\rho}} \mathopen{}\mathclose{ \left\lparen \frac{\rho L_{\rho}}{YL_{Y}} \right\rparen }^{2}
  \leq \frac{CB}{L_{\rho}},
\end{equation*}
since \begin{math}YL_{Y}\end{math} is increasing in this interval.
The area primitive of the
extension is \begin{math} O \mathopen{}\mathclose{ \left\lparen BL_{\rho} \rho \right\rparen } \end{math}
before multiplication by
\begin{math}\beta\end{math} and gives
the same bound in the weighted norm.
By the speed comparison after
\eqref{refpatch:stationary-derivative} the local multiplier is uniformly
\begin{math} 1 + o_{h} \mathopen{}\mathclose{ \left\lparen 1 \right\rparen } \end{math}.
Averaging and
choosing first \begin{math}Y_{*}\end{math} and then \begin{math}h\end{math} small
we obtain \begin{math} B \leq Ch \end{math}.

For the derivative \begin{math}Y\partial_{Y}u_{H}\end{math} we argue as in \eqref{refpatch:heightgain}.
On a larger shell about \begin{math}Y\end{math} we divide lengths by \begin{math}Y\end{math}. Since
\begin{math} \sqrt{h \log L} = o \mathopen{}\mathclose{ \left\lparen YL_{Y} \right\rparen } \end{math}, the
rescaled intermediate
graphs have bounded slopes.
The local logarithmic layer maps bounded densities into \begin{math}C^{\alpha}\end{math}, so the normalized
equation gives a uniform \begin{math}C^{\alpha}\end{math} bound
for \begin{math} u_{H}/\mathopen{}\mathclose{ \left\lparen hYL_{Y}^{2} \right\rparen } \end{math} on the
smaller shell. Subtracting
the tangent in the Cauchy trace and in the derivative of the multiplier leaves an error bounded by
\begin{math} C\int_{0}^{1}t^{ \alpha - 1 }\,dt \end{math}.
On separated shells we may apply \begin{math}Y\partial_{Y}\end{math} directly to the kernel at bounded cost. Since
\begin{equation*}
  Y\partial_{Y} \mathopen{}\mathclose{ \left\lparen YL_{Y}^{2} \right\rparen } = YL_{Y}^{2} - 2YL_{Y},
\end{equation*}
we obtain
\begin{equation}
  \label{refpatch:frontgain}
  \mathopen{}\mathclose{ \left\lvert u_{H} \mathopen{}\mathclose{ \left\lparen Y \right\rparen } \right\rvert }
    + Y \mathopen{}\mathclose{ \left\lvert \mathopen{}\mathclose{ \left\lparen u_{H}
    \right\rparen }_{Y}
  \mathopen{}\mathclose{ \left\lparen Y \right\rparen } \right\rvert } \leq ChYL_{Y}^{2},
  \qquad \mathopen{}\mathclose{ \left\lvert A_{0} \right\rvert } \leq ChL.
\end{equation}

For the comparison of velocities at the front we also need derivatives of this estimate on annuli.
\begin{lemma}\label{ref:annulus}
Let \begin{math}g_{h}\end{math} be the corrected reference graph on the retained front arc and
\begin{math}g_{0}\end{math} the Sadovskii graph in the same radial coordinate.
Remove the common
translation at contact.
Set \begin{math} \rho \sim \sqrt{h} \end{math},
\begin{math} L = L_{\rho} \end{math} and \begin{math} e_{h} \mathopen{}\mathclose{ \left\lparen y
\right\rparen } = \mathopen{}\mathclose{ \left\lparen
g_{h} \mathopen{}\mathclose{ \left\lparen
\rho y \right\rparen } - g_{0} \mathopen{}\mathclose{ \left\lparen \rho y \right\rparen } \right\rparen } /\rho
\end{math}.
On each
fixed annulus
strictly inside the enlarged front chart we have
\begin{equation*}
  \mathopen{}\mathclose{ \left\lVert e_{h} \right\rVert }_{ H^{4} } \leq \frac{h}{\rho} P
    \mathopen{}\mathclose{ \left\lparen L \right\rparen }
\end{equation*}
for a polynomial \begin{math}P\end{math} independent of \begin{math}h\end{math}.
The extension
\eqref{refpatch:front-extension} gives the same bound across \begin{math} Y = \rho \end{math}. The
centered reference velocity difference \begin{math}B_{h}\end{math} satisfies
\begin{equation*}
  \sum_{ j = 0 }^{3} \rho^{j}
  \mathopen{}\mathclose{ \left\lVert \nabla^{j} B_{h} \right\rVert }_{\mathrm{trace}} \leq hP
    \mathopen{}\mathclose{ \left\lparen L \right\rparen },
\end{equation*}
where derivatives are taken along the boundary and one-sided normal derivatives are recovered from
the divergence and curl equations.
\end{lemma}
\begin{proof}
Use the extension \eqref{refpatch:front-extension} already included in the source of the
stationary equation.
We first estimate \begin{math} d = g_{h} - g_{0} \end{math} on the retained
side, then use its scaled extension bound across \begin{math} Y = \rho \end{math}.

\emph{Step 1.
Regularity of \begin{math}g_{h}\end{math} and the calibrated forcing.} The front
graph satisfies \begin{math} g_{h}^{\prime} = V^{X}/V^{Y} \end{math} with
\begin{math} V^{Y} \geq c \rho L \end{math}, so the standard bootstrap of
Lemma~\ref{spectral:contact} (the log-Lipschitz modulus~\cite{KRYZ} for scaled
\begin{math} C^{ 1, \alpha } \end{math} control, then Lemma~\ref{prelim:cauchy}(i) on nested
annuli with Remark~\ref{rem:ring-lift}) gives scaled \begin{math} C^{ k, \alpha } \end{math}
bounds through \begin{math} k = 5 \end{math} with polynomial losses in \begin{math}L\end{math}.
In original radial coordinates, the calibrated potential of \eqref{refpatch:calibrated} reads
\begin{align*}
  e_{h}^{\mathrm{cal}} \mathopen{}\mathclose{ \left\lparen P \right\rparen } & = \int_{D}
  \sqrt{\mu \mathopen{}\mathclose{ \left\lparen P \right\rparen } } \mathopen{}\mathclose{ \left\lbrace \mu
    \mathopen{}\mathclose{ \left\lparen Q \right\rparen }^{ 3/2 } - \mu
    \mathopen{}\mathclose{ \left\lparen P \right\rparen }^{ 3/2
  } \right\rbrace } G^{ \mathopen{}\mathclose{ \left\lparen x \right\rparen } }
    \mathopen{}\mathclose{ \left\lparen P, Q \right\rparen } \,dQ\\
  &\quad + \int_{D} R_{ \mathrm{ang}, h } \mathopen{}\mathclose{ \left\lparen P, Q \right\rparen } \mu
    \mathopen{}\mathclose{ \left\lparen Q \right\rparen } \,dQ
  + c_{*} \mathopen{}\mathclose{ \left\lparen \mu \mathopen{}\mathclose{ \left\lparen P \right\rparen }^{2} -
    1 \right\rparen } Y.
\end{align*}
Combining Lemma~\ref{prelim:shells}(i), Lemma~\ref{prelim:cauchy}(i), and
\eqref{angular-kernel:derivatives} leads to \begin{math} \mathopen{}\mathclose{ \left\lVert
e_{h}^{\mathrm{cal}} \mathopen{}\mathclose{ \left\lparen
g_{0} \mathopen{}\mathclose{ \left\lparen \rho y \right\rparen }, \rho y \right\rparen } \right\rVert }_{
H^{4}_{y} } \leq h \rho P
\mathopen{}\mathclose{ \left\lparen L
\right\rparen } \end{math}, and the affine and constraint forcings satisfy the same estimate.

\emph{Step 2.
Bootstrapping the difference equation.} Subtracting the two integrated boundary
equations in common area coordinates and dividing by \begin{math} \rho^{2} L \end{math} produces
\begin{equation}
  \label{ref:local-equation}
  a_{h} e_{h} - \mathcal{K}_{h} e_{h} - \mathcal{J}_{h} e_{h} = f_{h},
\end{equation}
where \begin{math} a_{h} \geq c \end{math} has \begin{math}C^{4}\end{math} norm bounded by
\begin{math} P \mathopen{}\mathclose{ \left\lparen L \right\rparen } \end{math},
\begin{math}\mathcal{K}_{h}\end{math} is the
averaged logarithmic layer on the intermediate graphs \begin{math}P_{\theta}\end{math} and
\begin{math}\mathcal{J}_{h}\end{math} has order \begin{math} - 1 \end{math}.
The separated
sources and \eqref{refpatch:ball}--\eqref{refpatch:frontgain} give \begin{math} \mathopen{}\mathclose{
\left\lVert f_{h}
\right\rVert }_{H^{4}} \leq \mathopen{}\mathclose{ \left\lparen h/\rho \right\rparen } P
\mathopen{}\mathclose{ \left\lparen L \right\rparen }
\end{math}.
Choose scaled
intervals \begin{math} I_{4} \subset I_{3} \subset \cdots \subset I_{0} \end{math} around the
annulus, each compactly contained in the next larger interval.
Both operators gain one derivative
from \begin{math} I_{ k - 1 } \end{math} to \begin{math}I_{k}\end{math} by
Lemma~\ref{prelim:cauchy}(i).
Dividing \eqref{ref:local-equation} by \begin{math}a_{h}\end{math}
gives
\begin{equation*}
  \mathopen{}\mathclose{ \left\lVert e_{h} \right\rVert }_{ H^{k} \mathopen{}\mathclose{ \left\lparen I_{k}
    \right\rparen } }
  \leq P \mathopen{}\mathclose{ \left\lparen L \right\rparen } \mathopen{}\mathclose{ \left\lparen
    \mathopen{}\mathclose{ \left\lVert f_{h} \right\rVert }_{ H^{k}
    \mathopen{}\mathclose{ \left\lparen I_{ k - 1 } \right\rparen } }
  + \mathopen{}\mathclose{ \left\lVert e_{h} \right\rVert }_{ H^{ k - 1 } \mathopen{}\mathclose{ \left\lparen
    I_{ k - 1 } \right\rparen } }
  \right\rparen },
  \qquad 1 \leq k \leq 4.
\end{equation*}
Starting with \eqref{refpatch:frontgain} in \begin{math}L^{2}\end{math} we obtain the asserted
\begin{math}H^{4}\end{math} bound in four steps.
Restoring the velocity scale
\begin{math}\rho\end{math} gives the tangential estimates for \begin{math}B_{h}\end{math}. The
divergence and weighted curl equations give the one-sided normal derivatives.
\end{proof}

The primitive in \eqref{refpatch:cartan} vanishes on \begin{math} Y = 0 \end{math} and at the
start of the joined arc.
The front error therefore has zero mass.
Its normal velocity is
\begin{math} O \mathopen{}\mathclose{ \left\lparen hP \mathopen{}\mathclose{ \left\lparen L \right\rparen }
\right\rparen } \end{math} on an arc of length and height
\begin{math} O \mathopen{}\mathclose{ \left\lparen \rho \right\rparen } \end{math}, so
\begin{equation}
  \label{refpatch:frontdefect}
  \mathopen{}\mathclose{ \left\lVert S_{F} \right\rVert }_{\mathrm{TV}} \leq Ch \rho L^{N}, \qquad
  \mathopen{}\mathclose{ \left\lvert \mathopen{}\mathclose{ \left\langle S_{F}, Y \right\rangle }
    \right\rvert } \leq Ch^{2} L^{N},
  \qquad \mathopen{}\mathclose{ \left\langle S_{F}, 1 \right\rangle } = 0.
\end{equation}

The first height moment determines the leading term of \begin{math}\lambda\end{math}.

\begin{lemma}\label{refpatch:moment}
Let \begin{math}f\end{math} be a bounded compactly supported vorticity density in the fixed body
box and set \begin{math} \varepsilon_{f} = \int Y \mathopen{}\mathclose{ \left\lvert f - S \right\rvert }
\,dX\,dY \end{math}.
Then
\begin{equation}
  \label{refpatch:selfmoment}
  - \int f\,\partial_{X} \mathcal{G}_{h} f
  = - \tfrac{5}{4} c_{*} hI_{*} + O \mathopen{}\mathclose{ \left\lparen h \varepsilon_{f} + h^{2} \log
    \mathopen{}\mathclose{ \left\lparen e/h
    \right\rparen } \right\rparen }.
\end{equation}
\end{lemma}
\begin{proof}
Symmetrizing \eqref{refpatch:angularkernel} in the two canonical points, the planar simultaneous
horizontal derivative vanishes and we obtain
\begin{equation*}
  \begin{gathered}
  \int f\,\partial_{X} \mathcal{G}_{h} f
  = \frac{h}{2} \iint ff^{\prime} k_{1} \mathopen{}\mathclose{ \left\lparen P, P^{\prime} \right\rparen }
    \,dP\,dP^{\prime} + O
  \mathopen{}\mathclose{ \left\lparen h^{2} \log \mathopen{}\mathclose{ \left\lparen e/h \right\rparen }
    \right\rparen }, \\
  k_{1} = G - \mathopen{}\mathclose{ \left\lparen X - X^{\prime} \right\rparen } G_{X}, \qquad 0 \leq k_{1} \leq 3G.
  \end{gathered}
\end{equation*}
Indeed the simultaneous horizontal derivative of the principal term is
\begin{equation*}
  h \mathopen{}\mathclose{ \left\lbrace \frac{\mu^{-2} + {\mu^{\prime}}^{-2}}{2} \sqrt{\mu \mu^{\prime}} G^{
    \mathopen{}\mathclose{ \left\lparen x \right\rparen } }
  - \frac{x - x^{\prime}}{\sqrt{\mu \mu^{\prime}}} \partial_{x} G^{ \mathopen{}\mathclose{ \left\lparen x
    \right\rparen } } \right\rbrace }.
\end{equation*}
Replacing \begin{math} x - x^{\prime} \end{math} by \begin{math} X - X^{\prime} \end{math} costs
\begin{math} O \mathopen{}\mathclose{ \left\lparen hG \right\rparen } \end{math} inside the braces. The
angular remainder is
\begin{math} O \mathopen{}\mathclose{ \left\lparen h^{2} \log \mathopen{}\mathclose{ \left\lparen e/h
\right\rparen } \right\rparen } \end{math} by
\eqref{angular-kernel:expansion}.
Since \begin{math} G \mathopen{}\mathclose{ \left\lparen
\mathopen{}\mathclose{ \left\lvert f \right\rvert } + S
\right\rparen } \leq CY \end{math}, replacing \begin{math}ff^{\prime}\end{math} by
\begin{math}SS^{\prime}\end{math} changes the integral by
\begin{math} O \mathopen{}\mathclose{ \left\lparen \varepsilon_{f} \right\rparen } \end{math}.

Writing \begin{math} \Phi = G_{0} S \end{math},
\begin{math} E = \tfrac{1}{2} \int_{D} \Phi \end{math}, and
\begin{math} P = \mathopen{}\mathclose{ \left\lparen X, Y \right\rparen } \end{math}, we have \begin{math}
\Phi = c_{*} Y \end{math} on
\begin{math} \partial D \end{math} (including along the symmetry line
\begin{math} Y = 0 \end{math}).
Scale invariance \begin{math} G \mathopen{}\mathclose{ \left\lparen sP,
sP^{\prime} \right\rparen } = G
\mathopen{}\mathclose{ \left\lparen P, P^{\prime} \right\rparen } \end{math} for \begin{math} s > 0
\end{math} and symmetry yield
\begin{equation*}
  \int_{D} P \cdot \nabla \Phi
  = \frac{1}{2} \iint_{ D \times D }
  \mathopen{}\mathclose{ \left\lparen P \cdot \nabla_{P} + P^{\prime} \cdot \nabla_{ P^{\prime} }
    \right\rparen } G \mathopen{}\mathclose{ \left\lparen P,
  P^{\prime} \right\rparen } \,dP\,dP^{\prime} = 0.
\end{equation*}
The first derivatives of \begin{math}G\end{math} are locally integrable.
On the free arc
\begin{math} \Phi = c_{*} Y \end{math}, and on the segment \begin{math} Y = 0 \end{math} both
sides vanish.
Integrating by parts, and using
\begin{math} \operatorname{div} \mathopen{}\mathclose{ \left\lparen YP \right\rparen } = 3Y \end{math}, we find
\begin{equation*}
  0 = \int_{ \partial D } \Phi\, P \cdot n\,d \ell - 2 \int_{D} \Phi
  = 3c_{*} I_{*} - 4E.
\end{equation*}
Similarly \begin{math} \int_{D} X \partial_{X} \Phi = - \int_{D} \mathopen{}\mathclose{ \left\lparen \Phi -
c_{*} Y \right\rparen } =
c_{*} I_{*} - 2E \end{math}.
Substituting in the expression for the kernel integral we obtain
\begin{equation*}
  \iint SS^{\prime} k_{1} = 2E + 2 \mathopen{}\mathclose{ \left\lparen 2E - c_{*} I_{*} \right\rparen } =
    \tfrac{5}{2} c_{*} I_{*},
\end{equation*}
which proves \eqref{refpatch:selfmoment}.
\end{proof}

Imposing the two body moments in the stationary equation while retaining the temporary stream
correction \begin{math} - \xi_{\mathrm{st}} XY \end{math} adds
\begin{math} \xi_{\mathrm{st}} I_{*} \end{math} to the height balance on \begin{math} D_{h}^{\mathrm{ret}}
  = \mathopen{}\mathclose{ \left\lbrace F_{h} = 1, \,X > - d_{*} \right\rbrace } \end{math} for each
\begin{math} q = \lambda/h \end{math} in the prescribed interval.
By the divergence theorem and
Lemma~\ref{refpatch:moment},
\begin{equation*}
  \int_{ \partial D_{h}^{\mathrm{ret}} } Y V \cdot n\,d \ell
  = - \int_{ D_{h}^{\mathrm{ret}} } F_{h}\,\partial_{X} \mathcal{G}_{h} F_{h}
  + \mathopen{}\mathclose{ \left\lparen 3 \lambda - hv + \xi_{\mathrm{st}} \right\rparen } I_{*}.
\end{equation*}

\smallskip
Past the outflow section \begin{math} X = - d_{*} \end{math}, the stationary extension has bounded
length and height \begin{math} O \mathopen{}\mathclose{ \left\lparen hP \mathopen{}\mathclose{ \left\lparen L
\right\rparen } \right\rparen } \end{math} by
\eqref{release:stationaryjets}, while odd reflection gives \begin{math} \mathopen{}\mathclose{ \left\lvert \partial_{X}
\mathcal{G}_{h} F_{h} \right\rvert } \leq CY \log \mathopen{}\mathclose{ \left\lparen e/Y \right\rparen }
\end{math} there; restricting
the self-moment integral to \begin{math}D_{h}^{\mathrm{ret}}\end{math} therefore changes it by
\begin{math} O \mathopen{}\mathclose{ \left\lparen h^{2} P \mathopen{}\mathclose{ \left\lparen L
\right\rparen } \right\rparen } \end{math}.
Because the
outflow height
moment and the front residual are also
\begin{math} O \mathopen{}\mathclose{ \left\lparen h^{2} P \mathopen{}\mathclose{ \left\lparen L
\right\rparen } \right\rparen } \end{math} by
\eqref{release:stationaryjets} and \eqref{refpatch:frontdefect}, we obtain
\begin{equation}
  \label{refpatch:scalarfit}
  \xi_{\mathrm{st}} = - 3 \lambda + \tfrac{9}{4} c_{*} h + O \mathopen{}\mathclose{ \left\lparen h^{2} P
    \mathopen{}\mathclose{ \left\lparen L
    \right\rparen } \right\rparen }.
\end{equation}
To select the contraction rate, we differentiate the stationary family with respect to
\begin{math}h\end{math} and \begin{math} q = \lambda/h \end{math}, proving that
\begin{math} \xi_{\mathrm{st}} = 0 \end{math} admits a unique root and bounding the
\begin{math}h\end{math}-dependence of the resulting patch.
\begin{lemma}\label{ref:sharp-parameter}
At fixed \begin{math} q = \lambda/h \end{math}, the scalar multiplier satisfies \begin{math} \partial_{q}
\xi_{\mathrm{st}} = - 3h + O \mathopen{}\mathclose{ \left\lparen h^{2} P \mathopen{}\mathclose{ \left\lparen
L \right\rparen } \right\rparen }
\end{math}.
Along a zero of
\begin{math}\xi_{\mathrm{st}}\end{math}, the rates obey
\begin{equation*}
  \lambda^{\prime} \mathopen{}\mathclose{ \left\lparen h \right\rparen } = \tfrac{3}{4} c_{*} + O
    \mathopen{}\mathclose{ \left\lparen hP \mathopen{}\mathclose{ \left\lparen L
    \right\rparen } \right\rparen }, \qquad
  \mathopen{}\mathclose{ \left\lvert v^{\prime} \mathopen{}\mathclose{ \left\lparen h \right\rparen }
    \right\rvert } \leq P \mathopen{}\mathclose{ \left\lparen L \right\rparen }, \qquad
  \beta^{\prime} \mathopen{}\mathclose{ \left\lparen h \right\rparen } = \tfrac{1}{2} c_{*} + O
    \mathopen{}\mathclose{ \left\lparen hP \mathopen{}\mathclose{ \left\lparen L
    \right\rparen } \right\rparen },
\end{equation*}
where \begin{math}P\end{math} is a fixed polynomial and
\begin{math} L = \log \mathopen{}\mathclose{ \left\lparen e/h \right\rparen } \end{math}. Accordingly, the
cutoff scales satisfy
\begin{equation*}
  h \partial_{h} \log \rho = \tfrac{1}{2} + O \mathopen{}\mathclose{ \left\lparen hP
    \mathopen{}\mathclose{ \left\lparen L \right\rparen } \right\rparen }, \qquad
  h \partial_{h} \log r_{J} =
  \frac{1 + O \mathopen{}\mathclose{ \left\lparen hP \mathopen{}\mathclose{ \left\lparen L \right\rparen }
    \right\rparen } }{2 - L_{ r_{J} }^{-1}},
\end{equation*}
and \begin{math} \mathopen{}\mathclose{ \left\lvert \rho_{\tau} \right\rvert } /\rho +
\mathopen{}\mathclose{ \left\lvert \mathopen{}\mathclose{ \left\lparen r_{J}
\right\rparen }_{\tau} \right\rvert } /r_{J} \leq Ch \end{math} whenever
\begin{math} h_{\tau} = O \mathopen{}\mathclose{ \left\lparen h^{2} \right\rparen } \end{math}.
\end{lemma}
\begin{proof}
Write \begin{math} q = \lambda/h \end{math} and
\begin{math} \mathsf{D}_{h} = h \partial_{h} \end{math} at fixed \begin{math}q\end{math}, and
let a dot denote either \begin{math}\mathsf{D}_{h}\end{math} or
\begin{math}\partial_{q}\end{math}.

We differentiate with respect to the parameters before imposing \begin{math} \xi_{\mathrm{st}} = 0 \end{math}.
We compare the graphs at fixed planar parameter on compact subarcs of \begin{math}H\end{math},
in rescaled coordinates at \begin{math} Y = \rho \end{math} and on the bend, and at fixed
horizontal coordinate near the section.
On overlaps we interpolate with cutoffs on the
corresponding scales.
Let \begin{math}W\end{math} be the velocity of these coordinates under
variation of a parameter.
Implicit differentiation of the level equations gives
\begin{equation*}
  \mathopen{}\mathclose{ \left\lVert \nabla W \right\rVert }_{\infty} \leq P
    \mathopen{}\mathclose{ \left\lparen L \right\rparen }, \qquad
  W \cdot n = O \mathopen{}\mathclose{ \left\lparen h/Q \right\rparen }, \qquad
    \mathopen{}\mathclose{ \left\lvert W \right\rvert } = O \mathopen{}\mathclose{ \left\lparen r_{J} P
    \mathopen{}\mathclose{ \left\lparen L \right\rparen } \right\rparen } \quad\text{on the bend},
\end{equation*}
with polynomial bounds for the scaled derivatives.
Extend \begin{math}W\end{math} into the
domain by reflection.
Varying the domain and the evaluation point together gives
\begin{equation*}
  \dot{\Phi} \mathopen{}\mathclose{ \left\lparen P \right\rparen } = \int_{ D
    \mathopen{}\mathclose{ \left\lparen u \right\rparen } } \mathopen{}\mathclose{ \left\lbrace
    \dot{G}_{h} + W \mathopen{}\mathclose{ \left\lparen P \right\rparen }
  \cdot \nabla_{P} G_{h}
  + W \mathopen{}\mathclose{ \left\lparen Q \right\rparen } \cdot \nabla_{Q} G_{h} +
    \mathopen{}\mathclose{ \left\lparen \operatorname{div} W \right\rparen }
  \mathopen{}\mathclose{ \left\lparen Q \right\rparen } G_{h} \right\rbrace } \,dQ,
\end{equation*}
where the explicit derivative of the kernel is absent for \begin{math}\partial_{q}\end{math}.
It is important here to move \begin{math}P\end{math} and \begin{math}Q\end{math} together.
In fact
\begin{equation*}
  \mathopen{}\mathclose{ \left\lparen W \mathopen{}\mathclose{ \left\lparen P \right\rparen } \cdot \nabla_{P}
    + W \mathopen{}\mathclose{ \left\lparen Q \right\rparen } \cdot
    \nabla_{Q} \right\rparen } \log \mathopen{}\mathclose{ \left\lvert P - Q \right\rvert }
  = \frac{\mathopen{}\mathclose{ \left\lparen W \mathopen{}\mathclose{ \left\lparen P \right\rparen } - W
    \mathopen{}\mathclose{ \left\lparen Q \right\rparen } \right\rparen }
    \cdot \mathopen{}\mathclose{ \left\lparen P - Q \right\rparen } }{\mathopen{}\mathclose{ \left\lvert P - Q
      \right\rvert }^{2}}.
\end{equation*}
The right hand side is bounded by \begin{math} \mathopen{}\mathclose{ \left\lVert \nabla W \right\rVert
}_{\infty} \leq P
\mathopen{}\mathclose{ \left\lparen L \right\rparen } \end{math}.
We subtract the same transported integral on the planar lobe.
The estimates
on the strips in the proof of Lemma~\ref{lem:stationary} then give a bound
\begin{math} hP \mathopen{}\mathclose{ \left\lparen L \right\rparen } \end{math} for these terms.
The same
calculation applies to transport of
the planar lobe itself.
The remaining derivative at the target is
\begin{math} W \cdot \nabla\psi \end{math}, of order \begin{math} hP \mathopen{}\mathclose{ \left\lparen L
\right\rparen }
\end{math} on the base levels.

We take \begin{math}Y/\rho\end{math} as coordinate throughout the part sampled by
\eqref{refpatch:front-extension}, and keep the horizontal coordinate
fixed at the outflow extension.
The arguments of both extension
operators are then fixed.
In either moment row the moving boundary
contributes the integral of \begin{math}Y\end{math} or \begin{math}XY\end{math} against the normal displacement.
The latter is bounded by \begin{math} hP \mathopen{}\mathclose{ \left\lparen L \right\rparen } /Q \end{math}
on the retained arc at fixed area
unknown, including the derivative of the transverse factor in the chart.
Integration costs \begin{math} O \mathopen{}\mathclose{ \left\lparen \log L \right\rparen } \end{math}. On
the added front part
its integral is at
most \begin{math} C \rho hP \mathopen{}\mathclose{ \left\lparen L \right\rparen } /
\mathopen{}\mathclose{ \left\lparen \rho L_{\rho} \right\rparen }
\end{math}.
The section is fixed, and the two
traces at each artificial join give opposite endpoint terms.
The affine
term and the area primitive cost \begin{math} hP \mathopen{}\mathclose{ \left\lparen L \right\rparen }
\end{math}, using
\eqref{refpatch:cartan}
and \begin{math} \mathopen{}\mathclose{ \left\lvert \dot{\beta} \right\rvert } \leq Ch \end{math} at fixed
unknowns. Thus
\begin{math} \mathopen{}\mathclose{ \left\lVert \dot{\mathcal{F}}_{ h, \lambda } \right\rVert }_{*} \leq hP
\mathopen{}\mathclose{ \left\lparen L
\right\rparen } \end{math}, since even the larger
weight costs only \begin{math}\epsilon_{L}^{-1}\end{math}.

For completeness take a difference quotient with \begin{math} h > 0 \end{math} fixed
at the point of differentiation.
Delete a strip of width \begin{math}r\end{math}
about the diagonal in the layer integral.
The kernels on what
remains converge uniformly, while the deleted part has operator
norm at most \begin{math} C_{h} r \mathopen{}\mathclose{ \left\lparen 1 + \mathopen{}\mathclose{ \left\lvert
\log r \right\rvert } \right\rparen }
\end{math} in \begin{math}C^{0}\end{math}, uniformly for the
nearby parameters.
The simultaneous derivative has the same
integrable bound.
Letting \begin{math}r\end{math} tend to zero gives convergence in
norm of the averaged linearization.
We can now apply
Lemma~\ref{lem:stationary} to the three equations together before
setting \begin{math} \xi_{\mathrm{st}} = 0 \end{math}.
In particular \begin{math} \mathopen{}\mathclose{ \left\lvert
\dot{\xi}_{\mathrm{st}} \right\rvert } \leq hP \mathopen{}\mathclose{ \left\lparen L \right\rparen } \end{math} and
\begin{equation}
  \label{ref:fixed-q}
  \mathopen{}\mathclose{ \left\lvert v - c_{*} \right\rvert } + \mathopen{}\mathclose{ \left\lvert
    \mathsf{D}_{h} v \right\rvert } +
  \mathopen{}\mathclose{ \left\lvert \partial_{q} v
  \right\rvert }
  + \mathopen{}\mathclose{ \left\lVert \mathsf{D}_{h} u \right\rVert } + \mathopen{}\mathclose{ \left\lVert
    \partial_{q} u \right\rVert } \leq hP
  \mathopen{}\mathclose{ \left\lparen L \right\rparen },
\end{equation}
where the norms refer to the pulled back unknowns.
Integrating their
normal variations as above gives the following bounds for the complete
indicator \begin{math} F = F_{ h, q } \end{math}, with \begin{math}\dot{F}\end{math} a measure in fixed coordinates,
\begin{equation}
  \label{ref:weighted-measures}
  \int Y \mathopen{}\mathclose{ \left\lvert F - S \right\rvert } \leq hP \mathopen{}\mathclose{ \left\lparen L
    \right\rparen }, \qquad \int Y
  \mathopen{}\mathclose{ \left\lvert \dot{F} \right\rvert } \leq hP \mathopen{}\mathclose{ \left\lparen L
    \right\rparen }.
\end{equation}
Near the front we differentiate the first equation of \eqref{refpatch:nonlinear-map}
at fixed height.
Write \begin{math} X = g_{0} \mathopen{}\mathclose{ \left\lparen Y \right\rparen } + d
\mathopen{}\mathclose{ \left\lparen Y
\right\rparen } \end{math} and \begin{math} U = Q_{Y} \dot{d} \end{math}, with
\begin{math} Q_{Y} = \mathopen{}\mathclose{ \left\lvert \psi_{X} \mathopen{}\mathclose{ \left\lparen g_{0}
\mathopen{}\mathclose{ \left\lparen Y \right\rparen }, Y
\right\rparen } \right\rvert } \end{math}. A dot on a function of height in this
calculation is taken before evaluating it at a moving endpoint.
In particular \begin{math} \dot{A}_{0} = \dot{d} \mathopen{}\mathclose{ \left\lparen \rho \right\rparen } +
\dot{\rho} d^{\prime}
\mathopen{}\mathclose{ \left\lparen \rho \right\rparen } \end{math}.
For \begin{math} S < \rho \end{math} write \begin{math} t = 1 - S/\rho \end{math}, \begin{math} T_{j} =
\mathopen{}\mathclose{ \left\lparen 1 + j \right\rparen } \rho - jS \end{math}.
Denote the extension in
\eqref{refpatch:front-extension} by \begin{math}E_{\rho}\end{math}. Then
\begin{align*}
  \lparen E_{\rho} d \rparen^{ \displaystyle \cdot } - E_{\rho} \dot{d}
  = \dot{\rho}\bigg\{& \lparen 1 - \zeta \lparen t \rparen \rparen d^{\prime} \lparen \rho \rparen + \zeta
    \lparen t \rparen \sum_{j} c_{j} \lparen 1 + j \rparen d^{\prime} \lparen T_{j} \rparen \\
  & + \frac{S}{\rho^{2}}\zeta^{\prime} \lparen t \rparen \sum_{j} c_{j}\big \lparen d \lparen T_{j} \rparen
    - d \lparen \rho \rparen \big \rparen \bigg\}.
\end{align*}
This expression vanishes at the join since \begin{math} \sum c_{j} \mathopen{}\mathclose{ \left\lparen 1 + j
\right\rparen } = 0 \end{math}.
Its size is \begin{math} hP \mathopen{}\mathclose{ \left\lparen L \right\rparen } \end{math} by
\eqref{refpatch:frontgain} and
\begin{math} \mathopen{}\mathclose{ \left\lvert \dot{\rho} \right\rvert } \leq C \rho \end{math}. Its
potential at \begin{math}
Y \geq \rho \end{math} is bounded by
\begin{math} ChP \mathopen{}\mathclose{ \left\lparen L \right\rparen } \rho^{2}/Y \end{math}, using
reflection for \begin{math} Y
> 2 \rho \end{math} and integration of
the rescaled logarithm otherwise.

Extend \begin{math}\dot{d}\end{math} to \begin{math} S < \rho \end{math} by \begin{math} E_{\rho} \dot{d}
\end{math}, and denote
the resulting function by \begin{math}b\end{math}.
Writing \begin{math}g\end{math} for the abscissa on
the extended arc, we have
\begin{equation*}
  \frac{1}{2}\int_{0}^{Y} \mathopen{}\mathclose{ \left\lparen g - Sg^{\prime} \right\rparen } \, dS =
    \int_{0}^{Y} g \mathopen{}\mathclose{ \left\lparen
    S \right\rparen } \, dS - \tfrac{1}{2} Yg \mathopen{}\mathclose{ \left\lparen Y \right\rparen }.
\end{equation*}
The endpoint term, combined with the variation of the Hamiltonian
at the observation point, gives \begin{math} V^{Y} b \mathopen{}\mathclose{ \left\lparen Y \right\rparen }
\end{math}.
Hence on the part
above the section the equation for \begin{math}U\end{math} is
\begin{equation*}
  \frac{V^{Y} \mathopen{}\mathclose{ \left\lparen g \mathopen{}\mathclose{ \left\lparen Y \right\rparen }, Y
    \right\rparen } }{Q_{Y}}U \mathopen{}\mathclose{ \left\lparen Y \right\rparen }
  - \int_{0}^{Y_{*}}G_{h} \mathopen{}\mathclose{ \left\lparen \mathopen{}\mathclose{ \left\lparen g
    \mathopen{}\mathclose{ \left\lparen Y \right\rparen }, Y \right\rparen },
    \mathopen{}\mathclose{ \left\lparen g \mathopen{}\mathclose{ \left\lparen S \right\rparen }, S
      \right\rparen } \right\rparen } \, b \mathopen{}\mathclose{ \left\lparen S
    \right\rparen } \, dS
  - \beta\int_{0}^{Y} b \mathopen{}\mathclose{ \left\lparen S \right\rparen } \, dS = f
    \mathopen{}\mathclose{ \left\lparen Y \right\rparen }.
\end{equation*}
We claim that \begin{math} \mathopen{}\mathclose{ \left\lvert f \mathopen{}\mathclose{ \left\lparen Y
\right\rparen } \right\rvert } \leq ChYP
\mathopen{}\mathclose{ \left\lparen L \right\rparen } \end{math} for \begin{math} \rho \leq Y \leq Y_{*}/2
\end{math}. Outside
the front chart, reflection bounds the contribution of the displaced layer by \begin{math} CY \int S\,
\mathopen{}\mathclose{ \left\lvert d \dot{F} \right\rvert } \end{math}.
We use \eqref{ref:weighted-measures}
for this integral
and \eqref{ref:fixed-q} for the scalar columns, in particular for \begin{math}\dot{\xi}_{\mathrm{st}}\end{math}.
In varying \begin{math}G_{h}\end{math} explicitly, the horizontal separation changes by at
most \begin{math} Ch \mathopen{}\mathclose{ \left\lvert X - X^{\prime} \right\rvert } \end{math}. Hence
\eqref{angular-kernel:split}--\eqref{angular-kernel:wall} give the bound \begin{math} ChP
\mathopen{}\mathclose{ \left\lparen L
\right\rparen } G \end{math}, and \begin{math} GF \leq CY \end{math}.
The change from the planar to the
canonical abscissa moves the base by \begin{math} O \mathopen{}\mathclose{ \left\lparen h \right\rparen } \end{math}.
Its local term is bounded by \begin{math}ChYL_{Y}\end{math}, as is its layer after
reflection.
Together with the extension error computed above and its
primitive these are all the terms of \begin{math}f\end{math}.
For \begin{math} Y_{*}/2 \leq Y \leq Y_{*} \end{math}
one can estimate \begin{math}U\end{math} directly by \eqref{ref:fixed-q}.

Let \begin{math} B = \sup_{\rho \leq Y \leq Y_{*}} \mathopen{}\mathclose{ \left\lvert U
\mathopen{}\mathclose{ \left\lparen Y \right\rparen } \right\rvert } / \mathopen{}\mathclose{ \left\lparen
YL_{Y}^{2} \right\rparen } \end{math}.
By the speed comparison after
\eqref{refpatch:stationary-derivative} the multiplier is \begin{math} 1 + o
\mathopen{}\mathclose{ \left\lparen 1 \right\rparen }
\end{math}.
We single out the shells \begin{math}S\geq2Y\end{math} in the linear layer.
The calculation
just before \eqref{refpatch:frontgain} gives the leading coefficient \begin{math}
L_{Y}^{-2}\int_{Y}^{Y_{*}}L_{S}\, dS/S \leq 1/2 \end{math}.
The remaining shells and the cubic remainder
contribute at most \begin{math}CB/L_{Y_{*}}\end{math}.
Below \begin{math}\rho\end{math} the bound
\begin{math}CBL_{\rho}\end{math} on the density gives \begin{math}CB/L_{\rho}\end{math} in the
weighted norm.
Before division the primitive contributes at most \begin{math} ChB\int_{0}^{Y} L_{S}\, dS
\end{math}.
We obtain
\begin{equation*}
  B \leq ChP \mathopen{}\mathclose{ \left\lparen L \right\rparen } + \mathopen{}\mathclose{ \left\lparen
    \tfrac{1}{2} + C/L_{Y_{*}} + o_{h}
    \mathopen{}\mathclose{ \left\lparen 1 \right\rparen } \right\rparen } B.
\end{equation*}
Choose \begin{math}Y_{*}\end{math} first.
For small \begin{math}h\end{math} we get \begin{math} B \leq
ChP \mathopen{}\mathclose{ \left\lparen L \right\rparen } \end{math}.

To estimate the derivative take \begin{math} Y = ly \end{math}, \begin{math} 1/2 < y < 2 \end{math}, and divide
by \begin{math}hlL_{l}^{2}\end{math}.
The logarithmic potential of the local density is
bounded in \begin{math}C^{\alpha}\end{math} on a smaller interval by \begin{math} P
\mathopen{}\mathclose{ \left\lparen L
\right\rparen } \end{math}.
The other shells allow one divided derivative, and for the explicit
variation of the volume kernel the first spatial derivative is
bounded by \begin{math} ChP \mathopen{}\mathclose{ \left\lparen L \right\rparen }
/\mathopen{}\mathclose{ \left\lvert P - P^{\prime} \right\rvert }
\end{math} on either branch.
This is integrable.
By the graph equation and Lemma~\ref{prelim:cauchy} the multiplier
and its reciprocal have \begin{math}C^{1}\end{math} norms bounded by \begin{math} P
\mathopen{}\mathclose{ \left\lparen L
\right\rparen } \end{math} in \begin{math}y\end{math}.
It follows first that \begin{math} U \mathopen{}\mathclose{ \left\lparen ly \right\rparen } /
\mathopen{}\mathclose{ \left\lparen hlL_{l}^{2}
\right\rparen } \end{math} is bounded in \begin{math}C^{\alpha}\end{math}.
At the section use \eqref{refpatch:front-extension} on the left.
The traces agree.
In differentiating the layer we may therefore
subtract the density at the observation point on both sides.
The remainder costs \begin{math} C\int_{0}^{1} t^{ \alpha - 1 }\, dt \end{math} times the
H\"older bound.
The constant part is integrated across the section.
Use the estimate for \begin{math}B\end{math} when the derivative hits the multiplier.
Returning to \begin{math} u_{H} = Q_{Y}d \end{math}, including the derivative of the base factor
if the radial coordinate varies, gives
\begin{equation}
  \label{ref:front-parameter-height}
  \mathopen{}\mathclose{ \left\lvert \dot{u}_{H} \mathopen{}\mathclose{ \left\lparen Y \right\rparen }
    \right\rvert } + Y \mathopen{}\mathclose{ \left\lvert \partial_{Y}
    \dot{u}_{H} \mathopen{}\mathclose{ \left\lparen Y \right\rparen } \right\rvert }
  \leq ChYL_{Y}^{2}P \mathopen{}\mathclose{ \left\lparen L \right\rparen }, \qquad
    \mathopen{}\mathclose{ \left\lvert \dot{A}_{0} \right\rvert } \leq
    ChP \mathopen{}\mathclose{ \left\lparen L \right\rparen }.
\end{equation}
On the sampled annulus the same bounds with polynomial losses hold
through three divided derivatives, by transferring one derivative at
each step in \eqref{ref:local-equation} on nested intervals, as in
Lemma~\ref{ref:annulus}.
In particular the differentiated correction
of the horizontal graph is \begin{math} O \mathopen{}\mathclose{ \left\lparen hP
\mathopen{}\mathclose{ \left\lparen L \right\rparen } \right\rparen }
\end{math} there in scaled \begin{math}H^{3}\end{math}.
For \begin{math} Y < \rho \end{math} integrate the height current by parts, using the
primitive in \eqref{refpatch:nonlinear-map}.
Its endpoint values vanish
for every parameter.
The derivative of the primitive is bounded by
\begin{math} ChYP \mathopen{}\mathclose{ \left\lparen L \right\rparen } \mathopen{}\mathclose{ \left\lparen 1
+ \mathopen{}\mathclose{ \left\lvert \log \mathopen{}\mathclose{ \left\lparen Y/\rho
\right\rparen } \right\rvert } \right\rparen } \end{math} by the same layer estimate, since the
extended density is \begin{math} O \mathopen{}\mathclose{ \left\lparen hP \mathopen{}\mathclose{ \left\lparen
L \right\rparen } \right\rparen } \end{math} and
\begin{math} \int_{ 2Y }^{\rho}Y\, dS/S \leq Y \log \mathopen{}\mathclose{ \left\lparen \rho/Y
\right\rparen } \end{math} when
\begin{math} 2Y < \rho \end{math}.
Thus the front height current and its variation cost \begin{math} Ch \rho^{2}P \mathopen{}\mathclose{ \left\lparen L
\right\rparen } \end{math}.

We can now estimate the terms in the scalar equation. For
\begin{math} \Sigma = \partial_{X} + \partial_{ X^{\prime} } \end{math},
Lemma~\ref{refpatch:kernel} and \eqref{angular-kernel:expansion} give on the fixed box
\begin{equation}
  \label{ref:kernel-parameter}
  \Sigma G_{h} = h k_{1} + R_{h}, \qquad
  \mathopen{}\mathclose{ \left\lvert R_{h} \right\rvert } + \mathopen{}\mathclose{ \left\lvert \mathsf{D}_{h}
    R_{h} \right\rvert } \leq h^{2} P
  \mathopen{}\mathclose{ \left\lparen L \right\rparen } G,
\end{equation}
which combined with \eqref{ref:weighted-measures} controls both variations of the self-moment
error by \begin{math} h^{2} P \mathopen{}\mathclose{ \left\lparen L \right\rparen } \end{math}.
At outflow,
differentiating
\begin{math} Ug^{\prime} = V \end{math} and applying Lemma~\ref{prelim:cauchy}(i) with
\eqref{release:stationaryjets} implies \begin{math} \mathopen{}\mathclose{ \left\lVert \dot{g}^{\prime}
\right\rVert }_{
W^{ 1, p } } \leq hP \mathopen{}\mathclose{ \left\lparen L \right\rparen } \end{math} (\begin{math} 1 < p <
\infty \end{math}), hence
\begin{math} \mathopen{}\mathclose{ \left\lvert \dot{U} \right\rvert } \leq hP
\mathopen{}\mathclose{ \left\lparen L \right\rparen } \end{math} uniformly on
the vertical section and \begin{math} \mathopen{}\mathclose{ \left\lvert \dot{\mathcal{F}}_{I} \right\rvert
} \leq Ch^{2}
P \mathopen{}\mathclose{ \left\lparen L \right\rparen } \end{math} for \begin{math} \mathcal{F}_{I} =
\int_{0}^{H} YU\,dY \end{math}.
Combining these bounds yields
\begin{equation}
  \label{ref:scalar-error}
  \xi_{\mathrm{st}} \mathopen{}\mathclose{ \left\lparen h, q \right\rparen } = h
    \mathopen{}\mathclose{ \left\lparen - 3q + \tfrac{9}{4} c_{*}
    \right\rparen } + \mathcal{E}
  \mathopen{}\mathclose{ \left\lparen h, q \right\rparen }, \qquad
  \mathopen{}\mathclose{ \left\lvert \mathcal{E} \right\rvert } + \mathopen{}\mathclose{ \left\lvert
    \mathsf{D}_{h} \mathcal{E} \right\rvert } +
  \mathopen{}\mathclose{ \left\lvert
  \partial_{q} \mathcal{E} \right\rvert }
  \leq h^{2} P \mathopen{}\mathclose{ \left\lparen L \right\rparen }.
\end{equation}
In particular, \begin{math} \mathopen{}\mathclose{ \left\lparen \xi_{\mathrm{st}} \right\rparen }_{q} = - 3h
+ O \mathopen{}\mathclose{ \left\lparen
h^{2} P \mathopen{}\mathclose{ \left\lparen L
\right\rparen } \right\rparen } \end{math}.
Implicit differentiation at
\begin{math} \xi_{\mathrm{st}} = 0 \end{math} now gives \begin{math} \mathopen{}\mathclose{ \left\lvert q^{\prime}
\right\rvert } \leq P \mathopen{}\mathclose{ \left\lparen L \right\rparen } \end{math},
\begin{math} \lambda^{\prime} = q + hq^{\prime} \end{math},
\begin{math} v^{\prime} = O \mathopen{}\mathclose{ \left\lparen P \mathopen{}\mathclose{ \left\lparen L
\right\rparen } \right\rparen } \end{math},
\begin{math} \beta^{\prime}
  = 2 \lambda^{\prime} - v - hv^{\prime} \end{math}, and the cutoff derivatives from
\begin{math} \rho = \gamma \sqrt{J_{0}} \end{math} and
\begin{math} r_{J}^{2} L_{ r_{J} }/\pi = J_{0} \end{math}.
\end{proof}

Setting \begin{math} \xi_{\mathrm{st}} = 0 \end{math} now determines the reference patch.

\begin{proposition}\label{refpatch:reference}\label{r84:reference}
For every sufficiently small \begin{math} h > 0 \end{math}, the equation
\begin{math} \xi_{\mathrm{st}} = 0 \end{math} has a unique root in the prescribed interval for
\begin{math}q\end{math}, determining a compactly supported reference indicator
\begin{math}F_{h}\end{math} with a single joined free arc through the retained main arc, the
rear transition arc, the outflow section, and the fixed interval beyond it.
The retained body has
impulse \begin{math}I_{*}\end{math} and zero mixed moment.
On a fixed neighborhood of the
outflow, its graph satisfies \eqref{release:stationaryjets}.
Its velocity in the rescaled
coordinates is tangent to that arc, with rates
\begin{equation}
  \label{refpatch:parameters}
  \lambda \mathopen{}\mathclose{ \left\lparen h \right\rparen } = \tfrac{3}{4} c_{*} h + O
    \mathopen{}\mathclose{ \left\lparen h^{2} P \mathopen{}\mathclose{ \left\lparen L
    \right\rparen } \right\rparen }, \qquad
  v \mathopen{}\mathclose{ \left\lparen h \right\rparen } = c_{*} + O \mathopen{}\mathclose{ \left\lparen h
    \right\rparen }, \qquad \beta \mathopen{}\mathclose{ \left\lparen h
    \right\rparen } = \tfrac{1}{2} c_{*}
  h + O \mathopen{}\mathclose{ \left\lparen h^{2} P \mathopen{}\mathclose{ \left\lparen L \right\rparen }
    \right\rparen } > 0,
\end{equation}
and positive outgoing flux \begin{math} J_{h} = \beta \mathopen{}\mathclose{ \left\lvert
D_{h}^{\mathrm{ret}} \right\rvert }
  =
\tfrac{1}{2} c_{*} \mathopen{}\mathclose{ \left\lvert D \right\rvert } h + O
\mathopen{}\mathclose{ \left\lparen h^{2} L^{N} \right\rparen } \end{math}.
The front
and closing boundary-equation residuals satisfy \eqref{refpatch:outerdefect} and
\eqref{refpatch:frontdefect}.
The selected graph satisfies \eqref{refpatch:frontgain} and the
parameter bound
\begin{equation}
  \label{refpatch:slow}
  h \mathopen{}\mathclose{ \left\lVert \partial_{h} \mathopen{}\mathclose{ \left\lparen u_{H}, u_{C}, u_{O},
    v, \lambda \right\rparen } \right\rVert } \leq ChP
  \mathopen{}\mathclose{ \left\lparen L \right\rparen }.
\end{equation}
Both graph bounds hold in their required fixed-order scaled spatial versions.
All constants are
independent of any terminal time.
\end{proposition}
\begin{proof}
By \eqref{refpatch:scalarfit} the function changes sign between the two values \begin{math} q = 3c_{*}/4
\pm \epsilon \end{math}.
The left hand side of \eqref{ref:scalar-error} decreases strictly with
\begin{math}q\end{math} by Lemma~\ref{ref:sharp-parameter}, so the root is unique and
\begin{math}\lambda\end{math} has the stated bound.
On the ball \eqref{refpatch:ball} we have \begin{math}
\mathopen{}\mathclose{ \left\lvert v - c_{*} \right\rvert } = \mathopen{}\mathclose{ \left\lvert a
\right\rvert } \leq C_{0} h \end{math},
which gives the
estimate for \begin{math}\beta\end{math}.
Finally we differentiate \eqref{ref:fixed-q} and use the bound
\begin{math} \mathopen{}\mathclose{ \left\lvert q^{\prime} \mathopen{}\mathclose{ \left\lparen h
\right\rparen } \right\rvert } \leq P \mathopen{}\mathclose{ \left\lparen L
\right\rparen } \end{math} of Lemma~\ref{ref:sharp-parameter} to obtain \eqref{refpatch:slow}.

To compute the flux we integrate \begin{math} \operatorname{div} V = \beta \end{math} over
\begin{math}D_{h}^{\mathrm{ret}}\end{math}.
Neither \begin{math} Y = 0 \end{math} nor the tangent arc contributes.
The fluxes at the front junction cancel by \eqref{refpatch:frontdefect} and the closing segment is beyond
the section.
We obtain \begin{math} J_{h} = \beta \mathopen{}\mathclose{ \left\lvert D_{h}^{\mathrm{ret}} \right\rvert }
\end{math} and hence
\begin{equation*}
  J_{h} - J_{0} = \beta \mathopen{}\mathclose{ \left\lparen \mathopen{}\mathclose{ \left\lvert
    D_{h}^{\mathrm{ret}} \right\rvert } -
  \mathopen{}\mathclose{ \left\lvert D \right\rvert } \right\rparen } - h \mathopen{}\mathclose{ \left\lparen v -
  c_{*} \right\rparen } \mathopen{}\mathclose{ \left\lvert D \right\rvert }
  = O \mathopen{}\mathclose{ \left\lparen h^{2} P \mathopen{}\mathclose{ \left\lparen L \right\rparen }
    \right\rparen },
\end{equation*}
by \eqref{refpatch:ball}, the rear opening and
\begin{math} v - c_{*} = O \mathopen{}\mathclose{ \left\lparen h \right\rparen } \end{math}.
The remaining
assertions follow from
Lemmas~\ref{lem:stationary}--\ref{ref:sharp-parameter}.
\end{proof}

\section{Transport of the patch boundary near the contact points}
\label{sec:material}

\begin{figure}[htbp]
\centering
\noindent\includegraphics[pagebox=cropbox]{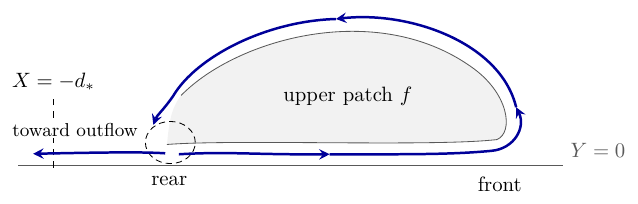}\par
\caption{The two paths out of the rear neighborhood.
The gap is
enlarged.}\label{fig:rear-routes}
\end{figure}

The reference patch meets the symmetry line.
The moving patch leaves a gap above it.
We want to estimate
how much of the fluid in this gap can return to the rear.
As in Subsection~\ref{guide:boundary} we follow
the comparison set \begin{math}F\end{math} with the velocity of \begin{math}f\end{math}, denoted in
local coordinates by \begin{math} V = \mathopen{}\mathclose{ \left\lparen u, v \right\rparen } \end{math}.
Figure~\ref{fig:rear-routes} shows the two possible paths for fluid in \begin{math} F\setminus f
\end{math}. A particle can enter the wake directly or follow the lower edge.
In the latter case it must
turn at the front and follow the upper edge before it can return.
In Proposition~\ref{mat:passage} we
estimate four scaled derivatives through this turn.
The bound on the width of the returning strip then
gives a flux \begin{math} o \mathopen{}\mathclose{ \left\lparen J \right\rparen } \end{math} if the initial
gap is sufficiently small
(Lemma~\ref{mat:rear-return}).

Throughout Sections~\ref{sec:material}--\ref{sec:completion} and the appendices we consider an
exact Euler solution on any \begin{math} \mathopen{}\mathclose{ \left\lbrack \tau_{0}, T_{1} \right\rbrack }
\subset \mathopen{}\mathclose{ \left\lbrack \tau_{0}, T
\right\rbrack } \end{math} where the bounds of Subsection~\ref{sec:bootstrap-summary} hold.
All constants
in the estimates below are independent of \begin{math}T\end{math}.
The local regularity needed
to differentiate the transported comparison arc, including where it agrees with
the patch, follows from Lemma~\ref{continuation:lemma}.

\subsection{The two routes from the rear contact point}\label{sec:rear-routes}

To locate the two exits we estimate the displacement from the reference arc
and the flux between two moving graphs.

On the reference curve \begin{math}\Gamma\end{math} let \begin{math} d \ell = Q\,ds \end{math},
\begin{math} T_{\ell} = k_{\Gamma} n \end{math}.
For the normal graph
\begin{math} Z = \Gamma + \eta n \end{math} we have
\begin{equation*}
  Z_{\ell} = \mathopen{}\mathclose{ \left\lparen 1 - k_{\Gamma} \eta \right\rparen } T + \eta_{\ell} n, \qquad
  p = Q \mathopen{}\mathclose{ \left\lparen \eta - k_{\Gamma} \eta^{2}/2 \right\rparen },
\end{equation*}
so \begin{math}p\,ds\end{math} represents the signed area between the two arcs.
Recall that
\begin{math} L_{h} = \log \mathopen{}\mathclose{ \left\lparen e/h \right\rparen } \end{math},
\begin{math} \rho \sim \sqrt{h} \end{math} and \begin{math} r_{J} \sim \sqrt{h/L_{h}} \end{math}.
On the rear transition arc we have
\begin{equation*}
  \ell_{C} \sim \frac{\log L_{h}}{L_{h}}, \qquad
  c \rho \sqrt{L_{h}} \leq Q \leq C \rho L_{h}, \qquad Qr_{J} \geq ch,
\end{equation*}
where \begin{math}\ell_{C}\end{math} is the length in the variable \begin{math}s\end{math}.
Applying \begin{math} \mathopen{}\mathclose{ \left\lVert p \right\rVert }_{\infty} \leq C
\mathopen{}\mathclose{ \left\lparen \ell_{C}^{ - 1/2 } \mathopen{}\mathclose{ \left\lVert
p \right\rVert }_{2} +
  \ell_{C}^{ 1/2 } \mathopen{}\mathclose{ \left\lVert p_{s} \right\rVert }_{2} \right\rparen } \end{math}
and using \begin{math} \mathcal{Y}_{G} \leq hL_{h}^{ - B_{G} } \end{math} from
Subsection~\ref{sec:parameter-choice}, we obtain
\begin{equation}
  \label{mat:rear-arc-bound}
  \frac{\mathopen{}\mathclose{ \left\lvert \eta \right\rvert } }{r_{J}} + \mathopen{}\mathclose{ \left\lvert
    \eta_{\ell} \right\rvert } \leq
  P \mathopen{}\mathclose{ \left\lparen L_{h} \right\rparen } \frac{\mathcal{Y}_{G}}{h} = o
    \mathopen{}\mathclose{ \left\lparen 1 \right\rparen }
\end{equation}
along the rear transition arc.

Both routes are governed by the same area identity.
In area-preserving coordinates
\begin{math} \mathopen{}\mathclose{ \left\lparen s, z \right\rparen } \end{math} let
\begin{math} z = g_{\pm} \mathopen{}\mathclose{ \left\lparen \tau, s \right\rparen } \end{math} be two graphs
transported by
\begin{math}V\end{math}.
Their distance in the \begin{math}z\end{math} direction is
\begin{math} b = g_{+} - g_{-} \end{math} and the mean velocity in the \begin{math}s\end{math}
direction is \begin{math} c = b^{-1} \int_{ g_{-} }^{ g_{+} } V^{s}\,dz \end{math} where
\begin{math} b > 0 \end{math}. Integrating
\begin{math} \operatorname{div} V = \beta \mathopen{}\mathclose{ \left\lparen \tau \right\rparen } \end{math}
between the graphs gives
\begin{equation}
  \label{mat:column-balance}
  b_{\tau} + \mathopen{}\mathclose{ \left\lparen cb \right\rparen }_{s} = \beta b, \qquad
  b \mathopen{}\mathclose{ \left\lparen \tau, s \mathopen{}\mathclose{ \left\lparen \tau \right\rparen }
    \right\rparen } = b \mathopen{}\mathclose{ \left\lparen \tau_{1}, s
    \mathopen{}\mathclose{ \left\lparen \tau_{1} \right\rparen } \right\rparen }
  \exp\!\mathopen{}\mathclose{ \left\lparen \int_{ \tau_{1} }^{\tau} \mathopen{}\mathclose{ \left\lparen
    \beta - \partial_{s} c \right\rparen } \mathopen{}\mathclose{ \left\lparen u, s
  \mathopen{}\mathclose{ \left\lparen u \right\rparen } \right\rparen } \,du \right\rparen },
  \qquad s^{\prime} = c.
\end{equation}
Thus the flux through \begin{math} s = \sigma \mathopen{}\mathclose{ \left\lparen \tau \right\rparen } \end{math} is
\begin{math} \mathopen{}\mathclose{ \left\lparen c - \sigma^{\prime} \right\rparen } b \end{math} and the
logarithmic rate of change of
the width along \begin{math} s^{\prime} = c \end{math} is \begin{math} \beta - c_{s} \end{math}.

Away from the contacts the speed along \begin{math} Y = 0 \end{math} is bounded below. Passage
across the middle takes bounded time and changes the width by a bounded factor.
At distance
\begin{math}x\end{math} from either contact the speed is comparable to
\begin{math}xL_{x}\end{math}. Since
\begin{equation*}
  \int_{ \sqrt{h/L_{h}} }^{ x_{*} } \frac{dx}{xL_{x}} \leq C \log L_{h},
\end{equation*}
and the same bound holds with lower limit \begin{math}\rho\end{math}, the time from the rear
exit to \begin{math} x = \rho \end{math} at the front is at most
\begin{math} C_{\mathrm{tr}} \log L_{h} \end{math}.

At \begin{math} X = - d_{*} \end{math} the occupied interval
\begin{math} I \mathopen{}\mathclose{ \left\lparen \tau \right\rparen } \end{math} carries flux \begin{math}
\int_{ I \mathopen{}\mathclose{ \left\lparen \tau
\right\rparen } } - V_{f}^{X}\,dY = J + o \mathopen{}\mathclose{ \left\lparen J \right\rparen } \end{math} with
\begin{math} J \sim h \end{math}.
We assume for now that the upper gap returns at the prescribed
angle with relative flux at most \begin{math}J/4\end{math}. Lemma~\ref{mat:rear-return} improves
this bound at \begin{math} Y = \rho \end{math}.
There the returning fluid lies to the left of the
rear trajectory at distance comparable to
\begin{math} J_{0}/ \mathopen{}\mathclose{ \left\lparen \rho L_{\rho} \right\rparen } \end{math}.
The second part of
Lemma~\ref{mat:rear-return}
shows that these particles then pass into the wake.

\subsection{The rear trajectory and the lower gap}

The separating trajectory on \begin{math} Y = 0 \end{math} must solve
\begin{math} X^{\prime} = u_{f} \mathopen{}\mathclose{ \left\lparen X, 0 \right\rparen } \end{math}. For
higher derivatives it is
convenient to compare \begin{math}u_{f}\end{math} with \begin{math}u_{F}\end{math} in the same
frame, since \begin{math}F\end{math} fills a half-disk about the rear contact \begin{math}
\mathopen{}\mathclose{ \left\lparen
- 1, 0 \right\rparen } \end{math}.
\begin{lemma}\label{lem:rearfield}
Suppose \begin{math}F\end{math} fills the upper half-disk of radius
\begin{math}cr_{J}\end{math} about \begin{math} \mathopen{}\mathclose{ \left\lparen - 1, 0 \right\rparen }
\end{math}.
Assume the bounds
\begin{math} \mathcal{Y}_{E} \leq h L_{h}^{-B_{C}} \end{math} and
\begin{math} \mathcal{Y}_{G} \leq h L_{h}^{-B_{G}} \end{math} of
Subsection~\ref{sec:bootstrap-summary}, so that \eqref{mat:rear-arc-bound} holds.
Suppose also that the lower gap there has height
\begin{math} b \leq h^{ N_{\mathrm{gap}} } \end{math} and slope
\begin{math} r_{J} \mathopen{}\mathclose{ \left\lvert b^{\prime} \right\rvert } \leq CMb \end{math}, with
\begin{math} M = h^{ - \kappa_{\mathrm{r}} } \end{math}.
For small fixed
\begin{math}\kappa_{\mathrm{r}}\end{math} and large \begin{math}N_{\mathrm{gap}}\end{math}, on
the interior segment of the diameter used for the rear trajectory and the two exits,
\begin{equation}
  \label{mat:rear-field}
  cL_{h} \leq \partial_{X} u_{f} \leq CL_{h}, \qquad
  \mathopen{}\mathclose{ \left\lvert u_{f} \mathopen{}\mathclose{ \left\lparen - 1 \right\rparen }
    \right\rvert } \leq Cr_{J}, \qquad
  r_{J}^{ j - 1 } \mathopen{}\mathclose{ \left\lvert \partial_{X}^{j} u_{F} \right\rvert } \leq C_{j} \quad
    \mathopen{}\mathclose{ \left\lparen 2 \leq j
  \leq 5 \right\rparen }.
\end{equation}
\end{lemma}
\begin{proof}
Write \begin{math} f_{w} = f \mathbf{1}_{ X < - d_{*} } \end{math} and
\begin{equation*}
  f = F_{h} + \mathopen{}\mathclose{ \left\lparen f_{B} - F_{h} \mathbf{1}_{ X > - d_{*} } \right\rparen }
  + \mathopen{}\mathclose{ \left\lparen f_{w} - F_{h} \mathbf{1}_{ X < - d_{*} } \right\rparen }.
\end{equation*}
In a half-disk of radius \begin{math} \ell = cr_{J} \end{math} about the rear contact the planar
potential is \begin{math} O \mathopen{}\mathclose{ \left\lparen \ell^{2} L_{\ell} \right\rparen } \end{math},
smaller in modulus than
\begin{math}J_{0}\end{math} for \begin{math}c\end{math} small.
The level
\begin{math} - J_{0} \end{math} thus stays outside this disk. Since
\begin{math} Q \gtrsim r_{J} L_{h} \end{math} on the arc, \eqref{refpatch:ball} displaces it by
\begin{math} o \mathopen{}\mathclose{ \left\lparen r_{J} \right\rparen } \end{math}.
The local body
difference is therefore just
the negative of the lower gap.

We first estimate the velocity of the reference patch.
The annuli \begin{math} C \rho < \ell < c \end{math} give
\begin{math} \pi^{-1} \log \mathopen{}\mathclose{ \left\lparen 1/\rho \right\rparen } + O
\mathopen{}\mathclose{ \left\lparen 1 + \log L_{h}
\right\rparen } \end{math} in
the first derivative, as in Lemma~\ref{spectral:contact}.
Down to \begin{math}cr_{J}\end{math}
the additional contribution is
\begin{math} O \mathopen{}\mathclose{ \left\lparen 1 + \log \mathopen{}\mathclose{ \left\lparen \rho/r_{J}
\right\rparen } \right\rparen } \end{math}.
The ring correction
is \begin{math} O \mathopen{}\mathclose{ \left\lparen hP \mathopen{}\mathclose{ \left\lparen L_{h}
\right\rparen } \right\rparen } \end{math}.

At \begin{math} X = - 1 \end{math} the difference from the planar contact velocity is
\begin{math} O \mathopen{}\mathclose{ \left\lparen r_{J} \right\rparen } \end{math} by the local kernel
bound, \begin{math} \int_{
cr_{J} }^{c} h\,d \ell/\mathopen{}\mathclose{ \left\lparen \ell^{2} L_{\ell} \right\rparen } = O
\mathopen{}\mathclose{ \left\lparen r_{J}
\right\rparen } \end{math} for
the rear opening, and the \begin{math} O \mathopen{}\mathclose{ \left\lparen hP
\mathopen{}\mathclose{ \left\lparen L_{h} \right\rparen } \right\rparen }
\end{math} error in the frame velocity.
For \begin{math} j \geq 2 \end{math} use \begin{math} F = 1 \end{math} above the segment and
subtract \begin{math} - \mu^{2} Y^{2}/2 \end{math} in the half-disk.
The exterior contribution to
\begin{math} \partial_{X}^{j} u_{F} \end{math} is at most \begin{math} C_{j} \int_{ cr_{J} }^{1}
\ell^{ - j }\,d \ell \leq C_{j} r_{J}^{ 1 - j } \end{math}.

For the change due to the upper arc, \begin{math}j\end{math} tangential derivatives of the wall
kernel cost \begin{math} C_{j} \ell^{ - 1 - j } \end{math},
\begin{math} \ell \geq cr_{J} \end{math}. Cauchy--Schwarz in
\begin{math} ds \sim d \ell/ \mathopen{}\mathclose{ \left\lparen \ell L_{\ell} \right\rparen } \end{math},
\eqref{mat:rear-arc-bound}
and summation give \begin{math} P \mathopen{}\mathclose{ \left\lparen L_{h} \right\rparen } \mathcal{Y}_{G}
r_{J}^{ - 1 - j } = o
\mathopen{}\mathclose{ \left\lparen
r_{J}^{ 1 - j } \right\rparen } \end{math}.
The separated lower gap, the wake \eqref{wake:returns} and the
reference strip beyond the section give \begin{math} O \mathopen{}\mathclose{ \left\lparen hP
\mathopen{}\mathclose{ \left\lparen L_{h} \right\rparen }
\right\rparen } = o
\mathopen{}\mathclose{ \left\lparen r_{J} \right\rparen } \end{math} for each fixed derivative.

The remaining local source is the strip
\begin{math} 0 < Y^{\prime} < b \mathopen{}\mathclose{ \left\lparen s \right\rparen } \end{math} of height at most
\begin{math} B = h^{ N_{\mathrm{gap}} } \end{math} and relative slope
\begin{math} r_{J} \mathopen{}\mathclose{ \left\lvert b^{\prime} \right\rvert } \leq CMb \end{math}.
Its planar velocity
on \begin{math} Y = 0 \end{math} is
\begin{equation*}
  u_{b} \mathopen{}\mathclose{ \left\lparen x, 0 \right\rparen } = \frac{1}{2 \pi} \int
    \log\!\mathopen{}\mathclose{ \left\lparen 1 + \frac{b
  \mathopen{}\mathclose{ \left\lparen s \right\rparen }^{2}}{\mathopen{}\mathclose{ \left\lparen x - s
    \right\rparen }^{2}} \right\rparen } ds,
  \qquad \mathopen{}\mathclose{ \left\lvert u_{b} \mathopen{}\mathclose{ \left\lparen x, 0 \right\rparen }
    \right\rvert } \leq B.
\end{equation*}
Introducing a smooth cutoff \begin{math} \eta \mathopen{}\mathclose{ \left\lparen s \right\rparen } \end{math} equal to
\begin{math}1\end{math} on \begin{math} \mathopen{}\mathclose{ \left\lvert s - x \right\rvert } < \ell =
cr_{J} \mathopen{}\mathclose{ \left\lparen
1 + M \right\rparen }^{-2} \end{math} and integrating by parts in \begin{math}s\end{math} yields
\begin{math} \mathopen{}\mathclose{ \left\lvert \partial_{x} u_{b} \mathopen{}\mathclose{ \left\lparen x, 0
\right\rparen } \right\rvert } \leq C \mathopen{}\mathclose{ \left\lbrace
MB/r_{J} + \mathopen{}\mathclose{ \left\lparen B/\ell \right\rparen }^{2} \right\rbrace } \end{math}, with the
complement integrating
\begin{math} B^{2} \mathopen{}\mathclose{ \left\lvert z \right\rvert }^{-3} \end{math}.
By Remark~\ref{rem:ring-lift},
the axisymmetric corrections add \begin{math} O \mathopen{}\mathclose{ \left\lparen hB + h^{2}
\mathopen{}\mathclose{ \left\lparen 1 + L_{h} \right\rparen } B
\right\rparen } = o \mathopen{}\mathclose{ \left\lparen 1 \right\rparen } \end{math} to \begin{math}
\partial_{X} u_{b} \end{math} on
\begin{math} Y = 0 \end{math} for small \begin{math}\kappa_{\mathrm{r}}\end{math} and large
\begin{math}N_{\mathrm{gap}}\end{math}.
Combining these bounds proves \eqref{mat:rear-field}.
\end{proof}

Let \begin{math} \ell = r_{J}/L_{h} \end{math}.
At \begin{math} X = - 1 \pm K \ell \end{math} the
velocity relative to the moving endpoint points out of the interval. Indeed, by
\eqref{mat:rear-field} the change in \begin{math}u_{f}\end{math} from the center to either
endpoint has magnitude at least \begin{math} cK \ell L_{h} \end{math}, whereas \begin{math}
\mathopen{}\mathclose{ \left\lvert
\ell^{\prime} \right\rvert } \leq Ch \ell \end{math}.
Choose \begin{math}K\end{math} large enough
to dominate the \begin{math} O \mathopen{}\mathclose{ \left\lparen r_{J} \right\rparen } \end{math} error at
\begin{math} X = - 1 \end{math}.
The interval is then invariant backwards in time, so we prescribe
\begin{math} A_{R} \mathopen{}\mathclose{ \left\lparen T \right\rparen } = - 1 \end{math}. In
Subsection~\ref{selection:continuation} we justify this choice
when the estimates hold only up to \begin{math} T_{1} < T \end{math}.
While the
hypotheses of Lemma~\ref{lem:rearfield} hold we have
\begin{equation}
  \label{mat:rear-inverse}
  A_{R}^{\prime} = u_{f} \mathopen{}\mathclose{ \left\lparen \tau, A_{R} \right\rparen }, \qquad
    \mathopen{}\mathclose{ \left\lvert A_{R} + 1 \right\rvert }
  \leq C r_{J}/L_{h}.
\end{equation}
The initial lower boundary is flat for
\begin{math} \mathopen{}\mathclose{ \left\lvert x + 1 \right\rvert } < 5ar_{J} \end{math}.
This contains
\begin{math} \mathopen{}\mathclose{ \left\lvert x - A_{R} \right\rvert } < 4ar_{J} \end{math} for every
trajectory in the
tube.
The construction of the initial patch is therefore independent of the terminal condition.

Since \begin{math} \operatorname{div} V = \beta \ll L_{h} \end{math} and
\begin{math} \partial_{X} u_{f} \sim L_{h} \end{math} in the rear cell, horizontal expansion there
compresses the gap in the vertical direction.

\begin{lemma}\label{lem:rearheight}
Suppose the initial lower gap has height at most \begin{math}\varepsilon_{0}\end{math} in the
rear cell and the adjoining lower gap has height at most
\begin{math} B_{R} = h^{ N_{\mathrm{gap}} } \end{math}.
Then each characteristic of the gap
leaving the cell at time \begin{math}s\end{math} has height
\begin{equation}
  \label{mat:rear-feed}
  Y_{\mathrm{exit}} \mathopen{}\mathclose{ \left\lparen s \right\rparen } \leq C \varepsilon_{0}
  \exp\!\mathopen{}\mathclose{ \left\lparen - \sigma \int_{ \tau_{0} }^{s} L_{h}
    \mathopen{}\mathclose{ \left\lparen \eta \right\rparen } \,d \eta \right\rparen }
\end{equation}
for a constant \begin{math} \sigma > 0 \end{math} independent of \begin{math}h\end{math}.
\end{lemma}
\begin{proof}
Let \begin{math}\rho_{R}\end{math} be a small fixed multiple of \begin{math}r_{J}\end{math}
inside the semidisc, with \begin{math} B_{R} \ll \rho_{R} \end{math}.
At distance
\begin{math}d\end{math} from an outgoing face and \begin{math} Y \leq B_{R}/4 \end{math},
reflection yields
\begin{equation}
  \label{mat:edge}
  \frac{\mathopen{}\mathclose{ \left\lvert V_{\mathrm{out}}^{Y} \mathopen{}\mathclose{ \left\lparen x, Y
    \right\rparen } \right\rvert } }{Y}
  \leq C \log \mathopen{}\mathclose{ \left\lparen 1 + B_{R}^{2}/d^{2} \right\rparen }, \qquad
  \int_{0}^{\infty} \log \mathopen{}\mathclose{ \left\lparen 1 + B_{R}^{2}/d^{2} \right\rparen } \,dd = \pi B_{R}.
\end{equation}
Choose a smooth cutoff \begin{math}\chi\end{math} with \begin{math} \chi = 0 \end{math} on
\begin{math} \mathopen{}\mathclose{ \left\lbrack 0, 1/3 \right\rbrack } \end{math} and \begin{math} \chi = 1
\end{math} on
\begin{math} \mathopen{}\mathclose{ \left\lbrack 1/2, 1 \right\rbrack } \end{math}, put
\begin{math} \theta = B_{R}/\rho_{R} \end{math}, and define
\begin{equation*}
  \Psi_{\theta} \mathopen{}\mathclose{ \left\lparen y \right\rparen } = \int_{0}^{
    \mathopen{}\mathclose{ \left\lvert y \right\rvert } } \chi
    \mathopen{}\mathclose{ \left\lparen z \right\rparen }
  \log\!\mathopen{}\mathclose{ \left\lparen 1 + \frac{\theta^{2}}{\mathopen{}\mathclose{ \left\lparen 1 - z
    \right\rparen }^{2}} \right\rparen } dz,
  \qquad
  W_{R} \mathopen{}\mathclose{ \left\lparen \tau, x \right\rparen } = \exp \mathopen{}\mathclose{ \left\lbrace
    M \Psi_{\theta} \mathopen{}\mathclose{ \left\lparen x/\rho_{R}
    \right\rparen } /L_{h} \right\rbrace }.
\end{equation*}
Since \begin{math} \mathopen{}\mathclose{ \left\lvert B_{R}^{\prime}/B_{R} \right\rvert } = O_{N}
\mathopen{}\mathclose{ \left\lparen h \right\rparen } \end{math},
\begin{math} W_{R} = 1 + O \mathopen{}\mathclose{ \left\lparen MB_{R}/ \mathopen{}\mathclose{ \left\lparen
\rho_{R} L_{h} \right\rparen } \right\rparen }
\end{math}, and
the relative face speed is \begin{math} \geq c \rho_{R} L_{h} \end{math}, we obtain \begin{math}
\mathopen{}\mathclose{ \left\lparen
\partial_{\tau} + u \partial_{x} \right\rparen } \log W_{R} \geq cM \log \mathopen{}\mathclose{ \left\lparen
1 + B_{R}^{2}/d^{2}
\right\rparen } - o \mathopen{}\mathclose{ \left\lparen 1 \right\rparen } \end{math} in the outer half-cell (and
\begin{math} \geq - o \mathopen{}\mathclose{ \left\lparen 1 \right\rparen } \end{math} in the inner half). Fixing
\begin{math}M\end{math} above the constant in \eqref{mat:edge}, the function \begin{math} H_{R}
\mathopen{}\mathclose{ \left\lparen \tau, x \right\rparen } = \varepsilon_{0} e^{ - \sigma \int_{ \tau_{0}
}^{\tau} L_{h} } W_{R}
\mathopen{}\mathclose{ \left\lparen
\tau, x \right\rparen } \end{math} (\begin{math} 0 < \sigma < c/2 \end{math}) is a strict upper barrier:
at \begin{math} b = H_{R} \end{math}, the reference term in the graph equation is at most
\begin{math} - cL_{h} H_{R} \end{math}, the interior strip contributes
\begin{math} O \mathopen{}\mathclose{ \left\lparen H_{R} \right\rparen } \end{math}, and the derivative of
\begin{math}W_{R}\end{math} absorbs \eqref{mat:edge}.
Passing to the exit face yields
\eqref{mat:rear-feed}.
\end{proof}

\subsection{Choosing the initial distance from the symmetry line}

At the front we deform the completed reference graph and the upper edge by the same map. They
coincide outside the opening described below.
To keep the lower edge within
\begin{math} h^{ N_{\mathrm{gap}} } \end{math} of \begin{math} Y = 0 \end{math} throughout the
passage we take its initial height on the flat part to be
\begin{equation}
  \label{mat:seed}
  \varepsilon_{0} = \exp \mathopen{}\mathclose{ \left\lbrace - 2L_{h} \mathopen{}\mathclose{ \left\lparen
    \tau_{0} \right\rparen }^{ P_{0} } \right\rbrace }, \qquad
  P_{0} > C_{\mathrm{mod}} C_{\mathrm{tr}} + 2,
\end{equation}
where \begin{math}C_{\mathrm{mod}}\end{math} is the velocity-modulus constant and
\begin{math}C_{\mathrm{tr}}\end{math} the outer transit constant.
We are free to increase \begin{math}P_{0}\end{math} by a fixed amount and do so, if necessary, for the
estimate on the outgoing lower edge after
Lemma~\ref{rear:trace}.
Here all lengths are taken at \begin{math}\tau_{0}\end{math}.
We align the
coordinates with the reference contacts as in \eqref{mat:fixed-speed}, centering at \begin{math} - 1
\end{math} at the rear.
This choice is independent of the trajectory prescribed at time \begin{math}T\end{math}.

We now choose the lower edge so that its flux \begin{math} Q_{0} = U_{0} b_{0} \end{math} becomes constant
a short distance past the right exit.
Here \begin{math}U_{0}\end{math} is given by
\eqref{mat:fixed-speed}.
We take \begin{math} b_{0} = \varepsilon_{0} \end{math} for \begin{math} x + 1
\leq 6ar_{J} \end{math} and continue from there by solving \begin{math} \mathopen{}\mathclose{ \left\lparen
\log Q_{0} \right\rparen }_{x} = \chi \mathopen{}\mathclose{ \left\lparen \mathopen{}\mathclose{ \left\lparen x + 1
\right\rparen } /r_{J} \right\rparen }
\,U_{0}^{\prime}/U_{0} \end{math}.
The smooth cutoff \begin{math} 0 \leq \chi \leq 1 \end{math} equals one
up to \begin{math}6a\end{math} and vanishes from \begin{math}8a\end{math} onwards.
The contact
expansion gives \begin{math} U_{0}^{\prime} > 0 \end{math} on the join.
Hence \begin{math} 0 \leq
\partial_{\sigma} \log Q_{0} \leq C L_{h} \end{math}, and the constant value
\begin{math}Q_{\mathrm{f}}\end{math} beyond the join satisfies \begin{math} Q_{\mathrm{f}}   \sim
\varepsilon_{0} r_{J} L_{ r_{J} }
\end{math}.

In the divided coordinate on the join, differentiation gives bounded normalized derivatives through order
four.
Farther along the passage we obtain the same bounds on the lengths \begin{math}U_{0}/L_{h}\end{math} of
Lemma~\ref{lem:gapenergy} by \eqref{mat:fixed-speed-jets}.
On the other side of the rear
cell the lower edge stays flat up to and through the initial outflow collar.

The bound \begin{math} b_{0} \leq C \varepsilon_{0} \end{math} holds up to the incoming section
\begin{math} 1 - x = \rho \end{math}.
On approaching the front more closely, write
\begin{math} d = 1 - x \end{math} and use instead
\begin{equation*}
  b_{0} = \frac{Q_{\mathrm{f}}}{U_{0} \mathopen{}\mathclose{ \left\lparen 1 - d \right\rparen } } \sim
    \frac{Q_{\mathrm{f}}}{d L_{d}},
  \qquad Q_{\mathrm{f}} = r_{0} U_{0} \mathopen{}\mathclose{ \left\lparen 1 - r_{0} \right\rparen }, \qquad
    r_{0} = r_{c}
  \mathopen{}\mathclose{ \left\lparen \tau_{0} \right\rparen }.
\end{equation*}
The last equation determines a unique small \begin{math}r_{0}\end{math} since
\begin{math} dU_{0} \mathopen{}\mathclose{ \left\lparen 1 - d \right\rparen } \end{math} is strictly
increasing there.
In particular
\begin{math} r_{0}^{2} L_{ r_{0} } \sim Q_{\mathrm{f}} \end{math},
\begin{math} L_{ r_{0} } \sim L_{h}^{ P_{0} } \end{math} and
\begin{math} r_{0} \leq C \sqrt{\varepsilon_{0}} \end{math}.
On this branch \begin{math} -
d\,\partial_{d} \log b_{0} = 1 + O \mathopen{}\mathclose{ \left\lparen 1/L_{d} \right\rparen } \end{math}. On
\begin{math} 2 < d/r_{0} < 4 \end{math} interpolate smoothly to the hyperbola
\begin{math} Y = r_{0}^{2}/d \end{math}.
The two heights divided by \begin{math}r_{0}\end{math}
differ by \begin{math} O \mathopen{}\mathclose{ \left\lparen 1/L_{ r_{0} } \right\rparen } \end{math} in scaled
\begin{math}C^{4}\end{math}, by \eqref{mat:fixed-speed-jets}.
Keep the hyperbola through the
diagonal and add the comparison abscissa relative to the contact with a smooth cutoff on
\begin{math} 2 < Y/r_{0} < 4 \end{math}.
The same scaled bound for this addition follows from
Lemma~\ref{spectral:contact} and the differentiated graph equation.
Above this shell the relative
width is \begin{math} \mathopen{}\mathclose{ \left\lparen r_{0}^{2}/Y \right\rparen } \chi_{0}
\mathopen{}\mathclose{ \left\lparen Y/s_{0}
\right\rparen } \end{math},
\begin{math} s_{0} = r_{0}^{ 2/3 } \end{math}, with \begin{math}\chi_{0}\end{math} equal to one
below one and zero above two.
Its derivative plus its quotient by \begin{math}Y\end{math} is
\begin{math} O \mathopen{}\mathclose{ \left\lparen r_{0}^{ 2/3 } \right\rparen } \end{math} on the cutoff shell.

The two moment corrections in Subsection~\ref{sec:parameter-choice}
are supported away from these charts.

With this initial preparation, the log-Lipschitz vertical velocity bound and
Lemma~\ref{lem:rearheight} keep the lower gap height below
\begin{math} h^{ N_{\mathrm{gap}} } \end{math} across the entire outer region.

\begin{lemma}\label{mat:roof}
For any fixed \begin{math}N_{\mathrm{gap}}\end{math}, if \begin{math}\tau_{0}\end{math} is
chosen sufficiently large, then the lower gap satisfies \begin{math} b \mathopen{}\mathclose{ \left\lparen
\tau, x \right\rparen } \leq
h \mathopen{}\mathclose{ \left\lparen \tau \right\rparen }^{ N_{\mathrm{gap}} } \end{math} throughout the
outer region near
\begin{math} Y = 0 \end{math}, including for characteristics that start in this region.
\end{lemma}
\begin{proof}
Localizing in \begin{math} \mathopen{}\mathclose{ \left\lparen x, Y \right\rparen } \end{math} near
\begin{math} Y = 0 \end{math},
Lemma~\ref{refpatch:kernel} splits the potential into \begin{math} \sqrt{\mu}\,G^{ \mathopen{}\mathclose{
\left\lparen x
\right\rparen } } \mathopen{}\mathclose{ \left\lbrack \mu^{ 3/2 } f \right\rbrack } \end{math} plus the
smoother remainder
\eqref{angular-kernel:derivatives}.
The half-plane log-Lipschitz estimate~\cite[(3.26)]{KRYZ} (see
also~\cite[Lemma~8.1]{MB}) together with the separated wake bounds \eqref{wake:returns} yields
\begin{math} \mathopen{}\mathclose{ \left\lvert v \mathopen{}\mathclose{ \left\lparen X, Y \right\rparen }
\right\rvert } \leq C_{\mathrm{mod}} Y \log
\mathopen{}\mathclose{ \left\lparen
e/Y \right\rparen } \end{math}, whence \begin{math} \log \mathopen{}\mathclose{ \left\lparen e/Y
\mathopen{}\mathclose{ \left\lparen \tau \right\rparen }
\right\rparen } \geq e^{
  - C_{\mathrm{mod}} \mathopen{}\mathclose{ \left\lparen \tau - s \right\rparen } } \log
    \mathopen{}\mathclose{ \left\lparen e/Y \mathopen{}\mathclose{ \left\lparen s
    \right\rparen } \right\rparen } \end{math}.
For a characteristic leaving the rear at time \begin{math}s\end{math} (or starting initially at
\begin{math} s = \tau_{0} \end{math}), combining \eqref{mat:rear-feed} with the transit bound
\begin{math} \tau - s \leq C_{\mathrm{tr}} \log L_{h} \end{math} gives
\begin{equation*}
  \log \frac{e}{Y \mathopen{}\mathclose{ \left\lparen \tau \right\rparen } } \geq cL_{h}
    \mathopen{}\mathclose{ \left\lparen \tau \right\rparen }^{ -
    C_{\mathrm{mod}} C_{\mathrm{tr}} }
  \mathopen{}\mathclose{ \left\lbrace L_{h} \mathopen{}\mathclose{ \left\lparen \tau_{0} \right\rparen }^{
    P_{0} } + \sigma \int_{ \tau_{0} }^{s} L_{h}
  \mathopen{}\mathclose{ \left\lparen \eta \right\rparen } \,d \eta \right\rbrace }.
\end{equation*}
This exceeds \begin{math} \mathopen{}\mathclose{ \left\lparen N_{\mathrm{gap}} + 1 \right\rparen } L_{h}
\mathopen{}\mathclose{ \left\lparen \tau
\right\rparen } \end{math}
both for \begin{math} \tau \leq 2 \tau_{0} \end{math} (by \eqref{mat:seed}) and for
\begin{math} \tau > 2 \tau_{0} \end{math} (where \begin{math} s \geq \tau/2 \end{math}).
Up to a
first exit from \begin{math} Y \leq h^{ N_{\mathrm{gap}} } \end{math}, the horizontal speed error
\begin{math} Ch^{ N_{\mathrm{gap}} } L_{h} \end{math} is negligible compared to the minimum outer
speed \begin{math} c \sqrt{hL_{h}} \end{math}, which improves the assumed height bound.
\end{proof}

\subsection{Transport coordinates on the lower passage}

Near a contact a small error in speed can cause a long delay.
We compare
travel times on a fixed interval.

Let \begin{math} X_{R} = A_{R} \end{math} and \begin{math}X_{F}\end{math} be the trajectories on
\begin{math} Y = 0 \end{math} of the actual wall velocity at the rear and front.
To keep both
endpoints fixed, take a smooth partition \begin{math} \chi_{R} + \chi_{F} = 1 \end{math} on
\begin{math} \mathopen{}\mathclose{ \left\lbrack - 1, 1 \right\rbrack } \end{math}, with \begin{math}
\chi_{R} = 1 \end{math} near
\begin{math} - 1 \end{math} and \begin{math} \chi_{F} = 1 \end{math} near
\begin{math}1\end{math}, and put
\begin{equation*}
  X = \Theta \mathopen{}\mathclose{ \left\lparen \tau, x \right\rparen } = x + \chi_{R}
    \mathopen{}\mathclose{ \left\lparen x \right\rparen }
    \mathopen{}\mathclose{ \left\lparen X_{R} \mathopen{}\mathclose{ \left\lparen \tau \right\rparen }
  + 1 \right\rparen }
  + \chi_{F} \mathopen{}\mathclose{ \left\lparen x \right\rparen } \mathopen{}\mathclose{ \left\lparen X_{F}
    \mathopen{}\mathclose{ \left\lparen \tau \right\rparen } - 1
    \right\rparen }, \qquad Y = y/\Theta_{x}
  \mathopen{}\mathclose{ \left\lparen \tau, x \right\rparen }.
\end{equation*}
The map preserves area and is a translation near either endpoint. Equation
\eqref{mat:rear-inverse} and the scalar component \begin{math}a_{\phi}\end{math} of
\eqref{front:primitive} give \begin{math} \mathopen{}\mathclose{ \left\lvert X_{R} + 1 \right\rvert } +
\mathopen{}\mathclose{ \left\lvert
X_{F} - 1 \right\rvert } = O \mathopen{}\mathclose{ \left\lparen \rho \right\rparen } \end{math}. Thus
\begin{math} \Theta_{x} = 1 + O \mathopen{}\mathclose{ \left\lparen \rho \right\rparen } \end{math} where the
cutoffs vary. The
horizontal component in the new coordinates is
\begin{equation*}
  U = \frac{V_{f}^{X} \mathopen{}\mathclose{ \left\lparen \Theta, y/\Theta_{x} \right\rparen } -
    \Theta_{\tau}}{\Theta_{x}},
\end{equation*}
and the transformed field still has divergence \begin{math}\beta\end{math}. Write
\begin{math}b\end{math} for the height in these coordinates.
We follow it between
\begin{math} x + 1 = ar_{J} \end{math} and \begin{math} 1 - x = \rho \end{math} using the fixed
planar travel time
\begin{equation}
  \label{mat:fixed-speed}
  U_{0} \mathopen{}\mathclose{ \left\lparen x \right\rparen } = \partial_{Y} \psi
    \mathopen{}\mathclose{ \left\lparen x, 0 \right\rparen }, \qquad
  \sigma \mathopen{}\mathclose{ \left\lparen x \right\rparen } = \int_{0}^{x} \frac{d \widetilde{x}}{U_{0}
  \mathopen{}\mathclose{ \left\lparen \widetilde{x} \right\rparen } }, \qquad
  d \mathopen{}\mathclose{ \left\lparen x \right\rparen } = \min \mathopen{}\mathclose{ \left\lparen x + 1, 1
    - x \right\rparen }, \qquad L_{d} = \log
    \mathopen{}\mathclose{ \left\lparen e/d \right\rparen }.
\end{equation}
Here \begin{math} \psi = G_{0} \mathbf{1}_{D} - c_{*} Y \end{math}.
The Hopf lemma produces
\begin{math} U_{0} > 0 \end{math} on \begin{math} \mathopen{}\mathclose{ \left\lparen - 1, 1 \right\rparen }
\end{math}.
The annular
expansion of Lemma~\ref{spectral:contact}, evaluated on the axis, leads to
\begin{equation}
  \label{mat:fixed-speed-jets}
  U_{0} = d \mathopen{}\mathclose{ \left\lparen \pi^{-1} L_{d} + O \mathopen{}\mathclose{ \left\lparen 1
    \right\rparen } \right\rparen }, \qquad
  \mathopen{}\mathclose{ \left\lvert U_{0}^{\prime} \right\rvert } \leq CL_{d},
  \qquad \mathopen{}\mathclose{ \left\lvert U_{0}^{ \mathopen{}\mathclose{ \left\lparen j \right\rparen } }
    \right\rvert } \leq C_{j} d^{ 1 - j } \quad
    \mathopen{}\mathclose{ \left\lparen j
  \geq 2 \right\rparen }
\end{equation}
near either end.
For the last estimate, subtract the particular solution with constant source in a
half-disk of radius comparable to \begin{math}d\end{math} above the point on
\begin{math} Y = 0 \end{math}.
It depends only on height.
Differentiating the remaining integral
on shells of radii \begin{math} R \gtrsim d \end{math} gives the bound
\begin{math} C_{j} \int_{d}^{1} R^{ - j }\,dR \end{math}.
In these coordinates the travel time
\begin{math} \sigma \mathopen{}\mathclose{ \left\lparen x \right\rparen } \end{math} is independent of
\begin{math}\tau\end{math}.

The velocity error comes from the upper arc and the thin strip next to
the symmetry line.
We estimate derivatives on the strip in units of its height.

\begin{lemma}\label{mat:fixed-clock-error}
Write the column speed \begin{math} \bar{u} = b^{-1} \int_{0}^{b} U\,dy \end{math} as
\begin{math} U_{0} + e + e_{\mathrm{g}} \end{math}.
The term
\begin{math}e_{\mathrm{g}}\end{math} is the velocity of the microscopic lower gap and the error
of averaging the smooth comparison velocity from the wall to the lower graph.
There is
\begin{math}\delta_{L}\end{math} with
\begin{math} \delta_{L} \log L_{h} = o \mathopen{}\mathclose{ \left\lparen 1 \right\rparen } \end{math} such that, for
\begin{math} 2 \leq j \leq 5 \end{math},
\begin{equation}
  \label{mat:clock-space-error}
  \mathopen{}\mathclose{ \left\lvert e \right\rvert } + d \mathopen{}\mathclose{ \left\lvert \partial_{x} e
    \right\rvert } + d^{j}
    \mathopen{}\mathclose{ \left\lvert \partial_{x}^{j} e
    \right\rvert }
  \leq C\begin{cases}
  r_{J} \mathopen{}\mathclose{ \left\lparen 1 + \log^{+} \mathopen{}\mathclose{ \left\lparen d/r_{J}
    \right\rparen } \right\rparen } + h/ \mathopen{}\mathclose{ \left\lparen
    dL_{d} \right\rparen } + d
    \delta_{L}, &x\text{ near the rear}, \\
  \rho \delta_{L} + d \delta_{L}, &x\text{ near the front}.
\end{cases}
\end{equation}
On the fixed middle chart \begin{math}e\end{math} is \begin{math} o \mathopen{}\mathclose{ \left\lparen 1
\right\rparen } \end{math}
in supremum norm and has bounded derivatives through order five.
The term
\begin{math}e_{\mathrm{g}}/U_{0}\end{math} has first two \begin{math}\sigma\end{math}
derivatives \begin{math} o \mathopen{}\mathclose{ \left\lparen L_{h}^{-2} \right\rparen } \end{math} under
the provisional lower-gap
bounds.
In the higher commuted equations we use the strip traces of Lemma~\ref{lem:strip-traces}.
\end{lemma}
\begin{proof}
Near a contact \begin{math} \Theta_{x} = 1 \end{math} and the change of coordinates subtracts the
actual velocity at that contact, so we compare increments.
All terms are wall-kernel estimates of
the kind in the proof of Lemma~\ref{lem:rearfield}, and we list only the inputs.
At the rear the
reference displacement on a shell of radius \begin{math} R \geq r_{J} \end{math} has swept area at
most \begin{math}Ch/L_{R}\end{math} by Lemma~\ref{lem:stationary}, and the continuous
perturbation is smaller by \eqref{mat:rear-arc-bound}; the wall kernel differentiated
\begin{math}j\end{math} times is bounded on these sources by
\begin{math} C_{j} R/ \mathopen{}\mathclose{ \left\lparen d + R \right\rparen }^{ 2 + j } \end{math}, so summation over
\begin{math} R \leq d \end{math} and \begin{math} R > d \end{math} gives
\begin{math} C_{j} h/\mathopen{}\mathclose{ \left\lparen d^{ 1 + j } L_{d} \right\rparen } \end{math}. The
opening on scale
\begin{math}r_{J}\end{math} has area \begin{math} O \mathopen{}\mathclose{ \left\lparen r_{J}^{2}
\right\rparen } \end{math} at
distance comparable to \begin{math}r_{J}\end{math}, the value at the rear center is
\begin{math} O \mathopen{}\mathclose{ \left\lparen r_{J} \right\rparen } \end{math}, and the shift from
\begin{math} X = - 1 \end{math} to
\begin{math}A_{R}\end{math}, of size \begin{math} O \mathopen{}\mathclose{ \left\lparen r_{J}/L_{h}
\right\rparen } \end{math}, costs
\begin{math} C \mathopen{}\mathclose{ \left\lvert s \right\rvert } \mathopen{}\mathclose{ \left\lparen 1 +
\mathopen{}\mathclose{ \left\lvert \log \mathopen{}\mathclose{ \left\lparen d/
\mathopen{}\mathclose{ \left\lvert s
\right\rvert } \right\rparen } \right\rvert } \right\rparen } \end{math} in value and
\begin{math} C_{j} \mathopen{}\mathclose{ \left\lvert s \right\rvert } d^{ - j } \end{math} in derivatives by
\eqref{mat:fixed-speed-jets}.
This gives the first line of \eqref{mat:clock-space-error}.
At the
front the reference displacement has thickness \begin{math} O \mathopen{}\mathclose{ \left\lparen hL_{R}
\right\rparen } \end{math} on
an upper shell \begin{math} Y^{\prime} \sim R \geq \rho \end{math} by \eqref{refpatch:frontgain},
giving \begin{math} C_{j} hP \mathopen{}\mathclose{ \left\lparen L_{h} \right\rparen } d^{ - j } \end{math},
and with \begin{math} P_{F}
  = \mathopen{}\mathclose{ \left\lVert p_{\phi} \right\rVert }_{\mathcal{P}} + \sqrt{L_{h}}
    \mathopen{}\mathclose{ \left\lvert a_{\phi} \right\rvert }
  + T_{\phi} \end{math} the active displacement has centered first height moment
\begin{math} C \rho^{2} P_{F}/\sqrt{L_{h}} \end{math} by Lemma~\ref{front:wall} and
\eqref{front:primitive}, giving \begin{math} C_{j} \rho^{2} P_{F}/\mathopen{}\mathclose{ \left\lparen d^{ 2
+ j } \sqrt{L_{h}}
\right\rparen } \end{math}; the shift to the moving front point costs
\begin{math} CL_{h} \mathopen{}\mathclose{ \left\lvert a_{\phi} \right\rvert } \end{math}.
By the fine front bootstrap
these are \begin{math} O \mathopen{}\mathclose{ \left\lparen \rho \delta_{L} \right\rparen } \end{math}.

The ring correction to the planar velocity gives
\begin{math} hP \mathopen{}\mathclose{ \left\lparen L_{h} \right\rparen } \end{math} by
Lemma~\ref{refpatch:kernel}, the wake
\begin{math} hP \mathopen{}\mathclose{ \left\lparen L_{h} \right\rparen } \end{math} by \eqref{wake:returns},
and the constant frame
velocity cancels in increments.
The parameter choices make these terms smaller than
\begin{math} d \delta_{L} \end{math}.
On the middle chart the two wall velocities have the same
constant part \begin{math} c_{*} - v + o \mathopen{}\mathclose{ \left\lparen 1 \right\rparen } \end{math} at
their endpoints, and its
interpolant is removed by \begin{math}\Theta_{\tau}\end{math}.

For the microscopic term we keep the collars down to \begin{math} x + 1 = ar_{J}/2 \end{math}
and \begin{math} 1 - x = \rho/2 \end{math}, where the same wall estimates hold.
We cut off
the lower strip so that the cutoff vanishes by \begin{math} x + 1 = ar_{J}/3 \end{math}
and \begin{math} 1 - x = \rho/3 \end{math}.
The omitted part near the front is separated.
By reflection, \begin{math} b \lesssim r_{c} \end{math} and \eqref{angular:clock}, its contribution
to the value and the scaled derivatives is \begin{math} O \mathopen{}\mathclose{ \left\lparen r_{c}
\right\rparen } \end{math}. We
include it in
\begin{math}e\end{math}.
At the rear we argue in the same way using Lemma~\ref{lem:rearheight}.

Consider a cell of length \begin{math} l = h^{m_{*}} \end{math}.
The height ratio is at most
\begin{math}Ch^{N_{\mathrm{gap}}}/l\end{math}.
For \begin{math} 0 \leq j \leq 2 \end{math}
Lemma~\ref{lem:strip-traces}
bounds the \begin{math}j\end{math}th derivative of the local contribution
\begin{math} \Phi_{\mathrm{strip}} \mathopen{}\mathclose{ \left\lparen x, b \right\rparen } /b \end{math} to
the average by
\begin{equation*}
  Cl^{ 1 - j } \theta^{ 1/4 }
  \leq Cl^{ 3/4 - j }h^{N_{\mathrm{gap}}/4}
  = Ch^{N_{\mathrm{gap}}/4 + \mathopen{}\mathclose{ \left\lparen 3/4 - j \right\rparen } m_{*}}.
\end{equation*}
The rest of the strip contributes \begin{math} O \mathopen{}\mathclose{ \left\lparen h^{2N_{\mathrm{gap}} -
C \mathopen{}\mathclose{ \left\lparen
m_{*}, P_{*} \right\rparen } } \right\rparen } \end{math}.
By Taylor's formula replacing the smooth average by the wall value costs
\begin{math} O \mathopen{}\mathclose{ \left\lparen h^{N_{\mathrm{gap}} - C
\mathopen{}\mathclose{ \left\lparen P_{*} \right\rparen } } \right\rparen } \end{math}.
Dividing by \begin{math}U_{0}\end{math} and applying \begin{math}\partial_{\sigma}\end{math} lose only fixed
powers of \begin{math}h\end{math}.
This proves the claimed smallness.
\end{proof}

\subsection{Four normalized derivatives along the symmetry line}

To control the slope of a very thin gap we divide the differentiated equations by its height. The
factors \begin{math}\ell^{j}\end{math} account for the changing horizontal scale.
We work across
\begin{math} 1 - x = \rho \end{math} so that the singular integral includes both sides of the
section.

On \begin{math} x + 1 \geq ar_{J}/3 \end{math}, \begin{math} 1 - x \geq \rho/3 \end{math}, assume
provisionally
\begin{equation*}
  \sum_{ j = 1 }^{3} \mathopen{}\mathclose{ \left\lVert b^{ \mathopen{}\mathclose{ \left\lparen j
    \right\rparen } }/b \right\rVert }_{\infty} +
  \mathopen{}\mathclose{ \left\lVert b^{ \mathopen{}\mathclose{ \left\lparen 4 \right\rparen } }/b
    \right\rVert }_{ L^{2} \mathopen{}\mathclose{ \left\lparen dx
    \right\rparen } } \leq h^{ - P_{*} }.
\end{equation*}
Only a fixed power is needed.
In the rear collar this follows from \eqref{rearwh:trial} on
interior cells.
In the front collar write \begin{math} s = 1 - x \end{math},
\begin{math} k = - s \partial_{s} b/b \end{math}.
We take simultaneously
\begin{math} c_{0} \leq k \leq k_{\max} \end{math},
\begin{math} L_{c} = \log \mathopen{}\mathclose{ \left\lparen e/r_{c} \right\rparen } \leq h^{-2} \end{math}
and the provisional bound
\begin{math}L_{c}^{K}\end{math} for the first three logarithmic derivatives of
\begin{math}k\end{math} in \begin{math} L^{2} \mathopen{}\mathclose{ \left\lparen ds/s \right\rparen }
\end{math} on the lower
branch.
The identities obtained by differentiating \begin{math} s b_{s} = - kb \end{math} and
Sobolev embedding on the divided collar give the displayed bound for \begin{math}P_{*}\end{math}
large in terms of \begin{math}K\end{math}.
Also \begin{math} b \mathopen{}\mathclose{ \left\lparen s
\right\rparen } \leq b \mathopen{}\mathclose{ \left\lparen
\rho \right\rparen } \mathopen{}\mathclose{ \left\lparen \rho/s \right\rparen }^{ k_{\max} } \end{math} for
\begin{math} \rho/3 \leq s \leq \rho \end{math}, so Lemma~\ref{mat:roof} gives
\begin{math} b \leq Ch^{ N_{\mathrm{gap}} } \end{math} on the whole enlargement.
Here and below
the estimates in the two collars are made on the same provisional time interval.
The improvements
of these bounds are given below.

\begin{lemma}\label{lem:gapenergy}
Use \begin{math} U_{0}, \sigma \end{math} from \eqref{mat:fixed-speed},
\begin{math} \ell = U_{0}/L_{h} \end{math},
\begin{math} \theta_{j} = \ell^{j} b^{ \mathopen{}\mathclose{ \left\lparen j \right\rparen } }/b \end{math}
\begin{math} \mathopen{}\mathclose{ \left\lparen 1 \leq j \leq 4 \right\rparen } \end{math} and \begin{math}
dm = dx/U_{0} \end{math}.
Under the preceding bounds, \eqref{mat:rear-field} and the interior estimate
\eqref{rear:remainder}, there is a cutoff \begin{math}\chi\end{math} equal to one for
\begin{math} x + 1 \geq 3ar_{J}/4 \end{math}, \begin{math} 1 - x \geq 3 \rho/4 \end{math}, such
that for fixed \begin{math}\gamma_{\mathrm{o}}\end{math} sufficiently large
\begin{equation*}
  E = \sum_{ j = 1 }^{4} \mathopen{}\mathclose{ \left\lVert \chi e^{ - \gamma_{\mathrm{o}} \sigma } \theta_{j}
  \right\rVert }_{ L^{2} \mathopen{}\mathclose{ \left\lparen dm \right\rparen } }^{2},
  \qquad E^{\prime} + cE \leq C L_{h}^{ D_{\mathrm{gap}} }.
\end{equation*}
For the prepared data the unweighted norms on this smaller interval and the unit-time integrals of
\begin{math} \sum_{j} \mathopen{}\mathclose{ \left\lvert \theta_{j} \right\rvert }^{2} \end{math} at
\begin{math} 1 - x = \rho \end{math} are bounded by fixed powers of \begin{math}L_{h}\end{math}.
The degrees are independent of \begin{math}P_{*}\end{math} and \begin{math}K\end{math}.
\end{lemma}
\begin{proof}
Let \begin{math}\chi\end{math} be the product of smooth nondecreasing cutoffs in
\begin{math} \mathopen{}\mathclose{ \left\lparen x + 1 \right\rparen } / \mathopen{}\mathclose{ \left\lparen
ar_{J} \right\rparen } \end{math} and
\begin{math} \mathopen{}\mathclose{ \left\lparen 1 - x \right\rparen } /\rho \end{math}, zero through
\begin{math}5/8\end{math} and
one from \begin{math}3/4\end{math} onwards. Write
\begin{math} \mathopen{}\mathclose{ \left\lparen u_{g}, v_{g} \right\rparen } \end{math} for the velocity
evaluated on the graph,
\begin{math} \mathcal{D} = \partial_{\tau} + u_{g} \partial_{x} \end{math}, and
\begin{math} b_{j} = \partial_{x}^{j} b \end{math}. Since
\begin{math} \mathcal{D} b = v_{g} \end{math}, total spatial derivatives satisfy
\begin{equation*}
  \mathcal{D} b_{j} = \partial_{x}^{j} v_{g} -
  \sum_{ i = 1 }^{j} \binom ji \mathopen{}\mathclose{ \left\lparen \partial_{x}^{i} u_{g} \right\rparen } b_{
    j + 1 - i }.
\end{equation*}
The two identities used for the energy are
\begin{align}
  \mathcal{D} \theta_{j} & = \ell^{j} \mathcal{D} b_{j}/b +
  \mathopen{}\mathclose{ \left\lparen j \mathcal{D} \log \ell - v_{g}/b \right\rparen } \theta_{j},
  \label{mat:theta}\\
  \frac{d}{d \tau} \int q^{2}\,dm
  & = 2 \int q \mathcal{D} q\,dm +
  \int \mathopen{}\mathclose{ \left\lparen u_{g}^{\prime} - u_{g} U_{0}^{\prime}/U_{0} \right\rparen }
    q^{2}\,dm, \label{mat:measure}
\end{align}
with the additional flux \begin{math} \mathopen{}\mathclose{ \left\lbrack \mathopen{}\mathclose{ \left\lparen
x_{i}^{\prime} - u_{g} \right\rparen } q^{2}/U_{0}
\right\rbrack }_{\mathrm{left}}^{\mathrm{right}} \end{math} on a moving interval.
Here \begin{math} \mathcal{D}
\log \ell = u_{g} U_{0}^{\prime}/U_{0} - L_{h}^{\prime}/L_{h} \end{math} and
\begin{math} L_{h}^{\prime}/L_{h} = O \mathopen{}\mathclose{ \left\lparen h \right\rparen } \end{math}.

Once we fill the localized strip as above, the velocity is smooth up to the wall on the observation
intervals.
Its horizontal value there is \begin{math} A = U_{0} + e \end{math} and the linear part of its
vertical component is \begin{math} \mathopen{}\mathclose{ \left\lparen \beta - A^{\prime} \right\rparen } y
\end{math}.
On the
graph the respective Taylor remainders are of orders \begin{math}b\end{math} and
\begin{math}b^{2}\end{math}, with coefficients bounded by fixed powers of \begin{math}h^{-1}\end{math}.
Their
contribution to \eqref{mat:theta} and \eqref{mat:measure} is therefore \begin{math} O
\mathopen{}\mathclose{ \left\lparen h^{
N_{\mathrm{gap}} - C \mathopen{}\mathclose{ \left\lparen P_{*} \right\rparen } } \right\rparen } \end{math}.
In the leading terms
the undifferentiated vertical multiplier cancels.
Horizontal transport leaves \begin{math} j
\mathopen{}\mathclose{ \left\lparen
AU_{0}^{\prime}/U_{0} - A^{\prime} - L_{h}^{\prime}/L_{h} \right\rparen } \end{math} as the coefficient of
\begin{math}\theta_{j}\end{math}.
By \eqref{mat:fixed-speed-jets} and \eqref{mat:clock-space-error},
\begin{equation*}
  \mathopen{}\mathclose{ \left\lvert A^{\prime} - AU_{0}^{\prime}/U_{0} \right\rvert } + \sum_{ i = 2 }^{5}
    \ell^{ i - 1 }
  \mathopen{}\mathclose{ \left\lvert A^{ \mathopen{}\mathclose{ \left\lparen i \right\rparen } }
  \right\rvert } \leq C, \qquad
  A/U_{0} = 1 + o \mathopen{}\mathclose{ \left\lparen 1 \right\rparen },
\end{equation*}
so the remaining smooth products are bounded by \begin{math} C \mathopen{}\mathclose{ \left\lparen 1 +
\sum_{ i \leq j } \mathopen{}\mathclose{ \left\lvert
\theta_{i} \right\rvert } \right\rparen } \end{math}.

For the velocity \begin{math} \mathopen{}\mathclose{ \left\lparen u_{b}, v_{b} \right\rparen } \end{math} of
the removed strip we cover
the support of \begin{math}\chi\end{math} by cells \begin{math}I\end{math} of length
\begin{math} l = h^{ m_{*} } \end{math}, \begin{math} m_{*} > P_{*} + 2 \end{math}, with
enlargements \begin{math}I^{*}\end{math} of bounded overlap.
At a center
\begin{math}x_{*}\end{math} put \begin{math} b_{*} = b \mathopen{}\mathclose{ \left\lparen x_{*}
\right\rparen } \end{math},
\begin{math} \theta = b_{*}/l \end{math} and \begin{math} B \mathopen{}\mathclose{ \left\lparen y
\right\rparen } = b \mathopen{}\mathclose{ \left\lparen x_{*} + ly
\right\rparen } /b_{*} \end{math}; then \begin{math} B
  \sim 1 \end{math}, the first
three divided derivatives are bounded and \begin{math} \mathopen{}\mathclose{ \left\lVert B^{
\mathopen{}\mathclose{ \left\lparen 4 \right\rparen } }
\right\rVert }_{2}
  \leq Cl^{ 7/2 } h^{ - P_{*} } \end{math}, so Lemma~\ref{lem:strip-traces} applies, while the rest
of the strip contributes \begin{math} O \mathopen{}\mathclose{ \left\lparen h^{ 2N_{\mathrm{gap}} } l^{ - C
} \right\rparen } \end{math}
by reflection.
Hence the horizontal strip products and
\begin{math} \mathopen{}\mathclose{ \left\lparen v_{b}/b \right\rparen } \theta_{j} \end{math} are
\begin{math} O \mathopen{}\mathclose{ \left\lparen h^{
N_{\mathrm{gap}}/4 - C \mathopen{}\mathclose{ \left\lparen m_{*}, P_{*} \right\rparen } } \right\rparen } \end{math} in
\begin{math} L^{2} \mathopen{}\mathclose{ \left\lparen dm \right\rparen } \end{math}, and the same factor
\begin{math} \mathopen{}\mathclose{ \left\lparen \ell/l \right\rparen }^{j} \end{math} occurs in front of
\begin{math} V^{ \mathopen{}\mathclose{ \left\lparen j \right\rparen } } \end{math} and in \begin{math}
\theta_{j} = \mathopen{}\mathclose{ \left\lparen \ell/l
\right\rparen }^{j} B^{ \mathopen{}\mathclose{ \left\lparen j \right\rparen } }/B \end{math}. Thus
\begin{equation*}
  \mathopen{}\mathclose{ \left\lVert \frac{\ell^{j}}{b} \partial_{x}^{j} v_{b} \right\rVert }_{ L^{2}
    \mathopen{}\mathclose{ \left\lparen I, dm \right\rparen } }
  \leq C \mathopen{}\mathclose{ \left\lVert \theta_{j} \right\rVert }_{ L^{2}
    \mathopen{}\mathclose{ \left\lparen I^{*}, dm \right\rparen } }
  + C h^{ N_{\mathrm{gap}}/4 - C \mathopen{}\mathclose{ \left\lparen m_{*}, P_{*} \right\rparen } }
\end{equation*}
with \begin{math}C\end{math} independent of \begin{math} m_{*}, P_{*} \end{math}. Since
\begin{math} \mathopen{}\mathclose{ \left\lvert \sigma \right\rvert } \leq C \log L_{h} \end{math},
\begin{math} w = \chi e^{ - \gamma_{\mathrm{o}} \sigma } \end{math} satisfies \begin{math}
\mathopen{}\mathclose{ \left\lVert
w \right\rVert }_{ C^{1} } \leq h^{ - C_{\mathrm{o}} } \end{math}.
Summing over cells gives
\begin{equation*}
  \mathopen{}\mathclose{ \left\lVert w\,\frac{\ell^{j}}{b} \partial_{x}^{j} v_{b} \right\rVert }_{2}
  \leq C \mathopen{}\mathclose{ \left\lVert w \theta_{j} \right\rVert }_{2} +
  C_{\mathrm{o}} h^{ m_{*} - P_{*} - C_{\mathrm{o}} }
  + C_{\mathrm{o}} h^{ N_{\mathrm{gap}}/4 - C \mathopen{}\mathclose{ \left\lparen m_{*}, P_{*},
    \gamma_{\mathrm{o}} \right\rparen } }.
\end{equation*}
We fix \begin{math}\gamma_{\mathrm{o}}\end{math} above the smooth and strip constants, then
\begin{math} m_{*} > P_{*} + C_{\mathrm{o}} + 2 \end{math}, then
\begin{math}N_{\mathrm{gap}}\end{math} large.

Now \begin{math} \mathcal{D} \sigma = u_{g}/U_{0} \geq 1/2 \end{math} and
\begin{math} \mathcal{D} \chi \leq 0 \end{math} at the front.
At the rear \eqref{rear:remainder}
bounds the cutoff term by a polynomial in \begin{math}L_{h}\end{math}.
Apply \eqref{mat:measure}
to \begin{math} w \theta_{j} \end{math} to get the energy inequality.
The initial energy is
polynomial by the construction after \eqref{mat:seed}, and \begin{math} e^{ \pm
\gamma_{\mathrm{o}} \sigma } \leq L_{h}^{ C_{\mathrm{o}} } \end{math} gives the interior bounds.

For the trace integrate \eqref{mat:measure} up to \begin{math} x = 1 - \rho \end{math} over a unit
time interval. A cutoff rising on \begin{math} 5 \rho/4 \leq 1 - x \leq 3 \rho/2 \end{math} costs
\begin{math} O \mathopen{}\mathclose{ \left\lparen L_{h} \right\rparen } \end{math} within the region already
estimated.
The outgoing
speed relative to the section, divided by \begin{math}U_{0}\end{math}, is bounded below by a
positive constant.
\end{proof}

We need the incoming data at both rear exits.
The same local argument gives
the two traces, as we show in Appendix~\ref{rev:rear}.

\begin{lemma}\label{rear:trace}
In the rear region set \begin{math} y = \mathopen{}\mathclose{ \left\lparen x - A_{R} \right\rparen }
/r_{J} \end{math},
\begin{math} g \mathopen{}\mathclose{ \left\lparen y \right\rparen } = b \mathopen{}\mathclose{ \left\lparen x
\right\rparen } /r_{J} \end{math}, and
\begin{math} p_{j} = g^{ \mathopen{}\mathclose{ \left\lparen j \right\rparen } }/g \end{math} (\begin{math} 1
\leq j \leq 4 \end{math})
at each time, and write \begin{math} L = L_{h} \end{math}.
The exits may be placed at
\begin{math} y = \pm a \end{math} for a fixed \begin{math} a > 0 \end{math}. Then
\begin{equation}
  \label{rear:remainder}
  \sum_{ j = 1 }^{4} \int_{ - a }^{a} \mathopen{}\mathclose{ \left\lvert p_{j}
    \mathopen{}\mathclose{ \left\lparen \tau, y \right\rparen } \right\rvert }^{2}\,dy
  \leq C L \mathopen{}\mathclose{ \left\lparen \tau \right\rparen }^{-2},
  \qquad \sup_{ \mathopen{}\mathclose{ \left\lvert y \right\rvert } \leq a } \mathopen{}\mathclose{ \left\lvert p_{1}
  \mathopen{}\mathclose{ \left\lparen \tau, y \right\rparen } \right\rvert } \leq C/L
    \mathopen{}\mathclose{ \left\lparen \tau \right\rparen },
\end{equation}
and on each unit time interval in the evolution,
\begin{equation}
  \label{rear:outtraces}
  \int_{\tau}^{ \tau + 1 } \sum_{ j = 1 }^{4}
  \mathopen{}\mathclose{ \left\lparen \mathopen{}\mathclose{ \left\lvert p_{j}
    \mathopen{}\mathclose{ \left\lparen s, - a \right\rparen } \right\rvert }^{2} +
    \mathopen{}\mathclose{ \left\lvert p_{j}
  \mathopen{}\mathclose{ \left\lparen s, a \right\rparen } \right\rvert }^{2}
  \right\rparen } \,ds \leq C/L \mathopen{}\mathclose{ \left\lparen \tau \right\rparen }^{2},
\end{equation}
with constants independent of the initial gap.
\end{lemma}

Let \begin{math}U\end{math} be the relative horizontal velocity in \begin{math}y\end{math} and
\begin{math}U_{R}\end{math} the comparison velocity on the wall, measured from its value at
\begin{math}A_{R}\end{math} and divided by \begin{math}r_{J}\end{math}. Then
\begin{equation}
  \label{rear:damping}
  \mathopen{}\mathclose{ \left\lparen \partial_{\tau} + U \partial_{y} \right\rparen } p_{j} + j
    \mathopen{}\mathclose{ \left\lparen U_{R} \right\rparen }_{y} p_{j} =
  F_{j}, \qquad \mathopen{}\mathclose{ \left\lparen U_{R} \right\rparen }_{y}
  \geq cL.
\end{equation}
For a cutoff \begin{math} \chi = 1 \end{math} near \begin{math} \pm a \end{math},
Appendix~\ref{rev:rear} gives
\begin{equation}
  \label{rear:energy}
  E^{\prime} + cLE \leq C/L, \qquad E = \sum_{ j = 1 }^{4} \mathopen{}\mathclose{ \left\lVert \chi p_{j}
    \right\rVert }_{2}^{2}.
\end{equation}
For the flat initial segment \begin{math} E \mathopen{}\mathclose{ \left\lparen \tau_{0} \right\rparen } = 0
\end{math}.
This gives
\eqref{rear:remainder}.
To get \eqref{rear:outtraces} we integrate \eqref{rear:damping} against
\begin{math}p_{j}\end{math} on \begin{math} \mathopen{}\mathclose{ \left\lparen - a, a \right\rparen }
\end{math}, keeping the
boundary terms as in Lemma~\ref{lem:rearenergy}.
Since \begin{math} \ell \sim r_{J} \end{math} at
these sections, this proves the interior estimate of Lemma~\ref{lem:gapenergy} independently of
the front.

To obtain pointwise bounds, use \begin{math} \ell \partial_{x} \theta_{j} = \theta_{ j + 1 } +
\mathopen{}\mathclose{ \left\lparen j \ell_{x} - \theta_{1} \right\rparen } \theta_{j} \end{math}.
On each
interval of length
\begin{math}\ell\end{math} the rescaled \begin{math}L^{2}\end{math} norms are polynomially
bounded since \begin{math} dx/\ell = L_{h}\,dm \end{math}.
For \begin{math} j = 1 \end{math} the
right hand side belongs to \begin{math}L^{1}\end{math}, giving a supremum bound on
\begin{math}\theta_{1}\end{math}.
Using the identity in \begin{math}L^{2}\end{math} for
\begin{math} j = 1, 2, 3 \end{math} gives the normalized \begin{math} C^{ 3, 1/2 } \end{math}
bound up to the front, including the overlap.

\emph{The lower edge from the left exit to outflow.} Here only the slope has to be small. With
\begin{math} x = - 1 - X \end{math} increasing downstream, write
\begin{equation*}
  l \mathopen{}\mathclose{ \left\lparen \tau \right\rparen } = - 1 - A_{R} \mathopen{}\mathclose{ \left\lparen
    \tau \right\rparen } + ar_{J}
    \mathopen{}\mathclose{ \left\lparen \tau \right\rparen }, \qquad x_{b}
  = d_{*} - 1, \qquad
  Y = g \mathopen{}\mathclose{ \left\lparen \tau, x \right\rparen }, \quad l
    \mathopen{}\mathclose{ \left\lparen \tau \right\rparen } \leq x \leq x_{b}.
\end{equation*}
Here \begin{math}a\end{math} is the fixed exit coordinate of Lemma~\ref{rear:trace}.
Put \begin{math} B = U \mathopen{}\mathclose{ \left\lparen x, g \right\rparen } \end{math} for the velocity
\begin{math} \mathopen{}\mathclose{ \left\lparen U, V \right\rparen } \end{math} in \begin{math}
\mathopen{}\mathclose{ \left\lparen x, Y \right\rparen }
\end{math}. We
argue as long as the edge is a graph with \begin{math} \mathopen{}\mathclose{ \left\lvert p \right\rvert } =
\mathopen{}\mathclose{ \left\lvert
g_{x} \right\rvert } \leq 1/2 \end{math}. Extend
\begin{math} q \mathopen{}\mathclose{ \left\lparen x \right\rparen } = x \log
\mathopen{}\mathclose{ \left\lparen e/x \right\rparen } \end{math} near
zero to a smooth
positive function on the remaining fixed interval, bounded above and below.
Then for some
\begin{math} c_{1}, C_{1} > 0 \end{math},
\begin{equation}
  \label{mat:left-speed}
  c_{1} q \mathopen{}\mathclose{ \left\lparen x \right\rparen } \leq B \leq C_{1} q
    \mathopen{}\mathclose{ \left\lparen x \right\rparen }, \qquad
  \mathopen{}\mathclose{ \left\lvert l^{\prime} \right\rvert } = o \mathopen{}\mathclose{ \left\lparen q
    \mathopen{}\mathclose{ \left\lparen l \right\rparen } \right\rparen }.
\end{equation}
For the exterior planar velocity on the wall, use the contact expansion and the monotonicity
following \eqref{refpatch:rearlevel}.
Its minimum is comparable to
\begin{math} r_{J} L_{h} \end{math}.
We check that the errors are
\begin{math} o \mathopen{}\mathclose{ \left\lparen r_{J} L_{h} \right\rparen } \end{math}.

The rear opening and stationary correction change the area by
\begin{math} O \mathopen{}\mathclose{ \left\lparen h \log L_{h} \right\rparen } \end{math} and the velocity by
\begin{math} O \mathopen{}\mathclose{ \left\lparen \sqrt{h \log L_{h}} \right\rparen } \end{math}
(Lemma~\ref{lem:stationary}).
For the
regular arc and the front, a displacement of size \begin{math}s\end{math} costs
\begin{math} O \mathopen{}\mathclose{ \left\lparen s \log \mathopen{}\mathclose{ \left\lparen e/s
\right\rparen } \right\rparen } \end{math}, as does
moving the observation
point by \begin{math}s\end{math}.
In particular the passage from wall to graph costs
\begin{math} O \mathopen{}\mathclose{ \left\lparen g \log \mathopen{}\mathclose{ \left\lparen e/g
\right\rparen } \right\rparen } \end{math}.
The frame
rates change by
\begin{math} O \mathopen{}\mathclose{ \left\lparen hP \mathopen{}\mathclose{ \left\lparen L_{h}
\right\rparen } \right\rparen } \end{math} by the two
moment equations
(Lemma~\ref{lem:rates}).
The adjoining wake contributes
\begin{math} O \mathopen{}\mathclose{ \left\lparen \sqrt{h} \right\rparen } \end{math}, the rest satisfies
\eqref{wake:returns}. For
\begin{math}l^{\prime}\end{math} use \eqref{mat:rear-inverse} and Lemma~\ref{lem:rearfield}.
Only the height bound enters, so these estimates hold up to its first exit as in
Lemma~\ref{mat:roof}.

In the coordinate \begin{math}\sigma\end{math} defined by \begin{math} \sigma^{\prime}
\mathopen{}\mathclose{ \left\lparen x
\right\rparen } = 1/q \mathopen{}\mathclose{ \left\lparen x \right\rparen } \end{math} the speed is at least
\begin{math}c_{1}\end{math}.
Since \begin{math} \sigma \mathopen{}\mathclose{ \left\lparen x_{b} \right\rparen } - \sigma
\mathopen{}\mathclose{ \left\lparen l \mathopen{}\mathclose{ \left\lparen \tau
\right\rparen } \right\rparen } = O
\mathopen{}\mathclose{ \left\lparen \log L_{h} \right\rparen } \end{math}, the travel time is at most
\begin{math} C_{2} \log L_{h} \end{math}.
Both constants are independent of
\begin{math}m_{1}\end{math}.
We claim that for each fixed \begin{math}m_{1}\end{math}
\begin{equation}
  \label{mat:left-height}
  0 < g \mathopen{}\mathclose{ \left\lparen \tau, x \right\rparen } \leq \exp
    \mathopen{}\mathclose{ \left\lparen - L_{h}^{ m_{1} } \right\rparen }.
\end{equation}
Indeed, given \begin{math}m_{1}\end{math}, enlarge \begin{math}C_{\mathrm{tr}}\end{math} if
necessary in Lemma~\ref{mat:roof} and take
\begin{math} P_{0} > m_{1} + C_{\mathrm{mod}} C_{\mathrm{tr}} + 2 \end{math}.
This suffices for
\begin{math} \tau \leq 2 \tau_{0} \end{math}.
For \begin{math} \tau > 2 \tau_{0} \end{math} the
integral in the exponent of \eqref{mat:rear-feed} dominates every fixed power of
\begin{math}L_{h}\end{math}.
We specify \begin{math}m_{1}\end{math} below.

We give the curvature estimate with a moving right endpoint, to avoid any assumption on the lower
edge beyond the section.
Fix an observation time \begin{math}t\end{math} in intrinsic units.
Write \begin{math} L = L_{h} \mathopen{}\mathclose{ \left\lparen t \right\rparen } \end{math} and
\begin{math} h_{1} = h \mathopen{}\mathclose{ \left\lparen t \right\rparen } \end{math}.
Trace \begin{math}
\sigma \mathopen{}\mathclose{ \left\lparen
\gamma \mathopen{}\mathclose{ \left\lparen
u \right\rparen } \right\rparen } = \sigma \mathopen{}\mathclose{ \left\lparen x_{b} \right\rparen } - c_{1}
\mathopen{}\mathclose{ \left\lparen t - u
\right\rparen } /2 \end{math}
backwards until \begin{math} \gamma = l \end{math} or \begin{math} u = \tau_{0} \end{math}. This
interval has length at most \begin{math} C_{3} \log L \end{math} by \eqref{mat:left-speed}, with
\begin{math} h \mathopen{}\mathclose{ \left\lparen u \right\rparen } \sim h_{1} \end{math}. On
\begin{math} l \mathopen{}\mathclose{ \left\lparen u \right\rparen } < x < \gamma
\mathopen{}\mathclose{ \left\lparen u \right\rparen } \end{math} put
\begin{equation*}
  D = \sigma \mathopen{}\mathclose{ \left\lparen \gamma \mathopen{}\mathclose{ \left\lparen u \right\rparen }
    \right\rparen } - \sigma \mathopen{}\mathclose{ \left\lparen x
    \right\rparen }, \quad d = \min
  \mathopen{}\mathclose{ \left\lparen 1, D \right\rparen }, \quad
  W = d^{4}, \quad k = g_{ xx }, \qquad E \mathopen{}\mathclose{ \left\lparen u \right\rparen } = \int_{ l
    \mathopen{}\mathclose{ \left\lparen u
    \right\rparen } }^{ \gamma
  \mathopen{}\mathclose{ \left\lparen u \right\rparen } } W^{2} k^{2}\,dx.
\end{equation*}
For \begin{math} \mathcal{D} = \partial_{u} + B \partial_{x} \end{math} we have
\begin{math} \mathcal{D} D \leq - c_{1}/2 \end{math}.
At the left endpoint
\begin{math}k\end{math} is bounded by \begin{math} C g/r_{J}^{2} \end{math} by
\eqref{rear:remainder} and \begin{math} p_{2}^{\prime} = p_{3} - p_{1} p_{2} \end{math} in the
rear variable.
The same bound holds on a fixed overlap to the left if the exit is placed slightly
inside the interval of Lemma~\ref{rear:trace}.
We make this choice at both exits.

On an interval \begin{math}J\end{math} of length \begin{math} r = ch_{1} d \end{math} only the
lower edge and its reflection enter the local integral, since the upper edge has height at least
\begin{math} c^{\prime} h_{1} \end{math}.
Also \begin{math} q \gtrsim h_{1} \end{math}, so
\begin{math}d\end{math} varies by a bounded factor on a fixed enlargement
\begin{math}J^{*}\end{math}.
Write \begin{math}D_{x}\end{math} for differentiation along the
graph.
We use
\begin{align*}
  \mathopen{}\mathclose{ \left\lVert \nabla \mathopen{}\mathclose{ \left\lparen U, V \right\rparen }
    \right\rVert }_{ \infty, J }
  & \leq C \mathcal{L}_{J}, \qquad
  \mathcal{L}_{J} = 1 + L + \mathopen{}\mathclose{ \left\lvert \log d \right\rvert } + \log
    \mathopen{}\mathclose{ \left\lparen e + E \right\rparen }, \\
  \mathopen{}\mathclose{ \left\lVert D_{x}^{2} \mathopen{}\mathclose{ \left\lparen V - p
    \mathopen{}\mathclose{ \left\lparen x \right\rparen } U \right\rparen } \right\rVert }_{ L^{2}
      \mathopen{}\mathclose{ \left\lparen J \right\rparen } }
  & \leq C \mathcal{L}_{J} \mathopen{}\mathclose{ \left\lVert k \right\rVert }_{ L^{2}
    \mathopen{}\mathclose{ \left\lparen J^{*} \right\rparen } } + C r^{-2}
  \mathopen{}\mathclose{ \left\lvert J \right\rvert }^{ 1/2 },
\end{align*}
where we keep \begin{math} p \mathopen{}\mathclose{ \left\lparen x \right\rparen } \end{math} fixed when
taking the two derivatives in the
second line.
To see how the energy enters the first estimate, observe that
\begin{math}W\end{math} is comparable to \begin{math}d^{4}\end{math} on \begin{math}J^{*}\end{math}.
Hence, for \begin{math} x, y \in J^{*} \end{math},
\begin{equation*}
  \mathopen{}\mathclose{ \left\lvert g_{x} \mathopen{}\mathclose{ \left\lparen x \right\rparen } - g_{x}
    \mathopen{}\mathclose{ \left\lparen y \right\rparen } \right\rvert }
  \leq \mathopen{}\mathclose{ \left\lvert x - y \right\rvert }^{ 1/2 } \mathopen{}\mathclose{ \left\lVert k
    \right\rVert }_{L^{2} \mathopen{}\mathclose{ \left\lparen J^{*}
    \right\rparen } }
  \leq C \mathopen{}\mathclose{ \left\lvert x - y \right\rvert }^{ 1/2 }d^{-4} \sqrt{E}.
\end{equation*}
We subtract the two tangent half-planes as in \eqref{rearwh:gradient}.
The logarithm of \begin{math} e + d^{-4} \mathopen{}\mathclose{ \left\lparen 1 + \sqrt{E} \right\rparen }
\end{math} is bounded by
\begin{math} C \mathopen{}\mathclose{ \left\lparen 1 + \mathopen{}\mathclose{ \left\lvert \log d
\right\rvert } + \log \mathopen{}\mathclose{ \left\lparen e + E
\right\rparen } \right\rparen } \end{math}.
For the second estimate we integrate once by parts and transfer two
derivatives as in Lemma~\ref{prelim:cauchy}(i),(ii).
The terms containing
\begin{math}k\end{math} either have \begin{math}k\end{math} as density in a bounded Cauchy transform or
are products
of \begin{math}k\end{math} with a trace bounded by \begin{math}C\mathcal{L}_{J}\end{math}. Derivatives
of the cutoff
cost at most \begin{math}Cr^{-2}\end{math}.
The distant part is \begin{math} O \mathopen{}\mathclose{ \left\lparen 1/r
\right\rparen } \end{math}.
Lemma~\ref{refpatch:kernel} gives the same bounds for the ring corrections.

We use \begin{math} \mathcal{D}k = D_{x}^{2} \mathopen{}\mathclose{ \left\lparen V - p
\mathopen{}\mathclose{ \left\lparen x \right\rparen } U
\right\rparen } - 2kD_{x}B \end{math}.
In differentiating
the integral defining \begin{math}E\end{math}, the boundary term at \begin{math}\gamma\end{math} vanishes since
\begin{math} W \mathopen{}\mathclose{ \left\lparen \gamma \right\rparen } = 0 \end{math}.
We get
\begin{align*}
  \tfrac{1}{2} E^{\prime} \mathopen{}\mathclose{ \left\lparen u \right\rparen }
  & = \int_{l}^{\gamma}W^{2}k\, \mathcal{D}k\,dx
  + \tfrac{1}{2}\int_{l}^{\gamma} \mathopen{}\mathclose{ \left\lbrack \mathcal{D}
    \mathopen{}\mathclose{ \left\lparen W^{2} \right\rparen } +
    W^{2}D_{x}B \right\rbrack } k^{2}\,dx\\
  &\quad + \tfrac{1}{2} \mathopen{}\mathclose{ \left\lparen B \mathopen{}\mathclose{ \left\lparen l
    \right\rparen } - l^{\prime} \right\rparen } W^{2}
    \mathopen{}\mathclose{ \left\lparen l \right\rparen } k^{2} \mathopen{}\mathclose{ \left\lparen l \right\rparen }.
\end{align*}
The rear estimate bounds the last term.
We apply the two local estimates
on intervals with bounded overlap and sum.
Where \begin{math} D < 1 \end{math} we have
\begin{equation*}
  - \tfrac{1}{2} \mathcal{D} \mathopen{}\mathclose{ \left\lparen W^{2} \right\rparen } = - 4D^{7} \mathcal{D} D
  \geq 2c_{1} W^{2}/D, \qquad
  \mathopen{}\mathclose{ \left\lvert \log d \right\rvert } \leq \epsilon/d + C_{\epsilon}.
\end{equation*}
Since \begin{math}d\end{math} is comparable to its value at the center on each enlarged
interval, we can absorb the logarithmic term by taking \begin{math}\epsilon\end{math} small.
The integral of the squared cutoff error is at most \begin{math}Ch_{1}^{-4}\end{math},
as \begin{math} W^{2}r^{-4} = c^{-4}h_{1}^{-4}d^{4} \end{math}.
It follows that
\begin{equation*}
  E^{\prime} \leq C \mathopen{}\mathclose{ \left\lparen 1 + L + \log \mathopen{}\mathclose{ \left\lparen e +
    E \right\rparen } \right\rparen } E + Ch_{1}^{-6}.
\end{equation*}

Here \begin{math}h_{1}\end{math} is fixed at the observation time.
In particular we may
include \begin{math}h_{1}^{-6}\end{math} in the logarithm when integrating in \begin{math}u\end{math}.
In fact,
\begin{align*}
  \frac{d}{du} \log \mathopen{}\mathclose{ \left\lparen e + h_{1}^{-6} + E \right\rparen }
  & \leq C \mathopen{}\mathclose{ \left\lparen 1 + L + \log \mathopen{}\mathclose{ \left\lparen e + E
    \right\rparen } \right\rparen } \frac{E}{e + h_{1}^{-6} + E}
  + \frac{Ch_{1}^{-6}}{e + h_{1}^{-6} + E}\\
  & \leq C \mathopen{}\mathclose{ \left\lparen 1 + L + \log \mathopen{}\mathclose{ \left\lparen e +
    h_{1}^{-6} + E \right\rparen } \right\rparen }.
\end{align*}
The initial interval is either empty or has bounded curvature. Thus
\begin{math} \log \mathopen{}\mathclose{ \left\lparen e + h_{1}^{-6} + E \right\rparen } \end{math} is
initially \begin{math} O
\mathopen{}\mathclose{ \left\lparen 1 + L \right\rparen } \end{math}.
Applying Gronwall's inequality for at most \begin{math} C_{3} \log L \end{math} time units,
we obtain
\begin{equation*}
  \log \mathopen{}\mathclose{ \left\lparen e + E \mathopen{}\mathclose{ \left\lparen t \right\rparen }
    \right\rparen } \leq C \mathopen{}\mathclose{ \left\lparen 1 + L
    \right\rparen } e^{CC_{3} \log L}
  = C \mathopen{}\mathclose{ \left\lparen 1 + L \right\rparen } L^{CC_{3}} \leq L^{m_{2}},
\end{equation*}
where \begin{math}m_{2}\end{math} is independent of \begin{math} m_{1}, P_{0}, t, T \end{math}.

Take \begin{math} m_{1} > m_{2} + 2 \end{math}.
For \begin{math} x_{b} - x \geq h^{2} \end{math}
we have \begin{math} \mathopen{}\mathclose{ \left\lVert k \right\rVert }_{2} \leq Ch^{-8} \exp
\mathopen{}\mathclose{ \left\lparen L_{h}^{ m_{2} }
\right\rparen } \end{math} on intervals of length \begin{math}ch^{2}\end{math}. A one-sided difference
quotient with \begin{math} \ell = \exp \mathopen{}\mathclose{ \left\lparen - L_{h}^{ m_{1} }/2
\right\rparen } \end{math} gives
\begin{math} \mathopen{}\mathclose{ \left\lvert p \right\rvert } \leq 2 \mathopen{}\mathclose{ \left\lVert g
\right\rVert }_{\infty}/\ell + C
\ell^{ 1/2 } \mathopen{}\mathclose{ \left\lVert k \right\rVert }_{2} = o \mathopen{}\mathclose{ \left\lparen 1
\right\rparen } \end{math}.

On the last interval of length \begin{math}h^{2}\end{math} use
\begin{math} \mathcal{D} p = D_{x} V - pD_{x} B \end{math} directly.
The relative speed is bounded
below and \begin{math}d\end{math} is comparable to \begin{math} x_{b} - x \end{math}.
Thus the
variation of the slope is at most \begin{math} C \int_{0}^{ 2h^{2} } \mathopen{}\mathclose{ \left\lparen 1 +
L_{h}^{ m_{2} } +
\mathopen{}\mathclose{ \left\lvert
\log s \right\rvert } \right\rparen } \,ds = o \mathopen{}\mathclose{ \left\lparen 1 \right\rparen }
\end{math}.
This excludes a
vertical tangent up
to the section.
Both crossings are strict and Lemma~\ref{lem:wakeinventory} excludes reentry at
the downstream end.
Transversality at \begin{math} X = - d_{*} \end{math} is uniform in
\begin{math}T\end{math}.

\subsection{The sign of the incoming logarithmic derivative}

In the coordinates of \eqref{mat:fixed-speed} put \begin{math} d = 1 - x \end{math}.
We need \begin{math} k = - db_{d}/b = db_{x}/b > 0 \end{math} at entry to the front.
For the flux
\begin{math} Q = \mathopen{}\mathclose{ \left\lvert U_{0} \right\rvert } b \end{math}, since \begin{math}
\sigma_{x} = 1/U_{0}
\end{math}, we have
\begin{math} \partial_{\sigma} \log Q = U_{0}^{\prime} + \mathopen{}\mathclose{ \left\lparen U_{0}/d
\right\rparen } k \end{math}. Put
\begin{math} \bar{u} = b^{-1} \int_{0}^{b} U\,dy \end{math} and
\begin{math} c = \bar{u}/U_{0} \end{math}.
Writing \eqref{mat:column-balance} in the variable
\begin{math}\sigma\end{math} and differentiating its logarithmic form, we find
\begin{equation}
  \label{mat:column-clock}
  Q_{\tau} + \partial_{\sigma} \mathopen{}\mathclose{ \left\lparen cQ \right\rparen } = \beta Q, \qquad
  Z_{1} = \partial_{\sigma} \log Q, \qquad
  \mathopen{}\mathclose{ \left\lparen \partial_{\tau} + c \partial_{\sigma} \right\rparen } Z_{1}
  = - c_{\sigma} Z_{1} - c_{ \sigma \sigma }.
\end{equation}

To keep the sign of the incoming derivative it suffices to bound the two
integrals that enter the equation for \begin{math}Z_{1}\end{math}.
Along any lower-column
characteristic ending at the front section, the coefficient
\begin{math}c\end{math} of \eqref{mat:column-clock} satisfies
\begin{equation}
  \label{mat:clock-coefficients}
  \int \mathopen{}\mathclose{ \left\lvert c_{\sigma} \right\rvert } \,d \tau \leq C, \qquad
  \int \mathopen{}\mathclose{ \left\lvert c_{ \sigma \sigma } \right\rvert } \,d \tau = o
    \mathopen{}\mathclose{ \left\lparen L_{h} \right\rparen }.
\end{equation}

By \eqref{mat:fixed-speed},
\begin{math} c = 1 + \mathopen{}\mathclose{ \left\lparen e + e_{\mathrm{g}} \right\rparen } /U_{0}
\end{math}.
The estimates of
Lemma~\ref{mat:fixed-clock-error} establish \begin{math} c = 1 + o \mathopen{}\mathclose{ \left\lparen 1
\right\rparen } \end{math} on
the endpoint charts, and the same is true on the fixed middle chart.
In particular the columns
move from rear to front with speed comparable to \begin{math}U_{0}\end{math}.
On an endpoint
chart write \begin{math} M \mathopen{}\mathclose{ \left\lparen d \right\rparen } \end{math} for the right-hand side of
\eqref{mat:clock-space-error}.
\begin{equation*}
  \mathopen{}\mathclose{ \left\lvert \partial_{\sigma} \mathopen{}\mathclose{ \left\lparen e/U_{0}
    \right\rparen } \right\rvert } \leq CM \mathopen{}\mathclose{ \left\lparen
    d \right\rparen } /d, \qquad
  \mathopen{}\mathclose{ \left\lvert \partial_{\sigma}^{2} \mathopen{}\mathclose{ \left\lparen e/U_{0}
    \right\rparen } \right\rvert } \leq CL_{d} M
    \mathopen{}\mathclose{ \left\lparen d \right\rparen } /d.
\end{equation*}
Along a column \begin{math} d \tau \leq C \mathopen{}\mathclose{ \left\lvert dd \right\rvert } /
\mathopen{}\mathclose{ \left\lparen dL_{d}
\right\rparen } \end{math}
on each of these charts by \eqref{mat:fixed-speed-jets}.
The two travel integrals are therefore
bounded by
\begin{equation*}
  C \int_{ d_{\min} }^{ d_{*}^{0} } \frac{M \mathopen{}\mathclose{ \left\lparen d \right\rparen } }{d^{2} L_{d}}\,dd,
  \qquad C \int_{ d_{\min} }^{ d_{*}^{0} } \frac{M \mathopen{}\mathclose{ \left\lparen d \right\rparen } }{d^{2}}\,dd,
\end{equation*}
where \begin{math} d_{*}^{0} > 0 \end{math} is the fixed chart size and
\begin{math}d_{\min}\end{math} is comparable to \begin{math}r_{J}\end{math} at the rear and to
\begin{math}\rho\end{math} at the front.
In the rear the terms \begin{math} r_{J}
\mathopen{}\mathclose{ \left\lparen 1 +
\log^{+} \mathopen{}\mathclose{ \left\lparen d/r_{J} \right\rparen } \right\rparen } \end{math} and
\begin{math} h/ \mathopen{}\mathclose{ \left\lparen dL_{d} \right\rparen } \end{math} give \begin{math} O
\mathopen{}\mathclose{ \left\lparen 1
\right\rparen } \end{math}
even in the second integral, using \begin{math} r_{J}^{2} L_{ r_{J} } \sim h \end{math}.
The front
term \begin{math} \rho \delta_{L} \end{math} implies
\begin{math} O \mathopen{}\mathclose{ \left\lparen \delta_{L} \right\rparen } \end{math} there. The
\begin{math} d \delta_{L} \end{math} terms give
\begin{math} O \mathopen{}\mathclose{ \left\lparen \delta_{L} \log L_{h} \right\rparen } \end{math} in the
first integral and
\begin{math} O \mathopen{}\mathclose{ \left\lparen \delta_{L} L_{h} \right\rparen } = o
\mathopen{}\mathclose{ \left\lparen L_{h} \right\rparen }
\end{math} in the second.
The middle chart takes bounded time, and the microscopic error takes at most
\begin{math} C \log L_{h} \end{math} time with the preceding
\begin{math} o \mathopen{}\mathclose{ \left\lparen L_{h}^{-2} \right\rparen } \end{math} integrands.
These bounds prove
\eqref{mat:clock-coefficients}.

At the right exit \begin{math} Z_{1} = U_{0}^{\prime} + U_{0} b_{x}/b \geq cL_{h} \end{math} and
\begin{math} \mathopen{}\mathclose{ \left\lvert Z_{1} \right\rvert } \leq CL_{h} \end{math} by Lemma~\ref{rear:trace}.
Initially \begin{math} - o \mathopen{}\mathclose{ \left\lparen L_{h} \right\rparen } \leq Z_{1} \leq CL_{h}
\end{math}, since the
prescribed flux has these bounds, the change of rear center costs
\begin{math} O \mathopen{}\mathclose{ \left\lparen 1 \right\rparen } \end{math} in
\begin{math}Z_{1}\end{math}, and at the front the
remaining maps preserve \begin{math} Y = 0 \end{math} and differ from the identity by
\begin{math} o \mathopen{}\mathclose{ \left\lparen 1 \right\rparen } \end{math} in divided
\begin{math}C^{2}\end{math}, which costs
\begin{math} o \mathopen{}\mathclose{ \left\lparen L_{h} \right\rparen } \end{math}. Integrating
\eqref{mat:column-clock} with
\eqref{mat:clock-coefficients} therefore yields
\begin{equation}
  \label{mat:signed-rate}
  - o \mathopen{}\mathclose{ \left\lparen L_{h} \right\rparen } \leq Z_{1} \leq CL_{h}
\end{equation}
at the front section.
In the inward distance \begin{math} d = 1 - x \end{math} write
\begin{math} U_{0} = d a_{0} \end{math} (\begin{math} a_{0} \sim L_{h} \end{math},
\begin{math} \mathopen{}\mathclose{ \left\lparen a_{0} \right\rparen }_{ L_{d} } = O
\mathopen{}\mathclose{ \left\lparen 1 \right\rparen } \end{math}). Since
\begin{math} \partial_{\sigma} = - U_{0} \partial_{d} \end{math}, we have \begin{math} Z_{1} =
a_{0} \mathopen{}\mathclose{ \left\lparen k - 1 \right\rparen } + \mathopen{}\mathclose{ \left\lparen a_{0}
\right\rparen }_{ L_{d} } \end{math} for
\begin{math} k = - db_{d}/b \end{math}, whence
\begin{math} c_{\mathrm{in}} \leq k \leq C_{\mathrm{in}} \end{math} (in fact
\begin{math} k \geq 1 - o \mathopen{}\mathclose{ \left\lparen 1 \right\rparen } \end{math}) on the incoming
section.
The same argument
stopped earlier gives these bounds throughout \begin{math} \rho \leq d \leq 2 \rho \end{math},
since the two integrals in \eqref{mat:clock-coefficients} can only decrease.
In particular the
height on this interval is at most \begin{math} C b \mathopen{}\mathclose{ \left\lparen \rho \right\rparen }
\end{math}, using inward
distance as the argument of \begin{math}b\end{math}.

\subsection{The position of the comparison boundary at the front}
\label{angular:section}

The opening above the turn depends on the angle that the boundary of \begin{math}F\end{math}
makes with the vertical.
We estimate it in Lemma~\ref{angular:lemma}.

We translate the origin along the same trajectory on \begin{math} Y = 0 \end{math} for both
boundaries.
On the upper graphs we keep the original horizontal orientation.
On the lower branch
and in the wall expansion we measure \begin{math}x\end{math} inwards, reversing the horizontal
velocity.
Write \begin{math}r_{c}\end{math} for the scale of the turn,
\begin{math} L_{c} = \log \mathopen{}\mathclose{ \left\lparen e/r_{c} \right\rparen } \end{math} and
\begin{math} L_{Y} = \log \mathopen{}\mathclose{ \left\lparen e/Y \right\rparen } \end{math}.
The upper graphs
\begin{math} x = g_{f} \mathopen{}\mathclose{ \left\lparen Y \right\rparen }, g_{F}
\mathopen{}\mathclose{ \left\lparen Y \right\rparen } \end{math}
enclose the horizontal
gap \begin{math} b_{+} = g_{F} - g_{f} \end{math}.
We assume provisionally
\begin{equation}
  \label{angular:clock}
  \mathopen{}\mathclose{ \left\lvert r_{c}^{\prime}/r_{c} \right\rvert } \leq \epsilon_{\mathrm{clk}} L_{c},
    \quad ML_{h} \leq
  L_{c} \leq h^{-2}, \quad
  b_{+} \leq C_{\theta} r_{c} \mathopen{}\mathclose{ \left\lparen r_{c}/Y \right\rparen }^{\theta}, \quad 0 <
    \theta < 1/2,
\end{equation}
where \begin{math} \epsilon_{\mathrm{clk}} > 0 \end{math} is small and fixed.
We improve the bound
for \begin{math}r_{c}^{\prime}/r_{c}\end{math} in \eqref{mat:turn-clock} and the width exponent
in \eqref{mat:cohort}.
To estimate the velocity of the comparison boundary,
let \begin{math}\Delta_{\mathrm{f}}\end{math} be the part of
\begin{math} F - f \end{math} in the turn, the upper gap up to \begin{math} Y = \rho \end{math}
and the lower strip up to inward distance \begin{math} 2 \rho \end{math}. Write
\begin{math} F_{\mathrm{loc}} = f + \Delta_{\mathrm{f}} \end{math}.
This changes no transported
trajectory.
We use the actual sources elsewhere in both velocities.
On the lower side
\begin{math} b \leq Cr_{c} \end{math} by the slope bounds and the preceding overlap estimate. On
the upper side a shell of radius \begin{math} S \gg r_{c} \end{math} has width at most
\begin{math} w_{S} = C r_{c} \mathopen{}\mathclose{ \left\lparen r_{c}/S \right\rparen }^{\theta} \end{math}.
Its velocity contribution
on a comparable shell is \begin{math} O \mathopen{}\mathclose{ \left\lparen w_{S}
\mathopen{}\mathclose{ \left\lparen 1 + \log \mathopen{}\mathclose{ \left\lparen S/w_{S} \right\rparen }
\right\rparen } \right\rparen } \end{math} by direct integration, hence at most \begin{math}Cr_{c}\end{math}.
The smaller shells are summed using their area divided by the observation scale and the larger
ones by summing \begin{math}w_{S}\end{math}.
For the lower strip use reflection on larger
shells, gaining a factor \begin{math}r_{c}/S\end{math}.
The disk of radius
\begin{math} O \mathopen{}\mathclose{ \left\lparen r_{c} \right\rparen } \end{math} contributes
\begin{math} O \mathopen{}\mathclose{ \left\lparen r_{c} \right\rparen } \end{math}.
This gives
\begin{equation}
  \label{angular:deletion}
  \mathopen{}\mathclose{ \left\lvert \mathopen{}\mathclose{ \left\lparen U \mathopen{}\mathclose{ \left\lbrack
    \Delta_{\mathrm{f}} \right\rbrack } \right\rparen }^{x}
    \mathopen{}\mathclose{ \left\lparen P \right\rparen } - \mathopen{}\mathclose{ \left\lparen U
  \mathopen{}\mathclose{ \left\lbrack \Delta_{\mathrm{f}} \right\rbrack } \right\rparen }^{x}
    \mathopen{}\mathclose{ \left\lparen 0 \right\rparen }
    \right\rvert } \leq Cr_{c},
  \qquad \mathopen{}\mathclose{ \left\lvert \mathopen{}\mathclose{ \left\lparen U
    \mathopen{}\mathclose{ \left\lbrack \Delta_{\mathrm{f}} \right\rbrack } \right\rparen }^{Y}
  \mathopen{}\mathclose{ \left\lparen P \right\rparen } \right\rvert } /Y \leq C r_{c}/Y,
  \quad \mathopen{}\mathclose{ \left\lvert x \right\rvert } \ll Y, \quad Y \geq c r_{c}.
\end{equation}

\begin{lemma}\label{angular:lemma}
The comparison boundary remains inside the strip
\begin{equation}
  \label{angular:strip}
  \mathopen{}\mathclose{ \left\lvert x \right\rvert } \leq Y \mathopen{}\mathclose{ \left\lparen A \frac{\log
    L_{Y}}{L_{Y}}
  + B \frac{r_{c}}{Y L_{Y}} \right\rparen },
  \qquad c r_{c} \leq Y \leq \rho,
\end{equation}
for sufficiently large \begin{math} A, B \end{math} independent of \begin{math}h\end{math}. We
also have \begin{math} \mathopen{}\mathclose{ \left\lvert x \right\rvert } /Y \leq C/L_{c} \end{math} in
the source-free
region \begin{math} 0 < Y < cr_{c} \end{math} near the contact point.
After subtraction of its own
horizontal value at the front origin, the comparison velocity of
\begin{math}F_{\mathrm{loc}}\end{math} on \begin{math} Y = 0 \end{math} is
\begin{math} - a \mathopen{}\mathclose{ \left\lparen \tau, x \right\rparen } x \end{math},
\begin{equation}
  \label{angular:wall}
  a = \kappa_{\mathrm{f}} \mathopen{}\mathclose{ \left\lparen \tau \right\rparen } L_{x} + e,
  \qquad \mathopen{}\mathclose{ \left\lvert e \right\rvert } \leq C \log^{2} L_{x}, \qquad
  \mathopen{}\mathclose{ \left\lvert e_{ L_{x} } \right\rvert } + \mathopen{}\mathclose{ \left\lvert e_{ L_{x}
    L_{x} } \right\rvert } \leq C \log
  L_{x}/L_{x},
  \quad r_{c} \leq x \leq \rho.
\end{equation}
The spatially constant coefficient \begin{math} \kappa_{\mathrm{f}} \mathopen{}\mathclose{ \left\lparen \tau
\right\rparen } \end{math}
is bounded above and away from zero uniformly in \begin{math}h\end{math} and is not
differentiated in time.
\end{lemma}
\begin{proof}
\emph{Step 1. Source-free box and outer strip.} In the source-free box
\begin{math} 0 < Y < cr_{c} \end{math}, reflection and annular summation yield \begin{math} V =
\mathopen{}\mathclose{ \left\lparen - \lambda_{c} x, \mathopen{}\mathclose{ \left\lparen \lambda_{c} + \beta
\right\rparen } Y \right\rparen } +
\mathbf{e} \end{math} with
\begin{math} \lambda_{c} = \kappa_{\mathrm{f}} L_{c} + O \mathopen{}\mathclose{ \left\lparen \log^{2} L_{c}
\right\rparen } \end{math}
and \begin{math} \mathopen{}\mathclose{ \left\lvert \mathbf{e} \right\rvert } \leq C
\mathopen{}\mathclose{ \left\lparen x^{2} + Y^{2} \right\rparen }
/r_{c} \end{math}.
Along a characteristic, \begin{math} s = x/Y \end{math} satisfies \begin{math} Ds = - 2 \lambda_{c}
s + O \mathopen{}\mathclose{ \left\lparen Y/r_{c} \right\rparen } + O \mathopen{}\mathclose{ \left\lparen
\mathopen{}\mathclose{ \left\lvert \beta s \right\rvert }
\right\rparen } \end{math}, so
\begin{math} s = \pm C/L_{c} \end{math} is a strict barrier for large \begin{math} C, M \end{math}
and sufficiently large \begin{math}\tau_{0}\end{math}, while the top face
\begin{math} Y = cr_{c} \end{math} is outgoing.

For \begin{math} Y \geq cr_{c} \end{math}, set \begin{math} \omega = A \log L_{Y}/L_{Y} + Br_{c}/
\mathopen{}\mathclose{ \left\lparen YL_{Y} \right\rparen } \end{math} and let \begin{math}\omega_{*}\end{math} be its
comparable-shell supremum.
In integrals starting at zero we use
\begin{math} \omega \mathopen{}\mathclose{ \left\lparen v \right\rparen } = C/L_{c} \end{math} for
\begin{math} 0 < v < cr_{c}
\end{math}, by the estimate in the box.
We have
\begin{equation*}
  Ds = - 2 \kappa_{\mathrm{f}} L_{Y} s + \mathcal{R}, \qquad
  \mathopen{}\mathclose{ \left\lvert \mathcal{R} \right\rvert } \leq C + C \mathopen{}\mathclose{ \left\lvert
    s \right\rvert } \int_{Y}^{ Y_{*} }
  \omega \mathopen{}\mathclose{ \left\lparen v \right\rparen } \,\frac{dv}{v}
  + C \omega_{*} \log \mathopen{}\mathclose{ \left\lparen e/\omega_{*} \right\rparen } + \frac{C}{Y}
    \int_{0}^{Y} \omega
  \mathopen{}\mathclose{ \left\lparen v \right\rparen } \,dv + Cr_{c}/Y.
\end{equation*}
At first exit \begin{math} s = \omega \end{math}, combining
\begin{math} - 2 \kappa_{\mathrm{f}} L_{Y} s \end{math} with the moving-radius term gives
\begin{math} - cA \log L_{Y} - B \lparen r_{c}/Y \rparen \lparen \kappa_{\mathrm{f}} + r_{c}^{\prime}/
\lparen r_{c} L_{Y} \rparen + O
\mathopen{}\mathclose{ \left\lparen L_{Y}^{-1} \right\rparen } + o \lparen 1 \rparen \rparen \end{math} by
Lemma~\ref{prelim:shells}(i) and
\eqref{angular:deletion}.
We split at \begin{math} Y = r_{c} L_{c}^{q} \end{math} for a fixed
large \begin{math}q\end{math}: below this height,
\begin{math} L_{Y} \geq L_{c} - q \log L_{c} \end{math}, so \eqref{angular:clock} gives
\begin{math} \mathopen{}\mathclose{ \left\lvert r_{c}^{\prime} \right\rvert } /
\mathopen{}\mathclose{ \left\lparen r_{c} L_{Y} \right\rparen } \leq 2
\epsilon_{\mathrm{clk}} \end{math}
(which is strictly smaller than \begin{math}\kappa_{\mathrm{f}}\end{math}); above this height,
\begin{math} r_{c}/Y \leq L_{c}^{ - q } \end{math}, so the
\begin{math}r_{c}^{\prime}\end{math}-term is
\begin{math} O_{B} \mathopen{}\mathclose{ \left\lparen L_{c}^{ 1 - q } \right\rparen } \end{math}. Fixing
\begin{math} A, B \end{math}
and taking \begin{math}\tau_{0}\end{math} sufficiently large gives \eqref{angular:strip}.

\emph{Step 2.
Velocity and horizontal derivative on \begin{math} Y = 0 \end{math}.} Each field is
centered by its own horizontal wall value at the origin, so the difference of the centered
velocities is the increment in \eqref{angular:deletion}.
In the original horizontal orientation
the planar wall value is \begin{math} W_{F} \mathopen{}\mathclose{ \left\lparen x \right\rparen } = \pi^{-1}
\iint vF_{\mathrm{loc}}
\mathopen{}\mathclose{ \left\lparen z, v \right\rparen } /\mathopen{}\mathclose{ \left\lparen
\mathopen{}\mathclose{ \left\lparen x - z \right\rparen }^{2} + v^{2}
\right\rparen } \,dz\,dv \end{math}. Above
\begin{math}\rho\end{math} the centered reference graph satisfies \begin{math} \mathopen{}\mathclose{ \left\lvert
g_{h} \mathopen{}\mathclose{ \left\lparen v \right\rparen } \right\rvert } /v
  \lesssim L_{v}^{-1} +
\mathopen{}\mathclose{ \left\lparen h/v \right\rparen } P \mathopen{}\mathclose{ \left\lparen L_{h}
\right\rparen } \end{math} by Lemma~\ref{spectral:contact} and
\eqref{refpatch:frontgain}, and the additional displacement, bounded by \eqref{front:primitive} on
the overlap and by \begin{math} P \mathopen{}\mathclose{ \left\lparen L_{h} \right\rparen } \mathcal{Y}_{G}/h
\end{math} farther out, is
\begin{math} O \mathopen{}\mathclose{ \left\lparen 1/L_{h} \right\rparen } \end{math} on the provisional
bounds, so \begin{math} \mathopen{}\mathclose{ \left\lvert
g_{f} \mathopen{}\mathclose{ \left\lparen v \right\rparen } \right\rvert } /v \lesssim \log L_{v}/L_{v}
\end{math}.
The unfilled lower
strip beyond \begin{math} 2 \rho \end{math} contributes \begin{math} O \mathopen{}\mathclose{ \left\lparen x
\right\rparen } \end{math}
in the differentiated estimate below, by its height
\begin{math} O \mathopen{}\mathclose{ \left\lparen h^{ N_{\mathrm{gap}} } \right\rparen } \end{math} and separation
\begin{math} \gtrsim \rho \end{math}, with the portion outside the contact chart smooth. The
rectangle contribution yields \begin{math} a = \pi^{-1} L_{x} + O \mathopen{}\mathclose{ \left\lparen 1
\right\rparen } \end{math},
\begin{math} xa_{x} = - \pi^{-1} + O \mathopen{}\mathclose{ \left\lparen x \right\rparen } \end{math}, and
\begin{math} x^{2} a_{ xx } = \pi^{-1} + O \mathopen{}\mathclose{ \left\lparen x \right\rparen } \end{math}.
Meanwhile, the angular
uncertainty \begin{math} \omega \mathopen{}\mathclose{ \left\lparen v \right\rparen } v \end{math} obeys
\begin{equation*}
  \mathopen{}\mathclose{ \left\lvert xa_{x} + \kappa_{\mathrm{f}} \right\rvert } +
    \mathopen{}\mathclose{ \left\lvert x^{2} a_{ xx } -
  \kappa_{\mathrm{f}} \right\rvert }
  \leq C \mathopen{}\mathclose{ \left\lbrace \frac{1}{x} \int_{0}^{x} \omega
    \mathopen{}\mathclose{ \left\lparen v \right\rparen } \,dv
  + x \int_{x}^{ Y_{*} } \frac{\omega \mathopen{}\mathclose{ \left\lparen v \right\rparen } }{v^{2}}\,dv + x
    \right\rbrace }
  \leq C \frac{\log L_{x}}{L_{x}}
\end{equation*}
(using \begin{math} e^{ - z } \log \mathopen{}\mathclose{ \left\lparen 1 + z/L_{x} \right\rparen } \leq
C/L_{x} \end{math} for
\begin{math} z = \log \mathopen{}\mathclose{ \left\lparen x/r_{c} \right\rparen } \geq 0 \end{math} on the
\begin{math}r_{c}\end{math}-term).
Converting \begin{math} xa_{x} = - a_{ L_{x} } \end{math} and
\begin{math} x^{2} a_{ xx } = a_{ L_{x} L_{x} } + a_{ L_{x} } \end{math}, integrating from the
section, and absorbing the constant ring metric into
\begin{math} \kappa_{\mathrm{f}} \mathopen{}\mathclose{ \left\lparen \tau \right\rparen } \end{math} (whose
derivative gains
\begin{math}hx\end{math}) confirms \eqref{angular:wall}.
\end{proof}

\subsection{Derivative estimates through the turn}

As the lower edge turns upwards we change from a graph over the symmetry
line to a graph over height.
We must carry four derivatives through this change.

Here \begin{math}L_{x}\end{math} can be much larger than \begin{math}L_{h}\end{math}.
We use
\begin{math} \mathsf{D}_{x} = x \partial_{x} \end{math} in \begin{math}dx/x\end{math} below the
turn, \begin{math} \mathsf{D}_{Y} = Y \partial_{Y} \end{math} in \begin{math}dY/Y\end{math}
above it, and rescale both variables by \begin{math}r_{c}\end{math} at the turn.
Lemma~\ref{front:joined} combines the estimates.

\subsubsection{The lower branch}
On the lower branch we follow the slope relative to the height of the gap.
We define \begin{math}r_{c}\end{math} by \begin{math} b \mathopen{}\mathclose{ \left\lparen \tau, r_{c}
\right\rparen } = r_{c}
\end{math}.
Differentiating the
equation for
\begin{math}b\end{math} we obtain, for \begin{math} k = - xb_{x}/b \end{math} and ambient
derivatives of \begin{math}V\end{math},
\begin{equation}
  \label{mat:k-equation}
  \mathcal{D} k = k \mathopen{}\mathclose{ \left\lparen \frac{u}{x} - u_{x} - \frac{v}{b} + v_{y} \right\rparen }
  + k^{2} \frac{b}{x} u_{y} - \frac{x}{b} v_{x}, \qquad
  \mathcal{D} = \partial_{\tau} + u \mathopen{}\mathclose{ \left\lparen \tau, x, b \right\rparen } \partial_{x}.
\end{equation}
For the comparison expansion about \begin{math} Y = 0 \end{math} use
\begin{math} u_{0} = - a \mathopen{}\mathclose{ \left\lparen \tau, L_{x} \right\rparen } x \end{math} and
\begin{math} v_{0} = \mathopen{}\mathclose{ \left\lparen a - a_{L} + \beta \right\rparen } b \end{math}. Since
\begin{math} u_{ 0, x } - u_{0}/x = a_{L} \end{math}, we have \begin{math} \mathcal{D}_{0} k =
a_{L} \mathopen{}\mathclose{ \left\lparen 1 - k \right\rparen } - a_{ LL } \end{math} and \begin{math}
\mathopen{}\mathclose{ \left\lbrack \mathcal{D}_{0},
\mathsf{D}_{x} \right\rbrack } = - a_{L} \mathsf{D}_{x} \end{math}. Adding
\begin{math} \mathopen{}\mathclose{ \left\lparen e^{x}, e^{y} \right\rparen } \end{math} to the velocity adds
the remainder
\begin{equation}
  \label{mat:cone-remainder}
  k \mathopen{}\mathclose{ \left\lparen e^{x}/x - e^{x}_{x} - e^{y}/b + e^{y}_{y} \right\rparen }
  + k^{2} \mathopen{}\mathclose{ \left\lparen b/x \right\rparen } e^{x}_{y} -
    \mathopen{}\mathclose{ \left\lparen x/b \right\rparen } e^{y}_{x}.
\end{equation}
To retain the transport products we commute the equation for the height itself. Set
\begin{equation*}
  P_{m} = \frac{x^{m} \partial_{x}^{m} b}{b}, \qquad P_{1} = - k, \qquad
  P_{ m + 1 } = \mathsf{D}_{x} P_{m} - \mathopen{}\mathclose{ \left\lparen m + k \right\rparen } P_{m}.
\end{equation*}
Thus the highest derivative in \begin{math}P_{m}\end{math} is
\begin{math} - \mathsf{D}_{x}^{ m - 1 } k \end{math}.

\begin{lemma}\label{lem:lowerenergy}
Suppose \begin{math} c_{0} \leq k \leq k_{\max} \end{math} and the provisional derivative bounds
hold with degree \begin{math}K\end{math} in \begin{math}L_{c}\end{math}. On
\begin{math} x \sim d \end{math} between the turn and the incoming section use fixed rescaled
intervals \begin{math} I \subset I^{*} \end{math} with \begin{math}\overline{I}\end{math} in the
interior of \begin{math}I^{*}\end{math} in \begin{math} y = x/d \end{math}, with
\begin{math}I^{*}\end{math} still on the lower graph.
Put \begin{math} \widehat{m}
\mathopen{}\mathclose{ \left\lparen x
\right\rparen } = \mathopen{}\mathclose{ \left\lparen r_{c}/x \right\rparen }^{ 1 + c_{0} } \end{math}. For
\begin{math} 2 \leq m \leq 4 \end{math}, with
\begin{math} u_{g} = u \mathopen{}\mathclose{ \left\lparen x, b \right\rparen } \end{math},
\begin{equation}
  \label{mat:micro-energy}
  \begin{split}
  \mathopen{}\mathclose{ \left\lVert \mathcal{D} P_{m} \right\rVert }_{ 2, I }
  & \leq C \mathopen{}\mathclose{ \left\lparen 1 + C_{K} \widehat{m} \mathopen{}\mathclose{ \left\lparen d
    \right\rparen } \log L_{c} \right\rparen }
    \mathopen{}\mathclose{ \left\lparen 1 +
  \mathopen{}\mathclose{ \left\lVert P_{m} \right\rVert }_{ 2, I^{*} }
  \right\rparen }, \\
  \mathopen{}\mathclose{ \left\lVert u_{g}^{\prime} - u_{g}/x \right\rVert }_{ \infty, I }
  & \leq C \mathopen{}\mathclose{ \left\lparen 1 + C_{K} \widehat{m} \mathopen{}\mathclose{ \left\lparen d
    \right\rparen } \log L_{c} \right\rparen }.
  \end{split}
\end{equation}
The norms use \begin{math}dx/x\end{math}.
The constant outside the parentheses is independent of
\begin{math}K\end{math}.
We take \begin{math} d \geq Rr_{c} \end{math} with
\begin{math}R\end{math} a sufficiently large fixed constant and include the remaining bounded
range of \begin{math}x/r_{c}\end{math} in the turn charts.
\end{lemma}

\begin{proof}
At the time of estimation put \begin{math} \theta = b \mathopen{}\mathclose{ \left\lparen d \right\rparen }
/d \end{math} and
\begin{math} B \mathopen{}\mathclose{ \left\lparen y \right\rparen } = b \mathopen{}\mathclose{ \left\lparen
dy \right\rparen } / \mathopen{}\mathclose{ \left\lparen d \theta
\right\rparen } \end{math}.
Integration of the slope bounds, using \begin{math} b \mathopen{}\mathclose{ \left\lparen r_{c}
\right\rparen } = r_{c} \end{math} and
the fixed-angle charts at the lower end, gives
\begin{equation*}
  B \sim 1, \qquad \mathopen{}\mathclose{ \left\lvert B^{\prime} \right\rvert } \leq C, \qquad
  \theta \leq C \widehat{m} \mathopen{}\mathclose{ \left\lparen d \right\rparen }, \qquad
  1 + \log \mathopen{}\mathclose{ \left\lparen e + \mathopen{}\mathclose{ \left\lVert B \right\rVert }_{ H^{2}
    \mathopen{}\mathclose{ \left\lparen I^{*} \right\rparen } }
    \right\rparen } \leq C_{K}
  \log L_{c}.
\end{equation*}
Write the actual traces in the form
\begin{equation*}
  u_{g}/d = - A_{d} y + U \mathopen{}\mathclose{ \left\lparen y \right\rparen }, \qquad
  v_{g}/ \mathopen{}\mathclose{ \left\lparen d \theta \right\rparen } = \mathopen{}\mathclose{ \left\lparen
    A_{d} + \beta \right\rparen } B \mathopen{}\mathclose{ \left\lparen
    y \right\rparen } + V
  \mathopen{}\mathclose{ \left\lparen y \right\rparen }, \qquad A_{d} \sim L_{d}.
\end{equation*}
Here \begin{math}A_{d}\end{math} is constant in the spatial differentiations on this interval.
We justify the bounds on the remainders.

We separate the part within a large fixed multiple of \begin{math}d\end{math} of the front. By
reflection the distant field has diagonal linear part at the origin, with trace \begin{math}\beta\end{math}.
After division by \begin{math}d\end{math} the remainder has bounded scaled derivatives
through order five by \eqref{angular-kernel:derivatives} and the estimates for separated fields.
Since the
near field is \begin{math} O \mathopen{}\mathclose{ \left\lparen d \right\rparen } \end{math}, it follows from
\eqref{angular:wall} that the distant coefficient for \begin{math}F_{\mathrm{loc}}\end{math} is
\begin{math} a \mathopen{}\mathclose{ \left\lparen \tau, d \right\rparen } + O
\mathopen{}\mathclose{ \left\lparen 1 \right\rparen } \end{math}.
Centering does not change the velocity gradient.
Hence \eqref{angular:deletion} gives the same estimate
for \begin{math}f\end{math}, as required on \begin{math}A_{d}\end{math}.

Fill the lower strip in a smaller half-box, with a cutoff supported in
\begin{math}I^{*}\end{math}.
After subtracting a particular solution for constant density, the
resulting field divided by \begin{math}d\end{math} is uniformly smooth and its vertical
component vanishes on the wall.
It remains to subtract the strip velocity. Applying
Lemma~\ref{lem:strip-traces} with \begin{math} l = d \end{math} and the chain rule gives, for
\begin{math} D = 1 + C_{K} \widehat{m} \mathopen{}\mathclose{ \left\lparen d \right\rparen } \log L_{c} \end{math},
\begin{equation*}
  \mathopen{}\mathclose{ \left\lVert U \right\rVert }_{\infty} + \mathopen{}\mathclose{ \left\lVert V
    \right\rVert }_{\infty} \leq C, \quad
  \mathopen{}\mathclose{ \left\lVert U^{\prime} \right\rVert }_{\infty} \leq CD, \qquad
  \mathopen{}\mathclose{ \left\lVert U \right\rVert }_{ H^{m} \mathopen{}\mathclose{ \left\lparen I
    \right\rparen } } + \mathopen{}\mathclose{ \left\lVert V \right\rVert }_{ H^{m}
  \mathopen{}\mathclose{ \left\lparen I \right\rparen } }
  \leq CD \mathopen{}\mathclose{ \left\lparen 1 + \mathopen{}\mathclose{ \left\lVert B^{
    \mathopen{}\mathclose{ \left\lparen m \right\rparen } } \right\rVert }_{ 2, I^{*} }
    \right\rparen }.
\end{equation*}
In the divided variable \begin{math} y = x/d \end{math} the measure is \begin{math}dy/y\end{math}.
For the transport
term the divergence is thus
\begin{equation*}
  y\partial_{y} \mathopen{}\mathclose{ \left\lparen \frac{U}{y} \right\rparen } = U^{\prime} - \frac{U}{y}.
\end{equation*}
Thus we need no supremum bound on the unscaled \begin{math}V^{\prime}\end{math}.

Use the differentiated height equation preceding \eqref{mat:theta}, with the current inward
coordinate, and differentiate \begin{math}x^{m}/b\end{math} along the flow.
The two affine terms
cancel exactly, giving
\begin{equation}
  \label{mat:conormal-row}
  \mathcal{D} P_{m} = \mathopen{}\mathclose{ \left\lparen mU/y - V/B \right\rparen } P_{m} +
  \frac{y^{m}}{B} \mathopen{}\mathclose{ \left\lbrace V^{ \mathopen{}\mathclose{ \left\lparen m \right\rparen } }
  - \sum_{ i = 1 }^{m} \binom mi U^{ \mathopen{}\mathclose{ \left\lparen i \right\rparen } } B^{
    \mathopen{}\mathclose{ \left\lparen m + 1 - i
    \right\rparen } } \right\rbrace }.
\end{equation}
The division by \begin{math}B\end{math} occurs after all spatial differentiations.
There are no
time derivatives of \begin{math} d, \theta \end{math} or of the source cutoff, since the
decomposition is used only in this spatial identity.
For the \begin{math}i\end{math}th product
use the exponents \begin{math} 2 \mathopen{}\mathclose{ \left\lparen m - 1 \right\rparen } /
\mathopen{}\mathclose{ \left\lparen i - 1 \right\rparen } \end{math} and
\begin{math} 2 \mathopen{}\mathclose{ \left\lparen m - 1 \right\rparen } / \mathopen{}\mathclose{ \left\lparen
m - i \right\rparen } \end{math}, with
infinity at a zero
denominator.
Interpolating \begin{math}U^{\prime}\end{math} and
\begin{math}B^{\prime}\end{math} between supremum and \begin{math} H^{ m - 1 } \end{math} gives
powers \begin{math} \mathopen{}\mathclose{ \left\lparen i - 1 \right\rparen } /
\mathopen{}\mathclose{ \left\lparen m - 1 \right\rparen } \end{math} and
\begin{math} \mathopen{}\mathclose{ \left\lparen m - i \right\rparen } / \mathopen{}\mathclose{ \left\lparen m
- 1 \right\rparen } \end{math} of the highest norm,
respectively.
Thus each product costs at most \begin{math} CD \mathopen{}\mathclose{ \left\lparen 1 +
\mathopen{}\mathclose{ \left\lVert B^{ \mathopen{}\mathclose{ \left\lparen m
\right\rparen } } \right\rVert }_{ 2, I^{*} } \right\rparen } \end{math}. Since
\begin{math} P_{m} = y^{m} B^{ \mathopen{}\mathclose{ \left\lparen m \right\rparen } }/B \end{math}, this proves
\eqref{mat:micro-energy}.
\end{proof}

We specify weights for summing \eqref{mat:micro-energy}.
For fixed
\begin{math} \gamma_{1}, B_{1} > 0 \end{math} take
\begin{equation*}
  W_{0} = \mathopen{}\mathclose{ \left\lparen L_{x}/L_{\rho} \right\rparen }^{ - \gamma_{1} }, \qquad
  \Phi = \int_{x}^{\rho} \widehat{m} \mathopen{}\mathclose{ \left\lparen z \right\rparen } \,\frac{dz}{zL_{z}}, \qquad
  W_{1} = \exp \mathopen{}\mathclose{ \left\lbrace - B_{1} \mathopen{}\mathclose{ \left\lparen \log L_{c}
    \right\rparen }^{2} \Phi \right\rbrace }.
\end{equation*}
Since \begin{math} - u_{g}/x \sim L_{x} \end{math} and \begin{math} \mathopen{}\mathclose{ \left\lvert
\rho^{\prime}/\rho \right\rvert } = O \mathopen{}\mathclose{ \left\lparen h \right\rparen } \end{math}, we have
\begin{equation}
  \label{mat:micro-coefficient}
  \mathcal{D} \log \mathopen{}\mathclose{ \left\lparen W_{0} W_{1} \right\rparen }
  \leq - c \gamma_{1} - cB_{1} \widehat{m} \mathopen{}\mathclose{ \left\lparen x \right\rparen }
    \mathopen{}\mathclose{ \left\lparen \log L_{c}
    \right\rparen }^{2} + o
  \mathopen{}\mathclose{ \left\lparen 1 \right\rparen },
  \qquad W_{1}^{ \pm1 } = 1 + o \mathopen{}\mathclose{ \left\lparen 1 \right\rparen }.
\end{equation}
Indeed \begin{math} \Phi \leq C \widehat{m} \mathopen{}\mathclose{ \left\lparen x \right\rparen } /L_{x}
\end{math}, \begin{math} \partial_{
\log r_{c} } \Phi = \mathopen{}\mathclose{ \left\lparen 1 + c_{0} \right\rparen } \Phi \end{math} and
\begin{equation*}
  \mathcal{D} \Phi = - \frac{u_{g}}{x L_{x}} \widehat{m} \mathopen{}\mathclose{ \left\lparen x \right\rparen }
  + \mathopen{}\mathclose{ \left\lparen 1 + c_{0} \right\rparen } \frac{r_{c}^{\prime}}{r_{c}} \Phi
  + \frac{\rho^{\prime}}{\rho L_{\rho}} \widehat{m} \mathopen{}\mathclose{ \left\lparen \rho \right\rparen }.
\end{equation*}
For \begin{math} L_{x} \geq L_{c}/2 \end{math} the motion of \begin{math}r_{c}\end{math} costs
\begin{math} C \epsilon_{\mathrm{clk}} \widehat{m} \mathopen{}\mathclose{ \left\lparen x \right\rparen } \end{math} by
\eqref{angular:clock}, for \begin{math} L_{x} < L_{c}/2 \end{math} the bound \begin{math} \widehat{m}
\mathopen{}\mathclose{ \left\lparen x \right\rparen } \leq e^{ - \mathopen{}\mathclose{ \left\lparen 1 + c_{0}
\right\rparen } L_{c}/2 } \end{math}
absorbs it, and the
moving upper limit costs \begin{math} O \mathopen{}\mathclose{ \left\lparen h \widehat{m}
\mathopen{}\mathclose{ \left\lparen \rho \right\rparen }
/L_{\rho} \right\rparen } \end{math}.
On fixed enlargements the ratio of the largest to the smallest weight tends to one, since
\begin{math} L_{x} \geq L_{\rho} \to \infty \end{math}.

\subsubsection{Velocity decomposition on the upper graphs}
On the upper branch we separate the nearly linear velocity due to distant
heights from the singular integral at comparable heights.
We extend the chart to
\begin{math} 8 \rho \end{math}, with \begin{math}\gamma\end{math} fixed small and \begin{math} L_{ 8 \rho }
  \sim L_{\rho} \end{math}, and put
\begin{equation*}
  M_{j} \mathopen{}\mathclose{ \left\lparen \tau, Y \right\rparen } = \sum_{ i = f, F } \sum_{ \ell = 0 }^{ j + 1 }
  \mathopen{}\mathclose{ \left\lVert \mathopen{}\mathclose{ \left\lparen S \partial_{S} \right\rparen }^{\ell}
    \frac{g_{i} \mathopen{}\mathclose{ \left\lparen \tau, S
    \right\rparen } }{S}
  \right\rVert }_{ L^{2} \mathopen{}\mathclose{ \left\lparen \mathopen{}\mathclose{ \left\lparen Y/2, 2Y
    \right\rparen }, \,dS/S \right\rparen } },
    \qquad j = 1, 2, 3,
\end{equation*}
and \begin{math} m = \sup_{i} \mathopen{}\mathclose{ \left\lparen \mathopen{}\mathclose{ \left\lvert g_{i}
\right\rvert } /Y + \mathopen{}\mathclose{ \left\lvert
g_{i}^{\prime} \right\rvert } \right\rparen } \end{math} on this chart.
With a smooth height cutoff
\begin{math}\zeta\end{math}, let
\begin{equation*}
  U_{g} \mathopen{}\mathclose{ \left\lparen P \right\rparen } = \int \zeta \mathopen{}\mathclose{ \left\lparen
    S \right\rparen } \int_{ - a }^{ g_{f}
    \mathopen{}\mathclose{ \left\lparen S \right\rparen } } K
  \mathopen{}\mathclose{ \left\lparen P, \mathopen{}\mathclose{ \left\lparen Z, S \right\rparen }
    \right\rparen } \,dZ\,dS.
\end{equation*}
For \begin{math} \chi = 0 \end{math} on \begin{math} \mathopen{}\mathclose{ \left\lbrack 0, 2 \right\rbrack
} \end{math},
\begin{math} \chi = 1 \end{math} on \begin{math} \mathopen{}\mathclose{ \left\lbrack 4, \infty
\right\rparen } \end{math}, put
\begin{align}
  A_{g} \mathopen{}\mathclose{ \left\lparen Y \right\rparen } & = \int \zeta
    \mathopen{}\mathclose{ \left\lparen S \right\rparen } \chi \mathopen{}\mathclose{ \left\lparen S/Y
    \right\rparen }
  \int_{ - a }^{ g_{f} \mathopen{}\mathclose{ \left\lparen S \right\rparen } } D_{P} K
    \mathopen{}\mathclose{ \left\lparen 0, \mathopen{}\mathclose{ \left\lparen Z, S
    \right\rparen } \right\rparen } \,dZ\,dS,
  \label{upper:affine}\\
  R_{g} \mathopen{}\mathclose{ \left\lparen P;Y \right\rparen } & = U_{g} \mathopen{}\mathclose{ \left\lparen
    P \right\rparen } - U_{g} \mathopen{}\mathclose{ \left\lparen 0
    \right\rparen } - A_{g}
  \mathopen{}\mathclose{ \left\lparen Y \right\rparen } P, \label{upper:residual}
\end{align}
where \begin{math} A_{g} \mathopen{}\mathclose{ \left\lparen Y \right\rparen } = \operatorname{diag}
\mathopen{}\mathclose{ \left\lparen - \alpha_{g}
\mathopen{}\mathclose{ \left\lparen Y
\right\rparen }, \alpha_{g} \mathopen{}\mathclose{ \left\lparen Y \right\rparen } \right\rparen } \end{math} with
\begin{equation*}
  \alpha_{g} \mathopen{}\mathclose{ \left\lparen Y \right\rparen } = \frac{1}{\pi} \int \zeta
    \mathopen{}\mathclose{ \left\lparen S \right\rparen } \chi
    \mathopen{}\mathclose{ \left\lparen S/Y \right\rparen }
  \mathopen{}\mathclose{ \left\lparen \frac{S}{g_{f} \mathopen{}\mathclose{ \left\lparen S \right\rparen }^{2}
    + S^{2}} - \frac{S}{a^{2} + S^{2}}
    \right\rparen } \,dS.
\end{equation*}
Keeping \begin{math}P\end{math} fixed, we first vary the source and then integrate along \begin{math}
\theta g_{f} \end{math}.
With \begin{math} q_{f} \mathopen{}\mathclose{ \left\lparen S \right\rparen } =
g_{f} \mathopen{}\mathclose{ \left\lparen S
\right\rparen } /S \end{math} this gives
\begin{align}
  D_{g} R_{g} \mathopen{}\mathclose{ \left\lparen P;Y \right\rparen } \mathopen{}\mathclose{ \left\lbrack
    \eta_{f} \right\rbrack }
  & = \int \zeta \mathopen{}\mathclose{ \left\lparen S \right\rparen } \mathcal{K}
    \mathopen{}\mathclose{ \left\lparen P, Y;g_{f} \mathopen{}\mathclose{ \left\lparen S
    \right\rparen }, S \right\rparen } \eta_{f}
  \mathopen{}\mathclose{ \left\lparen S \right\rparen } \,dS,
  \label{upper:variation}\\
  \frac{R_{g} \mathopen{}\mathclose{ \left\lparen P;Y \right\rparen } - R_{0}
    \mathopen{}\mathclose{ \left\lparen P;Y \right\rparen } }{Y}
  & = \int_{0}^{1} \int \zeta \mathopen{}\mathclose{ \left\lparen S \right\rparen } \frac{S^{2}}{Y}
  \mathcal{K} \mathopen{}\mathclose{ \left\lparen P, Y;\theta g_{f} \mathopen{}\mathclose{ \left\lparen S
    \right\rparen }, S \right\rparen } q_{f}
    \mathopen{}\mathclose{ \left\lparen S \right\rparen }
  \,\frac{dS}{S}\,d \theta.
  \label{upper:nonlinear}
\end{align}

We estimate the part away from the observation point first.
In the local part we must keep track of the
fourth derivative, which enters linearly.

\begin{lemma}\label{lem:uppershells}
\textup{(i)} Let \begin{math} \mathopen{}\mathclose{ \left\lvert X \right\rvert } \leq mY \end{math} and
\begin{math} \mathopen{}\mathclose{ \left\lvert Z \right\rvert } \leq mS \end{math}, with \begin{math} S <
Y/4 \end{math}
or \begin{math} S > 4Y \end{math}.
The kernel \begin{math}\mathcal{K}\end{math} obtained by
subtracting the constant and linear terms satisfies \eqref{upper:kernel} under any fixed number of
scaled source and target derivatives.
For the ring kernel with the metric frozen at the front, the
coefficient of \begin{math} \mathopen{}\mathclose{ \left\lparen - x, Y \right\rparen } \end{math} is
\begin{math} \kappa_{\mathrm{f}}
L_{Y} + O \mathopen{}\mathclose{ \left\lparen \log^{2} L_{Y} \right\rparen } \end{math}.
In the planar
integral the linear part is
\begin{math} A_{g} \mathopen{}\mathclose{ \left\lparen Y \right\rparen } P = \alpha_{g}
\mathopen{}\mathclose{ \left\lparen Y \right\rparen }
\mathopen{}\mathclose{ \left\lparen - x, Y \right\rparen } \end{math},
as in \eqref{upper:affine}.

\textup{(ii)} On a rescaled upper chart, after subtracting \begin{math} A_{g} \mathopen{}\mathclose{ \left\lparen Y
\right\rparen } P \end{math}, the
coefficient of the first derivative is bounded by
\begin{equation}
  \label{mat:upper-log}
  C \mathopen{}\mathclose{ \left\lbrace 1 + m \log \mathopen{}\mathclose{ \left\lparen e + M_{1}
    \right\rparen } \right\rbrace }.
\end{equation}
In estimates through order four, the highest source derivative enters linearly, including for the
exterior trace on the comparison graph up to coincidence.
Localizing via nonincreasing cutoffs
\begin{math} \chi_{1}, \chi_{2}, \chi_{3} \end{math} (equal to \begin{math}1\end{math} up to
\begin{math} 6 \rho, 4 \rho, 2 \rho \end{math} and \begin{math}0\end{math} beyond
\begin{math} 8 \rho, 5 \rho, 3 \rho \end{math}) requires at most one fewer derivative on the
surrounding interval.
\end{lemma}
\begin{proof}
Lemma~\ref{prelim:shells}(ii) gives \eqref{upper:kernel}.
For \eqref{upper:affine} we compare with a
quarter-plane.
The error is at most \begin{math} C \int_{ 2Y }^{ Y_{*} } \mathopen{}\mathclose{ \left\lvert
q_{f} \mathopen{}\mathclose{ \left\lparen S
\right\rparen } \right\rvert }^{2}/\mathopen{}\mathclose{ \left\lparen 1 + \mathopen{}\mathclose{ \left\lvert
q_{f} \mathopen{}\mathclose{ \left\lparen S \right\rparen } \right\rvert }^{2} \right\rparen } \,dS/S = O
\mathopen{}\mathclose{ \left\lparen \log^{2} L_{Y} \right\rparen } \end{math}. Logarithmic
derivatives of positive order fall on \begin{math} \chi \mathopen{}\mathclose{ \left\lparen S/Y
\right\rparen } \end{math} and are
bounded.

The a priori polynomial bounds give \begin{math} m \log \mathopen{}\mathclose{ \left\lparen e + M_{1}
\right\rparen } = o \mathopen{}\mathclose{ \left\lparen L_{Y}
\right\rparen } \end{math}, and integrating by parts in the Cauchy integral moves tangential derivatives
onto the source so that the fourth derivative enters linearly at comparable heights.
In unit height coordinates \begin{math} \gamma_{i} \mathopen{}\mathclose{ \left\lparen y \right\rparen } =
g_{i} \mathopen{}\mathclose{ \left\lparen y
\right\rparen } + iy \end{math}
and \begin{math} \gamma_{f} \mathopen{}\mathclose{ \left\lparen s \right\rparen } = g_{f}
\mathopen{}\mathclose{ \left\lparen s \right\rparen } + is
\end{math}, we have
\begin{math} \mathopen{}\mathclose{ \left\lparen U_{g}^{x} \right\rparen }_{X} - i
\mathopen{}\mathclose{ \left\lparen U_{g}^{Y} \right\rparen }_{X} =
\frac{i}{2 \pi}
\mathopen{}\mathclose{ \left\lparen C_{ if } 1 - \widetilde{C}_{ if } 1 \right\rparen } + \text{smooth}
\end{math}, with the remaining
entries determined by divergence and curl.
For \begin{math} C_{ if } 1 \end{math}, the tangent
density in Lemma~\ref{prelim:cauchy}(ii) is
\begin{math} 1/ \mathopen{}\mathclose{ \left\lparen i + g_{f}^{\prime} \right\rparen } \end{math}, whose
difference from
\begin{math}1/i\end{math} has supremum \begin{math}Cm\end{math} and
\begin{math}C^{\alpha}\end{math} seminorm \begin{math}CM_{1}\end{math} by the rescaled
\begin{math}H^{2}\end{math} bound (and similarly for the reflected branch), producing
\eqref{mat:upper-log}.

\smallskip
The derivative transfer in Lemma~\ref{prelim:cauchy}(i) places the fourth source derivative in
\begin{math}L^{2}\end{math}, uniformly up to exterior coincidence, while lower products satisfy
the interpolated \begin{math}L^{p}\end{math} bounds of Lemma~\ref{front:cauchy}.
Using the same
cutoff on both graphs so that it commutes with the jump, Lemma~\ref{prelim:cauchy}(iii) estimates
the cutoff error by one fewer derivative on the larger interval (as in \eqref{lsi:weakcomm} and
Section~\ref{nsl:section}).
By Remark~\ref{rem:ring-lift}, these bounds hold for the axisymmetric
kernel through order four, with metric errors \begin{math} O \mathopen{}\mathclose{ \left\lparen hY
\right\rparen } \end{math} locally
and \begin{math} O \mathopen{}\mathclose{ \left\lparen hS \right\rparen } \end{math} on shell
\begin{math}S\end{math} after freezing
the coefficients.
\end{proof}

\subsubsection{Joining the lower and upper estimates}
We compare the derivatives on the two branches where the horizontal and
vertical distances are of the same order.

On the sector \begin{math} \eta < Y/x < \eta^{-1} \end{math} in units
\begin{math} r = r_{c} \end{math} (\begin{math} L = L_{c} \end{math}), the graph
\begin{math}G\end{math} has uniform chord bounds and \begin{math} \mathopen{}\mathclose{ \left\lVert G \right\rVert }_{
W^{ 1, \infty } } \leq C_{\eta} \end{math}.
Applying Lemma~\ref{prelim:cauchy}(i)--(ii) (with
\begin{math} m \sim 1 \end{math} and
\begin{math} M_{1} \sim \mathopen{}\mathclose{ \left\lVert G \right\rVert }_{ H^{2} } \end{math}) shows that for
\begin{math} 2 \leq k \leq 4 \end{math} the local self-field contributes to the half-energy at
most
\begin{equation}
  \label{material:turn-tame}
  C_{\eta} \mathopen{}\mathclose{ \left\lbrace 1 + \log \mathopen{}\mathclose{ \left\lparen e +
    \mathopen{}\mathclose{ \left\lVert G \right\rVert }_{ H^{2} } \right\rparen }
    \right\rbrace }
  \mathopen{}\mathclose{ \left\lVert G \right\rVert }_{ H^{k} }^{2}
  + P_{ k, \eta } \mathopen{}\mathclose{ \left\lparen 1 + \mathopen{}\mathclose{ \left\lVert G
    \right\rVert }_{ H^{ k - 1 } } \right\rparen }.
\end{equation}
The point is to prevent the logarithm in \eqref{material:turn-tame} from producing
a loss of a power of \begin{math}r_{c}\end{math}.

\begin{lemma}\label{front:joined}
On fixed enlarged charts in the front transition region, \begin{math} \mathopen{}\mathclose{ \left\lVert G
\right\rVert }_{
H^{m} } \leq CL_{c}^{ N_{m} } \end{math} for \begin{math} 2 \leq m \leq 4 \end{math}.
The outgoing
squared top-derivative flux at each transverse fixed-angle section is
\begin{math} O \mathopen{}\mathclose{ \left\lparen L_{c}^{ N_{m}^{\prime} } \right\rparen } \end{math} on
unit time intervals, with
degrees independent of \begin{math}r_{c}\end{math} and of the a priori derivative bound.

\smallskip
For the comparison graph in the source-free box of Lemma~\ref{angular:lemma}, the four logarithmic
derivatives of \begin{math}g_{F}/Y\end{math} are damped at rate
\begin{math} 2 \lambda_{c} \end{math}, \begin{math} \lambda_{c} \sim L_{c} \end{math}. Their
top-order flux through \begin{math} Y = cr_{c} \end{math} is
\begin{math} O \mathopen{}\mathclose{ \left\lparen L_{c} \right\rparen } \end{math} on unit time intervals.
\end{lemma}
\begin{proof}
\emph{The comparison graph.} In the source-free box \begin{math} 0 < Y < cr_{c} \end{math}, the
velocity is \begin{math} V = \mathopen{}\mathclose{ \left\lparen - \lambda_{c} x,
\mathopen{}\mathclose{ \left\lparen \lambda_{c} + \beta
\right\rparen } Y \right\rparen } +
R \end{math} with \begin{math} \mathopen{}\mathclose{ \left\lvert \nabla^{j} R \right\rvert } \leq C_{j}
r_{c}^{ 1 - j } \end{math}
(\begin{math} 2 \leq j \leq 5 \end{math}), so the first four
\begin{math} \mathopen{}\mathclose{ \left\lparen \mathsf{D}_{Y}, \partial_{q} \right\rparen } \end{math} derivatives of
\begin{math} R \mathopen{}\mathclose{ \left\lparen Yq, Y \right\rparen } /Y \end{math} are
\begin{math} O_{c} \mathopen{}\mathclose{ \left\lparen Y/r_{c} \right\rparen } \end{math}. Applying
\begin{math}\mathsf{D}_{Y}^{j}\end{math} (\begin{math} j \leq 4 \end{math}) to the transport
equation for \begin{math} q = g_{F}/Y \end{math} gives the damping coefficient
\begin{math} - 2 \lambda_{c} \end{math} at each order, and the remaining terms are bounded
inductively (absorbing \begin{math} O_{c} \mathopen{}\mathclose{ \left\lparen Y/r_{c} \right\rparen }
\mathopen{}\mathclose{ \left\lvert \mathsf{D}_{Y} q
\right\rvert }^{2} \end{math} at \begin{math} j = 1 \end{math}).
Integrating across
\begin{math} Y = cr_{c} \end{math} bounds the top-order flux by \begin{math}CL_{c}\end{math} on
unit time intervals.

\emph{A common energy.} For \begin{math} 2 \leq m \leq 4 \end{math} let
\begin{math}E_{m}\end{math} be the sum of the weighted squared \begin{math}L^{2}\end{math}
norms of
\begin{equation*}
  P_{m} \quad \mathopen{}\mathclose{ \left\lparen dx/x \right\rparen }, \qquad G^{
    \mathopen{}\mathclose{ \left\lparen m \right\rparen } } \quad
    \mathopen{}\mathclose{ \left\lparen dy \right\rparen }, \qquad
  \mathopen{}\mathclose{ \left\lparen Y \partial_{Y} \right\rparen }^{m} \mathopen{}\mathclose{ \left\lparen
    g_{i}/Y \right\rparen } \quad \mathopen{}\mathclose{ \left\lparen
    dY/Y \right\rparen }, \quad i = f, F,
\end{equation*}
where \begin{math}G\end{math} is the graph in either projection in the divided turn coordinates,
with the provisional slope bounds and chord constants of the turn charts (preserved by
Lemma~\ref{lem:turnradius}).
The weights are \begin{math} W_{0} W_{1} \end{math} on the lower
branch and \begin{math} w = \mathopen{}\mathclose{ \left\lparen L/L_{\rho} \right\rparen }^{ - \gamma_{1} } \end{math},
\begin{math} L = L_{c} \end{math}, on the turn and upper graphs; their ratios tend to one on fixed
multiples of \begin{math} r = r_{c} \end{math}, and \begin{math} \partial_{\tau} \log w = O
\mathopen{}\mathclose{ \left\lparen
\gamma_{1} \mathopen{}\mathclose{ \left\lparen
\epsilon_{\mathrm{clk}} + h \right\rparen } \right\rparen } \end{math}.
We use the upper cutoffs
\begin{math} \chi_{ m - 1 } \end{math} of Lemma~\ref{lem:uppershells}(ii) and multiply all weights by
\begin{math} V_{*} = \exp \mathopen{}\mathclose{ \left\lbrace - A_{\mathrm{t}} \Theta
\mathopen{}\mathclose{ \left\lparen \log \mathopen{}\mathclose{ \left\lparen Y/r
\right\rparen } \right\rparen }
\right\rbrace } \end{math}, where \begin{math}\Theta\end{math} is nondecreasing, constant off a fixed
interval, zero at its lower end and \begin{math} \Theta^{\prime} = 1 \end{math} on the turn and
the enlarged joins.
By Lemma~\ref{lem:uppershells} the leading vertical derivative there is
\begin{math} \kappa_{\mathrm{f}} L + O \mathopen{}\mathclose{ \left\lparen \log^{2} L \right\rparen } \end{math}. Hence
\eqref{angular:clock} gives \begin{math} \mathcal{D} \log \mathopen{}\mathclose{ \left\lparen Y/r
\right\rparen } \geq cL \end{math}
and \begin{math} - \mathcal{D} \log V_{*} \geq cA_{\mathrm{t}} L \end{math}.

\emph{The energy identity on the overlapping graphs.} At the entrance to the lower branch take a
cutoff equal to one on \begin{math} x \leq 7 \rho/8 \end{math} and zero on
\begin{math} x \geq 15 \rho/16 \end{math}.
Its derivative is supported on intervals whose
enlargements lie in \begin{math} \mathopen{}\mathclose{ \left\lparen 3 \rho/4, \rho \right\rparen } \end{math}. There
\begin{math} \ell \sim \rho \end{math}, \begin{math} dx/x \sim L_{h}\,dm \end{math} and
\begin{math} P_{m} = \mathopen{}\mathclose{ \left\lparen - x/\ell \right\rparen }^{m} \theta_{m} \end{math}.
The material derivative of
the cutoff is \begin{math} O \mathopen{}\mathclose{ \left\lparen L_{h} \right\rparen } \end{math}, so
Lemma~\ref{lem:gapenergy} bounds
the contribution by a polynomial in \begin{math}L_{h}\end{math}.

Between this region and the turn we sum \eqref{mat:micro-energy} over at most
\begin{math}CL\end{math} intervals in \begin{math} \log x \end{math} with bounded overlap. With
\begin{math} W = W_{0} W_{1} \end{math} and
\begin{math} D = 1 + C_{K} \widehat{m} \log L \end{math} the resulting bound is
\begin{equation*}
  C \int W^{2} D \mathopen{}\mathclose{ \left\lvert P_{m} \right\rvert }^{2}\,\frac{dx}{x} + C_{K}
    \mathopen{}\mathclose{ \left\lparen 1 + L \right\rparen }^{2}.
\end{equation*}
Here \begin{math}C\end{math} is independent of \begin{math} \gamma_{1}, B_{1}, K \end{math}.
Choose \begin{math}\gamma_{1}\end{math} larger than this constant in
\eqref{mat:micro-coefficient}.

On the overlaps at the turn the sum of the squares of the cutoffs is one.
Differentiating the
cutoffs along the flow costs \begin{math}CL\end{math}.
Under a change of projection the top
derivative is multiplied by a bounded function of the slope.
By one-dimensional interpolation the
remaining products cost a small multiple of \begin{math} \mathopen{}\mathclose{ \left\lVert G^{
\mathopen{}\mathclose{ \left\lparen m \right\rparen } }
\right\rVert }_{2} \end{math} plus a polynomial in
\begin{math} 1 + \mathopen{}\mathclose{ \left\lVert G \right\rVert }_{ H^{ m - 1 } } \end{math}.
Choose the small
multiple after fixing \begin{math}A_{\mathrm{t}}\end{math}.
Since \begin{math}V_{*}\end{math}
has the same value in each chart, the coefficient of \begin{math}L\end{math} is independent of
\begin{math}A_{\mathrm{t}}\end{math}.

Consider two neighboring charts.
On enlarged subarcs with a common projection
we apply Lemma~\ref{prelim:cauchy}(i) and interpolate as in
\eqref{mat:conormal-row}.
For adjacent arcs take \begin{math} u, v \end{math} to be the distances
from the join.
The kernel is bounded by \begin{math} C/\mathopen{}\mathclose{ \left\lparen u + v
\right\rparen } \end{math}. To
see that the bound
in \begin{math}L^{2}\end{math} is independent of the two lengths, we use
\begin{equation*}
  \int_{0}^{\infty} \frac{v^{ -1/2 }}{u + v}\,dv
  = u^{ -1/2 }\int_{0}^{\infty} \frac{t^{ -1/2 }}{1 + t}\,dt
  = \pi u^{ -1/2 }
\end{equation*}
and the same identity with \begin{math}u\end{math} and \begin{math}v\end{math} interchanged. Schur's test gives
Hilbert's inequality.
By \eqref{material:turn-tame} and
Lemma~\ref{front:cauchy}, the resulting bound is
\begin{math} C_{A_{\mathrm{t}}, K} \mathopen{}\mathclose{ \left\lparen 1 + \log^{2}L \right\rparen }
\end{math} times the top
energy, up to lower
order terms.
For separated heights we use Lemma~\ref{lem:uppershells}.
For the separated lower strip, reflection gives
\begin{equation*}
  C_{j} \int_{ Cr }^{\rho} b \mathopen{}\mathclose{ \left\lparen z \right\rparen }^{2} \max
    \mathopen{}\mathclose{ \left\lparen Y, z \right\rparen }^{ -
    2 - j }\,dz \leq C_{j}
  r^{2} Y^{ - 1 - j }.
\end{equation*}
On the upper charts away from the joins the highest coefficient is \begin{math} O
\mathopen{}\mathclose{ \left\lparen 1 +
\log^{2} L_{Y} + D_{1} \log L_{Y} \right\rparen } \end{math} by Lemma~\ref{lem:uppershells}(ii) under the
provisional bound \begin{math} M_{1} \leq CL_{Y}^{ D_{1} } \end{math}, which is absorbed by the
damping \begin{math}cL_{Y}\end{math} of Lemma~\ref{lem:uppergraphs}, and the cutoff commutator
uses one fewer derivative on the preceding cutoff.

Fix \begin{math}A_{\mathrm{t}}\end{math} large for the \begin{math}CL\end{math} terms.
On the
finitely many lower cells meeting the variation of \begin{math}V_{*}\end{math} we have
\begin{math} \widehat{m} \geq c_{ A_{\mathrm{t}} } > 0 \end{math}, since
\begin{math} b/r \gtrsim 1 \end{math} there while
\begin{math} b/r \lesssim \mathopen{}\mathclose{ \left\lparen r/x \right\rparen }^{ c_{0} } \end{math}.
Then choose
\begin{math}B_{1}\end{math} large after \begin{math} A_{\mathrm{t}}, K \end{math} to cover the
remaining \begin{math} \widehat{m} \log L \end{math} terms, and use \begin{math} C_{
A_{\mathrm{t}}, K } \mathopen{}\mathclose{ \left\lparen 1 + \log^{2} L \right\rparen } = o
\mathopen{}\mathclose{ \left\lparen L \right\rparen } \end{math} for large
\begin{math}\tau_{0}\end{math}. As
\begin{math} W_{0} \geq \mathopen{}\mathclose{ \left\lparen L_{\rho}/L \right\rparen }^{ \gamma_{1} } \end{math},
\begin{math} W_{1} \sim 1 \end{math} and \begin{math} \inf V_{*} > 0 \end{math}, converting to
unweighted lower-order norms costs a fixed power of \begin{math}L\end{math}.
We obtain
\begin{equation}
  \label{material:turn-energy}
  E_{m}^{\prime} + cE_{m} \leq \mathcal{P}_{m} \mathopen{}\mathclose{ \left\lparen L, 1 + E_{2}, \ldots, 1 +
    E_{ m - 1 } \right\rparen } +
  J_{m} \mathopen{}\mathclose{ \left\lparen \tau \right\rparen },
  \qquad 2 \leq m \leq 4,
\end{equation}
where \begin{math}\mathcal{P}_{m}\end{math} is a polynomial whose degree is independent of
\begin{math}K\end{math} and \begin{math}J_{m}\end{math} is the comparison flux through
\begin{math} Y = cr_{c} \end{math}, whose unit-time integral is bounded by a fixed power of
\begin{math}L_{c}\end{math}; the lower entrance is included in
\begin{math}\mathcal{P}_{m}\end{math}.

\smallskip
We start with \begin{math} m = 2 \end{math}.
Once the lower derivatives have been estimated,
integration of \eqref{material:turn-energy} gives
\begin{equation*}
  E_{m} \mathopen{}\mathclose{ \left\lparen \tau \right\rparen } \leq e^{ - c
    \mathopen{}\mathclose{ \left\lparen \tau - \tau_{0} \right\rparen } } E_{m}
    \mathopen{}\mathclose{ \left\lparen \tau_{0} \right\rparen }
  + \int_{ \tau_{0} }^{\tau} e^{ - c \mathopen{}\mathclose{ \left\lparen \tau - s \right\rparen } }
  \mathopen{}\mathclose{ \left\lbrack C \mathopen{}\mathclose{ \left\lparen 1 + L_{c}
    \mathopen{}\mathclose{ \left\lparen s \right\rparen } \right\rparen }^{ d_{m} } + J_{m}
    \mathopen{}\mathclose{ \left\lparen s \right\rparen } \right\rbrack } \,ds.
\end{equation*}
By \eqref{angular:clock}, \begin{math} L_{c} \mathopen{}\mathclose{ \left\lparen s \right\rparen } \leq L_{c}
\mathopen{}\mathclose{ \left\lparen \tau
\right\rparen } e^{
\epsilon_{\mathrm{clk}} \mathopen{}\mathclose{ \left\lparen \tau - s \right\rparen } } \end{math} for
\begin{math} s \leq \tau \end{math}. A term of degree \begin{math}d\end{math} in
\begin{math} L_{c} \mathopen{}\mathclose{ \left\lparen s \right\rparen } \end{math} thus contributes at most
\begin{equation*}
  C \mathopen{}\mathclose{ \left\lparen 1 + L_{c} \mathopen{}\mathclose{ \left\lparen \tau \right\rparen }
    \right\rparen }^{d}
  \int_{0}^{\infty} e^{ - \mathopen{}\mathclose{ \left\lparen c - d \epsilon_{\mathrm{clk}} \right\rparen } u }\,du.
\end{equation*}
There are only finitely many degrees in the induction, and we choose
\begin{math}\epsilon_{\mathrm{clk}}\end{math} so that
\begin{math} d \epsilon_{\mathrm{clk}} < c/2 \end{math} for all of them.
The initial norms satisfy
polynomial bounds by the estimates following \eqref{mat:seed} and the
\begin{math} O \mathopen{}\mathclose{ \left\lparen L_{c} \right\rparen } \end{math} logarithmic length.
Removing the weights costs a
fixed power of \begin{math}L_{c}\end{math}.
Since \begin{math} k = - xb_{x}/b \end{math}, the bound of order
four on each rescaled cell gives a polynomial bound for
\begin{math} \mathsf{D}_{x}^{3} k \end{math} in \begin{math} L^{2} \mathopen{}\mathclose{ \left\lparen dx/x
\right\rparen }
\end{math}.
Sobolev embedding in \begin{math} \log x \end{math}
gives the corresponding supremum bounds through \begin{math} \mathsf{D}_{x}^{2} k \end{math}.

For the flux through a section of fixed angle, multiply the identity by a cutoff vanishing
upstream and equal to one at the section.
The estimates on both adjacent graphs apply.
The leading
part of the velocity and \eqref{angular:clock} give a positive speed relative to the section.
Lemma~\ref{continuation:lemma} justifies the identity for \begin{math}H^{4}\end{math} contours.
\end{proof}

Above the turn the upper graphs satisfy the following derivative bounds.
\begin{lemma}\label{lem:uppergraphs}
On the upper graph charts with centers \begin{math} Y \leq \rho \end{math}, continued into the
front transition region at their lower end, there exist fixed degrees
\begin{math}D_{j}\end{math} such that
\begin{equation}
  \label{mat:upper-local}
  M_{j} \mathopen{}\mathclose{ \left\lparen \tau, Y \right\rparen } \leq C_{j} L_{Y}^{ D_{j} },
  \qquad j = 1, 2, 3,
\end{equation}
with constants and degrees independent of the a priori derivative bound and of the exponent
\begin{math}q\end{math} in the lower-branch estimate.
For the chosen upper exit angle, the
tangent stays within its prescribed slope bound.
\end{lemma}
\begin{proof}
The damping comes from the principal field \begin{math} \mathopen{}\mathclose{ \left\lparen -
\mathopen{}\mathclose{ \left\lparen a - a_{L}
\right\rparen } x, aY \right\rparen } \end{math}, where \begin{math} a = \kappa_{\mathrm{f}}
\mathopen{}\mathclose{ \left\lparen
\tau \right\rparen } L_{Y} \end{math}.
In fact \begin{math} \mathcal{D} \mathopen{}\mathclose{ \left\lparen g_{i}/Y
\right\rparen } = - \mathopen{}\mathclose{ \left\lparen 2a - a_{L} \right\rparen } g_{i}/Y \end{math} and \begin{math}
\mathopen{}\mathclose{ \left\lbrack \mathcal{D}, \mathsf{D}_{Y} \right\rbrack } = a_{L} \mathsf{D}_{Y} \end{math} with
\begin{math} \mathsf{D}_{Y} = Y \partial_{Y} \end{math}.
In the energy inequality with measure
\begin{math}dY/Y\end{math} we therefore have a damping coefficient \begin{math} \geq cL_{Y} \end{math}.
We take \begin{math}D_{1}\end{math} larger than the degrees of the source and inflow bounds and choose
\begin{math} D_{2}, D_{3} \end{math} in turn to cover the losses from lower derivatives.
Under the assumed
bound on the \begin{math} L_{Y}^{ - 2D_{j} } \end{math}-weighted energy we have \begin{math} M_{1} \leq
CL_{Y}^{ D_{1} } \end{math}, so \begin{math} \log \mathopen{}\mathclose{ \left\lparen e + M_{1}
\right\rparen } \leq C + D_{1}
\log L_{Y} = o \mathopen{}\mathclose{ \left\lparen L_{Y} \right\rparen } \end{math}.
The damping thus absorbs
\eqref{mat:upper-log} and the angular error \begin{math} O \mathopen{}\mathclose{ \left\lparen \log^{2}
L_{Y} \right\rparen }
\end{math}.

We add the estimates on the two curves using the nonincreasing cutoffs \begin{math}\chi_{j}\end{math} of
Lemma~\ref{lem:uppershells}(ii).
On the support \begin{math} c_{1} r_{c} < Y < c_{2} r_{c} \end{math} of
the inner cutoff, Lemma~\ref{front:joined} bounds the contribution from the front transition region by
\begin{math} CL_{c}^{ N - 2D_{j} } \end{math}, where \begin{math} 2D_{j} > N + 3 \end{math}. Using
Lemma~\ref{lem:uppershells} and \begin{math} \mathopen{}\mathclose{ \left\lparen r_{c}/Y
\right\rparen }^{\theta} L_{c}^{n} \leq
C_{ n, \theta } L_{Y}^{n} \end{math} we obtain
\begin{align*}
  &\frac{d}{d \tau} \sum_{ i = f, F } \sum_{ \ell = 0 }^{ j + 1 }
    \int_{\mathrm{upper}} \chi_{j}^{2} L_{Y}^{ -2D_{j} }
  \mathopen{}\mathclose{ \left\lvert \mathsf{D}_{Y}^{\ell} \mathopen{}\mathclose{ \left\lparen g_{i}/Y
    \right\rparen } \right\rvert }^{2}\,\frac{dY}{Y}\\
  &\quad + c \sum_{ i = f, F } \sum_{ \ell = 0 }^{ j + 1 }
    \int_{\mathrm{upper}} \chi_{j}^{2} L_{Y}^{ 1 - 2D_{j} }
    \mathopen{}\mathclose{ \left\lvert \mathsf{D}_{Y}^{\ell} \mathopen{}\mathclose{ \left\lparen g_{i}/Y
      \right\rparen } \right\rvert }^{2}\,\frac{dY}{Y}
    \leq C_{j} + \text{weighted incoming flux}.
\end{align*}
Because \begin{math} L_{Y} \geq cL_{\rho} \end{math}, integrating in time improves the a priori
bound and gives \eqref{mat:upper-local}.
The leading term
\begin{math} - 2 \kappa_{\mathrm{f}} L_{Y} g_{i}^{\prime} \end{math} dominates the
\begin{math} O \mathopen{}\mathclose{ \left\lparen \log^{2} L_{Y} \right\rparen } \end{math} errors,
strictly preserving
\begin{math} \mathopen{}\mathclose{ \left\lvert g_{i}^{\prime} \right\rvert } \leq m_{0} \end{math} and
\begin{math} \mathopen{}\mathclose{ \left\lvert g_{i} \right\rvert } /Y \leq m_{0} \end{math} (with the constant ring
metric absorbed into the affine coefficient of Lemma~\ref{lem:uppershells}) in the tangent
equation \begin{math} \mathcal{D} g_{i}^{\prime} = u_{Y} + \mathopen{}\mathclose{ \left\lparen u_{X} - v_{Y}
\right\rparen }
g_{i}^{\prime} - v_{X} \mathopen{}\mathclose{ \left\lparen g_{i}^{\prime} \right\rparen }^{2} \end{math}.
\end{proof}

\subsection{The lower tangent and the scale of the turn}

On \begin{math} Y = b \mathopen{}\mathclose{ \left\lparen \tau, x \right\rparen } \end{math} put \begin{math}
k = - xb_{x}/b \end{math}
and \begin{math} \theta = b/x \end{math}.
We use \eqref{angular:wall} to show that
\begin{math}k\end{math} stays close to one at
\begin{math} b \mathopen{}\mathclose{ \left\lparen \tau, r_{c} \right\rparen } = r_{c} \end{math}.
Differentiating this identity then
improves \begin{math} \mathopen{}\mathclose{ \left\lvert r_{c}^{\prime}/r_{c} \right\rvert } \leq
\epsilon_{\mathrm{clk}} L_{c} \end{math} in \eqref{angular:clock}.
We first estimate the error
\begin{math}R_{k}\end{math} in the equation for \begin{math}k\end{math}.

Let \begin{math} H = b \mathopen{}\mathclose{ \left\lparen \tau, x \right\rparen } \end{math}.
We suppose
\begin{math} c_{0} \leq k \leq k_{\max} \end{math} on the lower branch and let
\begin{math}K\end{math} be the exponent in its a priori derivative bound.
The correction away
from \begin{math} Y = 0 \end{math} of the comparison field is
\begin{math} O \mathopen{}\mathclose{ \left\lparen \theta \right\rparen } \end{math}, and the contribution
\begin{math} R_{ k, \Delta_{\mathrm{f}} } \end{math} of the localized gap
\begin{math}\Delta_{\mathrm{f}}\end{math} satisfies, for \begin{math} \nu = 1/4 \end{math},
\begin{align}
  \mathopen{}\mathclose{ \left\lvert R_{ k, \Delta_{\mathrm{f}} } \right\rvert } & \leq C
    \mathopen{}\mathclose{ \left\lbrace \theta^{\nu} L_{c}^{ CK } +
  r_{c}/x \right\rbrace },
  \label{mat:pointwise-thin}\\
  \mathopen{}\mathclose{ \left\lvert R_{ k, \Delta_{\mathrm{f}} } \right\rvert } & \leq C_{ K, k_{\max} }
    \mathopen{}\mathclose{ \left\lparen 1 + \log L_{c}
  \right\rparen }.\label{mat:pointwise-log}
\end{align}

The comparison density \begin{math}F_{\mathrm{loc}}\end{math} equals one in a half-box of size
comparable to \begin{math}x\end{math} about \begin{math} \mathopen{}\mathclose{ \left\lparen x, 0
\right\rparen } \end{math}.
Subtract the linear velocity at the wall.
The particular solution and the estimates for distant
sources in \eqref{mat:micro-energy} bound the remaining scaled derivatives.
At height
\begin{math}b\end{math} the horizontal velocity differs from its wall value by
\begin{math} O \mathopen{}\mathclose{ \left\lparen b \right\rparen } \end{math} and the vertical one from its
linear part by
\begin{math} O \mathopen{}\mathclose{ \left\lparen b^{2}/x \right\rparen } \end{math}, also after scaled
differentiation. In
\eqref{mat:cone-remainder} these errors give \begin{math} O \mathopen{}\mathclose{ \left\lparen \theta
\right\rparen } \end{math}.

For the strip choose \begin{math} d = x \end{math} at the observation point.
Write \begin{math} U, V \end{math} for
its signed traces in the scaling of Lemma~\ref{lem:lowerenergy}. The
contribution to \begin{math}\mathcal{D}k\end{math} at \begin{math} y = 1 \end{math} is
\begin{equation*}
  \mathopen{}\mathclose{ \left\lbrack k \mathopen{}\mathclose{ \left\lparen \frac{U}{y} - U^{\prime} \right\rparen }
  - \frac{kV + yV^{\prime}}{B} \right\rbrack }_{ y = 1 },
\end{equation*}
where we differentiate the traces along the graph.
On the enlarged chart
the undivided slope stays bounded.
The recursion for \begin{math}P_{m}\end{math} and the
provisional bounds give \begin{math} \mathopen{}\mathclose{ \left\lVert B \right\rVert }_{H^{4}} \leq
CL_{c}^{ CK } \end{math}.
If the enlargement crosses \begin{math}\rho\end{math}, we use the overlap of
Lemma~\ref{lem:gapenergy} and the column estimate following \eqref{mat:signed-rate}.

By Lemma~\ref{lem:strip-traces} the absolute value of the displayed
expression is bounded by
\begin{equation*}
 \min \mathopen{}\mathclose{ \left\lbrace C\theta^{\nu}L_{c}^{CK}, \ C_{K} \mathopen{}\mathclose{ \left\lparen 1 + \log L_{c} \right\rparen } \right\rbrace }.
\end{equation*}
For the horizontal constant subtracted at the origin we sum as in
\eqref{angular:deletion}.
This adds \begin{math} O \mathopen{}\mathclose{ \left\lparen r_{c}/x
\right\rparen } \end{math}.

The lower strip has height at most \begin{math}Cr_{c}\end{math}.
Where it is separated, \eqref{rear:far}
gives \begin{math} C \mathopen{}\mathclose{ \left\lparen r_{c}/x \right\rparen }^{2} \end{math}.
An upper shell of height
\begin{math}S\end{math} is at distance \begin{math} \gtrsim \max \mathopen{}\mathclose{ \left\lparen x, S
\right\rparen }
\end{math}, so the sum of \begin{math} CSw_{S}/ \mathopen{}\mathclose{ \left\lparen x \max
\mathopen{}\mathclose{ \left\lparen x, S \right\rparen }
\right\rparen } \end{math} and \begin{math} CSw_{S}/\max \mathopen{}\mathclose{ \left\lparen x, S
\right\rparen }^{2} \end{math}
over the shells is \begin{math} O \mathopen{}\mathclose{ \left\lparen r_{c}/x \right\rparen } \end{math}. For
a small lower exit
angle this also covers the separated turn, of area \begin{math} O \mathopen{}\mathclose{ \left\lparen
r_{c}^{2} \right\rparen }
\end{math}.
When \begin{math}x/r_{c}\end{math} is bounded we use the turn chart and
Lemma~\ref{prelim:cauchy}(ii).

While \begin{math}b/x\end{math} is small the first bound on \begin{math} R_{ k, \Delta_{\mathrm{f}} }
\end{math} suffices.
We need the second only during the short interval in which the tangent turns. Thus
\begin{math}k\end{math} stays in a fixed positive interval and small incoming height implies small
\begin{math}r_{c}\end{math}.

\begin{lemma}\label{lem:lowerpass}
With the inflow estimates \eqref{mat:signed-rate}, the logarithmic slope \begin{math}k\end{math}
stays bounded above and away from zero up to the fixed-angle section
\begin{math} b \mathopen{}\mathclose{ \left\lparen \tau, x_{\eta} \right\rparen } = \eta_{0} x_{\eta}
\end{math}.
If the incoming
height at \begin{math} x = \rho \end{math} is at most
\begin{math} Ch^{ N_{\mathrm{gap}} } \end{math}, then
\begin{equation}
  \label{mat:turn-small}
  x_{\eta}^{ 1 + k_{\max} } \leq C h^{ N_{\mathrm{gap}} } \rho^{ k_{\max} }, \qquad
  r_{c} \sim x_{\eta} \leq C h^{ \mathopen{}\mathclose{ \left\lparen N_{\mathrm{gap}} + k_{\max}/2
    \right\rparen } / \mathopen{}\mathclose{ \left\lparen 1 +
  k_{\max} \right\rparen } }.
\end{equation}
\end{lemma}
\begin{proof}
Choose \begin{math}q\end{math} after the exponent \begin{math}K\end{math} in \eqref{mat:pointwise-thin}. We
have \begin{math} \theta \leq CL_{c}^{ - q \mathopen{}\mathclose{ \left\lparen 1 + c_{0} \right\rparen } }
\end{math}, so
\eqref{mat:pointwise-thin} is negligible and \begin{math} \mathcal{D} k = a_{L}
\mathopen{}\mathclose{ \left\lparen 1 - k
\right\rparen } - a_{ LL } + R_{k} \end{math} (\begin{math} a_{L} \geq \kappa_{*}/2 \end{math}) traps
\begin{math}k\end{math} in a fixed positive interval for
\begin{math} x \geq r_{c} L_{c}^{q} \end{math}. For
\begin{math} x \leq r_{c} L_{c}^{q} \end{math}, transit lasts
\begin{math} O \mathopen{}\mathclose{ \left\lparen q \log L_{c}/L_{c} \right\rparen } \end{math}, so
\eqref{mat:pointwise-log} changes
\begin{math}k\end{math} by at most \begin{math} O \mathopen{}\mathclose{ \left\lparen q \log^{2}
L_{c}/L_{c} \right\rparen } = o
\mathopen{}\mathclose{ \left\lparen 1 \right\rparen } \end{math}.
Integrating \begin{math} - b_{x}/b = k/x
\leq k_{\max}/x \end{math}
from \begin{math}x_{\eta}\end{math} to \begin{math}\rho\end{math} implies
\eqref{mat:turn-small}.
\end{proof}

To estimate \begin{math}r_{c}^{\prime}\end{math} we need more than positivity of
\begin{math}k\end{math}.
At the diagonal
\begin{math} b \mathopen{}\mathclose{ \left\lparen \tau, r_{c} \right\rparen } = r_{c} \end{math} the leading term in
\begin{math}b_{\tau}/b\end{math} is proportional to \begin{math} 1 - k \end{math}.
We estimate
this difference next.

\begin{lemma}\label{lem:turnradius}
Set \begin{math} H = L_{x} \mathopen{}\mathclose{ \left\lparen 1 - k \right\rparen } - 1 \end{math}.
At the
entrance to the inner part
of the front transition region and at the diagonal
\begin{math} b \mathopen{}\mathclose{ \left\lparen \tau, r_{c} \right\rparen } = r_{c} \end{math},
\begin{equation}
  \label{mat:central-defect}
  \mathopen{}\mathclose{ \left\lvert H \right\rvert } \leq CL_{h} + Cq \log^{2} L_{c}, \qquad
  k = 1 + O \mathopen{}\mathclose{ \left\lparen L_{h}/L_{c} \right\rparen } + O
    \mathopen{}\mathclose{ \left\lparen q \log^{2} L_{c}/L_{c} \right\rparen }.
\end{equation}
Consequently,
\begin{align}
  \mathopen{}\mathclose{ \left\lvert r_{c}^{\prime}/r_{c} \right\rvert } & \leq C
    \mathopen{}\mathclose{ \left\lparen L_{h} + \log^{2}
  L_{c} \right\rparen }, \label{mat:turn-clock}\\
  \log L_{c} & \leq CL_{h}.\label{mat:log-clock}
\end{align}
\end{lemma}
\begin{proof}
Along the lower branch, \begin{math} \mathcal{D} L_{x} = a - e^{x}/x \end{math} and
\begin{equation*}
  \mathcal{D} H = \frac{a - L_{x} a_{L}}{L_{x}} \mathopen{}\mathclose{ \left\lparen H + 1 \right\rparen } +
    L_{x} a_{ LL }
  - L_{x} R_{k} - \frac{e^{x}}{x} \frac{H + 1}{L_{x}}.
\end{equation*}
By \eqref{angular:wall}, the coefficient of \begin{math} H + 1 \end{math} is integrable
(\begin{math} o \mathopen{}\mathclose{ \left\lparen 1 \right\rparen } \end{math}), the comparison forcing contributes
\begin{math} O \mathopen{}\mathclose{ \left\lparen \log^{2} L_{c} \right\rparen } \end{math}, and
\begin{math} L_{x} R_{k} \end{math}
contributes \begin{math} O \mathopen{}\mathclose{ \left\lparen q \log^{2} L_{c} \right\rparen } \end{math} on
\begin{math} x \leq r_{c} L_{c}^{q} \end{math} (and is negligible outside).
Initial values satisfy
\begin{math} \mathopen{}\mathclose{ \left\lvert H \mathopen{}\mathclose{ \left\lparen \tau_{0} \right\rparen }
\right\rvert } = O \mathopen{}\mathclose{ \left\lparen L_{h}
\right\rparen } \end{math}
by \eqref{mat:seed}, leading to \eqref{mat:central-defect} at the entrance to the inner front
transition region.

In the fixed-angle part of the front transition region (of transit time
\begin{math} O \mathopen{}\mathclose{ \left\lparen 1/L_{c} \right\rparen } \end{math}), write
\begin{math} V = \mathopen{}\mathclose{ \left\lparen - Ax, AY \right\rparen } + e \end{math} with
\begin{math} A = \kappa_{\mathrm{f}} \mathopen{}\mathclose{ \left\lparen \tau \right\rparen } L_{c}
\end{math} and \begin{math} \mathopen{}\mathclose{ \left\lvert
e \right\rvert } /r_{c} + \mathopen{}\mathclose{ \left\lvert \nabla e \right\rvert } \leq C
\mathopen{}\mathclose{ \left\lparen 1 +
\log^{2}
L_{c} \right\rparen } \end{math}.
For \begin{math} k = - xT^{Y}/ \mathopen{}\mathclose{ \left\lparen YT^{x}
\right\rparen } \end{math}
(\begin{math} DT = \nabla V T \end{math}), all diagonal terms cancel in
\begin{math} D \log k \end{math}.
This yields \begin{math} \mathopen{}\mathclose{ \left\lvert \Delta \log k
\right\rvert }
  \leq C \mathopen{}\mathclose{ \left\lparen 1 +
\log^{2} L_{c}
\right\rparen } /L_{c} \end{math} and preserves \eqref{mat:central-defect} at the diagonal. Differentiating
\begin{math} b \mathopen{}\mathclose{ \left\lparen \tau, r_{c} \right\rparen } = r_{c} \end{math} (where
\begin{math} b_{x} = - k \end{math}) yields
\begin{equation*}
  \frac{r_{c}^{\prime}}{r_{c}} = \frac{b_{\tau}/b}{1 + k}, \qquad
  b_{\tau}/b = a \mathopen{}\mathclose{ \left\lparen 1 - k \right\rparen } - a_{L} + \beta + O
    \mathopen{}\mathclose{ \left\lparen 1 + \log^{2} L_{c}
    \right\rparen },
\end{equation*}
so \eqref{mat:central-defect} implies \eqref{mat:turn-clock}.
In particular the provisional bound
\begin{math} L_{c} \leq h^{-2} \end{math} improves to \begin{math} L_{c} \leq h^{-2}/2 \end{math}.
Indeed \begin{math} h \sim \mathopen{}\mathclose{ \left\lparen 1 + \tau \right\rparen }^{-1} \end{math} and
\begin{math} L_{c} \mathopen{}\mathclose{ \left\lparen
\tau_{0} \right\rparen } = O \mathopen{}\mathclose{ \left\lparen L_{h} \mathopen{}\mathclose{ \left\lparen
\tau_{0} \right\rparen }^{ P_{0} }
\right\rparen } \end{math}, while
under the provisional bound \begin{math} \mathopen{}\mathclose{ \left\lvert L_{c}^{\prime} \right\rvert }
\leq C \log^{2}
\mathopen{}\mathclose{ \left\lparen e + \tau \right\rparen } \end{math} by \eqref{mat:turn-clock}.
Integration gives \begin{math} L_{c}
  \leq C \mathopen{}\mathclose{ \left\lparen 1 + \tau \right\rparen } \log^{2}
    \mathopen{}\mathclose{ \left\lparen e + \tau \right\rparen } \end{math}, proving also
\eqref{mat:log-clock}.

To see that \eqref{mat:turn-clock} strictly improves the bootstrap bound in \eqref{angular:clock},
let \begin{math}C_{1}\end{math} be the constant in \eqref{mat:turn-clock}. By
\eqref{mat:turn-small}, increasing \begin{math}N_{\mathrm{gap}}\end{math} gives
\begin{math} L_{c} \geq 2ML_{h} \end{math}, and hence
\begin{equation*}
  \frac{\mathopen{}\mathclose{ \left\lvert r_{c}^{\prime} \right\rvert } }{r_{c} L_{c}} \leq \frac{C_{1}}{2M}
  + C_{1} \frac{\log^{2} L_{c}}{L_{c}} \leq \tfrac{1}{2} \epsilon_{\mathrm{clk}}
\end{equation*}
once \begin{math}M\end{math} and \begin{math}\tau_{0}\end{math} are chosen large enough. The
same comparison gives \begin{math} hL_{Y} \leq C \log^{2} L_{Y} \end{math} throughout the upper
chart: if \begin{math} L_{Y} \leq h^{ - 1/2 } \end{math} then
\begin{math} hL_{Y} \leq \sqrt{h} \end{math}, whereas otherwise
\begin{math} L_{Y} \leq L_{c} \end{math} and
\begin{math} \log L_{Y} \geq \frac{1}{2} \log \mathopen{}\mathclose{ \left\lparen 1/h \right\rparen } \end{math}.
\end{proof}

\subsection{The gap between the upper boundaries}

We can now estimate the amount of fluid that leaves the turn between the
two upper edges.
Interchanging the coordinates in \eqref{mat:column-balance}
gives, for \begin{math} b_{+} = g_{F} - g_{f} \geq 0 \end{math} up to \begin{math} Y = \rho \end{math},
\begin{equation}
  \label{mat:upper-column}
  \mathopen{}\mathclose{ \left\lparen b_{+} \right\rparen }_{\tau} + \partial_{Y}
    \mathopen{}\mathclose{ \left\lparen \bar{v} b_{+} \right\rparen } =
    \beta b_{+}, \qquad
  \bar{v} = \int_{0}^{1} v \mathopen{}\mathclose{ \left\lparen g_{f} + \theta b_{+}, Y \right\rparen } \,d \theta.
\end{equation}
Integration along characteristics improves the width exponent in
\eqref{angular:deletion} to \begin{math}1/2\end{math}.
More precisely, we claim that
\begin{equation}
  \label{mat:cohort}
  0 \leq b_{+} \mathopen{}\mathclose{ \left\lparen \tau, Y \right\rparen } \leq C r_{c}
    \mathopen{}\mathclose{ \left\lparen \tau \right\rparen }
  \mathopen{}\mathclose{ \left\lparen \frac{r_{c} \mathopen{}\mathclose{ \left\lparen \tau \right\rparen }
    }{Y} \right\rparen }^{ 1/2 },
\end{equation}
both for columns arriving from the front transition region and for columns already on the upper
branch at the initial time.

By Lemma~\ref{angular:lemma}, Lemma~\ref{lem:uppergraphs}, and the bootstrap width bound in
\eqref{angular:clock},
\begin{equation*}
  \mathopen{}\mathclose{ \left\lvert \bar{v} - \kappa_{\mathrm{f}} YL_{Y} \right\rvert } /Y +
    \mathopen{}\mathclose{ \left\lvert \partial_{Y} \bar{v} -
  \kappa_{\mathrm{f}} L_{Y} \right\rvert }
  \leq C \log^{2} L_{Y} + C \mathopen{}\mathclose{ \left\lparen r_{c}/Y \right\rparen }^{\theta} \log L_{c} =
    o \mathopen{}\mathclose{ \left\lparen
    L_{Y} \right\rparen }.
\end{equation*}
Along a characteristic \begin{math} Y^{\prime} = \bar{v} \mathopen{}\mathclose{ \left\lparen \tau, Y
\right\rparen } \end{math} leaving
the front transition region at time \begin{math}s\end{math} (where
\begin{math} b_{+} \mathopen{}\mathclose{ \left\lparen s \right\rparen } \leq Cr_{c}
\mathopen{}\mathclose{ \left\lparen s \right\rparen } \end{math}),
\eqref{mat:upper-column} yields \begin{math} \mathopen{}\mathclose{ \left\lparen Yb_{+}
\right\rparen }^{\prime} = \mathopen{}\mathclose{ \left\lparen \beta +
\bar{v}/Y - \partial_{Y} \bar{v} \right\rparen } Yb_{+} \end{math}, in which the leading
\begin{math} \kappa_{\mathrm{f}} L_{Y} \end{math} terms cancel.
Integrating yields
\begin{equation}
  \label{mat:cohort-preliminary}
  b_{+} \mathopen{}\mathclose{ \left\lparen \tau, Y \right\rparen } \leq C \frac{r_{c}
    \mathopen{}\mathclose{ \left\lparen s \right\rparen }^{2}}{Y}
  \exp\!\mathopen{}\mathclose{ \left\lparen C \int_{ L_{Y} }^{ L_{c} \mathopen{}\mathclose{ \left\lparen s
    \right\rparen } } \frac{\log^{2} L}{L}\,dL
  + \epsilon \mathopen{}\mathclose{ \left\lbrack L_{c} \mathopen{}\mathclose{ \left\lparen s \right\rparen } -
    L_{Y} \right\rbrack } \right\rparen }.
\end{equation}
The travel time is at most \begin{math} C \log \mathopen{}\mathclose{ \left\lparen L_{c}
\mathopen{}\mathclose{ \left\lparen s \right\rparen } /L_{Y}
\right\rparen } +
C/L_{c} \mathopen{}\mathclose{ \left\lparen s \right\rparen } \end{math}. Put
\begin{math} D_{u} = \log \mathopen{}\mathclose{ \left\lparen Y/r_{c} \mathopen{}\mathclose{ \left\lparen u
\right\rparen } \right\rparen } \end{math} for
\begin{math} u = s, \tau \end{math}.
By \eqref{mat:turn-clock},
\begin{math} D_{\tau} \leq \frac{17}{16} D_{s} + C \end{math}.
The exponential in
\eqref{mat:cohort-preliminary} is at most \begin{math} Ce^{ D_{s}/16 } \end{math}. Hence
\begin{equation*}
  \frac{b_{+}}{Y} \leq Ce^{ - 31D_{s}/16 } \leq Ce^{ - 3D_{\tau}/2 },
\end{equation*}
which is \eqref{mat:cohort}.
For particles initially on the upper graph we have \begin{math} Y_{0}
b_{+} \mathopen{}\mathclose{ \left\lparen \tau_{0}, Y_{0} \right\rparen } \leq Cr_{0}^{2} \end{math} and a
shorter travel time. The
same estimate follows.

We next bound the curvature of the upper graphs uniformly in \begin{math}r_{c}\end{math}.
\begin{lemma}\label{mat:upper-curvature}
Put \begin{math} s = r_{c}^{ 1/3 } \end{math}.
For both \begin{math} i = f, F \end{math}, on the
provisional interval,
\begin{equation}
  \label{mat:uniform-curvature}
  \sup_{ s/16 \leq d \leq 5 \rho/2 }
  \int_{ \mathopen{}\mathclose{ \left\lbrack d/2, 2d \right\rbrack } \cap \mathopen{}\mathclose{ \left\lbrack
    s/16, 5 \rho/2 \right\rbrack } }
  \mathopen{}\mathclose{ \left\lvert Y g_{i}^{ \prime \prime } \right\rvert }^{2}\,\frac{dY}{Y} \leq C.
\end{equation}
The constant is independent of \begin{math}r_{c}\end{math} and of the terminal time.
\end{lemma}
\begin{proof}
We use the damping of the tangent equation a second time, now localizing about an arbitrary
\emph{fixed} height \begin{math}d\end{math}. Write
\begin{math} q_{i} = g_{i}^{\prime} \end{math},
\begin{math} k_{i} = \mathsf{D}_{Y} q_{i} \end{math},
\begin{math} J_{i} = \nabla V \mathopen{}\mathclose{ \left\lparen g_{i}, Y \right\rparen } \end{math},
\begin{math} U_{i} = V^{Y} \mathopen{}\mathclose{ \left\lparen g_{i}, Y \right\rparen } \end{math},
\begin{math} a_{i} = U_{i}/Y \end{math} and
\begin{equation*}
  H \mathopen{}\mathclose{ \left\lparen q, J \right\rparen } = J_{ XY } + \mathopen{}\mathclose{ \left\lparen
    J_{ XX } - J_{ YY } \right\rparen } q - J_{ YX } q^{2}.
\end{equation*}
In \begin{math} J_{ XY } \end{math} the first index denotes the component.
We take the trace from
the exterior and differentiate \begin{math}J_{i}\end{math} along the graph.
In particular
\begin{math} \mathsf{D}_{Y} J_{i} \end{math} includes the motion of the evaluation point with
height.
Along \begin{math} \mathcal{D}_{i} = \partial_{\tau} + a_{i} \mathsf{D}_{Y} \end{math} we
have \begin{math} \mathcal{D}_{i} q_{i} = H \mathopen{}\mathclose{ \left\lparen q_{i}, J_{i} \right\rparen }
\end{math}, hence
\begin{equation}
  \label{mat:curv-transport}
  \mathcal{D}_{i} k_{i} =
  \mathopen{}\mathclose{ \left\lparen \partial_{q} H \mathopen{}\mathclose{ \left\lparen q_{i}, J_{i}
    \right\rparen } - \mathsf{D}_{Y} a_{i} \right\rparen } k_{i}
  + H \mathopen{}\mathclose{ \left\lparen q_{i}, \mathsf{D}_{Y} J_{i} \right\rparen }.
\end{equation}
On \begin{math} C_{0} r_{c} \leq Y \leq 3 \rho \end{math}, with \begin{math}C_{0}\end{math} a
sufficiently large fixed constant, both parts of Lemma~\ref{lem:uppershells} and the
coarse bound \eqref{mat:upper-local} give
\begin{equation*}
  a_{i} = \kappa_{\mathrm{f}} L_{Y} + O \mathopen{}\mathclose{ \left\lparen 1 + \log^{2} L_{Y} \right\rparen }, \qquad
  \mathopen{}\mathclose{ \left\lvert \mathsf{D}_{Y} a_{i} \right\rvert } + \mathopen{}\mathclose{ \left\lvert
    \partial_{q} H + 2
  \kappa_{\mathrm{f}} L_{Y} \right\rvert }
  \leq C \mathopen{}\mathclose{ \left\lparen 1 + \log^{2} L_{Y} \right\rparen }.
\end{equation*}
Indeed \begin{math} \mathsf{D}_{Y} a_{i} = \mathopen{}\mathclose{ \left\lparen J_{i} \right\rparen }_{ YX }
q_{i} + \mathopen{}\mathclose{ \left\lparen J_{i}
\right\rparen }_{ YY } - a_{i} \end{math}.
The first cutoff in Lemma~\ref{lem:uppergraphs} gives the
polynomial \begin{math}M_{1}\end{math} bound up to \begin{math} 4 \rho \end{math}, with smaller
fixed enlargements at chart ends.

Take \begin{math}\zeta\end{math} supported in
\begin{math} \mathopen{}\mathclose{ \left\lbrack C_{0} r_{c}, 3 \rho \right\rbrack } \end{math}, equal to one on
\begin{math} \mathopen{}\mathclose{ \left\lbrack 2C_{0} r_{c}, 5 \rho/2 \right\rbrack } \end{math} and
monotone on each transition. For
\begin{math}I\end{math} and its fixed enlargement \begin{math}I^{*}\end{math} at heights
comparable to \begin{math}l\end{math} in this range, we claim in
\begin{math} L^{2} \mathopen{}\mathclose{ \left\lparen dY/Y \right\rparen } \end{math} that
\begin{equation}
  \label{mat:curv-trace}
  \mathopen{}\mathclose{ \left\lVert \zeta \mathsf{D}_{Y} J_{i} \right\rVert }_{ 2, I }
  \leq C \mathopen{}\mathclose{ \left\lVert \zeta k_{f} \right\rVert }_{ 2, I^{*} } + C
    \mathopen{}\mathclose{ \left\lparen 1 + \log^{2} L_{l} \right\rparen }.
\end{equation}
After dilation by \begin{math}l\end{math} the field outside the local disk contributes
\begin{math} Cl \int_{ cl }^{1} r^{-2}\,dr + C \end{math}, including the wake by
\eqref{wake:returns}. Inside, differentiating the Cauchy integral in Lemma~\ref{lem:uppershells}(ii)
gives \begin{math} \gamma_{i}^{\prime} C_{ if } \mathopen{}\mathclose{ \left\lparen
\mathopen{}\mathclose{ \left\lparen b/\gamma_{f}^{\prime}
\right\rparen }^{\prime} \right\rparen } \end{math} with a smooth localized density \begin{math}b\end{math} and
differentiated factor \begin{math} O \mathopen{}\mathclose{ \left\lparen 1 +
\mathopen{}\mathclose{ \left\lvert k_{f} \right\rvert } \right\rparen } \end{math}.
The metric terms satisfy the same bound by Remark~\ref{rem:ring-lift} and
\eqref{angular-kernel:derivatives}.
To transfer \begin{math}\zeta\end{math} to the source
integrate the difference of cutoffs by parts.
Subtracting the tangent as in
Lemma~\ref{prelim:cauchy}(iii) and using the polynomial \begin{math}H^{2}\end{math} bound gives
the kernel bound
\begin{equation*}
  C \mathopen{}\mathclose{ \left\lparen 1 + \frac{e_{y}}{e_{y}^{2} + \mathopen{}\mathclose{ \left\lvert y - t
    \right\rvert }^{2}}
  + \frac{\min \mathopen{}\mathclose{ \left\lparen 1, C L_{l}^{N} \mathopen{}\mathclose{ \left\lvert y - t
    \right\rvert }^{ 1/2 } \right\rparen }
    }{\mathopen{}\mathclose{ \left\lvert y -
  t \right\rvert } } \right\rparen },
  \qquad e_{y} = \mathopen{}\mathclose{ \left\lvert \gamma_{i} \mathopen{}\mathclose{ \left\lparen y
    \right\rparen } - \gamma_{f} \mathopen{}\mathclose{ \left\lparen y
    \right\rparen } \right\rvert },
\end{equation*}
whose integral is \begin{math} O \mathopen{}\mathclose{ \left\lparen 1 + \log L_{l} \right\rparen }
\end{math} uniformly at
coincidence.
The remaining Cauchy transform is bounded by Lemma~\ref{prelim:cauchy}(i).

For \begin{math} 0 < \nu < 1 \end{math} small, put
\begin{equation*}
  w_{d} \mathopen{}\mathclose{ \left\lparen Y \right\rparen } = \exp \mathopen{}\mathclose{ \left\lparen - \nu
    \mathopen{}\mathclose{ \left\lvert \log
  \mathopen{}\mathclose{ \left\lparen Y/d \right\rparen } \right\rvert } \right\rparen }, \qquad
  E_{d} = \sum_{i} \int w_{d} \zeta^{2} k_{i}^{2}\,\frac{dY}{Y}.
\end{equation*}
Multiplying \eqref{mat:curv-transport} by \begin{math} w_{d} \zeta^{2} k_{i} \end{math}, the
derivative of \begin{math}w_{d}\end{math} costs at most \begin{math} \nu a_{i} w_{d} \end{math},
the upper cutoff has favorable sign, the lower cutoff costs
\begin{math} w_{d} \mathopen{}\mathclose{ \left\lparen r_{c} \right\rparen } P
\mathopen{}\mathclose{ \left\lparen L_{c} \right\rparen } \end{math} by
\eqref{angular:clock}
and \eqref{mat:upper-local}, and \eqref{mat:curv-trace} squared with weight
\begin{math}w_{d}/L_{Y}\end{math} is absorbed in the damping; where
\begin{math} L_{Y} < L_{d}/2 \end{math} the weight is at most
\begin{math} \exp \mathopen{}\mathclose{ \left\lparen - \nu L_{d}/2 \right\rparen } \end{math}. Thus
\begin{math} E_{d}^{\prime} +
c^{\prime} L_{d} E_{d} \leq C + Cw_{d} \mathopen{}\mathclose{ \left\lparen r_{c} \right\rparen } P
\mathopen{}\mathclose{ \left\lparen L_{c}
\right\rparen } \end{math}. At
an observation time \begin{math}\tau\end{math} we have
\begin{math} L_{c} \mathopen{}\mathclose{ \left\lparen \tau \right\rparen } \geq 5L_{d}/2 \end{math}.
We go
back to the last time with
\begin{math} L_{c} = 2L_{d} \end{math}, or to \begin{math}\tau_{0}\end{math}.
On this interval
\begin{math} w_{d} \mathopen{}\mathclose{ \left\lparen r_{c} \right\rparen } P
\mathopen{}\mathclose{ \left\lparen L_{c} \right\rparen } \end{math} is
bounded.
In the first
case the starting energy is \begin{math} P \mathopen{}\mathclose{ \left\lparen L_{d} \right\rparen } \end{math} by
\eqref{mat:upper-local} and the elapsed time is at least
\begin{math} \log \mathopen{}\mathclose{ \left\lparen 5/4 \right\rparen } /\epsilon_{\mathrm{clk}}
\end{math}, so the damping removes
the polynomial.
In the second case \begin{math} E_{d} \mathopen{}\mathclose{ \left\lparen \tau_{0}
\right\rparen } \leq C \end{math} by
the construction after \eqref{mat:seed} and Lemmas~\ref{spectral:contact} and~\ref{ref:annulus}.
At the observation time \begin{math} \zeta = 1 \end{math} on the interval in question and
\begin{math} w_{d} \geq 2^{ - \nu } \end{math} there, proving \eqref{mat:uniform-curvature}.
\end{proof}

We collect the estimates needed to continue the boundary past the front.

\begin{proposition}\label{mat:passage}
Every characteristic on the lower boundary that enters the front from the rear reaches the upper
side.
For a characteristic initially in the turn the estimates begin at its initial position. The
bounds on the lower tangent and the fourth derivatives, the width estimate \eqref{mat:cohort} and
the bound on \begin{math}r_{c}^{\prime}/r_{c}\end{math} in \eqref{angular:clock} improve on a
common interval, uniformly in \begin{math}T\end{math}.
The Euler flow agrees in the overlapping
charts through the turn.
\end{proposition}
\begin{proof}
The bounds hold initially by the construction following \eqref{mat:seed}. For
\eqref{rear:remainder} we need only the estimates on the larger rear interval in
Appendix~\ref{rev:rear}.
With the rough bound on this interval, Lemma~\ref{lem:gapenergy} gives
fixed polynomial bounds up to \begin{math} 1 - x = 3 \rho/4 \end{math}.
The incoming slope follows
as in \eqref{mat:signed-rate}.

Lemmas~\ref{lem:lowerpass} and \ref{lem:turnradius} control the tangent, give
\eqref{mat:turn-clock} and improve the upper bound for \begin{math}L_{c}\end{math}.
For the
fourth derivatives use Lemmas~\ref{front:joined} and \ref{lem:uppergraphs}. Choose
\begin{math}K\end{math} larger than the fixed exponents in the recovery after
\eqref{material:turn-energy}.
This improves the bound \begin{math}L_{c}^{K}\end{math}.

It remains to recover the rough bound on the larger interval.
Near the front down to
\begin{math}\rho/3\end{math} this follows from \begin{math} L_{c} \leq h^{-2} \end{math} by
taking \begin{math}P_{*}\end{math} large in terms of \begin{math}K\end{math}.
Near the rear
use \eqref{rear:remainder} and the divided derivative identities.
In between, the improved outer
estimate suffices since \begin{math}\ell^{-1}\end{math} is bounded by a fixed power of
\begin{math}h^{-1}\end{math}.

The estimate \eqref{mat:cohort} improves the width assumed in
\eqref{angular:deletion}.
Finally \begin{math} v \mathopen{}\mathclose{ \left\lparen X, Y \right\rparen }
\sim YL_{Y} \end{math} on the
upper side and \eqref{mat:turn-clock} give strict crossing of the moving sections.
\end{proof}

\subsection{The three traces at the upper exit}

At \begin{math} y_{0} \sim r_{c} \end{math} we must pass \begin{math} \phi, w, z \end{math} to the
graph parametrized by height (Section~\ref{sec:coupled}).
For \begin{math}z\end{math} this
involves the second derivative of the projection.

For an upper graph \begin{math} x = g \mathopen{}\mathclose{ \left\lparen \tau, Y \right\rparen } \end{math}, set
\begin{math} \xi = g/Y \end{math}, \begin{math} p = g_{Y} \end{math},
\begin{math} n = \xi + p \end{math}, \begin{math} \Lambda = L_{Y} \end{math}, and
\begin{math} V = \mathopen{}\mathclose{ \left\lparen - ax, aY \right\rparen } + \mathbf{e} \end{math} with
\begin{math} a = \kappa_{\mathrm{f}} \mathopen{}\mathclose{ \left\lparen \tau \right\rparen } \Lambda \end{math} and
\begin{math} \mathbf{e} = \mathopen{}\mathclose{ \left\lparen e^{x}, e^{Y} \right\rparen } \end{math}. From
the transported graph and
tangent equations, \begin{math} N = \Lambda n \end{math} obeys
\begin{equation}
  \label{mat:normal-defect}
  \mathcal{D} N = \mathopen{}\mathclose{ \left\lparen - 2a - \frac{e^{Y}}{Y \Lambda} \right\rparen } N +
    \Lambda \mathcal{R},
  \qquad
  \mathcal{R} = e^{x}/Y - \xi e^{Y}/Y + e^{x}_{Y} + \mathopen{}\mathclose{ \left\lparen e^{x}_{x} -
    e^{Y}_{Y} \right\rparen } p -
  e^{Y}_{x} p^{2},
\end{equation}
where \begin{math} \mathopen{}\mathclose{ \left\lvert \mathbf{e} \right\rvert } /Y +
\mathopen{}\mathclose{ \left\lvert \nabla \mathbf{e} \right\rvert }
  \leq C \mathopen{}\mathclose{ \left\lbrace \log^{2} \Lambda + \mathopen{}\mathclose{ \left\lparen r_{c}/Y
    \right\rparen }^{\theta} \log L_{c}
    \right\rbrace } \end{math}.
Along \begin{math} Y^{\prime} = V^{Y} \mathopen{}\mathclose{ \left\lparen g, Y \right\rparen } \end{math} from the exit
\begin{math} \mathopen{}\mathclose{ \left\lparen s, Y_{s} \right\rparen } \end{math} of the front transition
region (or the initial
point \begin{math} \mathopen{}\mathclose{ \left\lparen \tau_{0}, Y_{0} \right\rparen } \end{math}),
\begin{math} d \log Y/d \tau \sim \Lambda \end{math} gives a propagator bounded by
\begin{math} C \mathopen{}\mathclose{ \left\lparen Y \mathopen{}\mathclose{ \left\lparen u \right\rparen } /Y
\right\rparen }^{\sigma} \end{math}
(\begin{math} \sigma > 0 \end{math}).
Using \eqref{mat:central-defect} at the front transition region together with
Lemmas~\ref{spectral:contact}, \ref{ref:annulus}, and \eqref{mat:seed} at
\begin{math}\tau_{0}\end{math}, integration and division by \begin{math}\Lambda\end{math}
yield
\begin{equation}
  \label{mat:normal}
  \sup_{\mathrm{upper}} \frac{\mathopen{}\mathclose{ \left\lvert g_{\tau} \right\rvert } }{Y \Lambda \sqrt{1 + p^{2}}}
  \leq C \frac{L_{h}}{L_{c}}
  + C \frac{\log^{2} L_{\rho}}{L_{\rho}}.
\end{equation}
Inside the source-free core the comparison graph has normal speed
\begin{math} O \mathopen{}\mathclose{ \left\lparen Y \right\rparen } \end{math}, and subtracting the
calibrated reference produces the
same bound for \begin{math} w = \mathcal{N} \mathopen{}\mathclose{ \left\lparen \phi \right\rparen }
\end{math} in the front equation.

Fix the time and set \begin{math} r = r_{c} \mathopen{}\mathclose{ \left\lparen \tau \right\rparen } \end{math} and
\begin{math} L = L_{c} \mathopen{}\mathclose{ \left\lparen \tau \right\rparen } \end{math}.
In a fixed-angle
chart of the front
transition region with projected coordinates \begin{math} Y = ry \end{math} (or the reciprocal
chart), \begin{math} X = r \gamma \mathopen{}\mathclose{ \left\lparen y \right\rparen } \end{math} has
uniform chord bounds and
\begin{math} \mathopen{}\mathclose{ \left\lVert \gamma \right\rVert }_{ H^{4}
\mathopen{}\mathclose{ \left\lparen I \right\rparen } } \leq L^{
D_{\mathrm{turn}} } \end{math} by Lemma~\ref{front:joined}.
For a planar curve
\begin{math}\Gamma\end{math} and a cutoff \begin{math}\chi\end{math} supported in a fixed
enlargement of \begin{math}I\end{math}, define the localized contour velocity
\begin{equation*}
  \mathcal{V} \mathopen{}\mathclose{ \left\lparen \Gamma \right\rparen } \mathopen{}\mathclose{ \left\lparen a
    \right\rparen }
  = c \int \chi \mathopen{}\mathclose{ \left\lparen b \right\rparen } \log \mathopen{}\mathclose{ \left\lvert
    \Gamma \mathopen{}\mathclose{ \left\lparen a \right\rparen } - \Gamma
  \mathopen{}\mathclose{ \left\lparen b \right\rparen } \right\rvert } \,\Gamma^{\prime}
    \mathopen{}\mathclose{ \left\lparen b \right\rparen } \,db.
\end{equation*}
The change of projection at the exit moves the evaluation point.
We need
the first two variations in the coordinates of the turn.

\begin{lemma}\label{lem:turnstates}
Suppose the parametrization has chord bounds \begin{math} c_{0} \mathopen{}\mathclose{ \left\lvert a - b \right\rvert }
  \leq \mathopen{}\mathclose{ \left\lvert
\Gamma \mathopen{}\mathclose{ \left\lparen a \right\rparen } - \Gamma \mathopen{}\mathclose{ \left\lparen b
\right\rparen } \right\rvert } \leq C_{0}
\mathopen{}\mathclose{ \left\lvert a - b
\right\rvert } \end{math} and satisfies
\begin{math} \mathopen{}\mathclose{ \left\lVert \Gamma \right\rVert }_{ H^{3} } \leq M \end{math}. Then
\begin{align}
  \mathopen{}\mathclose{ \left\lVert \mathcal{V} \mathopen{}\mathclose{ \left\lparen \Gamma \right\rparen }
    \right\rVert }_{ H^{3} }
  & \leq C \mathopen{}\mathclose{ \left\lparen c_{0}, C_{0}, M \right\rparen }
    \mathopen{}\mathclose{ \left\lparen 1 + \mathopen{}\mathclose{ \left\lVert \Gamma \right\rVert }_{
      H^{4} } \right\rparen },
  \label{turn:V}\\
  \mathopen{}\mathclose{ \left\lVert D \mathcal{V} \mathopen{}\mathclose{ \left\lparen \Gamma \right\rparen }
    \mathopen{}\mathclose{ \left\lbrack W \right\rbrack } \right\rVert }_{ H^{2} }
  & \leq C \mathopen{}\mathclose{ \left\lparen c_{0}, C_{0}, M \right\rparen }
    \mathopen{}\mathclose{ \left\lVert W \right\rVert }_{ H^{3} },
  \label{turn:DV}
\end{align}
with constants polynomial in \begin{math}M\end{math} and the cutoff norms.
The same estimates
hold componentwise for the full axisymmetric contour velocity with constants polynomial in
\begin{math}L\end{math}.
On the scaled charts of the front transition region in
Lemma~\ref{front:joined}, the centered area states
\begin{math} \widetilde{v} = v - Qa_{v} \end{math} for \begin{math} v = \phi \end{math},
\begin{math} w = \mathcal{N}_{h} \mathopen{}\mathclose{ \left\lparen \phi \right\rparen } \end{math}, and
\begin{math} z = D \mathcal{N}_{h} \mathopen{}\mathclose{ \left\lparen \phi \right\rparen } w \end{math} satisfy
\begin{equation}
  \label{turn:hierarchy}
  \mathopen{}\mathclose{ \left\lVert \frac{\widetilde{\phi}}{r^{2}} \right\rVert }_{ H^{4}
    \mathopen{}\mathclose{ \left\lparen I \right\rparen } }
  + \mathopen{}\mathclose{ \left\lVert \frac{\widetilde{w}}{r^{2}} \right\rVert }_{ H^{3}
    \mathopen{}\mathclose{ \left\lparen I \right\rparen } }
  + \mathopen{}\mathclose{ \left\lVert \frac{\widetilde{z}}{r^{2}} \right\rVert }_{ H^{2}
    \mathopen{}\mathclose{ \left\lparen I \right\rparen } }
  \leq CL^{K}.
\end{equation}
Let \begin{math}I_{c}\end{math} be a fixed-angle chart of size comparable to
\begin{math}r_{c}\end{math}, let \begin{math} y_{0} \sim r_{c} \end{math} be its upper exit, and
let \begin{math}U\end{math} be the vertical transport speed there. If
\begin{math}p_{v}\end{math} is the centered displacement slope and \begin{math} m
\mathopen{}\mathclose{ \left\lparen Y
\right\rparen } = \rho^{ 2 \varepsilon } Y^{ 1 - 2 \varepsilon } L_{ \max \mathopen{}\mathclose{ \left\lparen Y, r_{c}
\right\rparen } } \end{math},
then
\begin{equation}
  \label{mat:turn-input}
  \mathopen{}\mathclose{ \left\lVert p_{v} \right\rVert }_{ L^{2} \mathopen{}\mathclose{ \left\lparen I_{c},
    m\,dY \right\rparen } }
  + \mathopen{}\mathclose{ \left\lparen m \mathopen{}\mathclose{ \left\lparen y_{0} \right\rparen }
    \mathopen{}\mathclose{ \left\lvert U - y_{0}^{\prime} \right\rvert }
    \right\rparen }^{ 1/2 }
  \mathopen{}\mathclose{ \left\lvert p_{v} \mathopen{}\mathclose{ \left\lparen y_{0} \right\rparen } \right\rvert }
  \leq C \rho^{\varepsilon} r_{c}^{ 1 - \varepsilon } L_{c}^{K},
\end{equation}
which is \begin{math} O \mathopen{}\mathclose{ \left\lparen h^{p} P \mathopen{}\mathclose{ \left\lparen L_{h}
\right\rparen } \right\rparen } \end{math} with
\begin{math} p > 3/2 \end{math} once the gap height exponent
\begin{math}N_{\mathrm{gap}}\end{math} is chosen sufficiently large after
\begin{math} K, k_{\max}, \varepsilon \end{math}.
\end{lemma}
\begin{proof}
For \eqref{turn:V}, a tangential derivative of the logarithm gives a Cauchy integral of
\begin{math}\Gamma^{\prime}\end{math}.
To see \eqref{turn:DV}, write \begin{math} \Delta \Gamma
  = \Gamma \mathopen{}\mathclose{ \left\lparen a \right\rparen } - \Gamma \mathopen{}\mathclose{ \left\lparen
    b \right\rparen } \end{math} and similarly for
\begin{math}W\end{math}. Then
\begin{equation*}
  D \mathcal{V} \mathopen{}\mathclose{ \left\lparen \Gamma \right\rparen } \mathopen{}\mathclose{ \left\lbrack
    W \right\rbrack } \mathopen{}\mathclose{ \left\lparen a
    \right\rparen } = c \int \chi \mathopen{}\mathclose{ \left\lparen b \right\rparen }
  \mathopen{}\mathclose{ \left\lparen \log \mathopen{}\mathclose{ \left\lvert \Delta \Gamma \right\rvert } \,
    W^{\prime} \mathopen{}\mathclose{ \left\lparen b \right\rparen }
  + \frac{\Delta \Gamma \cdot \Delta W}{\mathopen{}\mathclose{ \left\lvert \Delta \Gamma \right\rvert }^{2}}
    \Gamma^{\prime}
  \mathopen{}\mathclose{ \left\lparen b \right\rparen } \right\rparen } \,db.
\end{equation*}
In the second integral the difference \begin{math} \Delta W \end{math} compensates for one power of
\begin{math} \mathopen{}\mathclose{ \left\lvert \Delta \Gamma \right\rvert } \end{math} in the denominator.
We use Lemma~\ref{prelim:cauchy}(i) for both integrals and the Gagliardo--Nirenberg inequality for
products of lower derivatives.
The image and the remaining shells are at distance at least \begin{math}cr\end{math}.
For the ring we write
\begin{equation*}
  \nabla_{P} G_{h} =
  - \nabla_{P^{\prime}} G_{h} + \mathopen{}\mathclose{ \left\lparen \nabla_{P} + \nabla_{P^{\prime}}
    \right\rparen } G_{h}.
\end{equation*}
Integration by parts in \begin{math}P^{\prime}\end{math} gives the same logarithm on the boundary.
The volume integral left over is smoother by Remark~\ref{rem:ring-lift}.

Apply Moser's estimate to \begin{math} V^{X} \mathopen{}\mathclose{ \left\lparen \gamma, y \right\rparen } -
\gamma^{\prime} V^{Y}
\mathopen{}\mathclose{ \left\lparen \gamma, y \right\rparen } \end{math} and use \begin{math} Q = rLq
\mathopen{}\mathclose{ \left\lparen y
\right\rparen } \end{math}. This
proves \eqref{turn:hierarchy}, in particular \begin{math} \mathopen{}\mathclose{ \left\lVert p_{v} \right\rVert }_{
L^{\infty} \mathopen{}\mathclose{ \left\lparen I \right\rparen } } + \mathopen{}\mathclose{ \left\lVert p_{v}
\right\rVert }_{ H^{1} \mathopen{}\mathclose{ \left\lparen I
\right\rparen } } \leq
CL^{K} \end{math} in rescaled variables.
At the upper join we must change the graph projection.
The calculation in Lemma~\ref{lem:refiter} gives the same bounds after division by the weights for
the slope correction in \eqref{front:projection-states}.
In \eqref{front:projection-current} the
additional current is bounded by \begin{math} r^{2} P \mathopen{}\mathclose{ \left\lparen L \right\rparen }
\end{math}. Since
\begin{math} Y \sim r \end{math} and the relative speed is at most
\begin{math} rP \mathopen{}\mathclose{ \left\lparen L \right\rparen } \end{math}, \eqref{mat:turn-input}
follows in the upper height
coordinates.

Set \begin{math} \eta = \mathopen{}\mathclose{ \left\lparen 1 - \varepsilon \right\rparen } /2 \end{math}.
Since \begin{math} \sup_{ 0 <
r < 1 } r^{\eta} \log \mathopen{}\mathclose{ \left\lparen e/r \right\rparen }^{K} < \infty \end{math} for each fixed
\begin{math}K\end{math}, we deduce from \eqref{mat:turn-small} that
\begin{equation*}
  \rho^{\varepsilon} r_{c}^{ 1 - \varepsilon } L_{c}^{K} \leq
  C_{ K, \varepsilon } \rho^{\varepsilon} r_{c}^{\eta} \leq C h^{p}, \qquad
  p = \frac{\varepsilon}{2}
  + \frac{1 - \varepsilon}{2} \frac{N_{\mathrm{gap}} + k_{\max}/2}{1 + k_{\max}},
\end{equation*}
where \begin{math}p\end{math} increases linearly with \begin{math}N_{\mathrm{gap}}\end{math}.
In particular \begin{math} p > 3/2 \end{math} as soon as
\begin{equation*}
  N_{\mathrm{gap}} >
  \frac{\mathopen{}\mathclose{ \left\lparen 3 - \varepsilon \right\rparen }
    \mathopen{}\mathclose{ \left\lparen 1 + k_{\max} \right\rparen } }{1 - \varepsilon}
  - \frac{k_{\max}}{2}.
\end{equation*}
\end{proof}

\subsection{Following the upper boundary back to the rear}

On the way back from \begin{math} Y = \rho \end{math} we have to control both the flux and the side
of \begin{math}A_{R}\end{math} on which the particles arrive.
Since \begin{math} h^{\prime} = O \lparen
h^{2} \rparen \end{math}, \begin{math}h\end{math} stays
comparable to its value on entry.
\begin{lemma}\label{mat:rear-return}
\textup{(i)} Given \begin{math}M\end{math}, one can choose the initial gap so that the returning flux is at
most \begin{math} h^{M} P \mathopen{}\mathclose{ \left\lparen L_{h} \right\rparen } \end{math}.
In particular it is
\begin{math} o \mathopen{}\mathclose{ \left\lparen J \right\rparen } \end{math} for \begin{math} M > 1
\end{math}.
At the rear the
comparison boundary satisfies the same strict tangent bound as the patch.

\textup{(ii)} On the provisional interval every returning particle entering at \begin{math} Y = \rho \end{math}
stays on the outgoing side of \begin{math}A_{R}\end{math}.
It reaches
\begin{math} X - A_{R} = - \rho \end{math} within
\begin{math} O \mathopen{}\mathclose{ \left\lparen \log L_{h}/L_{h} \right\rparen } \end{math} and then
\begin{math} X = - d_{*} \end{math} within an additional
\begin{math} O \mathopen{}\mathclose{ \left\lparen \log L_{h} \right\rparen } \end{math}, whenever the
interval continues that far.
\end{lemma}
\begin{proof}
We first follow the gap from the front along the upper arc.
In overlapping charts stop when the two tangents at the same projected coordinate make a small
fixed angle \begin{math}\eta\end{math}, or the comparison graph leaves the smaller of two nested
tubes.
At \begin{math} Y = \rho \end{math} the angle is \begin{math} o \mathopen{}\mathclose{ \left\lparen 1
\right\rparen } \end{math}
by interpolation on the divided chart between \eqref{mat:uniform-curvature}
and the width bound \eqref{mat:cohort}.
By \eqref{mat:cohort} and \eqref{mat:turn-small} the width,
hence also the flux \begin{math} \mathopen{}\mathclose{ \left\lvert \bar{v} - \rho^{\prime} \right\rvert }
b_{+} \end{math},
can be made smaller than any prescribed power of \begin{math}h\end{math}.
The initial labels
have the same bounds by \eqref{mat:seed} and the construction following it.

On regular arcs we use \eqref{mat:column-balance} directly.
In a
logarithmic passage put \begin{math} Q_{0} = YL_{Y} \end{math} and write
\begin{math} \bar{v} = \epsilon\kappa_{\mathrm{f}} \mathopen{}\mathclose{ \left\lparen \tau \right\rparen }
Q_{0} + e \end{math},
with \begin{math} \epsilon = \pm1 \end{math}.
To see why we estimate \begin{math}Q_{0}b\end{math}, observe that
\begin{align*}
  \bar{v}Q_{0}^{\prime} - \mathopen{}\mathclose{ \left\lparen \partial_{Y} \bar{v} \right\rparen } Q_{0}
  & = \mathopen{}\mathclose{ \left\lparen \epsilon\kappa_{\mathrm{f}}Q_{0} + e \right\rparen } Q_{0}^{\prime}
  - \mathopen{}\mathclose{ \left\lparen \epsilon\kappa_{\mathrm{f}}Q_{0}^{\prime} + e_{Y} \right\rparen } Q_{0}\\
  & = eQ_{0}^{\prime} - e_{Y}Q_{0}.
\end{align*}
Multiplication of \eqref{mat:column-balance} by \begin{math}Q_{0}\end{math} thus gives
\begin{equation}
  \label{material:return-column}
  \mathopen{}\mathclose{ \left\lparen \partial_{\tau} + \bar{v} \partial_{Y} \right\rparen }
    \mathopen{}\mathclose{ \left\lparen Q_{0} b \right\rparen }
  = \mathopen{}\mathclose{ \left\lparen \beta - e_{Y} + eQ_{0}^{\prime}/Q_{0} \right\rparen } Q_{0} b.
\end{equation}
We have \begin{math} \mathopen{}\mathclose{ \left\lvert e \right\rvert } /Y +
\mathopen{}\mathclose{ \left\lvert e_{Y} \right\rvert }
  \leq C \log^{2}L_{h} \end{math} and \begin{math} Q_{0}^{\prime}/Q_{0} = \mathopen{}\mathclose{ \left\lparen L_{Y} - 1
    \right\rparen } /\mathopen{}\mathclose{ \left\lparen YL_{Y} \right\rparen } \end{math}.
Since \begin{math} d \tau \leq C \mathopen{}\mathclose{ \left\lvert dL_{Y} \right\rvert } /L_{Y}
\end{math}, the passage
lasts at most \begin{math} C \log L_{h} \end{math}.
Hence the growth factor is bounded by
\begin{equation*}
  \exp \mathopen{}\mathclose{ \left\lparen C \log^{2}L_{h}\, \log L_{h} \right\rparen } = \exp
    \mathopen{}\mathclose{ \left\lparen C \log^{3}L_{h} \right\rparen }
  = O \mathopen{}\mathclose{ \left\lparen h^{ -\delta } \right\rparen }
\end{equation*}
for every \begin{math} \delta > 0 \end{math}, as \begin{math} \log^{3}L_{h} = o
\mathopen{}\mathclose{ \left\lparen L_{h}
\right\rparen } \end{math}.
Thus \begin{math} Ch^{ M + 1 } \end{math} at entry gives at most \begin{math} Ch^{M}P
\mathopen{}\mathclose{ \left\lparen L_{h}
\right\rparen } \end{math} at exit.

To exclude either stop, rescale a chart of radius \begin{math} r \gtrsim \rho \end{math}. The
active slope is bounded with \begin{math}C^{\alpha}\end{math} seminorm at most
\begin{math} P \mathopen{}\mathclose{ \left\lparen L_{h} \right\rparen } \end{math}.
Lemma~\ref{prelim:cauchy}(ii) bounds the exterior
gradient by \begin{math} C \mathopen{}\mathclose{ \left\lparen 1 + \log L_{h} \right\rparen } + CL_{r}
\end{math}.
Its integral along
either graph is at most \begin{math}CL_{h}\end{math}, so the Jacobian and its inverse are
bounded by \begin{math} h^{ - C } \end{math}.
For the passive slope \begin{math}p\end{math} and
\begin{math} k = \partial_{y} p \end{math}, differentiation as in \eqref{mat:curv-transport} gives
\begin{equation*}
  \mathopen{}\mathclose{ \left\lparen \partial_{\tau} + U \partial_{y} \right\rparen } k = A k + S, \qquad
  \mathopen{}\mathclose{ \left\lvert A \right\rvert } \leq C \mathopen{}\mathclose{ \left\lvert J
    \right\rvert }, \qquad \mathopen{}\mathclose{ \left\lvert S \right\rvert }
  \leq C \mathopen{}\mathclose{ \left\lvert \partial_{y} J
  \right\rvert },
\end{equation*}
where \begin{math} \mathopen{}\mathclose{ \left\lVert S \right\rVert }_{2} \leq h^{ -C } \end{math} also at
coincidence.
Indeed only the curvature of the active graph occurs in the differentiated
density, as in \eqref{mat:curv-trace}.
Here \begin{math}k\end{math} is the unscaled derivative
of the slope.
Apply \eqref{mat:upper-local} on the divided chart about
\begin{math} Y = \rho \end{math} and use \begin{math} H^{1} \subset C^{0} \end{math} on the smaller interval.
Then \begin{math} \mathopen{}\mathclose{ \left\lvert k \mathopen{}\mathclose{ \left\lparen \tau, \rho
\right\rparen } \right\rvert } \leq \rho^{-1}P
\mathopen{}\mathclose{ \left\lparen L_{\rho} \right\rparen } \end{math}. Since
\begin{math} \mathopen{}\mathclose{ \left\lvert U - \rho^{\prime} \right\rvert } \leq C \rho L_{\rho}
\end{math}, over a return
interval \begin{math}I\end{math} we have
\begin{equation*}
  \int_{I} \mathopen{}\mathclose{ \left\lvert U - \rho^{\prime} \right\rvert } \,
    \mathopen{}\mathclose{ \left\lvert k \mathopen{}\mathclose{ \left\lparen \tau, \rho
    \right\rparen } \right\rvert }^{2}\, d \tau
  \leq C \mathopen{}\mathclose{ \left\lparen \log L_{h} \right\rparen } \sup_{I} \frac{L_{\rho}P
    \mathopen{}\mathclose{ \left\lparen L_{\rho}
    \right\rparen }^{2}}{\rho}
  \leq h^{ -C }.
\end{equation*}
The factor \begin{math} \mathopen{}\mathclose{ \left\lvert U - \rho^{\prime} \right\rvert } \end{math} is the Jacobian
at entry when we parametrize the characteristics by their entrance time.
The subsequent change of this Jacobian and the integrating factor for
the equation of \begin{math}k\end{math} are both bounded by \begin{math} h^{ -C } \end{math}.
Integrating on each
logarithmic arm in a single projection we obtain
\begin{math} \mathopen{}\mathclose{ \left\lVert k \right\rVert }_{2} \leq h^{ -C } \end{math}.
On a rescaled unit chart
the difference \begin{math}u\end{math} of the two graphs therefore satisfies
\begin{equation*}
  \mathopen{}\mathclose{ \left\lVert u^{\prime} \right\rVert }_{\infty} \leq C
  \mathopen{}\mathclose{ \left\lparen \mathopen{}\mathclose{ \left\lVert u \right\rVert }_{\infty}^{ 1/3 }
    \mathopen{}\mathclose{ \left\lVert u^{ \prime \prime
  } \right\rVert }_{2}^{ 2/3 } + \mathopen{}\mathclose{ \left\lVert
  u \right\rVert }_{\infty} \right\rparen } = o \mathopen{}\mathclose{ \left\lparen 1 \right\rparen }
\end{equation*}
by the width estimate with a sufficiently large exponent.
The graph stays inside the tube and the
angle stays below \begin{math}\eta\end{math}.
At the rear the relative vertical speed is
comparable to \begin{math} \rho L_{\rho} \end{math}.
The returning width there and on the
adjoining overlap is \begin{math} o \mathopen{}\mathclose{ \left\lparen J_{0}/
\mathopen{}\mathclose{ \left\lparen \rho L_{\rho} \right\rparen }
\right\rparen } \end{math}.
It remains to follow the returning particles past the rear contact. Write
\begin{math} x = X - A_{R} \end{math} and \begin{math} L = L_{\rho} \end{math} in this
proof.
For the base arc \eqref{refpatch:rearlevel}, Lemma~\ref{spectral:contact} gives
\begin{math} \mathopen{}\mathclose{ \left\lvert \psi \mathopen{}\mathclose{ \left\lparen - 1, \rho
\right\rparen } \right\rvert } \leq C \rho^{2} \end{math}
and \begin{math} c \rho L \leq \psi_{X} \mathopen{}\mathclose{ \left\lparen - 1 + \xi, \rho \right\rparen }
\leq C \rho L \end{math} for
\begin{math} \mathopen{}\mathclose{ \left\lvert \xi \right\rvert } \leq c_{0} \rho \end{math},
\begin{math} \xi = X + 1 \end{math}, so the level \begin{math} - J_{0} \end{math} lies at
\begin{math} - CJ_{0}/ \mathopen{}\mathclose{ \left\lparen \rho L \right\rparen } \leq \xi \leq - cJ_{0}/
\mathopen{}\mathclose{ \left\lparen \rho L
\right\rparen } \end{math}
when \begin{math}\gamma\end{math} is small, since
\begin{math} \rho^{2} = \gamma^{2} J_{0} \end{math}; these constants are fixed before
\begin{math}\gamma\end{math}.
The stationary displacement \begin{math} O
\mathopen{}\mathclose{ \left\lparen \epsilon_{L} h/
\mathopen{}\mathclose{ \left\lparen \rho L \right\rparen } \right\rparen } \end{math} (by
\eqref{refpatch:ball}), the shift
\begin{math} A_{R} + 1 \end{math} (of order at most \begin{math}r_{J}/L_{h}\end{math} by
\eqref{mat:rear-inverse}) and the displacement in \eqref{mat:rear-arc-bound}, which is
\begin{math} o \mathopen{}\mathclose{ \left\lparen r_{J}/\sqrt{L_{h}} \right\rparen } \end{math} for a large
logarithmic margin, are
smaller.
By part~(i) all returning labels therefore enter with
\begin{math} x \leq - 2b \end{math}, where
\begin{equation*}
  b = c_{1} J_{0}/ \mathopen{}\mathclose{ \left\lparen \rho L \right\rparen }, \qquad
    \mathopen{}\mathclose{ \left\lvert b^{\prime} \right\rvert } \leq hP
  \mathopen{}\mathclose{ \left\lparen L \right\rparen } b
\end{equation*}
for a fixed small \begin{math} c_{1} > 0 \end{math}.
We used \eqref{refpatch:slow} for the last
estimate.

\emph{The velocity on the incoming scale.} Split the velocity at \begin{math} 8 \rho \end{math}
about \begin{math} \mathopen{}\mathclose{ \left\lparen A_{R}, 0 \right\rparen } \end{math}, including the
reflected sources.
The near
field is \begin{math} O \mathopen{}\mathclose{ \left\lparen \rho \right\rparen } \end{math} on
\begin{math} \mathopen{}\mathclose{ \left\lvert x \right\rvert }, Y \leq 2 \rho \end{math}, and the far
field has second
derivatives \begin{math} O \mathopen{}\mathclose{ \left\lparen 1/\rho \right\rparen } \end{math} by annular
summation and
\eqref{wake:returns}, with diagonal gradient at the center of trace \begin{math}\beta\end{math};
denote its horizontal entry by \begin{math}D_{R}\end{math}.
Averaging the wall increment over a
segment of length \begin{math} c_{2} r_{J} \end{math} inside the cell of Lemma~\ref{lem:rearfield}
gives \begin{math} cL \leq D_{R} \leq CL \end{math}, the errors
\begin{math} C \rho/r_{J} \end{math} and \begin{math}Cr_{J}/\rho\end{math} being
\begin{math} o \mathopen{}\mathclose{ \left\lparen L \right\rparen } \end{math}, with
\begin{math}c\end{math} independent of small
fixed \begin{math}\gamma\end{math}.
Subtracting the velocity at the center,
\begin{equation}
  \label{mat:rear-box}
  x^{\prime} = D_{R} x + O \mathopen{}\mathclose{ \left\lparen \rho \right\rparen }, \qquad
  Y^{\prime} = \mathopen{}\mathclose{ \left\lparen \beta - D_{R} \right\rparen } Y + O
    \mathopen{}\mathclose{ \left\lparen \rho \right\rparen }, \qquad
  \mathopen{}\mathclose{ \left\lvert x \right\rvert }, Y \leq 2 \rho,
\end{equation}
with errors independent of \begin{math}\gamma\end{math} for small \begin{math}h\end{math} at
fixed \begin{math}\gamma\end{math}.

At \begin{math} x \leq - b \end{math} we have \begin{math} D_{R} \mathopen{}\mathclose{ \left\lvert x
\right\rvert } \geq
cc_{1} \rho/\gamma^{2} \end{math}.
Fix \begin{math}\gamma\end{math} small enough to absorb the
error in \eqref{mat:rear-box}.
Then \begin{math} x^{\prime} \leq - c_{3} L
\mathopen{}\mathclose{ \left\lvert x \right\rvert } \end{math}
and \begin{math} \mathopen{}\mathclose{ \left\lparen x + b \right\rparen }^{\prime} < 0 \end{math} at
\begin{math} x = - b \end{math}.
The face \begin{math} Y = \rho \end{math} points inwards since \begin{math} \mathopen{}\mathclose{ \left\lvert
\rho^{\prime} \right\rvert } \leq hP \mathopen{}\mathclose{ \left\lparen L \right\rparen } \rho \end{math}, and
\begin{math} Y = 0 \end{math} is invariant.
Integrating the growth of
\begin{math} \mathopen{}\mathclose{ \left\lvert x \right\rvert } /\rho \end{math} gives the asserted first time bound
since \begin{math} \rho/b = O \mathopen{}\mathclose{ \left\lparen L \right\rparen } \end{math}.
The vertical
logarithmic modulus
\begin{math} \mathopen{}\mathclose{ \left\lvert Y^{\prime} \right\rvert } \leq CY \log
\mathopen{}\mathclose{ \left\lparen e/Y \right\rparen } \end{math} also
gives \begin{math} Y \geq \rho L^{ - C } \end{math} during this passage.
This is above the lower
gap for the chosen \begin{math}N_{\mathrm{gap}}\end{math}.

\emph{From the bend to the section.} Put \begin{math} d = - 1 - X \end{math} and
\begin{math} U_{S} = \nabla^{\perp} \psi \end{math} for the planar field in the translating frame.
On the fixed rear box from \begin{math} d \geq \rho/2 \end{math} to the section, for
\begin{math} 0 < Y \leq 1 \end{math},
\begin{equation*}
  \mathopen{}\mathclose{ \left\lvert V_{f} - U_{S} \right\rvert } \leq E_{h}, \qquad
  E_{h} = C \sqrt{h \log L_{h}} + o \mathopen{}\mathclose{ \left\lparen \rho \right\rparen } = o
    \mathopen{}\mathclose{ \left\lparen \rho L \right\rparen }.
\end{equation*}
The estimates in the proof of \eqref{mat:left-speed} are uniform in the observation point.
For the
adjoining wake of height \begin{math} C \sqrt{h} \end{math} the reflected kernels give
\begin{math} O \mathopen{}\mathclose{ \left\lparen \sqrt{h} \right\rparen } \end{math} in both components as
in \eqref{wake:strip}. The
change to canonical coordinates costs \begin{math} O \mathopen{}\mathclose{ \left\lparen hL_{h}
\right\rparen } \end{math}.

For small \begin{math}d\end{math} and \begin{math} 0 \leq Y \leq 2d \end{math}, the contact
expansion gives
\begin{equation*}
  U_{S}^{X} \mathopen{}\mathclose{ \left\lparen - 1 - d, Y \right\rparen } = - dL_{d}/\pi + O
    \mathopen{}\mathclose{ \left\lparen d \right\rparen }, \qquad
  \partial_{Y} U_{S}^{Y} \mathopen{}\mathclose{ \left\lparen - 1 - d, Y \right\rparen } = - L_{d}/\pi + O
    \mathopen{}\mathclose{ \left\lparen 1 \right\rparen }.
\end{equation*}
These follow from the annular estimate in the proof of Lemma~\ref{spectral:contact} after
subtracting the bilinear term \begin{math} \xi YL_{d}/\pi \end{math} and dividing by
\begin{math}d^{2}\end{math}, since the segment
\begin{math} \mathopen{}\mathclose{ \left\lparen - 1 - d, \mathopen{}\mathclose{ \left\lbrack 0, 2d
\right\rbrack } \right\rparen } \end{math} is at distance
\begin{math} \gtrsim d \end{math} from the lobe and its reflection; in particular
\begin{math} U_{S}^{Y} \leq 0 \end{math} there.

At entry \begin{math} d = \rho + O \mathopen{}\mathclose{ \left\lparen r_{J}/L_{h} \right\rparen } \end{math} and
\begin{math} Y \leq \rho \end{math}.
While \begin{math}d\end{math} is small the region
\begin{math} Y \leq 2d \end{math} is invariant, since
\begin{math} d^{\prime} \geq c dL_{d} \end{math} and
\begin{math} Y^{\prime} \leq E_{h} \end{math}.
Integration to a fixed small distance takes
\begin{math} O \mathopen{}\mathclose{ \left\lparen \log L_{h} \right\rparen } \end{math} and \begin{math} Y
\leq C \rho + C E_{h} \log
L_{h} = o \mathopen{}\mathclose{ \left\lparen 1 \right\rparen } \end{math}.
On the remaining compact wall
interval the planar
horizontal speed is strictly negative by the argument following \eqref{refpatch:rearlevel}.
In a
fixed neighborhood we therefore have \begin{math} d^{\prime} \geq c > 0 \end{math} and
\begin{math} Y^{\prime} \leq CY + E_{h} \end{math}. Gronwall's inequality keeps
\begin{math} Y = o \mathopen{}\mathclose{ \left\lparen 1 \right\rparen } \end{math} until the section is
reached in bounded additional
time.
All comparisons hold up to a first exit, since \begin{math}h\end{math} is comparable to
its entry value on these time intervals.
\end{proof}

\section{Estimates for the moving boundary}
\label{sec:coupled}

We now estimate how far the upper boundary moves from the reference
arc. Section~\ref{sec:material} controls the fluid returning from the
lower edge.
We still have to account for the velocity induced at the
front by the upper edge itself.
We estimate the two effects separately to obtain
\eqref{selection:front} and \eqref{selection:head}.

\noindent
\begin{minipage}{\linewidth}
\makeatletter \def\@captype{figure} \makeatother
\centering
\noindent\includegraphics[pagebox=cropbox]{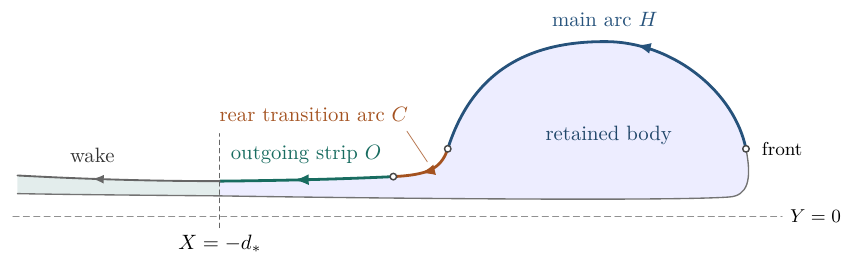}\par
\caption{The main arc \begin{math}H\end{math}, the rear arc \begin{math}C\end{math} and the outgoing
strip \begin{math}O\end{math}.
Circles mark the joins.
The dashed line is
\begin{math} X = - d_{*} \end{math}.
The gap and the thickness of the strip are enlarged.}
\label{fig:contour-pieces}
\end{minipage}\par\medskip

Given the data at \begin{math} Y = \rho \end{math}, we follow the boundary along \begin{math} H, C, O \end{math}
to the section \begin{math} X = - d_{*} \end{math} (Proposition~\ref{lem:mainbound}).
There we
estimate the outgoing strip together with its continuation into the wake
(Appendix~\ref{rev:release}).

In the opposite direction, Proposition~\ref{front:estimate} estimates the
data at \begin{math} Y = \rho \end{math} in terms of the perturbation on \begin{math}H\end{math}.
If its size is
\begin{math}\mathcal{Y}\end{math}, the contribution to the flux is at most
\begin{math} C \mathcal{Y}/\sqrt{L} \end{math} and that to the velocity on \begin{math}H\end{math} is at most
\begin{math} C \mathcal{Y}/L \end{math}, where \begin{math} L = \log \mathopen{}\mathclose{ \left\lparen
e/\rho \right\rparen }
\end{math}.
To get these different powers
of \begin{math}L\end{math} we keep the common translation of the two front graphs separate
from their slopes.

\subsection{Transport on the main arc, the rear arc and the outgoing strip}
\label{head:section}

The arcs \begin{math} H, C \end{math} meet at height \begin{math}\rho\end{math} and
\begin{math} C, O \end{math} at horizontal distance \begin{math}\rho\end{math} from the rear
center.
In travel time \begin{math} ds = d \ell/Q \end{math} the lengths of
\begin{math}C\end{math} and \begin{math}O\end{math} are
\begin{math} \ell_{C} \sim \mathopen{}\mathclose{ \left\lparen \log L \right\rparen } /L \end{math} and
\begin{math} T_{O} \sim \log L \end{math}.
It is the short time on \begin{math}C\end{math} that
compensates for the large velocity gradient there.

To evaluate \begin{math} \mathcal{N}_{h} \mathopen{}\mathclose{ \left\lparen \phi \right\rparen } \end{math} in
\eqref{guide:states} we use the
continuation \begin{math}\mathcal{E}_{\mathrm{out}}u\end{math} of Subsection~\ref{guide:gluing}
for the perturbation \begin{math}u\end{math} of the stationary height.
Choose \begin{math} \ell_{o} < \ell \end{math}
in \eqref{release:stationaryjets} so that \begin{math} \mathopen{}\mathclose{ \left\lparen - 2\ell_{o}, 0
\right\rparen }
\end{math} lies in the
regular chart and \begin{math} \bar{g} \sim h \end{math} on \begin{math} \mathopen{}\mathclose{ \left\lparen
- 2\ell_{o},
\ell_{o} \right\rparen } \end{math}.
We can now follow \begin{math} \phi, w, z \end{math} across both joins.
All three satisfy equations with the same principal part.
On \begin{math}H\end{math} the
coefficient of the first derivative in \begin{math}A\end{math} stays away from zero. Thus
\begin{math}z\end{math} gives one derivative of \begin{math}w\end{math}, hence two of
\begin{math}\phi\end{math} (Lemma~\ref{ledger:geometry}).

\subsubsection{Matching the fluxes}
The endpoint terms on adjacent arcs must cancel at their common section.
To see this we take the same time
coordinate and origin for area on both sides.
For an area density \begin{math}v\end{math} let
\begin{math}a_{\phi}\end{math} be the local coefficient in the Hamiltonian variation and write
\begin{math} k = K_{\phi} v \end{math}, \begin{math} m = a_{\phi} v - k \end{math}.
With additional
transport speed \begin{math}e\end{math} relative to the moving section, the flux of \begin{math}v\end{math}
is \begin{math} j = m + ev \end{math}.
Since the whole curve induces the potential \begin{math}k\end{math}, it has the same value on both sides.
Adding it to the two currents gives
\begin{equation}
  \label{head:matching}
  j_{i} = j_{j} \quad \Longleftrightarrow \quad
  D_{i} = D_{j}, \qquad D = \mathopen{}\mathclose{ \left\lparen a_{\phi} + e \right\rparen } v.
\end{equation}
At the entrance from the front and at the join of \begin{math}H\end{math} and \begin{math}C\end{math} we
use oriented
\begin{math}Y\end{math} and its conjugate horizontal area coordinate.
Between \begin{math}C\end{math} and
\begin{math}O\end{math} we use
oriented \begin{math}X\end{math} and its conjugate vertical coordinate (Lemma~\ref{rear:transit}).

For a change of parameter \begin{math} \widehat{s} = F \mathopen{}\mathclose{ \left\lparen \tau, s
\right\rparen } \end{math},
with \begin{math} J
  = F_{s} > 0 \end{math}, area
conservation gives \begin{math} \widehat{v} = v/J \end{math} and \begin{math} \widehat{a}_{\phi} =
Ja_{\phi} \end{math}.
The speed \begin{math}e_{0}\end{math} before subtracting the motion of the section becomes
\begin{math} Je_{0} + F_{\tau} \end{math}.
Since the section speed becomes \begin{math} Js_{*}^{\prime} +
F_{\tau} \end{math},
the relative speed is \begin{math} \widehat{e} = Je \end{math}.
In particular \begin{math}j\end{math} and
\begin{math}D\end{math} are invariant.
Integrating \begin{math} - m\,\partial_{s} \mathopen{}\mathclose{ \left\lparen m + ev \right\rparen }
\end{math} by parts gives
the endpoint term
\begin{math} - \mathcal{B}/2 \end{math} with the appropriate orientation, where
\begin{equation}
  \label{head:boundary}
  \mathcal{B} = m^{2} + a_{\phi} e v^{2} - 2evk
  = j^{2} - \frac{e}{a_{\phi} + e}\,D^{2},
\end{equation}
as one sees by expanding \begin{math}j^{2}\end{math}.
Both \begin{math}D\end{math} and \begin{math} e/
\mathopen{}\mathclose{ \left\lparen a_{\phi} + e \right\rparen } \end{math} agree across
the join.
With the same energy multiplier on both sides the two endpoint terms
therefore cancel.

\subsubsection{The main arc}
On \begin{math} H \mathopen{}\mathclose{ \left\lparen \tau \right\rparen } =
\mathopen{}\mathclose{ \left\lparen s_{-} \mathopen{}\mathclose{ \left\lparen \tau
\right\rparen }, s_{+} \mathopen{}\mathclose{ \left\lparen \tau
\right\rparen } \right\rparen } \end{math} we use weighted decay in the middle and retain both traces near the
ends.
The entrance is at \begin{math}s_{-}\end{math}.
As in Subsection~\ref{spectral:section},
write \begin{math} A_{0} = - \partial_{s} + \mathcal{T} \end{math},
\begin{math} \mathcal{T} = \partial_{s} K \end{math}, \begin{math} P_{c} = I - P \end{math} with
\begin{math}P\end{math} the projection onto the span of \begin{math} d, m \end{math} along \begin{math} \mathcal
X \end{math}, and
\begin{math} W = e^{ - bs } \end{math}. For
\begin{math} S_{L} = \mathopen{}\mathclose{ \left\lparen \pi/4 \right\rparen } \log L \end{math} take smooth
\begin{math} \chi, \theta_{-}, \theta_{+} \end{math} with
\begin{equation*}
  \chi^{2} + \theta_{-}^{2} + \theta_{+}^{2} = 1, \qquad
  \chi = 1 \quad \mathopen{}\mathclose{ \left\lparen \mathopen{}\mathclose{ \left\lvert s \right\rvert } \leq
    S_{L} \right\rparen }, \qquad \chi = 0 \quad
  \mathopen{}\mathclose{ \left\lparen \mathopen{}\mathclose{ \left\lvert s \right\rvert } \geq
  2S_{L} \right\rparen },
  \qquad \operatorname{supp} \theta_{\pm} \subset \mathopen{}\mathclose{ \left\lbrace \pm s \geq S_{L} \right\rbrace },
\end{equation*}
with first derivatives in space and time of order \begin{math}S_{L}^{-1}\end{math}. Since
\begin{math} s_{\pm} = \pm \pi \log L + O \mathopen{}\mathclose{ \left\lparen 1 \right\rparen } \end{math} by
Lemma~\ref{spectral:contact}, \begin{math} v^{\circ} = \chi v \end{math} extends by zero to
\begin{math}\mathbb{R}\end{math}.

If \begin{math} U_{\tau} + cU_{s} = \mathcal{C}_{\tau} U + WF \end{math} with
\begin{math} c \geq c_{0} \end{math}, \begin{math} \mathopen{}\mathclose{ \left\lVert c_{s} \right\rVert }_{\infty} +
\mathopen{}\mathclose{ \left\lVert \mathcal{C}_{\tau} \right\rVert }_{ 2 \to 2 } \leq C \end{math}, and \begin{math} c
\mathopen{}\mathclose{ \left\lparen \tau, \ell \right\rparen } - \ell^{\prime} \geq c_{0} \end{math} on
\begin{math} J_{0} = \mathopen{}\mathclose{ \left\lbrack t_{0}, t_{1} \right\rbrack } \end{math}
(\begin{math} \mathopen{}\mathclose{ \left\lvert J_{0}
\right\rvert } \leq 1 \end{math}), the energy identity on
\begin{math} \mathopen{}\mathclose{ \left\lparen s_{-}, \ell \right\rparen } \end{math}, whose endpoint terms
are \begin{math} \tfrac{1}{2}
\mathopen{}\mathclose{ \left\lparen c \mathopen{}\mathclose{ \left\lparen \ell \right\rparen } - \ell^{\prime}
\right\rparen } \mathopen{}\mathclose{ \left\lvert U
\mathopen{}\mathclose{ \left\lparen \ell \right\rparen } \right\rvert }^{2} \end{math}
and \begin{math} - \tfrac{1}{2} \mathopen{}\mathclose{ \left\lparen c \mathopen{}\mathclose{ \left\lparen
s_{-} \right\rparen } - s_{-}^{\prime}
\right\rparen } \mathopen{}\mathclose{ \left\lvert
U \mathopen{}\mathclose{ \left\lparen s_{-} \right\rparen } \right\rvert }^{2} \end{math}, gives \begin{math}
\mathopen{}\mathclose{ \left\lVert U
\mathopen{}\mathclose{ \left\lparen \ell
\right\rparen } \right\rVert }_{ L^{2} \mathopen{}\mathclose{ \left\lparen J_{0} \right\rparen } } \leq C
\mathcal{D}_{\mathrm{in}} \end{math},
where
\begin{equation*}
  \mathcal{D}_{\mathrm{in}} = \mathopen{}\mathclose{ \left\lVert U \mathopen{}\mathclose{ \left\lparen t_{0}
    \right\rparen } \right\rVert }_{2} +
  \mathopen{}\mathclose{ \left\lVert \sqrt{\mathopen{}\mathclose{ \left\lparen c
    \mathopen{}\mathclose{ \left\lparen s_{-} \right\rparen } - s_{-}^{\prime} \right\rparen }_{+}}\,U
  \mathopen{}\mathclose{ \left\lparen s_{-} \right\rparen } \right\rVert }_{ L^{2}
    \mathopen{}\mathclose{ \left\lparen J_{0} \right\rparen } }
  + \mathopen{}\mathclose{ \left\lVert U \right\rVert }_{ L^{2} \mathopen{}\mathclose{ \left\lparen J_{0}
    \times H \right\rparen } } +
  \mathopen{}\mathclose{ \left\lVert WF \right\rVert }_{ L^{2} \mathopen{}\mathclose{ \left\lparen J_{0}
    \times H \right\rparen } }.
\end{equation*}
If \begin{math} I \mathopen{}\mathclose{ \left\lparen \tau \right\rparen } =
\mathopen{}\mathclose{ \left\lparen s_{1} \mathopen{}\mathclose{ \left\lparen \tau
\right\rparen }, s_{2} \mathopen{}\mathclose{ \left\lparen \tau
\right\rparen } \right\rparen } \subset H \mathopen{}\mathclose{ \left\lparen \tau \right\rparen } \end{math}
has flow-time width at most
\begin{math}\ell_{I}\end{math} and \begin{math} c - s_{\theta}^{\prime} \geq c_{0} \end{math} at
each \begin{math} s_{\theta} = \mathopen{}\mathclose{ \left\lparen 1 - \theta \right\rparen } s_{1} + \theta
s_{2} \end{math},
integrating this bound in \begin{math}\theta\end{math} gives
\begin{equation}
  \label{head:localobs}
  \mathopen{}\mathclose{ \left\lVert \mathbf{1}_{I} U \right\rVert }_{ L^{2}
    \mathopen{}\mathclose{ \left\lparen J_{0} \times H \right\rparen } } \leq C
  \sqrt{\ell_{I}}\,\mathcal{D}_{\mathrm{in}}.
\end{equation}
At the entrance, \begin{math} a_{\phi} + e = c \mathopen{}\mathclose{ \left\lparen s_{-} \right\rparen } -
s_{-}^{\prime} \geq
c_{0} \end{math}
and \begin{math} \mathopen{}\mathclose{ \left\lparen a_{\phi} + e \right\rparen } \gamma = j_{\mathrm{in}} +
\mathopen{}\mathclose{ \left\lparen K_{\phi} v
\right\rparen }_{\mathrm{in}} \end{math} with \begin{math} \gamma = v \mathopen{}\mathclose{ \left\lparen s_{-}^{+}
\right\rparen } \end{math}.
The weighted incoming trace for \begin{math} U = Wv \end{math} is therefore bounded by
\begin{math} c_{0}^{ - 1/2 } \end{math} times \begin{math} \mathopen{}\mathclose{ \left\lVert W
\mathopen{}\mathclose{ \left\lparen j_{\mathrm{in}} +
\mathopen{}\mathclose{ \left\lparen K_{\phi} v \right\rparen }_{\mathrm{in}} \right\rparen } \right\rVert }_{
L^{2} \mathopen{}\mathclose{ \left\lparen
J_{0} \right\rparen } } \end{math}, and Lemma~\ref{prelim:shells}(i) bounds the
squared norm of the adjacent potential row by \begin{math} O \mathopen{}\mathclose{ \left\lparen L^{-1}
\right\rparen } \end{math} (and
similarly at the exit).

The two moments of \begin{math}g\end{math} vanish on the whole body.
We need to estimate the errors made
by retaining only the central part of the arc.
For \begin{math}w\end{math} and \begin{math}z\end{math} we also
have to recover
the translation produced by \begin{math}A_{0}\end{math} through the mixed moment.
\begin{lemma}\label{head:reconstruction}
For \begin{math} v = \phi, w, z \end{math} let \begin{math} v^{\circ} = \chi v \end{math} be
extended by zero.
With \begin{math}m\end{math} the translation mode and \begin{math} \ell_{\mathrm{ph}}
\mathopen{}\mathclose{ \left\lparen v \right\rparen } = \mathopen{}\mathclose{ \left\langle M \zeta^{\prime},
v \right\rangle } /I_{*} \end{math} put
\begin{equation*}
  \phi_{*} = \phi^{\circ}, \qquad
  w_{*} = w^{\circ} - m \ell_{\mathrm{ph}} \mathopen{}\mathclose{ \left\lparen P_{c} \phi^{\circ}
    \right\rparen }, \qquad
  z_{*} = z^{\circ} - m \ell_{\mathrm{ph}} \mathopen{}\mathclose{ \left\lparen P_{c} w^{\circ} \right\rparen }.
\end{equation*}
Suppose \begin{math}f_{B}\end{math} satisfies \eqref{intro:fit} and put
\begin{math} D_{H} = \sum_{ u = \phi, w, z } \mathopen{}\mathclose{ \left\lVert
Wu \right\rVert }_{ L^{2} \mathopen{}\mathclose{ \left\lparen H \right\rparen } } \end{math}.
Then for every fixed
\begin{math}N\end{math},
\begin{equation}
  \lVert WPv_{*}\rVert_{L^{2} \lparen \mathbb{R} \rparen }
  \leq P_{0} \lparen L \rparen \mathopen{}\mathclose{ \left\{\rho^{3} + \rho \mathcal{B}_{F} + \rho \mathcal{Y}_{G} +
    \mathcal{Y}_{G}^{2}/h \right\} }
  + C_{N} L^{ -N }D_{H},
  \label{head:finitebound}
\end{equation}
where \begin{math}\mathcal{B}_{F}\end{math} measures the front input in \eqref{front:bulk}
and \begin{math}\mathcal{Y}_{G}\end{math} is the spatial norm of Subsection~\ref{head:section}.
\end{lemma}
\begin{proof}
\emph{Step 1.
Restricting the moments to \begin{math}H\end{math}.} The moments of \begin{math}f_{B}\end{math} agree with
those of the reference body by Proposition~\ref{refpatch:reference}.
We first
estimate the error due to the cutoff.
The two tests \begin{math} d_{j} = y, \zeta \end{math} satisfy
\begin{math} \mathopen{}\mathclose{ \left\lvert d_{j} \right\rvert } + Y \mathopen{}\mathclose{ \left\lvert
\partial_{Y} d_{j} \right\rvert } \leq
YP_{1} \mathopen{}\mathclose{ \left\lparen L_{Y} \right\rparen } \end{math}, while on \begin{math}
\mathopen{}\mathclose{ \left\lbrace \pm s \geq S_{L}
\right\rbrace } \end{math} we have \begin{math} p = \log \mathopen{}\mathclose{ \left\lparen 1/Y
\right\rparen } \geq cL^{ 1/4 }
\end{math} and \begin{math} W^{ \pm1 } \leq Cp^{ \pi b } \end{math}.
Thus \begin{math}
\mathopen{}\mathclose{ \left\lVert
\mathopen{}\mathclose{ \left\lparen 1 - \chi \right\rparen } d_{j}/W \right\rVert }_{2} +
\mathopen{}\mathclose{ \left\lVert \chi_{s} d_{j}/W \right\rVert }_{2} \leq C_{N} L^{ - N } \end{math} for
every \begin{math}N\end{math}. Lemma~\ref{spectral:kernel}
gives the same decay for \begin{math} \mathopen{}\mathclose{ \left\lbrack \mathcal{T}^{*}, \chi
\right\rbrack } d_{j} \end{math}.
By Cauchy--Schwarz, cutting off \begin{math}v\end{math} changes either pairing by at most \begin{math}
C_{N} L^{ - N } D_{H} \end{math}.

Outside \begin{math}H\end{math} we get \begin{math} \rho^{3} P_{3} \mathopen{}\mathclose{ \left\lparen L
\right\rparen } \end{math}
on the contact disks, \begin{math} P_{5} \mathopen{}\mathclose{ \left\lparen L \right\rparen } \rho
\mathcal{B}_{F} \end{math} on the
front arc by \eqref{front:primitive} and Hardy's inequality, and
\begin{math} P_{4} \mathopen{}\mathclose{ \left\lparen L \right\rparen } \rho \mathcal{Y}_{G} \end{math} on
\begin{math} C \cup O \end{math} since \begin{math} \int_{\rho}^{ d_{*} } H \mathopen{}\mathclose{ \left\lparen d
\right\rparen }^{2}\,dd/ \mathopen{}\mathclose{ \left\lparen dL_{d} \right\rparen } \leq C \rho^{2}/L^{3} \end{math}.
In an area chart the moment is the integral of the test over the strip between the two
graphs.
Replacing its average across that strip by the value on the planar arc costs at most
\begin{math} P_{5} \mathopen{}\mathclose{ \left\lparen L \right\rparen } \mathopen{}\mathclose{ \left\lparen
h/\rho + \mathcal{Y}_{G}/h \right\rparen }
\mathcal{Y}_{G} \end{math}.
Here we
used the reference displacement
from \eqref{refpatch:ball} and the spatial bound on the moving graph.
Since \begin{math} h/\rho \leq C \rho \end{math},
this gives the asserted bound for \begin{math}\phi^{\circ}\end{math}.

\emph{Step 2.
Recovering the translation components of \begin{math}w\end{math} and
\begin{math}z\end{math}.} For \begin{math} A_{0} = - D_{s} M \end{math} the only component
removed by the constraint on \begin{math}\mathcal{X}\end{math} is a translation.
Its coefficient
is \begin{math} \ell_{\mathrm{ph}} \mathopen{}\mathclose{ \left\lparen v \right\rparen } =
\mathopen{}\mathclose{ \left\langle M \zeta^{\prime}, v
\right\rangle } /I_{*} \end{math}.
Write
\begin{equation*}
  P_{d} v = \frac{ \mathopen{}\mathclose{ \left\langle y, v \right\rangle } }{3I_{*}}d, \qquad
  P_{m} v = \frac{\mathopen{}\mathclose{ \left\langle \zeta, v \right\rangle } }{I_{*}} m, \qquad
  P_{c} = I - P_{d} - P_{m}.
\end{equation*}
By \eqref{spectral:generator} and \eqref{spectral:shapeids},
\begin{align}
  A_{0} & = B + m \ell_{\mathrm{ph}}, \qquad A_{0} m = 0, \qquad A_{0} d = c_{*} m,
  \qquad \ell_{\mathrm{ph}} \mathopen{}\mathclose{ \left\lparen m \right\rparen } = 0, \quad
    \ell_{\mathrm{ph}} \mathopen{}\mathclose{ \left\lparen d
    \right\rparen } =
  c_{*}, \notag\\
  P_{c} A_{0} & = BP_{c}, \qquad
  P_{d} A_{0} = 0. \label{raw:triangular}
\end{align}
Let \begin{math}\mathcal{D}_{\mathrm{rec}}\end{math} denote the right side of
\eqref{head:finitebound}, allowing an increase of the fixed polynomial.
For \begin{math} l = y, \zeta
\end{math} we have
\begin{equation}
  \label{head:dualcomparison}
  \mathopen{}\mathclose{ \left\lvert \mathopen{}\mathclose{ \left\langle l, w^{\circ} - A_{0} \phi^{\circ}
    \right\rangle } \right\rvert }
  + \mathopen{}\mathclose{ \left\lvert \mathopen{}\mathclose{ \left\langle l, z^{\circ} - A_{0} w^{\circ}
    \right\rangle } \right\rvert }
  \leq C \mathcal{D}_{\mathrm{rec}}.
\end{equation}
In the area charts we have \begin{math} w = \int_{0}^{1} D \mathcal{N}_{h}
\mathopen{}\mathclose{ \left\lparen \theta \phi \right\rparen }
\mathopen{}\mathclose{ \left\lbrack \phi \right\rbrack } \,d \theta \end{math} and \begin{math} z = D \mathcal{N}_{h}
\mathopen{}\mathclose{ \left\lparen \phi \right\rparen } \mathopen{}\mathclose{ \left\lbrack w \right\rbrack }
\end{math}.
For a separated microscopic
source use the signed
difference of areas in the first identity.
It suffices to compare
\begin{equation*}
 \mathopen{}\mathclose{ \left\langle \chi l, D \mathcal{N}_{h} \mathopen{}\mathclose{ \left\lparen \theta
   \phi \right\rparen } \mathopen{}\mathclose{ \left\lbrack u
   \right\rbrack } \right\rangle }
  \quad\text{and} \quad \mathopen{}\mathclose{ \left\langle l, A_{0} \mathopen{}\mathclose{ \left\lparen
    \chi u \right\rparen } \right\rangle }, \qquad
    u = \phi, w.
\end{equation*}
In the first pairing transfer the derivative to \begin{math} \chi l \end{math} using the flux
\begin{math} c_{\theta} u - K_{\theta} u \end{math} of Lemma~\ref{ledger:geometry}.
In the second
commute \begin{math}\chi\end{math} with \begin{math}A_{0}\end{math} as in Step~1.
There is no
boundary term.
On \begin{math} \mathopen{}\mathclose{ \left\lvert s \right\rvert } \leq 3S_{L} \end{math} the chart
lengths and speeds are at least \begin{math} \exp \mathopen{}\mathclose{ \left\lparen - CL^{ 3/4 }
\right\rparen } \end{math}. The
change of parametrization in scaled \begin{math}C^{1}\end{math} is at most \begin{math} \Delta =
P \lparen L \rparen e^{CL^{ 3/4 }} \mathopen{}\mathclose{ \left\lparen h + \mathcal{Y}_{G} + \mathcal{B}_{F}
\right\rparen } \end{math}.
This changes the layer, its local coefficient and the metric and frame terms by at most
\begin{math} P \mathopen{}\mathclose{ \left\lparen L \right\rparen } \Delta \end{math}.
Indeed a strip of thickness
\begin{math}b\end{math} costs \begin{math} Cb \mathopen{}\mathclose{ \left\lparen 1 +
\mathopen{}\mathclose{ \left\lvert \log b \right\rvert }
\right\rparen } \end{math} on comparable charts.
Use Schur's test in a common chart, adding the heights
for the reflected term, and divide the displaced area by the distance for separated sources.

On \begin{math}H\end{math} we still have to consider \begin{math} \mathopen{}\mathclose{ \left\lvert s
\right\rvert } > 3S_{L} \end{math}.
The source height \begin{math}Y^{\prime}\end{math} is at most \begin{math} Ce^{-cL^{ 3/4 }} \end{math},
whereas \begin{math} Y \geq e^{-CL^{ 1/2 }} \end{math} on \begin{math}\operatorname{supp}\chi\end{math}. Hence
\begin{equation*}
  \frac{Y^{\prime}}{Y} \leq C\exp \mathopen{}\mathclose{ \left\lparen - cL^{ 3/4 } + CL^{ 1/2 } \right\rparen }
  \leq C_{N}L^{ -N }
\end{equation*}
for every \begin{math}N\end{math}.
After reflection this part is bounded by \begin{math} C_{N}L^{ -N
}D_{H} \end{math}.

For \begin{math}C\end{math}, \begin{math}O\end{math} and the front we use
\begin{equation*}
  \mathopen{}\mathclose{ \left\lvert D_{s} \mathopen{}\mathclose{ \left\lparen \chi l \right\rparen }
    \right\rvert } \frac{CY^{\prime}}{Y}
  \leq CP \mathopen{}\mathclose{ \left\lparen L_{Y} \right\rparen } Y^{\prime}.
\end{equation*}
It remains to estimate the first height moment. Step~1 and
\eqref{front:primitive} give \begin{math} P \mathopen{}\mathclose{ \left\lparen L \right\rparen } \rho
\mathopen{}\mathclose{ \left\lparen
\mathcal{Y}_{G} + \mathcal{B}_{F} \right\rparen } \end{math},
with an additional \begin{math} P \mathopen{}\mathclose{ \left\lparen L \right\rparen } \rho^{3} \end{math}
from the separated
microscopic area.
Using the provisional front bound
\begin{math} \Delta \leq P \mathopen{}\mathclose{ \left\lparen L \right\rparen }
\mathopen{}\mathclose{ \left\lparen \rho + \mathcal{Y}_{G}/h
\right\rparen } \end{math}
we obtain \eqref{head:dualcomparison}.

Step~1 gives the two moment bounds for
\begin{math}\phi^{\circ}\end{math}.
Apply \eqref{raw:triangular} and \eqref{head:dualcomparison}
successively, using \begin{math} P_{m} A_{0} u = m \ell_{\mathrm{ph}} \mathopen{}\mathclose{ \left\lparen u
\right\rparen } \end{math}
and boundedness of the finite functionals on \begin{math}L^{2}_{W}\end{math}. Suppressing
circles on the central densities, this gives
\begin{equation*}
  \lVert P_{d} \phi \rVert + \lVert P_{m} \phi \rVert + \lVert P_{d}w \rVert + \lVert P_{d}z \rVert \leq P \lparen
L \rparen \mathcal{D}_{\mathrm{rec}},
\end{equation*}
and
\begin{align}
  \mathopen{}\mathclose{ \left\lVert P_{m} w - m \ell_{\mathrm{ph}} \mathopen{}\mathclose{ \left\lparen P_{c}
    \phi \right\rparen } \right\rVert } & \leq
  P \mathopen{}\mathclose{ \left\lparen L \right\rparen } \mathcal{D}_{\mathrm{rec}}, \notag\\
  \mathopen{}\mathclose{ \left\lVert P_{m} z - m \ell_{\mathrm{ph}} \mathopen{}\mathclose{ \left\lparen P_{c}
    w \right\rparen } \right\rVert } & \leq P
  \mathopen{}\mathclose{ \left\lparen L \right\rparen } \mathcal{D}_{\mathrm{rec}}.
  \label{raw:phase}
\end{align}
Reconstructing \begin{math}\phi\end{math}, then \begin{math}w\end{math}, and then
\begin{math}z\end{math} yields
\begin{equation*}
  \sum_{ v = \phi, w, z } \mathopen{}\mathclose{ \left\lVert v^{\circ} \right\rVert }_{ L^{2}_{W}
    \mathopen{}\mathclose{ \left\lparen \mathbb{R} \right\rparen } }
  \leq C \sum_{ v = \phi, w, z } \mathopen{}\mathclose{ \left\lVert P_{c} v^{\circ} \right\rVert }_{ L^{2}_{W}
  \mathopen{}\mathclose{ \left\lparen \mathbb{R} \right\rparen } }
  + C P \mathopen{}\mathclose{ \left\lparen L \right\rparen } \mathcal{D}_{\mathrm{rec}}.
\end{equation*}

\emph{Step 3.
The translation term in the continuous equation.} Let
\begin{math} S \mathopen{}\mathclose{ \left\lparen \phi \right\rparen } \end{math} denote the area graph
velocity produced by the
constant vector \begin{math}\mathbf{e}_{X}\end{math}, and
\begin{math} S_{0} = S \mathopen{}\mathclose{ \left\lparen 0 \right\rparen } \end{math}.
The difference
\begin{math}\alpha\end{math} between the
actual and reference
speeds, after
subtracting the uniform part of the wake velocity, is given in
\eqref{head:phase-size}.
Its contributions to \begin{math}\mathcal{T}_{\tau}\end{math} and
\begin{math}\mathcal{R}\end{math} are respectively \begin{math} - \alpha
\mathopen{}\mathclose{ \left\lparen S \mathopen{}\mathclose{ \left\lparen \phi
\right\rparen } - S_{0} \right\rparen }, \qquad - \alpha S_{0} \end{math}.
In taking a shape derivative hold
\begin{math}\alpha\end{math} fixed.
Put \begin{math} K_{\mathrm{tr}} = AS
\mathopen{}\mathclose{ \left\lparen \phi \right\rparen } -
DS \mathopen{}\mathclose{ \left\lparen \phi \right\rparen } w \end{math}.
The terms involving \begin{math}\alpha\end{math} in
\eqref{head:w} and \eqref{head:z}, including the transport, are
\begin{equation}
  \label{raw:phase-transport}
  \begin{split}
  \mathopen{}\mathclose{ \left\lparen w_{\tau} \right\rparen }_{\mathrm{tr}} & = - \alpha
    \mathopen{}\mathclose{ \left\lparen DS\,w + K_{\mathrm{tr}}
    \right\rparen }, \\
  \mathopen{}\mathclose{ \left\lparen z_{\tau} \right\rparen }_{\mathrm{tr}} & = - \alpha
    \mathopen{}\mathclose{ \left\lparen DS\,z + DK_{\mathrm{tr}}
    \mathopen{}\mathclose{ \left\lbrack w \right\rbrack }
  + AK_{\mathrm{tr}} + D^{2} S \mathopen{}\mathclose{ \left\lbrack w, w \right\rbrack } \right\rparen }.
  \end{split}
\end{equation}
Indeed the centered commutator is
\begin{math} - \alpha \mathopen{}\mathclose{ \left\lparen K_{\mathrm{tr}} - AS_{0} \right\rparen } \end{math}. The
\begin{math}AS_{0}\end{math} term cancels against
\begin{math} A \mathcal{R}_{\mathrm{tr}} \end{math}.
At the next order
\begin{math} A^{2} S_{0} \end{math} cancels in the same way and \begin{math} DA
\mathopen{}\mathclose{ \left\lbrack w \right\rbrack }
S_{0} = DA \mathopen{}\mathclose{ \left\lbrack S_{0} \right\rbrack } w \end{math} cancels the other reference
term.
In particular
\begin{math} K_{\mathrm{tr}} \mathopen{}\mathclose{ \left\lparen 0 \right\rparen } = A
\mathopen{}\mathclose{ \left\lparen 0 \right\rparen } S_{0} \end{math}.

Keep \begin{math}DS\end{math} in the transport operator. With
\begin{math} Z = \mathcal{Y}_{G} + \mathcal{B}_{F} \end{math} we claim in the regular source norms
\begin{equation}
  \label{head:phase-cost}
  \mathopen{}\mathclose{ \left\lVert K_{\mathrm{tr}} \right\rVert }_{2} + \mathopen{}\mathclose{ \left\lVert
    AK_{\mathrm{tr}} \right\rVert }_{2} +
  \mathopen{}\mathclose{ \left\lVert DK_{\mathrm{tr}} \mathopen{}\mathclose{ \left\lbrack w \right\rbrack }
    \right\rVert }_{2} + \mathopen{}\mathclose{ \left\lVert D^{2} S
    \mathopen{}\mathclose{ \left\lbrack
  w, w \right\rbrack } \right\rVert }_{2}
  \leq P \lparen L \rparen \big \lparen \rho + Z/h\big \rparen.
\end{equation}
To see the origin of the reference term, project the enlarged chart onto a fixed line. Then
\begin{math} S = c_{2} - c_{1} \partial_{x} g \end{math} and \begin{math} w = \mathcal{V}
\mathopen{}\mathclose{ \left\lparen g
\right\rparen } - \mathcal{V} \mathopen{}\mathclose{ \left\lparen g_{*} \right\rparen } \end{math}, so
\begin{equation*}
  K_{\mathrm{tr}} = \mathopen{}\mathclose{ \left\lparen D \mathcal{V} \mathopen{}\mathclose{ \left\lparen g
    \right\rparen } S \mathopen{}\mathclose{ \left\lparen g
    \right\rparen } - DS\,\mathcal{V}
  \mathopen{}\mathclose{ \left\lparen g \right\rparen } \right\rparen }
  + DS\,\mathcal{V} \mathopen{}\mathclose{ \left\lparen g_{*} \right\rparen }.
\end{equation*}
The bracket translates both points together.
The planar part vanishes.
There remain \begin{math}
\mathopen{}\mathclose{ \left\lparen
\partial_{X} + \partial_{ X^{\prime} } \right\rparen } G_{h} \end{math} and
\begin{math} \mathopen{}\mathclose{ \left\lparen \lambda - hv \right\rparen } Y \end{math}.
The kernel has a factor
\begin{math}h\end{math} by \eqref{ref:kernel-parameter}. Lemma~\ref{ledger:geometry} bounds the
velocity trace, one travel derivative and one variation along \begin{math}w\end{math} by
\begin{math} P \mathopen{}\mathclose{ \left\lparen L \right\rparen } \mathopen{}\mathclose{ \left\lparen h +
Z/h \right\rparen } \end{math}.

The term \begin{math} DS\,V \mathopen{}\mathclose{ \left\lparen g_{*} \right\rparen } \end{math} vanishes
wherever the reference
field is tangent.
On the
remaining charts \begin{math}DS\end{math} costs at most \begin{math}C/\ell\end{math}, with \begin{math} \ell
  \geq \sqrt{h}/P \lparen L \rparen \end{math}, and
vanishes on the front charts over \begin{math}Y\end{math}.
The reference error from \eqref{refpatch:frontdefect}
therefore contributes at most \begin{math} \rho P \mathopen{}\mathclose{ \left\lparen L \right\rparen }
\end{math} after restoring
the area factor.
The change
to curved area coordinates has bounded divided coefficient. By
\begin{math}H^{1}\end{math} embedding, \begin{math} D^{2} S \mathopen{}\mathclose{ \left\lbrack w, w
\right\rbrack } = O \mathopen{}\mathclose{ \left\lparen P
\mathopen{}\mathclose{ \left\lparen L \right\rparen } \mathopen{}\mathclose{ \left\lparen Z/h
\right\rparen }^{2} \right\rparen } \end{math}.

At outflow the commutator \begin{math} \mathcal{D} u = \partial_{y} \mathcal{E}_{\mathrm{out}} u -
\mathcal{E}_{\mathrm{out}} \mathopen{}\mathclose{ \left\lparen \partial_{y} u \right\rparen } \end{math} is
\begin{equation*}
  \mathcal{D} u = \chi_{\mathrm{out}}^{\prime} \mathopen{}\mathclose{ \left\lparen y \right\rparen }
    \mathopen{}\mathclose{ \left\lbrace 3u
    \mathopen{}\mathclose{ \left\lparen - y \right\rparen } - 2u
  \mathopen{}\mathclose{ \left\lparen - 2y \right\rparen } \right\rbrace }
  + 6 \chi_{\mathrm{out}} \mathopen{}\mathclose{ \left\lparen y \right\rparen }
    \mathopen{}\mathclose{ \left\lbrace u^{\prime} \mathopen{}\mathclose{ \left\lparen - 2y
    \right\rparen } - u^{\prime}
  \mathopen{}\mathclose{ \left\lparen - y \right\rparen } \right\rbrace },
\end{equation*}
which vanishes at zero for \begin{math} u \in H^{2} \end{math} and satisfies \begin{math}
\mathopen{}\mathclose{ \left\lVert
\mathcal{D} u \right\rVert }_{ H^{1} } \leq C \mathopen{}\mathclose{ \left\lVert u \right\rVert }_{ H^{2} } \end{math}.
For the reference the bound is \begin{math} ChP \mathopen{}\mathclose{ \left\lparen L \right\rparen } \end{math} by
\eqref{release:stationaryjets}.
Transfer one tangential derivative and apply
Lemma~\ref{prelim:cauchy}(i) to its layer.
The lower gap, at distance at least
\begin{math} h/P \mathopen{}\mathclose{ \left\lparen L \right\rparen } \end{math}, contributes a high power of
\begin{math}h\end{math}.
This proves \eqref{head:phase-cost}.
At the front we translate the
joined contour as in Lemma~\ref{lem:frontsources}.
The proof of Proposition~\ref{prop:continuation}(i) recovers the
geometric norm in \eqref{head:finitebound} together with the energy.
\end{proof}

Above \begin{math} Y = \rho \end{math}, moving both kernel variables by a common chart with
rescaled \begin{math} C^{ 1, \alpha^{\prime} } \end{math} error \begin{math}\eta\end{math}
cancels the principal \begin{math} \mathopen{}\mathclose{ \left\lparen s - s^{\prime} \right\rparen }^{-1}
\end{math} singularity and
perturbs the planar layer by \begin{math} O \mathopen{}\mathclose{ \left\lparen \eta \right\rparen }
\end{math}, while the ring
prefactor \begin{math} \sqrt{\mu
\mu^{\prime}} \end{math} and
angular remainder add \begin{math} hP \mathopen{}\mathclose{ \left\lparen L \right\rparen } \end{math} by
Lemma~\ref{refpatch:kernel}.
\eqref{refpatch:ball} and the bootstrap bounds establish \begin{math}C^{1}\end{math} error
\begin{math} CL^{ - 1/2 } \end{math} and \begin{math} C^{ 1, \alpha } \end{math} norm
\begin{math}CL^{N}\end{math} (\begin{math} \alpha < 1/2 \end{math}), so H\"older interpolation
gives \begin{math} \eta = o \mathopen{}\mathclose{ \left\lparen 1 \right\rparen } \end{math} for \begin{math}
\alpha^{\prime} = \theta
\alpha \end{math}
(\begin{math} \theta < 1/ \mathopen{}\mathclose{ \left\lparen 1 + 2N \right\rparen } \end{math}) on shells
\begin{math} R \geq \rho \end{math}.
Straightening the reference speed \begin{math} a_{h} = 1 + O
\mathopen{}\mathclose{ \left\lparen h/ \mathopen{}\mathclose{ \left\lparen Y^{2} L_{Y} \right\rparen }
\right\rparen } \end{math} via \begin{math}
\sigma_{h} \mathopen{}\mathclose{ \left\lparen s
\right\rparen } = \int_{ s_{*} }^{s} a_{h}^{-1}\,dv \end{math} obeys \begin{math}
\mathopen{}\mathclose{ \left\lvert \sigma_{h}
  - s \right\rvert } \leq Ch \mathopen{}\mathclose{ \left\lparen 1 + Y^{-2} L_{Y}^{-2} \right\rparen }
    \end{math} and \begin{math}
    \mathopen{}\mathclose{ \left\lvert
D_{s} \partial_{\tau} \sigma_{h} \right\rvert } \leq Ch^{2} \mathopen{}\mathclose{ \left\lparen 1 + Y^{-2} L_{Y}^{-1}
\right\rparen } \end{math}.

Combining Proposition~\ref{spectral:lyapunov} on the central subarc with weighted transport
inequalities on the two end subarcs gives the dissipative energy estimate on the main arc
\begin{math}H\end{math}.

\begin{lemma}\label{lem:tail}
Write \begin{math} U = Wv \end{math}, \begin{math} W_{\pm} = W \mathopen{}\mathclose{ \left\lparen s_{\pm}
\right\rparen } \end{math},
and \begin{math} \gamma = v \mathopen{}\mathclose{ \left\lparen s_{-}^{+} \right\rparen } \end{math}. Define
\begin{equation*}
  D \mathopen{}\mathclose{ \left\lparen v \right\rparen } = \mathopen{}\mathclose{ \left\lVert WP_{c}
    v^{\circ} \right\rVert }_{2}^{2} + \mathopen{}\mathclose{ \left\lVert \theta_{-}
  U \right\rVert }_{2}^{2} +
  \mathopen{}\mathclose{ \left\lVert \theta_{+} U \right\rVert }_{2}^{2}.
\end{equation*}
There exists an energy \begin{math} E_{H} \mathopen{}\mathclose{ \left\lparen v \right\rparen } \end{math}
equivalent to
\begin{math} D \mathopen{}\mathclose{ \left\lparen v \right\rparen } \end{math} (with constants independent of
\begin{math}h\end{math} and \begin{math}T\end{math}) and constants
\begin{math} d_{0}, C > 0 \end{math} such that
\begin{equation}
  \label{head:tailfeedback}
  E_{H}^{\prime} + d_{0} E_{H} + d_{0} \mathopen{}\mathclose{ \left\lvert W_{+} v
    \mathopen{}\mathclose{ \left\lparen s_{+}^{-} \right\rparen } \right\rvert }^{2}
  \leq C \mathopen{}\mathclose{ \left\lparen \mathopen{}\mathclose{ \left\lVert WF \right\rVert }_{2}^{2} +
    \mathopen{}\mathclose{ \left\lvert W_{-} \gamma \right\rvert }^{2} +
  \varepsilon_{H}^{2} \mathopen{}\mathclose{ \left\lVert U \right\rVert }_{2}^{2} \right\rparen },
  \qquad \varepsilon_{H} = o \mathopen{}\mathclose{ \left\lparen 1 \right\rparen },
\end{equation}
where the norms of the end subarcs are taken on \begin{math} H \mathopen{}\mathclose{ \left\lparen \tau
\right\rparen } \end{math} for
a source \begin{math}F\end{math} on \begin{math}H\end{math} and the speeds above.
Summing over
the three states and applying Lemma~\ref{head:reconstruction} recovers their full weighted norms.
The exit requires no boundary datum.
More precisely, in \eqref{head:tailfeedback} we may replace
\begin{math} \mathopen{}\mathclose{ \left\lVert WF \right\rVert }_{2} \end{math} by
\begin{equation*}
  \mathfrak{f} \mathopen{}\mathclose{ \left\lparen \tau \right\rparen } = \mathopen{}\mathclose{ \left\lVert
    WP_{c} \mathopen{}\mathclose{ \left\lparen \chi F \right\rparen }
    \right\rVert }_{2} +
  \mathopen{}\mathclose{ \left\lVert \theta_{-} WF \right\rVert }_{2} + \mathopen{}\mathclose{ \left\lVert
    \theta_{+} WF \right\rVert }_{2}.
\end{equation*}
In \eqref{head:localobs} we may likewise replace the last term of
\begin{math}\mathcal{D}_{\mathrm{in}}\end{math} by \begin{math} \mathopen{}\mathclose{ \left\lVert
\mathfrak{f} \right\rVert }_{
L^{2} \mathopen{}\mathclose{ \left\lparen J_{0} \right\rparen } } \end{math}, keeping the full bulk norm of
\begin{math}U\end{math}.
\end{lemma}
\begin{proof}
\emph{Step 1.
Change of variable and commutators.} In the reference variable
\begin{math}s\end{math} the layer comparison gives
\begin{equation*}
  v_{\tau} + \partial_{s} \mathopen{}\mathclose{ \left\lparen cv \right\rparen } = \mathcal{T}_{H} v + F +
    \mathcal{D}_{\tau} v, \qquad
  \mathopen{}\mathclose{ \left\lVert W \mathcal{D}_{\tau} W^{-1} \right\rVert }_{ 2 \to2 } = o
    \mathopen{}\mathclose{ \left\lparen 1 \right\rparen }.
\end{equation*}
Let \begin{math} \widehat{s} = \sigma_{h} \mathopen{}\mathclose{ \left\lparen \tau, s \right\rparen }
\end{math} and \begin{math}
J = \partial_{s}\sigma_{h} = 1/a_{h} \end{math}.
The density transforms by \begin{math} \widehat{v}\,d\widehat{s} = v\,ds \end{math}.
A curve of speed \begin{math}c\end{math} has speed \begin{math} \widehat{c} = \partial_{\tau}\sigma_{h} +
Jc \end{math}
in the new variable.
In particular,
\begin{equation*}
  \mathopen{}\mathclose{ \left\lparen \partial_{\tau}\widehat{v}
  + \partial_{\widehat{s}} \mathopen{}\mathclose{ \left\lparen \widehat{c}\widehat{v} \right\rparen }
    \right\rparen } \mathopen{}\mathclose{ \left\lparen
    \tau, \sigma_{h} \mathopen{}\mathclose{ \left\lparen \tau, s \right\rparen } \right\rparen }
  = \frac{1}{J} \mathopen{}\mathclose{ \left\lparen \partial_{\tau}v + \partial_{s}
    \mathopen{}\mathclose{ \left\lparen cv \right\rparen }
    \right\rparen } \mathopen{}\mathclose{ \left\lparen \tau, s \right\rparen }.
\end{equation*}
Indeed the terms containing \begin{math}\partial_{\tau}J\end{math} cancel since
\begin{math} \partial_{\tau}J = \partial_{s}\partial_{\tau}\sigma_{h} \end{math}.
Comparing the tangential velocities by Lemma~\ref{prelim:cauchy}(i) we obtain
\begin{equation*}
 \mathopen{}\mathclose{ \left\lvert \widehat{c} - 1 \right\rvert } + \mathopen{}\mathclose{ \left\lvert
   \partial_{ \widehat{s} }
   \widehat{c} \right\rvert } = o \mathopen{}\mathclose{ \left\lparen 1 \right\rparen },
 \qquad \widehat{c} - \widehat{s}_{\pm}'\geq c_{0} > 0
 \quad\text{at the ends}.
\end{equation*}
On \begin{math} \mathopen{}\mathclose{ \left\lvert s \right\rvert } \leq3S_{L} \end{math} we have
\begin{math} \log \mathopen{}\mathclose{ \left\lparen 1/Y \right\rparen } \leq CL^{ 3/4 } \end{math}, and
interpolation gives
\begin{math} \mathopen{}\mathclose{ \left\lVert c - 1 \right\rVert }_{ C^{ 1, \alpha^{\prime} } } = o
\mathopen{}\mathclose{ \left\lparen 1
\right\rparen } \end{math}.
Denote the sum of these errors and the layer error by \begin{math}\delta_{L}\end{math}.

Set \begin{math} T_{W} = W \mathcal{T} W^{-1} \end{math}.
For any Lipschitz cutoff
\begin{math}b_{1}\end{math}, Schur's test and Lemma~\ref{spectral:kernel} give \begin{math}
\mathopen{}\mathclose{ \left\lVert
\mathopen{}\mathclose{ \left\lbrack T_{W}, b_{1} \right\rbrack } \right\rVert }_{ 2 \to 2 } \leq C
\mathopen{}\mathclose{ \left\lVert b_{1}^{\prime}
\right\rVert }_{\infty} \end{math}.
Along the same lines, if \begin{math}u\end{math} is supported on a single end where
\begin{math} p = \log \mathopen{}\mathclose{ \left\lparen 1/Y \right\rparen } \geq M \end{math}, the isometry
\begin{math} L^{2} \mathopen{}\mathclose{ \left\lparen
dp/\lambda \right\rparen } \to L^{2} \mathopen{}\mathclose{ \left\lparen dp \right\rparen } \end{math} yields
a vertical-line kernel whose
symmetric part is bounded by \begin{math} CM^{-1} \mathopen{}\mathclose{ \left\lvert r \right\rvert } e^{ C
\mathopen{}\mathclose{ \left\lvert
r \right\rvert } /M }/ \mathopen{}\mathclose{ \left\lvert \sinh r \right\rvert } \end{math} (\begin{math} r = p -
p^{\prime} \end{math}), while the curved-graph correction of Lemma~\ref{spectral:kernel} is
\begin{math} O \mathopen{}\mathclose{ \left\lparen M^{-2} \right\rparen } \end{math}, giving us \begin{math}
\mathopen{}\mathclose{ \left\lvert \Re \mathopen{}\mathclose{ \left\langle
T_{W} u, u \right\rangle } \right\rvert } \leq \mathopen{}\mathclose{ \left\lparen C/M \right\rparen }
\mathopen{}\mathclose{ \left\lVert u \right\rVert }_{2}^{2} \end{math}.

\emph{Step 2.
Middle and end energies.}
Extend \begin{math} \chi U \end{math} by zero to the line and set \begin{math} Q = WP_{c} W^{-1}
\end{math}.
We first estimate the part
discarded by this projection.
By Theorem~\ref{spectral:radiation}
the two factors in each rank-one term of \begin{math} 1 - Q \end{math} lie in \begin{math}H^{1}\end{math}. Hence, if
\begin{math} f = \mathopen{}\mathclose{ \left\lparen 1 - Q \right\rparen } \mathopen{}\mathclose{ \left\lparen
\chi U \right\rparen } \end{math}, we have
\begin{math} \mathopen{}\mathclose{ \left\lVert
f \right\rVert }_{ H^{1} \mathopen{}\mathclose{ \left\lparen \mathbb{R} \right\rparen } } \leq C
\mathopen{}\mathclose{ \left\lVert U \right\rVert }_{2} \end{math}.

Extend \begin{math} c - 1 \end{math} off the support of \begin{math}\chi\end{math} with a cutoff in
\begin{math} \mathopen{}\mathclose{ \left\lvert s \right\rvert } < 3S_{L} \end{math}, keeping its
\begin{math} C^{
1,
\alpha^{\prime} } \end{math} norm of order \begin{math} O \mathopen{}\mathclose{ \left\lparen \delta_{L}
\right\rparen }
\end{math}.
In the equation for \begin{math} P_{c} \mathopen{}\mathclose{ \left\lparen \chi v \right\rparen }
\end{math} we use
\begin{math} P_{c} A_{0} = BP_{c} \end{math} from
\eqref{raw:triangular}.
The transport perturbation acting on \begin{math} W^{-1} f \end{math}
is bounded in weighted norm by \begin{math} C \delta_{L} \mathopen{}\mathclose{ \left\lVert U
\right\rVert }_{2} \end{math}. For
the derivative falling on
\begin{math} P_{c} \mathopen{}\mathclose{ \left\lparen \chi v \right\rparen } \end{math} we use
Proposition~\ref{spectral:lyapunov}. Step~1 bounds the
speed derivative, the layer defect and the cutoff commutators by
\begin{math} C \mathopen{}\mathclose{ \left\lparen \delta_{L} + S_{L}^{-1} \right\rparen }
\mathopen{}\mathclose{ \left\lVert U
\right\rVert }_{2} \end{math}.
We obtain for the middle energy \begin{math} E_{0} \sim \mathopen{}\mathclose{ \left\lVert
Q \mathopen{}\mathclose{ \left\lparen \chi U \right\rparen } \right\rVert }_{2}^{2} \end{math}
\begin{equation*}
  E_{0}^{\prime} + d E_{0} \leq C \mathopen{}\mathclose{ \left\lparen \mathopen{}\mathclose{ \left\lVert
    WP_{c} \mathopen{}\mathclose{ \left\lparen \chi F \right\rparen }
    \right\rVert }_{2}^{2} +
  \mathopen{}\mathclose{ \left\lparen \delta_{L} + S_{L}^{-1} \right\rparen }^{2}
    \mathopen{}\mathclose{ \left\lVert U \right\rVert }_{2}^{2} \right\rparen }.
\end{equation*}

Near either end it is convenient to keep the coordinate \begin{math}s\end{math} and integrate with
density \begin{math}1/J\end{math}.
At a fixed base point the bounds on \begin{math}\sigma_{h}\end{math}
give \begin{math} \partial_{\tau} \sigma_{h} = o \mathopen{}\mathclose{ \left\lparen 1 \right\rparen }
\end{math} there,
hence \begin{math} c = 1 + o \mathopen{}\mathclose{ \left\lparen 1 \right\rparen } \end{math} by Step~1. In
conservative form the
equation for \begin{math} u = \theta_{\pm} U \end{math} reads
\begin{equation*}
  u_{\tau} + \partial_{s} \mathopen{}\mathclose{ \left\lparen cu \right\rparen } + bcu = T_{W} u + G_{\pm}, \qquad
  \mathopen{}\mathclose{ \left\lVert G_{\pm} - \theta_{\pm} WF \right\rVert }_{2} \leq C
    \mathopen{}\mathclose{ \left\lparen \delta_{L} + S_{L}^{-1}
  \right\rparen } \mathopen{}\mathclose{ \left\lVert U \right\rVert }_{2},
\end{equation*}
where we extend the argument of \begin{math}T_{W}\end{math} by zero.
Testing against \begin{math}u/J\end{math} and collecting the derivatives of the density by means of
\begin{math} \mathopen{}\mathclose{ \left\lparen Jc
\right\rparen }_{s} + J_{\tau} = J \partial_{ \widehat{s} } \widehat{c} \end{math}, we obtain
\begin{equation*}
  \begin{split}
  \frac{1}{2} \frac{d}{d \tau} \int_{H} \frac{\mathopen{}\mathclose{ \left\lvert u \right\rvert }^{2}}{J}\,ds
  + \int_{H} \mathopen{}\mathclose{ \left\lparen bc + \tfrac{1}{2} \partial_{ \widehat{s} } \widehat{c} \right\rparen }
  \frac{\mathopen{}\mathclose{ \left\lvert u \right\rvert }^{2}}{J}\,ds
  + \frac{1}{2} \mathopen{}\mathclose{ \left\lbrack \mathopen{}\mathclose{ \left\lparen c - s_{*}^{\prime}
    \right\rparen } \frac{\mathopen{}\mathclose{ \left\lvert u \right\rvert }^{2}}{J} \right\rbrack }_{
      s_{-} }^{ s_{+} }
  = \Re \int_{H} \mathopen{}\mathclose{ \left\lparen T_{W} u + G_{\pm} \right\rparen } \frac{\bar{u}}{J}\,ds.
  \end{split}
\end{equation*}
Since \begin{math} J = 1 + O \mathopen{}\mathclose{ \left\lparen L^{-1} \right\rparen } \end{math} on the
ends, boundedness of
\begin{math}T_{W}\end{math} gives
\begin{equation*}
  \mathopen{}\mathclose{ \left\lvert \int_{H} \mathopen{}\mathclose{ \left\lparen T_{W}u \right\rparen }
    \bar{u} \mathopen{}\mathclose{ \left\lparen \frac{1}{J} - 1
    \right\rparen } \,ds \right\rvert }
  \leq \frac{C}{L} \mathopen{}\mathclose{ \left\lVert T_{W}u \right\rVert }_{2}
  \mathopen{}\mathclose{ \left\lVert u \right\rVert }_{2}
  \leq \frac{C}{L} \mathopen{}\mathclose{ \left\lVert u \right\rVert }_{2}^{2}.
\end{equation*}
For the real part of the integral with weight one, Step~1 gives the bound
\begin{math} CM^{-1} \mathopen{}\mathclose{ \left\lVert u \right\rVert }_{2}^{2} \end{math}. With
\begin{math} M = c_{1}L^{ 1/4 } \end{math}
both errors are absorbed by the positive bulk term.
At either endpoint \begin{math} J \mathopen{}\mathclose{ \left\lparen c - s_{\pm}^{\prime} \right\rparen } =
\widehat{c} -
\widehat{s}_{\pm}^{\prime} \end{math}.
We add the two end energies to \begin{math}E_{0}\end{math} and obtain \eqref{head:tailfeedback}
with source \begin{math}\mathfrak{f}\end{math} and \begin{math} \varepsilon_{H} = C
\mathopen{}\mathclose{ \left\lparen
\delta_{L} + S_{L}^{-1} \right\rparen } \end{math}.

\emph{Step 3.
Observation on a short interval.} On the full line we first separate the two
moment components of the source.
Pairing the equation for \begin{math} \chi U \end{math} with the dual factors of
\begin{math} 1 - Q \end{math}, which lie in \begin{math}H^{1}\end{math}, gives \begin{math}
\mathopen{}\mathclose{ \left\lVert
f_{\tau} - \mathopen{}\mathclose{ \left\lparen 1 - Q \right\rparen } \mathopen{}\mathclose{ \left\lparen \chi
WF \right\rparen } \right\rVert }_{2} \leq
C \mathopen{}\mathclose{ \left\lVert U
\right\rVert }_{2} \end{math}.
Thus \begin{math} U_{*} = U - \chi f \end{math} agrees with
\begin{math}U\end{math} at both endpoints, has norm at most
\begin{math} C \mathopen{}\mathclose{ \left\lVert U \right\rVert }_{2} \end{math}, and satisfies
\begin{equation*}
  \partial_{\tau} U_{*} + \partial_{s} \mathopen{}\mathclose{ \left\lparen cU_{*} \right\rparen } + bcU_{*}
  = \chi Q \mathopen{}\mathclose{ \left\lparen \chi WF \right\rparen } + \mathopen{}\mathclose{ \left\lparen
    \theta_{-}^{2} + \theta_{+}^{2}
    \right\rparen } WF + G_{*},
  \qquad \mathopen{}\mathclose{ \left\lVert G_{*} \right\rVert }_{2} \leq C \mathopen{}\mathclose{ \left\lVert
    U \right\rVert }_{2}.
\end{equation*}
The observation estimate then follows as \eqref{head:localobs}, applying the flux identity on
\begin{math} \mathopen{}\mathclose{ \left\lparen s_{-}, s_{\theta} \right\rparen } \end{math} to \begin{math}
\chi U_{*} \end{math}
with density one and to \begin{math} \theta_{\pm} U_{*} \end{math} with density
\begin{math}1/J\end{math}: the three fluxes at \begin{math}s_{\theta}\end{math} sum to at
least \begin{math} \mathopen{}\mathclose{ \left\lparen c_{0}/4 \right\rparen }
\mathopen{}\mathclose{ \left\lvert U_{*} \mathopen{}\mathclose{ \left\lparen s_{\theta}
\right\rparen } \right\rvert }^{2} \end{math},
and \begin{math} \mathopen{}\mathclose{ \left\lvert \mathopen{}\mathclose{ \left\lparen \chi f \right\rparen }
\mathopen{}\mathclose{ \left\lparen s_{\theta} \right\rparen }
\right\rvert } \leq C
\mathopen{}\mathclose{ \left\lVert U \right\rVert }_{2} \end{math} by Sobolev embedding.

For a translation source \begin{math} g \mathopen{}\mathclose{ \left\lparen \tau \right\rparen } m \end{math}
we have \begin{math} P_{c}
\mathopen{}\mathclose{ \left\lparen \chi m \right\rparen } = P_{c} \mathopen{}\mathclose{ \left\lparen
\mathopen{}\mathclose{ \left\lparen \chi - 1 \right\rparen } m
\right\rparen } \end{math}. Since
\begin{math} m = O \mathopen{}\mathclose{ \left\lparen YP \mathopen{}\mathclose{ \left\lparen L_{Y}
\right\rparen } \right\rparen } \end{math} on the
ends, \begin{math} \mathfrak{f}
  \leq C_{N} L^{ - N } \mathopen{}\mathclose{ \left\lvert g \mathopen{}\mathclose{ \left\lparen \tau
    \right\rparen } \right\rvert } \end{math} for this source,
by boundedness of \begin{math}Q\end{math} and the support of \begin{math} 1 - \chi \end{math}
and \begin{math}\theta_{\pm}\end{math}.
Summing over \begin{math} v = \phi, w, z \end{math} and
applying Lemma~\ref{head:reconstruction} with large \begin{math}N\end{math} allows us to absorb
\begin{math} \varepsilon_{H}^{2} \sum_{v} E_{H} \mathopen{}\mathclose{ \left\lparen v \right\rparen }
\end{math} and recover the full
weighted norms.
\end{proof}

\subsubsection{The outgoing strip}
A decreasing multiplier gives the interior estimate in \eqref{head:collarenergy} together with the
\begin{math}L^{2}\end{math} bound in time for the flux at \begin{math} X = - d_{*} \end{math}.
Let \begin{math} K_{ ij } \end{math} be the potential on \begin{math}i\end{math} of a density on
\begin{math}j\end{math} in travel time,
\begin{math} i, j \in \mathopen{}\mathclose{ \left\lbrace H, C, O \right\rbrace } \end{math}.
Lemma~\ref{lem:hcocoupling} below
gives the bound \begin{math} M_{L} = CL^{ 1/4 } \mathopen{}\mathclose{ \left\lparen 1 + \log L
\right\rparen } \end{math} for the
differentiated interactions with \begin{math}C\end{math}.

\emph{The horizontal kernel.} On \begin{math} 0 < s < T_{O} \end{math} put
\begin{math} K = K_{ OO } \end{math} and \begin{math} M = a_{0} - K \end{math}, where
\begin{math}a_{0}\end{math} is the local coefficient at the stationary reference for the current
\begin{math}h\end{math}.
We shall use
\begin{equation*}
  \mathopen{}\mathclose{ \left\lVert K \right\rVert }_{ 2 \to 2 } + \mathopen{}\mathclose{ \left\lVert D_{s}
    \mathopen{}\mathclose{ \left\lbrack M, s \right\rbrack } \right\rVert }_{ 2
  \to 2 } \leq C \epsilon_{O}, \qquad
  \epsilon_{O} = L^{-2}, \qquad
  \mathopen{}\mathclose{ \left\lVert K \mathopen{}\mathclose{ \left\lparen s, \cdot \right\rparen }
    \right\rVert }_{2} \leq C/L \quad \mathopen{}\mathclose{ \left\lparen s =
    0, T_{O} \right\rparen }.
\end{equation*}
These are estimates in the horizontal projection of the strip, whose height is much smaller than
its distance from the rear contact.
Let \begin{math}D\end{math} denote horizontal distance from
the rear on the outgoing side, \begin{math} L_{D} = \log \mathopen{}\mathclose{ \left\lparen e/D
\right\rparen } \end{math} near zero,
continued comparably to one on the fixed outer interval, and use
\begin{math} L_{h} \sim L_{\rho} \sim L \end{math}. Put
\begin{equation*}
  Q_{D} = D L_{D}, \qquad H_{D} = h/Q_{D}, \qquad q \mathopen{}\mathclose{ \left\lparen D \right\rparen } =
  \mathopen{}\mathclose{ \left\lvert dD/ds \right\rvert } \sim Q_{D}.
\end{equation*}
Then \begin{math} D \gtrsim \rho \end{math}, and for the upper height \begin{math}g\end{math} on
the stationary graph and the intermediate graphs
\begin{equation*}
  g \mathopen{}\mathclose{ \left\lparen D \right\rparen } \sim H_{D}, \qquad q
    \mathopen{}\mathclose{ \left\lparen D \right\rparen } \mathopen{}\mathclose{ \left\lvert g^{\prime}
  \mathopen{}\mathclose{ \left\lparen D \right\rparen } \right\rvert } \leq C L H_{D}, \qquad
  H_{D}/Q_{D} \leq C L^{-2}.
\end{equation*}
For the stationary graph this follows from \eqref{refpatch:rearlevel}, \eqref{refpatch:ball} and
tangency, since the horizontal speed is comparable to \begin{math}Q_{D}\end{math} and
\begin{math} \mathopen{}\mathclose{ \left\lvert V^{Y} \right\rvert } \leq Cg \log
\mathopen{}\mathclose{ \left\lparen e/g \right\rparen } \end{math}.
At fixed \begin{math}X\end{math} an area density
\begin{math} \theta \phi \end{math} adds \begin{math} \pm \theta \phi/q \end{math} to the height,
and since \begin{math} \mathopen{}\mathclose{ \left\lvert q^{\prime} \right\rvert } \leq P
\mathopen{}\mathclose{ \left\lparen L \right\rparen } \end{math},
one-dimensional embedding gives
\begin{equation*}
  \mathopen{}\mathclose{ \left\lvert \frac{\phi}{q} \right\rvert }
  + D \Bigl \lvert \partial_{D} \mathopen{}\mathclose{ \left\lparen \frac{\phi}{q} \right\rparen } \Bigr \rvert
  \leq \frac{P \mathopen{}\mathclose{ \left\lparen L \right\rparen } \mathcal{Y}_{G}}{Q_{D}} = o
    \mathopen{}\mathclose{ \left\lparen H_{D} \right\rparen }
\end{equation*}
on the provisional bounds, uniformly in \begin{math} 0 \leq \theta \leq 1 \end{math}. Finally
\begin{math} Q_{D} \gtrsim \rho L \end{math}, which gives the last inequality and
\begin{math} \mathopen{}\mathclose{ \left\lvert g^{\prime} \right\rvert } \leq C/L \end{math}.

We sum on dyadic shells as in Lemma~\ref{prelim:shells}. For
\begin{math} D^{\prime} \sim D \end{math} put \begin{math} z = D - D^{\prime} \end{math} and
\begin{math} H_{0} = H_{D} \end{math}.
The reflected planar logarithm on the graph satisfies
\begin{equation*}
  \mathopen{}\mathclose{ \left\lvert G_{0} \right\rvert } \leq C \log \mathopen{}\mathclose{ \left\lparen 1 +
    CH_{0}^{2}/z^{2} \right\rparen }, \qquad
  \mathopen{}\mathclose{ \left\lvert z \partial_{D} G_{0} \right\rvert } \leq C \frac{H_{0}^{2}}{z^{2} + H_{0}^{2}}
  + C \mathopen{}\mathclose{ \left\lvert g^{\prime} \mathopen{}\mathclose{ \left\lparen D \right\rparen }
    \right\rvert } \min \mathopen{}\mathclose{ \left\lparen 1, H_{0}/
  \mathopen{}\mathclose{ \left\lvert z \right\rvert } \right\rparen },
\end{equation*}
whose integrals in \begin{math}z\end{math} are \begin{math} O \mathopen{}\mathclose{ \left\lparen H_{0}
\right\rparen } \end{math}.
The smooth prefactor and the remainder in \eqref{angular-kernel:split} and
\eqref{angular-kernel:derivatives} are no worse, so division by \begin{math}Q_{D}\end{math} and
Schur's test give \begin{math} O \mathopen{}\mathclose{ \left\lparen L^{-2} \right\rparen } \end{math} for
the comparable part of
\begin{math}K\end{math} and of \begin{math} \mathopen{}\mathclose{ \left\lbrack M, s \right\rbrack }
\end{math}, whose kernel is
\begin{math} \mathopen{}\mathclose{ \left\lparen s - s^{\prime} \right\rparen } K
\mathopen{}\mathclose{ \left\lparen s, s^{\prime} \right\rparen } \end{math}. For
\begin{math} D, D^{\prime} \end{math} separated by a factor two, with
\begin{math} D_{m} = \max \mathopen{}\mathclose{ \left\lparen D, D^{\prime} \right\rparen } \end{math}, reflection and
\eqref{angular-kernel:wall} give
\begin{equation*}
  \mathopen{}\mathclose{ \left\lvert K \mathopen{}\mathclose{ \left\lparen s, s^{\prime} \right\rparen }
    \right\rvert } + L^{-1} \mathopen{}\mathclose{ \left\lvert \partial_{s} K
  \mathopen{}\mathclose{ \left\lparen s, s^{\prime} \right\rparen } \right\rvert }
  \leq C H_{D} H_{ D^{\prime} }/D_{m}^{2}.
\end{equation*}
For \begin{math} D \sim 2^{j} \rho \end{math}, \begin{math} D^{\prime} \sim 2^{k} \rho \end{math}
and \begin{math} D_{m} \leq \sqrt{\rho} \end{math} the bound per pair is \begin{math} CL^{-3}
\mathopen{}\mathclose{ \left\lparen 1 + \mathopen{}\mathclose{ \left\lvert j - k \right\rvert } \right\rparen }
2^{ - j - k - 2 \max \mathopen{}\mathclose{ \left\lparen j, k
\right\rparen } } \end{math},
summable in \begin{math} j, k \end{math}.
For \begin{math} D_{m} > \sqrt{\rho} \end{math} the
factor \begin{math} H_{D} H_{ D^{\prime} }/D_{m}^{2} \leq C \rho \end{math} absorbs the
logarithms.
Omitting the target length gives the row estimates.
In particular the endpoint rows of
\begin{math} \mathopen{}\mathclose{ \left\lbrack M, s \right\rbrack } \end{math} have squared norm
\begin{math} O \mathopen{}\mathclose{ \left\lparen
T_{O}^{2}/L^{2} \right\rparen } = O \mathopen{}\mathclose{ \left\lparen T_{O} \right\rparen } \end{math}.

The estimates persist on averaging the kernels in \begin{math}\theta\end{math}.
Each is
symmetric since the two points are on the same graph.
As \begin{math}a_{0}\end{math} is
uniformly positive and bounded by the comparison after \eqref{refpatch:stationary-derivative}, we
obtain \begin{math} \kappa I \leq M \leq CI \end{math}. Set
\begin{equation*}
  j_{0} = Mv, \qquad j = j_{0} + ev, \qquad
  E = \tfrac{1}{2} \mathopen{}\mathclose{ \left\langle Mv, v \right\rangle }, \qquad E_{s} = \tfrac{1}{2}
    \mathopen{}\mathclose{ \left\langle Mv,
  sv \right\rangle }.
\end{equation*}
Differentiating \begin{math}E\end{math} gives control of the outgoing current.
To estimate \begin{math}v\end{math} in the interior we put slightly more weight at the entrance by
replacing \begin{math}E\end{math} with \begin{math} \widetilde{E} = E - \varepsilon E_{s}/T_{O} \end{math}.

We use the symmetric restriction of \begin{math}K\end{math} to \begin{math} O \times O \end{math}. Thus
the current \begin{math}j\end{math} omits the potentials of the other arcs, including the continuation
beyond the section.
The other arcs enter through their differentiated potentials and endpoint rows. We
restore these terms in the matching condition \eqref{head:matching}.

For \begin{math} w, z \end{math} the second variation is evaluated on the current graph.
For \begin{math}\phi\end{math} we integrate \begin{math} D \mathcal{N}_{h} \mathopen{}\mathclose{
\left\lparen \theta \phi
\right\rparen } \phi
\end{math} along \begin{math} \theta \phi \end{math}, \begin{math} 0 \leq \theta \leq 1 \end{math}. The
source and observation points lie on the same graph for each \begin{math}\theta\end{math}, which
preserves symmetry at order zero.
We include in \begin{math}e\end{math} the whole excess over
\begin{math}a_{0}\end{math} of the local coefficient relative to the moving coordinate.
Put \begin{math}
T = T_{O} \end{math}.
In coordinates fixing both ends we assume
\begin{equation}
  \label{head:stripcoeff}
  \begin{split}
  \mathopen{}\mathclose{ \left\lvert Kv \mathopen{}\mathclose{ \left\lparen 0 \right\rparen } \right\rvert } +
    \mathopen{}\mathclose{ \left\lvert Kv \mathopen{}\mathclose{ \left\lparen T
    \right\rparen } \right\rvert }
  & \leq B_{T} \mathopen{}\mathclose{ \left\lVert v \right\rVert }_{2}, \qquad a_{0} \geq c_{0} > 0, \\
  \Gamma & = \mathopen{}\mathclose{ \left\lVert D_{s} e \right\rVert }_{\infty} +
  \mathopen{}\mathclose{ \left\lparen 1 + \mathopen{}\mathclose{ \left\lVert D_{s} a_{0}
    \right\rVert }_{\infty} + \mathopen{}\mathclose{ \left\lVert D_{s} K \right\rVert }_{ 2
  \to 2 } + B_{T}^{2} \right\rparen } \mathopen{}\mathclose{ \left\lVert
  e \right\rVert }_{\infty}, \\
  \Gamma + \mathopen{}\mathclose{ \left\lvert \beta \right\rvert } + \mathopen{}\mathclose{ \left\lVert
    \partial_{\tau} M \right\rVert }_{ 2 \to 2 }
  & = o \mathopen{}\mathclose{ \left\lparen
  T^{-1} \right\rparen }.
  \end{split}
\end{equation}
We verify these conditions on the provisional interval below.

The estimate on the strip must carry the data from \begin{math}C\end{math} all the way to
the outgoing trace.

\begin{lemma}\label{lem:stripenergy}
Assume the preceding bounds on \begin{math}O\end{math}. Let
\begin{math} v_{\tau} = - D_{s} j + \beta v + F_{O} \end{math} and measure the endpoint currents
relative to the moving sections.
For sufficiently small fixed
\begin{math} \varepsilon > 0 \end{math} we have
\begin{equation}
  \label{head:collarenergy}
  \widetilde{E}^{\prime} + cT_{O}^{-1} \widetilde{E} + c \mathopen{}\mathclose{ \left\lvert j
  \mathopen{}\mathclose{ \left\lparen T_{O} \right\rparen } \right\rvert }^{2}
  \leq C \mathopen{}\mathclose{ \left\lvert j \mathopen{}\mathclose{ \left\lparen 0 \right\rparen }
    \right\rvert }^{2} + CT_{O} \mathopen{}\mathclose{ \left\lVert F_{O}
    \right\rVert }_{2}^{2}.
\end{equation}
In particular \begin{math} \widetilde{E} \sim \mathopen{}\mathclose{ \left\lVert v \right\rVert }_{2}^{2} \end{math}
uniformly in \begin{math}h\end{math}. Let
\begin{math} T_{L} = 1 + \log L \sim 1 + T_{O} \end{math}, and fix
\begin{math} I = \mathopen{}\mathclose{ \left\lbrack t, t^{\prime} \right\rbrack } \end{math} with
\begin{math} t^{\prime} - t \leq 1 \end{math}.
In the interval
\begin{math} \mathopen{}\mathclose{ \left\lbrack \tau_{0}, t^{\prime} \right\rbrack } \end{math} use
\begin{equation*}
  \omega_{t} \mathopen{}\mathclose{ \left\lparen u \right\rparen } = \exp\!\mathopen{}\mathclose{ \left\lparen
    - \eta \int_{ \min \mathopen{}\mathclose{ \left\lparen u, t
    \right\rparen } }^{t}
  \frac{ds}{T_{L} \mathopen{}\mathclose{ \left\lparen s \right\rparen } } \right\rparen }.
\end{equation*}
If \begin{math}p\end{math} is any fixed real number, put \begin{math} S = hL^{ - p } \end{math}
and \begin{math} \mathopen{}\mathclose{ \left\lVert f \right\rVert }_{ t, S } =
\mathopen{}\mathclose{ \left\lVert \omega_{t} f/S \right\rVert }_{
L^{2} \mathopen{}\mathclose{ \left\lparen \mathopen{}\mathclose{ \left\lbrack \tau_{0}, t^{\prime}
\right\rbrack } \right\rparen } } \end{math}, using the spatial
\begin{math}L^{2}\end{math} norm for an interior source. Then
\begin{equation}
  \label{strip:past}
  \begin{aligned}
  \mathopen{}\mathclose{ \left\lVert v_{O} \right\rVert }_{ t, S } + \mathopen{}\mathclose{ \left\lVert \sqrt{T_{L}}\,j
  \mathopen{}\mathclose{ \left\lparen T_{O} \right\rparen } \right\rVert }_{ t, S }
  + \sup_{I} \frac{\sqrt{T_{L}} \mathopen{}\mathclose{ \left\lVert v_{O} \right\rVert }_{2}}{S}
  & \leq C \frac{\omega_{t} \mathopen{}\mathclose{ \left\lparen \tau_{0} \right\rparen } \sqrt{T_{L}
    \mathopen{}\mathclose{ \left\lparen \tau_{0} \right\rparen } }
  \mathopen{}\mathclose{ \left\lVert v_{O} \mathopen{}\mathclose{ \left\lparen \tau_{0} \right\rparen }
  \right\rVert }_{2}}{S \mathopen{}\mathclose{ \left\lparen \tau_{0} \right\rparen } }
  \\
  &\quad + C \mathopen{}\mathclose{ \left\lparen \mathopen{}\mathclose{ \left\lVert \sqrt{T_{L}}\,j
    \mathopen{}\mathclose{ \left\lparen 0 \right\rparen } \right\rVert }_{ t, S } +
  \mathopen{}\mathclose{ \left\lVert T_{L} F_{O}
  \right\rVert }_{ t, S } \right\rparen }.
  \end{aligned}
\end{equation}
Here and below \begin{math} \eta > 0 \end{math} is small enough and \begin{math}h_{0}\end{math}
is small depending on the fixed exponents in the norms.
\end{lemma}
\begin{proof}
\emph{The weight along the strip.} At a time \begin{math}t\end{math} we fix the sections by the
coordinate \begin{math} sT \mathopen{}\mathclose{ \left\lparen t \right\rparen } /T
\mathopen{}\mathclose{ \left\lparen \tau \right\rparen } \end{math},
transforming the
density and the coefficient as in \eqref{head:matching}.
The bilinear energy and its
weight are invariant, and the extra speed and its spatial derivative are
\begin{math} O \mathopen{}\mathclose{ \left\lparen hP \mathopen{}\mathclose{ \left\lparen L \right\rparen }
\right\rparen } \end{math}. Indeed
\begin{math} ds = dX/ \mathopen{}\mathclose{ \left\lvert
V^{X}_{\mathrm{ref}} \right\rvert } \end{math} with \begin{math} \mathopen{}\mathclose{ \left\lvert
V^{X}_{\mathrm{ref}}
\right\rvert } \sim dL_{d} \end{math}, so Lemma~\ref{ref:sharp-parameter} and the lower limit
\begin{math} d \sim \rho \end{math} give \begin{math} \mathopen{}\mathclose{ \left\lvert T_{O}^{\prime}
\right\rvert } /T_{O}
  \leq hP \mathopen{}\mathclose{ \left\lparen L \right\rparen } \end{math}, and differentiating the weight
\begin{math}s/T_{O}\end{math} in time costs \begin{math} ChP \mathopen{}\mathclose{ \left\lparen L
\right\rparen } E \end{math},
which is absorbed in \begin{math}E/T_{O}\end{math}.

Put \begin{math} \chi = 1 - \varepsilon s/T \end{math}, \begin{math} m = Mv \end{math},
\begin{math} k = Kv \end{math} and \begin{math} C_{s} = \mathopen{}\mathclose{ \left\lbrack M, s
\right\rbrack } \end{math}. Then
\begin{math} E/2 \leq \widetilde{E} \leq 2E \end{math} for small
\begin{math}\varepsilon\end{math}, since
\begin{math} \mathopen{}\mathclose{ \left\lvert E_{s} \right\rvert } \leq CT E \end{math}, and the gradient of
\begin{math}\widetilde{E}\end{math} is
\begin{math} \chi m - \varepsilon C_{s} v/ \mathopen{}\mathclose{ \left\lparen 2T \right\rparen } \end{math}.
Integrating by parts
against \begin{math} - D_{s} j \end{math} gives exactly
\begin{equation*}
  \begin{aligned}
  & - \tfrac{1}{2} \mathopen{}\mathclose{ \left\lbrack \chi \mathcal{B} \right\rbrack }_{0}^{T} +
    \tfrac{1}{2} \int \chi^{\prime} \mathcal{B}
  + \tfrac{1}{2} \int \chi \mathopen{}\mathclose{ \left\lparen eD_{s} a_{0} - a_{0} D_{s} e \right\rparen }
    v^{2} - \int \chi evD_{s} k\\
  &\hspace{18mm} + \frac{\varepsilon}{2T} \mathopen{}\mathclose{ \left\lbrack jC_{s} v \right\rbrack }_{0}^{T}
  - \frac{\varepsilon}{2T} \int jD_{s} \mathopen{}\mathclose{ \left\lparen C_{s} v \right\rparen },
  \qquad
  \mathcal{B} = m^{2} + a_{0} ev^{2} - 2evk.
  \end{aligned}
\end{equation*}
The two interior errors on the first line cost
\begin{math} C \Gamma \mathopen{}\mathclose{ \left\lVert v \right\rVert }_{2}^{2} \end{math} and are
absorbed by the term
with \begin{math} \chi^{\prime} = - \varepsilon/T \end{math}, since \begin{math} \int \mathcal{B}
  \geq \mathopen{}\mathclose{ \left\lparen \kappa^{2} - o \mathopen{}\mathclose{ \left\lparen 1
    \right\rparen } \right\rparen } \mathopen{}\mathclose{ \left\lVert v \right\rVert }_{2}^{2} \end{math}.
At the endpoints \eqref{head:boundary} gives \begin{math} \mathopen{}\mathclose{ \left\lvert \mathcal{B} -
j^{2} \right\rvert }
  \leq o \mathopen{}\mathclose{ \left\lparen 1 \right\rparen } \mathopen{}\mathclose{ \left\lvert j
    \right\rvert }^{2} + o \mathopen{}\mathclose{ \left\lparen T^{-1}
    \right\rparen } \mathopen{}\mathclose{ \left\lVert v
\right\rVert }_{2}^{2} \end{math}.
The commutator bracket costs \begin{math} \tfrac{1}{8}
\mathopen{}\mathclose{ \left\lparen
\mathopen{}\mathclose{ \left\lvert j \mathopen{}\mathclose{ \left\lparen 0 \right\rparen } \right\rvert }^{2} +
\mathopen{}\mathclose{ \left\lvert j \mathopen{}\mathclose{ \left\lparen T
\right\rparen } \right\rvert }^{2}
\right\rparen } + C \varepsilon^{2} \mathopen{}\mathclose{ \left\lVert v \right\rVert }_{2}^{2}/T \end{math}
by its endpoint row
bound, and the last integral \begin{math} C \varepsilon \epsilon_{O} \mathopen{}\mathclose{ \left\lVert v
\right\rVert }_{2}^{2}/T \end{math}.
We fix \begin{math}\varepsilon\end{math} small and then decrease \begin{math}h_{0}\end{math};
the terms with \begin{math} \partial_{\tau} M, \beta \end{math} are absorbed by
\eqref{head:stripcoeff}, and the forcing costs \begin{math} C_{\varepsilon} T \mathopen{}\mathclose{ \left\lVert F_{O}
\right\rVert }_{2}^{2} \end{math}.
This proves \eqref{head:collarenergy}.

\emph{Proof of \eqref{head:stripcoeff}.} We use only the assumed graph bounds and the given wake.
On a shell of size \begin{math}d\end{math} we have \begin{math} Q \sim dL_{d} \end{math},
\begin{math} QH \sim h \end{math} and \begin{math} D_{s} = \pm Q \partial_{X} \end{math}. The
coefficient of a density is the horizontal speed divided by the reference travel speed.
For an
area difference we average this ratio on the intervening vertical segment.

On comparable shells use the divided \begin{math}H^{2}\end{math} and chord bounds of
Lemma~\ref{ledger:geometry} and Lemma~\ref{prelim:cauchy}(i).
On separated shells use
\begin{math} Q/\operatorname{dist} \leq P \mathopen{}\mathclose{ \left\lparen L \right\rparen } \end{math}.
Thus \begin{math} B_{T} +
\mathopen{}\mathclose{ \left\lVert D_{s} K \right\rVert }_{ 2 \to 2 } + \mathopen{}\mathclose{ \left\lVert D_{s}
  a_{0} \right\rVert }_{\infty} \leq P \mathopen{}\mathclose{ \left\lparen L \right\rparen } \end{math}.
With \begin{math} D_{0} = \mathopen{}\mathclose{ \left\lparen \mathcal{Y}_{G} + \mathcal{B}_{F}
\right\rparen } /h \end{math} we have,
including the continued source,
\begin{equation*}
  \mathopen{}\mathclose{ \left\lVert e_{\mathrm{int}} \right\rVert }_{\infty} \leq P
    \mathopen{}\mathclose{ \left\lparen L \right\rparen }
    \mathopen{}\mathclose{ \left\lparen \sqrt{D_{0}} +
  \sqrt{h} \right\rparen },
  \qquad
  \sup_{ \mathopen{}\mathclose{ \left\lvert J \right\rvert } = 1 } \mathopen{}\mathclose{ \left\lVert
    e_{\mathrm{int}} \right\rVert }_{ H^{2}_{s}
  \mathopen{}\mathclose{ \left\lparen J \right\rparen } } \leq P \mathopen{}\mathclose{ \left\lparen L \right\rparen }.
\end{equation*}
Indeed the area changes by \begin{math} hP \mathopen{}\mathclose{ \left\lparen L \right\rparen } D_{0}
\end{math} and the observation
height by \begin{math} P \mathopen{}\mathclose{ \left\lparen L \right\rparen } HD_{0} \end{math}.
The logarithmic modulus and division by \begin{math} Q \gtrsim \rho \end{math} give the first
bound.
For the second, the tangential trace calculation in Lemma~\ref{ledger:geometry} uses only
the assumed geometry.
On each unit interval interpolate by
\begin{equation*}
  \mathopen{}\mathclose{ \left\lVert D_{s} e_{\mathrm{int}} \right\rVert }_{\infty}
  \leq C \mathopen{}\mathclose{ \left\lparen \mathopen{}\mathclose{ \left\lVert e_{\mathrm{int}}
    \right\rVert }_{\infty}^{ 1/3 }
  \mathopen{}\mathclose{ \left\lVert D_{s}^{2} e_{\mathrm{int}} \right\rVert }_{2}^{ 2/3 } +
  \mathopen{}\mathclose{ \left\lVert e_{\mathrm{int}} \right\rVert }_{\infty} \right\rparen }.
\end{equation*}

The change of frame and the motion of the coordinates contribute at most
\begin{math} P \mathopen{}\mathclose{ \left\lparen L \right\rparen } h/\rho \end{math} in
\begin{math}C^{1}_{s}\end{math}.
For the exterior velocity, \eqref{revwake:mainlow}, the lower
gap bound and \eqref{wake:returns} give \begin{math} P \mathopen{}\mathclose{ \left\lparen L \right\rparen }
\mathopen{}\mathclose{ \left\lparen \sqrt{h} +
\sqrt{b_{h}} +
\sqrt{h}\,b_{h}^{ - N } \right\rparen } \end{math}.
Hence, for some \begin{math}p\end{math} independent of the bootstrap exponents,
\begin{equation*}
  \Gamma \leq C L^{p} \mathopen{}\mathclose{ \left\lparen D_{0}^{ 1/6 }
  + h^{ 1/6 } + \sqrt{b_{h}} + \sqrt{h}\,b_{h}^{ - N } \right\rparen },
\end{equation*}
which is \begin{math} o \mathopen{}\mathclose{ \left\lparen T^{-1} \right\rparen } \end{math} if \begin{math}
\min \lparen B_{G},
B_{F} \rparen >
12 \lparen p + 1 \rparen \end{math}. Also
\begin{math} \beta = O \mathopen{}\mathclose{ \left\lparen h \right\rparen } \end{math}.

In differentiating \begin{math}M\end{math} in time,
\begin{math} \partial_{\tau} a_{0} \end{math} costs \begin{math} hP \mathopen{}\mathclose{ \left\lparen L
\right\rparen } \end{math} by
Lemma~\ref{ref:sharp-parameter}.
Changes of the frame rates enter \begin{math}e\end{math}. For
\begin{math}K\end{math} we move both points with the graphs.
On a shell of length
\begin{math} d \geq c \rho \end{math} divide the relative graph speed by
\begin{math} H \mathopen{}\mathclose{ \left\lparen d \right\rparen } \sim h/
\mathopen{}\mathclose{ \left\lparen dL_{d} \right\rparen } \end{math}.
Its scaled
\begin{math} C^{ 0, 1/2 } \end{math} norm is bounded by \begin{math} P \mathopen{}\mathclose{ \left\lparen L
\right\rparen } \mathopen{}\mathclose{ \left\lparen
\mathcal{Y}_{G}/h + \sqrt{h} \right\rparen } \end{math}, by
\begin{math} w = Q u_{w} \end{math}, \eqref{wake:returns}, Lemma~\ref{lem:rates} and
Proposition~\ref{revwake:prop:field}.
The difference of the two speeds gains half a power of the
distance.
Thus for both kernels the bound above is multiplied by
\begin{math} \mathopen{}\mathclose{ \left\lvert x - y \right\rvert }^{ - 1/2 } \end{math}. Schur's test and
the estimates
on separated shells give
\begin{equation*}
  \mathopen{}\mathclose{ \left\lVert \partial_{\tau} M \right\rVert } \leq P
    \mathopen{}\mathclose{ \left\lparen L \right\rparen } \mathopen{}\mathclose{ \left\lparen
    \mathcal{Y}_{G}/h +
  \sqrt{h} \right\rparen }
  = o \mathopen{}\mathclose{ \left\lparen T_{O}^{-1} \right\rparen }.
\end{equation*}
Here averaging and the dilation fixing the endpoints cost only
\begin{math} O \mathopen{}\mathclose{ \left\lparen hP \mathopen{}\mathclose{ \left\lparen L \right\rparen }
\right\rparen } \end{math}.

\emph{Integration in time.} Since \begin{math} h^{\prime} = O \mathopen{}\mathclose{ \left\lparen h^{2}
\right\rparen } \end{math}, the
logarithmic derivative of \begin{math} T_{L} \omega_{t}^{2}/S^{2} \end{math} is at most
\begin{math} 2 \eta/T_{L} + O_{p} \mathopen{}\mathclose{ \left\lparen h \right\rparen } \end{math}.
For small
\begin{math}\eta\end{math} the corresponding term is absorbed by half the interior term in
\eqref{head:collarenergy}.
Multiply by this weight and integrate up to each time in
\begin{math}I\end{math}, and up to \begin{math}t^{\prime}\end{math} for the two integral
terms.
This proves \eqref{strip:past}.

Divide the past into intervals of length one, shortening the last one
if necessary.
As \begin{math}h\end{math} decreases, \begin{math} T_{L} \mathopen{}\mathclose{ \left\lparen
u \right\rparen }
\leq CT_{L} \mathopen{}\mathclose{ \left\lparen t \right\rparen } \end{math} for \begin{math} u \leq
t^{\prime} \end{math}.
We keep half the exponential weight in the supremum.
On squaring, the
other half gives a geometric sum, bounded by
\begin{equation*}
  C\sum_{ j = 0 }^{\infty}\exp \mathopen{}\mathclose{ \left\lparen - \frac{cj}{T_{L}
    \mathopen{}\mathclose{ \left\lparen t \right\rparen } } \right\rparen }
  = \frac{C}{1 - \exp \mathopen{}\mathclose{ \left\lparen - c/T_{L} \mathopen{}\mathclose{ \left\lparen t
    \right\rparen } \right\rparen } } \leq CT_{L}
    \mathopen{}\mathclose{ \left\lparen t \right\rparen }.
\end{equation*}
Taking square roots we find
\begin{equation}
  \label{strip:windows}
  \mathopen{}\mathclose{ \left\lVert f \right\rVert }_{ t, S }
  \leq C \sqrt{T_{L} \mathopen{}\mathclose{ \left\lparen t \right\rparen } }
  \sup_{ J \subset \mathopen{}\mathclose{ \left\lbrack \tau_{0}, t^{\prime} \right\rbrack }, \,
    \mathopen{}\mathclose{ \left\lvert J \right\rvert } \leq 1 }
  \mathopen{}\mathclose{ \left\lbrace \exp\!\mathopen{}\mathclose{ \left\lparen - \frac{\eta}{2}
  \int_{ \min \mathopen{}\mathclose{ \left\lparen \sup J, t \right\rparen } }^{t} \frac{ds}{T_{L}
    \mathopen{}\mathclose{ \left\lparen s \right\rparen } }
    \right\rparen }
  \mathopen{}\mathclose{ \left\lVert f/S \right\rVert }_{ L^{2} \mathopen{}\mathclose{ \left\lparen J
    \right\rparen } } \right\rbrace }.
\end{equation}
For example, a source with bounded past unit-interval norm contributes
\begin{math} O \mathopen{}\mathclose{ \left\lparen T_{L}^{ 3/2 } \right\rparen } \end{math} to the interior norm and
\begin{math} O \mathopen{}\mathclose{ \left\lparen T_{L} \right\rparen } \end{math} to the exit trace.
\end{proof}

\subsubsection{The rear transition}
On \begin{math}C\end{math} the travel time \begin{math} O \mathopen{}\mathclose{ \left\lparen \ell_{C}
\right\rparen } \end{math}
gives \begin{math}\sqrt{\ell_{C}}\end{math} in space-time \begin{math}L^{2}\end{math} for the
incoming trace and, by Cauchy--Schwarz, \begin{math}\ell_{C}\end{math} for the integrated
source.

\begin{lemma}\label{rear:transit}
The principal characteristic Jacobian on \begin{math}C\end{math} in flow-time measure and the
relative entrance and exit speeds lie between fixed positive constants. In
\begin{math}L^{2}\end{math}, the spacetime norm on \begin{math}C\end{math} gains
\begin{math} C \sqrt{\ell_{C}} \end{math} on the initial and inflow data and
\begin{math} C \ell_{C} \end{math} on an interior source, while the norm at a given time on
\begin{math}C\end{math} and the outgoing trace gain \begin{math}C\end{math} on the initial and
inflow data and \begin{math} C \sqrt{\ell_{C}} \end{math} on the source.
\end{lemma}
\begin{proof}
We use \begin{math} y = Y \end{math} on entering \begin{math}C\end{math} and the centered
canonical distance \begin{math} y = x \end{math} on leaving \begin{math}C\end{math}, where
\begin{math} cr_{J} \leq R \sim y \leq C \rho \end{math},
\begin{math} L_{R} = L + O \mathopen{}\mathclose{ \left\lparen \log L \right\rparen } \end{math}, and
\begin{math} ds \sim \mathopen{}\mathclose{ \left\lvert
dy \right\rvert } / \mathopen{}\mathclose{ \left\lparen yL \right\rparen } \end{math}. Varying
\begin{math} g_{\tau} + Ug_{y} = V \end{math} by \begin{math}b\end{math} leads to \begin{math} b_{\tau}
  + \partial_{y} \mathopen{}\mathclose{ \left\lparen Ub \right\rparen } = \beta b + \delta V - g_{y} \delta
    U \end{math}, with
\begin{math} b\,dy = \pm v\,ds \end{math}.
Setting \begin{math} q = \epsilon L^{-1} \log
\mathopen{}\mathclose{ \left\lparen
y/y_{0} \mathopen{}\mathclose{ \left\lparen \tau \right\rparen } \right\rparen } \end{math}, where
\begin{math} \mathopen{}\mathclose{ \left\lparen
\epsilon, y_{0} \right\rparen }
  = \mathopen{}\mathclose{ \left\lparen - 1, \rho \right\rparen } \end{math} on entering and
\begin{math} \mathopen{}\mathclose{ \left\lparen 1, r_{J} \right\rparen } \end{math} on leaving, the oriented speed
\begin{math} c = q_{\tau} + Uq_{y} \end{math} satisfies
\begin{math} c_{q} = dU/dy - U/y - L^{\prime}/L \end{math}.

Splitting the source at radius \begin{math} A \rho \end{math} about \begin{math}A_{0}\end{math},
the far derivative is diagonal at \begin{math} \mathopen{}\mathclose{ \left\lparen A_{0}, 0 \right\rparen }
\end{math} and varies by
\begin{math} O \mathopen{}\mathclose{ \left\lparen R/\rho \right\rparen } \end{math}, while the near velocity
increment is bounded by
\begin{math} CR \mathopen{}\mathclose{ \left\lparen 1 + \log \mathopen{}\mathclose{ \left\lparen A \rho/R
\right\rparen } \right\rparen }
\end{math}~\cite[(3.26)]{KRYZ} and
its gradient on the joined graph is \begin{math} O \mathopen{}\mathclose{ \left\lparen \log L \right\rparen }
\end{math} by
Lemma~\ref{prelim:cauchy}(ii), Lemma~\ref{refpatch:kernel} and the cancellation on the tangent half-circle
in the plane~\cite{BC}.
To compare the speed with the diagonal entry \begin{math} D \sim L \end{math} we
average \eqref{mat:rear-field} over a segment of \begin{math} Y = 0 \end{math} of length \begin{math}cr_{J}\end{math}.
This gives \begin{math} \mathopen{}\mathclose{ \left\lvert dU/dy - D \right\rvert } +
\mathopen{}\mathclose{ \left\lvert U/y - D
\right\rvert } \leq C \mathopen{}\mathclose{ \left\lparen 1 + \log L \right\rparen } \end{math}, whence
\begin{math} c_{2} \leq c
\leq C_{2} \end{math} and \begin{math} \mathopen{}\mathclose{ \left\lvert \int c_{q}\,d \tau \right\rvert } \leq C
\mathopen{}\mathclose{ \left\lparen \log L \right\rparen }^{2}/L \end{math} over the transit time
\begin{math} T_{c} \lesssim
\ell_{C} \end{math}.
The relative speed has a uniform positive lower bound on \begin{math} Y = \rho
\end{math}, on \begin{math} x = \rho \end{math} and at every intermediate section of the overlap, so the
current is preserved by \eqref{head:matching}.
Finally we integrate the conservative equation along
characteristics.
Their length satisfies \begin{math} T_{c} \lesssim \ell_{C} \end{math} and the Jacobian
is bounded.
The Cauchy--Schwarz bound \begin{math} \mathopen{}\mathclose{ \left\lparen \int_{0}^{ T_{c} }
\mathopen{}\mathclose{ \left\lvert F
\right\rvert } \right\rparen }^{2} \leq T_{c} \int_{0}^{ T_{c} } \mathopen{}\mathclose{ \left\lvert F
\right\rvert }^{2}
\end{math} gives all the gains in \begin{math}L^{2}\end{math}.
\end{proof}

\subsubsection{Combining the three arcs}
Separation makes the interaction of \begin{math}H\end{math} and \begin{math}O\end{math} small.
Between \begin{math}H\end{math} and \begin{math}C\end{math} the bound
\begin{math}M_{L}\end{math} can grow, but integration along the flow gives \begin{math} \sqrt{\ell_{C}}
M_{L} = O \mathopen{}\mathclose{ \left\lparen L^{ - 1/4 } \mathopen{}\mathclose{ \left\lparen 1 + \log L
\right\rparen }^{ 3/2 } \right\rparen } \end{math}. By
\eqref{head:matching} neither join adds a source.

\begin{lemma}\label{lem:hcocoupling}\label{rear:outgoingjoin}
Under the common geometry and coefficient controls of Lemmas~\ref{lem:tail},
\ref{lem:stripenergy}, and~\ref{rear:transit}, extend the rear weight constantly onto
\begin{math} C \cup O \end{math} and impose the current matching \eqref{head:matching}.
For the
differentiated operators \begin{math} D_{s} K_{ ij } \end{math} with the derivative in the target,
the \begin{math} H, O \end{math} interactions have norm
\begin{math} O \mathopen{}\mathclose{ \left\lparen L^{-1} \right\rparen } \end{math} and the \begin{math} C,
O \end{math} interactions
have norm at most \begin{math} CL^{ 1/4 } \end{math}.
The \begin{math} K_{ OO } \end{math} and
\begin{math} K_{ OC } \end{math} interface rows have norms
\begin{math} O \mathopen{}\mathclose{ \left\lparen L^{ - 1/2 } \right\rparen } \end{math} and
\begin{math} O \mathopen{}\mathclose{ \left\lparen L^{ - 1/4 } \right\rparen } \end{math}, respectively.
Together, the three segment
estimates yield a coupled inverse on \begin{math} H \cup C \cup O \end{math} losing at most a
fixed power of \begin{math} 1 + \log L \end{math}.
\end{lemma}
\begin{proof}
\emph{Step 1. Cross-interaction bounds.} A rear shell of height
\begin{math} R \gtrsim \rho \end{math} on \begin{math}H\end{math} and a shell
\begin{math} D \gtrsim \rho \end{math} on \begin{math}O\end{math} are at distance comparable to
\begin{math} m = \max \mathopen{}\mathclose{ \left\lparen R, D \right\rparen } \end{math}, since the strip has height
\begin{math} O \mathopen{}\mathclose{ \left\lparen \rho/L \right\rparen } \end{math}.
The reflected logarithm
is bounded by
\begin{math}CRH_{D}/m^{2}\end{math}. A travel derivative costs \begin{math}CL_{R}\end{math} on
\begin{math}H\end{math} and \begin{math}CL\end{math} on \begin{math}O\end{math} since
\begin{math} Q_{D}/m \leq CL \end{math} and
\begin{math} q \mathopen{}\mathclose{ \left\lvert g^{\prime} \right\rvert } \leq CLH_{D} \end{math}.
The same bounds hold
for the prefactor and remainder in \eqref{angular-kernel:derivatives}.
The norm in either
direction is thus at most
\begin{math} CLRh/ \mathopen{}\mathclose{ \left\lparen DL_{D} m^{2} \sqrt{L_{R} L_{D}} \right\rparen } \end{math}.

For \begin{math} R \sim 2^{j} \rho \end{math}, \begin{math} D \sim 2^{k} \rho \end{math} and
\begin{math} m \leq \sqrt{\rho} \end{math} this is
\begin{math} CL^{-1} 2^{ j - k - 2 \max \mathopen{}\mathclose{ \left\lparen j, k \right\rparen } } \end{math}.
The sum is
\begin{math} O \mathopen{}\mathclose{ \left\lparen L^{-1} \right\rparen } \end{math} even with the weights,
since the travel time on
\begin{math}H\end{math} from \begin{math}\rho\end{math} to \begin{math}\sqrt{\rho}\end{math}
is bounded.
For \begin{math} m > \sqrt{\rho} \end{math} the factor
\begin{math} RH_{D}/m^{2} = O \mathopen{}\mathclose{ \left\lparen \sqrt{\rho} \right\rparen } \end{math}
absorbs the weights and
logarithms, as does \begin{math}H_{D}\end{math} on the rest of \begin{math}H\end{math}.

At either join with \begin{math}C\end{math} we first restrict to the part of the adjoining arc
within a large multiple \begin{math} A \rho \end{math} of the rear.
The isometry
\begin{math} v_{i} \mapsto v_{i}/\sqrt{Q_{i}} \end{math},
\begin{math} Q_{i} = d \ell_{i}/ds \end{math}, introduces
\begin{math} \sqrt{Q_{i}/Q_{j}} \leq CL^{ 1/4 } \end{math}, since the speeds lie between
\begin{math} c \rho \sqrt{L} \end{math} and \begin{math} C \rho L \end{math}.
In arclengths
\begin{math} u, v \end{math} from the join the kernel is bounded by
\begin{math} C/ \mathopen{}\mathclose{ \left\lparen u + v \right\rparen } \end{math} by the chord bound, also
after reflection, so
Hilbert's integral inequality gives \begin{math} CL^{ 1/4 } \end{math}; on
\begin{math}C\end{math} itself Lemma~\ref{prelim:cauchy}(i) and summation over
\begin{math} O \mathopen{}\mathclose{ \left\lparen 1 + \log L \right\rparen } \end{math} scales give
\begin{math}M_{L}\end{math}. For
\begin{math} D > A \rho \end{math} the kernel with target on \begin{math}C\end{math} or
\begin{math}O\end{math} is at most \begin{math} CQ_{C} H_{D}/D^{2} \end{math} or
\begin{math} CL \rho H_{D}/D^{2} \end{math}, and since
\begin{math} \int_{C} Q_{C}^{2}\,ds \leq C \rho^{2} L \end{math},
\begin{math} \sup_{C} Q_{C} \leq C \rho L \end{math} and
\begin{equation*}
  \sum_{ D > A \rho } \frac{H_{D}^{2}}{D^{4} L_{D}}
  \leq C \frac{h^{2}}{\rho^{6} L^{3}},
\end{equation*}
the squared Hilbert--Schmidt norms are at most \begin{math}CL^{-2}\end{math} and
\begin{math} C \ell_{C}/L \end{math}.
For \begin{math} R > A \rho \end{math} on
\begin{math}H\end{math} the bounds with targets on \begin{math} C, H \end{math} are
\begin{math}CQ_{C}/R\end{math} and \begin{math} CL_{R} \rho/R \end{math}, giving
\begin{math} O \mathopen{}\mathclose{ \left\lparen 1 \right\rparen } \end{math} and
\begin{math} O \mathopen{}\mathclose{ \left\lparen L \ell_{C} \right\rparen } \end{math}.
This proves the bound
\begin{math}M_{L}\end{math} for both \begin{math} H, C \end{math} couplings.
At the join
\begin{math}P\end{math} of \begin{math} C, O \end{math} the \begin{math} K_{ OO } \end{math} row
has norm \begin{math} O \mathopen{}\mathclose{ \left\lparen L^{-1} \right\rparen } \end{math}, and for
\begin{math} K_{ OC } \end{math}, with
\begin{math} ds \leq C\,du/\mathopen{}\mathclose{ \left\lparen \rho \sqrt{L} \right\rparen } \end{math} on
\begin{math}C\end{math},
integrating \begin{math} C \log^{2} \mathopen{}\mathclose{ \left\lparen 1 + C \rho^{2}/u^{2} \right\rparen }
\end{math} over
\begin{math} 0 < u < C \rho \end{math} gives squared norm
\begin{math} O \mathopen{}\mathclose{ \left\lparen L^{ - 1/2 } \right\rparen } \end{math}. By
\eqref{head:matching} the strip inflow is
\begin{math} Z_{C} - K_{ OO } v_{O} \mathopen{}\mathclose{ \left\lparen P \right\rparen } \end{math} with
\begin{math} Z_{C} = \mathopen{}\mathclose{ \left\lparen
a_{C} + e_{C} \right\rparen } v_{C} \mathopen{}\mathclose{ \left\lparen P \right\rparen } =
\mathopen{}\mathclose{ \left\lparen a_{O} + e_{O}
\right\rparen } v_{O} \mathopen{}\mathclose{ \left\lparen P \right\rparen } \end{math}.

\emph{Step 2.
Estimates on the three arcs.} Use the time norm of \eqref{strip:past} on all three
arcs and extend the spatial weight constantly from \begin{math}H\end{math} to
\begin{math}C\end{math} and \begin{math}O\end{math}. Let
\begin{math} M = CL^{ 1/4 } \mathopen{}\mathclose{ \left\lparen 1 + \log L \right\rparen } \end{math} bound
the interaction between
arcs and \begin{math} \ell = C \mathopen{}\mathclose{ \left\lparen 1 + \log L \right\rparen } /L \end{math}
the time spent on
\begin{math}C\end{math}. Put
\begin{equation*}
  C_{1} = \mathopen{}\mathclose{ \left\lVert T_{L} M v_{C} \right\rVert }_{ t, S }, \qquad
  J_{1} = \mathopen{}\mathclose{ \left\lVert \sqrt{T_{L}} Z_{C} \right\rVert }_{ t, S }, \qquad O_{1} =
  \mathopen{}\mathclose{ \left\lVert v_{O} \right\rVert }_{ t, S },
\end{equation*}
and let \begin{math}H_{1}\end{math} be the sum of
\begin{math} \mathopen{}\mathclose{ \left\lVert T_{L} v_{H} \right\rVert }_{ t, S } \end{math} in the main arc weight,
the corresponding norm of the outgoing density and \begin{math} \sup_{I} T_{L} \mathopen{}\mathclose{
\left\lVert Wv_{H}
\right\rVert }_{2}/S \end{math}.

In \begin{math} d_{H}, d_{C}, d_{J}, d_{O} \end{math} multiply the source norms respectively by
\begin{math}T_{L}\end{math}, \begin{math} T_{L} M \ell \end{math},
\begin{math} \sqrt{T_{L} \ell} \end{math} and \begin{math}T_{L}\end{math}.
Include also the
incoming current on \begin{math}H\end{math} with multiplier \begin{math}T_{L}\end{math}, the
initial data with \begin{math} \omega_{t} \mathopen{}\mathclose{ \left\lparen \tau_{0} \right\rparen }
\end{math} and the errors in
reconstruction on \begin{math}H\end{math}. With
\begin{math} \delta_{C} = M \sqrt{\ell} \end{math} and \begin{math} \mathopen{}\mathclose{ \left\lbrack q
\right\rbrack } = \sup_{
\mathopen{}\mathclose{ \left\lbrack \tau_{0}, t^{\prime} \right\rbrack } } \mathopen{}\mathclose{ \left\lvert
q \right\rvert } \end{math} we have
\begin{align*}
  H_{1} & \leq C \mathopen{}\mathclose{ \left\lparen d_{H} + C_{1} + \mathopen{}\mathclose{ \left\lbrack
    T_{L} L^{-1} \right\rbrack } O_{1} \right\rparen }, \\
  C_{1} & \leq C \mathopen{}\mathclose{ \left\lparen d_{C} + \mathopen{}\mathclose{ \left\lbrack \delta_{C} +
    \delta_{C}^{2} \right\rbrack } H_{1}
  + \mathopen{}\mathclose{ \left\lbrack T_{L} \delta_{C}^{2} \right\rbrack } O_{1} \right\rparen } + o
    \mathopen{}\mathclose{ \left\lparen 1 \right\rparen } C_{1}, \\
  J_{1} & \leq C \mathopen{}\mathclose{ \left\lparen d_{J} + H_{1} + \mathopen{}\mathclose{ \left\lbrack
    \sqrt{T_{L}} \delta_{C} \right\rbrack } O_{1} +
    \mathopen{}\mathclose{ \left\lbrack \sqrt{\ell}
  \right\rbrack } C_{1} \right\rparen }, \\
  O_{1} & \leq C \mathopen{}\mathclose{ \left\lparen d_{O} + J_{1} + \mathopen{}\mathclose{ \left\lbrack
    \sqrt{T_{L}} L^{ - 1/2 } \right\rbrack } O_{1}
  + \mathopen{}\mathclose{ \left\lbrack L^{-1} \right\rbrack } H_{1} + C_{1} \right\rparen }.
\end{align*}
For the first inequality multiply \eqref{head:tailfeedback} by
\begin{math} T_{L}^{2} \omega_{t}^{2}/S^{2} \end{math} and absorb the layer and cutoff errors
using \begin{math}d_{0}\end{math}.
At the common endpoint of \begin{math}H\end{math} and
\begin{math}C\end{math} we use continuity of
\begin{math} \mathopen{}\mathclose{ \left\lparen a_{\phi} + e \right\rparen } v \end{math} in
\eqref{head:matching}.
Integration along
characteristics on \begin{math}C\end{math} (Lemma~\ref{rear:transit}) gives the next two
inequalities, the third also for \begin{math} K_{ OC } \end{math}.
The last one is
\eqref{strip:past}.

All bracketed quantities tend to zero with \begin{math}h_{0}\end{math}.
In particular,
\begin{math} \mathopen{}\mathclose{ \left\lbrack \sqrt{T_{L}} \delta_{C} \right\rbrack } = O
\mathopen{}\mathclose{ \left\lparen L_{0}^{ - 1/4 }
\mathopen{}\mathclose{ \left\lparen 1 + \log
L_{0} \right\rparen }^{2} \right\rparen } \end{math}.
Substitute the bound for \begin{math}C_{1}\end{math} into
that for \begin{math}H_{1}\end{math}.
We obtain
\begin{equation*}
  C_{1} + H_{1} \leq Cd + o \mathopen{}\mathclose{ \left\lparen 1 \right\rparen } O_{1}, \qquad J_{1} \leq Cd
    + o \mathopen{}\mathclose{ \left\lparen 1
    \right\rparen } O_{1},
  \qquad d = d_{H} + d_{C} + d_{J} + d_{O}.
\end{equation*}
The last inequality of the system gives \begin{math} O_{1} \leq Cd \end{math}. Use
Lemma~\ref{rear:transit} for the fixed-time norm on \begin{math}C\end{math}.
After normalizing
the sources on unit intervals by \begin{math}S/T_{L}^{2}\end{math} the remaining weights have
square sum at most \begin{math} C \int_{ \tau_{0} }^{ t^{\prime} } \omega_{t}^{2}/T_{L}\,du \leq C \end{math}.
This gives the factor \begin{math} C \mathopen{}\mathclose{ \left\lparen 1 + \log L \right\rparen }^{2}
\end{math} on the data.

Continuing a density past a section \begin{math} s = s_{b} \mathopen{}\mathclose{ \left\lparen \tau
\right\rparen } \end{math} with
\begin{math} c - s_{b}^{\prime} \geq c_{0} > 0 \end{math} by the forward reference equation
matches \begin{math} \mathopen{}\mathclose{ \left\lparen c - s_{b}^{\prime} \right\rparen } v \end{math} with
no point mass. Restoring
the original equation on \begin{math}H\end{math} adds \begin{math} - \mathbf{1}_{H} \partial_{s}
K \mathopen{}\mathclose{ \left\lparen \mathbf{1}_{ s > s_{b} } v \right\rparen } \end{math} and \begin{math}
K \mathopen{}\mathclose{ \left\lparen \mathbf{1}_{ s >
s_{b} } v \right\rparen } \mathopen{}\mathclose{ \left\lparen s_{b} \right\rparen } \end{math}, which carry
the same cross-arc factors since
the continued density gains \begin{math}\sqrt{\ell}\end{math} on the section datum.
\end{proof}

\subsubsection{The equations for the three contour variables}
To identify the sources in the preceding estimates we differentiate the
displacement equation.
The choice of \begin{math}w\end{math} and \begin{math}z\end{math} below avoids
taking a time
derivative of the velocity in the wake.

Denote by \begin{math}\mathcal{R}\end{math} the normal velocity error at
\begin{math} \phi = 0 \end{math} and by \begin{math}\mathcal{T}_{\tau}\end{math} the change in
the exterior transport term. Thus
\begin{equation*}
  \phi_{\tau} = \mathcal{N}_{h} \mathopen{}\mathclose{ \left\lparen \phi \right\rparen } + \mathcal{T}_{\tau}
    \mathopen{}\mathclose{ \left\lparen \phi
    \right\rparen } +
  \mathcal{R},
  \qquad \mathcal{T}_{\tau} \mathopen{}\mathclose{ \left\lparen 0 \right\rparen } = 0,
  \qquad w = \mathcal{N}_{h} \mathopen{}\mathclose{ \left\lparen \phi \right\rparen }, \quad A = D
    \mathcal{N}_{h} \mathopen{}\mathclose{ \left\lparen
    \phi \right\rparen },
  \quad z = Aw.
\end{equation*}
Write \begin{math}\bar{g}_{\pm}\end{math} for the stationary heights on either side of
\begin{math} y = 0 \end{math}.
For a retained graph \begin{math} \bar{g}_{-} + u \end{math} we use
the extension of~\cite{Hestenes}, \begin{math} \widehat{g} = \bar{g}_{+} +
\mathcal{E}_{\mathrm{out}} u \end{math} on \begin{math} 0 < y < \ell_{o} \end{math}, unchanged
from \begin{math}\bar{g}_{+}\end{math} farther out.
Since \begin{math} \mathopen{}\mathclose{ \left\lVert
u \right\rVert }_{\infty}
  \leq P \mathopen{}\mathclose{ \left\lparen L \right\rparen } \mathcal{Y}_{G} = o
    \mathopen{}\mathclose{ \left\lparen h \right\rparen } \end{math} on
\begin{math} \mathopen{}\mathclose{ \left\lparen - 2 \ell_{o}, 0 \right\rparen } \end{math}, we have
\begin{math} \widehat{g} \sim h \end{math}.
By construction \begin{math}\widehat{g}\end{math}
and the actual edge \begin{math}g_{w}\end{math} agree to first order at zero.

The continued strip belongs to the body operator.
The difference of the actual and continued
strips induces an exterior velocity.
We put its value on the reference graph in
\begin{math}\mathcal{R}\end{math} and its variation in
\begin{math}\mathcal{T}_{\tau}\end{math}.
In differentiating
\begin{math}\mathcal{N}_{h}\end{math} we hold the exterior velocity fixed.
We use the reference rates
\begin{math} \lambda \mathopen{}\mathclose{ \left\lparen h \right\rparen }, v
\mathopen{}\mathclose{ \left\lparen h \right\rparen } \end{math} and
subtract the internal velocity at the
reference graph, so that
\begin{math} \mathcal{N}_{h} \mathopen{}\mathclose{ \left\lparen 0 \right\rparen } = 0 \end{math}. The
changes in the frame rates
enter the exterior
terms.
We combine
the constant horizontal part of the wake velocity with the change in the speed of the frame,
as in \eqref{head:phase-size}.

For an internal source \begin{math}f_{g}\end{math}, the induced horizontal graph speed is
\begin{math} \mathcal{V}_{h} \mathopen{}\mathclose{ \left\lparen g \right\rparen }_{i} = \partial_{Y}
\mathopen{}\mathclose{ \left\lbrack \mathopen{}\mathclose{ \left\lparen
\mathcal{G}_{h}
f_{g} \right\rparen } \mathopen{}\mathclose{ \left\lparen g_{i} \mathopen{}\mathclose{ \left\lparen Y
\right\rparen }, Y \right\rparen } \right\rbrack }
\end{math}, which we split as
\begin{equation*}
  \mathcal{V}_{h} \mathopen{}\mathclose{ \left\lparen g \right\rparen } - \mathcal{V}_{0}
    \mathopen{}\mathclose{ \left\lparen g_{\mathrm{p}} \right\rparen }
  = \mathopen{}\mathclose{ \left\lbrack \mathcal{V}_{h} \mathopen{}\mathclose{ \left\lparen g \right\rparen }
    - \mathcal{V}_{h} \mathopen{}\mathclose{ \left\lparen g_{*}
    \right\rparen } \right\rbrack }
  + \mathopen{}\mathclose{ \left\lbrack \mathcal{V}_{h} \mathopen{}\mathclose{ \left\lparen g_{*}
    \right\rparen } - \mathcal{V}_{0} \mathopen{}\mathclose{ \left\lparen
    g_{\mathrm{p}} \right\rparen } \right\rbrack },
\end{equation*}
where the second bracket, together with the prescribed frame, gives \begin{math}b_{*}\end{math}
in \begin{math}\mathcal{R}\end{math}. Put
\begin{math} \mathcal{B} = \mathcal{V}_{h} - \mathcal{V}_{0} \end{math}.
The ring terms in the two
brackets are \begin{math} \mathcal{B} \mathopen{}\mathclose{ \left\lparen g \right\rparen } - \mathcal{B}
\mathopen{}\mathclose{ \left\lparen g_{*}
\right\rparen } \end{math}
and \begin{math} \mathcal{B} \mathopen{}\mathclose{ \left\lparen g_{*} \right\rparen } \end{math},
respectively.
We add them before
differentiating.
In \begin{math} \mathcal{B} \mathopen{}\mathclose{ \left\lparen g \right\rparen } \end{math}
both the source boundary
and the evaluation point move with the graph.

Write \begin{math} R_{\mathrm{par}} = \partial_{\tau}^{\mathrm{exp}} \mathcal{N}_{h}
\mathopen{}\mathclose{ \left\lparen \phi
\right\rparen } \end{math}.
Here we keep \begin{math}\phi\end{math} fixed and differentiate the dependence on \begin{math}h\end{math},
including the rates
and the charts, as in Lemma~\ref{lem:parameter-derivatives}.

To avoid differentiating the exterior velocity in time we introduce the commutator \begin{math}
\mathcal{C}_{\mathrm{ext}}
  = A \mathcal{T}_{\tau} \mathopen{}\mathclose{ \left\lparen \phi \right\rparen } - D \mathcal{T}_{\tau}
  \mathopen{}\mathclose{ \left\lparen \phi \right\rparen } w \end{math}.
\begin{lemma}\label{lem:stateequations}
With \begin{math} F = w + \mathcal{T}_{\tau} \mathopen{}\mathclose{ \left\lparen \phi \right\rparen } +
\mathcal{R} \end{math}, on any
smooth contour chart we have
\begin{equation}
  \label{fd:chain}
  w_{\tau} = AF + R_{\mathrm{par}}, \qquad
  z_{\tau} = DA \mathopen{}\mathclose{ \left\lbrack F \right\rbrack } w + Aw_{\tau} +
    \mathopen{}\mathclose{ \left\lparen \partial_{\tau}^{\mathrm{exp}}
    A \right\rparen } w.
\end{equation}
Separating the terms with \begin{math} D \mathcal{T}_{\tau} \end{math} we obtain
\begin{align}
  w_{\tau} = {}&\mathopen{}\mathclose{ \left\lparen A + D \mathcal{T}_{\tau} \right\rparen } w + A
    \mathcal{R} + R_{\mathrm{par}} +
  \mathcal{C}_{\mathrm{ext}},
  \label{head:w}\\
  z_{\tau} = {}&\mathopen{}\mathclose{ \left\lparen A + D \mathcal{T}_{\tau} \right\rparen } z + D A
    \mathopen{}\mathclose{ \left\lbrack w + \mathcal{R}
    \right\rbrack } w
  + A^{2} \mathcal{R} + A R_{\mathrm{par}} + \mathopen{}\mathclose{ \left\lparen
    \partial_{\tau}^{\mathrm{exp}} A \right\rparen } w \notag\\
  &\hspace{14mm} + A \mathcal{C}_{\mathrm{ext}} + D \mathcal{C}_{\mathrm{ext}}
    \mathopen{}\mathclose{ \left\lbrack w \right\rbrack } +
  D^{2} \mathcal{T}_{\tau} \mathopen{}\mathclose{ \left\lbrack w, w \right\rbrack }.
  \label{head:z}
\end{align}
In particular, only spatial derivatives of the exterior velocity enter, and the two highest
reference terms are \begin{math} A^{2} \mathcal{R} \end{math} and
\begin{math} DA \mathopen{}\mathclose{ \left\lbrack \mathcal{R} \right\rbrack } w \end{math}.
\end{lemma}
\begin{proof}
We start with the case of a positive distance between the passive graph and
the source.
Differentiating \begin{math} w = \mathcal{N}_{h} \mathopen{}\mathclose{ \left\lparen \phi
\right\rparen } \end{math}
and \begin{math} z = Aw \end{math} in time, with
\begin{math} \phi_{\tau} = F \end{math}, gives \eqref{fd:chain}.
To get \eqref{head:w} we replace
\begin{math}A\mathcal{T}_{\tau}\end{math} by \begin{math} D\mathcal{T}_{\tau}w +
\mathcal{C}_{\mathrm{ext}} \end{math}.
For the equation for \begin{math}z\end{math} we differentiate the latter identity with respect
to the graph, in the direction \begin{math}w\end{math}.
Since \begin{math} Dw \mathopen{}\mathclose{ \left\lbrack w
\right\rbrack } = Aw = z \end{math}, we obtain
\begin{align*}
  D\mathcal{C}_{\mathrm{ext}} \lbrack w \rbrack
  & = DA \lbrack w \rbrack \mathcal{T}_{\tau} + A D\mathcal{T}_{\tau}w
  - D^{2}\mathcal{T}_{\tau} \lbrack w, w \rbrack - D\mathcal{T}_{\tau}z.
\end{align*}
By symmetry of \begin{math}D^{2}\mathcal{N}_{h}\end{math} the first term on the right is
\begin{math} DA \mathopen{}\mathclose{ \left\lbrack \mathcal{T}_{\tau} \right\rbrack } w \end{math}. Hence
the two terms involving
\begin{math}\mathcal{T}_{\tau}\end{math}
in \begin{math} DA \mathopen{}\mathclose{ \left\lbrack F \right\rbrack } w + Aw_{\tau} \end{math} combine as
\begin{equation*}
  AD\mathcal{T}_{\tau}w + DA \mathopen{}\mathclose{ \left\lbrack \mathcal{T}_{\tau} \right\rbrack } w
  = D\mathcal{T}_{\tau}z + D\mathcal{C}_{\mathrm{ext}} \mathopen{}\mathclose{ \left\lbrack w \right\rbrack }
  + D^{2}\mathcal{T}_{\tau} \mathopen{}\mathclose{ \left\lbrack w, w \right\rbrack }.
\end{equation*}
This gives \eqref{head:z} without taking a time derivative of the exterior field.

At a point of contact the directions in this calculation need not respect
the ordering of the graphs.
We first carry out the time differentiation
with the two graphs separated and only split the velocity into its different
terms after taking the limit.

In a common chart write \begin{math} g_{F} \geq g_{f} \end{math}.
Replace \begin{math}g_{F}\end{math} by
\begin{math} g_{F} + \eta \end{math}
near the supports of the tests, cutting off the displacement in the
enlarged chart.
Keep the source, the tests at the moving section and the
exterior velocity fixed.
For \begin{math} \eta > 0 \end{math} differentiate the identities
\begin{equation*}
  w^{\eta} = \mathcal{N}_{h} \mathopen{}\mathclose{ \left\lparen \phi^{\eta} \right\rparen }, \qquad
  z^{\eta} = A^{\eta} w^{\eta}, \qquad A^{\eta} = D \mathcal{N}_{h} \mathopen{}\mathclose{ \left\lparen
    \phi^{\eta} \right\rparen }.
\end{equation*}
The displaced graph is prescribed.
Terms coming from the time dependence
of the chart and cutoff in the displacement tend to zero with \begin{math}\eta\end{math}.

On the active boundary the jumps cancel if we use \eqref{front:jointD}--\eqref{front:jointH} before
transferring tangential derivatives.
On the passive boundary we apply Lemma~\ref{prelim:exterior-limit}.
The differentiated density at the highest order converges only weakly.
We therefore apply the adjoint to
the test function, where the convergence is strong.
Since the bounds in Lemma~\ref{prelim:cauchy} are
uniform in \begin{math}\eta\end{math}, both \begin{math}w^{\eta}\end{math} and the lower order factors
in \begin{math}A^{\eta}w^{\eta}\end{math} converge to their exterior traces.
The commuted terms converge
weakly in the indicated norms.

Near the wall the source is already separated.
Passing to the limit in the
time difference quotients we obtain \eqref{fd:chain} in distributions with
\begin{math} \phi_{\tau} = F \end{math}.
We can now split \begin{math}F\end{math}, taking \begin{math}A\end{math} and \begin{math}DA\end{math} at contact
to be the exterior linear and bilinear variations.
Thus neither \begin{math}w\end{math} nor
\begin{math}\mathcal{R}\end{math} separately has to preserve the order of the graphs.

Finally, \eqref{front:fixed-height} changes the whole conservation law, including the current,
from height to travel time.
\end{proof}

\begin{remark}\label{rem:ext-commutator}
Pulling the layer back by the flow of the generator \begin{math}\mathbf{X}_{\tau}\end{math} of
\begin{math}\mathcal{T}_{\tau}\end{math} cancels the top-order transport derivatives in
\begin{math} \mathcal{C}_{\mathrm{ext}} = A \mathcal{T}_{\tau} - D \mathcal{T}_{\tau} w \end{math}
and differentiates the kernel simultaneously as
\begin{equation}
  \label{fd:Lie-kernel}
  \mathopen{}\mathclose{ \left\lbrace \mathbf{X}_{\tau} \mathopen{}\mathclose{ \left\lparen P \right\rparen }
    \cdot \nabla_{P}
  + \mathbf{X}_{\tau} \mathopen{}\mathclose{ \left\lparen P^{\prime} \right\rparen } \cdot \nabla_{
    P^{\prime} } \right\rbrace } G_{h}
  \mathopen{}\mathclose{ \left\lparen P, P^{\prime} \right\rparen }.
\end{equation}
The source Jacobian contributes \begin{math} \mathopen{}\mathclose{ \left\lparen \operatorname{div}
\mathbf{X}_{\tau} \right\rparen }
G_{h} \end{math}.
Together with the chart factors, one integration by parts in the source reduces
the bounds for \begin{math}\mathcal{C}_{\mathrm{ext}}\end{math},
\begin{math} A \mathcal{C}_{\mathrm{ext}} \end{math},
\begin{math} D \mathcal{C}_{\mathrm{ext}} \mathopen{}\mathclose{ \left\lbrack w \right\rbrack } \end{math}, and
\begin{math} D^{2} \mathcal{T}_{\tau} \mathopen{}\mathclose{ \left\lbrack w, w \right\rbrack } \end{math} to
spatial derivatives of
\begin{math}\mathbf{X}_{\tau}\end{math} and boundary norms of
\begin{math} \mathopen{}\mathclose{ \left\lparen \phi, w, z \right\rparen } \end{math}.
\end{remark}

\subsubsection{Recovering spatial derivatives at a fixed time}\label{head:recovery}
The transport estimates control \begin{math}\mathcal{Y}_{E}\end{math}.
At each time
\begin{math} w, z \end{math} give the spatial derivatives in
\begin{math}\mathcal{Y}_{G}\end{math}.
We set
\begin{align*}
  \mathcal{Y}_{E} \mathopen{}\mathclose{ \left\lparen I \right\rparen } = {}&\sum_{ v = \phi, w, z }
    \mathopen{}\mathclose{ \left\lbrace
  \mathopen{}\mathclose{ \left\lVert v_{H} \right\rVert }_{ L^{\infty} \mathopen{}\mathclose{ \left\lparen
    I;L^{2}_{W} \right\rparen } }
  + \sum_{\Sigma} \mathopen{}\mathclose{ \left\lVert j_{v}|_{\Sigma} \right\rVert }_{ L^{2}
    \mathopen{}\mathclose{ \left\lparen I \right\rparen } }
    \right\rbrace }, \\
  \mathcal{Y}_{G} \mathopen{}\mathclose{ \left\lparen I \right\rparen } = {}&
  \mathopen{}\mathclose{ \left\lVert \phi \right\rVert }_{ L^{\infty} \mathopen{}\mathclose{ \left\lparen
    I;H^{2}_{W} \mathopen{}\mathclose{ \left\lparen H \cup C \cup
  O \right\rparen } \right\rparen } }
  + \mathopen{}\mathclose{ \left\lVert w \right\rVert }_{ L^{\infty} \mathopen{}\mathclose{ \left\lparen
    I;H^{1}_{W} \mathopen{}\mathclose{ \left\lparen H \cup C \cup O
    \right\rparen } \right\rparen } }
  + \mathopen{}\mathclose{ \left\lVert z \right\rVert }_{ L^{\infty} \mathopen{}\mathclose{ \left\lparen
    I;L^{2}_{W} \mathopen{}\mathclose{ \left\lparen H \cup C \cup
  O \right\rparen } \right\rparen } },
\end{align*}
where \begin{math}\Sigma\end{math} runs over the entrance from the front and the outflow section
for any time interval \begin{math}I\end{math} of length at most \begin{math}1\end{math}. We
use \begin{math} W = e^{ - bs } \end{math} on \begin{math}H\end{math} and its rear endpoint value
on \begin{math} C \cup O \end{math}.
The relevant time scale on \begin{math}O\end{math} is
\begin{math} 1 + T_{O} \end{math}.
To include contributions from earlier unit intervals we use
\begin{equation*}
  A_{\mathrm{past}} \mathopen{}\mathclose{ \left\lparen I \right\rparen } = \sup_{ J \subset
    \mathopen{}\mathclose{ \left\lbrack \tau_{0}, \sup I \right\rbrack }, \,
  \mathopen{}\mathclose{ \left\lvert J \right\rvert } \leq 1 } A \mathopen{}\mathclose{ \left\lparen J \right\rparen }
  \exp\!\mathopen{}\mathclose{ \left\lparen - \eta \int_{ \sup J }^{ \max \mathopen{}\mathclose{ \left\lparen
    \sup J, \inf I \right\rparen } }
  \frac{dv}{1 + T_{O} \mathopen{}\mathclose{ \left\lparen v \right\rparen } } \right\rparen },
\end{equation*}
with \begin{math}\eta\end{math} less than one eighth of the decay constant in
\eqref{head:collarenergy}.
We denote the decayed initial norms on \begin{math} C, O \end{math} by
\begin{math} \mathcal{I}_{0} \mathopen{}\mathclose{ \left\lparen I \right\rparen } \end{math}, the decayed
initial front energy by
\begin{equation}
  \label{front:initreturn}
  \mathcal{I}_{F} \mathopen{}\mathclose{ \left\lparen I \right\rparen } = \rho_{0} E_{F}
    \mathopen{}\mathclose{ \left\lparen \tau_{0} \right\rparen }^{ 1/2 }
  \exp\!\mathopen{}\mathclose{ \left\lbrack - \eta \int_{ \tau_{0} }^{ \inf I } \frac{du}{1 + T_{O}
    \mathopen{}\mathclose{ \left\lparen u
    \right\rparen } } \right\rbrack }
\end{equation}
(where \begin{math}E_{F}\end{math} sums the three front energies of \eqref{front:time}), and the
front norm by
\begin{equation*}
  \mathcal{B}_{F} \mathopen{}\mathclose{ \left\lparen I \right\rparen } = \rho \sum_{ v = \phi, w, z }
  \mathopen{}\mathclose{ \left\lparen \mathopen{}\mathclose{ \left\lVert \chi_{\rho} p_{v} \right\rVert }_{
    L^{\infty} \mathopen{}\mathclose{ \left\lparen I;\mathcal{P}
    \mathopen{}\mathclose{ \left\lparen 0, 2
  \rho \right\rparen } \right\rparen } }
  + \sqrt{L}\, \mathopen{}\mathclose{ \left\lVert a_{v} \right\rVert }_{ L^{\infty}
    \mathopen{}\mathclose{ \left\lparen I \right\rparen } }
  + \mathopen{}\mathclose{ \left\lVert T_{v} \right\rVert }_{ L^{\infty} \mathopen{}\mathclose{ \left\lparen I
    \right\rparen } } \right\rparen }.
\end{equation*}
Here \begin{math}\chi_{\rho}\end{math} is one below \begin{math}\rho\end{math} and vanishes
above \begin{math} 5 \rho/4 \end{math} as in Subsection~\ref{lsi:section}.
On the rest of the
overlap we use the \begin{math}L^{2}\end{math} norm of the third state in area coordinates.

At fixed time \begin{math}z\end{math} controls one spatial derivative of \begin{math}w\end{math}, and
\begin{math}w\end{math} one of
\begin{math}\phi\end{math}.
We need both estimates up to the joins.

\begin{lemma}\label{ledger:geometry}
Write \begin{math} \mathcal{X} \mathopen{}\mathclose{ \left\lparen I \right\rparen } \end{math} for the sum
of the three
\begin{math} L^{\infty} \mathopen{}\mathclose{ \left\lparen I;L^{2}_{W} \right\rparen } \end{math} norms on
\begin{math} H \cup C \cup O \end{math}.
Under the geometric bootstrap the recovery at fixed time
gives
\begin{equation}
  \label{head:static}
  \mathcal{Y}_{G} \mathopen{}\mathclose{ \left\lparen I \right\rparen } \leq P
    \mathopen{}\mathclose{ \left\lparen L \right\rparen } \mathopen{}\mathclose{ \left\lbrace
    \mathcal{X} \mathopen{}\mathclose{ \left\lparen I \right\rparen } +
  \mathcal{B}_{F} \mathopen{}\mathclose{ \left\lparen I \right\rparen } + h^{2} \right\rbrace }.
\end{equation}
The \begin{math}h^{2}\end{math} term allows the contribution of the microscopic front charts.
The degree in \begin{math}P\end{math} depends on the coarse chart bounds.
\end{lemma}
\begin{proof}
Fix the time, the frame and the reference phase speeds.
We shall first recover
\begin{math} D_{s} w \end{math} from \begin{math}z\end{math}, then
\begin{math} D_{s} \phi \end{math} from \begin{math}w\end{math}.
Only in the last step, to
recover \begin{math} D_{s}^{2} \phi \end{math}, shall we differentiate a layer twice.

In a common area chart \begin{math} \mathopen{}\mathclose{ \left\lparen s, u \right\rparen } \end{math} of
\begin{math} \Gamma_{*} = H \cup C \cup O \end{math} a variation \begin{math}v\end{math} sweeps
out signed area \begin{math}v\,ds\end{math}.
With the velocity held fixed, the variation of
\begin{math} U^{u} - U^{s} u_{s} \end{math} is
\begin{equation*}
  \mathopen{}\mathclose{ \left\lparen \partial_{u} U^{u} - u_{s} \partial_{u} U^{s} \right\rparen } v - U^{s} D_{s} v
  = \beta v - D_{s} \mathopen{}\mathclose{ \left\lparen c_{u} v \right\rparen }, \qquad c_{u} = U^{s}
    \mathopen{}\mathclose{ \left\lparen s, u \right\rparen },
\end{equation*}
since \begin{math} \partial_{s} U^{s} + \partial_{u} U^{u} = \beta \end{math}.
The layer and its
continuation induce a potential \begin{math} K_{u} v \end{math}.
Thus the internal linearization
in \eqref{refpatch:stationary-derivative} is \begin{math} - c_{u} D_{s} v + B_{u} v \end{math},
where \begin{math} B_{u} v = D_{s} K_{u} v + \mathopen{}\mathclose{ \left\lparen \beta - D_{s} c_{u}
\right\rparen } v \end{math}. At
the front we put back \begin{math} a_{v} q_{\rho} \end{math} before taking the layer.
The emitted
wake is included in \begin{math}\mathcal{T}_{\tau}\end{math}.

\emph{The coefficient of transport.} Cover the arc by
\begin{math} O \mathopen{}\mathclose{ \left\lparen 1 + L \right\rparen } \end{math} intervals of bounded
overlap after enlargement.
Their length \begin{math}\ell\end{math} is comparable to the distance to the contact near either
end.
Take \begin{math} \ell = r_{J} \sim \rho/\sqrt{L} \end{math} on the rear bend,
\begin{math} \ell = d \end{math} on the adjacent part of \begin{math}O\end{math} and fixed
lengths elsewhere.
In a projection \begin{math}y\end{math} scaled by
\begin{math}\ell\end{math} write \begin{math} ds = J_{\ell} \mathopen{}\mathclose{ \left\lparen y
\right\rparen } \,dy \end{math}.
Lemma~\ref{spectral:contact}, \eqref{refpatch:rearlevel} and Proposition~\ref{refpatch:reference}
bound \begin{math} J_{\ell}^{ \pm 1 } \end{math} in \begin{math}C^{2}\end{math} by
\begin{math} P \mathopen{}\mathclose{ \left\lparen L \right\rparen } \end{math}.

The transverse area factor is comparable to \begin{math}Q\end{math} and
\begin{math} \ell Q \geq h/P \mathopen{}\mathclose{ \left\lparen L \right\rparen } \end{math}.
Along the
segment of area graphs the
change of parametrization in \begin{math}H^{2}_{y}\end{math} is therefore bounded by
\begin{math} P \mathopen{}\mathclose{ \left\lparen L \right\rparen } \mathcal{Y}_{G}/h = o
\mathopen{}\mathclose{ \left\lparen 1 \right\rparen } \end{math} by
\eqref{mat:rear-arc-bound}.
Apart from the turn, the area between the graphs is at most
\begin{math} P \mathopen{}\mathclose{ \left\lparen L \right\rparen } \mathopen{}\mathclose{ \left\lparen
\mathcal{Y}_{G} + \mathcal{B}_{ F, \phi }
\right\rparen } \end{math}.
We first keep the point of evaluation fixed.
In a disk of radius \begin{math}r\end{math}
about this point, each velocity integral is bounded in absolute value by
\begin{equation*}
  C\int_{0}^{r} \frac{1}{s}\, s\,ds = Cr.
\end{equation*}
Outside the disk only the region between the two graphs contributes, and the kernel there is bounded by
\begin{math}C/r\end{math}.
Adding the two estimates gives the bound
\begin{equation*}
  Cr + \frac{P \mathopen{}\mathclose{ \left\lparen L \right\rparen } }{r} \mathopen{}\mathclose{ \left\lparen
    \mathcal{Y}_{G} + \mathcal{B}_{ F, \phi }
    \right\rparen }.
\end{equation*}
We balance these terms by taking \begin{math}r\end{math} equal to the square root of the area bound.
This accounts for the change at a fixed point.
To move the point itself we use the logarithmic modulus of
continuity.
The lower bound \begin{math} Q \geq c \rho \sqrt{L} \end{math} then shows that the relative
change of \begin{math}c_{u}\end{math} is \begin{math} o \mathopen{}\mathclose{ \left\lparen 1
\right\rparen } \end{math}. Thus
\begin{math}c_{u}\end{math} keeps its sign throughout the segment.

On a scaled chart the bound \begin{math} U = O \mathopen{}\mathclose{ \left\lparen \ell L + \rho P
\mathopen{}\mathclose{ \left\lparen L \right\rparen }
\right\rparen } \end{math} controls \begin{math}U/\ell\end{math}.
The separated sources satisfy
\begin{math} \mathopen{}\mathclose{ \left\lvert \nabla U \right\rvert } + \ell
\mathopen{}\mathclose{ \left\lvert \nabla^{2}U \right\rvert } \leq P
\mathopen{}\mathclose{ \left\lparen L \right\rparen } \end{math}, as do the smooth factors and the remainder in
\eqref{angular-kernel:split} by \eqref{angular-kernel:derivatives}.
To estimate their contribution on the
graph, let \begin{math} \gamma \mathopen{}\mathclose{ \left\lparen y \right\rparen } \end{math} denote the
point in the original
coordinates and write
\begin{equation*}
  \frac{d^{2}}{dy^{2}} \frac{U \mathopen{}\mathclose{ \left\lparen \gamma \mathopen{}\mathclose{ \left\lparen
    y \right\rparen } \right\rparen } }{\ell}
  = \frac{1}{\ell} \nabla^{2}U \mathopen{}\mathclose{ \left\lparen \gamma \mathopen{}\mathclose{ \left\lparen
    y \right\rparen } \right\rparen }
    \mathopen{}\mathclose{ \left\lbrack \gamma^{\prime} \mathopen{}\mathclose{ \left\lparen y \right\rparen },
      \gamma^{\prime} \mathopen{}\mathclose{ \left\lparen y
    \right\rparen } \right\rbrack }
  + \frac{1}{\ell} \nabla U \mathopen{}\mathclose{ \left\lparen \gamma \mathopen{}\mathclose{ \left\lparen y
    \right\rparen } \right\rparen } \gamma^{
    \prime\prime } \mathopen{}\mathclose{ \left\lparen y \right\rparen }.
\end{equation*}
The scaled graph bound gives
\begin{math} \mathopen{}\mathclose{ \left\lVert \gamma^{\prime} \right\rVert }_{\infty} +
\mathopen{}\mathclose{ \left\lVert \gamma^{ \prime\prime }
\right\rVert }_{2}
  \leq \ell P \mathopen{}\mathclose{ \left\lparen L \right\rparen } \end{math}.
Thus both terms are bounded
    by \begin{math} P
    \mathopen{}\mathclose{ \left\lparen L \right\rparen } \end{math} in \begin{math} L^{2}
      \mathopen{}\mathclose{ \left\lparen dy \right\rparen } \end{math}.

Near the diagonal we integrate by parts in the source variable.
The resulting
Cauchy integrals have the components of the tangent as densities.
We use Lemma~\ref{prelim:cauchy}(i),(ii) in the scaled \begin{math}H^{2}\end{math} charts.
For the outgoing strip and its image we take the horizontal coordinate
on both graphs.
In particular the bound is independent of the strip height.
Since \begin{math} c_{u} = \mathopen{}\mathclose{ \left\lparen U/\ell \right\rparen } \cdot
\mathopen{}\mathclose{ \left\lparen \ell \nabla s
\right\rparen } \end{math}, changing from \begin{math}y\end{math} to \begin{math}s\end{math} gives
\begin{equation*}
  \mathopen{}\mathclose{ \left\lvert c_{u} \right\rvert } \geq c_{0}, \qquad
  \mathopen{}\mathclose{ \left\lVert c_{u} \right\rVert }_{ H^{2}_{s} \mathopen{}\mathclose{ \left\lparen
    \Gamma_{*} \right\rparen } } + \mathopen{}\mathclose{ \left\lVert D_{s}
  c_{u} \right\rVert }_{\infty} \leq P \mathopen{}\mathclose{ \left\lparen L \right\rparen },
\end{equation*}
also after averaging along the segment of area graphs.

\emph{The layer across the joins.} At both ends of \begin{math}C\end{math} the adjacent charts
give the same measure \begin{math}v\,ds\end{math}, so the boundary terms in integration by parts
cancel.
At the front use the common height projection with displacement
\begin{math}v/Q\end{math} by \eqref{front:fixed-height}, and at
\begin{math} X = - d_{*} \end{math} use the bounded \begin{math}H^{1}\end{math} extension
\begin{math}\mathcal{E}_{\mathrm{join}}\end{math} of Appendix~\ref{rev:release}.

Apart from a logarithmic layer, \begin{math} D_{y} K_{u} v \end{math} is locally a smooth multiple
of \begin{math} \gamma_{i}^{\prime} C_{ if } a \end{math}.
Here \begin{math}a\end{math} is the
density of \begin{math}v\,ds\end{math} in the scaled source coordinate, including the cutoff and
the source factor in \eqref{angular-kernel:split}.
By Lemma~\ref{prelim:cauchy}(i),
\begin{equation*}
  D_{y} \mathopen{}\mathclose{ \left\lparen \gamma_{i}^{\prime} C_{ if } a \right\rparen }
  = \gamma_{i}^{ \prime\prime } C_{ if } a
  + \mathopen{}\mathclose{ \left\lparen \gamma_{i}^{\prime} \right\rparen }^{2}
  C_{ if } \mathopen{}\mathclose{ \left\lparen \mathopen{}\mathclose{ \left\lparen a/\gamma_{f}^{\prime}
    \right\rparen }^{\prime} \right\rparen }.
\end{equation*}
The factor \begin{math} \gamma_{i}^{ \prime\prime } \end{math} in the first term is only in
\begin{math}L^{2}\end{math}.
We therefore need a sup norm estimate of \begin{math} C_{ if }a \end{math}.
Suppose first that
\begin{math} \mathopen{}\mathclose{ \left\lVert a \right\rVert }_{H^{1}_{y}} = 1 \end{math}.
We have
\begin{math} \mathopen{}\mathclose{ \left\lvert \gamma_{f}^{\prime} \right\rvert } \geq 1 \end{math} and
\begin{equation*}
  \mathopen{}\mathclose{ \left\lparen \frac{a}{\gamma_{f}^{\prime}} \right\rparen }^{\prime}
  = \frac{a^{\prime}}{\gamma_{f}^{\prime}}
  - \frac{a\gamma_{f}^{ \prime\prime }}{\mathopen{}\mathclose{ \left\lparen \gamma_{f}^{\prime} \right\rparen }^{2}}.
\end{equation*}
Since \begin{math} \mathopen{}\mathclose{ \left\lVert a \right\rVert }_{\infty} \leq C \end{math}, the
quotient is bounded by
\begin{math}C\end{math}
and its derivative has \begin{math}L^{2}\end{math} norm at most
\begin{math} 1 + C \mathopen{}\mathclose{ \left\lVert \gamma_{f}^{ \prime\prime } \right\rVert }_{2} \leq P
\mathopen{}\mathclose{ \left\lparen L
\right\rparen } \end{math}.
Integrating this derivative between two points gives a \begin{math} C^{ 0, 1/2 } \end{math}
bound of order \begin{math} P \mathopen{}\mathclose{ \left\lparen L \right\rparen } \end{math} for the quotient.
Part~(ii) of Lemma~\ref{prelim:cauchy}, with \begin{math} q_{0} = 0 \end{math} and any fixed
\begin{math} 0 < \alpha < 1/2 \end{math}, gives the required bound for \begin{math} C_{ if }a \end{math}.
For the second term we apply part~(i) to the derivative just estimated.
Removing the normalization, we get
\begin{equation*}
  \mathopen{}\mathclose{ \left\lVert D_{y} \mathopen{}\mathclose{ \left\lparen \gamma_{i}^{\prime} C_{ if }a
    \right\rparen } \right\rVert }_{2}
  \leq P \mathopen{}\mathclose{ \left\lparen L \right\rparen } \mathopen{}\mathclose{ \left\lVert a
    \right\rVert }_{H^{1}_{y}}.
\end{equation*}
The metric, cutoffs, angular remainder and separated charts cost at most
powers of \begin{math}L\end{math}.

On the front overlap write \begin{math} v = Qu_{v} \end{math} with
\begin{math} u_{v} = a_{v} q_{\rho} + \eta_{v} \end{math} as in \eqref{front:primitive}, using
\eqref{front:hardy} for the centered part below \begin{math}\rho\end{math}.
On the support of
\begin{math}\chi_{\rho}^{\prime}\end{math}, \begin{math} m \sim Q \sim \rho L \end{math},
\begin{math} ds = dY/Q \end{math} and \begin{math} W \gtrsim 1 \end{math}, so
\begin{align*}
  \partial_{Y} \mathopen{}\mathclose{ \left\lparen \chi_{\rho} \eta_{v} \right\rparen } & = \chi_{\rho} p_{v}
    + \chi_{\rho}^{\prime}
  \eta_{v}, \\
  \mathopen{}\mathclose{ \left\lVert \chi_{\rho}^{\prime} \eta_{v} \right\rVert }_{\mathcal{P}}
  & \leq C \rho^{-1} \mathopen{}\mathclose{ \left\lVert v \right\rVert }_{ L^{2}_{W}
    \mathopen{}\mathclose{ \left\lparen H \right\rparen } } + C \sqrt{L}\,
  \mathopen{}\mathclose{ \left\lvert a_{v} \right\rvert },
\end{align*}
whereas the \begin{math}H^{1}_{W}\end{math} norm on the regular arc controls
\begin{math} \mathopen{}\mathclose{ \left\lparen 1 - \chi_{\rho} \right\rparen } u_{v} \end{math}.
On scaling
the interval,
\begin{math}u_{v}\,dY\end{math} gains a factor \begin{math}\rho\end{math}.
Thus the last term
contributes at most \begin{math} C \rho \sqrt{L} \mathopen{}\mathclose{ \left\lvert a_{v} \right\rvert } \end{math}.

It remains to consider the sources below the common chart. Put
\begin{equation*}
  \mathcal{B}_{ F, v } = \rho \mathopen{}\mathclose{ \left\lparen \mathopen{}\mathclose{ \left\lVert
    \chi_{\rho}p_{v} \right\rVert }_{\mathcal{P}}
  + T_{v} + \sqrt{L} \mathopen{}\mathclose{ \left\lvert a_{v} \right\rvert } \right\rparen }
\end{equation*}
at the time under consideration.
By reflection, the estimate for either
differentiated layer on a separated chart of size \begin{math} \ell \geq c \rho \end{math} involves
the first moment of \begin{math}u_{v}\end{math}.
By \eqref{front:hardy} we have
\begin{equation*}
  \frac{1}{\ell}\int_{0}^{\rho} S \mathopen{}\mathclose{ \left\lvert u_{v}
    \mathopen{}\mathclose{ \left\lparen S \right\rparen } \right\rvert } \,dS
  \leq C \frac{\rho}{\ell \sqrt{L}}\mathcal{B}_{ F, v }
  \leq \frac{C}{\sqrt{L}}\mathcal{B}_{ F, v }.
\end{equation*}
The factor multiplying this moment is at most \begin{math} P \mathopen{}\mathclose{ \left\lparen L
\right\rparen } \end{math}.
The centered microscopic part contributes
\begin{math} P \mathopen{}\mathclose{ \left\lparen L \right\rparen } \rho^{-1}r_{c}^{3}P
\mathopen{}\mathclose{ \left\lparen L_{c} \right\rparen } = O
\mathopen{}\mathclose{ \left\lparen h^{2} \right\rparen } \end{math} by \eqref{turn:hierarchy}.
Its common horizontal shift is already included in the front norm.
For the difference between the actual and reference graphs we integrate
first over the signed strips and obtain the same bound.

On overlapping charts the weights differ by at most powers of
\begin{math}L\end{math}.
Thus on summing the local estimates we obtain, for \begin{math} k = 0, 1 \end{math},
\begin{equation*}
  \mathopen{}\mathclose{ \left\lVert D_{s}^{k} B_{u} v \right\rVert }_{L^{2}_{W}
    \mathopen{}\mathclose{ \left\lparen \Gamma_{*} \right\rparen } }
  \leq P \mathopen{}\mathclose{ \left\lparen L \right\rparen }
  \mathopen{}\mathclose{ \left\lparen \mathopen{}\mathclose{ \left\lVert v \right\rVert }_{H^{k}_{W}
    \mathopen{}\mathclose{ \left\lparen \Gamma_{*} \right\rparen } }
  + \mathcal{B}_{ F, v } + h^{2} \right\rparen }.
\end{equation*}
For \begin{math} k = 1 \end{math} the product \begin{math} \mathopen{}\mathclose{ \left\lparen D_{s}^{2}
c_{u} \right\rparen } v
\end{math} requires the local \begin{math}H^{1}\end{math} embedding applied
to \begin{math}v\end{math}.
For \begin{math} k = 0 \end{math} we use only the density itself.

We can now recover the derivatives in the order indicated at the beginning
of the proof.
From \begin{math} z = - c_{\phi}D_{s}w + B_{\phi}w \end{math} we have
\begin{equation*}
  c_{0} \mathopen{}\mathclose{ \left\lVert D_{s}w \right\rVert }_{L^{2}_{W}}
  \leq \mathopen{}\mathclose{ \left\lVert z \right\rVert }_{L^{2}_{W}}
  + P \mathopen{}\mathclose{ \left\lparen L \right\rparen } \mathopen{}\mathclose{ \left\lparen
    \mathopen{}\mathclose{ \left\lVert w \right\rVert }_{L^{2}_{W}} +
    \mathcal{B}_{ F, w } + h^{2} \right\rparen }.
\end{equation*}
Here we have used only the estimate with \begin{math} k = 0 \end{math}.
For \begin{math}\phi\end{math} we integrate
the linearization along the segment, treating the microscopic difference
separately as above.
This gives
\begin{equation*}
  w = \mathcal{N}_{h} \mathopen{}\mathclose{ \left\lparen \phi \right\rparen } - \mathcal{N}_{h}
    \mathopen{}\mathclose{ \left\lparen 0 \right\rparen }
  = \int_{0}^{1} D\mathcal{N}_{h} \mathopen{}\mathclose{ \left\lparen t \phi \right\rparen }
    \mathopen{}\mathclose{ \left\lbrack \phi \right\rbrack } \,dt
  = - \overline{c}\,D_{s} \phi + \overline{B} \phi.
\end{equation*}
The bars indicate averages in \begin{math}t\end{math}.
Since \begin{math} c_{ t \phi } \end{math} keeps its sign,
\begin{math} \mathopen{}\mathclose{ \left\lvert \overline{c} \right\rvert } \geq c_{0} \end{math} and the
same estimate gives
\begin{equation*}
  c_{0} \mathopen{}\mathclose{ \left\lVert D_{s} \phi \right\rVert }_{L^{2}_{W}}
  \leq \mathopen{}\mathclose{ \left\lVert w \right\rVert }_{L^{2}_{W}}
  + P \mathopen{}\mathclose{ \left\lparen L \right\rparen } \mathopen{}\mathclose{ \left\lparen
    \mathopen{}\mathclose{ \left\lVert \phi \right\rVert }_{L^{2}_{W}} +
    \mathcal{B}_{ F, \phi } + h^{2} \right\rparen }.
\end{equation*}
We differentiate the identity for \begin{math}w\end{math} once,
\begin{equation*}
  \overline{c}\,D_{s}^{2} \phi
  = D_{s} \mathopen{}\mathclose{ \left\lparen \overline{B} \phi \right\rparen }
  - \mathopen{}\mathclose{ \left\lparen D_{s}\overline{c} \right\rparen } D_{s} \phi - D_{s} w.
\end{equation*}
The last two terms are now bounded in \begin{math}L^{2}_{W}\end{math}.
In the first we can
use the estimate with \begin{math} k = 1 \end{math} since we have just bounded the \begin{math}H^{1}_{W}\end{math}
norm of \begin{math}\phi\end{math}.
Division by \begin{math}\overline{c}\end{math} and passage to the supremum in
time give \eqref{head:static}.
\end{proof}

\subsubsection{The source terms on the three arcs}
We now estimate the terms on the right of \eqref{head:w} and \eqref{head:z}.
The most singular internal term is quadratic in \begin{math}w\end{math}.
On \begin{math}H\end{math} and
\begin{math}C\end{math} we claim
\begin{equation}\label{head:regularquadratic}
  \mathopen{}\mathclose{ \left\lVert DA \mathopen{}\mathclose{ \left\lbrack w \right\rbrack } w
    \right\rVert }_{ L^{2}_{W} \mathopen{}\mathclose{ \left\lparen H \cup C \right\rparen } }
  \leq \frac{P \mathopen{}\mathclose{ \left\lparen L \right\rparen } }{h} \mathopen{}\mathclose{ \left\lparen
    \mathcal{Y}_{G} + \mathcal{B}_{F}
    \right\rparen }^{2} + h^{2} P
  \mathopen{}\mathclose{ \left\lparen L \right\rparen }.
\end{equation}
To prove this, take two intervals of comparable length \begin{math}\ell\end{math}.
In the rescaled area
coordinates the displacement \begin{math}d\end{math} associated with \begin{math}w\end{math} satisfies
\begin{equation*}
  \mathopen{}\mathclose{ \left\lVert d \right\rVert }_{H^{1}} \leq
  \frac{P \mathopen{}\mathclose{ \left\lparen L \right\rparen } }{\ell Q} \mathopen{}\mathclose{ \left\lVert w
    \right\rVert }_{H^{1}_{W}}.
\end{equation*}
One factor \begin{math} \ell Q \end{math} is recovered when we differentiate the mixed potential.
In fact, in the direct integral of \eqref{front:jointH} we transfer one
derivative to the source.
At most one of the two factors \begin{math}d\end{math} is
differentiated.
For the other one we use \begin{math} H^{1} \subset L^{\infty} \end{math},
and for the graph we use Lemma~\ref{ledger:geometry}.
The reflected curve
is separated at the rear bend.
At outflow we argue as in
\eqref{revwake:velocitytame}.
Thus the bound is
\begin{math} P \mathopen{}\mathclose{ \left\lparen L \right\rparen } \ell Q \mathopen{}\mathclose{ \left\lVert
d \right\rVert }_{H^{1}}^{2} \end{math},
which is at most
\begin{equation*}
  \frac{P \mathopen{}\mathclose{ \left\lparen L \right\rparen } }{\ell Q} \mathopen{}\mathclose{ \left\lVert w
    \right\rVert }_{ H^{1}_{W} }^{2}
  \leq \frac{P \mathopen{}\mathclose{ \left\lparen L \right\rparen } }{h} \mathopen{}\mathclose{ \left\lVert w
    \right\rVert }_{ H^{1}_{W} }^{2}.
\end{equation*}

For sources below \begin{math}\rho/2\end{math}, integration from the wall and Hardy's inequality
give \begin{math} \int_{0}^{ \rho/2 } S \mathopen{}\mathclose{ \left\lvert d
\mathopen{}\mathclose{ \left\lparen S \right\rparen } \right\rvert }^{2}\,dS \leq
P \mathopen{}\mathclose{ \left\lparen L \right\rparen } \mathcal{B}_{F}^{2} \end{math}.
On the first target
interval the differentiated
reflected kernel is bounded by \begin{math}CS/\rho^{3}\end{math}.
Its contribution is at most
\begin{math} P \mathopen{}\mathclose{ \left\lparen L \right\rparen } \mathcal{B}_{F}^{2}/\rho^{2} \end{math}.
For mixed products use
Cauchy--Schwarz, splitting with \begin{math}\chi_{\rho}\end{math} near
\begin{math} Y = \rho \end{math} as in Lemma~\ref{ledger:geometry}.
For separated intervals we use
Lemma~\ref{prelim:shells}(i), or Lemma~\ref{lem:hcocoupling} if one interval lies on
\begin{math}O\end{math}.
Centering as in Lemma~\ref{lem:quadcut} leaves
\begin{math} O \mathopen{}\mathclose{ \left\lparen h^{2} \right\rparen } \end{math} from the turn.

Put \begin{math} Z = \mathcal{Y}_{G} + \mathcal{B}_{F} \end{math} and let \begin{math}b_{w}\end{math} be
the horizontal
velocity induced
by the wake at the origin.
We subtract \begin{math} b_{w} \mathbf{e}_{X} \end{math} from the exterior velocity and keep
the full coefficient \begin{math} - hvX \end{math} in the affine part of the frame.
The remaining change in
horizontal speed satisfies
\begin{equation}
  \label{head:phase-size}
  \alpha = v - b_{w} - v \mathopen{}\mathclose{ \left\lparen h \right\rparen }, \qquad
    \mathopen{}\mathclose{ \left\lvert \alpha \right\rvert } \leq P
    \mathopen{}\mathclose{ \left\lparen L \right\rparen } \mathopen{}\mathclose{ \left\lparen Z + h^{ 3/2 }
      \right\rparen }.
\end{equation}
Indeed, compare the mixed moment equation of Lemma~\ref{lem:rates} with the one
for the stationary body.
The coefficient of the constant speed is \begin{math} - I_{*} \end{math}, while the
constant wake field contributes \begin{math} I_{*} b_{w} \end{math}.
Together these terms give \begin{math} -
I_{*} \alpha \end{math}.
The reference error is \begin{math} O \mathopen{}\mathclose{ \left\lparen h^{2}P
\mathopen{}\mathclose{ \left\lparen L \right\rparen } \right\rparen }
\end{math} by \eqref{refpatch:frontdefect}.
Varying \begin{math}g\end{math} costs
\begin{math} P \mathopen{}\mathclose{ \left\lparen L \right\rparen } \mathopen{}\mathclose{ \left\lparen Z +
h^{2} \right\rparen } \end{math}. The
centered distant wake
contributes \begin{math} h^{ 3/2 } P \mathopen{}\mathclose{ \left\lparen L \right\rparen } \end{math} and the
adjoining strip
\begin{math} O \mathopen{}\mathclose{ \left\lparen h^{2} P \mathopen{}\mathclose{ \left\lparen L
\right\rparen } \right\rparen } \end{math}.
This proves the bound on
\begin{math}\alpha\end{math}.
The height moment gives in addition
\begin{equation*}
  \mathopen{}\mathclose{ \left\lvert \lambda - \lambda \mathopen{}\mathclose{ \left\lparen h \right\rparen }
    \right\rvert } + h \mathopen{}\mathclose{ \left\lvert v - v
  \mathopen{}\mathclose{ \left\lparen h \right\rparen } \right\rvert }
  \leq P \mathopen{}\mathclose{ \left\lparen L \right\rparen } \mathopen{}\mathclose{ \left\lparen h^{ 3/2 } +
    hZ \right\rparen }.
\end{equation*}

Let \begin{math} S_{\mathrm{in}} \mathopen{}\mathclose{ \left\lparen I \right\rparen } \end{math} be an upper bound on
\begin{equation}
  \label{head:prescribed}
  P \mathopen{}\mathclose{ \left\lparen L \right\rparen } \mathopen{}\mathclose{ \left\{h \sqrt{b_{h}} + h^{
    3/2 }b_{h}^{ -N } \right\} }
\end{equation}
on \begin{math}I\end{math}.
We include the prescribed errors from the turn
in this bound and keep the initial norms separate.
We define \begin{math} q
\mathopen{}\mathclose{ \left\lparen L \right\rparen }
\end{math} to be a fixed
polynomial in \begin{math}L\end{math} times
\begin{equation}
  \label{head:return-small}
  \sqrt{b_{h}} + \sqrt{h}\,b_{h}^{ -N } + \rho +
  L^{ - B_{G}} + L^{ - B_{F}},
\end{equation}
with its degree increased to account for chart weights and Lemma~\ref{head:reconstruction}. The
terms \begin{math} L^{ - B_{G} } \end{math} and \begin{math} L^{ - B_{F} } \end{math} come from
\begin{math}\mathcal{Y}_{G}/h\end{math} and \begin{math}\mathcal{B}_{F}/h\end{math},
respectively, on the provisional bounds.

We estimate the sources and the errors in the two moments together,
keeping track of the small coefficient of the unknown displacement.

\begin{lemma}\label{lem:spatialsources}
With the front current and initial data set aside, the sources in the three equations
and the reconstruction errors of Lemma~\ref{head:reconstruction} are bounded on each
unit time interval by
\begin{equation}
  \label{head:source}
  S_{\mathrm{in}} + q \mathopen{}\mathclose{ \left\lparen L \right\rparen }
    \mathopen{}\mathclose{ \left\lbrace \mathopen{}\mathclose{ \left\lparen \mathcal{Y}_{G} \right\rparen
      }_{\mathrm{past}} +
  \mathopen{}\mathclose{ \left\lparen \mathcal{X} \right\rparen }_{\mathrm{past}}
  + \mathopen{}\mathclose{ \left\lparen \mathcal{B}_{F} \right\rparen }_{\mathrm{past}} \right\rbrace }.
\end{equation}
The time norm here is the source \begin{math}L^{2}\end{math} norm of Lemmas~\ref{lem:tail},
\ref{rear:transit}, and~\ref{lem:stripenergy}, and the reconstruction defect is measured in the
fixed-time \begin{math}L^{2}\end{math} norm.
The main-arc localization errors absorbed in
Lemma~\ref{lem:tail} are accounted for in that lemma.
\end{lemma}
\begin{proof}
Applying \begin{math} h^{\prime} \partial_{h} \end{math} to the prescribed reference gives \begin{math}
h^{2} P \mathopen{}\mathclose{ \left\lparen L \right\rparen } \end{math}.
The contribution of the front completion is
\begin{math} h^{ 3/2 } P \mathopen{}\mathclose{ \left\lparen L \right\rparen } \end{math}.
The phase
correction accounts for the
common horizontal velocity.
For the centered separated field we have \begin{math} r^{j}
\mathopen{}\mathclose{ \left\lvert
\nabla^{j} B \right\rvert } \leq C \sigma rL_{r}^{n} \end{math} with \begin{math} \sigma = \sqrt{h} P
\mathopen{}\mathclose{ \left\lparen L \right\rparen } \end{math}.
Thus on \begin{math}
\mathopen{}\mathclose{ \left\lvert P - P_{\mathrm{front}}
\right\rvert } < \rho/8 \end{math} its contribution to \begin{math} \sum_{ j \leq 2 }
\mathopen{}\mathclose{ \left\lVert
D_{s}^{j} \mathopen{}\mathclose{ \left\lparen QB \cdot n \right\rparen } \right\rVert }_{2} \end{math} is at
most \begin{math}
h^{ 3/2 } P \mathopen{}\mathclose{ \left\lparen L \right\rparen } \end{math} by \eqref{ssr:radial}.
On the
shared annulus we use
Lemma~\ref{ref:annulus} for the pulled-back reference current.
The inflow from the microscopic charts
contributes \begin{math} \rho^{\varepsilon} r_{c}^{ 1 - \varepsilon } P \mathopen{}\mathclose{ \left\lparen
L_{c} \right\rparen }
= O \mathopen{}\mathclose{ \left\lparen h^{2} \right\rparen } \end{math}.

To estimate \begin{math} A \mathcal{R} \end{math} and \begin{math} A^{2} \mathcal{R} \end{math} we apply the joined
first-order estimates of
Lemma~\ref{ledger:geometry} to the reference errors just bounded, including their first two travel
derivatives.
The term \begin{math} DA \mathopen{}\mathclose{ \left\lbrack \mathcal{R} \right\rbrack } w
\end{math} costs an
additional factor \begin{math} P \lparen
L \rparen Z/h \end{math} by
\eqref{head:regularquadratic}.
\emph{The phase.} In the displacement equation, \begin{math}S_{0}\end{math} differs from
\begin{math}m\end{math} by \begin{math} O \mathopen{}\mathclose{ \left\lparen P
\mathopen{}\mathclose{ \left\lparen L \right\rparen } e^{CL^{ 1/2 }}h
\right\rparen } \end{math} on the middle
interval by
Lemma~\ref{head:reconstruction}, by \begin{math} O_{N} \mathopen{}\mathclose{ \left\lparen L^{ - N }
\right\rparen } \end{math} on the
ends, by \begin{math} O \mathopen{}\mathclose{ \left\lparen \rho P \mathopen{}\mathclose{ \left\lparen L
\right\rparen } \right\rparen } \end{math} on
\begin{math}C\end{math} and by \begin{math} O \mathopen{}\mathclose{ \left\lparen P
\mathopen{}\mathclose{ \left\lparen L \right\rparen } H
\right\rparen } \end{math} on
\begin{math}O\end{math}.
We apply the sharpened source norm of Lemma~\ref{lem:tail} to
\begin{math} m \alpha \end{math} and \eqref{head:phase-cost} in the commuted equations. By
\eqref{head:phase-size} only the coefficient of \begin{math}Z\end{math} needs a small factor,
and choosing \begin{math}N\end{math} after the fixed exponents gives \eqref{head:source}. The
regular and rear quadratic terms are bounded by \eqref{head:regularquadratic}, with
coefficient in \eqref{head:return-small} since
\begin{math} \mathcal{Y}_{G} \leq hL^{ - B_{G} } \end{math} and
\begin{math} \mathcal{B}_{F} \leq ChL^{-B_{F}} \end{math} on the provisional bounds.
Lemma~\ref{lem:parameter-derivatives} gives
\begin{math} P \mathopen{}\mathclose{ \left\lparen L \right\rparen } \mathopen{}\mathclose{ \left\lparen h^{
3/2 } + \sqrt{h}\, Z \right\rparen }
\end{math} for the corresponding terms in \begin{math}h^{\prime}\end{math}.

\emph{The exterior field on the joined arc.}
Keep the field fixed in a graph variation and put back its value
\begin{math}R_{X}\end{math} at the reference graph.
The term in \eqref{raw:phase-transport}
has already been taken out.
Write \begin{math} F_{X} = R_{X} + \mathcal{T}_{\tau}
\mathopen{}\mathclose{ \left\lparen \phi
\right\rparen } \end{math},
\begin{math} K_{X} = AF_{X} - DF_{X}w \end{math}.
Since \begin{math} Dw \mathopen{}\mathclose{ \left\lbrack
w \right\rbrack } = z
\end{math}, the exterior sources in
\eqref{head:w} and \eqref{head:z} are
\begin{align*}
  K_{X}& = AR_{X} + \mathcal{C}_{\mathrm{ext}}, \\
  AK_{X} + DK_{X} \mathopen{}\mathclose{ \left\lbrack w \right\rbrack } + D^{2}F_{X}
    \mathopen{}\mathclose{ \left\lbrack w, w \right\rbrack }
  & = A^{2}R_{X} + DA \mathopen{}\mathclose{ \left\lbrack R_{X} \right\rbrack } w\\
  &\quad + A \mathcal{C}_{\mathrm{ext}} + D \mathcal{C}_{\mathrm{ext}} \mathopen{}\mathclose{ \left\lbrack w
    \right\rbrack }
  + D^{2} \mathcal{T}_{\tau} \mathopen{}\mathclose{ \left\lbrack w, w \right\rbrack }.
\end{align*}
We estimate the left sides.
Write \begin{math} \Gamma_{*} = H \cup C \cup O \end{math},
\begin{math} \mathopen{}\mathclose{ \left\lVert \cdot \right\rVert }_{ j, I } =
\mathopen{}\mathclose{ \left\lVert \cdot \right\rVert }_{L^{2}
\mathopen{}\mathclose{ \left\lparen I;H^{j}_{W} \mathopen{}\mathclose{ \left\lparen \Gamma_{*} \right\rparen }
\right\rparen } } \end{math} and put
\begin{equation*}
  M_{I} = h^{ 3/2 }b_{h}^{ -N }
  + \sqrt{b_{h}}\big \lparen h + \lparen \mathcal{Y}_{G} \rparen_{\mathrm{past}} + I_{\mathrm{prep}}\big \rparen
  + \sqrt{h}\, b_{h}^{ -N } Z, \qquad Z = \mathcal{Y}_{G} + \mathcal{B}_{F}.
\end{equation*}
We claim that
\begin{equation*}
  \mathopen{}\mathclose{ \left\lVert R_{X} \right\rVert }_{ 2, I } + \mathopen{}\mathclose{ \left\lVert K_{X}
    \right\rVert }_{ 1, I } + \mathopen{}\mathclose{ \left\lVert
    AK_{X} \right\rVert }_{ 0, I }
  + \mathopen{}\mathclose{ \left\lVert DK_{X} \mathopen{}\mathclose{ \left\lbrack w \right\rbrack }
    \right\rVert }_{ 0, I } + \mathopen{}\mathclose{ \left\lVert D^{2}F_{X}
    \mathopen{}\mathclose{ \left\lbrack w, w \right\rbrack } \right\rVert }_{ 0, I }
  \leq P \mathopen{}\mathclose{ \left\lparen L \right\rparen } M_{I} \mathopen{}\mathclose{ \left\lparen 1 +
    Z/h \right\rparen }.
\end{equation*}

First use the charts of Lemma~\ref{ledger:geometry}.
Work in a single
enlarged projection across each end of \begin{math}C\end{math}, and continue the graph
before taking derivatives at outflow.
In units of the chart length
\begin{math}\ell\end{math}, write \begin{math} p = u_{x} \end{math}, \begin{math} \mathcal{N}_{h} = B -
cp \end{math}, \begin{math} F_{X} = F - dp \end{math}.
Here \begin{math}u\end{math} is the displacement from the reference graph in these units,
and the slope of that graph is included in \begin{math} B, F \end{math}.
For instance \begin{math}d\end{math} is the tangential coordinate component of the
exterior field divided by \begin{math}\ell\end{math}.
Total \begin{math}x\end{math} derivatives give
\begin{equation*}
  K_{X} = DB \mathopen{}\mathclose{ \left\lbrack F_{X} \right\rbrack } - p\, Dc
    \mathopen{}\mathclose{ \left\lbrack F_{X} \right\rbrack } - DF
    \mathopen{}\mathclose{ \left\lbrack w \right\rbrack } + p\, Dd \mathopen{}\mathclose{ \left\lbrack w
      \right\rbrack }
  - cF_{x} + dB_{x} + \mathopen{}\mathclose{ \left\lparen cd_{x} - dc_{x} \right\rparen } p.
\end{equation*}
Thus \begin{math}cdp_{x}\end{math} cancels before we differentiate again.
All the source
components of \begin{math}F_{X}\end{math} are used in \begin{math} DB \mathopen{}\mathclose{ \left\lbrack
F_{X} \right\rbrack }
\end{math} and \begin{math} Dc \mathopen{}\mathclose{ \left\lbrack F_{X} \right\rbrack } \end{math}.

On a unit interval the \begin{math} H^{2}, H^{1}, L^{2} \end{math} norms of the divided
\begin{math} u, w, z \end{math}, respectively, are bounded by \begin{math} E_{\ell} = P
\mathopen{}\mathclose{ \left\lparen L
\right\rparen } \mathopen{}\mathclose{ \left\lparen Z + h^{2} \right\rparen } /
\mathopen{}\mathclose{ \left\lparen \ell Q \right\rparen } \end{math}.
We first discuss the local integrals.
For \begin{math} b = B, c \end{math} the estimates in
\eqref{revwake:velocitytame} hold in these units with the factor
\begin{math}H^{-1}\end{math} replaced by \begin{math}1\end{math} on \begin{math} H, C \end{math}, up to
powers of \begin{math}L\end{math}, and by
\begin{math}\theta^{-1}\end{math} on \begin{math}O\end{math}, where \begin{math} \theta = H/\ell
\end{math} and \begin{math}H\end{math} here denotes
the strip height.
To see the derivative count, the first variation of
a velocity trace consists of a layer and the gradient trace times the
displacement.
The gradient is in \begin{math}H^{1}\end{math} by the transfer in
Lemma~\ref{ledger:geometry}.
For its variation use, on the complex
direct and image integrals separately,
\begin{equation*}
  \delta C_{ if }a = C_{ if } \mathopen{}\mathclose{ \left\lparen \delta a \right\rparen }
  + b_{i} C_{ if } \mathopen{}\mathclose{ \left\lparen \mathopen{}\mathclose{ \left\lparen
    a/\gamma_{f}^{\prime} \right\rparen }^{\prime} \right\rparen }
  - C_{ if } \mathopen{}\mathclose{ \left\lparen \mathopen{}\mathclose{ \left\lparen a
    b_{f}/\gamma_{f}^{\prime} \right\rparen }^{\prime}
    \right\rparen }, \qquad b_{j} = \delta\gamma_{j}.
\end{equation*}
Here \begin{math}a\end{math} is a localized tangent density with smooth factors.
The last
two terms are in \begin{math}L^{2}\end{math} for \begin{math} b_{j} \in H^{1} \end{math} by
Lemma~\ref{prelim:cauchy}(i).
The variation of the tangent uses one derivative.
Apply the same formula
to the layer of the other direction and use \begin{math} H^{1} \subset L^{\infty} \end{math}.
A differentiated separated image on \begin{math}O\end{math} can also be estimated by
\begin{math} \mathopen{}\mathclose{ \left\lparen \mathopen{}\mathclose{ \left\lvert x - y \right\rvert } +
\theta \right\rparen }^{-2} \end{math}, of
row and column integral \begin{math} O \mathopen{}\mathclose{ \left\lparen 1/\theta \right\rparen } \end{math}.
No such factor enters the first variation.
Smooth factors in
\eqref{angular-kernel:split} are differentiated by the product rule.

Let \begin{math}\delta\end{math} bound the exterior velocity and its first two scaled
derivatives on an enlarged regular chart.
Off the fixed outflow collar we can take
\begin{math} \delta = h^{ 3/2 }b_{h}^{ -N }P \mathopen{}\mathclose{ \left\lparen L \right\rparen } \end{math}
by \eqref{wake:returns},
\eqref{head:phase-size} and the affine rate estimate following it.
The lower gap outside the front has height \begin{math} O \mathopen{}\mathclose{ \left\lparen
h^{N_{\mathrm{gap}}} \right\rparen } \end{math}
and is separated from these targets by at least \begin{math} h/P \mathopen{}\mathclose{ \left\lparen L
\right\rparen } \end{math}.
On the collar take the corresponding \begin{math} L^{2} \mathopen{}\mathclose{ \left\lparen I \right\rparen }
\end{math} bound, using the
\begin{math}L^{2}_{x}\end{math} norm of the supremum in height for second derivatives
as in \eqref{revwake:mainfield}.
In particular, on a divided chart,
\begin{equation*}
  \mathopen{}\mathclose{ \left\lVert F \right\rVert }_{H^{2}} + \mathopen{}\mathclose{ \left\lVert d
    \right\rVert }_{H^{2}} + \mathopen{}\mathclose{ \left\lVert F_{X}
    \right\rVert }_{H^{1}} + \mathopen{}\mathclose{ \left\lVert R_{X} \right\rVert }_{H^{2}}
  \leq P \mathopen{}\mathclose{ \left\lparen L \right\rparen } \delta/\ell.
\end{equation*}
Here we use the third scaled derivative of the reference
in \begin{math}R_{X}\end{math}, by the stationary graph bounds and \eqref{refpatch:slow}.
There is only one derivative of \begin{math}F_{X}\end{math}, since \begin{math} p = u_{x} \end{math}.

Consider for instance \begin{math} D K_{X} \mathopen{}\mathclose{ \left\lbrack w \right\rbrack } \end{math}.
From \begin{math} d
B_{x} \end{math} we get
\begin{math} Dd \mathopen{}\mathclose{ \left\lbrack w \right\rbrack } B_{x} + d
\mathopen{}\mathclose{ \left\lparen DB \mathopen{}\mathclose{ \left\lbrack w \right\rbrack }
\right\rparen }_{x} \end{math}, and from \begin{math} DF \mathopen{}\mathclose{ \left\lbrack w
\right\rbrack } \end{math} we get
\begin{math} D^{2}F \mathopen{}\mathclose{ \left\lbrack w, w \right\rbrack } + DF
\mathopen{}\mathclose{ \left\lbrack z \right\rbrack } \end{math}. Thus
\begin{math} DB \mathopen{}\mathclose{ \left\lbrack w \right\rbrack } \end{math} is needed in
\begin{math}H^{1}\end{math},
whereas
\begin{math}z\end{math} enters without derivatives.
In a product with the Hessian
of the exterior velocity both factors are bounded.
The term
\begin{math} D^{2}B \mathopen{}\mathclose{ \left\lbrack w, F_{X} \right\rbrack } \end{math}, and likewise the one with
\begin{math}c\end{math}, costs at most
\begin{math} P \mathopen{}\mathclose{ \left\lparen L \right\rparen } E_{\ell} \delta/
\mathopen{}\mathclose{ \left\lparen \theta \ell \right\rparen }
\end{math}.
Put \begin{math} \theta = 1 \end{math} on \begin{math} H, C \end{math}.
The \begin{math}H^{1}\end{math} bound for \begin{math}K_{X}\end{math} then gives the local estimate for
\begin{math}AK_{X}\end{math}.
Multiplying by \begin{math} \ell Q \end{math}, we have for all five terms
\begin{equation*}
  P \mathopen{}\mathclose{ \left\lparen L \right\rparen } Q \delta \mathopen{}\mathclose{ \left\lparen 1 +
    E_{\ell}/\theta \right\rparen }
  \leq P_{1} \mathopen{}\mathclose{ \left\lparen L \right\rparen } \delta \mathopen{}\mathclose{ \left\lparen
    1 + Z/h \right\rparen },
\end{equation*}
since \begin{math} QH \sim h \end{math} on \begin{math}O\end{math} and \begin{math} \ell Q \gtrsim h/P
\mathopen{}\mathclose{ \left\lparen L \right\rparen } \end{math} elsewhere.
In particular the pure forcing has no loss \begin{math}\ell/H\end{math}.

\emph{The layers from other charts.}
For a direction \begin{math}v\end{math} denote by \begin{math}m_{v}\end{math} the total variation of its area
layer, including the continuation.
On the retained charts integration
of the preceding bounds for \begin{math} F_{X}, DF_{X}w \end{math} gives a contribution to
\begin{math} m_{F_{X}} + m_{DF_{X}w} \end{math} at most \begin{math} P \mathopen{}\mathclose{ \left\lparen L
\right\rparen } M_{I}
\end{math} in \begin{math} L^{2} \mathopen{}\mathclose{ \left\lparen I \right\rparen } \end{math}.
Here the first variation of the exterior transport costs one derivative
of \begin{math}w\end{math} and the continuation is bounded in \begin{math}L^{2}\end{math}.
On the upper front let \begin{math} Q_{Y} = \mathopen{}\mathclose{ \left\lvert dY/ds \right\rvert }
\end{math}, \begin{math}
u_{v} = v_{f}/Q_{Y} \end{math}.
By \eqref{front:primitive} and Cauchy--Schwarz,
\begin{equation*}
  \rho \mathopen{}\mathclose{ \left\lVert u_{v} \right\rVert }_{\infty} + \int_{y_{0}}^{\rho}Y
    \mathopen{}\mathclose{ \left\lvert u_{v}^{\prime}
    \right\rvert } \, dY
  \leq C_{\varepsilon} \mathcal{B}_{F}, \qquad v = \phi, w,
\end{equation*}
since \begin{math} \int_{0}^{\rho} m^{-1} \leq C_{\varepsilon}/L_{\rho} \end{math} and
\begin{math} \int_{0}^{\rho} Y^{2}/m \leq C \rho^{2}/L_{\rho} \end{math}.
The exterior field has
gradient bounded by \begin{math} \sqrt{h} P \mathopen{}\mathclose{ \left\lparen L \right\rparen } \end{math}
here and zero vertical component
on the wall, by Lemma~\ref{lem:exteriorfront}. Thus
\begin{math}\mathcal{T}_{\tau}/Q_{Y}\end{math} and \begin{math} \mathopen{}\mathclose{ \left\lparen DF_{X}
w \right\rparen }
/Q_{Y} \end{math} have combined \begin{math} L^{1} \mathopen{}\mathclose{ \left\lparen dY \right\rparen } \end{math}
norm at most \begin{math} \sqrt{h} P \mathopen{}\mathclose{ \left\lparen L \right\rparen } \mathcal{B}_{F} \end{math}.
The reference value costs \begin{math} hP \mathopen{}\mathclose{ \left\lparen L \right\rparen } \end{math} in
velocity on this interval.
For the lower strip the wall kernel gives \begin{math}CB^{2}/\rho\end{math} with \begin{math}B\end{math}
as in \eqref{ssr:film}, and we use \eqref{wake:returns} for the wake.
Its integral is \begin{math} O \mathopen{}\mathclose{ \left\lparen h \rho P
\mathopen{}\mathclose{ \left\lparen L \right\rparen } \right\rparen }
\end{math}.
In the turn the common shift
contributes its size times the length of the arc.
On the lower branch
a horizontal shift enters with the slope, whose integral there is
\begin{math} O \mathopen{}\mathclose{ \left\lparen r_{c} P \mathopen{}\mathclose{ \left\lparen L_{c}
\right\rparen } \right\rparen } \end{math} by
Lemma~\ref{lem:lowerpass}.
The centered terms
are bounded as in \eqref{front:small-cut} and \eqref{mht:rawglobal}.
On \begin{math} Y < 2r_{c}^{ 1/3 } \end{math} even the length factor \begin{math} r_{c}^{ 1/3 } \end{math} absorbs
\begin{math} \rho^{ -N }P \mathopen{}\mathclose{ \left\lparen L_{c} \right\rparen } \end{math} by
\eqref{mat:turn-small}, increasing
\begin{math}N_{\mathrm{gap}}\end{math} if necessary.
This proves the claimed total mass
bound on the whole source.

Fix the partition at the observation time.
For a retained target of
scale \begin{math}\ell\end{math} and a source outside its enlarged chart, at distance
\begin{math} D \gtrsim \ell/P \mathopen{}\mathclose{ \left\lparen L \right\rparen } \end{math}, the row
\begin{math} \partial_{s}
G_{h} \end{math} has \begin{math}H^{1}_{s}\end{math} norm
at most \begin{math} P \mathopen{}\mathclose{ \left\lparen L \right\rparen } \end{math}.
Indeed \begin{math}
\mathopen{}\mathclose{ \left\lvert P_{s}
\right\rvert } \leq \ell P \mathopen{}\mathclose{ \left\lparen L \right\rparen } \end{math},
\begin{math} \mathopen{}\mathclose{ \left\lVert P_{ ss } \right\rVert }_{2} \leq \ell P
\mathopen{}\mathclose{ \left\lparen L \right\rparen }
\end{math}, and a kernel derivative costs \begin{math}D^{-1}\end{math}.
In varying this row at fixed area input one obtains
\begin{equation*}
  \partial_{s}\big \lparen \nabla_{P}G_{h} \cdot W_{i} \lparen s \rparen +
  \nabla_{P^{\prime}}G_{h} \cdot W_{f} \lparen s^{\prime} \rparen \big \rparen,
\end{equation*}
where the physical displacements due to \begin{math}w\end{math} satisfy
\begin{math} \mathopen{}\mathclose{ \left\lVert W_{i} \right\rVert }_{H^{1}_{s}} +
\mathopen{}\mathclose{ \left\lVert W_{f} \right\rVert }_{\infty}
\leq P \mathopen{}\mathclose{ \left\lparen L \right\rparen } Z/\rho \end{math} by the regular
bounds and the preceding primitive estimate, up to the microscopic
error just estimated.
This row costs \begin{math} P \mathopen{}\mathclose{ \left\lparen L \right\rparen } Z/
\mathopen{}\mathclose{ \left\lparen \rho D
\right\rparen } \leq P_{1} \mathopen{}\mathclose{ \left\lparen L \right\rparen } Z/h \end{math}
in \begin{math}L^{2}_{s}\end{math}.
In the corresponding undifferentiated velocity
before multiplication by the normal factor the bound is larger by
\begin{math} P \mathopen{}\mathclose{ \left\lparen L \right\rparen } /\ell \end{math}, which is compensated
on returning to area coordinates.
These estimates control the distant layers in \begin{math} K_{X}, DK_{X} \mathopen{}\mathclose{ \left\lbrack
w \right\rbrack } \end{math},
including the layer of \begin{math} DF_{X} w \end{math}, and give the joined \begin{math}H^{1}\end{math} bound
for \begin{math}K_{X}\end{math} on the retained side.

For clarity, on the common annulus \begin{math} Y \sim \rho \end{math} across the front
section take the projection onto height on both sides. By
\eqref{mat:upper-local} and \eqref{front:joined-operator-bounds}
the scaled graphs and \begin{math}w/Q_{Y}\end{math} divided by \begin{math}\rho\end{math} are bounded in
\begin{math} H^{4}, H^{3} \end{math}, respectively, by \begin{math} P \mathopen{}\mathclose{ \left\lparen L
\right\rparen }
\end{math}.
The exterior velocity there
is \begin{math} O \mathopen{}\mathclose{ \left\lparen hP \mathopen{}\mathclose{ \left\lparen L \right\rparen }
\right\rparen } \end{math} through two
divided derivatives by \eqref{ssr:film}
and Lemma~\ref{lem:exteriorfront}.
The local calculation above gives
\begin{math} P \mathopen{}\mathclose{ \left\lparen L \right\rparen } \rho h \end{math} in area norm for the
first image in
\begin{math}H^{1}\end{math} and the
varied image in \begin{math}L^{2}\end{math}, plus the distant terms just estimated.
One can therefore apply \begin{math}A\end{math} across the section.
At either end of
\begin{math}C\end{math}, \begin{math} v\, ds \end{math} is the same measure on both charts.
For a smooth
partition \begin{math} \sum\chi_{j}^{2} = 1 \end{math} the terms
\begin{math} \mathopen{}\mathclose{ \left\lbrack A, \chi_{j} \right\rbrack } v = - c_{\phi}\,
\partial_{s}\chi_{j}\, v +
\mathopen{}\mathclose{ \left\lbrack B_{\phi}, \chi_{j} \right\rbrack } v \end{math}
in the notation of Lemma~\ref{ledger:geometry} cost at most \begin{math} P
\mathopen{}\mathclose{ \left\lparen L \right\rparen } \end{math}
times the lower norm by the same layer bounds.
Indeed the layer commutator has the extra
factor \begin{math} \chi_{j} \mathopen{}\mathclose{ \left\lparen s^{\prime} \right\rparen } - \chi_{j}
\mathopen{}\mathclose{ \left\lparen s
\right\rparen } \end{math}, and the differentiated transport
cutoffs sum to zero since \begin{math} \sum_{j}\chi_{j}\partial_{s}\chi_{j} = 0 \end{math}.
Thus no endpoint distribution occurs at the second application.
The continuation at outflow
matches the value of the first image and the first jet of the original
height, as required for these two transfers.

It remains to estimate the layer of \begin{math}K_{X}\end{math} coming back from the
front in \begin{math}AK_{X}\end{math}.
Even a field supported on the retained side
can give a nonzero first image on the front.
We give the estimate
for \begin{math}Av\end{math}, with \begin{math} v = F_{X} \end{math}, since the row acting on
\begin{math} DF_{X} w \end{math} has
already been bounded.
Restore the wall scalar before forming the
layer.
Set \begin{math} s_{c} = r_{c}^{ 1/3 } \end{math} and take a cutoff \begin{math}\chi\end{math} supported in
\begin{math} \mathopen{}\mathclose{ \left\lparen s_{c}, \rho/2 \right\rparen } \end{math}, equal to one on \begin{math}
\mathopen{}\mathclose{ \left\lparen 2s_{c}, \rho/4 \right\rparen } \end{math}, with
\begin{math} \mathopen{}\mathclose{ \left\lvert S \chi^{\prime} \right\rvert } \leq C \end{math}.
Write \begin{math} R
\mathopen{}\mathclose{ \left\lparen S \right\rparen } = \partial_{s}G_{h} \mathopen{}\mathclose{ \left\lparen
P, \mathopen{}\mathclose{ \left\lparen g_{f} \mathopen{}\mathclose{ \left\lparen S
\right\rparen }, S \right\rparen } \right\rparen } \end{math}.
For a retained point at distance \begin{math} D \gtrsim \rho \end{math} from the front
centre, reflection and the slope bound give
\begin{equation*}
  \mathopen{}\mathclose{ \left\lvert R \mathopen{}\mathclose{ \left\lparen S \right\rparen } \right\rvert } + S
    \mathopen{}\mathclose{ \left\lvert R^{\prime} \mathopen{}\mathclose{ \left\lparen
    S \right\rparen } \right\rvert } \leq P \mathopen{}\mathclose{ \left\lparen L \right\rparen } S/D.
\end{equation*}
With \begin{math} t = v_{f}/Q_{Y} \end{math}, the identity preceding
\eqref{front:linear-height} for the internal field reads
\begin{equation*}
  \mathopen{}\mathclose{ \left\lparen Av \right\rparen }_{f}/Q_{Y} = \beta t -
    \mathopen{}\mathclose{ \left\lparen Ut \right\rparen }^{\prime} +
    \partial_{S} K \mathopen{}\mathclose{ \left\lbrack v \right\rbrack }, \qquad
      \mathopen{}\mathclose{ \left\lvert U \mathopen{}\mathclose{ \left\lparen S \right\rparen }
    \right\rvert } \leq C S L_{S}.
\end{equation*}
Here \begin{math} K \mathopen{}\mathclose{ \left\lbrack v \right\rbrack } \end{math} is the potential of the
entire area layer. Transfer
both derivatives onto \begin{math} R \chi \end{math}.
We have
\begin{equation*}
  \sup_{P^{\prime}}\int_{0}^{ \rho/2 } \mathopen{}\mathclose{ \left\lvert G_{h}
    \mathopen{}\mathclose{ \left\lparen \mathopen{}\mathclose{ \left\lparen g_{f}
    \mathopen{}\mathclose{ \left\lparen
    S \right\rparen }, S \right\rparen }, P^{\prime} \right\rparen } \right\rvert } \, dS \leq C \rho
\end{equation*}
in the body box.
For \begin{math} Y^{\prime}\leq2 \rho \end{math} integrate
\begin{math} C \log \mathopen{}\mathclose{ \left\lparen \mathopen{}\mathclose{ \left\lparen S + Y^{\prime}
\right\rparen } /\mathopen{}\mathclose{ \left\lvert S - Y^{\prime}
\right\rvert } \right\rparen } \end{math} after scaling by \begin{math}\rho\end{math}, and for
\begin{math} Y^{\prime} > 2 \rho \end{math} use \begin{math}CS/Y^{\prime}\end{math}.
Hence by Fubini
\begin{equation*}
  \mathopen{}\mathclose{ \left\lvert \int R \chi\, \lparen Av \rparen_{f}/Q_{Y}\, dS \right\rvert }
  \leq P \lparen L \rparen \frac{\rho}{D}
  \mathopen{}\mathclose{ \left\lparen \int_{s_{c}}^{ \rho/2 } \mathopen{}\mathclose{ \left\lvert t
    \right\rvert } \, dS + m_{v} \right\rparen }.
\end{equation*}
In this estimate the derivative of \begin{math}\chi\end{math} costs no more than
that of \begin{math}R\end{math}, since \begin{math} \mathopen{}\mathclose{ \left\lvert R \chi^{\prime}
\right\rvert } \leq P
\mathopen{}\mathclose{ \left\lparen L \right\rparen } /D \end{math} on both end intervals.
We obtain \begin{math} P \mathopen{}\mathclose{ \left\lparen L \right\rparen } M_{I} \end{math} in \begin{math} L^{2}
\mathopen{}\mathclose{ \left\lparen I \right\rparen } \end{math}.
At the upper end we have
already estimated the joined layer.
At the other end subtract
the common horizontal shift.
By \eqref{front:small-cut} and
\eqref{front:joined-operator-bounds}, on the way down to the turn
the centered first image on a chart of length \begin{math}\ell\end{math} is bounded
in velocity by \begin{math} \ell \rho^{ -N }P \mathopen{}\mathclose{ \left\lparen L_{c} \right\rparen }
\end{math}.
The wall estimate gives
the same bound for the centered exterior field.
The constant
restored on this part of the arc contributes at most
\begin{math} s_{c} \rho^{ -N }P \mathopen{}\mathclose{ \left\lparen L_{c} \right\rparen } \end{math} to the
mass.
On the lower branch it is
multiplied by the integrated slope.
We estimated the centered
part just before \eqref{mht:rawglobal}.
All these terms are
absorbed by \eqref{mat:turn-small}.

This proves the claim upon summing the charts.
Taking only the
fixed value \begin{math}R_{X}\end{math} in the calculation gives the estimates for
\begin{math} AR_{X}, A^{2}R_{X}, DA \mathopen{}\mathclose{ \left\lbrack R_{X} \right\rbrack } w \end{math}
separately, with the
same bound.
In that
case \begin{math} DF_{X} = 0 \end{math} and the input to \begin{math}A\end{math} has two derivatives.
Subtracting gives the asserted bounds for the exterior commutator.
Since \begin{math}Z/h\end{math} is bounded provisionally, the displayed estimate fits
\eqref{head:prescribed}--\eqref{head:return-small}, with the
prepared input included as below.
The powers in \begin{math}P\end{math} are independent
of the exponents in the provisional bounds.
At the outflow section, Proposition~\ref{revwake:prop:field} and \eqref{release:upstream-input} give the
bound \begin{math} P \mathopen{}\mathclose{ \left\lparen L \right\rparen } \sqrt{b_{h}}
\mathopen{}\mathclose{ \left\lbrace h + \mathopen{}\mathclose{ \left\lparen
\mathcal{Y}_{G} \right\rparen }_{\mathrm{past}} + I_{\mathrm{prep}} \right\rbrace } \end{math} in the source
norm for the exterior Hessian and the lower derivatives.
The separated part and the lower gap contribute
\begin{math} h^{ 3/2 } b_{h}^{ - N } P \mathopen{}\mathclose{ \left\lparen L \right\rparen } \end{math}.

To apply Lemma~\ref{lem:releasereturn}, orient a fixed neighborhood of the section as in
Lemma~\ref{lem:coarsecollar}.
For \begin{math}\phi\end{math} we average the speed over the intervening
graphs.
For \begin{math} w, z \end{math} we use its value on the actual graph.
In either case the one-way
crossing in Lemma~\ref{lem:wakeinventory} and the speed comparison in the proof of
Lemma~\ref{ledger:geometry} give the required lower bound.
By \eqref{revwake:velocitytame} and
\begin{math} H^{2} \hookrightarrow W^{ 1, \infty } \end{math} the speed and its first derivative are
bounded by \begin{math} P \mathopen{}\mathclose{ \left\lparen L \right\rparen } \end{math}.

The internal return of the continued layer can thus be absorbed, since its coefficient in
Lemma~\ref{lem:releasereturn} is \begin{math} P \mathopen{}\mathclose{ \left\lparen L \right\rparen }
\mathopen{}\mathclose{ \left\lparen \sqrt{b_{h}} +
hb_{h}^{ - N } \right\rparen } \end{math}. Lemma~\ref{lem:continuedoutflow} bounds the quadratic term by
\begin{math} P \mathopen{}\mathclose{ \left\lparen L \right\rparen } \mathcal{Y}_{G}^{2}/h \end{math}. For
the mixed term we use
the exterior \begin{math}C^{1}\end{math} bound \begin{math} hP \mathopen{}\mathclose{ \left\lparen L
\right\rparen } \mathopen{}\mathclose{ \left\lparen
\sqrt{b_{h}} + \sqrt{h}\,b_{h}^{ - N } \right\rparen } \end{math}.
These contributions have coefficient
\eqref{head:return-small}.
The prepared downstream norm \begin{math} h_{0} P \mathopen{}\mathclose{ \left\lparen L_{0}
\right\rparen } \end{math} carries both the decaying passage weight and the factor \begin{math} P
\mathopen{}\mathclose{ \left\lparen L \right\rparen } \sqrt{b_{h}} \end{math}.

Our choice of \begin{math} q \mathopen{}\mathclose{ \left\lparen L \right\rparen } \end{math} accounts for
\begin{math} \rho
\mathcal{B}_{F} \end{math}, \begin{math} \rho \mathcal{Y}_{G} \end{math} and
\begin{math}\mathcal{Y}_{G}^{2}/h\end{math}
in Lemma~\ref{head:reconstruction}.
The remaining error \begin{math} \rho^{3} P \mathopen{}\mathclose{ \left\lparen L
\right\rparen } \end{math}
is included in \eqref{head:prescribed}.
\end{proof}

We now collect the estimates on \begin{math} H, C, O \end{math}.
In doing so we keep the contribution
\begin{math}\mathcal{G}\end{math} from the front separate, since a loss in its coefficient would affect
the gain in \eqref{front:out}.
\begin{proposition}\label{lem:mainbound}
Fix \begin{math}p\end{math} and normalize the past unit-interval suprema by
\begin{math} s = hL^{ - p } \end{math}.
Let \begin{math} D \mathopen{}\mathclose{ \left\lparen L
\right\rparen } = L^{ 8 \pi b } \mathopen{}\mathclose{ \left\lparen
1 + \log L \right\rparen }^{m} \end{math}, with \begin{math}m\end{math} as in
Lemma~\ref{lem:hcocoupling}, enlarged if necessary for the initial energies. Then
\begin{equation}
  \label{head:primary}
  \sup_{I} \frac{\mathcal{X} \mathopen{}\mathclose{ \left\lparen I \right\rparen } + \mathcal{Y}_{E}
    \mathopen{}\mathclose{ \left\lparen I \right\rparen } }{s}
  \leq C \sup_{I} \frac{D \mathopen{}\mathclose{ \left\lparen L \right\rparen } }{s}
  \mathopen{}\mathclose{ \left\lbrace \mathcal{I}_{H} + \mathcal{I}_{0} + \mathcal{G} + S_{\mathrm{in}}
  + q \mathopen{}\mathclose{ \left\lparen L \right\rparen } \mathopen{}\mathclose{ \left\lbrace
    \mathopen{}\mathclose{ \left\lparen \mathcal{Y}_{G} \right\rparen }_{\mathrm{past}} +
  \mathopen{}\mathclose{ \left\lparen \mathcal{B}_{F} \right\rparen }_{\mathrm{past}} \right\rbrace } \right\rbrace }.
\end{equation}
Here \begin{math}\mathcal{I}_{H}\end{math} is the decayed initial data on the main arc,
\begin{math}\mathcal{I}_{0}\end{math} those on \begin{math} C, O \end{math}, and
\begin{math}\mathcal{G}\end{math} is the front input of Proposition~\ref{front:estimate}.
\end{proposition}
\begin{proof}
We insert Lemma~\ref{lem:hcocoupling} into \eqref{head:source}, retaining the fixed-time estimates on
\begin{math} C, O \end{math}.
The endpoint weights introduce a factor of at most \begin{math} L^{ 8 \pi b
} \end{math}.
With our choice of \begin{math}B_{G}\end{math} and for \begin{math}\tau_{0}\end{math}
large, the coefficient of the normalized past supremum of \begin{math}\mathcal{X}\end{math} is still
bounded by \begin{math} C \sup_{I} D \mathopen{}\mathclose{ \left\lparen L \right\rparen } q
\mathopen{}\mathclose{ \left\lparen L \right\rparen }   <
1/2 \end{math}.
We absorb this term on the left.
The incoming current in \begin{math}\mathcal{Y}_{E}\end{math} is already part of \begin{math}\mathcal{G}\end{math}.
\end{proof}

\subsection{Slopes and horizontal displacement at the front}\label{front:norm}

To use Proposition~\ref{lem:mainbound} we must estimate the front input \begin{math}\mathcal{G}\end{math}
in terms of the displacement on \begin{math}H\end{math}.
Near the turn, \begin{math} Q \sim Y
\Lambda \mathopen{}\mathclose{ \left\lparen Y \right\rparen } \end{math} with \begin{math} \Lambda
\mathopen{}\mathclose{ \left\lparen Y \right\rparen }
= \log \mathopen{}\mathclose{ \left\lparen e/\max \mathopen{}\mathclose{ \left\lparen r_{c}, Y \right\rparen }
\right\rparen } \end{math}.
We recover
the graph by integrating its slope to avoid dividing by the small speed \begin{math}Q\end{math}.
We must
then find the integration constant \begin{math} g_{F} \mathopen{}\mathclose{ \left\lparen 0 \right\rparen }
\end{math}, since the
actual graph \begin{math}g_{f}\end{math} starts at \begin{math} y_{0} > 0 \end{math}.
We set
\begin{math} L = L_{\rho} \end{math} and use
\begin{equation*}
  m \mathopen{}\mathclose{ \left\lparen Y \right\rparen } = \rho^{ 2 \varepsilon } Y^{ 1 - 2 \varepsilon }
    \Lambda \mathopen{}\mathclose{ \left\lparen Y
    \right\rparen }, \qquad
  \mathopen{}\mathclose{ \left\lVert p \right\rVert }_{ \mathcal{P} \mathopen{}\mathclose{ \left\lparen J
    \right\rparen } }^{2} = \int_{J} m
  \mathopen{}\mathclose{ \left\lvert p \right\rvert }^{2}\,dY, \qquad 0 < \varepsilon < 1/2.
\end{equation*}

\subsubsection{Changing the parameter on a fixed graph}
Before writing the equation for the slope, we check how the flux changes
when we use height instead of travel time.
Take \begin{math} s = s \mathopen{}\mathclose{ \left\lparen \tau,
Y \right\rparen }
\end{math} increasing in
\begin{math}Y\end{math}.
Here and in the front estimates
we abbreviate the projected speed \begin{math} Q_{Y} = \mathopen{}\mathclose{ \left\lvert dY/ds
\right\rvert } \end{math} by
\begin{math}Q\end{math}, with the
subscript \begin{math}i\end{math} when the branch matters.
Thus \begin{math} J = s_{Y} = 1/Q_{Y} \end{math}, and
\begin{math} v\, ds = u\, dY \end{math} gives the horizontal displacement \begin{math} u = Jv \end{math}, with
\begin{math}v\end{math} evaluated at \begin{math} s \mathopen{}\mathclose{ \left\lparen \tau, Y
\right\rparen } \end{math}. Its
evolution is given by
\begin{equation}
  \label{front:fixed-height}
  v_{\tau} + \partial_{s} j = F
  \quad \Longrightarrow \quad
  \partial_{\tau} \mathopen{}\mathclose{ \left\lparen Jv \right\rparen } + \partial_{Y}
    \mathopen{}\mathclose{ \left\lparen j - s_{\tau} v \right\rparen } = JF.
\end{equation}
Indeed \begin{math} J_{\tau} = \mathopen{}\mathclose{ \left\lparen s_{\tau} \right\rparen }_{Y} \end{math},
and the terms
\begin{math} Js_{\tau} \partial_{s} v \end{math} cancel.
At a moving endpoint
\begin{math} Y_{*} \mathopen{}\mathclose{ \left\lparen \tau \right\rparen } \end{math} the current is therefore
\begin{math} j - \mathopen{}\mathclose{ \left\lparen s_{\tau} + JY_{*}^{\prime} \right\rparen } v \end{math}, as in
\eqref{head:matching}.

At fixed time \begin{math} v \mapsto Jv \end{math} is linear.
Thus if
\begin{math}N_{Y}\end{math} denotes the graph operator in the height variable, \begin{math} \mathcal{N}_{h}
\mathopen{}\mathclose{ \left\lparen v \right\rparen } = J^{-1} N_{Y} \mathopen{}\mathclose{ \left\lparen Jv
\right\rparen } \end{math} gives
\begin{equation*}
  Jw = N_{Y} \mathopen{}\mathclose{ \left\lparen u \right\rparen }, \qquad Jz = DN_{Y}
    \mathopen{}\mathclose{ \left\lparen u \right\rparen }
    \mathopen{}\mathclose{ \left\lbrack N_{Y} \mathopen{}\mathclose{ \left\lparen u \right\rparen } \right\rbrack }.
\end{equation*}

\subsubsection{Changing the projection at the turn}
At the turn the independent variable in the new projection depends on the graph.
The first
variation still represents the same area element.
For the second we must also differentiate the
inverse projection.

We separate the horizontal position of the point \begin{math}P_{\mathrm{front}}\end{math} on
\begin{math} Y = 0 \end{math} before differentiating.
Its speed under a field
\begin{math}U\end{math} is \begin{math} U^{X} \mathopen{}\mathclose{ \left\lparen P_{\mathrm{front}}
\right\rparen } \end{math}. The
velocity of the centered graph is computed with
\begin{math} U - U^{X} \mathopen{}\mathclose{ \left\lparen P_{\mathrm{front}} \right\rparen } e_{X}
\end{math}.
The cutoff for the
translation is constant wherever the projections overlap near the turn.

We subtract the reference speed in the original coordinates and transform the resulting field at
\begin{math}g\end{math}.
If we transformed the two speeds separately at
\begin{math}g\end{math} and \begin{math}g_{*}\end{math}, their difference would contain the
additional term \begin{math} \mathopen{}\mathclose{ \left\lparen DT_{g} - DT_{ g_{*} } \right\rparen }
\mathcal{V}_{h} \mathopen{}\mathclose{ \left\lparen g_{*}
\right\rparen } \end{math}. Lemma~\ref{lem:refiter} gives the extension of the centered reference speed
across the turn.

In two oriented orthogonal graph coordinates, at a fixed time, write
\begin{equation*}
  \mathopen{}\mathclose{ \left\lparen u, Tg \mathopen{}\mathclose{ \left\lparen u \right\rparen }
    \right\rparen } = \mathopen{}\mathclose{ \left\lparen c x + s_{\theta} g
    \mathopen{}\mathclose{ \left\lparen x \right\rparen }, - s_{\theta} x +
  c g \mathopen{}\mathclose{ \left\lparen x \right\rparen } \right\rparen }, \qquad
  p = c + s_{\theta} g_{x} > 0,
\end{equation*}
where \begin{math} c^{2} + s_{\theta}^{2} = 1 \end{math}.
This \begin{math}s_{\theta}\end{math}
is the sine of the angle between projections.
In the following formulas the right sides are
evaluated at \begin{math} x = x \mathopen{}\mathclose{ \left\lparen u \right\rparen } \end{math}.
Differentiation at fixed
\begin{math}u\end{math} gives
\begin{equation}
  \label{front:projection-jet}
  J_{T} \mathopen{}\mathclose{ \left\lbrack d \right\rbrack } = \frac{d}{p}, \qquad B_{T}
    \mathopen{}\mathclose{ \left\lbrack d, e \right\rbrack } = -
    s_{\theta} \partial_{u}
  \mathopen{}\mathclose{ \left\lparen de/p \right\rparen }, \qquad
  C_{T} \mathopen{}\mathclose{ \left\lbrack d, e, f \right\rbrack } = s_{\theta}^{2} \partial_{u}^{2}
    \mathopen{}\mathclose{ \left\lparen def/p \right\rparen },
\end{equation}
where \begin{math} J_{T} = DT_{g} \end{math}, \begin{math} B_{T} = D^{2} T_{g} \end{math} and
\begin{math} C_{T} = D^{3} T_{g} \end{math}. Indeed, at fixed \begin{math}u\end{math} a
variation \begin{math}e\end{math} gives \begin{math} \delta x = - s_{\theta} e/p \end{math}. For
any \begin{math}a\end{math} fixed as a function of \begin{math}x\end{math}, we therefore have
\begin{equation*}
  \delta \mathopen{}\mathclose{ \left\lparen \frac{a}{p} \right\rparen }
  = - \frac{s_{\theta} e}{p} \partial_{x} \mathopen{}\mathclose{ \left\lparen \frac{a}{p} \right\rparen }
  - \frac{s_{\theta} ae_{x}}{p^{2}}
  = - s_{\theta} \partial_{u} \mathopen{}\mathclose{ \left\lparen \frac{ae}{p} \right\rparen }.
\end{equation*}
Taking \begin{math} a = d \end{math} gives \begin{math}B_{T}\end{math}.
Applying the same
identity with \begin{math} a = de \end{math} and commuting the variation with
\begin{math}\partial_{u}\end{math} gives \begin{math}C_{T}\end{math}.

For the moment we leave out the area factors.
Denote the
centered shape operator by \begin{math}N\end{math} and set \begin{math} w = N \mathopen{}\mathclose{ \left\lparen g
\right\rparen } \end{math}, \begin{math} A = DN \mathopen{}\mathclose{ \left\lparen g \right\rparen }
\end{math} and \begin{math} z
= Aw \end{math}.
From \begin{math} \widetilde{N} \mathopen{}\mathclose{ \left\lparen Tg \right\rparen } = DT_{g} N
\mathopen{}\mathclose{ \left\lparen g \right\rparen }
\end{math} and the identity obtained by differentiating it we get
\begin{equation}
  \label{front:projection-states}
  \widetilde{w} = J_{T} w, \qquad
  \widetilde{z} = J_{T} z + B_{T} \mathopen{}\mathclose{ \left\lbrack w, w \right\rbrack }, \qquad
  \widetilde{A} \mathopen{}\mathclose{ \left\lparen J_{T} R \right\rparen } = J_{T} AR + B_{T}
    \mathopen{}\mathclose{ \left\lbrack R, w \right\rbrack }.
\end{equation}
Fix \begin{math}R\end{math} in the original coordinates.
Differentiating the last identity in
direction \begin{math}w\end{math} gives
\begin{align*}
  D^{2} \widetilde{N} \mathopen{}\mathclose{ \left\lbrack J_{T} w, J_{T} R \right\rbrack } + \widetilde{A}
    B_{T} \mathopen{}\mathclose{ \left\lbrack w,
    R \right\rbrack }
  & = J_{T} D^{2} N \mathopen{}\mathclose{ \left\lbrack w, R \right\rbrack } + B_{T}
    \mathopen{}\mathclose{ \left\lbrack w, AR \right\rbrack } \\
  &\quad + B_{T} \mathopen{}\mathclose{ \left\lbrack R, Aw \right\rbrack } + C_{T}
    \mathopen{}\mathclose{ \left\lbrack w, R, w \right\rbrack }.
\end{align*}
On the other hand, \begin{math} \widetilde{A}^{2} \mathopen{}\mathclose{ \left\lparen J_{T} R \right\rparen }
= \widetilde{A} \mathopen{}\mathclose{ \left\lparen
J_{T} AR \right\rparen } + \widetilde{A} B_{T} \mathopen{}\mathclose{ \left\lbrack R, w \right\rbrack }
\end{math}.
Adding and applying
\eqref{front:projection-states} to \begin{math}AR\end{math}, we obtain
\begin{align}
  \widetilde{A}^{2} \mathopen{}\mathclose{ \left\lparen J_{T} R \right\rparen } + D^{2} \widetilde{N}
    \mathopen{}\mathclose{ \left\lbrack J_{T} R, J_{T}
    w \right\rbrack }
  & = J_{T} \mathopen{}\mathclose{ \left\lbrace A^{2} R + D^{2} N \mathopen{}\mathclose{ \left\lbrack R, w
    \right\rbrack } \right\rbrace } \notag\\[-1mm]
  &\quad + 2B_{T} \mathopen{}\mathclose{ \left\lbrack w, AR \right\rbrack } + B_{T}
    \mathopen{}\mathclose{ \left\lbrack R, Aw \right\rbrack } + C_{T}
    \mathopen{}\mathclose{ \left\lbrack R, w, w \right\rbrack }.
  \label{front:projection-mixed}
\end{align}
In particular \begin{math} \widetilde{A} B_{T} \mathopen{}\mathclose{ \left\lbrack R, w \right\rbrack }
\end{math} cancels, whereas the
quadratic term in \begin{math}\widetilde{z}\end{math} remains.
Each of the two graphs has its
own inverse projection in these formulas.

\emph{The current at a moving join.}
On each overlap fix the two orthogonal frames in centered physical
coordinates, taking the charts large enough for the local transports.
In projected area measure on the first chart write
\begin{math} z_{\tau} + \partial_{x}j = F \end{math}.
Since \begin{math} p = u_{x} \end{math}, in the
second chart we have
\begin{equation*}
  \mathopen{}\mathclose{ \left.\partial_{\tau} \right\rvert }_{u}
  = \mathopen{}\mathclose{ \left.\partial_{\tau} \right\rvert }_{x}
  - \frac{u_{\tau}}{p}\partial_{x},
  \qquad \partial_{u} = \frac{1}{p}\partial_{x}.
\end{equation*}
Here \begin{math}u_{\tau}\end{math} is taken at fixed \begin{math}x\end{math}.
Applying these identities and
using \begin{math} p_{\tau} = \partial_{x}u_{\tau} \end{math} we obtain
\begin{align*}
  \mathopen{}\mathclose{ \left.\partial_{\tau} \right\rvert }_{u} \mathopen{}\mathclose{ \left\lparen
    \frac{z}{p} \right\rparen }
  + \partial_{u} \mathopen{}\mathclose{ \left\lparen j + u_{\tau} \frac{z}{p} \right\rparen }
  & = \frac{z_{\tau} + \partial_{x}j}{p}
  + \frac{z}{p^{2}} \mathopen{}\mathclose{ \left\lparen \partial_{x}u_{\tau} - p_{\tau} \right\rparen }
  = \frac{F}{p}.
\end{align*}
By \eqref{front:projection-states} the full state is
\begin{math} z/p - \partial_{u}M_{2} \end{math}, where \begin{math} M_{2} = s_{\theta}w^{2}/p \end{math}.
We must therefore add \begin{math}\partial_{\tau}M_{2}\end{math} at fixed \begin{math}u\end{math} to the current.
At \begin{math} u = u_{b} \mathopen{}\mathclose{ \left\lparen \tau \right\rparen } \end{math} we subtract the
speed of the join
times the state.
The extra term in the relative current is then
\begin{equation}
  \label{front:projection-current}
  \mathopen{}\mathclose{ \left\lparen \partial_{\tau} + u_{b}^{\prime} \partial_{u} \right\rparen } M_{2}
    \mathopen{}\mathclose{ \left\lparen \tau, u_{b}
  \mathopen{}\mathclose{ \left\lparen \tau \right\rparen } \right\rparen }.
\end{equation}
To localize \begin{math}M_{2}\end{math} in the overlap, take the same smooth cutoff in the state and in
the current, equal to one at the join.
The two mixed derivatives of the product then cancel in the
conservative equation.
After the correction both charts give the same relative current.
At the upper exit
we use the state and the slope in height, and from there to \begin{math} Y = \rho \end{math} we use
\eqref{front:fixed-height}.

\subsubsection{Reconstructing the displacement from its slope}
Integrating the slope leaves one constant on each graph.
We keep the common
translation separate from the data coming out of the turn.
Choose a smooth
cutoff \begin{math}\chi\end{math} equal to one on \begin{math} \mathopen{}\mathclose{ \left\lbrack 0, 1 \right\rbrack }
\end{math} and zero on \begin{math} \mathopen{}\mathclose{ \left\lbrack 2, \infty \right\rparen } \end{math}, and
put \begin{math} q_{\rho} = \partial_{Y} \mathopen{}\mathclose{ \left\lparen Y \chi
\mathopen{}\mathclose{ \left\lparen Y/\rho \right\rparen }
\right\rparen } \end{math}.
For each \begin{math} v = \phi, w, z \end{math} let \begin{math}a_{v}\end{math} be the common
horizontal shift on \begin{math} Y = 0 \end{math}. Then
\begin{equation}
  \label{front:primitive}
  v_{i}/Q_{i} = a_{v} q_{\rho} + \eta_{ v, i }, \qquad
  \eta_{ v, i } \mathopen{}\mathclose{ \left\lparen Y \right\rparen } = A_{ v, i } + \int_{ y_{i} }^{Y} p_{
    v, i } \mathopen{}\mathclose{ \left\lparen S
    \right\rparen } \,dS,
  \qquad \mathopen{}\mathclose{ \left\lparen y_{f}, y_{F} \right\rparen } =
    \mathopen{}\mathclose{ \left\lparen y_{0}, 0 \right\rparen }.
\end{equation}
The comparison remainder starts from \begin{math} A_{ v, F } = 0 \end{math}.
\begin{math} A_{ v, f } = A_{v} \end{math} is the displacement at \begin{math}y_{0}\end{math}
after the common shift has been subtracted, with \begin{math} \mathopen{}\mathclose{ \left\lvert A_{v} \right\rvert }
  \leq r_{c} P \mathopen{}\mathclose{ \left\lparen L_{c} \right\rparen } \end{math} by \eqref{turn:hierarchy}
    on the patch.
Its linear
extension to zero on \begin{math} \mathopen{}\mathclose{ \left\lbrack 0, y_{0} \right\rbrack } \end{math}
contributes \begin{math} T_{v}
  \sim \rho^{\varepsilon} y_{0}^{ - \varepsilon } \sqrt{L_{c}} \mathopen{}\mathclose{ \left\lvert A_{v}
    \right\rvert } \end{math}
to the fixed-time slope norm.
In the time estimate we use the incoming flux at
\begin{math}y_{0}\end{math} from Section~\ref{sec:material}.

The next estimate measures how much of the main-arc contribution returns to that arc after passage
through the front.
The gain \begin{math} L^{ - 1/2 } \end{math} occurs in \eqref{front:out}. For
the spatial estimate \eqref{front:pointwise} a polynomial loss is sufficient.
\begin{proposition}\label{front:estimate}
Let \begin{math}I\end{math} have rescaled length at most one. Let
\begin{math}\mathcal{Y}\end{math} measure the main-arc energy and its fluxes, and let
\begin{math}\mathcal{G}\end{math} measure the outgoing flux at \begin{math} Y = \rho \end{math}
for each of \begin{math} \phi, w, z \end{math} together with the velocity forcing that the front
induces on the main arc. Then
\begin{equation}
  \label{front:out}
  \mathcal{G} \mathopen{}\mathclose{ \left\lparen I \right\rparen } \leq C \mathcal{I}_{F}
    \mathopen{}\mathclose{ \left\lparen I \right\rparen } + Ch^{ 3/2 } L^{N} +
  CL^{ - 1/2 } \mathcal{Y}
  + C_{J} L^{ - J } \mathopen{}\mathclose{ \left\lparen \mathcal{Y}_{G} \right\rparen }_{\mathrm{past}}.
\end{equation}
Here \begin{math}J\end{math} is fixed in the localization estimates.
The same proof yields
\begin{equation}
  \label{front:pointwise}
  \mathcal{B}_{F} \mathopen{}\mathclose{ \left\lparen I \right\rparen } \leq P
    \mathopen{}\mathclose{ \left\lparen L \right\rparen } \mathopen{}\mathclose{ \left\lbrace
    \mathopen{}\mathclose{ \left\lparen \mathcal{Y}_{E} \right\rparen }_{\mathrm{past}}
  + \mathcal{I}_{F} + \mathopen{}\mathclose{ \left\lparen S_{\mathrm{in}} \right\rparen }_{\mathrm{past}}
    \right\rbrace }
  + C_{J} L^{ - J } \mathopen{}\mathclose{ \left\lparen \mathcal{Y}_{G} \right\rparen }_{\mathrm{past}}.
\end{equation}
In these estimates \begin{math}\mathcal{I}_{F}\end{math} is given by \eqref{front:initreturn}
and the terms from the body on the right are measured in the weighted past norms.
\end{proposition}

The proof, completed in Subsection~\ref{proof:front-gain} on page~\pageref{proof:front-gain}, couples the
slope to the translation.
This requires estimates for the velocity derivatives on both moving graphs. On
one graph the \begin{math}L^{2}\end{math} estimate for the Cauchy integral~\cite{CMM} suffices.
For the
interaction of the graphs and the reflected kernel we use Lemma~\ref{front:cauchy}, whose weighted
estimates are uniform as \begin{math} r_{c} \downarrow0 \end{math}.

We begin at \begin{math} Y = 0 \end{math} with two Hardy inequalities and the variations of the
horizontal velocity.
\begin{lemma}\label{front:wall}
If \begin{math} g \mathopen{}\mathclose{ \left\lparen 0 \right\rparen } = 0 \end{math} and \begin{math} p =
g_{Y} \end{math}, then
\begin{align}
  \mathopen{}\mathclose{ \left\lVert g/Y \right\rVert }_{ L^{2} \mathopen{}\mathclose{ \left\lparen m, dY
    \right\rparen } } & \leq C_{\varepsilon}
  \mathopen{}\mathclose{ \left\lVert p \right\rVert }_{\mathcal{P}},
  \label{front:hardy}\\
  \mathopen{}\mathclose{ \left\lvert g \mathopen{}\mathclose{ \left\lparen \rho \right\rparen } \right\rvert }
    + \mathopen{}\mathclose{ \left\lvert \int_{0}^{\rho} K
    \mathopen{}\mathclose{ \left\lparen Y \right\rparen } g
  \mathopen{}\mathclose{ \left\lparen Y \right\rparen } \,dY \right\rvert }
  & \leq C_{\varepsilon} L^{ - 1/2 } \mathopen{}\mathclose{ \left\lVert p \right\rVert }_{\mathcal{P}},
  \qquad \mathopen{}\mathclose{ \left\lvert K \mathopen{}\mathclose{ \left\lparen Y \right\rparen }
    \right\rvert } \leq C/Y. \label{front:wallbound}
\end{align}
For the comparison indicator, take variations of the graph in directions vanishing at
\begin{math} Y = 0 \end{math}, after extracting the horizontal translation in
\eqref{front:primitive}.
The planar horizontal velocity at the wall and its first two variations
are
\begin{align}
  \mathcal{B} \mathopen{}\mathclose{ \left\lparen g \right\rparen } & = \frac{1}{\pi} \int_{0}^{\rho} \arctan
    \mathopen{}\mathclose{ \left\lparen g
  \mathopen{}\mathclose{ \left\lparen Y \right\rparen } /Y \right\rparen } \,dY,
  \label{front:wallmap}\\
  D \mathcal{B}_{g} \mathopen{}\mathclose{ \left\lbrack \eta \right\rbrack } & = \frac{1}{\pi} \int_{0}^{\rho}
  \frac{Y \eta}{Y^{2} + g^{2}}\,dY, \notag\\
  D^{2} \mathcal{B}_{g} \mathopen{}\mathclose{ \left\lbrack \eta, \zeta \right\rbrack } & = - \frac{2}{\pi}
    \int_{0}^{\rho}
  \frac{g/Y}{\mathopen{}\mathclose{ \left\lparen 1 + \mathopen{}\mathclose{ \left\lparen g/Y
    \right\rparen }^{2} \right\rparen }^{2}} \frac{\eta}{Y}
    \frac{\zeta}{Y}\,dY.
  \label{front:wallhessian}
\end{align}
Suppose \begin{math}\zeta\end{math} is absolutely continuous with
\begin{math} \zeta \mathopen{}\mathclose{ \left\lparen 0 \right\rparen } = 0 \end{math} and \begin{math}
\delta_{\eta} = \sup_{ 0 < Y <
\rho } \mathopen{}\mathclose{ \left\lvert
\eta \mathopen{}\mathclose{ \left\lparen Y \right\rparen } \right\rvert } / \mathopen{}\mathclose{ \left\lparen
Y \Lambda \mathopen{}\mathclose{ \left\lparen Y \right\rparen }
\right\rparen } \end{math} is finite. Then
\begin{equation}
  \label{front:walltame}
  \mathopen{}\mathclose{ \left\lvert D^{2} \mathcal{B}_{g} \mathopen{}\mathclose{ \left\lbrack \eta, \zeta
    \right\rbrack } \right\rvert }
  \leq \frac{C_{\varepsilon} \delta_{\eta}}{\sqrt{L}}
  \mathopen{}\mathclose{ \left\lparen \mathopen{}\mathclose{ \left\lVert \Lambda \zeta_{Y} \right\rVert
    }_{\mathcal{P}} +
  \mathopen{}\mathclose{ \left\lVert \zeta_{Y} \right\rVert }_{\mathcal{P}} \right\rparen }.
\end{equation}
On the patch graph we include the linear extension of the endpoint value to zero.
We treat the
common translation separately in Lemmas~\ref{lem:frontshear} and~\ref{lem:exteriorfront}.
\end{lemma}
\begin{proof}
Integrating by parts with \begin{math} \mathopen{}\mathclose{ \left\lparen Y^{ - 2 \varepsilon } \Lambda
\right\rparen }^{\prime} \leq -
2 \varepsilon Y^{ - 1 - 2 \varepsilon } \Lambda \end{math} yields \eqref{front:hardy}.
\begin{math} g \mathopen{}\mathclose{ \left\lparen \rho \right\rparen } \end{math} has kernel
\begin{math}1\end{math} on
\begin{math}p\end{math}, and Fubini bounds the pairing kernel by
\begin{math} C \log \mathopen{}\mathclose{ \left\lparen \rho/s \right\rparen } \end{math} for
\eqref{front:wallbound}. With
\begin{math} s = \rho e^{ - u } \end{math} their squared dual norms are at most \begin{math} CL^{-1}
\int_{0}^{\infty} \mathopen{}\mathclose{ \left\lparen 1 + u \right\rparen }^{2} e^{ - 2 \varepsilon u }\,du
\end{math}.
On the patch
interval \begin{math} \mathopen{}\mathclose{ \left\lbrack y_{0}, \rho \right\rbrack } \end{math},
\begin{math}A_{v}\end{math}
contributes \begin{math} \mathopen{}\mathclose{ \left\lvert A_{v} \right\rvert } \end{math} at
\begin{math}\rho\end{math} and \begin{math} C \mathopen{}\mathclose{ \left\lvert A_{v} \right\rvert } \log
\mathopen{}\mathclose{ \left\lparen
\rho/y_{0} \right\rparen } \end{math} to the functional on \begin{math} Y = 0 \end{math}. Differentiation
gives \eqref{front:wallhessian}.
Since \begin{math}\Lambda\end{math} is nonincreasing, the
absolute value of the second variation is at most
\begin{equation*}
  C \delta_{\eta} \int_{0}^{\rho} \frac{\Lambda \mathopen{}\mathclose{ \left\lparen Y \right\rparen } }{Y}
  \int_{0}^{Y} \mathopen{}\mathclose{ \left\lvert \zeta_{Y} \mathopen{}\mathclose{ \left\lparen S
    \right\rparen } \right\rvert } \,dS\,dY
  \leq C \delta_{\eta} \int_{0}^{\rho} \Lambda \mathopen{}\mathclose{ \left\lparen S \right\rparen }
    \mathopen{}\mathclose{ \left\lvert \zeta_{Y}
  \mathopen{}\mathclose{ \left\lparen S \right\rparen } \right\rvert }
  \log \mathopen{}\mathclose{ \left\lparen \rho/S \right\rparen } \,dS.
\end{equation*}
The same dual norm bound proves \eqref{front:walltame}.
It also justifies the differentiation by
approximation.

The change in the wall velocity itself on this interval is
\begin{math} O \mathopen{}\mathclose{ \left\lparen h \rho \right\rparen } \end{math} from the metric and
\begin{math} O \mathopen{}\mathclose{ \left\lparen r_{c} \right\rparen } \end{math} from the gap.
Indeed the wall row of
\eqref{angular-kernel:split} differs from the planar Poisson kernel by at most
\begin{math}Ch\end{math} times that kernel, and its source derivative by
\begin{math}Ch/Y^{2}\end{math}, so the centered Hessian error satisfies the preceding bound with
an extra factor \begin{math}h\end{math}.
The part of the gap within distance
\begin{math}Cr_{c}\end{math} costs \begin{math} O \mathopen{}\mathclose{ \left\lparen r_{c} \right\rparen }
\end{math}, and beyond it
\eqref{mat:cohort} gives \begin{math} \int_{ r_{c} }^{\rho} b_{+} \mathopen{}\mathclose{ \left\lparen Y
\right\rparen } \,dY/Y \lesssim
r_{c} \end{math} on the upper branch, while the lower branch, of height at most
\begin{math}Cr_{c}\end{math}, contributes
\begin{math} C \int_{ r_{c} }^{\infty} r_{c}^{2}\,dD/D^{2} \end{math}.
\end{proof}

\subsubsection{The slope and translation along the symmetry line}
\label{front:energy-section}\label{front:anchor}
We measure \begin{math}g\end{math} from a moving point
\begin{math} \mathopen{}\mathclose{ \left\lparen X_{\mathrm{f}} \mathopen{}\mathclose{ \left\lparen \tau
\right\rparen }, 0 \right\rparen } \end{math}.
In \begin{math} g_{\tau}
  + V^{Y} g_{Y} = V^{X} - X_{\mathrm{f}}^{\prime} \end{math} the translation is independent of
height.
Differentiating in \begin{math}Y\end{math} gives, for \begin{math} p = g_{Y} \end{math},
\begin{equation}
  \label{front:slope-equation}
  p_{\tau} + V^{Y} p_{Y} = V^{X}_{Y} + \mathopen{}\mathclose{ \left\lparen V^{X}_{X} - V^{Y}_{Y}
    \right\rparen } p - V^{Y}_{X} p^{2}.
\end{equation}
Set \begin{math} U_{i} \mathopen{}\mathclose{ \left\lparen Y \right\rparen } = V^{Y}
\mathopen{}\mathclose{ \left\lparen g_{i} \mathopen{}\mathclose{ \left\lparen Y
\right\rparen }, Y \right\rparen } \end{math}
and let \begin{math} K_{i} \mathopen{}\mathclose{ \left\lbrack d_{f} \right\rbrack } \end{math} be the
potential of the layer
\begin{math} d_{f} \mathopen{}\mathclose{ \left\lparen S \right\rparen } \,dS \end{math} on the active graph,
using area coordinates
elsewhere. A change of the evaluation point gives the coefficient \begin{math} V^{X}_{X} -
g_{i}^{\prime} V^{Y}_{X} = \beta - U_{i}^{\prime} \end{math} by the divergence equation. A change
of the source contributes the total height derivative of its potential.
Thus a horizontal
displacement \begin{math}d\end{math} changes the graph speed, up to the constant subtracted at
the wall, by
\begin{equation*}
  - U_{i} d_{i}^{\prime} + \mathopen{}\mathclose{ \left\lparen \beta - U_{i}^{\prime} \right\rparen } d_{i} +
    \partial_{Y} K_{i} \mathopen{}\mathclose{ \left\lbrack
  d_{f} \right\rbrack },
  \qquad U_{i}^{\prime} = V^{Y}_{Y} + g_{i}^{\prime} V^{Y}_{X}.
\end{equation*}
For a fixed field the layer term is absent.
One more differentiation gives
\begin{equation}
  \label{front:linear-height}
  - U_{i} d_{i}^{ \prime \prime } + \mathopen{}\mathclose{ \left\lparen \beta - 2U_{i}^{\prime}
    \right\rparen } d_{i}^{\prime} +
  \mathcal{L}_{i} \mathopen{}\mathclose{ \left\lbrack d \right\rbrack },
  \qquad \mathcal{L}_{i} \mathopen{}\mathclose{ \left\lbrack d \right\rbrack } = - U_{i}^{ \prime \prime }
    d_{i} + \partial_{Y}^{2} K_{i}
  \mathopen{}\mathclose{ \left\lbrack d_{f} \right\rbrack }.
\end{equation}
In particular, for \begin{math} d_{i} = z_{i}/Q_{i} \end{math} this is the slope part of
\begin{math} \mathopen{}\mathclose{ \left\lparen A + D \mathcal{T}_{\tau} \right\rparen } z \end{math} in
\eqref{head:z}.
The term
\begin{math} - g_{i}^{ \prime \prime } \delta U_{i} \mathopen{}\mathclose{ \left\lbrack d \right\rbrack }
\end{math} is included here.
Its two summands come from \begin{math} - U_{i}^{ \prime \prime } d_{i} \end{math} and
\begin{math} g_{i}^{ \prime \prime } \partial_{X} K_{i} \mathopen{}\mathclose{ \left\lbrack d_{f}
\right\rbrack } \end{math},
respectively.
It is present even after the quadratic term
\begin{math} DA \mathopen{}\mathclose{ \left\lbrack w \right\rbrack } w \end{math} has been separated.

For \begin{math} w, z \end{math} use \eqref{front:linear-height} at the actual graphs. For
\begin{math}\phi\end{math} interpolate the abscissae linearly at fixed height, including the
wall translations, and average \begin{math}U_{i}\end{math} and the layer along this segment. By
\eqref{front:fixed-height} the Jacobian introduces no other transport speed.
Differentiate in
height after evaluating the coefficient.
The graphs remain ordered, so at coincidence we take the
exterior trace as in Lemma~\ref{lem:stateequations}.

We use this interpolation for \begin{math} Y \geq s = r_{c}^{ 1/3 } \end{math} and the matched
graphs of Appendix~\ref{rev:front} below \begin{math}s\end{math}.
By \eqref{mat:cohort} and
\eqref{mat:upper-local}, the correction \begin{math} \chi_{\mathrm{gap}} b_{+} \end{math} to the
passive graph, when retained, has scaled \begin{math}H^{3}\end{math} norm at most \begin{math} P
\mathopen{}\mathclose{ \left\lparen L_{l} \right\rparen } \mathopen{}\mathclose{ \left\lparen r_{c}/l
\right\rparen }^{ 3/8 } \end{math} on
\begin{math} Y \sim l \end{math}.
We include it in \begin{math}T_{\mu}\end{math}.

\emph{The interval below \begin{math}s\end{math}.} We use the following consequence of the
coarse estimates, also for the trace at \begin{math}s\end{math}.
In the rest of this section
\begin{math}T_{\mu}\end{math} can be enlarged to \begin{math} C \rho^{ - N } r_{c}^{\nu}
\mathopen{}\mathclose{ \left\lparen 1
  + L_{c} \right\rparen }^{N} \end{math} for a fixed \begin{math}N\end{math} and a sufficiently small
fixed \begin{math} \nu > 0 \end{math} as in Lemma~\ref{lem:quadcut}. For
\begin{math} v = \phi, w, z \end{math},
\begin{equation}
  \label{front:small-cut}
  \mathopen{}\mathclose{ \left\lVert \sqrt{\Lambda} p_{v} \right\rVert }_{ \mathcal{P}
    \mathopen{}\mathclose{ \left\lparen Y < s \right\rparen } }
  + \sqrt{m \mathopen{}\mathclose{ \left\lparen s \right\rparen } sL_{c}}\,\mathopen{}\mathclose{ \left\lvert
    p_{v} \mathopen{}\mathclose{ \left\lparen s \right\rparen } \right\rvert } +
  \rho^{\varepsilon} s^{ - \varepsilon } \sqrt{L_{c}}\,\mathopen{}\mathclose{ \left\lvert \eta_{v}
    \mathopen{}\mathclose{ \left\lparen s
    \right\rparen } \right\rvert }
  + T_{v} \leq T_{\mu}.
\end{equation}
Here and below the slope is integrated only on its graph, with the endpoint lift in
\eqref{front:primitive} when required.

This is a routine consequence of the coarse estimates.
On a chart \begin{math} Y \sim l \end{math}
between \begin{math}y_{0}\end{math} and \begin{math}2s\end{math} the centered displacements
divided by \begin{math}l\end{math} are bounded in \begin{math} H^{4}, H^{3}, H^{2} \end{math},
respectively, by \begin{math} \rho^{ - N } P \mathopen{}\mathclose{ \left\lparen L_{c} \right\rparen }
\end{math} in the divided
variable: for \begin{math}\phi\end{math} by \eqref{mat:upper-local}, the reference bounds and
\eqref{turn:hierarchy}, and for \begin{math}w\end{math} and \begin{math}z\end{math} by
\eqref{turn:V} and \eqref{turn:DV}, as in the local calculation of
\eqref{front:joined-operator-bounds}.
The contributions of larger and smaller shells are
\begin{math} O \mathopen{}\mathclose{ \left\lparen l \right\rparen } \end{math} after centering and
\begin{math} O \mathopen{}\mathclose{ \left\lparen D \right\rparen } \end{math}, at most
\begin{math}CL_{c}\end{math} shells occur,
and on the lower graph the centered transport coefficient is
\begin{math} O \mathopen{}\mathclose{ \left\lparen DP \mathopen{}\mathclose{ \left\lparen L_{c}
\right\rparen } \right\rparen } \end{math} with
polynomial slope bounds by
\eqref{material:turn-energy}, so the direct and reflected Cauchy bounds of
Lemma~\ref{prelim:cauchy} apply there; below \begin{math}cr_{c}\end{math} the centered fields
are \begin{math} O \mathopen{}\mathclose{ \left\lparen YP \mathopen{}\mathclose{ \left\lparen L_{c}
\right\rparen } \right\rparen } \end{math} by the
separated Taylor
expansion at the wall.
Sobolev embedding on the divided charts gives the traces in
\eqref{front:small-cut}, and summing the weights costs at most \begin{math} C \rho^{\varepsilon}
s^{ 1 - \varepsilon } \sqrt{L_{c}} \end{math}, which proves the assertion after increasing
\begin{math}N\end{math}.

\emph{The linear term above \begin{math}s\end{math}.} Write \begin{math}\chi_{\rho}\end{math}
for the nonincreasing energy cutoff of Subsection~\ref{lsi:section}, one up to
\begin{math}\rho\end{math} and zero from \begin{math} 5 \rho/4 \end{math} onwards. Below,
\begin{math}\mathcal{Y}\end{math} at a fixed time denotes the sum of the
\begin{math} L^{2}_{W} \mathopen{}\mathclose{ \left\lparen H \right\rparen } \end{math} norms of the three
states and is bounded by
\begin{math} \mathcal{Y}_{E} \mathopen{}\mathclose{ \left\lparen I \right\rparen } \end{math} on any interval
\begin{math}I\end{math}
containing that time.
The same convention applies to \begin{math}\mathcal{Y}_{G}\end{math}.

\begin{lemma}\label{lem:front-linear}
In \eqref{front:linear-height} remove the common direction \begin{math} a_{v} q_{\rho} \end{math}
and take \begin{math} d_{i} = \eta_{ v, i } \end{math},
\begin{math} p_{ v, i } = d_{i}^{\prime} \end{math}.
Include the centered source on the adjacent
main arc.
For \begin{math} v = \phi, w, z \end{math} we have
\begin{equation}
  \label{front:linear-estimate}
  \begin{aligned}
  \mathopen{}\mathclose{ \left\lVert \chi_{\rho} \mathcal{L} \mathopen{}\mathclose{ \left\lbrack d
    \right\rbrack } \right\rVert }_{ \mathcal{P} \mathopen{}\mathclose{ \left\lparen s, 2
  \rho \right\rparen } }
  & \leq C_{\varepsilon} \mathopen{}\mathclose{ \left\lVert \chi_{\rho} p_{v} \right\rVert }_{\mathcal{P}}
  + C \sqrt{L} \mathopen{}\mathclose{ \left\lvert a_{v} \right\rvert } + C \mathcal{Y}/\rho\\
  &\quad + \rho P \mathopen{}\mathclose{ \left\lparen L \right\rparen } \mathcal{Y}_{G} + T_{\mu}.
  \end{aligned}
\end{equation}
Constants are uniform along the segment used for \begin{math}\phi\end{math}.
In particular there
is no divided supremum assumption on \begin{math}z\end{math}.
\end{lemma}
\begin{proof}
\emph{The coefficient of the displacement.} On \begin{math} Y \sim l \end{math} write \begin{math} \widehat{g}_{i}
\mathopen{}\mathclose{ \left\lparen y \right\rparen } = g_{i} \mathopen{}\mathclose{ \left\lparen ly
\right\rparen } /l \end{math} after centering.
Lemma~\ref{mat:upper-curvature} and \eqref{mat:uniform-curvature} give a uniform
\begin{math}H^{2}\end{math} bound on enlarged divided intervals for
\begin{math} s/4 \leq l \leq 3 \rho/2 \end{math} (with enlargement factor
\begin{math}5/4\end{math} near \begin{math} 2 \rho \end{math}).
It holds for the reference graphs
by Lemmas~\ref{spectral:contact} and~\ref{ref:annulus} and \eqref{refpatch:front-extension},
and for the passive correction of Appendix~\ref{rev:front} by interpolation, hence uniformly along
the segment.
On these intervals
\begin{equation}
  \label{front:coeff-jet}
  \mathopen{}\mathclose{ \left\lVert \partial_{X} V^{Y} \right\rVert }_{\infty} +
  \mathopen{}\mathclose{ \left\lVert \mathsf{D}_{Y} J_{i} \right\rVert }_{ L^{2}
    \mathopen{}\mathclose{ \left\lparen dY/Y \right\rparen } } +
  \mathopen{}\mathclose{ \left\lVert YU_{i}^{ \prime \prime } \right\rVert }_{ L^{2}
    \mathopen{}\mathclose{ \left\lparen dY/Y \right\rparen } } \leq C.
\end{equation}
For the first bound use Lemma~\ref{prelim:cauchy}(ii) and
\begin{math} \partial_{X}V^{Y} = 0 \end{math} at the wall for the distant field.
For the second, repeat the transfer in \eqref{mat:curv-trace} with a cutoff
identically one on the enlarged shell.
Its derivative is separated from
the target, so there is no cutoff commutator on this shell.
The distant part
costs \begin{math} C l\int_{ cl }^{1}r^{-2}\, dr + C \end{math}, the local part at most
\begin{math} C \mathopen{}\mathclose{ \left\lparen 1 + \mathopen{}\mathclose{ \left\lVert Yg_{f}^{ \prime
\prime } \right\rVert }_{L^{2} \mathopen{}\mathclose{ \left\lparen
I_{l}^{*}, dY/Y \right\rparen } } \right\rparen } \end{math}, bounded by
\eqref{mat:uniform-curvature}.
For the third differentiate
\begin{math}U_{i}^{\prime}\end{math}.
The coefficient of
\begin{math} g_{i}^{ \prime \prime } \end{math} is just
\begin{math} \partial_{X} V^{Y} \end{math}.
The same estimates hold for separated prescribed
fields.

\emph{The local layer.} Let \begin{math} D_{l} = \rho^{\varepsilon} l^{ 1 - \varepsilon }
\sqrt{L_{l}} \end{math}, the square root of the shell measure up to constants, with dyadic
intervals \begin{math}I_{l}\end{math} and fixed enlargements \begin{math}I_{l}^{*}\end{math},
and put \begin{math} u_{f} \mathopen{}\mathclose{ \left\lparen y \right\rparen } =
\mathopen{}\mathclose{ \left\lparen \chi_{\rho} d_{f} \right\rparen }
\mathopen{}\mathclose{ \left\lparen ly \right\rparen } /l \end{math}.
On a comparable chart the twice differentiated layer is, up to constants,
\begin{equation*}
  \gamma_{i}^{ \prime \prime } C_{ if } u_{f} +
  \mathopen{}\mathclose{ \left\lparen \gamma_{i}^{\prime} \right\rparen }^{2} C_{ if }
    \mathopen{}\mathclose{ \left\lparen \mathopen{}\mathclose{ \left\lparen
    u_{f}/\gamma_{f}^{\prime} \right\rparen }^{\prime} \right\rparen },
  \qquad \gamma_{j} \mathopen{}\mathclose{ \left\lparen y \right\rparen } = \widehat{g}_{j}
    \mathopen{}\mathclose{ \left\lparen y \right\rparen } + iy,
\end{equation*}
so as in the proof of Lemma~\ref{ledger:geometry} it has divided \begin{math}L^{2}\end{math}
norm at most \begin{math} C \mathopen{}\mathclose{ \left\lVert u_{f} \right\rVert }_{ H^{1}
\mathopen{}\mathclose{ \left\lparen I_{l}^{*}/l
\right\rparen } } \end{math},
the reflected logarithm, the ring factors of \eqref{angular-kernel:split} and the exterior jump
being handled in the same way.
With \eqref{front:coeff-jet} this gives the local estimate, with
the additional target cost \begin{math} C \mathopen{}\mathclose{ \left\lVert \chi_{\rho} d_{i}/l \right\rVert }_{
L^{\infty} \mathopen{}\mathclose{ \left\lparen I_{l} \right\rparen } } \end{math}.
Sources at heights
\begin{math} S > 4l \end{math}
and \begin{math} S < l/4 \end{math} cost the divided norm of the source times
\begin{math}C\end{math} and \begin{math} C \mathopen{}\mathclose{ \left\lparen S/l \right\rparen }^{2}
\end{math} respectively, by
second kernel derivatives and odd reflection, and after multiplication by
\begin{math}D_{l}/D_{S}\end{math} these are geometric up to powers of \begin{math} 1 +
\mathopen{}\mathclose{ \left\lvert
\log \mathopen{}\mathclose{ \left\lparen l/S \right\rparen } \right\rvert } \end{math}. A lower cutoff rising on
\begin{math} \mathopen{}\mathclose{ \left\lbrack s/4, s/2 \right\rbrack } \end{math} costs
\begin{math}T_{\mu}\end{math} by
\eqref{front:small-cut}.
The omitted centered sources below \begin{math}s\end{math} have total
measure at most \begin{math} s^{2} \rho^{ - N } P \mathopen{}\mathclose{ \left\lparen L_{c} \right\rparen }
\end{math} and cost
\begin{math} CD_{s} \rho^{ - N } P \mathopen{}\mathclose{ \left\lparen L_{c} \right\rparen } \end{math}, and
the thin lower branch, with
first height moment at most \begin{math} r_{c} \rho^{ - N } P \mathopen{}\mathclose{ \left\lparen L_{c}
\right\rparen } \end{math},
costs \begin{math} Cr_{c} l^{-3} \rho^{ - N } P \mathopen{}\mathclose{ \left\lparen L_{c} \right\rparen }
\end{math}, admissible since
\begin{math} s^{3} = r_{c} \end{math}; its wall row is of the same size.

\emph{Primitive and cutoff.} Since \begin{math} \mathopen{}\mathclose{ \left\lvert \chi_{\rho} d_{i}
\mathopen{}\mathclose{ \left\lparen Y \right\rparen }
\right\rvert } \leq \mathopen{}\mathclose{ \left\lvert A_{ v, i } \right\rvert } + \int_{ y_{i} }^{Y}
\chi_{\rho} \mathopen{}\mathclose{ \left\lvert
p_{ v, i } \right\rvert } \end{math}, Cauchy--Schwarz over shells \begin{math} S \leq l \end{math}
(with factor \begin{math} \mathopen{}\mathclose{ \left\lparen S/l \right\rparen }^{\varepsilon}
\sqrt{L_{l}/L_{S}} \end{math}) gives
\begin{equation*}
  \mathopen{}\mathclose{ \left\lparen \sum_{ l \geq s/4 } D_{l}^{2}
  \mathopen{}\mathclose{ \left\lVert \chi_{\rho} d_{i}/l \right\rVert }_{ L^{\infty}
    \mathopen{}\mathclose{ \left\lparen I_{l} \right\rparen } }^{2}
    \right\rparen }^{ 1/2 }
  \leq C_{\varepsilon} \mathopen{}\mathclose{ \left\lparen \mathopen{}\mathclose{ \left\lVert \chi_{\rho} p_{
    v, i } \right\rVert }_{\mathcal{P}} +
  T_{v} \right\rparen }.
\end{equation*}
For the active source, \begin{math} \mathopen{}\mathclose{ \left\lparen \chi_{\rho} d_{f}
\right\rparen }^{\prime} = \chi_{\rho} p_{ v,
f } + \chi_{\rho}^{\prime} d_{f} \end{math}, and on \begin{math} \rho < Y < 2 \rho \end{math},
where \begin{math} Q
  \sim \rho L \end{math}, \begin{math} W \gtrsim 1 \end{math} and \begin{math} d_{f} = v_{f}/Q -
a_{v} q_{\rho} \end{math}, \begin{math} \mathopen{}\mathclose{ \left\lVert \chi_{\rho}^{\prime} d_{f}
\right\rVert }_{\mathcal{P}}
  \leq C \mathcal{Y}/\rho + C \sqrt{L} \mathopen{}\mathclose{ \left\lvert a_{v} \right\rvert } \end{math}.

It remains to commute \begin{math}\chi_{\rho}\end{math} through the layer.
The kernel estimate
is \eqref{lsi:weakcomm} below, which uses only the divided \begin{math}H^{2}\end{math} bound,
the primitive and the active area norm. A source on \begin{math}H\end{math} above
\begin{math} 2 \rho \end{math} costs \begin{math} C \mathcal{Y}/\rho \end{math} by
\eqref{lsi:innerhead} and \eqref{mat:uniform-curvature}, and sources a fixed distance away on
\begin{math}C\end{math}, \begin{math}O\end{math} and the continuation cost
\begin{math} \rho P \mathopen{}\mathclose{ \left\lparen L \right\rparen } \mathcal{Y}_{G} \end{math} by
reflection.
This proves
\eqref{front:linear-estimate}.
\end{proof}

The same shell calculation works with the additional decreasing weight of
Appendix~\ref{rev:front}, which we denote here by \begin{math}W_{\mathrm{loc}}\end{math} to
distinguish it from the main-arc weight.
Indeed in passing from a source shell
\begin{math}S\end{math} to a target shell \begin{math}l\end{math} the extra ratio is bounded
for \begin{math} S \leq l \end{math} and is at most
\begin{math} C \mathopen{}\mathclose{ \left\lparen S/l \right\rparen }^{\alpha} \end{math} for \begin{math} S
> l \end{math}.
The decay
exponent for these larger sources is then \begin{math} 1 - \varepsilon - \alpha > 0 \end{math}.
The primitive only uses \begin{math} S \leq l \end{math}.
On the cutoff annulus the weight is
comparable to \begin{math}c_{R}\end{math} and \begin{math} \mathopen{}\mathclose{ \left\lVert
W_{\mathrm{loc}} \right\rVert }_{
\mathcal{P} \mathopen{}\mathclose{ \left\lparen s, 2 \rho \right\rparen } } \leq C c_{R} \rho \sqrt{L}
\end{math} by the same geometric
summation.
Thus the collar and separated data acquire the factor \begin{math}c_{R}\end{math},
while the microscopic error can be kept unchanged.
Fixed powers of \begin{math}\Lambda\end{math}
in the shell norms add only powers of \begin{math} 1 + \mathopen{}\mathclose{ \left\lvert \log
\mathopen{}\mathclose{ \left\lparen l/S \right\rparen }
\right\rvert } \end{math}
to the ratios.

Let \begin{math} \theta \mathopen{}\mathclose{ \left\lparen X - A_{0} \right\rparen } \end{math} localize
near the front contact point
away from the rear, and let \begin{math}\Xi_{a}\end{math} be the canonical flow generated by
\begin{math} \Psi_{\rho} = Y \chi \mathopen{}\mathclose{ \left\lparen Y/\rho \right\rparen } \theta
\mathopen{}\mathclose{ \left\lparen X - A_{0}
\right\rparen } \end{math},
which equals \begin{math} \mathopen{}\mathclose{ \left\lparen X + aq_{\rho}
\mathopen{}\mathclose{ \left\lparen Y \right\rparen }, Y \right\rparen }
\end{math} near the
front (with moment corrections supported on disjoint regular arcs).
Setting \begin{math} f_{a} =
f_{0} \circ
\Xi_{a}^{-1} \end{math}, we define
\begin{align}
  \mathcal{U}_{\rho} \mathopen{}\mathclose{ \left\lparen a \right\rparen } & = e_{X} \cdot V_{ f_{a} }
    \mathopen{}\mathclose{ \left\lparen A_{0} + a, 0
    \right\rparen }, \notag\\
  \sigma_{\rho} & = \mathcal{U}_{\rho}^{\prime} \mathopen{}\mathclose{ \left\lparen 0 \right\rparen }, \notag\\
  V_{ \rho, 1 } \mathopen{}\mathclose{ \left\lparen Y \right\rparen } & =
  \mathopen{}\mathclose{ \left.\partial_{a} V_{ f_{a} } \mathopen{}\mathclose{ \left\lparen g_{0}
    \mathopen{}\mathclose{ \left\lparen Y \right\rparen } + a q_{\rho}
  \mathopen{}\mathclose{ \left\lparen Y \right\rparen }, Y \right\rparen } \right\rvert }_{ a = 0 }.
  \label{front:definitions}
\end{align}
A change in slope alters the horizontal velocity on \begin{math} Y = 0 \end{math} and hence the common
shift.
This shift changes the velocity along the graph, so we must estimate the two together.
We denote
the scalar shift by \begin{math}a\end{math}, or by \begin{math}a_{v}\end{math} for a contour quantity.
The damping in its equation comes from the sign of \begin{math} \mathcal{U}_{\rho}^{\prime}
\mathopen{}\mathclose{ \left\lparen
0 \right\rparen } \end{math} in \eqref{front:definitions}.

\begin{lemma}\label{lem:frontshear}
Assume the provisional bounds of Section~\ref{sec:material}, including the preparation used in
Lemma~\ref{mat:upper-curvature}.
For the lower states \begin{math} \phi, w \end{math} use the fine
and coarse slope bounds
on each physical interval.
In the norms below the patch graph
starts at \begin{math}y_{0}\end{math} and the comparison graph at zero.
Thus in
\eqref{front:fineslope} and \eqref{front:interp} an interval with
lower endpoint zero is intersected with the domain of the graph.
We use the linear lift of \eqref{front:primitive} only for the primitive
and its first derivative in the Hardy estimates.
\begin{equation}
  \label{front:fineslope}
  \mathopen{}\mathclose{ \left\lVert p \right\rVert }_{ \mathcal{P} \mathopen{}\mathclose{ \left\lparen 0, 2
    \rho \right\rparen } } \leq C \rho L^{ -
    B_{F} }, \qquad
  \mathopen{}\mathclose{ \left\lVert \mathopen{}\mathclose{ \left\lparen Y \partial_{Y} \right\rparen }^{2} p
    \right\rVert }_{ \mathcal{P}
    \mathopen{}\mathclose{ \left\lparen 0, 2 \rho \right\rparen }
  } \leq C \rho
  L^{ D_{\mathrm{fr}} },
\end{equation}
with \begin{math} B_{F} > D_{\mathrm{fr}} + 3 \end{math}. Let
\begin{math} \lambda_{A} = - \sigma_{\rho} + c_{\mathrm{col}} \end{math} be the damping coefficient
after the collar subtraction in the wall row, where \begin{math}c_{\mathrm{col}}\end{math} is
bounded.
For \begin{math}\phi\end{math} we average these coefficients as above. Then
\begin{math}\lambda_{A}\end{math} and the scalar coupling coefficient
\begin{math}B_{\rho}\end{math} in \eqref{front:B} satisfy
\begin{align}
  \lambda_{A} & = \frac{1}{\pi} L_{\rho} + O \mathopen{}\mathclose{ \left\lparen 1 \right\rparen } + O
    \mathopen{}\mathclose{ \left\lparen hL_{\rho}^{N}
    \right\rparen }
  + O \mathopen{}\mathclose{ \left\lparen r_{c}/\rho \right\rparen } + O \mathopen{}\mathclose{ \left\lparen
    \rho^{2} L_{\rho}^{N} \right\rparen } \geq cL_{\rho},
  \label{front:lambda}\\
  \mathopen{}\mathclose{ \left\lVert B_{\rho}/\sqrt{\Lambda} \right\rVert }_{ \mathcal{P}
    \mathopen{}\mathclose{ \left\lparen s, 2 \rho \right\rparen } } & \leq
  CL_{\rho},
  \label{front:Bbound}
\end{align}
and the slope \begin{math} p = p_{v} \end{math} on \begin{math} s < Y < 2 \rho \end{math} and
scalar \begin{math} a = a_{v} \end{math} for each \begin{math} v = \phi, w, z \end{math} satisfy
\begin{equation}
  \label{front:schur-block}
  \begin{split}
  p_{\tau} + Up_{Y} & = - 2 \kappa_{\mathrm{f}} \Lambda p + R_{v} + B_{A} a + F, \\
  a^{\prime} + \lambda_{A} a & = \ell p + F_{A}, \qquad
  \mathopen{}\mathclose{ \left\lvert \ell p \right\rvert } \leq CL^{ - 1/2 }
    \mathopen{}\mathclose{ \left\lVert \chi_{\rho}
  p \right\rVert }_{\mathcal{P}}, \\
  \mathopen{}\mathclose{ \left\lVert B_{A} a/\sqrt{\Lambda} \right\rVert }_{ \mathcal{P}
    \mathopen{}\mathclose{ \left\lparen s, 2 \rho \right\rparen } } & \leq CL
  \mathopen{}\mathclose{ \left\lvert a \right\rvert }.
  \end{split}
\end{equation}
Here \begin{math} F, F_{A} \end{math} are the prescribed terms and the internal quadratic term of
\eqref{head:z}, with the wall subtraction in \eqref{front:clock}. Write
\begin{equation*}
  B_{\mathrm{in}} = \frac{\mathcal{Y}}{\rho \sqrt{L}}
  + P \mathopen{}\mathclose{ \left\lparen L \right\rparen } \mathcal{Y}_{G} + T_{\mu}.
\end{equation*}
The main-arc and endpoint data in the scalar equation are included in
\begin{math}F_{A}\end{math}, with cost \begin{math}CB_{\mathrm{in}}\end{math}, and likewise in
\begin{math}F\end{math} after division by \begin{math}\sqrt{\Lambda}\end{math} in slope norm.
The remaining linear terms satisfy
\begin{equation}
  \label{front:linear-absorb}
  \mathopen{}\mathclose{ \left\lVert \chi_{\rho} R_{v}/\sqrt{\Lambda} \right\rVert }_{ \mathcal{P}
    \mathopen{}\mathclose{ \left\lparen s, 2 \rho \right\rparen } }
  \leq o \mathopen{}\mathclose{ \left\lparen 1 \right\rparen } \mathopen{}\mathclose{ \left\lVert
    \sqrt{\Lambda} \chi_{\rho} p \right\rVert }_{\mathcal{P}}
  + C \mathopen{}\mathclose{ \left\lvert a \right\rvert } + CB_{\mathrm{in}}.
\end{equation}
Time derivatives are taken at fixed \begin{math}Y\end{math}.
\end{lemma}
\begin{proof}
At fixed rates, differentiating under the integral implies
\begin{equation}
  \label{front:sigma}
  \sigma_{\rho} = \mathopen{}\mathclose{ \left\lparen \lambda - hv \right\rparen } +
  \int f_{0} \mathopen{}\mathclose{ \left\lparen Q \right\rparen } e_{X} \cdot
  \mathopen{}\mathclose{ \left\lbrace \partial_{ P_{X} } + X_{\rho} \mathopen{}\mathclose{ \left\lparen Q
    \right\rparen } \cdot \nabla_{Q} \right\rbrace }
  K_{h} \mathopen{}\mathclose{ \left\lparen \mathopen{}\mathclose{ \left\lparen A_{0}, 0 \right\rparen }, Q
    \right\rparen } \,dQ, \qquad X_{\rho} =
    \nabla^{\perp} \Psi_{\rho}.
\end{equation}
Where \begin{math} \theta = 1 \end{math}, the planar kernel \begin{math} k_{A} =
S/\mathopen{}\mathclose{ \left\lbrack \pi
\mathopen{}\mathclose{ \left\lparen \mathopen{}\mathclose{ \left\lparen X - A \right\rparen }^{2} + S^{2}
\right\rparen } \right\rbrack } \end{math} satisfies
\begin{math} \partial_{A} k_{A} = - \partial_{X} k_{A} \end{math}, leaving
\begin{equation}
  \label{front:cancel}
  \mathopen{}\mathclose{ \left\lparen 1 - q_{\rho} \mathopen{}\mathclose{ \left\lparen S \right\rparen }
    \right\rparen } f_{0} \mathopen{}\mathclose{ \left\lparen X, S
    \right\rparen } \,\partial_{A} k_{ A_{0} }
  \mathopen{}\mathclose{ \left\lparen X, S \right\rparen },
\end{equation}
which vanishes below \begin{math}\rho\end{math} and integrates on
\begin{math} 2 \rho < S < S_{*} \end{math} to
\begin{math} - L/\pi + O \mathopen{}\mathclose{ \left\lparen 1 \right\rparen } \end{math}.
Deleting the upper
gap width contributes
\begin{math} O \mathopen{}\mathclose{ \left\lparen r_{c}/\rho \right\rparen } \end{math}, the ring
simultaneous derivative
\eqref{ref:kernel-parameter} adds \begin{math} O \mathopen{}\mathclose{ \left\lparen hL^{N} \right\rparen }
\end{math}, and the moment
corrections obey \begin{math} \mathopen{}\mathclose{ \left\lvert \partial_{a} v \right\rvert } + h^{-1}
\mathopen{}\mathclose{ \left\lvert
\partial_{a} \lambda \right\rvert } \leq C \rho^{2} L^{N} \end{math}.
This proves \eqref{front:lambda} for
the pure shear, and a
bounded change in the coefficient preserves the estimate.

\smallskip
The coefficient of translation in the slope equation is
\begin{equation}
  \label{front:B}
  B_{\rho} \mathopen{}\mathclose{ \left\lparen Y \right\rparen } = \partial_{Y} \mathopen{}\mathclose{ \left\lbrace
  V_{ \rho, 1 }^{X} - V_{ \rho, 1 }^{Y} g_{0}^{\prime}
  - V_{0}^{Y} q_{\rho}^{\prime} - q_{\rho} \sigma_{\rho} - \mathopen{}\mathclose{ \left\lparen q_{\rho}
    \right\rparen }_{\tau}
    \right\rbrace }.
\end{equation}
Here \begin{math}0\end{math} denotes the graph at which we take the variation. For
\begin{math} Y < \rho/2 \end{math} the common translation cancels in the local planar integral.
The remaining sources are at distance at least \begin{math} c \rho \end{math}. By
\eqref{ref:kernel-parameter},
\begin{equation*}
  \mathopen{}\mathclose{ \left\lvert V_{ \rho, 1 }^{Y} \right\rvert } \leq CY/\rho + ChY \Lambda^{N}, \qquad
  \mathopen{}\mathclose{ \left\lvert \frac{d}{dY} V_{ \rho, 1 }^{Y} \right\rvert } \leq C/\rho + Ch \Lambda^{N}.
\end{equation*}
In particular
\begin{equation*}
  \mathopen{}\mathclose{ \left\lvert \partial_{Y} \mathopen{}\mathclose{ \left\lparen V_{ \rho, 1
    }^{Y}g_{0}^{\prime} \right\rparen } \right\rvert }
  \leq C \mathopen{}\mathclose{ \left\lparen \rho^{-1} + h \Lambda^{N} \right\rparen }
  \mathopen{}\mathclose{ \left\lparen \mathopen{}\mathclose{ \left\lvert g_{0}^{\prime} \right\rvert }
  + Y \mathopen{}\mathclose{ \left\lvert g_{0}^{ \prime\prime } \right\rvert } \right\rparen }.
\end{equation*}
We use \eqref{mat:uniform-curvature} for the second term and sum as in
\eqref{ssr:radial}.
For \begin{math} Y \sim \rho \end{math} we apply Lemma~\ref{lem:front-linear}
to \begin{math} \rho q_{\rho} \end{math}.
On the support of \begin{math}q_{\rho}^{\prime}\end{math} we also have
\begin{equation*}
  \mathopen{}\mathclose{ \left\lvert \mathopen{}\mathclose{ \left\lparen Uq_{\rho}^{\prime}
    \right\rparen }^{\prime} \right\rvert }
  \leq \frac{C}{\rho} \mathopen{}\mathclose{ \left\lvert U^{\prime} \right\rvert }
  + \frac{C}{\rho^{2}} \mathopen{}\mathclose{ \left\lvert U \right\rvert }
  \leq \frac{CL}{\rho},
\end{equation*}
since \begin{math} \mathopen{}\mathclose{ \left\lvert U \right\rvert } \leq C \rho L \end{math} and
\begin{math} \mathopen{}\mathclose{ \left\lvert U^{\prime} \right\rvert } \leq CL \end{math}.
This gives the divided
\begin{math}L^{2}\end{math} bound \begin{math}CL/\rho\end{math} and proves \eqref{front:Bbound}. For
\begin{math}\phi\end{math}
we average the same estimates.

For interpolation take \begin{math} u = \log \mathopen{}\mathclose{ \left\lparen Y/\rho \right\rparen }
\end{math} on the graph itself.
Cover its interval by intervals of length between one and two, with
bounded overlap, starting at \begin{math} \log \mathopen{}\mathclose{ \left\lparen y_{0}/\rho \right\rparen }
\end{math} on the patch.
The weight \begin{math} Ym \mathopen{}\mathclose{ \left\lparen Y \right\rparen } \end{math} varies by a
bounded factor on each interval.
There we have
\begin{equation*}
  \mathopen{}\mathclose{ \left\lVert p_{u} \right\rVert }_{2}^{2} \leq C \mathopen{}\mathclose{ \left\lVert p
    \right\rVert }_{2}\big \lparen \mathopen{}\mathclose{ \left\lVert p_{ uu } \right\rVert }_{2} +
      \mathopen{}\mathclose{ \left\lVert p \right\rVert }_{2}\big \rparen
\end{equation*}
without an endpoint condition.
Multiplication by the local weight,
summation and Cauchy--Schwarz give, by \eqref{front:fineslope},
\begin{equation}
  \label{front:interp}
  \mathopen{}\mathclose{ \left\lVert Yp_{Y} \right\rVert }_{ \mathcal{P} \mathopen{}\mathclose{ \left\lparen
    0, \rho \right\rparen } }
  \leq C \mathopen{}\mathclose{ \left\lVert p \right\rVert }_{ \mathcal{P} \mathopen{}\mathclose{ \left\lparen
    0, 2 \rho \right\rparen } }^{ 1/2 }
  \mathopen{}\mathclose{ \left\lVert \mathopen{}\mathclose{ \left\lparen Y \partial_{Y} \right\rparen }^{2} p
    \right\rVert }_{ \mathcal{P}
    \mathopen{}\mathclose{ \left\lparen 0, 2 \rho \right\rparen }
  }^{ 1/2 }
  + C \mathopen{}\mathclose{ \left\lVert p \right\rVert }_{ \mathcal{P} \mathopen{}\mathclose{ \left\lparen 0,
    2 \rho \right\rparen } }
  \leq C \rho L^{ \mathopen{}\mathclose{ \left\lparen D_{\mathrm{fr}} - B_{F} \right\rparen } /2 },
\end{equation}
which bounds the change in the curvature term on the inner shells.

For the scalar equation we use Lemma~\ref{front:wall} on \begin{math} \mathopen{}\mathclose{ \left\lparen y_{0}, \rho
\right\rparen } \end{math}, including the endpoint contribution \begin{math} O
\mathopen{}\mathclose{ \left\lparen \mathopen{}\mathclose{ \left\lvert
A_{v} \right\rvert } \log \mathopen{}\mathclose{ \left\lparen \rho/y_{0} \right\rparen } \right\rparen }
\end{math} in \begin{math}T_{\mu}\end{math}.
Since \begin{math} \int_{\rho}^{ S_{*} } dS/ \mathopen{}\mathclose{ \left\lparen S^{2} Q
\mathopen{}\mathclose{ \left\lparen S
\right\rparen } \right\rparen } \leq C/ \mathopen{}\mathclose{ \left\lparen \rho^{2} L \right\rparen }
\end{math}, Cauchy--Schwarz
bounds the contribution of the nearby main arc by \begin{math} C
\mathcal{Y}/\mathopen{}\mathclose{ \left\lparen \rho \sqrt{L}
\right\rparen } \end{math}.
In the overlap the centered layer is \begin{math} v_{f}/Q - a_{v} q_{\rho}
\end{math}.
Its second term changes the wall speed by \begin{math} - c_{\mathrm{col}} a_{v} \end{math},
where
\begin{equation*}
  \mathopen{}\mathclose{ \left\lvert c_{\mathrm{col}} \right\rvert } \leq C \int_{\rho}^{ 2 \rho }
    \mathopen{}\mathclose{ \left\lvert q_{\rho}
  \mathopen{}\mathclose{ \left\lparen S \right\rparen } \right\rvert } \,dS/S \leq C.
\end{equation*}
This accounts for \begin{math}\lambda_{A}\end{math}.
The contribution from sources a fixed distance away
fits in \begin{math}B_{\mathrm{in}}\end{math} since \begin{math} P \mathopen{}\mathclose{ \left\lparen L
\right\rparen }
\mathcal{Y}_{G} \leq C_{J} L^{ - J } \mathcal{Y}_{G}/\rho \end{math} for each fixed \begin{math}J\end{math}.

Writing \begin{math} u_{v} = Jv = a_{v} q_{\rho} + \eta_{v} \end{math} gives
\begin{equation}
  \label{front:clock}
  \mathopen{}\mathclose{ \left\lparen p_{v} \right\rparen }_{\tau} = \partial_{Y}
    \mathopen{}\mathclose{ \left\lparen u_{v} \right\rparen }_{\tau}
  - q_{\rho}^{\prime} a_{v}^{\prime} - a_{v} \partial_{Y} \mathopen{}\mathclose{ \left\lparen q_{\rho}
    \right\rparen }_{\tau},
  \qquad
  \mathopen{}\mathclose{ \left\lparen q_{\rho} \right\rparen }_{\tau} = - \frac{\rho^{\prime}}{\rho}
    Yq_{\rho}^{\prime}.
\end{equation}
Lemma~\ref{lem:uppershells} applies to the centered intermediate graphs.
The common translation
changes the frozen metric by \begin{math} O \mathopen{}\mathclose{ \left\lparen h \right\rparen } \end{math}.
Thus in
\eqref{front:linear-height} the coefficient of \begin{math}p\end{math} is \begin{math} - 2
\kappa_{\mathrm{f}} \Lambda + O \mathopen{}\mathclose{ \left\lparen 1 +
\log^{2} \Lambda + h \Lambda \right\rparen } \end{math}.
The same error bounds \begin{math} U/Y -
\kappa_{\mathrm{f}} \Lambda \end{math} and is \begin{math} o \mathopen{}\mathclose{ \left\lparen \Lambda
\right\rparen } \end{math} for
\begin{math} \Lambda \geq L - O \mathopen{}\mathclose{ \left\lparen 1 \right\rparen } \end{math}.

For the remaining terms apply Lemma~\ref{lem:front-linear}.
After division by
\begin{math}\sqrt{\Lambda}\end{math} its first term is bounded by \begin{math} C_{\varepsilon}
L^{-1} \mathopen{}\mathclose{ \left\lVert \sqrt{\Lambda} \chi_{\rho} p \right\rVert }_{\mathcal{P}} \end{math}. This
gives \eqref{front:linear-absorb} for all three inputs, including \begin{math}z/Q\end{math}.

Finally \begin{math} \mathopen{}\mathclose{ \left\lVert q_{\rho}^{\prime}/\sqrt{\Lambda} \right\rVert }_{\mathcal{P}}
  \leq C \end{math} and \begin{math} \mathopen{}\mathclose{ \left\lVert \partial_{Y}
    \mathopen{}\mathclose{ \left\lparen q_{\rho}
\right\rparen }_{\tau}/\sqrt{\Lambda} \right\rVert }_{\mathcal{P}} \leq hP
\mathopen{}\mathclose{ \left\lparen L \right\rparen }
\end{math} by \eqref{refpatch:slow}.
Use the scalar
equation to replace \begin{math}a_{v}^{\prime}\end{math} in \eqref{front:clock}. The
\begin{math} \ell p \end{math} term has cost \begin{math} O \mathopen{}\mathclose{ \left\lparen L^{ - 1/2 }
\right\rparen } \mathopen{}\mathclose{ \left\lVert
\chi_{\rho} p \right\rVert }_{\mathcal{P}} \end{math} and is absorbed in
\eqref{front:linear-absorb}.
The \begin{math}F_{A}\end{math} term costs
\begin{math} C \mathopen{}\mathclose{ \left\lvert F_{A} \right\rvert } \end{math}, and the shift coefficient is
\begin{math} B_{A} = B_{\rho} + c_{\mathrm{col}} q_{\rho}^{\prime} \end{math} by \eqref{front:B}.
The additional term has bounded norm after division by \begin{math}\sqrt{\Lambda}\end{math}.
This yields \eqref{front:schur-block}.
\end{proof}

The slope equation has damping of order \begin{math} \Lambda \geq L \end{math} and the scalar
equation has damping of order \begin{math}L\end{math}.
Testing the scalar equation with
\begin{math}kLa_{v}\end{math} allows its damping to absorb the shift term in the slope energy.
This yields an energy inequality with decay rate \begin{math}cL\end{math}.
Integrating that
inequality over a unit interval gives a gain \begin{math} L^{ - 1/2 } \end{math} in the time
\begin{math}L^{2}\end{math} norm.

\begin{lemma}\label{lem:frontenergy}
For the coupled system \eqref{front:schur-block} and a sufficiently large fixed
\begin{math}k\end{math}, set \begin{math} \chi = \chi_{\rho} \end{math} and
\begin{align*}
  E_{F} & = \tfrac{1}{2} \sum_{ v = \phi, w, z }
  \mathopen{}\mathclose{ \left\lparen \mathopen{}\mathclose{ \left\lVert \chi p_{v} \right\rVert
    }_{\mathcal{P}}^{2} + kL
  \mathopen{}\mathclose{ \left\lvert a_{v} \right\rvert }^{2} \right\rparen }, &
  E_{F}^{\mathrm{up}} & = \tfrac{1}{2} \sum_{ v = \phi, w, z }
  \mathopen{}\mathclose{ \left\lparen \mathopen{}\mathclose{ \left\lVert \chi p_{v} \right\rVert }_{
    \mathcal{P} \mathopen{}\mathclose{ \left\lparen s, 2 \rho \right\rparen } }^{2} + kL
  \mathopen{}\mathclose{ \left\lvert a_{v} \right\rvert }^{2} \right\rparen }, \\
  \mathfrak{D}^{ 1/2 } & = \sum_{ v = \phi, w, z }
  \mathopen{}\mathclose{ \left\lparen \mathopen{}\mathclose{ \left\lVert \sqrt{\Lambda} \chi p_{v}
    \right\rVert }_{\mathcal{P}} + L
  \mathopen{}\mathclose{ \left\lvert a_{v} \right\rvert } \right\rparen }.
\end{align*}
Then \begin{math} 0 \leq E_{F} - E_{F}^{\mathrm{up}} \leq C T_{\mu}^{2} \end{math} and
\begin{equation*}
  \mathopen{}\mathclose{ \left\lparen E_{F}^{\mathrm{up}} \right\rparen }^{\prime} + c_{0} \mathfrak{D} \leq D, \qquad
  c_{0} \mathfrak{D} \geq 2cLE_{F}.
\end{equation*}
Here \begin{math}D\end{math} is a fixed constant times
\begin{math}B_{\mathrm{in}}^{2}\end{math} plus the squared norms of the actual source terms on
the left of \eqref{nsl:final} and \eqref{fd:sourcebudget}, with the scalar part of the quadratic
term in \eqref{fd:scalar-top} and the incoming flux \eqref{mat:turn-input} included, before
estimating these terms in time.
On any interval \begin{math}J\end{math} of length at most one,
\begin{equation}
  \label{front:time}
  \begin{aligned}
  \sup_{ \tau \in J } \mathopen{}\mathclose{ \left\lparen E_{F}^{\mathrm{up}}
    \mathopen{}\mathclose{ \left\lparen \tau \right\rparen } \right\rparen }^{ 1/2 }
  & \leq C E_{ F, \mathrm{init} } \mathopen{}\mathclose{ \left\lparen J \right\rparen }^{ 1/2 }
  + C \mathopen{}\mathclose{ \left\lparen \int_{ \tau_{0} }^{ \sup J } \omega_{ F, J }
    \mathopen{}\mathclose{ \left\lparen u \right\rparen } D
  \mathopen{}\mathclose{ \left\lparen u \right\rparen } \,du \right\rparen }^{ 1/2 }, \\
  \mathopen{}\mathclose{ \left\lVert \mathopen{}\mathclose{ \left\lparen E_{F}^{\mathrm{up}} \right\rparen }^{
    1/2 } \right\rVert }_{ L^{2}
    \mathopen{}\mathclose{ \left\lparen J \right\rparen } }
  & \leq \frac{C}{\sqrt{L}}
  \mathopen{}\mathclose{ \left\lparen E_{ F, \mathrm{init} } \mathopen{}\mathclose{ \left\lparen J
    \right\rparen }^{ 1/2 }
  + \mathopen{}\mathclose{ \left\lparen \int_{ \tau_{0} }^{ \sup J } \omega_{ F, J }
    \mathopen{}\mathclose{ \left\lparen u \right\rparen } D
  \mathopen{}\mathclose{ \left\lparen u \right\rparen } \,du \right\rparen }^{ 1/2 } \right\rparen },
  \end{aligned}
\end{equation}
where \begin{math} \omega_{ F, J } \mathopen{}\mathclose{ \left\lparen u \right\rparen } = \exp
\mathopen{}\mathclose{ \left\lparen - c_{1} \int_{ \min
\mathopen{}\mathclose{ \left\lparen u,
\inf J \right\rparen } }^{ \inf J } L \mathopen{}\mathclose{ \left\lparen v \right\rparen } \,dv
\right\rparen } \end{math}, with
\begin{math} 0 < c_{1} < c \end{math}.
The initial term is
\begin{math} E_{F} \mathopen{}\mathclose{ \left\lparen \tau_{0} \right\rparen }^{ 1/2 } \end{math} times the
square root of the same
weight at \begin{math} u = \tau_{0} \end{math}.
This integral is bounded by
\begin{math}C\end{math} times the square of the slow past unit-interval source envelope.
\end{lemma}
\begin{proof}
Work on \begin{math} Y \geq s \mathopen{}\mathclose{ \left\lparen \tau \right\rparen } \end{math}, where
\begin{math} \Lambda = L_{Y} \end{math}. For
\begin{math} U_{0} = \kappa_{\mathrm{f}} Y \Lambda \end{math},
\begin{equation*}
  \frac{\mathopen{}\mathclose{ \left\lparen U_{0} m \right\rparen }^{\prime}}{2m} - 2 \kappa_{\mathrm{f}} \Lambda
  = - \kappa_{\mathrm{f}} \mathopen{}\mathclose{ \left\lparen 1 + \varepsilon \right\rparen } \Lambda -
    \kappa_{\mathrm{f}}.
\end{equation*}
Replacing \begin{math}U_{0}\end{math} by \begin{math}U\end{math} costs
\begin{math} O \mathopen{}\mathclose{ \left\lparen 1 + \log^{2} \Lambda + h \Lambda \right\rparen }
\end{math}, \begin{math} \mathopen{}\mathclose{ \left\lvert
m_{\tau}/m \right\rvert } \leq hP \mathopen{}\mathclose{ \left\lparen L \right\rparen } \end{math}, the outer
cutoff has favorable sign
since \begin{math} \mathopen{}\mathclose{ \left\lparen U - \rho^{\prime} Y/\rho \right\rparen } \chi^{\prime}
\leq 0 \end{math}, and
the inner endpoint term is at most \begin{math} Cm \mathopen{}\mathclose{ \left\lparen s \right\rparen }
\mathopen{}\mathclose{ \left\lparen \mathopen{}\mathclose{ \left\lvert U \mathopen{}\mathclose{ \left\lparen s
\right\rparen } \right\rvert } + \mathopen{}\mathclose{ \left\lvert s^{\prime} \right\rvert } \right\rparen }
\mathopen{}\mathclose{ \left\lvert p \mathopen{}\mathclose{ \left\lparen s
\right\rparen } \right\rvert }^{2} \leq CT_{\mu}^{2} \end{math} by \eqref{mat:turn-clock} and
\eqref{front:small-cut}.
Testing by \begin{math} m \chi^{2} p \end{math} and using
\eqref{front:linear-absorb} gives, for \begin{math} E_{p}^{\mathrm{up}} = \mathopen{}\mathclose{ \left\lVert \chi p
\right\rVert }_{ \mathcal{P} \mathopen{}\mathclose{ \left\lparen s, 2 \rho \right\rparen } }^{2}/2 \end{math},
\begin{equation}
  \label{front:first-energy}
  \mathopen{}\mathclose{ \left\lparen E_{p}^{\mathrm{up}} \right\rparen }^{\prime} + c
    \mathopen{}\mathclose{ \left\lVert \sqrt{\Lambda} \chi
  p \right\rVert }_{\mathcal{P}}^{2}
  \leq C \mathopen{}\mathclose{ \left\lVert \chi F/\sqrt{\Lambda} \right\rVert }_{ \mathcal{P}
    \mathopen{}\mathclose{ \left\lparen s, 2 \rho \right\rparen } }^{2}
  + CL^{2} \mathopen{}\mathclose{ \left\lvert a \right\rvert }^{2} + CB_{\mathrm{in}}^{2},
\end{equation}
and testing the scalar equation by \begin{math}kLa\end{math} gives
\begin{equation*}
  \mathopen{}\mathclose{ \left\lparen kL \mathopen{}\mathclose{ \left\lvert a \right\rvert }^{2}/2
    \right\rparen }^{\prime} + \tfrac{1}{2} kc_{a} L^{2}
  \mathopen{}\mathclose{ \left\lvert a \right\rvert }^{2}
  \leq CkL^{-1} \mathopen{}\mathclose{ \left\lVert \chi p \right\rVert }_{\mathcal{P}}^{2} + Ck
  \mathopen{}\mathclose{ \left\lvert F_{A} \right\rvert }^{2}.
\end{equation*}
Choosing \begin{math}k\end{math} large and then \begin{math}L\end{math} large, the sum gives
the differential inequality.
The bounds \eqref{front:time} then follow by Duhamel's formula with
kernel \begin{math} \exp \mathopen{}\mathclose{ \left\lparen - c \int_{u}^{\tau} L \right\rparen } \end{math}, since
\begin{math}L\end{math} is comparable on \begin{math}J\end{math}: integrating the kernel over
\begin{math} \tau \in J \end{math} gives \begin{math} C \omega_{ F, J } \mathopen{}\mathclose{ \left\lparen
u \right\rparen } /L \mathopen{}\mathclose{ \left\lparen
\inf J \right\rparen } \end{math}, which yields the factor \begin{math} L^{ - 1/2 } \end{math} by Fubini,
and the weighted sum over past unit intervals is bounded since
\begin{math} L \gg 1/T_{L} \end{math}.
\end{proof}

Besides the trace at \begin{math} Y = \rho \end{math} we need the velocity induced on \begin{math}H\end{math}
by the part
below \begin{math}\rho\end{math}.
Reflection gives a factor of \begin{math}\rho\end{math}.
For a front unknown \begin{math} v = Q \mathopen{}\mathclose{ \left\lparen a_{v} q_{\rho} + \eta_{v}
\right\rparen } \end{math},
including its scalar translation,
\begin{equation}\label{front:bulk}
  \mathopen{}\mathclose{ \left\lVert \partial_{s} K_{ H, F } v \right\rVert }_{ L^{2}
    \mathopen{}\mathclose{ \left\lparen ds_{H} \right\rparen } }
  \leq C \rho \mathopen{}\mathclose{ \left\lparen \mathopen{}\mathclose{ \left\lVert p_{v} \right\rVert }_{
    \mathcal{P} \mathopen{}\mathclose{ \left\lparen 0, \rho
    \right\rparen } } + T_{v} +
  \sqrt{L} \mathopen{}\mathclose{ \left\lvert a_{v} \right\rvert } \right\rparen }.
\end{equation}
Here \begin{math} K_{ H, F } \end{math} acts on the front portion
\begin{math} Y \leq \rho \end{math}.
With the exponential weight \begin{math}W\end{math}, the
bound carries the weight evaluated at the adjoining main-boundary section.

On \begin{math} Y \sim \rho \end{math} we apply Lemma~\ref{front:cauchy}. For
\begin{math} Y \geq 2 \rho \end{math}, Lemma~\ref{prelim:shells}(i) gives \begin{math}
\mathopen{}\mathclose{ \left\lvert
\partial_{Y} G \right\rvert } \leq CS/Y^{2} \end{math} and Lemma~\ref{front:wall} bounds
\begin{math} \int_{ y_{0} }^{\rho} S \mathopen{}\mathclose{ \left\lvert \eta_{v} \right\rvert } \,dS \leq C
\rho^{2} L^{
  - 1/2 } \mathopen{}\mathclose{ \left\lparen \mathopen{}\mathclose{ \left\lVert p_{v} \right\rVert } + T_{v}
    \right\rparen } \end{math}; squaring with
\begin{math} Q_{H} \sim YL_{Y} \end{math} integrates to \begin{math} C \rho^{2} \end{math}, and
the scalar moment is at most \begin{math} C \rho^{2} \mathopen{}\mathclose{ \left\lvert a_{v} \right\rvert
} \end{math}.

\subsubsection{Exterior terms in the differentiated contour equations}\label{fd:augmented}
A constant horizontal velocity translates both graphs equally.
We subtract
the value on the symmetry line before estimating the exterior terms.

On each smooth front graph, \begin{math}w\end{math} and \begin{math}z\end{math} satisfy
Lemma~\ref{lem:stateequations} (\eqref{fd:chain}, \eqref{head:w}--\eqref{head:z}) in fixed height,
retaining the scalar value and the cutoff derivative in \eqref{front:clock}. Define
\begin{equation*}
  \mathcal{Z}_{\chi} = \mathopen{}\mathclose{ \left\lVert \sqrt{\Lambda} \chi p_{z} \right\rVert }_{
    \mathcal{P} \mathopen{}\mathclose{ \left\lparen 0, 2
  \rho \right\rparen } } +
  L \mathopen{}\mathclose{ \left\lvert a_{z} \right\rvert },
  \qquad \mathopen{}\mathclose{ \left\lVert S \right\rVert }_{\mathrm{front}} =
  \mathopen{}\mathclose{ \left\lVert p_{S}/\sqrt{\Lambda} \right\rVert }_{ \mathcal{P}
    \mathopen{}\mathclose{ \left\lparen 0,
  2 \rho \right\rparen } } + \mathopen{}\mathclose{ \left\lvert a_{S} \right\rvert }.
\end{equation*}
The norm \begin{math} \mathopen{}\mathclose{ \left\lVert S \right\rVert }_{ \mathrm{front}, \chi_{\rho} } \end{math}
replaces \begin{math}p_{S}\end{math} by \begin{math} \chi_{\rho} p_{S} \end{math}, and we write
\begin{math}\mathcal{Z}\end{math} for the \begin{math}z\end{math} norm without the cutoff.

The exterior terms in these equations are bounded as follows.
\begin{lemma}\label{lem:exteriorfront}
On smooth front graphs let \begin{math}b\end{math} denote the planar wall velocity as a function
of the common shift and the centered graph in \eqref{front:primitive}.
For a centered variation
\begin{math}\eta\end{math} on the front, including the endpoint extension of
Lemma~\ref{front:wall}, the scalar variations satisfy
\begin{equation}
  \label{fd:collar}
  \mathopen{}\mathclose{ \left\lvert b_{ aa } \right\rvert } \leq C/\rho, \qquad
  \mathopen{}\mathclose{ \left\lvert b_{ ag } \mathopen{}\mathclose{ \left\lbrack \alpha, \eta \right\rbrack }
    \right\rvert }
  \leq \frac{C_{\varepsilon} \mathopen{}\mathclose{ \left\lvert \alpha \right\rvert } }{\rho \sqrt{L}}
  \mathopen{}\mathclose{ \left\lVert p_{\eta} \right\rVert }_{\mathcal{P}}.
\end{equation}
On the provisional interval take the exterior field of Lemma~\ref{lem:stateequations}, with the
spatially constant horizontal phase grouped as in \eqref{raw:phase-transport}. Write
\begin{math}\delta_{\mathrm{ext}}\end{math} for a bound on the centered field divided by
\begin{math}\ell\end{math} and on \begin{math} \ell^{ j - 1 } \mathopen{}\mathclose{ \left\lvert \nabla^{j}
\mathbf{X}_{\tau} \right\rvert } \end{math}, \begin{math} 1 \leq j \leq 4 \end{math}, on the
enlarged front charts of scale \begin{math}\ell\end{math}. With
\begin{math} \chi_{\rho} = 1 \end{math} on \begin{math} Y \leq \rho \end{math} and
\begin{math} \chi_{\rho} = 0 \end{math} on \begin{math} Y \geq 5 \rho/4 \end{math}, the remaining
commuted source satisfies
\begin{equation}
  \label{fd:Lie-bound}
  \begin{aligned}
  & \mathopen{}\mathclose{ \left\lVert \mathcal{C}_{\mathrm{ext}} \right\rVert }_{ \mathrm{front}, \chi_{\rho} }
  + \mathopen{}\mathclose{ \left\lVert A \mathcal{C}_{\mathrm{ext}} + D \mathcal{C}_{\mathrm{ext}}
    \mathopen{}\mathclose{ \left\lbrack w \right\rbrack }
  + D^{2} \mathcal{T}_{\tau} \mathopen{}\mathclose{ \left\lbrack w, w \right\rbrack } \right\rVert }_{
    \mathrm{front}, \chi_{\rho} }\\
  &\qquad \leq ChL_{h}^{N} + P \mathopen{}\mathclose{ \left\lparen L \right\rparen } \delta_{\mathrm{ext}}
  \mathopen{}\mathclose{ \left\lparen \mathcal{Z}_{ \chi_{\rho} } + \frac{\mathcal{Y}}{\rho \sqrt{L}} \right\rparen }.
  \end{aligned}
\end{equation}
Only the slope is cut off.
The scalar \begin{math}a_{S}\end{math} in each source norm is kept in
full, and its contribution \begin{math} - q_{\rho}^{\prime} a_{S} \end{math} to the slope is
included as in \eqref{front:clock}.
\end{lemma}
\begin{proof}
The relative displacement under a shift \begin{math}\alpha\end{math} is
\begin{math} \alpha \mathopen{}\mathclose{ \left\lparen q_{\rho} \mathopen{}\mathclose{ \left\lparen S
\right\rparen } - 1 \right\rparen } \end{math} in
the wall kernel,
which vanishes below \begin{math}\rho\end{math}, and above \begin{math}\rho\end{math} the
second derivative of the arctangent in \eqref{front:wallmap} is bounded by
\begin{math}C/S^{2}\end{math}; integrating from \begin{math}\rho\end{math} gives the pure
shift bound.
For the mixed part we integrate the same kernel over
\begin{math} \mathopen{}\mathclose{ \left\lbrack \rho, 2 \rho \right\rbrack } \end{math} against
\begin{equation*}
  \sup_{ 0 < S < 2 \rho } \mathopen{}\mathclose{ \left\lvert \eta \mathopen{}\mathclose{ \left\lparen S
    \right\rparen } \right\rvert }
  \leq \mathopen{}\mathclose{ \left\lparen \int_{0}^{ 2 \rho } m^{-1} \right\rparen }^{ 1/2 }
  \mathopen{}\mathclose{ \left\lVert p_{\eta} \right\rVert }_{\mathcal{P}}
  \leq C_{\varepsilon} L^{ - 1/2 } \mathopen{}\mathclose{ \left\lVert p_{\eta} \right\rVert }_{\mathcal{P}}.
\end{equation*}
This proves \eqref{fd:collar}.
For the common shifts we use \begin{math} \sqrt{L} \mathopen{}\mathclose{ \left\lvert
a_{v} \right\rvert } \leq C E_{F}^{ 1/2 } \leq C \rho L^{ - B_{F} } \end{math} by the provisional
energy bound.
The lower gap at distance at least \begin{math} c \rho \end{math} from the chart has
height \begin{math} B \leq Ch^{ 3/4 } P \mathopen{}\mathclose{ \left\lparen L_{h} \right\rparen } \end{math},
the rear outgoing arm
lies at a fixed distance with first height moment at most \begin{math} Ch^{ 3/2 } \end{math}, and
the wake is estimated by \eqref{wake:returns}.
Reflection therefore gives \begin{math} \delta_{\mathrm{ext}}
  = O \mathopen{}\mathclose{ \left\lparen \sqrt{h} P \mathopen{}\mathclose{ \left\lparen L_{h} \right\rparen }
    \right\rparen } \end{math}, and in fact
    \begin{math} \rho^{ j -
1 } \mathopen{}\mathclose{ \left\lvert \nabla^{j} \mathbf{X}_{\tau} \right\rvert } \leq \sqrt{h} P
\mathopen{}\mathclose{ \left\lparen L \right\rparen } \end{math}
for \begin{math} 1 \leq j \leq 4 \end{math} near the wall point.

\emph{Local terms.} Fix the exterior field and put
\begin{math} T = \mathcal{T}_{\tau} \mathopen{}\mathclose{ \left\lparen \phi \right\rparen } \end{math}.
As in
Lemma~\ref{lem:stateequations}, make the cancellations in
\begin{equation*}
  AT - D \mathcal{T}_{\tau} w, \qquad
  A^{2} T + DA \mathopen{}\mathclose{ \left\lbrack w \right\rbrack } T - D \mathcal{T}_{\tau} z,
\end{equation*}
before restricting to the support of \begin{math}\chi_{\rho}\end{math}.
In a height chart
\begin{equation*}
  B \mathopen{}\mathclose{ \left\lparen g \right\rparen } = \mathbf{X}_{\tau}^{X}
    \mathopen{}\mathclose{ \left\lparen g, Y \right\rparen } - g^{\prime}
    \mathbf{X}_{\tau}^{Y}
  \mathopen{}\mathclose{ \left\lparen g, Y \right\rparen }, \qquad
  DB \mathopen{}\mathclose{ \left\lparen g \right\rparen } d = \mathopen{}\mathclose{ \left\lparen
    \partial_{X} \mathbf{X}_{\tau}^{X} - g^{\prime} \partial_{X}
  \mathbf{X}_{\tau}^{Y} \right\rparen } d
  -\mathbf{X}_{\tau}^{Y} d^{\prime},
\end{equation*}
where \begin{math}T/Q\end{math} is the difference of \begin{math}B\end{math} on the graph and
on its reference.
We keep the horizontal velocities at the wall separately.

On an enlarged chart \begin{math} Y \sim \ell \end{math},
\begin{math} r_{c}^{ 1/3 } \leq \ell \leq \rho \end{math}, the centered graphs divided by
\begin{math}\ell\end{math} are bounded in \begin{math}H^{4}\end{math} by
\begin{math} P \mathopen{}\mathclose{ \left\lparen L_{\ell} \right\rparen } \end{math} by
\eqref{mat:upper-local}.
Subtracting the
shifts, we have the corresponding \begin{math}H^{3}\end{math} and \begin{math}H^{2}\end{math}
bounds for \begin{math}w/Q\end{math} and \begin{math}z/Q\end{math}.
For the first, transfer
three tangential derivatives as in Lemma~\ref{lem:uppershells}(ii).
For the second, apply
\eqref{front:joined-operator-bounds} with \begin{math} k = 3 \end{math}.
Centering the separated
inputs from the regular arcs gives a factor \begin{math}\ell/\rho\end{math} as in
Lemma~\ref{lem:refiter}.

The vertical velocity vanishes on the wall.
Hence a shift \begin{math}a_{d}\end{math}
contributes at most \begin{math} \mathopen{}\mathclose{ \left\lvert a_{d} \right\rvert } \ell \sqrt{h} P
\mathopen{}\mathclose{ \left\lparen L_{\ell}
\right\rparen } /\rho \end{math}, and \begin{math} \mathopen{}\mathclose{ \left\lvert a_{T} \right\rvert }
\leq \sqrt{h} P \mathopen{}\mathclose{ \left\lparen
L \right\rparen } \mathopen{}\mathclose{ \left\lvert a_{\phi} \right\rvert } \end{math}. With
\begin{math} d_{S} = \mathopen{}\mathclose{ \left\lparen S/Q - a_{S} q_{\rho} \right\rparen } /\ell
\end{math} the product rule gives
\begin{equation*}
  \mathopen{}\mathclose{ \left\lVert d_{T} \right\rVert }_{ H^{3} } + \mathopen{}\mathclose{ \left\lVert d_{ D
    \mathcal{T}_{\tau} w
  } \right\rVert }_{ H^{2} }
  + \mathopen{}\mathclose{ \left\lVert d_{ D \mathcal{T}_{\tau} z } \right\rVert }_{ H^{1} }
  \leq \sqrt{h} P \mathopen{}\mathclose{ \left\lparen L_{\ell} \right\rparen }, \qquad
  \sum_{ S = T, D \mathcal{T}_{\tau} w, D \mathcal{T}_{\tau} z } \mathopen{}\mathclose{ \left\lvert a_{S}
    \right\rvert }
  \leq \rho \sqrt{h} P \mathopen{}\mathclose{ \left\lparen L \right\rparen }.
\end{equation*}

In the slope of \begin{math} D \mathcal{T}_{\tau} z \end{math} the coefficient of
\begin{math}p_{z}\end{math} is
\begin{equation*}
  \partial_{X} \mathbf{X}_{\tau}^{X} - g^{\prime} \partial_{X} \mathbf{X}_{\tau}^{Y}
  - \partial_{Y} \mathopen{}\mathclose{ \left\lbrack \mathbf{X}_{\tau}^{Y}
    \mathopen{}\mathclose{ \left\lparen g \mathopen{}\mathclose{ \left\lparen Y \right\rparen }, Y
    \right\rparen } \right\rbrack } = O
  \mathopen{}\mathclose{ \left\lparen \delta_{\mathrm{ext}} \right\rparen }.
\end{equation*}
Multiplication by \begin{math}\chi_{\rho}/\sqrt{\Lambda}\end{math} gives
\begin{math} C \delta_{\mathrm{ext}} \mathcal{Z}_{ \chi_{\rho} } \end{math}.
Writing \begin{math} \chi_{\rho}
p_{ z, f } = \mathopen{}\mathclose{ \left\lparen \chi_{\rho} \eta_{ z, f } \right\rparen }^{\prime} -
\chi_{\rho}^{\prime} \eta_{
z, f } \end{math}
gives the other local term \begin{math}\mathcal{Y}/\rho\end{math} in \eqref{fd:Lie-bound}.

Localize \begin{math}T\end{math} to \begin{math} Y \leq 7 \rho/4 \end{math}. Apply
\eqref{front:joined-operator-bounds} first with \begin{math} k = 3 \end{math}, then with
\begin{math} k = 2 \end{math}, and use the mixed estimate with \begin{math}w/Q\end{math}. For
the wall and separated terms use the estimate following \eqref{ssr:radial} for a direction of size
\begin{math}\sqrt{h}\end{math}.
We obtain \begin{math} C \rho^{\varepsilon} \ell^{ 1 -
\varepsilon } \sqrt{h} P \mathopen{}\mathclose{ \left\lparen L_{\ell} \right\rparen } \end{math} on each
shell, hence \begin{math} C
\rho
\sqrt{h}
P \mathopen{}\mathclose{ \left\lparen L \right\rparen } \end{math} by square summation.

Below \begin{math} s = r_{c}^{ 1/3 } \end{math} use instead the bound
\begin{math} \rho^{ - N } P \mathopen{}\mathclose{ \left\lparen L_{c} \right\rparen } \end{math} of
\eqref{front:small-cut},
\eqref{turn:hierarchy} and \eqref{front:projection-jet} at the joins, and
Lemma~\ref{lem:lowerpass} on the lower branch as before \eqref{mht:rawglobal}.
These terms are
included in \begin{math}T_{\mu}\end{math} and are \begin{math} O \mathopen{}\mathclose{ \left\lparen h^{2}
\right\rparen } \end{math}
by \eqref{mat:turn-small}.

\emph{Separated inputs.} On \begin{math} H \cup C \cup O \end{math} the remaining part
\begin{math}T_{o}\end{math} of \begin{math}T\end{math} has the form \begin{math} \mathopen{}\mathclose{ \left\lparen
\operatorname{div} \mathbf{X}_{\tau} \right\rparen } \phi - \partial_{s} \mathopen{}\mathclose{ \left\lparen
\bar{c}_{\mathrm{ext}}
\phi \right\rparen } \end{math}, as in the proof of Lemma~\ref{ledger:geometry}, with coefficient and
first travel derivative bounded by \begin{math} \sqrt{h} P \mathopen{}\mathclose{ \left\lparen L
\right\rparen } \end{math} by
\eqref{wake:returns}, the lower gap and \eqref{revwake:mainlow}. Thus
\begin{equation*}
  \mathopen{}\mathclose{ \left\lVert T_{o} \right\rVert }_{ L^{2} \mathopen{}\mathclose{ \left\lparen ds
    \right\rparen } } +
  \mathopen{}\mathclose{ \left\lvert T_{o} \right\rvert }_{\mathrm{out}}
  \leq \sqrt{h} P \mathopen{}\mathclose{ \left\lparen L \right\rparen } \mathcal{Y}_{G} \leq h^{ 3/2 } P
    \mathopen{}\mathclose{ \left\lparen L \right\rparen }.
\end{equation*}
The separated layer returning this input to \begin{math} Y \leq 5 \rho/4 \end{math} costs
\begin{math} P \mathopen{}\mathclose{ \left\lparen L \right\rparen } /\rho \end{math} on the wall and
\begin{math} P \mathopen{}\mathclose{ \left\lparen L_{\ell} \right\rparen } \ell/\rho^{2} \end{math} on a shell
\begin{math}\ell\end{math} after centering, also through two divided target derivatives, one
source travel derivative and one variation in direction \begin{math}w\end{math}. For
\begin{math} A^{2} T_{o} \end{math} we split the first image by a second cutoff between
\begin{math} 5 \rho/4 \end{math} and \begin{math} 3 \rho/2 \end{math}: the inner part allows one
local application of \begin{math}A\end{math}, and on the outer part we test
\begin{math}AT_{o}\end{math} against the separated kernel row, transferring the transport
derivative to the row (the currents cancel at internal joins, and at outflow we change variables
in \begin{math}\mathcal{E}_{\mathrm{out}}\end{math} first).
Multiplying by
\begin{math} h^{ 3/2 } P \mathopen{}\mathclose{ \left\lparen L \right\rparen } \end{math} and summing gives
\begin{math} ChP \mathopen{}\mathclose{ \left\lparen L \right\rparen } \end{math}, which proves
\eqref{fd:Lie-bound}.
The horizontal
phase and the change of scale are estimated separately in Lemma~\ref{lem:frontsources}.
\end{proof}

\subsubsection{The second variation of the front flux}\label{mht:section}
The term \begin{math} DA \mathopen{}\mathclose{ \left\lbrack w \right\rbrack } w \end{math} in the equation for
\begin{math}z\end{math} requires two variations of the potential
\begin{math}\mathcal{Q}_{i}\end{math} evaluated at
\begin{math} P_{i} = \mathopen{}\mathclose{ \left\lparen g_{i} \mathopen{}\mathclose{ \left\lparen Y
\right\rparen }, Y \right\rparen } \end{math}.
Remove the common
translation along \begin{math} Y = 0 \end{math} and write
\begin{math} w_{i} = Q_{i} \eta_{i} \end{math}.
Varying the source and
\begin{math}P_{i}\end{math} together gives the difference \begin{math} \eta_{i}
\mathopen{}\mathclose{ \left\lparen Y \right\rparen }
  - \eta_{f} \mathopen{}\mathclose{ \left\lparen S \right\rparen } \end{math} in the singular part of
\begin{math} D^{2} \mathcal{Q}_{i} \mathopen{}\mathclose{ \left\lbrack w, w \right\rbrack } \end{math}. On
the active graph this
difference vanishes at \begin{math} Y = S \end{math}.

Set \begin{math} \Lambda_{\ell} = \Lambda \mathopen{}\mathclose{ \left\lparen \ell \right\rparen } \end{math}
and take \begin{math} V_{\ell}
  = 1 + \max_{i} \mathopen{}\mathclose{ \left\lVert \eta_{i}/\ell \right\rVert }_{\infty} \end{math} on the enlarged
interval for a height interval \begin{math} Y \sim \ell \end{math}.
Write \begin{math} \mathcal{L}_{\ell}
  = 1 + \log \mathopen{}\mathclose{ \left\lparen e + C_{ {\mathrm{coarse}}, \ell } \right\rparen } \end{math}, where
\begin{math} C_{ {\mathrm{coarse}}, \ell } \end{math} estimates the higher derivatives of the
graphs and directions after scaling the chart to unit size.
We estimate the charts below
\begin{math} r_{c}^{ 1/3 } \end{math} separately, using the microscopic contribution of
Appendix~\ref{rev:front}.
On the remaining shells define
\begin{equation*}
  \Delta = \sup_{ \ell \geq r_{c}^{ 1/3 } } \mathopen{}\mathclose{ \left\lbrace
  \frac{V_{\ell}}{\Lambda_{\ell}}
  + \frac{V_{\ell}^{2} + V_{\ell} \mathcal{L}_{\ell}}{\Lambda_{\ell}^{2}}
  \right\rbrace }.
\end{equation*}
To bound \begin{math}\Delta\end{math}, first consider
\begin{math} r_{c}^{ 1/3 } \leq \ell \leq \rho/8 \end{math}, where
\begin{math} q_{\rho} = 1 \end{math}.
In the centered moving frame the physical graph speed is
\begin{math} - \kappa_{\mathrm{f}} \Lambda \mathopen{}\mathclose{ \left\lparen g_{i} + Yg_{i}^{\prime} \right\rparen }
  + e_{i}^{X} - g_{i}^{\prime} e_{i}^{Y} \end{math},
which divided by \begin{math} Y \Lambda \end{math} is at most \begin{math} Cm_{0} + C
\mathopen{}\mathclose{ \left\lparen 1 +
\log^{2} \Lambda \right\rparen } /\Lambda + Cr_{c}^{ 2 \theta/3 } \log L_{c}/L \end{math} by
Lemma~\ref{lem:uppergraphs} and \eqref{mat:normal-defect}.
We subtract the reference and exterior
speeds, whose centered parts are \begin{math} O \mathopen{}\mathclose{ \left\lparen hY
\Lambda \right\rparen } \end{math} for the
ring correction and \begin{math} Y \sqrt{h} P \mathopen{}\mathclose{ \left\lparen L \right\rparen }
\end{math} for the separated reference
and wake terms by \eqref{ssr:knownjet} and \eqref{ssr:film}.
Hence on these shells
\begin{equation}
  \label{front:quadratic-small}
  \frac{\mathopen{}\mathclose{ \left\lVert \eta_{w} \right\rVert }_{\infty}}{\ell \Lambda_{\ell}}
  \leq C m_{0} + C \frac{1 + \log^{2} \Lambda_{\ell}}{\Lambda_{\ell}}
  + C r_{c}^{ 2 \theta/3 } \log L_{c}/L
  + Ch + P \mathopen{}\mathclose{ \left\lparen L \right\rparen } \sqrt{h},
\end{equation}
and the coarse bounds give \begin{math} \mathcal{L}_{\ell} \leq C \mathopen{}\mathclose{ \left\lparen 1 +
\log \Lambda_{\ell}
\right\rparen } \end{math}.
On \begin{math} \ell \geq R_{\mathrm{loc}} \end{math} the interpolation of
Appendix~\ref{rev:front} bounds
\begin{math} \mathopen{}\mathclose{ \left\lVert \eta_{w} \right\rVert }_{\infty}/\ell \end{math} by
\begin{math}CA_{*}\end{math} with \begin{math} A_{*}/L = o \mathopen{}\mathclose{ \left\lparen 1
\right\rparen } \end{math}. Hence
\begin{math} \Delta \leq Cm_{0} + Cm_{0}^{2} + o \mathopen{}\mathclose{ \left\lparen 1 \right\rparen }
\end{math}, and choosing the
exit cone slope \begin{math}m_{0}\end{math} small and then \begin{math}\tau_{0}\end{math}
large makes \begin{math} C_{\varepsilon} \Delta \end{math} small in the front energy.

The following bound separates the part controlled by the highest front norm from the terms
estimated using the adjoining arcs and endpoint data.

\begin{lemma}\label{lem:frontquadratic}
Under the spatial estimates of Lemma~\ref{lem:spatial}, the quadratic front flux and the second
variation on \begin{math} Y = 0 \end{math} satisfy
\begin{align}
  \mathopen{}\mathclose{ \left\lVert \frac{\partial_{Y}^{2} D^{2} \mathcal{Q} \mathopen{}\mathclose{ \left\lbrack
  w, w \right\rbrack } }{\sqrt{\Lambda}} \right\rVert }_{\mathcal{P}}
  & \leq C_{\varepsilon} \Delta \mathcal{Z}
  + \mathcal{E}_{\mathrm{ends}} + \mathcal{M}_{h}
  + C_{\varepsilon} \Delta \mathopen{}\mathclose{ \left\lparen \mathcal{D}_{1} + \mathcal{D}_{2} \right\rparen },
  \label{mht:top}\\
  \mathopen{}\mathclose{ \left\lvert D^{2} \mathcal{B} \mathopen{}\mathclose{ \left\lbrack \eta_{w}, \eta_{w}
    \right\rbrack } \right\rvert }
  + \mathopen{}\mathclose{ \left\lvert b_{ aa } a_{w}^{2} \right\rvert } + 2
    \mathopen{}\mathclose{ \left\lvert b_{ ag } \mathopen{}\mathclose{ \left\lbrack
  a_{w}, \eta_{w} \right\rbrack } \right\rvert }
  & \leq \frac{C_{\varepsilon} \mathopen{}\mathclose{ \left\lparen \delta_{w} + \delta_{A} \right\rparen }
    }{L} \mathopen{}\mathclose{ \left\lparen \mathcal{Z} +
  \mathcal{D}_{1} + \mathcal{D}_{2} \right\rparen }.
  \label{fd:scalar-top}
\end{align}
Here \begin{math}\mathcal{E}_{\mathrm{ends}}\end{math} is the sum of the weighted norms of the
terms from adjoining arcs, the cutoff of the horizontal shift, and the actual endpoint traces. The
charts below \begin{math} r_{c}^{ 1/3 } \end{math} are included in the microscopic error
\begin{math}T_{\mu}\end{math} of Lemma~\ref{lem:quadcut}.
Their contribution after localization
is estimated in Lemma~\ref{lem:quadcut} and Appendix~\ref{rev:front}.
The terms
\begin{math} \mathcal{D}_{1}, \mathcal{D}_{2} \end{math} are the data in the spatial estimates
\eqref{mht:ellone}--\eqref{mht:elltwo}.
The contribution \begin{math}\mathcal{M}_{h}\end{math}
comes from the ring kernel in \eqref{mht:ringrows}.
The two scalars are \begin{math} \delta_{w} =
\sup \mathopen{}\mathclose{ \left\lvert \eta_{w} \right\rvert } / \mathopen{}\mathclose{ \left\lparen Y
\Lambda \right\rparen } \end{math} and
\begin{math} \delta_{A}
  = \mathopen{}\mathclose{ \left\lvert a_{w} \right\rvert } / \mathopen{}\mathclose{ \left\lparen \rho L
    \right\rparen } \end{math}.
\end{lemma}
\begin{proof}
\emph{Step 1.
Simultaneous variation of source and evaluation.} Let
\begin{math} C_{ if } \end{math} denote integration against \begin{math} G_{X}
\mathopen{}\mathclose{ \left\lparen P_{i}, P_{f}
\mathopen{}\mathclose{ \left\lparen S \right\rparen } \right\rparen } \,dS \end{math} for the planar kernel,
and use the positive Dirichlet
potential.
Locally its source occupies
\begin{math} X^{\prime} < g_{f} \mathopen{}\mathclose{ \left\lparen S \right\rparen } \end{math}. If
\begin{math}H\end{math} includes
the other arcs and the frame, integration by parts gives
\begin{math} H_{ XX } = - C_{ if } 1 + r_{i} \end{math}, and we denote the variations of the other
arcs and of the cutoff of the shift by \begin{math}\mathcal{A}_{i}\end{math}.
For \begin{math} \mathcal{H}_{i}
  = D^{2} \mathcal{Q}_{i} \mathopen{}\mathclose{ \left\lbrack w, w \right\rbrack } \end{math}, varying the
    evaluation point and the
source gives
\begin{align}
  \mathcal{H}_{i}
  = {}&H_{ XX } \mathopen{}\mathclose{ \left\lparen P_{i} \right\rparen } \eta_{i}^{2}
  + 2 \eta_{i} \int_{ \Gamma_{f} } G_{X} \mathopen{}\mathclose{ \left\lparen P_{i}, P_{f}
    \mathopen{}\mathclose{ \left\lparen S \right\rparen }
    \right\rparen } \eta_{f}
  \mathopen{}\mathclose{ \left\lparen S \right\rparen } \,dS
  \notag\\[-1mm]
  &\hspace{12mm}
  + \int_{ \Gamma_{f} } G_{ X^{\prime} } \mathopen{}\mathclose{ \left\lparen P_{i}, P_{f}
    \mathopen{}\mathclose{ \left\lparen S \right\rparen }
    \right\rparen } \eta_{f}
  \mathopen{}\mathclose{ \left\lparen S \right\rparen }^{2}\,dS
  + \mathcal{A}_{i}.
  \label{mht:physical}
\end{align}
Since \begin{math} G_{ X^{\prime} } = - G_{X} \end{math} for the planar kernel, integration by
parts in \begin{math} H_{ XX } \end{math} yields
\begin{equation}
  \label{mht:square}
  \mathcal{H}_{i} = r_{i} \eta_{i}^{2} - C_{ if }\!\mathopen{}\mathclose{ \left\lbrack
    \mathopen{}\mathclose{ \left\lparen \eta_{i} \mathopen{}\mathclose{ \left\lparen Y
    \right\rparen } -
  \eta_{f} \mathopen{}\mathclose{ \left\lparen S \right\rparen } \right\rparen }^{2} \right\rbrack }
  + \mathcal{A}_{i}.
\end{equation}
On the active graph \begin{math} \eta_{f} \mathopen{}\mathclose{ \left\lparen Y \right\rparen } - \eta_{f}
\mathopen{}\mathclose{ \left\lparen S
\right\rparen } \end{math}
vanishes on the diagonal.
At a point of coincidence on the comparison graph, the exterior value of
\begin{math} C_{ if } \end{math} differs from the principal value by \begin{math} - 1/
\mathopen{}\mathclose{ \left\lbrack 2
\mathopen{}\mathclose{ \left\lparen 1 + \mathopen{}\mathclose{ \left\lparen g_{f}^{\prime} \right\rparen }^{2}
\right\rparen } \right\rbrack } \end{math}
times the density. The
sign for \begin{math} H_{ XX } \end{math} is reversed.
By \eqref{mht:square} the correction to
\begin{math}\mathcal{H}_{F}\end{math} is therefore \begin{math} \mathopen{}\mathclose{ \left\lparen
\eta_{F} - \eta_{f}
\right\rparen }^{2}/ \mathopen{}\mathclose{ \left\lbrack 2 \mathopen{}\mathclose{ \left\lparen 1 +
\mathopen{}\mathclose{ \left\lparen g_{f}^{\prime} \right\rparen }^{2}
\right\rparen } \right\rbrack } \end{math}. For
a mixed variation replace the square by the product of the two differences.
As in
Lemma~\ref{lem:stateequations}, first lift the passive observation point, then transfer tangential
derivatives, and only then take the exterior limit (Lemma~\ref{prelim:exterior-limit}). This
retains the jump in the transferred expression.

\emph{Step 2.
Two tangential derivatives.}
On the rescaled height interval let \begin{math} d_{\eta}
\mathopen{}\mathclose{ \left\lparen y, s \right\rparen } = \eta_{i} \mathopen{}\mathclose{ \left\lparen y
\right\rparen } -
\eta_{f} \mathopen{}\mathclose{ \left\lparen s \right\rparen } \end{math}.
We denote both complex
Cauchy operators by \begin{math}C\end{math}.
The source curve is \begin{math} \gamma_{f} = g_{f} + is
\end{math} in the direct
integral and \begin{math} g_{f} - is \end{math} in the reflected one.
In either case put \begin{math}
\beta_{f} = 1/\gamma_{f}^{\prime} \end{math}
and \begin{math} \mathcal{B} = C \mathopen{}\mathclose{ \left\lbrack d_{\eta}^{2} \right\rbrack } \end{math}.

By Lemma~\ref{prelim:cauchy}(i) we can put the derivatives on
the source, obtaining
\begin{align}
  \mathcal{B}^{ \prime \prime } = {}&2 \eta_{i}^{ \prime \prime } Cd_{\eta} + 2
  \mathopen{}\mathclose{ \left\lparen \eta_{i}^{\prime} \right\rparen }^{2} C1
  + 4 \eta_{i}^{\prime} \gamma_{i}^{\prime} C \mathopen{}\mathclose{ \left\lbrack - \beta_{f} \eta_{f}^{\prime} +
  \beta_{f}^{\prime} d_{\eta} \right\rbrack } \notag\\
  & + \gamma_{i}^{ \prime \prime } C \mathopen{}\mathclose{ \left\lbrack - 2 \beta_{f} d_{\eta} \eta_{f}^{\prime} +
  \beta_{f}^{\prime} d_{\eta}^{2} \right\rbrack } \notag\\
  & + \mathopen{}\mathclose{ \left\lparen \gamma_{i}^{\prime} \right\rparen }^{2} C\!\mathopen{}\mathclose{
    \left\lbrack
  2 \beta_{f}^{2} \mathopen{}\mathclose{ \left\lbrace \mathopen{}\mathclose{ \left\lparen \eta_{f}^{\prime}
    \right\rparen }^{2} - d_{\eta} \eta_{f}^{ \prime \prime
  } \right\rbrace }
  - 6 \beta_{f} \beta_{f}^{\prime} d_{\eta} \eta_{f}^{\prime} +
  \mathopen{}\mathclose{ \left\lparen \mathopen{}\mathclose{ \left\lparen \beta_{f}^{\prime}
    \right\rparen }^{2} + \beta_{f} \beta_{f}^{ \prime \prime }
  \right\rparen } d_{\eta}^{2} \right\rbrack }.
  \label{mht:expanded}
\end{align}
Taking real parts with the signs of the direct and reflected kernels recovers the differentiated
real kernel.
With \begin{math} u_{*} = \max \mathopen{}\mathclose{ \left\lparen 1, \max_{i}
\mathopen{}\mathclose{ \left\lVert \eta_{i} \right\rVert }_{\infty}
\right\rparen } \end{math} on the unit chart and \begin{math}\mathcal{L}\end{math} its logarithmic
factor, the terms linear in the second derivative of the direction are controlled by its
\begin{math}H^{2}\end{math} norm \begin{math}E_{2}\end{math}, those with the highest graph
derivative by the \begin{math}H^{3}\end{math} norm \begin{math}G_{3}\end{math} of the graph
perturbation, and products of first derivatives by the \begin{math}L^{4}\end{math} Cauchy bound
and interpolation:
\begin{equation}
  \label{mht:unit}
  \mathopen{}\mathclose{ \left\lVert \mathcal{B}'' \right\rVert }_{2}
  \leq C \mathopen{}\mathclose{ \left\lbrace u_{*} \mathcal{L} E_{2} + u_{*}^{2} G_{3} \right\rbrace }
  + \text{adjacent-arc and endpoint terms}.
\end{equation}
Write \begin{math} \mathcal{H}_{ i, \mathrm{loc} } \end{math} for the contribution of source
heights comparable to \begin{math}\ell\end{math}.
For \begin{math} Y \sim \ell \end{math} put
\begin{math} E_{\ell} \mathopen{}\mathclose{ \left\lparen \eta \right\rparen } =
\mathopen{}\mathclose{ \left\lvert \eta \right\rvert } /\ell + \mathopen{}\mathclose{ \left\lvert
\eta^{\prime} \right\rvert } + \ell \mathopen{}\mathclose{ \left\lvert \eta^{ \prime \prime } \right\rvert } \end{math}
and \begin{math} G_{\ell} \mathopen{}\mathclose{ \left\lparen g \right\rparen } =
\mathopen{}\mathclose{ \left\lvert g \right\rvert } /\ell + \mathopen{}\mathclose{ \left\lvert
g^{\prime} \right\rvert } + \ell \mathopen{}\mathclose{ \left\lvert g^{ \prime \prime } \right\rvert } +
\ell^{2} \mathopen{}\mathclose{ \left\lvert
g^{ \prime \prime \prime } \right\rvert } \end{math}.
Rescaling gives
\begin{equation}
  \label{mht:rawlocal}
  \mathopen{}\mathclose{ \left\lVert \mathcal{H}_{ i, \mathrm{loc} }^{ \prime \prime } \right\rVert }_{ L^{2}
  \mathopen{}\mathclose{ \left\lparen m_{i};I_{\ell} \right\rparen } }
  \leq C_{\varepsilon} \mathopen{}\mathclose{ \left\lbrace
  \mathopen{}\mathclose{ \left\lparen \Lambda_{\ell} V_{\ell} + V_{\ell} \mathcal{L}_{\ell} \right\rparen }
  \mathopen{}\mathclose{ \left\lVert E_{\ell} \mathopen{}\mathclose{ \left\lparen \eta \right\rparen }
    \right\rVert }_{ L^{2} \mathopen{}\mathclose{ \left\lparen
    m;I_{\ell}^{*} \right\rparen } }
  + V_{\ell}^{2} \mathopen{}\mathclose{ \left\lVert G_{\ell} \mathopen{}\mathclose{ \left\lparen \eta_{\phi}
    \right\rparen } \right\rVert }_{ L^{2}
  \mathopen{}\mathclose{ \left\lparen m;I_{\ell}^{*} \right\rparen } } \right\rbrace }
  + \mathcal{E}_{ {\mathrm{ends}}, \ell }.
\end{equation}

\smallskip
The distant shells, at heights above \begin{math} r_{c}^{ 1/3 } \end{math}, are summed as in the
proof of Lemma~\ref{lem:front-linear}; we record the inputs.
Let \begin{math} u_{S} = \sup_{ t
  \sim S } \mathopen{}\mathclose{ \left\lvert \eta_{f} \mathopen{}\mathclose{ \left\lparen t \right\rparen }
    \right\rvert } /S \end{math} and \begin{math} K
\mathopen{}\mathclose{ \left\lparen Y, t \right\rparen } = G_{X} \mathopen{}\mathclose{ \left\lparen P_{i}
\mathopen{}\mathclose{ \left\lparen Y \right\rparen }, P_{f}
\mathopen{}\mathclose{ \left\lparen t \right\rparen } \right\rparen } \end{math}.
For \begin{math} S > 4 \ell \end{math} reflection gives
\begin{equation*}
  \mathopen{}\mathclose{ \left\lvert K \right\rvert } \lesssim \ell/S^{2}, \qquad
    \mathopen{}\mathclose{ \left\lvert K_{Y} \right\rvert } \lesssim
  S^{-2}, \qquad
  \mathopen{}\mathclose{ \left\lvert K_{ YY } \right\rvert } \lesssim S^{-3}
    \mathopen{}\mathclose{ \left\lparen 1 + \ell \mathopen{}\mathclose{ \left\lvert g_{i}^{ \prime
  \prime } \right\rvert } \right\rparen },
\end{equation*}
since the factor of \begin{math} g_{i}^{ \prime \prime } \end{math} multiplies
\begin{math} G_{ XX } \end{math}, which vanishes at \begin{math} Y = 0 \end{math}. Differentiating
\begin{math} K \mathopen{}\mathclose{ \left\lparen \eta_{i} - \eta_{f} \right\rparen }^{2} \end{math} twice
at the target and using
\begin{math} \sum_{ S > 4 \ell } u_{S}^{j} \leq C \Delta^{j} \Lambda_{\ell}^{ j + 1 } \end{math}
(\begin{math} j = 1, 2 \end{math}), which follows from
\begin{math} u_{S} \leq \Delta \Lambda_{S} \end{math}, the differentiated target direction costs
\begin{math} C \Delta \Lambda_{\ell}^{ 3/2 } E_{\ell} \mathopen{}\mathclose{ \left\lparen \eta_{w}
\right\rparen } \end{math} after
division by \begin{math}\sqrt{\Lambda_{\ell}}\end{math}, and the part of \begin{math} \ell
g_{i}^{ \prime
\prime } \end{math}
containing \begin{math} \ell \eta_{ \phi, i }^{ \prime \prime } \end{math} costs \begin{math} C
\Delta^{2} \Lambda_{\ell}^{ 5/2 } G_{\ell} \mathopen{}\mathclose{ \left\lparen \eta_{\phi} \right\rparen }
\end{math}.
For the base
curvature and the constant term we use
\begin{math} u_{S}^{2} \leq \Delta \Lambda_{S} u_{S} \end{math} and \begin{math} u_{S} \lesssim
\mathopen{}\mathclose{ \left\lVert E_{S} \mathopen{}\mathclose{ \left\lparen \eta_{w} \right\rparen }
\right\rVert }_{ L^{2} \mathopen{}\mathclose{ \left\lparen
dt/S;I_{S}^{*} \right\rparen } } \end{math};
the ratio \begin{math} \mathopen{}\mathclose{ \left\lparen \ell/S \right\rparen }^{ 1 - \varepsilon }
\sqrt{\Lambda_{\ell}/\Lambda_{S}} \end{math} of the
shell measures gives geometric decay, also with the extra factor
\begin{math} \mathopen{}\mathclose{ \left\lparen S/\ell \right\rparen }^{\alpha} \end{math} of
Appendix~\ref{rev:front}. For
\begin{math} S < \ell/4 \end{math} the kernel bounds are \begin{math}CS/\ell^{2}\end{math},
\begin{math}CS/\ell^{3}\end{math} and \begin{math} CS \mathopen{}\mathclose{ \left\lparen 1 + \ell
\mathopen{}\mathclose{ \left\lvert g_{i}^{
\prime
\prime } \right\rvert }
\right\rparen } /\ell^{4} \end{math}, whose powers of \begin{math}S/\ell\end{math} absorb the measure
ratio and all logarithms.

On the thin lower branch, varying the upper endpoint \begin{math}b\end{math} of a vertical
column twice puts \begin{math} \partial_{ Y^{\prime} } G \end{math} against the square of the
vertical graph direction.
By Lemma~\ref{lem:lowerpass} and the proof of \eqref{front:small-cut},
this direction is \begin{math} O \mathopen{}\mathclose{ \left\lparen r_{c} P
\mathopen{}\mathclose{ \left\lparen L_{c} \right\rparen } \right\rparen }
\end{math} after
separating the common translation, and two target derivatives of
\begin{math} \partial_{ Y^{\prime} } G \end{math} cost \begin{math} C \ell^{-3}
\mathopen{}\mathclose{ \left\lparen 1 + \ell
\mathopen{}\mathclose{ \left\lvert g_{i}^{ \prime \prime } \right\rvert } \right\rparen } \end{math}, so the
contribution is at
most \begin{math} Cr_{c}^{2} \ell^{-3} P \mathopen{}\mathclose{ \left\lparen L_{c} \right\rparen } \leq
Cr_{c} P \mathopen{}\mathclose{ \left\lparen
L_{c} \right\rparen } \end{math}
by \eqref{mat:uniform-curvature}.
Mixed terms contain
\begin{math} G_{X} = O \mathopen{}\mathclose{ \left\lparen b/\ell^{2} \right\rparen } \end{math} at source height
\begin{math}b\end{math} and cost
\begin{math} Cr_{c}^{2} \ell^{-3} P \mathopen{}\mathclose{ \left\lparen L_{c} \right\rparen } \end{math}
times the divided norm of
\begin{math} E_{\ell} \mathopen{}\mathclose{ \left\lparen \eta \right\rparen } \end{math}.
These terms fit in
the microscopic error and
the small coefficient of the slope estimate, and the charts below
\begin{math} r_{c}^{ 1/3 } \end{math} and the adjoining pieces enter the endpoint estimates of
Lemma~\ref{lem:quadcut}.
Summing the local and separated bounds gives
\begin{equation}
  \label{mht:rawglobal}
  \begin{aligned}
  \mathopen{}\mathclose{ \left\lVert \frac{\partial_{Y}^{2} \mathcal{H}}{\sqrt{\Lambda}} \right\rVert }_{\mathcal{P}}
  & \leq C_{\varepsilon} \mathopen{}\mathclose{ \left\lbrace
  \mathopen{}\mathclose{ \left\lVert \frac{\mathopen{}\mathclose{ \left\lparen \Lambda V + V \mathcal{L}
    \right\rparen } E
  \mathopen{}\mathclose{ \left\lparen \eta_{w} \right\rparen } }{\sqrt{\Lambda}} \right\rVert }_{\mathcal{P}}
  + \mathopen{}\mathclose{ \left\lVert \sqrt{\Lambda} V^{2} G \mathopen{}\mathclose{ \left\lparen \eta_{\phi}
    \right\rparen } \right\rVert }_{ \mathcal{P}
  } \right\rbrace } \\
  &\quad + C_{\varepsilon} \Delta \mathopen{}\mathclose{ \left\lbrace
  \mathopen{}\mathclose{ \left\lVert \Lambda^{ 3/2 } E \mathopen{}\mathclose{ \left\lparen \eta_{w}
    \right\rparen } \right\rVert }_{\mathcal{P}}
  + \mathopen{}\mathclose{ \left\lVert \Lambda^{ 5/2 } G \mathopen{}\mathclose{ \left\lparen \eta_{\phi}
    \right\rparen } \right\rVert }_{\mathcal{P}}
    \right\rbrace }
  + \mathcal{E}_{\mathrm{ends}} + \mathcal{M}_{h}.
  \end{aligned}
\end{equation}

\emph{Step 3.
Recovering the lower derivatives from \begin{math}z\end{math}.} Including the
\begin{math}\mathsf{D}_{Y}\end{math}-commuted bound for
\begin{math} \mathsf{D}_{Y}^{2} p_{\phi} \end{math}, the coupled spatial equations give
\begin{align}
  \mathopen{}\mathclose{ \left\lVert \sqrt{\Lambda} \Lambda E \mathopen{}\mathclose{ \left\lparen \eta_{w}
    \right\rparen } \right\rVert }_{\mathcal{P}} + L^{2}
  \mathopen{}\mathclose{ \left\lvert a_{w} \right\rvert }
  & \leq C\big \lparen \mathcal{Z} + \mathcal{D}_{1} + \mathcal{D}_{2}\big \rparen,
  \label{mht:ellone}\\
  \mathopen{}\mathclose{ \left\lVert \sqrt{\Lambda} \Lambda^{2} G \mathopen{}\mathclose{ \left\lparen
    \eta_{\phi} \right\rparen } \right\rVert }_{\mathcal{P}} +
  L^{3} \mathopen{}\mathclose{ \left\lvert
  a_{\phi} \right\rvert }
  & \leq C\big \lparen \mathcal{Z} + \mathcal{D}_{1} + \mathcal{D}_{2}\big \rparen,
  \label{mht:elltwo}
\end{align}
where the curvature term in \begin{math} z = Aw \end{math},
\begin{equation}
  \label{mht:jointcurvature}
  g_{i}^{ \prime \prime } \mathopen{}\mathclose{ \left\lbrace H_{ XX } \mathopen{}\mathclose{ \left\lparen
    P_{i} \right\rparen } \eta_{i} + C_{ if }
    \eta_{f} \right\rbrace }
  = - g_{i}^{ \prime \prime }\,\delta V_{i}^{Y} \mathopen{}\mathclose{ \left\lbrack \eta \right\rbrack },
\end{equation}
couples \begin{math}w\end{math} to \begin{math}\phi\end{math} in only one direction with small
coefficient \begin{math} C \Delta \end{math} by Lemma~\ref{lem:spatial} in
Appendix~\ref{rev:front}.
Substituting \eqref{mht:ellone}--\eqref{mht:elltwo} into
\eqref{mht:rawglobal} gives \eqref{mht:top}. Equations~\eqref{front:walltame} and
\eqref{fd:collar} give \eqref{fd:scalar-top}. Finally, for \begin{math} D_{h} = \mathopen{}\mathclose{ \left\lparen
\partial_{X} + \partial_{ X^{\prime} } \right\rparen } G_{h} \end{math}, integrating in
\begin{math}X^{\prime}\end{math} produces the ring-metric quadratic terms
\begin{equation}
  \label{mht:ringrows}
  \eta_{i}^{2} \partial_{X} \int f \mathopen{}\mathclose{ \left\lparen P^{\prime} \right\rparen } D_{h}
  \mathopen{}\mathclose{ \left\lparen P_{i}, P^{\prime} \right\rparen } \,dP^{\prime}
  + \int_{ \Gamma_{f} } D_{h} \mathopen{}\mathclose{ \left\lparen P_{i}, P_{f}
    \mathopen{}\mathclose{ \left\lparen S \right\rparen } \right\rparen }
    \eta_{f} \mathopen{}\mathclose{ \left\lparen S \right\rparen }^{2}\,dS,
\end{equation}
whose weighted norm \begin{math}\mathcal{M}_{h}\end{math} is bounded in \eqref{mht:metricbound}.
\end{proof}

\subsection{The cutoff between the front and the main arc}\label{lsi:section}

The front and main arc overlap near \begin{math} Y = \rho \end{math}.
To combine their estimates
we must localize the slope without losing a derivative in the velocity term.
We use \begin{math} \chi = \chi_{\rho} \end{math} in the slope energy, with
\begin{math} \chi = 1 \end{math} for \begin{math} Y \leq \rho \end{math},
\begin{math} \chi = 0 \end{math} for \begin{math} Y \geq 5 \rho/4 \end{math},
\begin{math} \chi^{\prime} \leq 0 \end{math} and \begin{math} \mathopen{}\mathclose{ \left\lvert \chi^{
\mathopen{}\mathclose{ \left\lparen j \right\rparen }
} \right\rvert } \leq C_{j} \rho^{ - j } \end{math}.
This cutoff is distinct from the one defining
\begin{math}q_{\rho}\end{math}.
In the notation of Lemma~\ref{lem:front-linear}, let
\begin{math} d = \eta_{ v, f } \end{math} on the active graph.
Split off the part of the source
above \begin{math} 3 \rho/2 \end{math} with a smooth partition, completing the transition by
\begin{math} 7 \rho/4 \end{math}.
For the near part write
\begin{equation}
  \label{lsi:commkernel}
  \mathcal{C}_{\rho} d \mathopen{}\mathclose{ \left\lparen Y \right\rparen } = \int
  \mathopen{}\mathclose{ \left\lparen \chi \mathopen{}\mathclose{ \left\lparen Y \right\rparen } - \chi
    \mathopen{}\mathclose{ \left\lparen S \right\rparen } \right\rparen }
    \,\partial_{Y}^{2} G_{h} \mathopen{}\mathclose{ \left\lparen P_{i}
  \mathopen{}\mathclose{ \left\lparen Y \right\rparen }, P_{f} \mathopen{}\mathclose{ \left\lparen S
    \right\rparen } \right\rparen } d \mathopen{}\mathclose{ \left\lparen S
    \right\rparen } \,dS,
\end{equation}
where the near partition is understood and the derivatives are total derivatives along the target.
Then
\begin{equation}
  \label{lsi:uequation}
  \chi \partial_{Y}^{2} K_{i} \mathopen{}\mathclose{ \left\lbrack d \right\rbrack } = \partial_{Y}^{2} K_{i}
    \mathopen{}\mathclose{ \left\lbrack \chi d
    \right\rbrack } +
  \mathcal{C}_{\rho} d.
\end{equation}
In this identity we take the same one-sided limit in all three terms.

The commutator and the remaining main-arc source satisfy the following bounds.
\begin{lemma}\label{lem:localizedreturn}
On the graphs of Lemma~\ref{mat:upper-curvature}, including the interpolated pairs of
Subsection~\ref{front:energy-section}, we have
\begin{equation}
  \label{lsi:weakcomm}
  \mathopen{}\mathclose{ \left\lVert \mathcal{C}_{\rho} d \right\rVert }_{ \mathcal{P}
    \mathopen{}\mathclose{ \left\lparen s, 2 \rho \right\rparen } }
  \leq C_{\varepsilon} \mathopen{}\mathclose{ \left\lparen \mathopen{}\mathclose{ \left\lVert \chi p_{v}
    \right\rVert }_{\mathcal{P}} + T_{v} +
  \sqrt{L} \mathopen{}\mathclose{ \left\lvert a_{v} \right\rvert } + \mathcal{Y}/\rho \right\rparen } + T_{\mu}.
\end{equation}
For the remaining main-arc source of area norm at most \begin{math}\mathcal{Y}\end{math},
denoted by \begin{math}v_{H}\end{math}, we have
\begin{equation}
  \label{lsi:innerhead}
  \begin{aligned}
  \mathopen{}\mathclose{ \left\lVert \chi \partial_{Y}^{2} Kv_{H} \right\rVert }_{ \mathcal{P}
    \mathopen{}\mathclose{ \left\lparen s, 2 \rho \right\rparen } }
  & \leq C \mathcal{Y}/\rho
  + \frac{C \mathcal{Y}}{\rho^{2} \sqrt{L}}\,
  \mathopen{}\mathclose{ \left\lVert Yg_{i}^{ \prime \prime } \right\rVert }_{ \mathcal{P}
    \mathopen{}\mathclose{ \left\lparen s, 2 \rho \right\rparen } }\\
  & \leq C \mathcal{Y}/\rho.
  \end{aligned}
\end{equation}
Here the subtraction of \begin{math} a_{v} q_{\rho} \end{math} on the outer collar is counted
separately at cost \begin{math} C \sqrt{L} \mathopen{}\mathclose{ \left\lvert a_{v} \right\rvert } \end{math}.
\end{lemma}
\begin{proof}
First take \begin{math} \rho/2 \leq Y, S \leq 2 \rho \end{math}, divide both coordinates by
\begin{math}\rho\end{math}, and use \begin{math}\gamma_{j}\end{math} as in the proof of
Lemma~\ref{lem:front-linear}, with divided cutoff \begin{math}\chi_{1}\end{math}, \begin{math} D
  = \gamma_{i} \mathopen{}\mathclose{ \left\lparen y \right\rparen } - \gamma_{f}
    \mathopen{}\mathclose{ \left\lparen t \right\rparen } \end{math} and
    \begin{math} e =
\gamma_{i} \mathopen{}\mathclose{ \left\lparen y \right\rparen } - \gamma_{f}
\mathopen{}\mathclose{ \left\lparen y \right\rparen } \end{math}. The
divided graphs are
bounded in \begin{math}H^{2}\end{math} by \eqref{mat:uniform-curvature}, so \begin{math}
\mathopen{}\mathclose{ \left\lvert
D \right\rvert } \gtrsim \mathopen{}\mathclose{ \left\lvert y - t \right\rvert } +
\mathopen{}\mathclose{ \left\lvert e \right\rvert } \end{math}
and, for \begin{math} 0 < \alpha < 1/2 \end{math},
\begin{equation*}
  \frac{\chi_{1} \mathopen{}\mathclose{ \left\lparen y \right\rparen } - \chi_{1}
    \mathopen{}\mathclose{ \left\lparen t \right\rparen } }{D^{2}}
  = \frac{\chi_{1}^{\prime} \mathopen{}\mathclose{ \left\lparen y \right\rparen } }{\gamma_{f}^{\prime}
    \mathopen{}\mathclose{ \left\lparen y \right\rparen } }
  \mathopen{}\mathclose{ \left\lparen \frac{1}{D} - \frac{e}{D^{2}} \right\rparen }
  + O \mathopen{}\mathclose{ \left\lparen \mathopen{}\mathclose{ \left\lvert y - t \right\rvert }^{ \alpha - 1
    } \right\rparen }.
\end{equation*}
This is a Cauchy kernel, plus a kernel bounded by \begin{math} C \mathopen{}\mathclose{ \left\lvert e
\right\rvert } /\mathopen{}\mathclose{ \left\lparen
\mathopen{}\mathclose{ \left\lvert e \right\rvert }^{2} + \mathopen{}\mathclose{ \left\lvert y - t
\right\rvert }^{2} \right\rparen } \end{math} and
controlled by the maximal function, plus a Schur remainder, also on approach from an exterior
offset; the term with \begin{math} \gamma_{i}^{ \prime \prime } \end{math} has bounded kernel, and
the reflected and metric terms are no worse.
Since \begin{math} m \sim \rho L \end{math}, the cost
is \begin{math} C \rho^{-1} \mathopen{}\mathclose{ \left\lVert d \right\rVert }_{ \mathcal{P}
\mathopen{}\mathclose{ \left\lparen \rho/2, 2 \rho
\right\rparen } } \end{math}, which gives the right side of \eqref{lsi:weakcomm} by the primitive estimate
below \begin{math}\rho\end{math} and \begin{math} d = v_{f}/Q - a_{v} q_{\rho} \end{math} above
\begin{math}\rho\end{math}.
When \begin{math} S < \rho/2 \end{math} a nonzero difference
requires \begin{math} Y > \rho \end{math}, and the factor
\begin{math} \mathopen{}\mathclose{ \left\lparen S/Y \right\rparen }^{2} \end{math} and the separated-shell
calculation of
Lemma~\ref{lem:front-linear} apply; for \begin{math} Y < \rho/2 \end{math} the source has
\begin{math} S > \rho \end{math} and the separated estimate below applies.

For the separated estimate, reflection bounds the second derivatives by
\begin{math}C/S^{2}\end{math} and the horizontal first derivative by
\begin{math}CY/S^{2}\end{math}, for \begin{math} S \geq 3 \rho/2 \end{math},
\begin{math} Y \leq 5 \rho/4 \end{math} and for \begin{math} S \geq \rho \end{math},
\begin{math} Y \leq \rho/2 \end{math}.
On the adjacent main arc, where
\begin{math} Q \mathopen{}\mathclose{ \left\lparen S \right\rparen } \sim SL_{S} \end{math} and \begin{math}
W \gtrsim 1 \end{math},
Cauchy--Schwarz gives
\begin{equation*}
  \int_{ c \rho }^{ S_{*} } \frac{\mathopen{}\mathclose{ \left\lvert v_{H}
    \mathopen{}\mathclose{ \left\lparen S \right\rparen } \right\rvert } }{S^{2} Q
  \mathopen{}\mathclose{ \left\lparen S \right\rparen } }\,dS
  \leq C \mathcal{Y} \mathopen{}\mathclose{ \left\lparen \int_{ c \rho }^{ S_{*} }
  \frac{dS}{S^{4} Q \mathopen{}\mathclose{ \left\lparen S \right\rparen } } \right\rparen }^{ 1/2 }
  \leq C \mathcal{Y}/\mathopen{}\mathclose{ \left\lparen \rho^{2} \sqrt{L} \right\rparen },
\end{equation*}
the distant part of \begin{math}H\end{math} costs
\begin{math} P \mathopen{}\mathclose{ \left\lparen L \right\rparen } \mathcal{Y} \end{math}, and the collar subtraction
\begin{math} C \mathopen{}\mathclose{ \left\lvert a_{v} \right\rvert } /\rho \end{math}.
Since \begin{math}
\mathopen{}\mathclose{ \left\lVert 1
\right\rVert }_{ \mathcal{P} \mathopen{}\mathclose{ \left\lparen s, 2 \rho \right\rparen } } +
\mathopen{}\mathclose{ \left\lVert Yg_{i}^{ \prime \prime }
\right\rVert }_{ \mathcal{P} \mathopen{}\mathclose{ \left\lparen s, 2 \rho \right\rparen } } \leq C \rho
\sqrt{L} \end{math} by
\eqref{mat:uniform-curvature} and dyadic summation, this proves \eqref{lsi:innerhead}.
\end{proof}

\subsection{The cutoff in the quadratic term}\label{nsl:section}

In \eqref{mht:square} the displacements at the source and at the observation point occur as a difference.
To keep this cancellation we apply the cutoff to the whole quadratic term.
Write \begin{math} \chi =
\vartheta^{2} \end{math} and separate the scalar shift.
On the overlap annulus \begin{math}A_{\rho}\end{math} the bounds \begin{math} \mathopen{}\mathclose{
\left\lVert \eta_{ z, f } \right\rVert }_{ L^{2}
\mathopen{}\mathclose{ \left\lparen
m;A_{\rho} \right\rparen } } \leq C \mathcal{Y} + C \rho \sqrt{L} \mathopen{}\mathclose{ \left\lvert a_{z}
\right\rvert }
\end{math}, \begin{math} \mathopen{}\mathclose{ \left\lVert \eta_{ w, f } \right\rVert }_{ L^{2}
\mathopen{}\mathclose{ \left\lparen m;A_{\rho}
\right\rparen } } + \rho \mathopen{}\mathclose{ \left\lVert \eta_{ w, f }^{\prime} \right\rVert }_{ L^{2}
\mathopen{}\mathclose{ \left\lparen
m;A_{\rho} \right\rparen } } \leq C \mathcal{Y}_{G} + C \rho \sqrt{L} \mathopen{}\mathclose{ \left\lvert
a_{w} \right\rvert }
\end{math} and \begin{math} \mathopen{}\mathclose{ \left\lVert g_{H}^{\prime} \right\rVert }_{\infty} +
\sqrt{\rho} \mathopen{}\mathclose{ \left\lVert g_{H}^{ \prime \prime } \right\rVert }_{ L^{2}
\mathopen{}\mathclose{ \left\lparen A_{\rho}
\right\rparen } } \leq C
\end{math} imply \begin{math} \mathopen{}\mathclose{ \left\lVert \eta_{w}/Y \right\rVert }_{ L^{\infty}
\mathopen{}\mathclose{ \left\lparen A_{\rho}
\right\rparen } } \leq \epsilon_{H} = C \mathcal{Y}_{G}/\mathopen{}\mathclose{ \left\lparen \rho^{2} \sqrt{L}
\right\rparen } + C
\mathopen{}\mathclose{ \left\lvert a_{w} \right\rvert } /\rho \end{math}.
The error in moving the cutoff
inside is given by
\begin{equation}
  \label{nsl:onecut}
  \chi_{i} H_{i} \mathopen{}\mathclose{ \left\lbrack \eta, \eta \right\rbrack } - H_{i}
    \mathopen{}\mathclose{ \left\lbrack \chi \eta, \eta \right\rbrack }
  = \eta_{i} \mathopen{}\mathclose{ \left\lbrack \chi, C_{ if } \right\rbrack } \eta_{f} -
    \mathopen{}\mathclose{ \left\lbrack \chi, C_{ if } \right\rbrack }
  \mathopen{}\mathclose{ \left\lparen \eta_{f}^{2} \right\rparen },
\end{equation}
which cancels the coefficient and the diagonal jump for the planar Hessian \begin{math} H_{i}
\mathopen{}\mathclose{ \left\lbrack u, v \right\rbrack } = h_{i} u_{i} v_{i} + u_{i} C_{ if } v_{f} + v_{i}
C_{ if } u_{f} - C_{ if }
\mathopen{}\mathclose{ \left\lparen u_{f} v_{f} \right\rparen } \end{math}.
Highest source commutators
\begin{math} \mathopen{}\mathclose{ \left\lbrack \chi, C \right\rbrack } a^{ \prime \prime } \end{math} and
mixed commutators
\begin{math} \mathopen{}\mathclose{ \left\lbrack \vartheta, C_{ if } \right\rbrack } \eta_{f}^{\prime}
\end{math} have order-zero norm
\begin{math}C/\rho\end{math} by Lemma~\ref{prelim:cauchy}(iii) and \eqref{lsi:weakcomm}, while
the localized squared-derivative terms are controlled by the weighted Gagliardo--Nirenberg
inequality
\begin{equation}
  \label{nsl:localGN}
  \mathopen{}\mathclose{ \left\lVert \chi \mathopen{}\mathclose{ \left\lparen \eta^{\prime}
    \right\rparen }^{2} \right\rVert }_{ L^{2} \mathopen{}\mathclose{ \left\lparen m
    \right\rparen } }
  \leq C \mathopen{}\mathclose{ \left\lVert \eta \right\rVert }_{\infty}
  \mathopen{}\mathclose{ \left\lbrace \mathopen{}\mathclose{ \left\lVert \vartheta \eta^{ \prime \prime }
    \right\rVert }_{ L^{2} \mathopen{}\mathclose{ \left\lparen m \right\rparen } }
  + \rho^{-1} \mathopen{}\mathclose{ \left\lVert \eta^{\prime} \right\rVert }_{ L^{2}
    \mathopen{}\mathclose{ \left\lparen m;A_{\rho} \right\rparen } }
  + \rho^{-2} \mathopen{}\mathclose{ \left\lVert \eta \right\rVert }_{ L^{2}
    \mathopen{}\mathclose{ \left\lparen m;A_{\rho} \right\rparen } } \right\rbrace }
\end{equation}
The endpoint lift is estimated separately.
Inequality \eqref{nsl:localGN} follows from the
pointwise bound \begin{math} \mathopen{}\mathclose{ \left\lvert u^{\prime} \right\rvert }^{2} \leq C
\mathopen{}\mathclose{ \left\lVert u
\right\rVert }_{\infty} \mathcal{M} \mathopen{}\mathclose{ \left\lparen u^{ \prime \prime } \right\rparen }
\end{math} for
\begin{math} u = \vartheta \eta \end{math}, extended across the lower endpoint of the chart
(estimate the difference quotient at distance \begin{math}d\end{math} by \begin{math} 2
\mathopen{}\mathclose{ \left\lVert
u \right\rVert }_{\infty}/d + d \mathcal{M} \mathopen{}\mathclose{ \left\lparen u^{ \prime \prime }
\right\rparen } \end{math} and
optimize in \begin{math}d\end{math}), since the weights \begin{math}m\end{math} and
\begin{math}mW^{2}\end{math} of Appendix~\ref{rev:front} have uniform
\begin{math}A_{2}\end{math} constants; the terms where derivatives fall on
\begin{math}\vartheta\end{math} are supported in \begin{math}A_{\rho}\end{math}, and squared
curvatures are treated in the same way.
Below \begin{math}R_{\mathrm{loc}}\end{math} we use
enlarged height intervals on which \begin{math} \chi = \vartheta = 1 \end{math}, and above
\begin{math}R_{\mathrm{loc}}\end{math} the annular interpolation of Appendix~\ref{rev:front}.
With \begin{math} \mathfrak{D}^{ 1/2 } = \sum_{ v = \phi, w, z } \mathopen{}\mathclose{ \left\lparen
\mathopen{}\mathclose{ \left\lVert
\sqrt{\Lambda}\,\chi p_{v} \right\rVert }_{\mathcal{P}} + L \mathopen{}\mathclose{ \left\lvert a_{v} \right\rvert }
\right\rparen } \end{math} on a unit time interval \begin{math}I\end{math}, we obtain the localized
quadratic flux bound.

\begin{lemma}\label{lem:quadcut}
On an intrinsic time interval \begin{math}I\end{math} of length at most one, with the endpoint
extension in \eqref{front:primitive} and the geometric bounds above,
\begin{equation}
  \label{nsl:final}
  \begin{aligned}
  \mathopen{}\mathclose{ \left\lVert \chi \partial_{Y}^{2} D^{2} \mathcal{Q}
    \mathopen{}\mathclose{ \left\lbrack w, w \right\rbrack } /\sqrt{\Lambda}
  \right\rVert }_{ L^{2} \mathopen{}\mathclose{ \left\lparen I;\mathcal{P} \right\rparen } }
  & \leq \mathopen{}\mathclose{ \left\lparen C_{\varepsilon} \sup_{I} \Delta + o
    \mathopen{}\mathclose{ \left\lparen 1 \right\rparen } \right\rparen }
  \mathopen{}\mathclose{ \left\lVert \mathfrak{D}^{ 1/2 } \right\rVert }_{ L^{2}
    \mathopen{}\mathclose{ \left\lparen I \right\rparen } }
  + \frac{C \mathcal{Y} \mathopen{}\mathclose{ \left\lparen I \right\rparen } + C_{J} L^{ - J }
    \mathcal{Y}_{G} \mathopen{}\mathclose{ \left\lparen I
    \right\rparen } }{\rho
  \sqrt{L}}\\
  &\quad + C \mathopen{}\mathclose{ \left\lVert h P \lparen L \rparen + T_{\mu} \right\rVert }_{L^{2} \lparen
    I \rparen }.
  \end{aligned}
\end{equation}
\end{lemma}
\begin{proof}
Take \begin{math} s_{1} = r_{c}^{ 2/3 } \end{math} and \begin{math} s = r_{c}^{ 1/3 } \end{math}
as in Appendix~\ref{rev:front}.
By \eqref{mat:turn-input} the error in the transition and in
matching to the upper graphs is at most \begin{math} T_{\mu} = C \rho^{ - M } r_{c}^{\nu}
\mathopen{}\mathclose{ \left\lparen 1
  + L_{c} \right\rparen }^{M} \end{math}, where \begin{math} 0 < \nu < \min
    \mathopen{}\mathclose{ \left\lbrace \mathopen{}\mathclose{ \left\lparen 1 - \varepsilon
\right\rparen } /3, \mathopen{}\mathclose{ \left\lparen 1 +
\theta \right\rparen } /6 \right\rbrace } \end{math} and
\begin{math} \theta = 1/2 \end{math} by \eqref{mat:cohort}. On
\begin{math} d \geq r_{c}^{ 1/3 } \end{math} interpolate the scaled height \begin{math} O
\mathopen{}\mathclose{ \left\lparen
\mathopen{}\mathclose{ \left\lparen r_{c}/d \right\rparen }^{ 1 + \theta } \right\rparen } \end{math} with the coarse
\begin{math}H^{4}\end{math} bound.
As in Lemma~\ref{lem:turnstates}, \begin{math} r_{c}^{\nu}
\mathopen{}\mathclose{ \left\lparen 1 + L_{c} \right\rparen }^{M} \leq C_{ M, \nu } r_{c}^{ \nu/2 } \end{math}.
For fixed
\begin{math} M, \nu \end{math}, \eqref{mat:turn-small} and
\begin{math} \rho \sim \sqrt{h} \end{math} therefore give
\begin{math} T_{\mu} = O \mathopen{}\mathclose{ \left\lparen h^{2} \right\rparen } \end{math}.

Split the target interval at \begin{math} R_{\mathrm{loc}} = \rho L^{-K_{\mathrm{loc}}} \end{math}.
We give the estimates before taking the time norm. Write
\begin{equation*}
  F = P \mathopen{}\mathclose{ \left\lparen L \right\rparen } \mathopen{}\mathclose{ \left\lparen h +
    \mathopen{}\mathclose{ \left\lvert a \right\rvert } + \mathopen{}\mathclose{ \left\lvert a
    \right\rvert }^{2}/\rho \right\rparen } + T_{\mu}, \qquad
  Z_{\chi} = \mathopen{}\mathclose{ \left\lVert \sqrt{\Lambda}\,\chi p_{z} \right\rVert }_{\mathcal{P}} + L
    \mathopen{}\mathclose{ \left\lvert a_{z}
    \right\rvert }.
\end{equation*}
In the notation of Appendix~\ref{rev:front} the spatial estimates on
\begin{math} \mathopen{}\mathclose{ \left\lparen s, \rho \right\rparen } \end{math} give
\begin{equation*}
  X_{w} \lparen W \rparen + X_{\phi} \lparen W \rparen
  \leq C Z_{\chi} + C F +
  c_{R} P_{0} \lparen L \rparen \big \lparen \mathfrak{D}^{ 1/2 } + \mathcal{Y}_{G}/\rho\big \rparen,
  \qquad c_{R} = L^{-\alpha K_{\mathrm{loc}}}.
\end{equation*}
Here the weight multiplies the slopes and the divided primitives,
and the scalar terms carry \begin{math}c_{R}\end{math}.
On the inner shells \begin{math}W\end{math} is
bounded below.
Insert this estimate in \eqref{mht:rawglobal} there.
The local coefficients relative to the spatial norms are bounded by
\begin{math}C_{\varepsilon}\Delta\end{math}, since
\begin{math} \mathopen{}\mathclose{ \left\lparen \Lambda V + V \mathcal{L} \right\rparen } /\Lambda^{2} \leq
\Delta \end{math} and
\begin{math} V^{2}/\Lambda^{2} \leq \Delta \end{math}.
The adjoining source in
\begin{math}\mathcal{E}_{\mathrm{ends}}\end{math} has the same factor \begin{math} c_{R} P_{0}
\mathopen{}\mathclose{ \left\lparen L \right\rparen } \end{math}
as in the spatial estimate, as verified below in
Appendix~\ref{rev:front}.
The lower end contributes \begin{math}CT_{\mu}\end{math}.

On \begin{math} R_{\mathrm{loc}} < Y < 5 \rho/4 \end{math} estimate the two variations
together, using the lower states alone.
The bound proved in the same
appendix is
\begin{equation*}
  \rho P_{4} \lparen L \rparen A_{*}^{ 1 + \gamma }
  \leq P_{6} \lparen L \rparen A_{*}^{\gamma}
  \big \lparen \mathfrak{D}^{ 1/2 } + \mathcal{Y}_{G}/\rho + F\big \rparen, \qquad 0 < \gamma < 1/3.
\end{equation*}
Take \begin{math} c_{R} P_{0} \mathopen{}\mathclose{ \left\lparen L \right\rparen } + P_{6}
\mathopen{}\mathclose{ \left\lparen L \right\rparen }
A_{*}^{\gamma} \leq C_{J} L^{ -J - 1 } \end{math}.
In particular both contributions of \begin{math}\mathcal{Y}_{G}/\rho\end{math} are
bounded by \begin{math} C_{J} L^{ -J } \mathcal{Y}_{G}/ \mathopen{}\mathclose{ \left\lparen \rho \sqrt{L}
\right\rparen } \end{math}.
For an area density on the separated main arc, \eqref{lsi:innerhead}
gives \begin{math} C \mathcal{Y}/\rho \end{math} before division by \begin{math}\sqrt{\Lambda}\end{math}.
Use \eqref{mht:metricbound} for the metric terms and
\eqref{fd:sourcebudget} for the prescribed terms.
Taking the \begin{math} L^{2} \mathopen{}\mathclose{ \left\lparen I \right\rparen } \end{math} norm proves
\eqref{nsl:final}.

For the scalar term \eqref{fd:scalar-top}, on \begin{math} s < Y < \rho \end{math} we use
\eqref{front:wallhessian}, \begin{math} \mathopen{}\mathclose{ \left\lvert \eta_{w} \right\rvert } /Y \leq C \Delta
\Lambda \end{math},
\eqref{front:hardy} and \begin{math} \int_{s}^{\rho} \Lambda^{2}/m\,dY \leq C_{\varepsilon} L \end{math},
which bound this part of the Hessian by \begin{math} C_{\varepsilon} \Delta \sqrt{L}
\mathopen{}\mathclose{ \left\lparen \mathopen{}\mathclose{ \left\lVert
\chi p_{w} \right\rVert }_{\mathcal{P}} + T_{w} \right\rparen } \end{math}; below \begin{math}s\end{math}
we get \begin{math}T_{\mu}\end{math}.
The pure translation costs \begin{math} C \mathopen{}\mathclose{ \left\lvert
a_{w} \right\rvert }^{2}/\rho = o \mathopen{}\mathclose{ \left\lparen L \mathopen{}\mathclose{ \left\lvert
a_{w} \right\rvert } \right\rparen } \end{math}, and
the mixed term, integrating the second kernel of \eqref{fd:collar} against the area density on
\begin{math} S \geq \rho \end{math}, costs
\begin{equation*}
  \frac{C \mathopen{}\mathclose{ \left\lvert a_{w} \right\rvert } }{\rho}
  \mathopen{}\mathclose{ \left\lparen \frac{\mathcal{Y}}{\rho \sqrt{L}} + \mathopen{}\mathclose{ \left\lvert
    a_{w} \right\rvert } \right\rparen }
  + P \mathopen{}\mathclose{ \left\lparen L \right\rparen } \mathopen{}\mathclose{ \left\lvert a_{w}
    \right\rvert } \mathcal{Y}_{G},
\end{equation*}
with \begin{math} \mathopen{}\mathclose{ \left\lvert a_{w} \right\rvert } /\rho = o
\mathopen{}\mathclose{ \left\lparen 1 \right\rparen } \end{math}. The
remaining quadratic integral on the adjacent arc is at most
\begin{equation*}
  \frac{C \mathcal{Y}_{G}^{2}}{\rho^{3} L}
  \leq C L^{-B_{G} - 1} \frac{\mathcal{Y}_{G}}{\rho}
  \leq \frac{C_{J} L^{ -J } \mathcal{Y}_{G}}{\rho \sqrt{L}},
\end{equation*}
since \begin{math} \rho^{2} \sim h \end{math} and \begin{math} B_{G} > J \end{math}.
This gives the same
absorption and data bounds for the scalar equation.
\end{proof}

\subsection{The reference error on the moving graph}\label{ssr:section}

The reference error gives two terms of highest order in the equation for
\begin{math}z\end{math}, namely \begin{math} A^{2} \mathcal{R} \end{math} and \begin{math} D^{2}
\mathcal{N}_{h} \mathopen{}\mathclose{ \left\lparen \phi \right\rparen } \mathopen{}\mathclose{ \left\lbrack
\mathcal{R}, w \right\rbrack } \end{math}.
Since the normal
derivative of a reference velocity jumps across its boundary, we first take its trace on that
boundary.
We then apply the two operators at the actual graph.

Let \begin{math}P_{\mathrm{front}}\end{math} be the center on \begin{math} Y = 0 \end{math}.
Consider first the field \begin{math}B_{\mathrm{sep}}\end{math} of displacements at distances
\begin{math} > c \rho \end{math}.
The displaced area on a shell of radius
\begin{math}S\end{math} is at most \begin{math}ChSL_{h}^{N}\end{math}.
Summing the kernels for
\begin{math} \ell = \mathopen{}\mathclose{ \left\lvert P - P_{\mathrm{front}} \right\rvert } < c \rho/4
\end{math} gives
\begin{equation}
  \label{ssr:knownjet}
  \ell^{j} \mathopen{}\mathclose{ \left\lvert \nabla^{j} \mathopen{}\mathclose{ \left\lparen B_{\mathrm{sep}}
    \mathopen{}\mathclose{ \left\lparen P \right\rparen } - B_{\mathrm{sep}}
  \mathopen{}\mathclose{ \left\lparen P_{\mathrm{front}} \right\rparen }
  \right\rparen } \right\rvert }
  \leq C_{j} \ell \sigma_{h}, \qquad 0 \leq j \leq 3,
  \qquad \sigma_{h} = \sqrt{h}\,L_{h}^{N}.
\end{equation}

Let \begin{math} K = G_{h} - G_{0} \end{math}, \begin{math} T_{i} u \mathopen{}\mathclose{ \left\lparen Y
\right\rparen } = u \mathopen{}\mathclose{ \left\lparen
g_{i} \mathopen{}\mathclose{ \left\lparen Y \right\rparen }, Y \right\rparen } \end{math}, and denote the
reference and actual patches by
\begin{math} S_{*}, S_{g} \end{math}.
Even for the same source the two velocities may have
different jumps in their normal derivatives.
Two derivatives along a crossing graph could then
give a measure.
We add the signed strip before differentiating,
\begin{equation*}
  T_{i} K \mathopen{}\mathclose{ \left\lbrack S_{*} \right\rbrack } + T_{i} K
    \mathopen{}\mathclose{ \left\lbrack S_{g} - S_{*} \right\rbrack } = T_{i} K
    \mathopen{}\mathclose{ \left\lbrack
  S_{g} \right\rbrack }, \qquad i = f, F.
\end{equation*}
On the active graph we differentiate the source and target together.
On the passive graph we take
the exterior trace also at coincidence.

Write \begin{math} b_{ *, i } \end{math} for the prescribed reference speed,
\begin{math}\alpha_{*}\end{math} for its common value on \begin{math} Y = 0 \end{math}, and
\begin{math} \mathcal{R}_{ *, i } = Q_{i} b_{ *, i } \end{math}.
We set
\begin{math} \sigma = \sqrt{h} \end{math}.

\begin{lemma}\label{lem:refiter}
For \begin{math} A = D \mathcal{N}_{h} \mathopen{}\mathclose{ \left\lparen \phi \right\rparen } \end{math},
taking the exterior trace
on the comparison graph, we have
\begin{equation}
  \label{front:reference-iterates}
  \mathopen{}\mathclose{ \left\lVert \mathcal{R}_{*} \right\rVert }_{\mathrm{front}}
  + \mathopen{}\mathclose{ \left\lVert A \mathcal{R}_{*} \right\rVert }_{\mathrm{front}}
  + \mathopen{}\mathclose{ \left\lVert A^{2} \mathcal{R}_{*} \right\rVert }_{\mathrm{front}}
  + \mathopen{}\mathclose{ \left\lVert D^{2} \mathcal{N}_{h} \mathopen{}\mathclose{ \left\lparen \phi
    \right\rparen } \mathopen{}\mathclose{ \left\lbrack
  \mathcal{R}_{*}, w \right\rbrack } \right\rVert }_{\mathrm{front}}
  \leq C \rho \sigma P \mathopen{}\mathclose{ \left\lparen L_{h} \right\rparen },
\end{equation}
and the return to the main arc is
\begin{math} O \mathopen{}\mathclose{ \left\lparen h^{ 3/2 } P \mathopen{}\mathclose{ \left\lparen L_{h}
\right\rparen } \right\rparen } \end{math} uniformly in
\begin{math}r_{c}\end{math}.
\end{lemma}
\begin{proof}
\emph{Joint variation of the source and the evaluation point.} Set
\begin{math} \Phi_{i} = T_{i} K \mathopen{}\mathclose{ \left\lbrack S_{g} \right\rbrack } \end{math},
\begin{math} \Sigma = \partial_{X} + \partial_{ X^{\prime} } \end{math}, and
\begin{math} Q_{f} = \mathopen{}\mathclose{ \left\lparen g_{f} \mathopen{}\mathclose{ \left\lparen S
\right\rparen }, S \right\rparen } \end{math}, with
volume integrals
over \begin{math} X^{\prime} < g_{f} \mathopen{}\mathclose{ \left\lparen S \right\rparen } \end{math} and
boundary integrals in
\begin{math}dS\end{math} at \begin{math}Q_{f}\end{math}, absorbing the cutoff in
\begin{math}K\end{math}.
An affine variation \begin{math}u\end{math} moves
\begin{math}P_{i}\end{math} horizontally by \begin{math} u_{i} \mathopen{}\mathclose{ \left\lparen Y
\right\rparen } \end{math} and
the source edge by \begin{math} u_{f} \mathopen{}\mathclose{ \left\lparen S \right\rparen } \end{math}; for
two such directions
\begin{math} u, v \end{math}, we obtain
\begin{align}
  D \Phi_{i} \mathopen{}\mathclose{ \left\lbrack u \right\rbrack } & = u_{i} \int_{ S_{g} } \Sigma K + \int_{
    \Gamma_{f} } K
    \mathopen{}\mathclose{ \left\lparen u_{f}
  - u_{i} \right\rparen },
  \label{front:jointD}\\
  D^{2} \Phi_{i} \mathopen{}\mathclose{ \left\lbrack u, v \right\rbrack } & = u_{i} v_{i} \int_{ S_{g} }
    \partial_{X} \Sigma K
  + \int_{ \Gamma_{f} } \mathopen{}\mathclose{ \left\lparen \Sigma K \right\rparen } u_{f} v_{f}
  - \int_{ \Gamma_{f} } K_{X} \mathopen{}\mathclose{ \left\lparen u_{f} - u_{i} \right\rparen }
    \mathopen{}\mathclose{ \left\lparen v_{f} - v_{i} \right\rparen }.
  \label{front:jointH}
\end{align}
For a smooth kernel these follow by substituting
\begin{math} K_{X} = \Sigma K - \partial_{ X^{\prime} } K \end{math} and \begin{math} K_{ XX } =
\partial_{X} \Sigma K - \partial_{ X^{\prime} } K_{X} \end{math} in the direct variations and
integrating by parts in \begin{math}X^{\prime}\end{math}, and they hold for
\begin{math}G_{h}\end{math} and \begin{math}G_{0}\end{math} separately.
On the comparison
curve the mixed trace is identified, also when the two inputs are the reference direction and the
contour velocity, by the strict exterior lift of Lemma~\ref{lem:stateequations}, the polarized
product in \eqref{front:jointH} and Lemma~\ref{prelim:exterior-limit}, including the coincidence
jump in \eqref{mht:square}.

\emph{The scaled operator on a joined contour.} Before changing coordinates, subtract
\begin{math} U^{X} \mathopen{}\mathclose{ \left\lparen P_{\mathrm{front}} \right\rparen } e_{X} \end{math}
from each velocity
\begin{math}U\end{math}.
The scalar
\begin{math} U^{X} \mathopen{}\mathclose{ \left\lparen P_{\mathrm{front}} \right\rparen } \end{math} enters
\begin{math}X_{\mathrm{f}}^{\prime}\end{math} and the difference determines the shape
(Subsection~\ref{front:anchor}).
This applies separately to the body, prescribed field and
exterior transport in \eqref{head:w}--\eqref{head:z}.

Center the coordinates at the front and divide lengths by \begin{math}\ell\end{math}.
In the
transition take \begin{math} \ell = r_{c} \end{math}.
The charts overlap at both joins, with
\begin{math}H^{4}\end{math} norms bounded by a polynomial in \begin{math}L_{c}\end{math}
(Lemma~\ref{front:joined}).
On the upper branches take the shell scale and use
\eqref{mat:upper-local}.
Since the vertical velocity vanishes on the symmetry line, the centered
field is \begin{math} O \mathopen{}\mathclose{ \left\lparen \ell P \mathopen{}\mathclose{ \left\lparen L_{*}
\right\rparen } \right\rparen } \end{math}.

On a common rotated chart write \begin{math} P_{i} \mathopen{}\mathclose{ \left\lparen s \right\rparen } = s e + g_{i}
\mathopen{}\mathclose{ \left\lparen s \right\rparen }
n \end{math}.
The graph speed is \begin{math} U \mathopen{}\mathclose{ \left\lparen P_{i} \right\rparen }
\cdot \mathopen{}\mathclose{ \left\lparen n -
g_{i}^{\prime} e \right\rparen } \end{math}, and its linearization for a centered graph direction
\begin{math}d_{i}\end{math} is
\begin{equation}
  \label{front:local-normal-linearization}
  - \mathopen{}\mathclose{ \left\lparen U \mathopen{}\mathclose{ \left\lparen P_{i} \right\rparen } \cdot e
    \right\rparen } d_{i}^{\prime}
  + d_{i} \mathopen{}\mathclose{ \left\lparen n - g_{i}^{\prime} e \right\rparen } \cdot \partial_{n} U
    \mathopen{}\mathclose{ \left\lparen P_{i} \right\rparen }
  + \mathopen{}\mathclose{ \left\lparen n - g_{i}^{\prime} e \right\rparen } \cdot \delta U
    \mathopen{}\mathclose{ \left\lbrack d \right\rbrack }
    \mathopen{}\mathclose{ \left\lparen P_{i} \right\rparen },
\end{equation}
where \begin{math} \delta U \mathopen{}\mathclose{ \left\lbrack d \right\rbrack } \end{math} is the velocity
of the signed layer
\begin{math} d_{f} \mathopen{}\mathclose{ \left\lparen s \right\rparen } \,ds \end{math} after subtracting
the horizontal value on the
wall.
We keep the latter in the scalar equation.
On the active graph, taking the same one-sided
trace in both velocity terms cancels their jumps by \eqref{front:jointD}.
On the passive graph we
use the exterior trace.

For the two derivatives in \eqref{front:local-normal-linearization}
we first transfer one derivative to the source. With
\begin{math} Ta = \mathopen{}\mathclose{ \left\lparen a/\gamma_{f}^{\prime} \right\rparen }^{\prime}
\end{math} we obtain
\begin{align*}
  \mathopen{}\mathclose{ \left\lparen C_{ if }a \right\rparen }^{\prime}& = \gamma_{i}^{\prime}C_{ if }
    \mathopen{}\mathclose{ \left\lparen Ta \right\rparen }, \\
  \mathopen{}\mathclose{ \left\lparen C_{ if }a \right\rparen }^{ \prime\prime }
  & = \gamma_{i}^{ \prime\prime }C_{ if } \mathopen{}\mathclose{ \left\lparen Ta \right\rparen }
  + \gamma_{i}^{\prime} \mathopen{}\mathclose{ \left\lparen C_{ if } \mathopen{}\mathclose{ \left\lparen Ta
    \right\rparen } \right\rparen }^{\prime}\\
  & = \gamma_{i}^{ \prime\prime }C_{ if } \mathopen{}\mathclose{ \left\lparen Ta \right\rparen }
  + \mathopen{}\mathclose{ \left\lparen \gamma_{i}^{\prime} \right\rparen }^{2}C_{ if }
    \mathopen{}\mathclose{ \left\lparen T^{2}a \right\rparen }.
\end{align*}
Apart from the smoother terms in Remark~\ref{rem:ring-lift}, the trace
of the gradient of \begin{math}U\end{math} and the layer velocity are Cauchy integrals.
Their densities are smooth multiples of the tangent and of \begin{math}d_{f}\end{math},
respectively.
Thus \begin{math}H^{4}\end{math} for the graphs and \begin{math}H^{2}\end{math} for the
layer suffice.
For the mixed second variation we use the polarized formula
\eqref{mht:expanded}, which is linear in the second derivatives of the directions.

At a point of coincidence let \begin{math}n\end{math} point out of the active patch and
write \begin{math} A_{h} = \operatorname{diag} \mathopen{}\mathclose{ \left\lparen 1, \mu^{-2}
\right\rparen } \end{math} in the
original coordinates \begin{math} \mathopen{}\mathclose{ \left\lparen X, Y \right\rparen } \end{math}. The
two traces of the
gradient
agree.
Differentiating this identity along the graph we find that the
jump of the Hessian (exterior minus interior) vanishes on the tangent
\begin{math} e + g_{f}^{\prime}n \end{math}.
The Hessian is symmetric, so the jump is \begin{math}j_{h}\nu\otimes\nu\end{math}, where \begin{math} \nu =
n - g_{f}^{\prime}e \end{math}.

To determine the coefficient we use \eqref{refpatch:ringoperator}.
The contraction of the jump with \begin{math}A_{h}\end{math} equals one, that is,
\begin{equation*}
  1 = j_{h}\nu \cdot A_{h}\nu
  = j_{h} \mathopen{}\mathclose{ \left\lparen \mathopen{}\mathclose{ \left\lvert \nu \right\rvert }^{2}
  + \mathopen{}\mathclose{ \left\lparen \mu^{-2} - 1 \right\rparen } \nu_{Y}^{2} \right\rparen },
\end{equation*}
where \begin{math}\nu_{Y}\end{math} denotes the component along the original \begin{math}Y\end{math}
axis. Subtracting
the planar coefficient we obtain
\begin{equation*}
  j_{h} - j_{0} = \frac{1}{\nu \cdot A_{h}\nu}
  - \frac{1}{\mathopen{}\mathclose{ \left\lvert \nu \right\rvert }^{2}}
  = \frac{\mathopen{}\mathclose{ \left\lparen 1 - \mu^{-2} \right\rparen } \nu_{Y}^{2}}
  {\mathopen{}\mathclose{ \left\lvert \nu \right\rvert }^{2} \mathopen{}\mathclose{ \left\lparen \nu \cdot
    A_{h}\nu \right\rparen } }.
\end{equation*}
For a graph \begin{math} X = g_{f} \mathopen{}\mathclose{ \left\lparen Y \right\rparen } \end{math} we have
\begin{math} \nu = \pm
\mathopen{}\mathclose{ \left\lparen 1, - g_{f}^{\prime} \right\rparen } \end{math}, so that
\begin{equation*}
  j_{h} = \frac{1}{1 + \mu^{-2} \mathopen{}\mathclose{ \left\lparen g_{f}^{\prime} \right\rparen }^{2}}, \qquad
  j_{0} = \frac{1}{1 + \mathopen{}\mathclose{ \left\lparen g_{f}^{\prime} \right\rparen }^{2}}.
\end{equation*}
In rotated coordinates we use the formula in terms of \begin{math} \nu \cdot A_{h}\nu \end{math}.

For the ring minus planar potential, polarizing \eqref{mht:square} and taking half the jump gives
the exterior correction \begin{math} \tfrac{1}{2} \mathopen{}\mathclose{ \left\lparen j_{h} - j_{0}
\right\rparen } \mathopen{}\mathclose{ \left\lparen u_{F} -
u_{f} \right\rparen } \mathopen{}\mathclose{ \left\lparen v_{F} - v_{f} \right\rparen } \end{math}. Since
\begin{math} \mu = 1 + O \mathopen{}\mathclose{ \left\lparen h \right\rparen } \end{math}, the coefficient
and its first two scaled
tangential derivatives are \begin{math} O \mathopen{}\mathclose{ \left\lparen hP
\mathopen{}\mathclose{ \left\lparen L_{c} \right\rparen }
\right\rparen } \end{math}.
Lemma~\ref{prelim:exterior-limit} permits the transfer before the exterior limit, without
differentiating the coincidence set.

The scaled \begin{math}H^{4}\end{math} bounds give a polynomial bound in
\begin{math}L_{c}\end{math} for the modulus of continuity of the tangent.
Pieces at distance
less than \begin{math} L_{c}^{ - N } \end{math} therefore admit a common projection after rotation,
since otherwise the passive curve would cross the active graph.
More distant pairs have smooth
kernels with polynomial bounds.
The reflected active source is separated at scale
\begin{math}r_{c}\end{math} in the turn.
Use a smooth partition on the joined source curve, with
derivatives bounded by a polynomial in \begin{math}L_{c}\end{math}.

When changing the projection we localize the primitive \begin{math}M_{2}\end{math} of
\eqref{front:projection-current} in both the state and the current. By
\eqref{front:projection-states} we can then compute the highest state and its trace in the same
graph.

Let \begin{math} d, \mathsf{A} d \end{math} be the displacements corresponding to
\begin{math} v, Av \end{math}.
Cut off the source in the enlarged chart and set aside the wall
value and the separated terms.
In the rescaled coordinate we have
\begin{align}
  \mathopen{}\mathclose{ \left\lVert \frac{\mathsf{A} d}{\ell} \right\rVert }_{ H^{ k - 1 }_{\mathrm{sc}} }
  & \leq P \mathopen{}\mathclose{ \left\lparen L_{*} \right\rparen } \mathopen{}\mathclose{ \left\lVert
    \frac{d}{\ell} \right\rVert }_{ H^{k}_{\mathrm{sc}} },
  &&k = 2, 3, \notag\\
  \mathopen{}\mathclose{ \left\lVert \frac{D^{2} \mathcal{N}_{h} \mathopen{}\mathclose{ \left\lbrack Qd, Qe
    \right\rbrack } }{Q
  \ell} \right\rVert }_{ H^{1}_{\mathrm{sc}} }
  & \leq P \mathopen{}\mathclose{ \left\lparen L_{*} \right\rparen } \mathopen{}\mathclose{ \left\lVert
    \frac{d}{\ell} \right\rVert }_{ H^{2}_{\mathrm{sc}} }
  \mathopen{}\mathclose{ \left\lVert \frac{e}{\ell} \right\rVert }_{ H^{2}_{\mathrm{sc}} }.
  \label{front:joined-operator-bounds}
\end{align}
Here \begin{math} L_{*} = L_{c} \end{math} in the transition and
\begin{math} L_{*} = L_{\ell} \end{math} on an upper shell.
In each common chart apply these
bounds successively from \begin{math}H^{3}\end{math} to \begin{math}H^{2}\end{math} and from
\begin{math}H^{2}\end{math} to \begin{math}H^{1}\end{math}.
On overlaps we must keep
\begin{math} B_{T} \mathopen{}\mathclose{ \left\lbrack R, w \right\rbrack } \end{math} in the first image and use
\eqref{front:projection-mixed} for the two highest source terms.

\emph{Size of the reference velocity.} For \begin{math} Y = \ell y \end{math},
\begin{math} y \in I = \mathopen{}\mathclose{ \left\lparen 1/2, 2 \right\rparen } \end{math}, we claim
\begin{equation}
  \label{front:reference-datum}
  \mathopen{}\mathclose{ \left\lvert \alpha_{*} \right\rvert } \leq h P \mathopen{}\mathclose{ \left\lparen
    L_{h} \right\rparen }, \qquad
  \mathopen{}\mathclose{ \left\lVert \frac{b_{ *, i } \mathopen{}\mathclose{ \left\lparen \ell\, \cdot
    \right\rparen } - \alpha_{*} q_{\rho}
  \mathopen{}\mathclose{ \left\lparen \ell\, \cdot \right\rparen } }{\ell}
  \right\rVert }_{ H^{3} \mathopen{}\mathclose{ \left\lparen I \right\rparen } }
  \leq \sqrt{h}\,P \mathopen{}\mathclose{ \left\lparen L_{\ell} \right\rparen }, \qquad 0 < \ell \lesssim \rho.
\end{equation}
Below \begin{math} c \rho \end{math} Lemma~\ref{refpatch:calibration} gives
\begin{equation*}
  \mathopen{}\mathclose{ \left\lparen - \Delta + \mathopen{}\mathclose{ \left\lparen h/\mu \right\rparen }
    \partial_{x} \right\rparen } e_{h} = 3h \mu
    \psi_{x}, \qquad
  \mathopen{}\mathclose{ \left\lVert e_{h} \right\rVert }_{ C^{ 2, \alpha } } \leq C_{\alpha} h.
\end{equation*}
After flattening the free arc we apply interior Schauder estimates on balls of radius \begin{math} c \ell
\end{math} to the tangential difference quotients.
We obtain \begin{math} \mathopen{}\mathclose{ \left\lvert D^{j} e_{h}
\right\rvert } \leq Ch \ell^{ 2 - j } P \mathopen{}\mathclose{ \left\lparen L_{\ell} \right\rparen }
\end{math} for \begin{math}
2 \leq j \leq 4 \end{math}.
The scaled \begin{math}H^{4}\end{math} bound for the graph in
Lemma~\ref{spectral:contact} then bounds its centered speed in scaled \begin{math}H^{3}\end{math} by
\begin{math} h \ell P \mathopen{}\mathclose{ \left\lparen L_{\ell} \right\rparen } \end{math}.
On an exterior
comparison graph
the ring terms satisfy the same estimate by Lemma~\ref{prelim:cauchy}(i).

The remote shells contribute \begin{math} \mathopen{}\mathclose{ \left\lparen h/\rho \right\rparen } P
\mathopen{}\mathclose{ \left\lparen L_{h}
\right\rparen } \end{math}
by \eqref{ssr:knownjet}.
For \begin{math} \ell \sim \rho \end{math} the bound is
\begin{math} hP \mathopen{}\mathclose{ \left\lparen L \right\rparen } \end{math} by Lemma~\ref{ref:annulus}. Since
\begin{math} \rho \sim \sqrt{h} \end{math}, we get \eqref{front:reference-datum}.

\smallskip
For a strip along \begin{math} Y = 0 \end{math} at distance \begin{math} \geq c \rho \end{math}
having height \begin{math} B \leq Ch^{ 3/4 } L_{h}^{N} \end{math}, in particular the lower gap,
reflection and shell summation give
\begin{equation}
  \label{ssr:film}
  \ell^{j} \mathopen{}\mathclose{ \left\lvert \nabla^{j} \mathopen{}\mathclose{ \left\lbrace V_{W}
    \mathopen{}\mathclose{ \left\lparen P \right\rparen } - V_{W}
  \mathopen{}\mathclose{ \left\lparen P_{\mathrm{front}} \right\rparen } \right\rbrace } \right\rvert }
  \leq C_{j} \ell \frac{B^{2}}{\rho^{2}} L_{h}^{ N_{j} }, \qquad j \leq 3,
\end{equation}
with \begin{math} B^{2}/\rho^{2} \lesssim \sqrt{h} L_{h}^{N} \end{math} (and the same logarithmic
losses for one time derivative via weak transport). Also, setting
\begin{math} Y = \rho e^{ - u } \end{math} leads to, for every fixed
\begin{math} n \geq 0 \end{math},
\begin{equation}
  \label{ssr:radial}
  \rho^{ 2 \varepsilon } \int_{0}^{\rho}
  Y^{ 1 - 2 \varepsilon } \Lambda \mathopen{}\mathclose{ \left\lparen Y \right\rparen }^{ 2n }\,dY
  \leq C_{ n, \varepsilon } \rho^{2} L^{ 2n }.
\end{equation}

\emph{One application of the linearized operator.} For a direction
\begin{math} d_{i} = v_{i}/Q_{i} \end{math} with common value \begin{math}\alpha_{d}\end{math}
on \begin{math} Y = 0 \end{math}, suppose that
\begin{equation*}
  \mathopen{}\mathclose{ \left\lvert \alpha_{d} \right\rvert } \leq M \rho P
    \mathopen{}\mathclose{ \left\lparen L \right\rparen }, \qquad
  \mathopen{}\mathclose{ \left\lVert \frac{d_{i} \mathopen{}\mathclose{ \left\lparen \ell\, \cdot
    \right\rparen } - \alpha_{d} q_{\rho}
  \mathopen{}\mathclose{ \left\lparen \ell\, \cdot \right\rparen } }{\ell}
  \right\rVert }_{ H^{k} \mathopen{}\mathclose{ \left\lparen I \right\rparen } } \leq M P
    \mathopen{}\mathclose{ \left\lparen L_{\ell} \right\rparen }.
\end{equation*}
By \eqref{front:reference-datum}, \begin{math}b_{*}\end{math} satisfies these with
\begin{math} k = 3 \end{math} and \begin{math} M = \sigma \end{math}; by \eqref{mat:upper-local},
\eqref{turn:V}, and the bound on \begin{math} Y = 0 \end{math} in Lemma~\ref{lem:exteriorfront},
\begin{math}w_{i}/Q_{i}\end{math} satisfies them with \begin{math} k = 2 \end{math} and
\begin{math} M = 1 \end{math}.
We apply
\begin{math} \partial_{X} + \partial_{ X^{\prime} } \end{math} before summing the shells to retain
the cancellation under a common translation.

\smallskip
On separated shells \begin{math} S > 4 \ell \end{math} and \begin{math} S < \ell/4 \end{math},
subtracting the value on \begin{math} Y = 0 \end{math} and applying Lemma~\ref{prelim:shells}(i)
bounds the centered output by \begin{math} CM \ell P \mathopen{}\mathclose{ \left\lparen L_{\ell}
\right\rparen } \end{math} and the
contribution on \begin{math} Y = 0 \end{math} by
\begin{math} CM \rho P \mathopen{}\mathclose{ \left\lparen L \right\rparen } \end{math}.
For a common
horizontal translation
\begin{math}\alpha_{d}\end{math}, translating source and target together annihilates the planar
contribution below \begin{math}\rho\end{math}, while the simultaneous ring derivative
\eqref{ref:kernel-parameter} preserves the singular order with an
\begin{math} O \mathopen{}\mathclose{ \left\lparen h \right\rparen } \end{math} factor, and sources above the
cutoff for the horizontal
displacement (\begin{math} S \gtrsim \rho \end{math}) sum to
\begin{math} O \mathopen{}\mathclose{ \left\lparen M \rho P \mathopen{}\mathclose{ \left\lparen L
\right\rparen } \right\rparen } \end{math} on
\begin{math} Y = 0 \end{math} and
\begin{math} O \mathopen{}\mathclose{ \left\lparen M \ell P \mathopen{}\mathclose{ \left\lparen L
\right\rparen } \right\rparen } \end{math} after
centering. Finally, for
the second application of \begin{math}A\end{math}, a direction localized to radius
\begin{math} C \rho \end{math} has total displaced area
\begin{math} O \mathopen{}\mathclose{ \left\lparen M \rho^{2} P \mathopen{}\mathclose{ \left\lparen L
\right\rparen } \right\rparen } \end{math}, inducing velocity
\begin{math} O \mathopen{}\mathclose{ \left\lparen M \rho^{2} P \mathopen{}\mathclose{ \left\lparen L
\right\rparen } /D \right\rparen } \end{math} at distance
\begin{math} D > 2C \rho \end{math}; summing the resulting normal component over these shells
implies \begin{math} CM \rho P \mathopen{}\mathclose{ \left\lparen L \right\rparen } \end{math} on
\begin{math} Y = 0 \end{math} and
\begin{math} CM \ell P \mathopen{}\mathclose{ \left\lparen L \right\rparen } \end{math} after subtracting the
value at the center.

\emph{Two applications and the return to the main arc.} Both applications must be made in a single
chart.
We start with the reference velocity on its own upper graph.
Subtract the horizontal
velocity at \begin{math} Y = 0 \end{math}, extend the two remaining components across the overlap
by a cutoff and restore the same translation in each projection.

The centered extension has \begin{math}H^{3}_{\mathrm{sc}}\end{math} norm at most
\begin{math} r_{c} P \mathopen{}\mathclose{ \left\lparen L_{c} \right\rparen } \end{math} by
\eqref{front:reference-datum} on both
arcs, \eqref{turn:V}, Lemma~\ref{front:joined} and the separated shell estimates.
In the turn its
difference from the exact centered graph equation satisfies the same bound.
We include it in the
incoming data of \eqref{mat:turn-input}.

Take \begin{math} r = r_{c} \end{math}.
In each centered chart the norm of \begin{math}g/r\end{math} in
\begin{math}H^{4}_{\mathrm{sc}}\end{math} and those of
\begin{math} w/r, R/r \end{math} in \begin{math}H^{3}_{\mathrm{sc}}\end{math} are bounded by \begin{math}
P \mathopen{}\mathclose{ \left\lparen L_{c} \right\rparen } \end{math}.
By \eqref{front:joined-operator-bounds}
we can estimate \begin{math} Aw/r, AR/r \end{math} in \begin{math}H^{2}_{\mathrm{sc}}\end{math}.
We use
\eqref{front:projection-jet} for
\begin{math} B_{T} \mathopen{}\mathclose{ \left\lbrack w, w \right\rbrack } /r \end{math} and \begin{math}
B_{T} \mathopen{}\mathclose{ \left\lbrack R,
w \right\rbrack } /r \end{math} in \begin{math}H^{2}_{\mathrm{sc}}\end{math}.
The additional terms in
\eqref{front:projection-mixed} are bounded in \begin{math}H^{1}_{\mathrm{sc}}\end{math}.
These are the
norms needed for the third state and the highest reference sources.

At a join we need the current relative to the moving section.
Equations \eqref{turn:V} and
\eqref{fd:chain} give the same bounds for \begin{math}g_{\tau}/r\end{math} in
\begin{math}H^{3}_{\mathrm{sc}}\end{math} and for \begin{math}w_{\tau}/r\end{math} in
\begin{math}H^{2}_{\mathrm{sc}}\end{math}.
Here we use \eqref{ref:front-parameter-height}, \eqref{refpatch:slow},
\eqref{head:parameter-identity} and \eqref{ref:kernel-parameter} for the explicit parameter derivatives.
Differentiating with respect to the wall position annihilates the planar kernel and gains a factor
\begin{math}h\end{math} in the ring remainder.
By \eqref{mat:turn-clock} the cutoffs and scales cost
\begin{math} P \mathopen{}\mathclose{ \left\lparen L_{c} \right\rparen } \end{math} upon differentiation.
Since the section moves
at speed at most \begin{math} rP \mathopen{}\mathclose{ \left\lparen L_{c} \right\rparen } \end{math}, its
contribution in
\eqref{front:projection-current} is bounded by \begin{math} r^{2} P \mathopen{}\mathclose{ \left\lparen
L_{c} \right\rparen } \end{math}.

For the slope trace we use \begin{math} H^{1} \hookrightarrow C^{0} \end{math} and multiply by \begin{math}
\sqrt{m \mathopen{}\mathclose{ \left\lparen Y \right\rparen } \mathopen{}\mathclose{ \left\lvert U -
Y_{b}^{\prime} \right\rvert } } \end{math} at
\begin{math} Y \sim r \end{math}.
This gives \begin{math} C \rho^{\varepsilon} r^{ 1 - \varepsilon } P
\mathopen{}\mathclose{ \left\lparen L_{c} \right\rparen } \end{math}, as required in \eqref{mat:turn-input}.
For the
endpoint displacement we divide the current correction by the
relative speed.
Since \begin{math} \mathopen{}\mathclose{ \left\lvert U - y_{0}^{\prime} \right\rvert } \gtrsim rL_{c}
\end{math} by \eqref{angular:strip} and
\eqref{mat:turn-clock}, the resulting term in \eqref{front:primitive}
is at most \begin{math} rP \mathopen{}\mathclose{ \left\lparen L_{c} \right\rparen } \end{math}.

A localized change of graph state has layer \begin{math} r^{2} P \mathopen{}\mathclose{ \left\lparen L_{c}
\right\rparen }
\end{math} and first height
moment \begin{math} r^{3} P \mathopen{}\mathclose{ \left\lparen L_{c} \right\rparen } \end{math}. Its
separated velocity is
therefore included in the
estimates below.

\emph{Contribution away from the turn.}
Take a centered datum on the turn of size \begin{math} rP \mathopen{}\mathclose{ \left\lparen L_{c}
\right\rparen } \end{math}.
The layer has
measure at most \begin{math} Cr^{2}P \mathopen{}\mathclose{ \left\lparen L_{c} \right\rparen } \end{math}.
Its value at the wall
and its centered
contribution at \begin{math} \ell\gg r \end{math} are both \begin{math} O
\mathopen{}\mathclose{ \left\lparen rP \mathopen{}\mathclose{ \left\lparen
L_{c} \right\rparen } \right\rparen } \end{math}.

Apply the operator once more.
For \begin{math} S \gtrsim \ell \end{math} the kernel bound \begin{math}C/S\end{math}
gives \begin{math} CrP \mathopen{}\mathclose{ \left\lparen L_{c} \right\rparen } \end{math} per shell.
There are at most
\begin{math}CL_{c}\end{math} such shells.
For \begin{math} S\ll \ell \end{math} we gain \begin{math}S/\ell\end{math} and can sum directly.
At comparable
scales we use \eqref{front:joined-operator-bounds}.
We obtain the same
bound \begin{math} CrP \mathopen{}\mathclose{ \left\lparen L_{c} \right\rparen } \end{math}, with a possibly
larger polynomial.
Below \begin{math}cr\end{math},
centering gives \begin{math} O \mathopen{}\mathclose{ \left\lparen YP \mathopen{}\mathclose{ \left\lparen
L_{c} \right\rparen } \right\rparen } \end{math}.

For the slope we therefore sum \begin{math} r^{2} \ell^{ -2 \varepsilon } \end{math} above \begin{math}r\end{math}
and \begin{math} \ell^{ 2 - 2 \varepsilon } \end{math} below \begin{math}r\end{math}, apart from the common weight
and a polynomial in \begin{math}L_{c}\end{math}.
In fact,
\begin{align*}
  &\rho^{ 2 \varepsilon }
  \mathopen{}\mathclose{ \left\lbrack \sum_{ \ell \geq r } \ell^{ 2 - 2 \varepsilon }
    \mathopen{}\mathclose{ \left\lparen r/\ell \right\rparen }^{2}
  + \sum_{ \ell < r } \ell^{ 2 - 2 \varepsilon } \right\rbrack } \\
  &\quad \leq C \rho^{ 2 \varepsilon }r^{ 2 - 2 \varepsilon }
  \sum_{ j\geq0 } \mathopen{}\mathclose{ \left\lparen 2^{ -2j \varepsilon } + 2^{ -j
    \mathopen{}\mathclose{ \left\lparen 2 - 2 \varepsilon
    \right\rparen } } \right\rparen }
  \leq C_{\varepsilon} \rho^{ 2 \varepsilon }r^{ 2 - 2 \varepsilon }.
\end{align*}
The area flux across \begin{math} Y = \rho \end{math} is at most \begin{math} C \rho rP
\mathopen{}\mathclose{ \left\lparen L_{c}
\right\rparen } \end{math}.
By \eqref{mat:turn-small}, given \begin{math}p\end{math} we can make these microscopic
errors \begin{math} O \mathopen{}\mathclose{ \left\lparen h^{p} \right\rparen } \end{math} by taking
\begin{math}N_{\mathrm{gap}}\end{math} sufficiently large.

For the remaining upper shells we apply \eqref{front:joined-operator-bounds} with
\begin{math} k = 3 \end{math} and then \begin{math} k = 2 \end{math} and
\begin{math} M = \sigma \end{math}, using the wall and separated bounds before each application.
The centered displacement on a shell has scaled size
\begin{math} M \ell P \mathopen{}\mathclose{ \left\lparen L_{\ell} \right\rparen } \end{math} and its scalar
shift is at most
\begin{math} M \rho P \mathopen{}\mathclose{ \left\lparen L \right\rparen } \end{math}, so \eqref{ssr:radial} gives
\begin{math} CM \rho P_{1} \mathopen{}\mathclose{ \left\lparen L \right\rparen } \end{math}, which proves
\eqref{front:reference-iterates}.
At \begin{math} Y = \rho \end{math}, multiplication by
\begin{math} Q \mathopen{}\mathclose{ \left\lparen \rho \right\rparen } \sim \rho L \end{math} gives area current
\begin{math} O \mathopen{}\mathclose{ \left\lparen h^{ 3/2 } P_{1} \mathopen{}\mathclose{ \left\lparen L
\right\rparen } \right\rparen } \end{math}. At
main-arc targets of
radius \begin{math} D > 2C \rho \end{math} the local source, of displaced area
\begin{math} O \mathopen{}\mathclose{ \left\lparen M \rho^{2} P \mathopen{}\mathclose{ \left\lparen L
\right\rparen } \right\rparen } \end{math} and height
\begin{math} O \mathopen{}\mathclose{ \left\lparen \rho \right\rparen } \end{math}, induces velocity
\begin{math} O \mathopen{}\mathclose{ \left\lparen M \rho^{3} P \mathopen{}\mathclose{ \left\lparen L
\right\rparen } /D^{2} \right\rparen } \end{math}
by odd reflection
(the thin lower branch being absorbed by \eqref{mat:turn-small}), and summing over smaller,
comparable and larger shells as above gives the same bound for the second application, up to a
factor \begin{math} 1 + \log \mathopen{}\mathclose{ \left\lparen D/\rho \right\rparen } \end{math}.
Converting to area density and
integrating with \begin{math} ds \sim dD/ \mathopen{}\mathclose{ \left\lparen DL_{D} \right\rparen }
\end{math} gives squared norm at
most \begin{math} CM^{2} \rho^{4} P \mathopen{}\mathclose{ \left\lparen L \right\rparen } \end{math}, that
is, the return
\begin{math} h^{ 3/2 } P \mathopen{}\mathclose{ \left\lparen L \right\rparen } \end{math}, since \begin{math}
M = \sqrt{h} \end{math}
and \begin{math} \rho \sim \sqrt{h} \end{math}.
\end{proof}

\subsubsection{Dependence on the ring geometry}
We have kept \begin{math}h\end{math} fixed.
To account for its variation we differentiate the
kernel, the reference arc and the charts before multiplying by \begin{math}h^{\prime}/h\end{math}.

By \eqref{ref:kernel-parameter} and Lemma~\ref{refpatch:kernel}, \begin{math} D_{h} = h
\mathopen{}\mathclose{ \left\lbrace
c_{0} G - c_{1} \mathopen{}\mathclose{ \left\lparen x - x^{\prime} \right\rparen } G_{x} \right\rbrace } +
\mathcal{E}_{h} \end{math}.
Transferring derivatives and summing as in Subsection~\ref{mht:section} we gain
\begin{math} h \ell \end{math} on each shell and \begin{math} hY^{2} V^{2}/r_{c} \end{math} for
\begin{math} Y < r_{c}/2 \end{math}. Thus
\begin{equation}
  \label{mht:metricbound}
  \mathcal{M}_{h} \leq C_{\varepsilon} h \mathopen{}\mathclose{ \left\lparen \mathcal{E} +
    \mathcal{E}_{\mathrm{ends}} \right\rparen },
\end{equation}
where \begin{math}\mathcal{E}\end{math} denotes the sum of the direction and geometry terms on
the right of \eqref{mht:rawglobal}, applied to \eqref{mht:ringrows}.

\begin{lemma}\label{lem:parameter-derivatives}
To localize a front source we multiply its slope component by \begin{math}\chi_{\rho}\end{math} and retain its
scalar component.
Put \begin{math} \dot{\mathcal{N}} = h\partial_{h} \mathcal{N}_{h} \end{math} at fixed input, including the
dependence of
the chosen rates and charts on \begin{math}h\end{math}.
With
\begin{math} R_{\mathrm{par}} = \mathopen{}\mathclose{ \left\lparen h^{\prime}/h \right\rparen }
\dot{\mathcal{N}} \mathopen{}\mathclose{ \left\lparen \phi
\right\rparen } \end{math}, we have on the regular arcs, in
the notation of Lemma~\ref{lem:spatialsources},
\begin{equation*}
  \mathopen{}\mathclose{ \left\lVert R_{\mathrm{par}} \right\rVert }_{ 1, I } +
    \mathopen{}\mathclose{ \left\lVert A R_{\mathrm{par}} \right\rVert }_{ 0, I }
  + \mathopen{}\mathclose{ \left\lVert \mathopen{}\mathclose{ \left\lparen h^{\prime}/h \right\rparen } D
    \dot{\mathcal{N}} \mathopen{}\mathclose{ \left\lparen \phi
    \right\rparen } \mathopen{}\mathclose{ \left\lbrack w \right\rbrack } \right\rVert }_{ 0, I }
  \leq P \mathopen{}\mathclose{ \left\lparen L \right\rparen } \mathopen{}\mathclose{ \left\lparen h^{ 3/2 } +
    \sqrt{h}\, Z \right\rparen }.
\end{equation*}
In the localized front norm the same three terms are bounded by \begin{math} hP \mathopen{}\mathclose{ \left\lparen L
\right\rparen } \end{math}.
\end{lemma}

\begin{proof}
We first differentiate at fixed physical projection.
Write \begin{math} g = g_{*} + u \end{math}, and
denote by \begin{math} \mathcal{V}_{h}^{ \mathopen{}\mathclose{ \left\lbrack 1 \right\rbrack } } \end{math}
the derivative
\begin{math}h\partial_{h}\end{math} at
fixed graph, including the frame coefficients.
In this calculation
\begin{math} \mathcal{N} \mathopen{}\mathclose{ \left\lparen u \right\rparen } = \mathcal{V}_{h}
\mathopen{}\mathclose{ \left\lparen g \right\rparen } -
\mathcal{V}_{h} \mathopen{}\mathclose{ \left\lparen g_{*} \right\rparen } \end{math}.
We obtain
\begin{equation}\label{head:parameter-identity}
\begin{aligned}
  \dot{\mathcal{N}} \mathopen{}\mathclose{ \left\lparen u \right\rparen }
  & = \mathcal{V}_{h}^{ \mathopen{}\mathclose{ \left\lbrack 1 \right\rbrack } }
    \mathopen{}\mathclose{ \left\lparen g \right\rparen } -
    \mathcal{V}_{h}^{\mathopen{}\mathclose{ \left\lbrack
1 \right\rbrack } } \mathopen{}\mathclose{ \left\lparen g_{*} \right\rparen }
  + \int_{0}^{1} D^{2} \mathcal{V}_{h} \mathopen{}\mathclose{ \left\lparen g_{*} + tu \right\rparen }
    \mathopen{}\mathclose{ \left\lbrack \dot{g}_{*}, u
\right\rbrack } \, dt, \\
  D \dot{\mathcal{N}} \mathopen{}\mathclose{ \left\lparen u \right\rparen }
    \mathopen{}\mathclose{ \left\lbrack w \right\rbrack }
  & = D \mathcal{V}_{h}^{ \mathopen{}\mathclose{ \left\lbrack 1 \right\rbrack } }
    \mathopen{}\mathclose{ \left\lparen g \right\rparen } \mathopen{}\mathclose{ \left\lbrack w
    \right\rbrack } +
D^{2} \mathcal{V}_{h} \mathopen{}\mathclose{ \left\lparen g \right\rparen }
\mathopen{}\mathclose{ \left\lbrack \dot{g}_{*}, w \right\rbrack }.
\end{aligned}
\end{equation}
For the second identity differentiate \begin{math} D \mathcal{V}_{h} \mathopen{}\mathclose{ \left\lparen g
\right\rparen }
\end{math} directly.
The kernel in \begin{math} \mathcal{V}_{h}^{ \mathopen{}\mathclose{ \left\lbrack 1 \right\rbrack } }
\end{math} has the bounds of
\eqref{angular-kernel:split}--\eqref{angular-kernel:principal}
with a factor \begin{math} hP \mathopen{}\mathclose{ \left\lparen L \right\rparen } \end{math}, since the
planar singularity is independent
of \begin{math}h\end{math} and the canonical change has differentiated difference
\begin{math} O \mathopen{}\mathclose{ \left\lparen h \mathopen{}\mathclose{ \left\lvert X - X^{\prime}
\right\rvert } \right\rparen } \end{math}.
The frame
derivatives have size \begin{math} hP \mathopen{}\mathclose{ \left\lparen L \right\rparen } \end{math} by
\eqref{refpatch:slow}.
In the extension at outflow we use the fixed
variable \begin{math} y = - X - d_{*} \end{math}.
The derivative there is
\begin{math} \dot{\bar{g}}_{+} + E_{\mathrm{out}} \dot{u} \end{math}, with \begin{math} \dot{u} = 0 \end{math} in
these identities.
Thus both stationary heights belong to the first
direction of the mixed variation.
The matching of the first jets
persists on differentiation.
The same convention applies to the
closing part of the reference.

\emph{The mixed variation on a regular arc.} The estimate for \begin{math}AR_{\mathrm{par}}\end{math}
requires two tangential derivatives of the mixed potential.
Applying the two transfers in
\eqref{mht:expanded} separately would introduce
\begin{math} \mathopen{}\mathclose{ \left\lparen \beta_{f} \beta_{f}^{\prime} \right\rparen }^{\prime}
\end{math}, a third derivative
of the moving graph, whereas the uniform estimate on \begin{math} H, C, O \end{math} gives only
two.
We therefore differentiate the volume integral with source and target moving together. In
units divided by \begin{math}\ell\end{math} (potentials by \begin{math}\ell^{2}\end{math}),
with \begin{math}g\end{math} an intermediate graph and \begin{math} B, \xi \end{math} the
divided directions, we claim for the local velocity
\begin{equation}\label{head:scalevariation}
  \mathopen{}\mathclose{ \left\lVert D^{2} \mathcal{V}_{\mathrm{loc}} \mathopen{}\mathclose{ \left\lparen g
    \right\rparen } \mathopen{}\mathclose{ \left\lbrack B,
  \xi \right\rbrack } \right\rVert }_{ H^{ k - 1 } \mathopen{}\mathclose{ \left\lparen I \right\rparen } }
  \leq P \mathopen{}\mathclose{ \left\lparen L \right\rparen } \mathopen{}\mathclose{ \left\lVert B
    \right\rVert }_{ H^{2} \mathopen{}\mathclose{ \left\lparen I^{*} \right\rparen } }
  \mathopen{}\mathclose{ \left\lVert \xi \right\rVert }_{ H^{k} \mathopen{}\mathclose{ \left\lparen I^{*}
    \right\rparen } },
  \qquad k = 1, 2,
\end{equation}
where \begin{math} I \subset I^{*} \end{math} is compactly contained in
\begin{math}I^{*}\end{math} and \begin{math} \xi = u/\ell \end{math} (\begin{math} k = 2 \end{math})
or the divided direction of \begin{math}w\end{math} (\begin{math} k = 1 \end{math}). With
\begin{math} \Xi \mathopen{}\mathclose{ \left\lparen y, z \right\rparen } \end{math} the divided meridional
position and the local
source below the graph, set in the direct volume integral
\begin{equation*}
  t = y + s, \qquad z = g \mathopen{}\mathclose{ \left\lparen y + s \right\rparen } - d, \qquad d > 0, \qquad
  E = \Xi \mathopen{}\mathclose{ \left\lparen y, g \mathopen{}\mathclose{ \left\lparen y \right\rparen }
    \right\rparen } - \Xi \mathopen{}\mathclose{ \left\lparen y + s, g
    \mathopen{}\mathclose{ \left\lparen y + s \right\rparen } - d \right\rparen }.
\end{equation*}
The Jacobian has absolute value one.
For fixed \begin{math} \mathopen{}\mathclose{ \left\lparen s, d
\right\rparen } \end{math} replace
\begin{math}g\end{math} by \begin{math} g + \alpha B + \nu \xi \end{math} at both points. We
have \begin{math} \mathopen{}\mathclose{ \left\lvert E \right\rvert } \sim r =
\mathopen{}\mathclose{ \left\lvert s \right\rvert } + d \end{math},
and the derivatives of order \begin{math}j\end{math} in \begin{math}E\end{math} of a branch of
\eqref{refpatch:angularkernel} are bounded by \begin{math} P \mathopen{}\mathclose{ \left\lparen L
\right\rparen } \mathopen{}\mathclose{ \left\lparen 1
+ \mathopen{}\mathclose{ \left\lvert
\log r \right\rvert } \right\rparen } r^{ - j } \end{math} for \begin{math} 0 \leq j \leq 4 \end{math}.

By bilinearity take the norms of \begin{math} B, \xi \end{math} on the right equal to one. For
\begin{math} k = 2 \end{math} let \begin{math}E_{*}\end{math} denote \begin{math}E\end{math}
or one of its variations.
For example the mixed variation is \begin{math} \Xi_{ zz }
\mathopen{}\mathclose{ \left\lparen y, g
\mathopen{}\mathclose{ \left\lparen y \right\rparen } \right\rparen } B \mathopen{}\mathclose{ \left\lparen y
\right\rparen } \xi \mathopen{}\mathclose{ \left\lparen y \right\rparen } -
\Xi_{ zz } \mathopen{}\mathclose{ \left\lparen t, g \mathopen{}\mathclose{ \left\lparen t \right\rparen } - d
\right\rparen } B \mathopen{}\mathclose{ \left\lparen t \right\rparen } \xi
\mathopen{}\mathclose{ \left\lparen t \right\rparen } \end{math}.
Since \begin{math}H^{2}\end{math} functions have
\begin{math}1/2\end{math}-H\"older first derivatives, we have
\begin{equation*}
  \mathopen{}\mathclose{ \left\lVert E_{*} \right\rVert }_{\infty} \leq P \mathopen{}\mathclose{ \left\lparen
    L \right\rparen } r, \qquad
  \mathopen{}\mathclose{ \left\lVert \partial_{y} E_{*} \right\rVert }_{\infty} \leq P
    \mathopen{}\mathclose{ \left\lparen L \right\rparen } r^{ 1/2 }, \qquad
  \mathopen{}\mathclose{ \left\lVert \partial_{y}^{2} E_{*} \right\rVert }_{2} \leq P
    \mathopen{}\mathclose{ \left\lparen L \right\rparen }.
\end{equation*}
Each undifferentiated difference compensates one derivative of the kernel.
Two derivatives in
\begin{math}y\end{math} cost at most one power of \begin{math}r^{-1}\end{math}, whether they
fall on one difference or on two.

For \begin{math} k = 1 \end{math} we estimate the factor containing \begin{math}\xi\end{math} in
\begin{math}L^{2}_{y}\end{math}.
If no derivative falls on this factor we combine \begin{math}
\mathopen{}\mathclose{ \left\lVert \xi \mathopen{}\mathclose{ \left\lparen   \cdot + s \right\rparen } -
\xi \right\rVert }_{ L^{2}
\mathopen{}\mathclose{ \left\lparen I
\right\rparen } }   \leq \mathopen{}\mathclose{ \left\lvert s \right\rvert } \,
\mathopen{}\mathclose{ \left\lVert \xi^{\prime} \right\rVert }_{
L^{2} \mathopen{}\mathclose{ \left\lparen     I^{*} \right\rparen } } \end{math} with the Lipschitz bounds
for the other factors
in the product difference to obtain \begin{math} \mathopen{}\mathclose{ \left\lVert E_{*} \right\rVert }_{2} \leq P
\mathopen{}\mathclose{ \left\lparen L \right\rparen } r \end{math}.
Otherwise we use \begin{math}
\mathopen{}\mathclose{ \left\lVert \partial_{y}
E_{*} \right\rVert }_{2} \leq P \mathopen{}\mathclose{ \left\lparen L \right\rparen } \end{math}.
In both
cases the \begin{math}L^{2}_{y}\end{math} norm of the integrand is at most \begin{math} P
\mathopen{}\mathclose{ \left\lparen L
\right\rparen }
\mathopen{}\mathclose{ \left\lparen 1 + \mathopen{}\mathclose{ \left\lvert \log r \right\rvert }
\right\rparen } /r \end{math}.
Integration in
\begin{math}ds\,dd\end{math} and Minkowski's inequality give the claim for the direct term.

On \begin{math}H\end{math} the image is separated at chart scale and on \begin{math}C\end{math} by an inverse
power of \begin{math}L\end{math}.
For \begin{math}O\end{math} use the horizontal projection and write
\begin{math} z = Y/\ell \end{math}, \begin{math} \theta = H/\ell \end{math}.
The outgoing graph estimates in the proof
of Lemma~\ref{lem:spatialsources} give
\begin{equation*}
  g \sim \theta, \qquad
  \mathopen{}\mathclose{ \left\lVert g \right\rVert }_{H^{2}} \leq \theta P
    \mathopen{}\mathclose{ \left\lparen L \right\rparen }, \qquad
  1 + \mathopen{}\mathclose{ \left\lvert \log \theta \right\rvert } \leq P \mathopen{}\mathclose{ \left\lparen
    L \right\rparen }.
\end{equation*}
Fill the small lower gap as in Appendix~\ref{rev:release}.
The odd
extension of the strip is
\begin{equation*}
  \mathbf{1}_{ z < g \mathopen{}\mathclose{ \left\lparen t \right\rparen } } + \mathbf{1}_{ z < - g
    \mathopen{}\mathclose{ \left\lparen t \right\rparen }
    } - 2\mathbf{1}_{ z < 0 }.
\end{equation*}
For the last two terms we have
\begin{math} \mathopen{}\mathclose{ \left\lvert E \right\rvert } \gtrsim R = \theta +
\mathopen{}\mathclose{ \left\lvert s \right\rvert } + d \end{math}
and \begin{math} \mathopen{}\mathclose{ \left\lVert E_{y} \right\rVert }_{\infty} +
\mathopen{}\mathclose{ \left\lVert E_{ yy } \right\rVert }_{2}
  \leq P \mathopen{}\mathclose{ \left\lparen L \right\rparen } R \end{math}.
Thus we integrate at most
\begin{math} P \mathopen{}\mathclose{ \left\lparen L \right\rparen } \mathopen{}\mathclose{ \left\lparen 1 +
\mathopen{}\mathclose{ \left\lvert \log R \right\rvert }
\right\rparen } R^{-2} \end{math} in \begin{math}ds\,dd\end{math}. A slice at
\begin{math} \mathopen{}\mathclose{ \left\lvert s \right\rvert } + d = t \end{math} has length \begin{math} O
\mathopen{}\mathclose{ \left\lparen t
\right\rparen } \end{math}.
The integral is
therefore bounded by
\begin{equation*}
  CP \mathopen{}\mathclose{ \left\lparen L \right\rparen } \int_{0}^{C} \frac{t
    \mathopen{}\mathclose{ \left\lparen 1 + \mathopen{}\mathclose{ \left\lvert \log
    \mathopen{}\mathclose{ \left\lparen
    \theta + t \right\rparen } \right\rvert } \right\rparen } }
  {\mathopen{}\mathclose{ \left\lparen \theta + t \right\rparen }^{2}}\,dt
  \leq CP \mathopen{}\mathclose{ \left\lparen L \right\rparen } \mathopen{}\mathclose{ \left\lparen 1 +
    \mathopen{}\mathclose{ \left\lvert \log \theta \right\rvert } \right\rparen }^{2}.
\end{equation*}
These bounds are uniform under smoothing of the graph at fixed \begin{math}h\end{math}
and hence pass to the limit.

\emph{Restoring the area density.} At the joins we use a single enlarged projected chart, and at
outflow the continuation of Appendix~\ref{rev:release} matches
the first jet, so no truncated density is differentiated. With
\begin{math} Z_{0} = \mathcal{Y}_{G} + \mathcal{B}_{F} + h^{2} \end{math}, on a regular chart
\begin{equation*}
  \lVert \xi\rVert_{H^{k}} \leq P \lparen L \rparen Z_{0}/ \lparen \ell Q \rparen.
\end{equation*}
On the chart crossing \begin{math} Y = \rho \end{math} this bound follows from
\eqref{front:primitive} below \begin{math}\rho\end{math} and, for the
\begin{math}H^{2}\end{math} norm of \begin{math}\phi\end{math}, by differentiating
\begin{math} w = \int_{0}^{1} D \mathcal{N}_{h} \mathopen{}\mathclose{ \left\lparen s \phi \right\rparen }
\mathopen{}\mathclose{ \left\lbrack \phi
\right\rbrack } \,ds \end{math}
once as in Lemma~\ref{ledger:geometry}.
With \begin{math} B = \dot{g}_{*}/\ell \end{math}, the case \begin{math} k
  = 2 \end{math} gives
one derivative of the mixed term in \begin{math}\dot{\mathcal{N}}\end{math}, as needed to apply
\begin{math}A\end{math}.
For the variation along \begin{math}w\end{math} we take \begin{math} k = 1 \end{math}.

\emph{Separated sources.} The layers of \begin{math}u\end{math} and \begin{math}w\end{math}
have total mass at most \begin{math} P \mathopen{}\mathclose{ \left\lparen L \right\rparen } Z_{0}
\end{math}, by Cauchy--Schwarz on
the regular arcs and Lemma~\ref{front:wall} below \begin{math}\rho\end{math}, and the rows
\begin{equation*}
  \int_{ \mathrm{dist} \gtrsim \ell } \mathopen{}\mathclose{ \left\lvert \nabla^{2} G_{h} \right\rvert } \,dP^{\prime}
  + \int_{ \Gamma_{*}, \,\mathrm{dist} \gtrsim \ell } \mathopen{}\mathclose{ \left\lvert \nabla G_{h}
    \right\rvert } \,d
  \ell^{\prime}
  \leq P \mathopen{}\mathclose{ \left\lparen L \right\rparen },
\end{equation*}
obtained by summing on annuli, control the separated terms.

\emph{The first direction.} We estimate the derivative \begin{math}\dot{g}_{*}\end{math} of the stationary
height.
In a regular projection it has divided
\begin{math}H^{2}\end{math} norm at most \begin{math} hP \mathopen{}\mathclose{ \left\lparen L
\right\rparen } /Q \end{math},
with the height still in physical
units.
Indeed \eqref{refpatch:slow} gives this bound for the value,
upon undoing the area factor.
For the derivatives use the equation
at fixed projection as in \eqref{ref:local-equation}.
Its local
multiplier is comparable to \begin{math}Q\end{math}, with the multiplier divided by
\begin{math}Q\end{math} and its inverse bounded in scaled \begin{math}H^{2}\end{math} by \begin{math} P
\mathopen{}\mathclose{ \left\lparen L \right\rparen } \end{math}.
The differentiated scalar and separated terms have two divided
derivatives bounded by \begin{math} hP \mathopen{}\mathclose{ \left\lparen L \right\rparen } \end{math}. For
the moving source this follows
by integrating \begin{math} hP \mathopen{}\mathclose{ \left\lparen L \right\rparen } /Q \end{math} along the
arc, whose travel length is
\begin{math} O \mathopen{}\mathclose{ \left\lparen 1 + \log L \right\rparen } \end{math}, and using
\begin{math} \ell^{j} D^{ -j }
\leq P \mathopen{}\mathclose{ \left\lparen L \right\rparen } \end{math} off the
enlarged interval.
The extension term at the front was estimated in
the proof of \eqref{ref:front-parameter-height}.
The local layer
gains one derivative at a cost \begin{math} P \mathopen{}\mathclose{ \left\lparen L \right\rparen }
\end{math} after division by
\begin{math}Q\end{math},
since \begin{math} \ell/Q \leq P \mathopen{}\mathclose{ \left\lparen L \right\rparen } \end{math}.
Apply the
transfer first in
\begin{math}L^{2}\end{math},
then in \begin{math}H^{1}\end{math} on nested intervals, also to the explicit kernel
derivative after one volume integration by parts.
On \begin{math}O\end{math} use the
direct and reflected transfers of Lemma~\ref{prelim:cauchy}(i) as in
\eqref{release:stationaryjets}.
This gives \begin{math} hP \mathopen{}\mathclose{ \left\lparen L
\right\rparen } /Q \lesssim HP
\mathopen{}\mathclose{ \left\lparen L \right\rparen } \end{math}
without differentiating across the strip of height \begin{math}H\end{math}.

Thus the bounds on the regular charts are
\begin{equation*}
  \lVert \dot{g}_{*}\rVert_{H^{2}_{\mathrm{sc}}} \leq P \lparen L \rparen h/Q \leq \rho P_{1} \lparen L \rparen,
  \qquad \lVert \dot{g}_{*}/\ell\rVert_{H^{2}_{\mathrm{sc}}} \leq P \lparen L \rparen.
\end{equation*}
On the thin part the first bound is \begin{math} HP \mathopen{}\mathclose{ \left\lparen L \right\rparen }
\end{math} since the
vertical component vanishes on the
wall and the horizontal component multiplies a slope of size \begin{math} P
\mathopen{}\mathclose{ \left\lparen L \right\rparen }
H/\ell \end{math}.
Apply \eqref{head:scalevariation} with
\begin{math} B = \dot{g}_{*}/\ell \end{math}, for \begin{math} k = 2, 1 \end{math}.
Restoring \begin{math}
\ell Q \end{math} bounds
the local terms, before multiplication by \begin{math}h^{\prime}/h\end{math}, by \begin{math} P
\mathopen{}\mathclose{ \left\lparen L \right\rparen } Z_{0} \end{math}.
For separated sources the two annular integrals used above give
\begin{math} P \mathopen{}\mathclose{ \left\lparen L \right\rparen } \mathopen{}\mathclose{ \left\lparen
\rho/\ell \right\rparen } Z_{0} \end{math},
using the mass bound for the second
direction.
In particular we may allow \begin{math} P \mathopen{}\mathclose{ \left\lparen L \right\rparen }
Z_{0}/\rho \end{math} here.

\emph{The change of projection.}
So far we have differentiated at fixed height.
To do so at fixed area coordinate, write the change of
variables as \begin{math} v = P_{h} \mathopen{}\mathclose{ \left\lparen u \right\rparen } \end{math} and
set \begin{math}
\mathcal{N}^{ \# } \mathopen{}\mathclose{ \left\lparen v \right\rparen } = DP_{h}
\mathopen{}\mathclose{ \left\lparen u \right\rparen } \mathcal{N}
\mathopen{}\mathclose{ \left\lparen u \right\rparen } \end{math}, \begin{math} W = \dot{P}_{h} \circ
P_{h}^{-1} \end{math}.
Differentiating \begin{math} P_{h} \mathopen{}\mathclose{ \left\lparen u \right\rparen } = v \end{math} with
\begin{math}v\end{math} fixed gives \begin{math} DP_{h}\, \dot{u} = - W \mathopen{}\mathclose{ \left\lparen v
\right\rparen } \end{math}.
Using this in the two factors of \begin{math} \mathcal{N}^{ \# } \end{math} and recalling the symmetry of
\begin{math} D^{2} P_{h} \end{math}, we find
\begin{equation*}
  \dot{\mathcal{N}}^{ \# }\big\vert_{v} = DP_{h}\, \dot{\mathcal{N}}\big\vert_{u}
  + DW\, \mathcal{N}^{ \# } - D \mathcal{N}^{ \# } W.
\end{equation*}
In the last difference use the commutator calculation of
Lemma~\ref{lem:spatialsources} in reverse order.
In divided coordinates
the generator has the form \begin{math} F - dp \end{math} with \begin{math} F \mathopen{}\mathclose{ \left\lparen x, 0
\right\rparen } = 0 \end{math}, since the two
zero graphs correspond.
Its coefficients through two derivatives
are bounded by \begin{math} P \mathopen{}\mathclose{ \left\lparen L \right\rparen } \end{math} by the
preceding estimates and the bounds
on \begin{math} \dot{\rho}/\rho, \dot{r}_{J}/r_{J} \end{math} in Lemma~\ref{ref:sharp-parameter}.
One can take the projection fixed at the physical section. Near
the artificial joins differentiate in the common projection before
introducing the partition.

We detail the small factor in this commutator. Put
\begin{math} e = P \mathopen{}\mathclose{ \left\lparen L \right\rparen } Z_{0}/
\mathopen{}\mathclose{ \left\lparen \ell Q \right\rparen } \end{math}.
Locally \begin{math}W\end{math} has \begin{math}H^{1}\end{math} norm at most
\begin{math} P \mathopen{}\mathclose{ \left\lparen L \right\rparen } e \end{math}, and
\begin{math}B\end{math} for the internal
difference has \begin{math}H^{2}\end{math}
norm at most \begin{math} P \mathopen{}\mathclose{ \left\lparen L \right\rparen } e \end{math}, apart from
the separated terms already
estimated.
For the latter bound differentiate the velocity along
the graph as the gradient trace times the tangent.
In the derivative
of the trace subtract the transferred integrals on the two graphs.
The \begin{math}H^{2}\end{math} difference of the graphs bounds the difference of the transferred
tangent densities by \begin{math} O \mathopen{}\mathclose{ \left\lparen P \mathopen{}\mathclose{ \left\lparen
L \right\rparen } e \right\rparen } \end{math}
in \begin{math}L^{2}\end{math}.
It remains to compare the two Cauchy operators on the fixed transferred
density in \begin{math}H^{1}\end{math}.
Integrating the variation formula of
Lemma~\ref{lem:spatialsources} along the segment gives the same bound, with a third derivative only on the
reference graph.
Thus \begin{math}dB_{x}\end{math} has the required factor even when \begin{math} d
\mathopen{}\mathclose{ \left\lparen x, 0 \right\rparen } \ne0 \end{math}.
The commutator in \begin{math}H^{1}\end{math} and its variation along \begin{math}w\end{math} in
\begin{math}L^{2}\end{math}
cost at most \begin{math} P \mathopen{}\mathclose{ \left\lparen L \right\rparen }
\mathopen{}\mathclose{ \left\lparen e + e^{2}/\theta \right\rparen }
\end{math}, where \begin{math} \theta = H/\ell \end{math}
on \begin{math}O\end{math} and \begin{math}1\end{math} elsewhere.
Here \begin{math} e/\theta \leq P
\mathopen{}\mathclose{ \left\lparen L \right\rparen } Z_{0}/h \end{math}.
The chart transport in the displacement equation itself has the
same factor \begin{math}e\end{math} by \begin{math} W \mathopen{}\mathclose{ \left\lparen 0 \right\rparen }
= 0 \end{math}. If
it is left in the evolution,
its two commuted sources are obtained by using \begin{math}W\end{math} in place of
\begin{math}F_{X}\end{math} in Lemma~\ref{lem:spatialsources}, with the same cancellation.

\emph{Return from the front.} Subtract the common horizontal motion first. Below
\begin{math} c \rho \end{math} the extension of the
stationary correction is constant and the simultaneous planar
derivative vanishes.
The ring derivative is estimated by
\eqref{ref:kernel-parameter}.
On the adjoining annulus use
\eqref{ref:front-parameter-height} and its divided derivatives.
Thus on \begin{math} Y \sim \ell \lesssim \rho \end{math} the centered first direction
divided by \begin{math}\ell\end{math} is bounded in \begin{math}H^{3}\end{math} by \begin{math} P
\mathopen{}\mathclose{ \left\lparen L_{\ell} \right\rparen } \end{math}.
The same bound for the other direction follows from
\eqref{mat:upper-local} and the calculation of
\eqref{front:joined-operator-bounds}.
Apply the transfer in
\eqref{mht:expanded} to the mixed term, once more for its second
derivative, keeping the relative differences in \eqref{front:jointH}.
This uses at most three derivatives of each direction and four of
the graph.
It gives \begin{math} P \mathopen{}\mathclose{ \left\lparen L_{\ell} \right\rparen } \end{math} in
divided \begin{math}H^{2}\end{math} for the centered
\begin{math}\dot{\mathcal{N}}\end{math} and in divided \begin{math}H^{1}\end{math} for its image under
\begin{math}A\end{math} and its variation along \begin{math}w\end{math}.
The scalar costs \begin{math}
\rho P \mathopen{}\mathclose{ \left\lparen L \right\rparen } \end{math}
by the separated shell sum following \eqref{ssr:radial} with \begin{math} M = 1 \end{math}.
The chart terms obey the same bounds by the preceding identity.
In the turn we use \eqref{front:small-cut} with the centered directions.
By \eqref{mat:upper-local} and Lemma~\ref{front:joined} the rescaled graphs have four
derivatives in \begin{math}L^{2}\end{math} across the turn.
The highest derivative of
the displacement enters linearly.
At coincidence we retain the product of relative
differences in \eqref{mht:square}.
For \begin{math} \rho < Y < 5 \rho/4 \end{math} we put \begin{math}\chi_{\rho}\end{math} on
the highest derivative and apply \eqref{lsi:weakcomm} to the commutator.
The terms with three derivatives of the
moving graph have coefficient \begin{math} P \mathopen{}\mathclose{ \left\lparen L \right\rparen }
\mathcal{Y}_{G}/h = o
\mathopen{}\mathclose{ \left\lparen 1 \right\rparen } \end{math} and
can be absorbed.
Summing by
\eqref{ssr:radial} gives the claimed front estimate after multiplication
by \begin{math} \mathopen{}\mathclose{ \left\lvert h^{\prime} \right\rvert } /h \leq Ch \end{math}.

In particular the layer of \begin{math}\dot{\mathcal{N}}\end{math} from below \begin{math}\rho/2\end{math}
has mass at most \begin{math} P \mathopen{}\mathclose{ \left\lparen L \right\rparen } \rho^{2} \end{math},
including the restored scalar.
Its return in \begin{math} A \dot{\mathcal{N}} \end{math} costs \begin{math} P \mathopen{}\mathclose{ \left\lparen L
\right\rparen } \rho^{2} \end{math} by the
separated row estimate of Lemma~\ref{lem:spatialsources}.
Use the
joined \begin{math}H^{1}\end{math} bound on the overlap.
Multiplying the regular bounds
by \begin{math}Ch\end{math} gives the estimate on the regular arcs since \begin{math} h/\rho \sim
\sqrt{h} \end{math}.
\end{proof}

To apply the front energy inequality, collect the prescribed sources in the three equations. Write
\begin{math} H_{\phi} = \mathcal{R} \end{math} and \begin{math} H_{w} = A \mathcal{R} +
R_{\mathrm{par}} + \mathcal{C}_{\mathrm{ext}} \end{math}, and let \begin{math}H_{z}\end{math} be
the inhomogeneous terms of \eqref{head:z} apart from
\begin{math} DA \mathopen{}\mathclose{ \left\lbrack w \right\rbrack } w \end{math}, which we estimated in
\eqref{nsl:final}.

\begin{lemma}\label{lem:frontsources}
Under the preceding hypotheses we have
\begin{equation}
  \label{fd:sourcebudget}
  \sum_{ v = \phi, w, z } \mathopen{}\mathclose{ \left\lVert H_{v} \right\rVert }_{ \mathrm{front}, \chi_{\rho} }
  \leq ChL_{h}^{N} + \epsilon_{*} \mathopen{}\mathclose{ \left\lparen \mathfrak{D}^{ 1/2 } +
  \frac{\mathcal{Y}}{\rho \sqrt{L}} \right\rparen }
  + \frac{C_{J} L^{ - J }}{\rho} \mathopen{}\mathclose{ \left\lparen \mathcal{Y}_{G} \right\rparen }_{\mathrm{past}}.
\end{equation}
\end{lemma}
\begin{proof}
The highest order terms in \begin{math}H_{z}\end{math} due to the stationary defect
\begin{math}\mathcal{R}_{\mathrm{st}}\end{math} are \begin{math} A^{2} \mathcal{R}_{\mathrm{st}} \end{math}
and
\begin{math} DA \mathopen{}\mathclose{ \left\lbrack \mathcal{R}_{\mathrm{st}} \right\rbrack } w \end{math} by
Lemma~\ref{lem:stateequations}.
Both are bounded by \begin{math} ChP \mathopen{}\mathclose{ \left\lparen
L_{h} \right\rparen }
\end{math}. Indeed, \begin{math} \rho \sqrt{h} \sim h \end{math}, so we can apply Lemma~\ref{lem:refiter}
together with \eqref{ssr:knownjet}, \eqref{ssr:film} and \eqref{wake:returns}.
On the upper front we form
these expressions at fixed \begin{math}Y\end{math}.
By Lemma~\ref{lem:parameter-derivatives} the terms
in \begin{math}R_{\mathrm{par}}\end{math}, \begin{math}AR_{\mathrm{par}}\end{math} and \begin{math}
\mathopen{}\mathclose{ \left\lparen \partial_{\tau}^{\mathrm{exp}}A \right\rparen } w \end{math} coming
from \begin{math}h^{\prime}\partial_{h}\end{math} are bounded by \begin{math} hP \mathopen{}\mathclose{
\left\lparen L
\right\rparen } \end{math}
in the localized front norm.
We use \eqref{raw:phase-transport} for the common horizontal speed and
\eqref{front:clock} for the height cutoff.

We keep the scalar along \begin{math} Y = 0 \end{math} separate before rescaling.
Differentiating the
rescaling of the transition chart and its cutoff gives at most \begin{math} C \rho^{\varepsilon} r_{c}^{ 1
- \varepsilon } P \mathopen{}\mathclose{ \left\lparen L_{c} \right\rparen } \end{math} in the front source norm by
\eqref{mat:turn-clock} and \eqref{front:joined-operator-bounds}.
The metric derivative carries a factor
\begin{math}h\end{math} by \eqref{ref:kernel-parameter}.
By \eqref{head:phase-size} the constant
horizontal speed is a scalar of size \begin{math} hP \mathopen{}\mathclose{ \left\lparen L \right\rparen }
\end{math}. Since
\begin{math} DS = 0 \end{math} at fixed height, this bound persists in \eqref{raw:phase-transport}. For
the centered field we use \eqref{ssr:radial} and transfer derivatives twice on the joined curve as in
Lemma~\ref{lem:refiter}.
Polarizing \eqref{mht:expanded}, \eqref{mht:ellone}--\eqref{mht:elltwo},
\eqref{front:walltame} and \eqref{fd:collar} bounds the mixed terms.
The main arc and the spatial norm
give the terms in \eqref{fd:sourcebudget} containing \begin{math}\mathcal{Y}\end{math} and
\begin{math}\mathcal{Y}_{G}\end{math}.

For exterior transport use \eqref{fd:Lie-bound}, \begin{math} \mathcal{Z}_{ \chi_{\rho} } \leq
\mathfrak{D}^{ 1/2 } \end{math} (Lemma~\ref{lem:frontenergy}) and \begin{math} P \mathopen{}\mathclose{ \left\lparen L
\right\rparen } \delta_{\mathrm{ext}} = O \mathopen{}\mathclose{ \left\lparen
\sqrt{h}\,P_{1} \mathopen{}\mathclose{ \left\lparen L_{h} \right\rparen } \right\rparen } \end{math}. Taking
\begin{math}\tau_{0}\end{math}
large makes \begin{math}\epsilon_{*}\end{math} small and proves \eqref{fd:sourcebudget}.
\end{proof}

\subsubsection{The contribution of the front to the main arc}\label{proof:front-gain}
Of the two contributions to \begin{math}\mathcal{G}\end{math} in Proposition~\ref{lem:mainbound},
the trace costs a factor \begin{math}\sqrt{L}\end{math} more than the integral over the front.

\begin{proof}[Proof of Proposition~\ref{front:estimate}]
At \begin{math} Y = \rho \end{math} we only change the parameter by \eqref{front:fixed-height}. At
the upper exit we change projection by \eqref{front:projection-states} for the
slope and \eqref{front:projection-current} for the relative current. Lemma~\ref{lem:refiter}
bounds the extra terms by \begin{math}T_{\mu}\end{math} of Appendix~\ref{rev:front}.

Fix an interval \begin{math}I_{0}\end{math} of length at most one.
For any such interval
\begin{math} I \subset \mathopen{}\mathclose{ \left\lbrack \tau_{0}, \sup I_{0} \right\rbrack } \end{math},
the bound \begin{math}
\mathopen{}\mathclose{ \left\lvert a_{z} \right\rvert } \leq
L^{-1}\mathfrak{D}^{ 1/2 } \end{math}
in \eqref{front:linear-absorb} gives
\begin{equation*}
  \mathopen{}\mathclose{ \left\lVert \chi_{\rho} R_{z}/\sqrt{\Lambda} \right\rVert }_{ L^{2}
    \mathopen{}\mathclose{ \left\lparen I;\mathcal{P} \mathopen{}\mathclose{ \left\lparen s, 2
  \rho \right\rparen } \right\rparen } }
  \leq o \mathopen{}\mathclose{ \left\lparen 1 \right\rparen } \mathopen{}\mathclose{ \left\lVert
    \mathfrak{D}^{ 1/2 } \right\rVert }_{ L^{2}
    \mathopen{}\mathclose{ \left\lparen I \right\rparen } }
  + C \mathopen{}\mathclose{ \left\lVert B_{\mathrm{in}} \right\rVert }_{ L^{2}
    \mathopen{}\mathclose{ \left\lparen I \right\rparen } }.
\end{equation*}
In \begin{math}B_{\mathrm{in}}\end{math} we use \begin{math} \rho P \lparen L \rparen = O_{J} \lparen
L^{ -J } \rparen \end{math} for any
fixed \begin{math}J\end{math}.
We take \begin{math} m_{0}, \epsilon_{*} \end{math} small and then \begin{math}\tau_{0}\end{math} large. Inserting
\eqref{nsl:final}, \eqref{lsi:innerhead}, \eqref{mat:turn-input} and the scalar
estimate at the end of the proof of Lemma~\ref{lem:quadcut} in
\eqref{fd:sourcebudget}, we obtain
\begin{equation*}
  \int_{I} D \leq \epsilon_{0} \int_{I} \mathfrak{D} + C A_{I}^{2},
  \qquad \epsilon_{0} < c_{0}/4,
\end{equation*}
where \begin{math}A_{I}\end{math} is the sum of the incoming and endpoint data and the
\begin{math} L^{2} \mathopen{}\mathclose{ \left\lparen I \right\rparen } \end{math} norm of
\begin{equation*}
  hP \mathopen{}\mathclose{ \left\lparen L \right\rparen }
  + \frac{C \mathcal{Y}}{\rho \sqrt{L}} + T_{\mu}
  + \frac{C_{J} L^{ - J }}{\rho} \mathopen{}\mathclose{ \left\lparen \mathcal{Y}_{G} \right\rparen }_{\mathrm{past}}.
\end{equation*}
We keep the last term until we estimate spatial derivatives in
the proof of Proposition~\ref{prop:continuation}(i).

We must retain the same \begin{math}\epsilon_{0}\end{math} even when the weight
\begin{math} \omega = \omega_{F, I_{0}} \end{math} varies rapidly.
Choose \begin{math}c_{1}\end{math} in
Lemma~\ref{lem:frontenergy} so that
\begin{math} \omega^{\prime}E_{F}^{\mathrm{up}} \leq c_{0}\omega\mathfrak{D}/4 \end{math}.
Working backwards from \begin{math} \sup I_{0} \end{math}, take unit intervals \begin{math} I =
\mathopen{}\mathclose{ \left\lbrack a, b \right\rbrack } \end{math}, shortening
the last if necessary.
On every \begin{math} \mathopen{}\mathclose{ \left\lbrack s, b \right\rbrack } \subset
I \end{math} we may
keep the same \begin{math}A_{I}\end{math}.
The norms decrease on restriction and earlier intervals in the past supremum
acquire at least as much decay. Writing
\begin{math} \omega \lparen t \rparen = \omega \lparen a \rparen + \int_{a}^{t}\omega^{\prime} \lparen s \rparen
\,ds \end{math} and using the estimate
on \begin{math} \mathopen{}\mathclose{ \left\lbrack s, b \right\rbrack } \end{math} under the integral, we
obtain by Fubini and
\begin{math} \omega^{\prime} \geq 0 \end{math}
\begin{equation*}
  \int_{I}\omega D \leq \epsilon_{0}\int_{I}\omega\mathfrak{D}
  + C\omega \mathopen{}\mathclose{ \left\lparen b \right\rparen } A_{I}^{2}.
\end{equation*}
The same argument applies to a truncated interval.
Integrating the energy
inequality up to any point of \begin{math}I_{0}\end{math} now yields
\begin{equation*}
  \sup_{ I_{0} } E_{F}^{\mathrm{up}} + c^{\prime} \int_{ I_{0} } \mathfrak{D}
  \leq C \omega \mathopen{}\mathclose{ \left\lparen \tau_{0} \right\rparen } E_{F}
    \mathopen{}\mathclose{ \left\lparen \tau_{0} \right\rparen }
  + C \sum_{I} \omega \mathopen{}\mathclose{ \left\lparen \sup I \right\rparen } A_{I}^{2}.
\end{equation*}
As \begin{math} L \gg 1/T_{L} \end{math}, the square of the slow past envelope bounds the sum.
This proves
\eqref{front:time} with a gain of \begin{math} L^{ - 1/2 } \end{math} in the time norm.
Passing to
\begin{math} E_{F}^{ 1/2 } \end{math} costs only \begin{math} CT_{\mu} = O \mathopen{}\mathclose{ \left\lparen h^{2}
\right\rparen } \end{math} by \eqref{front:small-cut} and \eqref{mat:turn-small}.
The first estimate yields
\eqref{front:pointwise}.

We now estimate how much of a perturbation of size \begin{math}\mathcal{Y}\end{math} on the main arc
returns from the front. On the way to the front the source acquires a factor at most \begin{math} C/
\lparen \rho \sqrt{L} \rparen \end{math} by Lemma~\ref{lem:localizedreturn}, but \eqref{front:time} gives
a gain of \begin{math} L^{ -1/2 } \end{math} in the time norm.
On the way back we use Hardy's inequality,
\begin{math} \mathopen{}\mathclose{ \left\lvert v \mathopen{}\mathclose{ \left\lparen \rho \right\rparen }
\right\rvert } \leq C \rho \sqrt{L}
\mathopen{}\mathclose{ \left\lparen \mathopen{}\mathclose{ \left\lVert p_{v} \right\rVert } + T_{v} +
\sqrt{L} \mathopen{}\mathclose{ \left\lvert a_{v} \right\rvert }
\right\rparen } \end{math}, and the bound \begin{math} CL^{ - 1/2 } \mathopen{}\mathclose{ \left\lparen
\mathopen{}\mathclose{ \left\lVert Wv \right\rVert }_{2}   + \mathopen{}\mathclose{ \left\lVert v_{H}
\right\rVert }_{2} \right\rparen } \end{math} for the
trace of the
potential.
Together these give
\begin{equation*}
  \mathopen{}\mathclose{ \left\lVert E_{F}^{ 1/2 } \right\rVert }_{ L^{2} \mathopen{}\mathclose{ \left\lparen
    I \right\rparen } } \leq \frac{C \mathcal{Y}}{\rho
  L}, \qquad
  \mathopen{}\mathclose{ \left\lVert v \mathopen{}\mathclose{ \left\lparen \rho \right\rparen }
    \right\rVert }_{ L^{2} \mathopen{}\mathclose{ \left\lparen I \right\rparen } }
    \leq \frac{C
  \mathcal{Y}}{\sqrt{L}}, \qquad
  \mathopen{}\mathclose{ \left\lVert \partial_{s} K_{ H, F } v \right\rVert }_{ L^{2}
    \mathopen{}\mathclose{ \left\lparen I \times H \right\rparen } }
  \leq \frac{C \mathcal{Y}}{L}.
\end{equation*}
The different powers of the logarithm come from the trace, which costs \begin{math} \rho \sqrt{L}
\end{math}, and from \eqref{front:bulk}, which costs only \begin{math}\rho\end{math}.
The homogeneous
solution contributes at most \begin{math} C\mathcal{I}_{F} \mathopen{}\mathclose{ \left\lparen I
\right\rparen } \end{math} by
\eqref{front:initreturn}.
For the last source in \begin{math}A_{I}\end{math} the factor \begin{math}1/\rho\end{math} cancels as
above, leaving at most \begin{math} C_{J}L^{ -J } \lparen
\mathcal{Y}_{G}\rparen_{\mathrm{past}} \end{math}.
This proves \eqref{front:out}.
\end{proof}

The estimates \eqref{head:primary} and \eqref{front:out} now relate the two sides of \begin{math} Y = \rho
\end{math}.
In the proof of Proposition~\ref{prop:continuation}\textup{(i)} we use \eqref{head:static} to
absorb the term containing \begin{math} L^{ -J } \end{math}.

\section{The wake, the scales and the initial patch}\label{sec:completion}

Once a particle crosses the outflow section it still affects the motion of the rings.
We follow it into
the wake to estimate its contribution to \eqref{wake:fit}.
Combined with the boundary estimates, this
gives the integrable bound on \begin{math} \tfrac{3}{4} hv - \lambda \end{math} needed for the radius law
\eqref{wake:radius}.
To complete the proof of Theorem~\ref{thm:main} we construct the initial patch and
verify Proposition~\ref{prop:continuation} for this one patch on every finite interval.

\subsection{Transport in the wake and the laws for the scales}\label{wake:section}\label{w84:section}

In estimating the velocity induced by the wake we must keep track of the radius of the ring at the time of
each crossing.

\begin{figure}[htbp]
\centering
\noindent\includegraphics[pagebox=cropbox]{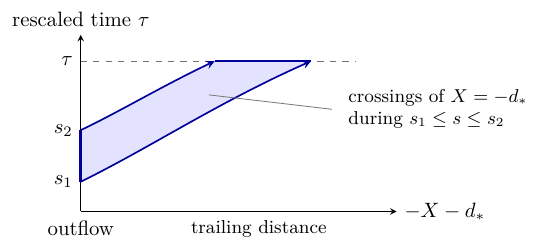}\par
\caption{Trajectories in the wake.
The shaded region corresponds to
crossings between \begin{math}s_{1}\end{math} and \begin{math}s_{2}\end{math}.
Formula~\eqref{wake:crossing-identity}
also integrates in the height at crossing.}\label{fig:wake-cohort}
\end{figure}

Let \begin{math} \Phi_{ \tau, s } \end{math} be the flow of \begin{math}V_{f}\end{math} and
\begin{math} I \mathopen{}\mathclose{ \left\lparen s \right\rparen } \end{math} the occupied interval on
\begin{math} X = - d_{*} \end{math}.
Label a particle by its time \begin{math}s\end{math} and
height \begin{math}Y\end{math} at crossing (Figure~\ref{fig:wake-cohort}).
Once return is
excluded,
\begin{equation*}
  \mathcal{W} \mathopen{}\mathclose{ \left\lparen \tau \right\rparen } = \Phi_{ \tau, s_{0} }
    \mathopen{}\mathclose{ \left\lparen \mathcal{W}
    \mathopen{}\mathclose{ \left\lparen s_{0} \right\rparen } \right\rparen }\ \cup \
  \mathopen{}\mathclose{ \left\lbrace \Phi_{ \tau, s } \mathopen{}\mathclose{ \left\lparen -d_{*}, Y \right\rparen }:s_{0} \leq s \leq \tau, \ Y \in I
    \mathopen{}\mathclose{ \left\lparen s \right\rparen } \right\rbrace }.
\end{equation*}

Put \begin{math} d = \mathopen{}\mathclose{ \left\lparen 1 - \mu \right\rparen } /h \end{math}.
Per unit
azimuthal angle, the volume
element and frame velocity are
\begin{align}
  r\,dr\,dz & = m\,dX\,dY, \qquad m = R \delta^{2},
  \qquad m^{\prime}/m = - \beta, \quad \beta = 2 \lambda - hv, \label{wake:measure}\\
  V_{\mathrm{fr}}^{X} & = - v \mathopen{}\mathclose{ \left\lparen 1 + hX \right\rparen } + \lambda X,
  \qquad V_{\mathrm{fr}}^{Y} = \lambda Y,
  \qquad h^{\prime}/h = - \lambda - hv.\label{wake:frame}
\end{align}
At the section \begin{math} d = d_{*} + O \mathopen{}\mathclose{ \left\lparen h \right\rparen } \end{math},
both the height and the
area flux \begin{math}J\end{math} are \begin{math} O \mathopen{}\mathclose{ \left\lparen h \right\rparen }
\end{math}.
Thus the
volume \begin{math}V_{B}\end{math} of the upper body per unit angle satisfies
\begin{math} - dV_{B}/d \tau = mJ \end{math} and
\begin{math} - dV_{B}/dt = RmJ = R^{2} \delta^{2} J \end{math}.

Fix the inner motion, rates, initial wake and trace \begin{math} f_{\mathrm{out}}
\mathopen{}\mathclose{ \left\lparen s, Y
\right\rparen } = f \mathopen{}\mathclose{ \left\lparen - d_{*} +, Y, s \right\rparen } \end{math}. Given
\begin{math}W\end{math}, follow
\begin{math} V \mathopen{}\mathclose{ \left\lbrack W \right\rbrack } = V_{\mathrm{fr}} + U
\mathopen{}\mathclose{ \left\lbrack
\widetilde{S}
\right\rbrack } + U \mathopen{}\mathclose{ \left\lbrack \eta_{B} \phi_{\mathrm{in}} \right\rbrack } + W
\end{math} backwards. Take
\begin{math}f_{\mathrm{out}}\end{math} on reaching the section, or the initial value on reaching
\begin{math}s_{0}\end{math}.
This defines \begin{math} f_{w} \mathopen{}\mathclose{ \left\lbrack W
\right\rbrack } \end{math} almost
everywhere.
Removing the continuation already included in
\begin{math} V \mathopen{}\mathclose{ \left\lbrack W \right\rbrack } \end{math} gives
\begin{equation}
  \label{glue:wake-map}
  W = \mathcal{T} \mathopen{}\mathclose{ \left\lparen W \right\rparen }, \qquad
  \mathcal{T} \mathopen{}\mathclose{ \left\lparen W \right\rparen } = U\!\mathopen{}\mathclose{ \left\lbrack
    \mathbf{1}_{ X < - d_{*} }
  \mathopen{}\mathclose{ \left\lparen f_{w} \mathopen{}\mathclose{ \left\lbrack W \right\rbrack } -
    \widetilde{S} - \eta_{B} \phi_{\mathrm{in}}
    \right\rparen } \right\rbrack },
\end{equation}
an identity along each solution of Lemma~\ref{selection:flow}.
We use it to estimate
\begin{math}W\end{math}.
The moments below involve the full wake \begin{math}f_{w}\end{math}.

Fix the additive constant in the rescaled time by
\begin{math} \tau \mathopen{}\mathclose{ \left\lparen 0 \right\rparen } = \tau_{0} = h_{0}^{-1} \end{math}.
Here \begin{math} L = \log \mathopen{}\mathclose{ \left\lparen e/h \right\rparen } \end{math} and
\begin{math} \delta_{0} R_{0}^{ 3/4 } = 1 \end{math}.
On the interval under consideration assume
\begin{math} v_{0} \leq v \leq v_{1} \end{math}, \begin{math} 0 \leq \lambda \leq Ch \end{math}
and \begin{math} \mathopen{}\mathclose{ \left\lvert \log \mathopen{}\mathclose{ \left\lparen \delta R^{ 3/4 }
\right\rparen } \right\rvert } \leq \eta \leq
\log 2 \end{math}. Then, uniformly in \begin{math}\eta\end{math},
\begin{equation*}
  h \sim \mathopen{}\mathclose{ \left\lparen 1 + \tau \right\rparen }^{-1}, \qquad R \sim h^{ - 4/7 }, \qquad
  \delta \sim h^{ 3/7 }, \qquad m \sim h^{ 2/7 }.
\end{equation*}
Initially we continue the upper edge by the stationary graph in a fixed collar, keep the positive
lower gap and close the patch smoothly in \begin{math} Y > 0 \end{math} at bounded distance
\begin{math}d\end{math} and height \begin{math} O \mathopen{}\mathclose{ \left\lparen h_{0} \right\rparen }
\end{math}.
This gives
area \begin{math} O \mathopen{}\mathclose{ \left\lparen h_{0} \right\rparen } \end{math} and first height moment
\begin{math} O \mathopen{}\mathclose{ \left\lparen h_{0}^{2} \right\rparen } \end{math} for the initial tail. By
\eqref{release:stationaryjets}, \begin{math} \mathopen{}\mathclose{ \left\lVert g_{ xx }
\mathopen{}\mathclose{ \left\lparen \tau_{0} \right\rparen }
\right\rVert }_{
L^{2} } \leq h_{0} P \mathopen{}\mathclose{ \left\lparen L_{0} \right\rparen } \end{math} in the collar,
\begin{math} L_{0} = \log \mathopen{}\mathclose{ \left\lparen e/h_{0} \right\rparen } \end{math}.
Conservation of volume gives
\begin{equation}
  \label{wake:volume}
  \int_{ z > 0 } q\,r\,dr\,dz = m_{0} \int f \mathopen{}\mathclose{ \left\lparen \tau_{0} \right\rparen }
    \,dX\,dY \leq C m_{0} \leq C
  h_{0}^{ 2/7 }.
\end{equation}

\subsubsection{Wake energy and transport}
We must show that no particle returns through the section.
At the same time
we estimate the area at each distance behind the ring and use conservation of
energy to improve the bound on \begin{math}E_{w}\end{math}.

\begin{lemma}\label{lem:wakeinventory}
Assume the initial data and scale bounds preceding \eqref{wake:volume},
\begin{math} E_{w} \leq e_{0} \end{math} and the provisional geometry of
Subsection~\ref{sec:bootstrap-summary}.
In particular the adjoining strip
has height \begin{math} O \mathopen{}\mathclose{ \left\lparen h \right\rparen } \end{math}, the body is close
in area to the planar lobe and
the absolute flux at the section is \begin{math} O \mathopen{}\mathclose{ \left\lparen h \right\rparen }
\end{math} by the height and velocity
bounds, before determining its sign. Choose
\begin{math} \kappa_{\mathrm{w}} > 0 \end{math} small, \begin{math}d_{*}\end{math} large,
\begin{math}e_{0}\end{math} small, and \begin{math}\tau_{0}\end{math} sufficiently large. Then
the outflow at \begin{math} X = - d_{*} \end{math} is strictly one-way, the cone
\begin{math} Y \leq \kappa_{\mathrm{w}} d \end{math} is forward-invariant, and the wake area
\begin{math}A_{D}\end{math} and first height moment \begin{math}M_{D}\end{math} on
\begin{math} B_{D} \mathopen{}\mathclose{ \left\lparen \tau \right\rparen } =
\mathopen{}\mathclose{ \left\lbrace D \leq d < 2D \right\rbrace }
\end{math} satisfy, for
\begin{math} D \leq c \mathopen{}\mathclose{ \left\lparen 1 + \tau \right\rparen } \end{math},
\begin{equation}
  \label{wake:inventory}
  \begin{aligned}
  m \mathopen{}\mathclose{ \left\lparen \tau \right\rparen } A_{D} \mathopen{}\mathclose{ \left\lparen \tau
    \right\rparen } & \leq m_{0} A_{D}^{0}
    \mathopen{}\mathclose{ \left\lparen \tau \right\rparen }
  + \int_{ s_{D} }^{\tau} m \mathopen{}\mathclose{ \left\lparen s \right\rparen } J
    \mathopen{}\mathclose{ \left\lparen s \right\rparen } \,ds, \\
  A_{D} \mathopen{}\mathclose{ \left\lparen \tau \right\rparen } & \leq ChD, \qquad M_{D}
    \mathopen{}\mathclose{ \left\lparen \tau \right\rparen } \leq C
    \kappa_{\mathrm{w}}
  hD^{2},
  \end{aligned}
\end{equation}
where \begin{math} s_{D} = \max \mathopen{}\mathclose{ \left\lbrace \tau_{0}, \tau - CD \right\rbrace }
\end{math} and \begin{math} A_{D}^{0}
\mathopen{}\mathclose{ \left\lparen \tau \right\rparen } = \int f_{w} \mathopen{}\mathclose{ \left\lparen
\tau_{0}, Q \right\rparen } \mathbf{1}_{ B_{D}
\mathopen{}\mathclose{ \left\lparen \tau \right\rparen }
} \mathopen{}\mathclose{ \left\lparen Z^{W}_{ \tau, \tau_{0} } \mathopen{}\mathclose{ \left\lparen Q
\right\rparen } \right\rparen } \,dQ \end{math}.
Globally, the wake
satisfies
\begin{equation}
  \label{wake:old}
  \int Y f_{w} \leq \frac{C m_{0} \delta_{0}}{m \delta} \leq C h^{ - 5/7 },
  \qquad
  \int \mu Y f_{w} \leq \frac{C R_{0} m_{0} \delta_{0}}{Rm \delta} \leq C h^{ - 1/7 },
\end{equation}
and its energy satisfies
\begin{equation}
  \label{wake:energy}
  0 \leq E_{w} \leq \mathcal{K}_{ h_{0} } \mathopen{}\mathclose{ \left\lparen f
    \mathopen{}\mathclose{ \left\lparen \tau_{0} \right\rparen } \right\rparen } - R^{3}
  \delta^{4} \mathcal{K}_{h} \mathopen{}\mathclose{ \left\lparen f_{B} \right\rparen }
  \leq C \eta + o_{ h_{0} \to 0 } \mathopen{}\mathclose{ \left\lparen 1 \right\rparen },
\end{equation}
which is strictly below \begin{math}e_{0}/2\end{math} for \begin{math}\eta\end{math} and
\begin{math}h_{0}\end{math} taken small enough.
\end{lemma}

\begin{proof}
\emph{Step 1. One-way outflow and cone invariance.} We first estimate the wake-induced velocity in
the rear region: whenever \begin{math} 0 \leq f_{w} \leq 1 \end{math} is supported in
\begin{math} r \leq R \end{math} with \begin{math} R \geq 1 \end{math} and
\begin{math} E_{w} \leq 1 \end{math},
\begin{equation}
  \label{wake:kineticbound}
  \frac{\mathopen{}\mathclose{ \left\lvert u_{w} \right\rvert } }{R \delta} \leq C E_{w}^{ 1/4 }.
\end{equation}
This is a local elliptic estimate.
On a meridional disk of radius
\begin{math} \ell \leq r/2 \end{math} the velocity has squared \begin{math}L^{2}\end{math} norm
at most \begin{math}CE_{w}/r\end{math} and
\begin{math} \mathopen{}\mathclose{ \left\lvert \omega \right\rvert } \leq Cr \end{math}, so \begin{math}
\mathopen{}\mathclose{ \left\lvert
u_{w} \right\rvert } \leq C \mathopen{}\mathclose{ \left\lparen E_{w}^{ 1/2 } r^{ - 1/2 } \ell^{-1} + r \ell
\right\rparen } \leq
CE_{w}^{ 1/4 } r^{ 1/4 } \end{math} with \begin{math} \ell = E_{w}^{ 1/4 } r^{ - 3/4 } \end{math}
when \begin{math} r \geq CE_{w}^{ 1/7 } \end{math}; closer to the axis a three-dimensional ball of
radius \begin{math} CE_{w}^{ 1/7 } \end{math} gives
\begin{math} \mathopen{}\mathclose{ \left\lvert u_{w} \right\rvert } \leq CE_{w}^{ 2/7 } \end{math}. Since
\begin{math} r \leq R \end{math}, \begin{math} R \delta \sim R^{ 1/4 } \end{math} and
\begin{math} R \geq 1 \geq E_{w} \end{math}, this proves \eqref{wake:kineticbound}.

\smallskip
Let \begin{math} U_{c}, U_{s}, U_{w} \end{math} denote the velocities induced by the core, the
adjoining strip, and the wake in \begin{math} \mathopen{}\mathclose{ \left\lparen d, Y \right\rparen }
\end{math} coordinates. The
vertical core kernel has sign \begin{math} - \mathopen{}\mathclose{ \left\lparen r^{\prime} - r \cos \alpha
\right\rparen } \mathopen{}\mathclose{ \left\lparen
\mathopen{}\mathclose{ \left\lvert x - y_{+} \right\rvert }^{-3} - \mathopen{}\mathclose{ \left\lvert x -
y_{-} \right\rvert }^{-3} \right\rparen } \leq
0 \end{math}, with radial component \begin{math} O \mathopen{}\mathclose{ \left\lparen d^{-2} \right\rparen }
\end{math} and first
spatial derivatives \begin{math} O \mathopen{}\mathclose{ \left\lparen d^{-3} \right\rparen } \end{math} in
the scaled coordinates for
\begin{math} r < r^{\prime} \end{math}.
For the adjoining strip of height
\begin{math} a = Ch \end{math} we claim
\begin{equation}
  \label{wake:strip}
  \mathopen{}\mathclose{ \left\lvert U_{s}^{X} \right\rvert } + \mathopen{}\mathclose{ \left\lvert U_{s}^{x}
    \right\rvert } \leq Ca, \qquad
  \mathopen{}\mathclose{ \left\lvert U_{s}^{Y} \right\rvert } \leq C \min \mathopen{}\mathclose{ \left\lbrace
    a, a^{2}/Y \right\rbrace }.
\end{equation}
Here \begin{math} U_{s}^{x} = U_{s}^{X}/\mu \end{math}.
These are direct kernel integrations. For
a target in a fixed box containing the strip, the two Poisson kernels and the horizontal
derivative of the reflected logarithm satisfy
\begin{equation*}
  \int_{\mathbb{R}} \mathopen{}\mathclose{ \left\lvert G^{ \mathopen{}\mathclose{ \left\lparen x
    \right\rparen } }_{Y} \right\rvert } \,dx^{\prime} \leq 1, \qquad
  \int_{\mathbb{R}} \mathopen{}\mathclose{ \left\lvert G^{ \mathopen{}\mathclose{ \left\lparen x
    \right\rparen } }_{x} \right\rvert } \,dx^{\prime}
  = \frac{1}{\pi} \log \frac{Y + y}{\mathopen{}\mathclose{ \left\lvert Y - y \right\rvert } },
\end{equation*}
whose integral over \begin{math} 0 < y < a \end{math} is
\begin{math} O \mathopen{}\mathclose{ \left\lparen a \right\rparen } \end{math} for \begin{math} Y \leq 2a
\end{math} and
\begin{math} O \mathopen{}\mathclose{ \left\lparen a^{2}/Y \right\rparen } \end{math} otherwise; the metric
factors and the angular
remainder in \eqref{angular-kernel:split}--\eqref{angular-kernel:derivatives} are no worse.
Outside the box, with \begin{math} D^{2} = \mathopen{}\mathclose{ \left\lparen x - x^{\prime}
\right\rparen }^{2} + Y^{2} \gtrsim 1 \end{math}
and \begin{math} A = \sqrt{\mu}\,\mathopen{}\mathclose{ \left\lparen 1 + h^{2} D^{2}/\mu \right\rparen }^{ -
3/2 } \end{math},
differentiating \eqref{refpatch:angularkernel} gives
\begin{equation*}
  \frac{\mathopen{}\mathclose{ \left\lvert \partial_{Y} G_{h} \right\rvert } }{\mu} \leq \frac{Cy A}{\mu D^{2}}, \qquad
  \mathopen{}\mathclose{ \left\lvert \partial_{X} G_{h} \right\rvert } \leq \frac{CyY A}{D^{2}}
  \mathopen{}\mathclose{ \left\lparen \frac{1}{\mu D} + \frac{h}{\mu^{2}} \right\rparen },
\end{equation*}
which reduce to \begin{math}Cy/D^{2}\end{math} and \begin{math}CyY/D^{3}\end{math} since
\begin{math} A \leq C \mu^{2}/ \mathopen{}\mathclose{ \left\lparen hD \right\rparen }^{3} \end{math} for
\begin{math} \mu < 1/2 \end{math} and \begin{math} A \leq C \mathopen{}\mathclose{ \left\lparen 1 + hD
\right\rparen }^{-3} \end{math}
otherwise.
This proves \eqref{wake:strip}.
In these coordinates
\begin{equation*}
  d^{\prime} = v - U_{c}^{x} - U_{s}^{x} - U_{w}^{x} + \lambda d, \qquad
  Y^{\prime} = U_{c}^{Y} + U_{s}^{Y} + U_{w}^{Y} + \lambda Y.
\end{equation*}
Choose \begin{math}\kappa_{\mathrm{w}}\end{math} small, \begin{math}d_{*}\end{math} large,
\begin{math}e_{0}\end{math} small and \begin{math}\tau_{0}\end{math} large. Then
\eqref{wake:kineticbound} and \eqref{wake:strip} give
\begin{math} c \leq d^{\prime} \leq C \end{math}.
At \begin{math} X = - d_{*} \end{math} we have
\begin{math} X^{\prime} = - \mathopen{}\mathclose{ \left\lparen 1 - hd \right\rparen } d^{\prime} +
h^{\prime} d^{2}/2 < 0 \end{math}.
On \begin{math} Y = \kappa_{\mathrm{w}} d \end{math} the dilation terms in
\begin{math} Y^{\prime} - \kappa_{\mathrm{w}} d^{\prime} \end{math} cancel, and the same estimates
with \begin{math} U_{c}^{Y} \leq 0 \end{math} give
\begin{math} Y^{\prime} - \kappa_{\mathrm{w}} d^{\prime} < 0 \end{math}.

\emph{Step 2.
Shell bounds, global moments, and wake energy.} By \eqref{wake:measure} the flow
\begin{math} Z^{W}_{ \tau, s } \end{math} of \begin{math} V \mathopen{}\mathclose{ \left\lbrack W
\right\rbrack } \end{math} takes
\begin{math} m \mathopen{}\mathclose{ \left\lparen s \right\rparen } \,dX\,dY \end{math} to
\begin{math} m \mathopen{}\mathclose{ \left\lparen \tau \right\rparen } \,dX\,dY \end{math}.
Since the
crossing is transverse and
one-way, the coordinates \begin{math} \mathopen{}\mathclose{ \left\lparen s, Y \right\rparen } \end{math} at
the section have Jacobian
\begin{math} m \mathopen{}\mathclose{ \left\lparen s \right\rparen } \mathopen{}\mathclose{ \left\lbrack - V
\mathopen{}\mathclose{ \left\lbrack W \right\rbrack }^{X}
\mathopen{}\mathclose{ \left\lparen - d_{*}, Y, s \right\rparen } \right\rbrack } \end{math}.
Thus for every smooth \begin{math}k\end{math} of compact support in the wake,
\begin{equation}
  \label{wake:crossing-identity}
  \begin{aligned}
  m \mathopen{}\mathclose{ \left\lparen \tau \right\rparen } \int k f_{w} \mathopen{}\mathclose{ \left\lbrack
    W \right\rbrack } \mathopen{}\mathclose{ \left\lparen \tau \right\rparen }
  = {}&m \mathopen{}\mathclose{ \left\lparen s_{0} \right\rparen } \int f_{w}
    \mathopen{}\mathclose{ \left\lparen s_{0}, Q \right\rparen } \,k
    \mathopen{}\mathclose{ \left\lparen Z^{W}_{ \tau, s_{0} }
  \mathopen{}\mathclose{ \left\lparen Q \right\rparen } \right\rparen } \,dQ\\
  & + \int_{ s_{0} }^{\tau} m \mathopen{}\mathclose{ \left\lparen s \right\rparen } \int f_{\mathrm{out}}
    \mathopen{}\mathclose{ \left\lparen s, Y
    \right\rparen } \,\mathopen{}\mathclose{ \left\lbrack - V
  \mathopen{}\mathclose{ \left\lbrack W \right\rbrack }^{X} \mathopen{}\mathclose{ \left\lparen - d_{*}, Y, s
    \right\rparen } \right\rbrack } \\[-2pt]
  &\hspace{32mm}{} \times k \mathopen{}\mathclose{ \left\lparen Z^{W}_{ \tau, s }
    \mathopen{}\mathclose{ \left\lparen - d_{*}, Y \right\rparen }
    \right\rparen } \,dY\,ds.
  \end{aligned}
\end{equation}
For \begin{math} D \leq c \mathopen{}\mathclose{ \left\lparen 1 + \tau \right\rparen } \end{math} the bounds on
\begin{math}d^{\prime}\end{math} put the crossing time of each arriving particle from the
outflow in \begin{math} \mathopen{}\mathclose{ \left\lbrack s_{D}, \tau \right\rbrack } \end{math}. Taking
\begin{math} k = \mathbf{1}_{ B_{D} \mathopen{}\mathclose{ \left\lparen \tau \right\rparen } } \end{math} by
approximation produces the
first inequality in \eqref{wake:inventory}, including the initial-wake term.
\begin{math}m\end{math} and \begin{math}h\end{math} are comparable to their current values, as
they are at \begin{math}\tau_{0}\end{math} if initial wake particles reach the shell on
\begin{math} \mathopen{}\mathclose{ \left\lbrack s_{D}, \tau \right\rbrack } \end{math}.
The second
inequality follows from
\begin{math} J \mathopen{}\mathclose{ \left\lparen s \right\rparen } \leq Ch
\mathopen{}\mathclose{ \left\lparen s \right\rparen } \end{math} and
\begin{math} Y \leq 2
\kappa_{\mathrm{w}} D \end{math}.
The global bounds \eqref{wake:old} follow from the axial moment estimates
\begin{math} \int z\,d \nu \leq \int z\,d \nu_{0} \end{math}~\cite[Theorem~1.1]{CJ},
\cite[Proposition~3.1]{GMT} and
\begin{math} \int rz\,d \nu \leq \int \Phi\,d \nu_{0} \end{math}~\cite[Proposition~3.2]{CFQ}. Here
\begin{math} d \nu = m f\,dX\,dY \end{math} and \begin{math} \Phi \mathopen{}\mathclose{ \left\lparen r, z
\right\rparen } =
\int_{0}^{z} \sqrt{r^{2} + s^{2}}\,ds \geq rz \end{math}.

We recall the signs of both identities with our convention for curl.
Write \begin{math} U=u^r,\ V=u^z \end{math} and integrate over \begin{math} r, z > 0 \end{math}.
For a test
\begin{math}\varphi\end{math} vanishing on \begin{math} z = 0 \end{math}, put \begin{math} a=\varphi_r,\ b=\varphi_z \end{math}.
Since \begin{math} d\nu = qr\,dr\,dz \end{math}, transport gives
\begin{align*}
  \frac{d}{dt} \int\varphi\,d\nu
  & = \int \lparen aU + bV \rparen \lparen V_{r} - U_{z} \rparen \,dr\,dz\\
  & = - \frac{1}{2}\int_{0}^{\infty} b \lparen 0, z \rparen V \lparen 0, z \rparen^{2}\,dz\\
  &\quad + \int\big\{ \lparen b_{r} - b/r \rparen U^{2} - b_{r} V^{2}
  + \lparen b_{z} - a_{r} + a/r \rparen UV\big\}\,dr\,dz.
\end{align*}
In the integration by parts use \begin{math} U_{r} + V_{z} = - U/r \end{math}, \begin{math} a_{z} = b_{r} \end{math},
\begin{math} U \mathopen{}\mathclose{ \left\lparen 0, z \right\rparen } = 0 \end{math} and \begin{math} V
\mathopen{}\mathclose{ \left\lparen r, 0
\right\rparen } = a \mathopen{}\mathclose{ \left\lparen r, 0 \right\rparen } = 0 \end{math}.
For the two tests here one
can first cut off at infinity and at the axis.
The velocity is smooth
near the axis on every finite interval and decays as \begin{math} O \mathopen{}\mathclose{ \left\lparen
\mathopen{}\mathclose{ \left\lvert
\mathopen{}\mathclose{ \left\lparen r, z \right\rparen } \right\rvert }^{-3} \right\rparen } \end{math}
at infinity by compact support and cancellation of the angular
vorticity integral.
For \begin{math} \varphi = z \end{math} the last integrand is
\begin{math} - U^{2}/r \end{math}.
For \begin{math} \varphi = \Phi \end{math} it is
\begin{equation*}
  - \frac{ \mathopen{}\mathclose{ \left\lparen zU - rV \right\rparen }^{2}}{r \sqrt{r^{2} + z^{2}}}.
\end{equation*}
The axis term is nonpositive in both cases.
Restrict the resulting
bounds to the wake and divide by \begin{math} m \delta \end{math} and \begin{math} Rm \delta \end{math},
respectively, to obtain \eqref{wake:old}.
\smallskip
For any \begin{math} 0 \leq g \leq 1 \end{math} supported in the rear, Lemma~\ref{refpatch:kernel} and
\cite[Lemma~2.4, (2.11)]{ACJSW} applied to \begin{math} \mu^{ 3/2 } g \end{math} in \begin{math}
\mathopen{}\mathclose{ \left\lparen x, Y \right\rparen } \end{math} give
\begin{equation}
  \label{wake:localenergy}
  \mathcal{K}_{h} \mathopen{}\mathclose{ \left\lparen g \right\rparen } \leq C
    \mathopen{}\mathclose{ \left\lparen \int Yg\,dX\,dY \right\rparen }^{ 4/3 }.
\end{equation}
Positivity of the odd axisymmetric kernel~\cite[(2.14)]{CFQ} makes the energy cross term between
\begin{math}f_{B}\end{math} and \begin{math}f_{w}\end{math} nonnegative.
We compare \begin{math}
\mathcal{K}_{h} \mathopen{}\mathclose{ \left\lparen f_{B} \right\rparen } \end{math} with the planar energy
of \begin{math}S\end{math}. Lemma~\ref{refpatch:kernel} controls the ring correction.
For the planar difference,
\cite[Lemma~2.4, (2.12)]{ACJSW} with \begin{math} p = \infty \end{math} gives an error \begin{math} O
\mathopen{}\mathclose{ \left\lparen \mathopen{}\mathclose{ \left\lVert Y \mathopen{}\mathclose{ \left\lparen
f_{B} - S \right\rparen } \right\rVert }_{1}^{ 2/3 }
\right\rparen } \end{math} since the densities and first height moments are uniformly bounded. Energy
conservation (Lemma~\ref{selection:flow}) gives \eqref{wake:energy}.
\end{proof}

\subsubsection{The height of the wake and the velocity on the body}
For bounded \begin{math}d\end{math} the cone
\begin{math} Y \leq \kappa_{\mathrm{w}} d \end{math} is too wide to give a useful height moment.
We replace it near the section by a parabola. Set
\begin{equation*}
  H \mathopen{}\mathclose{ \left\lparen \tau, d \right\rparen } = \kappa_{\mathrm{w}} d\,q
    \mathopen{}\mathclose{ \left\lparen s \right\rparen }, \qquad s = A
  \sqrt{h}\,d/\kappa_{\mathrm{w}},
\end{equation*}
where \begin{math}q\end{math} is smooth and nondecreasing,
\begin{math} q \mathopen{}\mathclose{ \left\lparen s \right\rparen } = s \end{math} for \begin{math} s \leq
1/2 \end{math},
\begin{math} q \mathopen{}\mathclose{ \left\lparen s \right\rparen } = 1 \end{math} for \begin{math} s \geq 2
\end{math} and
\begin{math} q + sq^{\prime} \sim \min \mathopen{}\mathclose{ \left\lparen s, 1 \right\rparen } \end{math}.

\begin{lemma}\label{lem:wakeheight}
For \begin{math}A\end{math} and \begin{math}\tau_{0}\end{math} sufficiently large, the upper
wake remains below the graph \begin{math} Y = H \mathopen{}\mathclose{ \left\lparen \tau, d \right\rparen }
\end{math}.
In particular,
its height on any shell \begin{math} d \sim D \end{math} is bounded by
\begin{math} C \min \mathopen{}\mathclose{ \left\lparen \sqrt{h}\,D^{2}, D \right\rparen } \end{math}.

Under the hypotheses of Lemma~\ref{lem:wakeinventory}, let \begin{math} D_{*} = h^{ -1/2 } \end{math}.
The first
height moment \begin{math}M_{D}\end{math} of the wake on
\begin{math} B_{D} \mathopen{}\mathclose{ \left\lparen \tau \right\rparen } \end{math} obeys
\begin{equation}
  \label{wake:roofinventory}
  M_{D} \leq
  \begin{cases}
  C h^{ 3/2 } D^{3}, &d_{*}/2 \leq D \leq D_{*}, \\
  C hD^{2}, &D_{*} \leq D \leq c \mathopen{}\mathclose{ \left\lparen 1 + \tau \right\rparen },
  \end{cases}
\end{equation}
and the full wake satisfies
\begin{equation}
  \label{wake:returns}
  \int \frac{Yf_{w}}{\mathopen{}\mathclose{ \left\lparen 1 + d \right\rparen }^{2}} \leq ChL, \qquad
  \int \frac{Yf_{w}}{\mathopen{}\mathclose{ \left\lparen 1 + d \right\rparen }^{3}} \leq Ch^{ 3/2 } L.
\end{equation}
On any fixed body rectangle \begin{math}K\end{math} containing the origin and separated from the
outflow section, \begin{math} \Phi_{w} = \mathcal{G}_{h} f_{w} \end{math} and
\begin{math} b_{w} = \partial_{Y} \Phi_{w} \mathopen{}\mathclose{ \left\lparen 0, 0 \right\rparen } \end{math} satisfy
\begin{equation*}
  \mathopen{}\mathclose{ \left\lvert b_{w} \right\rvert } \leq ChL, \qquad
  \mathopen{}\mathclose{ \left\lVert \Phi_{w} - b_{w} Y \right\rVert }_{ C^{j}
    \mathopen{}\mathclose{ \left\lparen K \right\rparen } } \leq C_{ j, K } h^{ 3/2 } L
  \qquad\text{for each fixed } j \geq 0.
\end{equation*}
\end{lemma}
\begin{proof}
Both the initial tail and the incoming trace at \begin{math} X = - d_{*} \end{math} start strictly
below \begin{math}H\end{math}, since their heights at bounded trailing distance are
\begin{math} O \mathopen{}\mathclose{ \left\lparen h_{0} \right\rparen } \end{math} and \begin{math} O
\mathopen{}\mathclose{ \left\lparen h
\right\rparen } \end{math},
whereas \begin{math}H\end{math} is \begin{math} A \sqrt{h}\,d^{2} \end{math} there.
At a first
contact on the curved portion \begin{math} d = O \mathopen{}\mathclose{ \left\lparen h^{ - 1/2 }
\right\rparen } \end{math},
\eqref{wake:inventory} estimates the comparable-shell moment by
\begin{math} M \leq ChdH \end{math}. Lemma~\ref{refpatch:kernel} and \cite[Lemma~2.3,
(2.9)]{ACJSW} give \begin{math} \mathopen{}\mathclose{ \left\lVert \mathcal{G}_{h} g \right\rVert }_{\infty} \leq CM^{
2/3 } \end{math}, and rescaling on a disk of radius \begin{math} \ell = M^{ 1/3 } \end{math}
yields \begin{math} \mathopen{}\mathclose{ \left\lvert \nabla \mathcal{G}_{h} g \right\rvert } \leq CM^{ 1/3
} \end{math}.
Other recent shells contribute \begin{math}ChL\end{math}, while old shells contribute
\begin{math} Ch^{ 9/7 } \end{math} by \eqref{wake:old}, and since
\begin{math} U_{c}^{Y} \leq 0 \end{math},
\begin{equation*}
  \mathopen{}\mathclose{ \left\lparen Y - H \right\rparen }^{\prime} \leq - H_{d}
    \mathopen{}\mathclose{ \left\lparen v - U_{c}^{x} \right\rparen } + C
    \mathopen{}\mathclose{ \left\lparen 1 +
  \mathopen{}\mathclose{ \left\lvert H_{d} \right\rvert }
  \right\rparen } \mathopen{}\mathclose{ \left\lbrace \mathopen{}\mathclose{ \left\lparen hdH \right\rparen }^{
    1/3 } + hL \right\rbrace }
  + \tfrac{1}{2} \kappa_{\mathrm{w}} d\,s q^{\prime} \mathopen{}\mathclose{ \left\lparen s \right\rparen }
    \mathopen{}\mathclose{ \left\lparen hv -
    \lambda \right\rparen },
\end{equation*}
which is strictly negative for \begin{math}A\end{math} large because
\begin{math} \mathopen{}\mathclose{ \left\lparen hdH \right\rparen }^{ 1/3 }/H_{d} \leq CA^{ - 2/3 }
\end{math}.
This confirms
\eqref{intro:wake}.

We can now estimate the velocity in the body.
Multiplying \begin{math} A_{D} \leq ChD \end{math} by
\begin{math} C \min \mathopen{}\mathclose{ \left\lparen \sqrt{h}\,D^{2}, D \right\rparen } \end{math} leads to
\eqref{wake:roofinventory}, and summing below \begin{math}D_{*}\end{math}, above
\begin{math}D_{*}\end{math}, and on \begin{math} d \geq c/h \end{math} via \eqref{wake:old}
yields \eqref{wake:returns}.
The scalar bounds following \eqref{refpatch:angularkernel} yield
\begin{equation*}
  \mathopen{}\mathclose{ \left\lvert \nabla_{P}^{k}\!\mathopen{}\mathclose{ \left\lparen G_{h}
    \mathopen{}\mathclose{ \left\lparen P, P^{\prime} \right\rparen } /Y
    \right\rparen } \right\rvert } \leq
  C_{ k, K }\,\frac{Y^{\prime} \sqrt{\mu^{\prime}}}{D^{ 2 + k }}
  \mathopen{}\mathclose{ \left\lparen 1 + \frac{h^{2} D^{2}}{\mu^{\prime}} \right\rparen }^{ - 3/2 }, \qquad k \geq 0.
\end{equation*}
Evaluating at \begin{math}0\end{math} for \begin{math} k = 0 \end{math} and subtracting for
\begin{math} k \geq 1 \end{math} (using \eqref{wake:old} for \begin{math} D \geq c/h \end{math},
where the radial factor is \begin{math} \leq C \mu^{\prime} \end{math}) verifies the stated bounds
uniformly up to the axis on \begin{math}K\end{math}.
\end{proof}

\subsubsection{The body moments and the radius law}\label{sec:bodyrates}
We can now estimate the terms in \eqref{wake:fit}.
For the contribution
of the body we compute the leading terms on the planar lobe.
We first
bound the error in replacing one patch by the other.
Throughout the interval of the geometric estimates, the body lies in a fixed rectangle
\begin{math} - d_{*} < X < M \end{math}, \begin{math} 0 < Y < M \end{math}, and
\begin{equation}\label{body:area}
  \lVert f_{B} - S\rVert_{1} \leq hP \lparen L \rparen, \qquad S = \mathbf{1}_{D}.
\end{equation}
The regular arcs of the reference body lie in a fixed rectangle.
In the area charts the normal
displacement is bounded by \begin{math} C \mathopen{}\mathclose{ \left\lvert \phi \right\rvert } /Q \end{math}, with
\begin{math} Q \geq c \rho \sqrt{L} \end{math} on the regular part.
The one-dimensional
Sobolev bound there and \begin{math} \mathcal{Y}_{G} \leq h L^{-B_{G}} \end{math} give a
uniform bound for this displacement.
The two end charts stay in
fixed contact neighborhoods.
The lower edge and returning branch
are graphs between these charts and the section.
These pieces and
the cut at the section enclose the entire body, proving the support
assertion.

Integrate the reference displacement \begin{math} hP \mathopen{}\mathclose{ \left\lparen L \right\rparen } /Q
\end{math} of
Lemma~\ref{ref:sharp-parameter} in arclength, using
\eqref{ref:front-parameter-height}, \eqref{refpatch:frontgain} on the
front and \eqref{release:stationaryjets} at the section. Including
the change from \begin{math}x\end{math} to \begin{math}X\end{math} this costs \begin{math} hP
\mathopen{}\mathclose{ \left\lparen L \right\rparen } \end{math}.
The other regular strips contribute
\begin{math} \int_{ H \cup C \cup O } \mathopen{}\mathclose{ \left\lvert \phi \right\rvert } \,ds \leq P
\mathopen{}\mathclose{ \left\lparen L
\right\rparen } \mathcal{Y}_{G} \end{math}.
The disks have area \begin{math} O \mathopen{}\mathclose{ \left\lparen \rho^{2} \right\rparen } \end{math},
and the lower and returning gaps
outside the disks cost \begin{math} O \mathopen{}\mathclose{ \left\lparen h^{N_{\mathrm{gap}}} + h^{2}
\right\rparen } \end{math} by
Lemma~\ref{mat:rear-return}.
This proves the area estimate.

We need the rates themselves and their variation under a perturbation
of the body.
\begin{lemma}\label{lem:rates}
The modulation rates obey
\begin{equation}
  \label{wake:errors}
  v = c_{*} + e_{v}, \qquad \lambda/h = \tfrac{3}{4} c_{*} + e_{\lambda},
  \qquad \mathopen{}\mathclose{ \left\lvert e_{v} \right\rvert } + \mathopen{}\mathclose{ \left\lvert
    e_{\lambda} \right\rvert } \leq C
  \mathopen{}\mathclose{ \left\lbrace h^{\sigma} L^{C} + L^{ - B_{C} +
  C } \right\rbrace },
\end{equation}
for some \begin{math} \sigma > 0 \end{math}, uniformly up to first exit.
For a signed body
perturbation \begin{math} g = f_{B} - F_{h} \end{math} on the retained body, with
\begin{math} Z = \mathcal{Y}_{G} + \mathcal{B}_{F} \end{math}, the internal-field rate variations
satisfy \begin{math} \mathopen{}\mathclose{ \left\lvert \delta v \right\rvert } \leq P
\mathopen{}\mathclose{ \left\lparen L \right\rparen } Z + h^{2} P
\mathopen{}\mathclose{ \left\lparen L \right\rparen } \end{math} and \begin{math}
\mathopen{}\mathclose{ \left\lvert \delta \lambda \right\rvert } \leq hP
\mathopen{}\mathclose{ \left\lparen L \right\rparen } Z + h^{2} P \mathopen{}\mathclose{ \left\lparen L
\right\rparen } \end{math}.
\end{lemma}
\begin{proof}
We first estimate \begin{math}W_{Y}\end{math} and \begin{math} W_{ XY } \end{math} in \eqref{wake:fit}.
Near the section, writing
\begin{math} X = - d_{*} + \xi \end{math} on the body side, we have \begin{math} YV_{w}^{X} +
XV_{w}^{Y} = - d_{*} V_{w}^{Y} + YV_{w}^{X} + \xi V_{w}^{Y} \end{math}.
The first term has exactly
the order of the interaction in the equation for \begin{math}Y\end{math}.
Only the last two
terms gain a factor of height.

Let \begin{math} a_{\circ} = Ch \end{math} and \begin{math} H = C \sqrt{h} \end{math} bound the
adjacent body and wake heights, respectively.
Denote the two heights by
\begin{math} y, s \end{math} and the horizontal distances to the section by
\begin{math} u, v_{\circ} \geq 0 \end{math}.
Put \begin{math} d = u + v_{\circ} \end{math}. For
the planar kernel,
\begin{equation*}
  - G_{d} \mathopen{}\mathclose{ \left\lparen d, y, s \right\rparen } = \frac{d}{2 \pi}
  \mathopen{}\mathclose{ \left\lparen \frac{1}{d^{2} + \mathopen{}\mathclose{ \left\lparen y - s
    \right\rparen }^{2}} - \frac{1}{d^{2} + \mathopen{}\mathclose{ \left\lparen y
    + s \right\rparen }^{2}} \right\rparen }.
\end{equation*}
The change of variables \begin{math} \mathopen{}\mathclose{ \left\lparen u, v_{\circ} \right\rparen } \mapsto
\mathopen{}\mathclose{ \left\lparen u, d
\right\rparen } \end{math}
gives \begin{math} 0 < u < d \end{math}.
Integrating the difference gives
\begin{equation*}
  \int_{0}^{\infty}\!\!\int_{0}^{\infty} - G_{d} \mathopen{}\mathclose{ \left\lparen u + v_{\circ}, y, s
    \right\rparen } \,du\,dv_{\circ}
  = \tfrac{1}{2} \min \mathopen{}\mathclose{ \left\lparen y, s \right\rparen },
\end{equation*}
and hence a bound \begin{math} Ca_{\circ}^{2} H \end{math} after integration in
\begin{math} y, s \end{math}.
For the other two terms
\begin{math} 0 \leq \xi = u \leq d \end{math}.
On the adjacent strips \begin{math}d\end{math} is
bounded by a fixed constant \begin{math}C_{0}\end{math}.
We have
\begin{align*}
  \int_{0}^{ C_{0} } d^{2} \mathopen{}\mathclose{ \left\lvert G_{d} \right\rvert } \,dd & \leq Cys
    \mathopen{}\mathclose{ \left\lparen 1 + \mathopen{}\mathclose{ \left\lvert \log
  \mathopen{}\mathclose{ \left\lparen y + s \right\rparen } \right\rvert } \right\rparen }, \\
  \int_{0}^{ C_{0} } d \mathopen{}\mathclose{ \left\lvert G_{y} \right\rvert } \,dd & \leq C
    \mathopen{}\mathclose{ \left\lparen \mathopen{}\mathclose{ \left\lparen y + s
    \right\rparen } \log
  \frac{e}{y + s}
  + \mathopen{}\mathclose{ \left\lvert y - s \right\rvert } \log \frac{e}{\mathopen{}\mathclose{ \left\lvert y
    - s \right\rvert } } \right\rparen }.
\end{align*}
Indeed, in the first integral split at \begin{math} d = y + s \end{math}.
Below this value
\begin{math} d^{2} \mathopen{}\mathclose{ \left\lvert G_{d} \right\rvert } \leq Cys\,d/
\mathopen{}\mathclose{ \left\lparen y + s \right\rparen }^{2} \end{math},
and above it \begin{math} d^{2} \mathopen{}\mathclose{ \left\lvert G_{d} \right\rvert } \leq Cys/d \end{math}.
For the
second integral differentiate the two logarithms separately.
Multiplying the second bound by
\begin{math}y\end{math} and integrating both bounds for
\begin{math} 0 < y < a_{\circ} \end{math}, \begin{math} 0 < s < H \end{math} gives
\begin{math} Ca_{\circ}^{2} H^{2} L \end{math}.
The prefactor and angular remainder in
\eqref{angular-kernel:split} cost \begin{math} ChG^{ \mathopen{}\mathclose{ \left\lparen x \right\rparen } }
\end{math} and
\begin{math} Ch^{2} L \end{math}, hence at most \begin{math} Ca_{\circ}^{2} H \end{math} as well.
In particular the adjoining terms in both \begin{math}W_{Y}\end{math} and
\begin{math} W_{ XY } \end{math} are \begin{math} O \mathopen{}\mathclose{ \left\lparen h^{ 5/2 }
\right\rparen } \end{math}.

For separated pairs use \eqref{wake:returns}.
At the section \begin{math} \mathcal{J}
\mathopen{}\mathclose{ \left\lparen Y
\right\rparen } = O \mathopen{}\mathclose{ \left\lparen h^{2} \right\rparen } \end{math} and the affine part
of the crossing speed is
\begin{math} \mathopen{}\mathclose{ \left\lparen 1 - hd_{*} \right\rparen } v + d_{*} \lambda \end{math}. Its
coefficients in the two
moment equations are therefore \begin{math} O \mathopen{}\mathclose{ \left\lparen h^{2} \right\rparen }
\end{math}.
At fixed first row
a change of order \begin{math} h^{ 5/2 } \end{math} in the mixed row changes
\begin{math}v\end{math} by \begin{math} O \mathopen{}\mathclose{ \left\lparen h^{ 5/2 } \right\rparen } \end{math} and
\begin{math}\lambda\end{math} by \begin{math} O \mathopen{}\mathclose{ \left\lparen h^{ 7/2 }
\right\rparen } \end{math}.

\emph{The leading rates.} By \eqref{body:area},
\begin{math} \epsilon_{B} = \int Y \mathopen{}\mathclose{ \left\lvert f_{B} - S \right\rvert } \leq hP
\mathopen{}\mathclose{ \left\lparen L
\right\rparen } \end{math}. Lemma~\ref{refpatch:moment} gives
\begin{equation}
  \label{wake:selfmoment}
  \int f_{B}\, \mathopen{}\mathclose{ \left\lparen U \mathopen{}\mathclose{ \left\lbrack f_{B} \right\rbrack }
    \right\rparen }^{Y} = - \tfrac{5}{4} c_{*}
    hI_{*} + O \mathopen{}\mathclose{ \left\lparen h
  \epsilon_{B} + h^{2} L^{C} \right\rparen }.
\end{equation}
The height equation thus gives
\begin{equation}
  \label{wake:lambda}
  0 = \mathopen{}\mathclose{ \left\lparen 3 \lambda - hv \right\rparen } I_{*} - \tfrac{5}{4} c_{*} hI_{*} +
    O \mathopen{}\mathclose{ \left\lparen h \epsilon_{B} +
  h^{ 3/2 } L^{C} \right\rparen }.
\end{equation}
In the mixed self-interaction, the ring-to-planar error is
\begin{math} O \mathopen{}\mathclose{ \left\lparen hP \mathopen{}\mathclose{ \left\lparen L \right\rparen }
\right\rparen } \end{math} by
\eqref{angular-kernel:split}.
Simultaneous homogeneity gives
\begin{math} \int f \mathopen{}\mathclose{ \left\lparen Y \Phi_{Y} + X \Phi_{X} \right\rparen } = 0 \end{math} for
\begin{math} \Phi = \mathcal{G}_{0} f \end{math}, so the planar mixed row is
\begin{math} - 2 \int fX \Phi_{X} \end{math}.
Its symmetrized kernel is bounded by
\begin{math}CG\end{math} and its value at \begin{math}S\end{math} is
\begin{math} c_{*} I_{*} \end{math}.
Since \begin{math} G \mathopen{}\mathclose{ \left\lparen
\mathopen{}\mathclose{ \left\lvert f_{B} \right\rvert }
  + S \right\rparen } \leq CY \end{math}, we get
\begin{math} v = c_{*} + O \mathopen{}\mathclose{ \left\lparen \epsilon_{B} + hL^{C} \right\rparen }
\end{math}.
Together with
\eqref{wake:lambda} this proves \eqref{wake:errors}.

\emph{Variation with the body.}
Pair the height-weighted displacement with each of the two symmetrized
kernels.
The bounds \begin{math}ChG\end{math} in the first row and \begin{math}CG\end{math} in the second give
\begin{math} hP \mathopen{}\mathclose{ \left\lparen L \right\rparen } Z \end{math} and \begin{math} P
\mathopen{}\mathclose{ \left\lparen L
\right\rparen } Z \end{math}, respectively.
We keep the section error \begin{math} O
\mathopen{}\mathclose{ \left\lparen h^{2} P
\mathopen{}\mathclose{ \left\lparen L \right\rparen } \right\rparen } \end{math} in the
right hand side and invert the moment matrix.
This gives the
internal variations.

\end{proof}

\emph{Return to physical time.} For \begin{math} B_{C} > C + 1 \end{math} the errors in
\eqref{wake:errors} are integrable against \begin{math} h\,d \tau \end{math}.
We use the
identities
\begin{equation*}
  \mathopen{}\mathclose{ \left\lparen 1/h \right\rparen }^{\prime} = v + \lambda/h, \qquad
  \mathopen{}\mathclose{ \left\lparen \log \mathopen{}\mathclose{ \left\lparen \delta R^{ 3/4 }
    \right\rparen } \right\rparen }^{\prime} = h
    \mathopen{}\mathclose{ \left\lparen \tfrac{3}{4} e_{v} -
  e_{\lambda} \right\rparen }.
\end{equation*}
For \begin{math}\tau_{0}\end{math} large the second identity gives \begin{math} \sup
\mathopen{}\mathclose{ \left\lvert
\log \mathopen{}\mathclose{ \left\lparen \delta R^{ 3/4 } \right\rparen } \right\rvert } < \eta/2
\end{math} uniformly in
\begin{math}T\end{math}, improving the assumption in \eqref{wake:energy}.
On an infinite
interval \begin{math} \delta R^{ 3/4 } \to \kappa > 0 \end{math}, and the first identity gives
\begin{math} \tau h \to 4/ \mathopen{}\mathclose{ \left\lparen 7c_{*} \right\rparen } \end{math}.
Thus \begin{math} R \to
\infty \end{math} since
\begin{math} hR^{ 7/4 } \to \kappa \end{math}.
In physical time
\begin{equation*}
  \frac{d}{dt} R^{ 3/4 }
  = \frac{3}{4}\,v\,\delta R^{ 3/4 } \longrightarrow \frac{3}{4} c_{*} \kappa.
\end{equation*}
The derivative is bounded, so \begin{math} t \to \infty \end{math}.
Integration gives
\begin{equation}
  \label{wake:radius}
  R \mathopen{}\mathclose{ \left\lparen t \right\rparen } = C_{*} t^{ 4/3 }
    \mathopen{}\mathclose{ \left\lparen 1 + o \mathopen{}\mathclose{ \left\lparen 1 \right\rparen }
    \right\rparen }, \qquad
  C_{*} = \mathopen{}\mathclose{ \left\lparen 3c_{*} \kappa/4 \right\rparen }^{ 4/3 }, \qquad
  t \delta \mathopen{}\mathclose{ \left\lparen t \right\rparen } \longrightarrow \frac{4}{3c_{*}}.
\end{equation}

\subsection{The initial patch and continuation of the estimates}\label{sec:selection}

It remains to find one initial patch for which the estimates hold on every
interval \begin{math} \mathopen{}\mathclose{ \left\lbrack \tau_{0}, T \right\rbrack } \end{math}.
We use
\begin{math} L = L_{h}
\end{math} and \begin{math} L_{\rho} = L/2 + O \mathopen{}\mathclose{ \left\lparen 1 \right\rparen }
\end{math} throughout.

\subsubsection{The Euler flow}
Let \begin{math}W_{0}\end{math} be the signed indicator obtained by rotating the meridional
patch about the axis and reflecting oddly across \begin{math} z = 0 \end{math}. For
\begin{math} A \mathopen{}\mathclose{ \left\lparen X \right\rparen } = \mathopen{}\mathclose{ \left\lparen -
X_{2}, X_{1}, 0 \right\rparen } \end{math}
the vorticity along
the physical flow is
\begin{equation}
  \label{selection:vorticity}
  \boldsymbol{\omega} \mathopen{}\mathclose{ \left\lparen \mathcal{X} \mathopen{}\mathclose{ \left\lparen t,
    b \right\rparen }, t \right\rparen } = -
    W_{0} \mathopen{}\mathclose{ \left\lparen b \right\rparen } A
  \mathopen{}\mathclose{ \left\lparen \mathcal{X} \mathopen{}\mathclose{ \left\lparen t, b \right\rparen }
    \right\rparen }.
\end{equation}
A homeomorphism suffices to keep the rings disjoint.
We treat the additional
regularity needed on the free arc separately.

\begin{lemma}\label{selection:flow}
A bounded compactly supported signed axisymmetric indicator determines a unique global
volume-preserving Euler flow without swirl.
On finite time intervals, the support stays bounded,
the velocity is log-Lipschitz, and the homeomorphic flow preserves separation of initially
disjoint compact supports.
If the initial indicators converge in \begin{math}L^{1}\end{math} and
their supports lie in a common compact set, the transported indicators converge in
\begin{math}L^{1}\end{math} and the flows and velocities converge locally uniformly on finite
time intervals.
Kinetic energy is conserved.
\end{lemma}
\begin{proof}
Both the initial vorticity and the initial relative vorticity are bounded and compactly
supported. Thus~\cite[Theorem~1]{Danchin} gives a unique global solution and a log-Lipschitz
bound on \begin{math} \mathopen{}\mathclose{ \left\lbrack 0, T \right\rbrack } \end{math}.
For two trajectories at
distance \begin{math} s \leq1 \end{math}, integration of the differential inequality gives
\cite{Danchin,Yudovich}
\begin{equation*}
  \mathopen{}\mathclose{ \left\lvert s^{\prime} \right\rvert } \leq C_{T} s \log
    \mathopen{}\mathclose{ \left\lparen e/s \right\rparen }, \qquad
  s \mathopen{}\mathclose{ \left\lparen t \right\rparen } \leq e \mathopen{}\mathclose{ \left\lparen s
    \mathopen{}\mathclose{ \left\lparen 0 \right\rparen } /e
    \right\rparen }^{ \exp \mathopen{}\mathclose{ \left\lparen - C_{T} t \right\rparen } }
\end{equation*}
as long as \begin{math} s \leq1 \end{math}.
Applying the estimate backwards in time excludes
contact.
The bound on the radius of the support follows from~\cite[Theorem~1.1]{LJ}. Since
\begin{math} \mathopen{}\mathclose{ \left\lvert \boldsymbol{\omega} \right\rvert } = r \end{math} on the patches,
\begin{math} u \in L^{\infty}_{t} \mathopen{}\mathclose{ \left\lparen H^{1} \cap L^{\infty} \right\rparen }
\end{math} and energy is
conserved as in~\cite{NS}.

For a convergent sequence of data these moduli give compactness of the flows and their inverses.
In passing to a subsequence one may first replace the limiting initial indicator by a continuous
approximation.
The \begin{math}L^{1}\end{math} error is unchanged under each flow by volume
preservation.
This gives \begin{math}L^{1}\end{math} convergence of the transported indicators.
In the Biot--Savart integral the part within distance \begin{math}\varepsilon\end{math} is
\begin{math} O_{T} \mathopen{}\mathclose{ \left\lparen \varepsilon \right\rparen } \end{math} uniformly. On
the complement we use the
\begin{math}L^{1}\end{math} convergence.
Hence the limit solves Euler and uniqueness removes the
subsequence.
\end{proof}

\subsubsection{Continuation of the contour}\label{continuation:section}

We need regularity of the material curves on finite intervals of physical time.
In passing from smooth approximations to the given contour, the highest current at the section
converges only weakly.

\begin{lemma}\label{continuation:lemma}
Suppose the initial upper meridional boundary is an embedded \begin{math}H^{4}\end{math} closed
curve with nonzero tangent, compactly contained in
\begin{math} \mathopen{}\mathclose{ \left\lbrace r > 0, z > 0 \right\rbrace } \end{math}.
We reflect it across
\begin{math} z = 0 \end{math} and prescribe transported relative vorticities
\begin{math}1\end{math} and \begin{math} - 1 \end{math}.
Then the Euler solution of
Lemma~\ref{selection:flow} retains an \begin{math}H^{4}\end{math} meridional boundary on every
finite original time interval \begin{math} \mathopen{}\mathclose{ \left\lbrack 0, T \right\rbrack }
\end{math}, uniformly for a compact
family of initial contours with common positive axis distance and gap. On
\begin{math} \mathopen{}\mathclose{ \left\lbrack 0, T \right\rbrack } \end{math}, approximating contours
converge along a subsequence
strongly in \begin{math} C_{t} H^{ 3 + \epsilon } \end{math} (\begin{math} 0 < \epsilon < 1 \end{math})
and weak-* in \begin{math} L^{\infty}_{t} H^{4} \end{math}, and all moments converge.
The highest
currents converge weakly in \begin{math}L^{2}\end{math} along the subsequence, and their
quadratic spacetime bound passes to the limit at each transverse section with a uniform outgoing
estimate.
For the enlarged set \begin{math}F\end{math} of Section~\ref{sec:material}, an
initially \begin{math}H^{4}\end{math} material subarc of its boundary in the open quadrant
remains locally \begin{math}H^{4}\end{math}, also where it coincides with the active curve.
The constants in this last assertion may depend on \begin{math}h_{0}\end{math} and \begin{math}T\end{math}.
\end{lemma}
\begin{proof}
\emph{Step 1.
Uniform \begin{math}H^{4}\end{math} persistence and compactness.} By
Lemma~\ref{selection:flow} and~\cite[Theorem~1.1]{LJ},
\begin{equation}
  \label{continuation:signed}
  \sup_{ 0 \leq t \leq T } \mathopen{}\mathclose{ \left\lparen \mathopen{}\mathclose{ \left\lVert
    \boldsymbol{\omega} \mathopen{}\mathclose{ \left\lparen t \right\rparen }
    \right\rVert }_{2} +
  \mathopen{}\mathclose{ \left\lVert \boldsymbol{\omega} \mathopen{}\mathclose{ \left\lparen t \right\rparen }
    \right\rVert }_{\infty} \right\rparen } \leq C_{T}.
\end{equation}
For the regularity of three-dimensional vortex patches see also
\cite{HuangPatch,Serfati}.
Here we use the tangential estimates of
Gamblin and Saint Raymond.
The initial surfaces are uniformly \begin{math} C^{ 1, \alpha } \end{math}. Since
\begin{math} A \mathopen{}\mathclose{ \left\lparen x \right\rparen } = \mathopen{}\mathclose{ \left\lparen -
x_{2}, x_{1}, 0 \right\rparen } \end{math} in
\eqref{selection:vorticity} is smooth, both patches satisfy the tangential regularity
conditions in~\cite[Proposition~3.2]{GSR}.
We regularize the initial velocities as
in~\cite[Lemma~5.5]{GSR} at a scale smaller than half the distance to the axis.
Axisymmetry and absence of
swirl are preserved and \begin{math} q_{n} \mathopen{}\mathclose{ \left\lparen 0 \right\rparen } \end{math}
is uniformly bounded in
\begin{math} L^{ 3, 1 } \end{math}. By~\cite[Corollary~1]{Danchin} the smooth solutions on
\begin{math} \mathopen{}\mathclose{ \left\lbrack 0, T \right\rbrack } \end{math} satisfy \begin{math}
\mathopen{}\mathclose{ \left\lVert \omega_{n}
\right\rVert }_{2}
  + \mathopen{}\mathclose{ \left\lVert \omega_{n} \right\rVert }_{\infty} \leq C_{T} \end{math}.
For \begin{math} I_{n}
\mathopen{}\mathclose{ \left\lparen t \right\rparen } = \int_{0}^{t} \mathopen{}\mathclose{ \left\lVert u_{n}
\right\rVert }_{\mathrm{Lip}} \end{math} the
logarithmic estimate in the proof of~\cite[Theorem~5.4]{GSR} gives
\begin{math} I_{n}^{\prime} \leq C_{T} \mathopen{}\mathclose{ \left\lparen 1 + I_{n} \right\rparen }
\end{math} uniformly over the
family. Proposition~5.2 and Theorem~6.1 of~\cite{GSR} then give
\begin{math} C^{ 1, \alpha } \end{math} surfaces and
\begin{equation}
  \label{continuation:str}
  I \mathopen{}\mathclose{ \left\lparen T \right\rparen } : = \int_{0}^{T} \mathopen{}\mathclose{ \left\lVert
    \nabla u \mathopen{}\mathclose{ \left\lparen t \right\rparen }
    \right\rVert }_{\infty}\,dt
  \leq C_{T}.
\end{equation}
Uniqueness in Lemma~\ref{selection:flow} identifies the limit with the patch solution, and
\begin{equation}
  \label{continuation:chords}
  e^{ - I \mathopen{}\mathclose{ \left\lparen T \right\rparen } } \mathopen{}\mathclose{ \left\lvert x - y
    \right\rvert } \leq \mathopen{}\mathclose{ \left\lvert \mathcal{X}
  \mathopen{}\mathclose{ \left\lparen t, x \right\rparen } - \mathcal{X} \mathopen{}\mathclose{ \left\lparen
    t, y \right\rparen } \right\rvert }
  \leq e^{ I \mathopen{}\mathclose{ \left\lparen T \right\rparen } } \mathopen{}\mathclose{ \left\lvert x - y
    \right\rvert }
\end{equation}
preserves the separation from the axis and from \begin{math} z = 0 \end{math}.

We turn to the \begin{math}H^{4}\end{math} bound for the meridional contour \begin{math}Z\end{math}.
By \eqref{continuation:chords} all radii lie in a compact subinterval
of \begin{math} \mathopen{}\mathclose{ \left\lparen 0, \infty \right\rparen } \end{math} for \begin{math} 0
\leq t \leq T
\end{math}.
In the equation \begin{math} Z_{t} = u \mathopen{}\mathclose{ \left\lparen Z \right\rparen }
\end{math} we may
therefore use the planar
logarithmic layer for the singular part, with the smooth bounded
factors in \eqref{angular-kernel:split}.
For the remainder we apply
Remark~\ref{rem:ring-lift} to \eqref{angular-kernel:principal}.

The first derivative along \begin{math}Z\end{math} gives a Cauchy integral.
We transfer
the other \begin{math} j - 1 \end{math} derivatives to the source by
Lemma~\ref{prelim:cauchy}(i). A derivative of order \begin{math}j\end{math} of \begin{math}Z\end{math}
can only occur linearly, when all the derivatives act on a single
factor.
We estimate the other products by interpolation as for
planar patches~\cite{BC}, \cite[Chapter~8]{MB}.

The local \begin{math}H^{4}\end{math} contour equation therefore satisfies, for
\begin{math} j = 2, 3, 4 \end{math},
\begin{equation*}
  \mathopen{}\mathclose{ \left\lVert \partial_{t} Z \right\rVert }_{ H^{j} } \leq C_{ j, T }
    \mathopen{}\mathclose{ \left\lparen 1 +
    \mathopen{}\mathclose{ \left\lVert Z \right\rVert }_{ H^{j} }
    \right\rparen }, \qquad
  C_{ j, T } = C_{j} \mathopen{}\mathclose{ \left\lparen T, \sup \mathopen{}\mathclose{ \left\lVert Z
    \right\rVert }_{ C^{ 1, \alpha } },
  \text{chord bounds}, \sup \mathopen{}\mathclose{ \left\lVert Z \right\rVert }_{ H^{ j - 1 } } \right\rparen },
\end{equation*}
uniformly over the family.
Starting from \eqref{continuation:str} and \eqref{continuation:chords},
Gronwall's inequality for \begin{math} j = 2, 3, 4 \end{math} in turn bounds \begin{math}
\mathopen{}\mathclose{ \left\lVert
Z \right\rVert }_{ H^{4} } + \mathopen{}\mathclose{ \left\lVert \partial_{t} Z \right\rVert }_{ H^{3} }
\end{math} up to
\begin{math}T\end{math}.

Here are details on starting this estimate at \begin{math}H^{4}\end{math} regularity.
Parametrize the two curves periodically and let \begin{math}\Pi_{m}\end{math} denote
Fourier projection onto \begin{math} \mathopen{}\mathclose{ \left\lvert k \right\rvert } \leq m \end{math} in
the parameter.
For a contour
\begin{math}Z\end{math} let \begin{math} F \mathopen{}\mathclose{ \left\lparen Z \right\rparen } \end{math}
be the velocity of
its patches evaluated on \begin{math}Z\end{math}.
Start with \begin{math} \Pi_{m} Z \mathopen{}\mathclose{ \left\lparen 0 \right\rparen } \end{math} and solve
\begin{math} \partial_{t} Z_{m} = \Pi_{m} F \mathopen{}\mathclose{ \left\lparen Z_{m} \right\rparen }
\end{math} on the open set of embedded,
separated contours.
The finite dimensional right hand side is
continuous, by splitting the velocity integral at a small distance
from the observation point.
The estimate just proved for the map
\begin{math}F\end{math} applies to these smooth curves since \begin{math}\Pi_{m}\end{math} is a contraction
in each \begin{math}H^{j}\end{math}.
On a fixed \begin{math}H^{4}\end{math} ball with half the initial chord
and separation bounds it bounds \begin{math} \mathopen{}\mathclose{ \left\lVert \partial_{t} Z_{m}
\right\rVert }_{H^{4}} \end{math}
independently of \begin{math}m\end{math}.
Taking the radius larger than twice the
initial norm and using the embedding in \begin{math}C^{1}\end{math} gives a common
interval of existence for all large \begin{math}m\end{math}.

On this interval a subsequence converges in \begin{math} C_{t} H^{ 3 + \epsilon } \end{math},
\begin{math} 0 < \epsilon < 1 \end{math}.
The velocity integral converges uniformly, since
its part at distance less than \begin{math}d\end{math} is \begin{math} O
\mathopen{}\mathclose{ \left\lparen d \right\rparen }
\end{math} and the symmetric
difference of the domains tends to zero.
Test the projected equation
against smooth functions of the parameter and move \begin{math}\Pi_{m}\end{math} onto
the test.
The limit satisfies \begin{math} Z_{t} = F \mathopen{}\mathclose{ \left\lparen Z \right\rparen }
\end{math} and its domains satisfy
weak transport by the formula for a moving boundary. Lemma~\ref{selection:flow}
identifies them with the Euler patches.
The bound for \begin{math}F\end{math} gives
absolute continuity in \begin{math}H^{4}\end{math} on this interval.
We can now restart
the construction.
The transported tangent bounds of Step~1 and
\eqref{continuation:chords} control the lower geometry of the actual
solution throughout \begin{math} \mathopen{}\mathclose{ \left\lbrack 0, T \right\rbrack } \end{math}, so the
successive Gronwall estimates
above prevent a finite endpoint before \begin{math}T\end{math}.

On common coordinate intervals we get weak-* convergence in
\begin{math} L^{\infty}_{t} H^{4} \end{math} and by compactness strong convergence in
\begin{math} C_{t} H^{ 3 + \epsilon } \end{math}.
Take \begin{math} 1/2 < \epsilon < 1 \end{math}
for the lower traces, section positions and speeds.

\emph{The transported comparison arc.}
Fix \begin{math}h_{0}\end{math} and a finite time interval.
On a slightly larger initial arc
away from the wall move the comparison curve a distance of order
\begin{math} \eta > 0 \end{math} into the exterior of the patch.
We can do this by the flow
of a smooth field having positive outer normal component wherever the arcs
touch. A finite cover of the contact set gives such a field, by continuity
of the active normal.
Away from the cover there is positive separation.
The initial \begin{math}H^{4}\end{math} norms on the arc are bounded independently of \begin{math}\eta\end{math}.

Transport these arcs \begin{math}Z_{\eta}\end{math} by the velocity \begin{math}U\end{math} of the original
patch with boundary \begin{math}Z_{f}\end{math}.
By \eqref{continuation:chords} they stay
exterior and retain common chord bounds.
We first check that
\begin{math} \nabla U \end{math} is \begin{math}C^{\alpha}\end{math} up to \begin{math}Z_{f}\end{math}
from the exterior,
\begin{math} 0 < \alpha < 1/2 \end{math}.
Only the Cauchy integral of the active tangent
has to be considered, since the remainder in \eqref{angular-kernel:split}
is smoother.
For two points a distance \begin{math}r\end{math} apart subtract the
tangent density at the nearest point of the arc as in
Lemma~\ref{prelim:cauchy}(i).
Integrate the constant explicitly.
The two parts of the difference are bounded by
\begin{equation*}
  C r^{\alpha} + C r\int_{r}^{1} s^{ \alpha - 2 }\, ds \leq C_{\alpha} r^{\alpha}.
\end{equation*}
The tangent equation now gives a common \begin{math} C^{ 1, \alpha } \end{math} bound
for the \begin{math}Z_{\eta}\end{math}.
At a contact the tangent lines coincide.
A single projection will thus do on smaller arcs of both curves.
Away from contact the velocity is smooth.

With \begin{math}a\end{math} a material coordinate put \begin{math} J_{\eta} = \nabla U \circ Z_{\eta} \end{math}.
For \begin{math} j = 2, 3, 4 \end{math}, differentiation of the tangent equation gives
\begin{equation*}
  \partial_{t}\partial_{a}^{j} Z_{\eta} = J_{\eta}\partial_{a}^{j} Z_{\eta}
  + \sum_{ m = 1 }^{ j - 1 }\binom{j - 1}{m}
  \mathopen{}\mathclose{ \left\lparen \partial_{a}^{m} J_{\eta} \right\rparen } \partial_{a}^{ j - m }Z_{\eta}.
\end{equation*}
In the last summand transfer the \begin{math} j - 1 \end{math} derivatives of the Cauchy
integral to its density by Lemma~\ref{prelim:cauchy}(i).
This uses at
most \begin{math}j\end{math} derivatives of \begin{math}Z_{f}\end{math} and \begin{math} j - 1
\end{math} of \begin{math}Z_{\eta}\end{math}, including the
changes of parameter.
The highest factor is in \begin{math}L^{2}\end{math}.
In the other
products we put the lower derivatives in \begin{math}L^{\infty}\end{math} by one-dimensional
embedding, using the \begin{math}H^{4}\end{math} bound already obtained for \begin{math}Z_{f}\end{math}.
Consequently on nested arcs
\begin{equation*}
  \mathopen{}\mathclose{ \left\lVert \partial_{t} Z_{\eta} \right\rVert }_{H^{j}}
  \leq C_{j, h_{0}, T}\big \lparen 1 + \mathopen{}\mathclose{ \left\lVert Z_{f} \right\rVert }_{H^{j}} +
    \mathopen{}\mathclose{ \left\lVert Z_{\eta}
    \right\rVert }_{H^{j}}\big \rparen
\end{equation*}
with the preceding lower norms in the constant.
We may sum over a finite
cover in the material parameter, localizing the active integral on the
larger charts. Gronwall's inequality successively for \begin{math} j = 2, 3, 4 \end{math} gives
a bound independent of \begin{math}\eta\end{math}.
Compactness as above and
\eqref{continuation:chords} identify the limit with the transported
comparison arc. Lemma~\ref{prelim:exterior-limit} identifies the weak
highest derivatives there.
Near the wall use the source-free estimates of
Lemma~\ref{front:joined} before removing the height cutoff.
No estimate
across a corner of the filled set is used.

\emph{Step 2.
The current at a moving section.} Orient the chart with the outgoing section
\begin{math} s = \sigma_{n} \mathopen{}\mathclose{ \left\lparen \tau \right\rparen } \end{math} on the right,
write the highest
differentiated equation in conservative form and move the section to the origin,
\begin{equation*}
  \partial_{\tau} q_{n} + \partial_{s} J_{n} = F_{n}, \qquad
  x = s - \sigma_{n} \mathopen{}\mathclose{ \left\lparen \tau \right\rparen } \leq 0, \qquad j_{n} = J_{n} -
    \sigma_{n}^{\prime} q_{n}.
\end{equation*}
In the new coordinates the current is \begin{math} m + ev \end{math} in \eqref{head:matching}.
Let \begin{math}\varphi\end{math} be smooth with support away from the other endpoint and from
the initial and final times.
Put \begin{math} \eta \mathopen{}\mathclose{ \left\lparen \tau \right\rparen } = \varphi
\mathopen{}\mathclose{ \left\lparen \tau, 0 \right\rparen } \end{math}.
Integration by parts gives
\begin{equation*}
  \int j_{n} \mathopen{}\mathclose{ \left\lparen \tau, 0 \right\rparen } \eta
    \mathopen{}\mathclose{ \left\lparen \tau \right\rparen } \,d \tau
  = \iint_{ x < 0 } \mathopen{}\mathclose{ \left\lparen q_{n} \partial_{\tau} \varphi +
  j_{n} \partial_{x} \varphi + F_{n} \varphi \right\rparen } \,dx\,d \tau.
\end{equation*}
The outgoing energy bounds the trace on the left in \begin{math}L^{2}\end{math}.

By Lemma~\ref{prelim:cauchy} and \eqref{head:w}--\eqref{head:z} the right hand side is linear in the
highest derivative.
All lower derivatives converge strongly.
We transfer the Cauchy operators to the test
function and apply Lemma~\ref{prelim:cauchy}(i), using Lemma~\ref{prelim:exterior-limit} at coincidence.
This gives the same integral on the limiting contour.

At a change of graph coordinate use the full state and current on
both sides.
The extra trace in the third equation is the derivative
along the moving join in \eqref{front:projection-current}.
In the
weak identity we integrate it in time against \begin{math}\eta\end{math}, leaving the
trace of \begin{math}M_{2}\end{math} paired with \begin{math} - \eta^{\prime} \end{math}.
Only lower derivatives
enter this trace, so the term converges by the strong convergence
in Step~1.

We are free to prescribe \begin{math}\eta\end{math}.
Hence every weak limit of \begin{math} j_{n}
\mathopen{}\mathclose{ \left\lparen \cdot, 0 \right\rparen } \end{math} is the
current relative to the moving section itself.
The squared spacetime
bound follows by weak lower semicontinuity.
\end{proof}

\subsubsection{Estimates on the boundary and preparation of the initial patch}\label{sec:parameter-choice}

To combine the estimates on the two sides of \begin{math} Y = \rho \end{math}, we must make the
errors from the lower edge smaller than the gain in Proposition~\ref{front:estimate}.
We give the order of the choices since none of the exponents may depend on \begin{math}T\end{math}.
Recall that \begin{math} L = \log \mathopen{}\mathclose{ \left\lparen e/h \right\rparen } \end{math} and
\begin{math} b_{h} = \exp \mathopen{}\mathclose{ \left\lparen - \sqrt{L} \right\rparen } \end{math}. First
fix the cone slope
\begin{math}\kappa_{\mathrm{w}}\end{math} and then \begin{math}d_{*}\end{math} as in
Lemma~\ref{lem:wakeinventory}. Take
\begin{equation*}
  0 < b < \min \mathopen{}\mathclose{ \left\lbrace b_{0}/2, 1/ \mathopen{}\mathclose{ \left\lparen 32 \pi
    \right\rparen } \right\rbrace }, \qquad 0 <
    \varepsilon < 1/2, \qquad
  0 < \alpha < \min \mathopen{}\mathclose{ \left\lbrace \varepsilon, 1/2 - \varepsilon \right\rbrace }.
\end{equation*}
Fix \begin{math}D_{\mathrm{fr}}\end{math} from \eqref{front:fineslope}. Let
\begin{math}N_{\mathrm{sp}}\end{math} bound the degree of the product of the polynomial losses
in \eqref{head:static} and \eqref{front:pointwise}.
We estimate these losses on the enlarged
charts before localizing.
Next take \begin{math} J > N_{\mathrm{sp}} + 8 \pi b + 2 \end{math} and
set \begin{math} R_{\mathrm{loc}} = \rho L_{\rho}^{ - K_{\mathrm{loc}} } \end{math}. Choose
\begin{math}K_{\mathrm{loc}}\end{math} so that \begin{math} L^{ - \alpha K_{\mathrm{loc}} } P_{0}
\mathopen{}\mathclose{ \left\lparen L \right\rparen } = O \mathopen{}\mathclose{ \left\lparen L^{ - J - 1 }
\right\rparen } \end{math} in
Appendix~\ref{rev:front} and
\begin{math} K_{\mathrm{loc}} \mathopen{}\mathclose{ \left\lparen 1 - \varepsilon \right\rparen } >
D_{\mathrm{fr}} + 2 \end{math} for
the inner part of the quadratic estimate.
The polynomial \begin{math}P_{0}\end{math} is
independent of \begin{math}K_{\mathrm{loc}}\end{math}.

In choosing the exponents below also impose \begin{math} \min \mathopen{}\mathclose{ \left\lparen B_{G},
B_{F} \right\rparen } >
12 \mathopen{}\mathclose{ \left\lparen p + 1 \right\rparen } \end{math} for the fixed degree in the verification of
\eqref{head:stripcoeff}.

\emph{Front and spatial bounds.} Take the fine slope exponent
\begin{math} B_{F} > D_{\mathrm{fr}} + 3 \end{math} large enough that \begin{math} D
\mathopen{}\mathclose{ \left\lparen L
\right\rparen } P \mathopen{}\mathclose{ \left\lparen L \right\rparen } L^{ N_{\mathrm{sp}} - B_{F} } = o
\mathopen{}\mathclose{ \left\lparen 1
\right\rparen } \end{math} for the
fixed degrees in \eqref{head:source} and \eqref{front:pointwise}.
Increase this exponent as needed
for the estimates in Appendix~\ref{rev:front} and the relative speed comparison in
Lemma~\ref{ledger:geometry}.
In this choice the losses from division by
\begin{math}R_{\mathrm{loc}}\end{math} are fixed.
The outer ratio
\begin{math} A_{*}/ \mathopen{}\mathclose{ \left\lparen Lc_{R} \right\rparen } \end{math} is bounded by
\begin{math} CL^{ \mathopen{}\mathclose{ \left\lparen 1 +
\alpha \right\rparen } K_{\mathrm{loc}} - B_{F} - 3/2 } \end{math}.
Take \begin{math} B_{F} > \mathopen{}\mathclose{ \left\lparen 1 + \alpha \right\rparen } K_{\mathrm{loc}}
\end{math}. The
polynomial \begin{math}P_{6}\end{math}
in Appendix~\ref{rev:front} includes the losses from changing
coordinates in the overlap.
To have
\begin{math} P_{6} \mathopen{}\mathclose{ \left\lparen L \right\rparen } A_{*}^{\gamma} = O
\mathopen{}\mathclose{ \left\lparen L^{ -J - 1 }
\right\rparen } \end{math} impose
\begin{math} \gamma \mathopen{}\mathclose{ \left\lparen B_{F} + 1/2 - K_{\mathrm{loc}} \right\rparen } > \deg
P_{6} + J + 1 \end{math}.

For the chart and weight errors before Lemma~\ref{lem:stripenergy} we require
\begin{math} P \mathopen{}\mathclose{ \left\lparen L \right\rparen } L^{-B_{G}} = o
\mathopen{}\mathclose{ \left\lparen 1 \right\rparen } \end{math}.
Choose \begin{math}B_{G}\end{math} so that
\begin{equation*}
  L^{ - B_{G} + N_{\mathrm{sp}} } P \mathopen{}\mathclose{ \left\lparen L \right\rparen } D
    \mathopen{}\mathclose{ \left\lparen L \right\rparen } = o
    \mathopen{}\mathclose{ \left\lparen 1 \right\rparen }, \qquad
  L^{ - B_{G} } P \mathopen{}\mathclose{ \left\lparen L \right\rparen } = o
    \mathopen{}\mathclose{ \left\lparen L^{ - 1/2 } \right\rparen }, \qquad B_{G}
    > J + 2 + \deg P,
\end{equation*}
where the three polynomials \begin{math}P\end{math} are those in
\eqref{head:return-small}, \eqref{mat:rear-arc-bound} and the scalar
estimate following \eqref{nsl:final}, respectively.
Also take
\begin{math} B_{G} > B_{F} + 2 + \deg P_{1} \end{math}, where \begin{math}P_{1}\end{math} is the collar polynomial
in Appendix~\ref{rev:front}. Assume
\begin{math} \mathcal{Y}_{G} \leq hL^{ - B_{G} } \end{math},
\begin{math} E_{F}^{ 1/2 } \leq \rho L^{ - B_{F} } \end{math} and the slope bounds for the lower
states on the enlarged front interval.
Including the contribution of the turn gives
\begin{math} \mathcal{B}_{F} \leq ChL^{ - B_{F} } \end{math}.

Let \begin{math}C_{\mathrm{init}}\end{math} cover the fixed logarithmic losses in
Lemma~\ref{lem:initialfront} and in the initial estimates below.
Finally choose
\begin{equation*}
  B_{C} > \max\{B_{F} + C_{\mathrm{init}}, B_{G} + N_{\mathrm{sp}} + 2, C + 1\},
\end{equation*}
where \begin{math}C\end{math} is the exponent in \eqref{wake:errors}.
The last condition ensures integrability
against \begin{math} h\,d \tau \end{math} since \begin{math} \mathopen{}\mathclose{ \left\lparen \log
\mathopen{}\mathclose{ \left\lparen e/h
\right\rparen } \right\rparen }^{\prime} = h \mathopen{}\mathclose{ \left\lparen v + \lambda/h
\right\rparen } \end{math}.

\emph{The gap and the initial time.} The choice of the derivative exponent \begin{math}K\end{math} in
Section~\ref{sec:material} depends on the estimates through the turn.
We first fix \begin{math}\kappa_{\mathrm{r}}\end{math} in \eqref{rearwh:trial}, \begin{math}k_{\max}\end{math} in
Lemma~\ref{lem:lowerpass}, \begin{math}\gamma_{\mathrm{o}}\end{math} in Lemma~\ref{lem:gapenergy} and
\begin{math} \gamma_{1}, A_{\mathrm{t}} \end{math} in \eqref{material:turn-energy}.
We can now take this
exponent larger than all the resulting degrees, including \begin{math}D_{\mathrm{turn}}\end{math}. This
fixes \begin{math}B_{1}\end{math} in \eqref{mat:micro-coefficient} and the lower bound for
\begin{math}q\end{math} in Lemma~\ref{lem:lowerpass}.
For the collars of Lemma~\ref{lem:gapenergy} we choose
\begin{math}P_{*}\end{math} large and then \begin{math} m_{*} > P_{*} + C_{\mathrm{o}} + 2 \end{math}.

With \begin{math}\epsilon_{\mathrm{clk}}\end{math} small enough for the time integrals and
\begin{math}M\end{math} large in \eqref{mat:turn-clock}, we choose \begin{math}N_{\mathrm{gap}}\end{math}
to
dominate the losses on the strip.
We need \begin{math} L_{c} \geq 2ML_{h} \end{math}, the estimate
\begin{math} T_{\mu} = O \mathopen{}\mathclose{ \left\lparen h^{2} \right\rparen } \end{math} of
Lemma~\ref{lem:quadcut} and the
hypotheses of Lemma~\ref{mat:rear-return}.
The bounds for velocity and travel time on both lower passages
now determine how large to take the exponent in \eqref{mat:seed}.
We require \begin{math} P_{0} >
C_{\mathrm{mod}} C_{\mathrm{tr}} + 2 \end{math} and increase it if necessary for \eqref{mat:left-height}
with the exponent fixed after Lemma~\ref{rear:trace}.
We can finally take \begin{math}e_{0}\end{math}
small, then \begin{math} \eta \in \mathopen{}\mathclose{ \left\lparen 0, \log 2 \right\rbrack } \end{math} small in
\eqref{wake:energy}, and \begin{math}\tau_{0}\end{math} large.

It remains to prepare the initial patch without disturbing the two moments.
The retained part of
\begin{math}F_{h_{0}}\end{math} already satisfies \eqref{intro:fit}.
We join the lower edge of
Section~\ref{sec:material} to the tail of Subsection~\ref{wake:section}.
Closing the tail beyond the
section has no effect on the moments.
Opening the gap changes the area by at most
\begin{equation*}
  C \mathopen{}\mathclose{ \left\lbrace \varepsilon_{0} + Q_{\mathrm{f}} \log L_{ r_{0} }
  + r_{0}^{2} \mathopen{}\mathclose{ \left\lparen 1 + L_{ r_{0} } \right\rparen } \right\rbrace } = O_{M}
    \mathopen{}\mathclose{ \left\lparen h_{0}^{M}
    \right\rparen }
\end{equation*}
for every fixed \begin{math}M\end{math}.
Since \begin{math} Y, XY \end{math} are bounded there, the same
estimate holds for both moment errors.
The stretch \begin{math} \lparen X, Y \rparen \mapsto \lparen e^{s}X,
e^{ -s }Y \rparen \end{math} changes the first moment and preserves the mixed one.
Translation in
\begin{math}X\end{math} preserves the first and changes the second.
To act only on the regular arc we
use the two cut-off stream functions
\begin{equation*}
  \chi_{\mathrm{mom}}XY, \qquad \chi_{\mathrm{mom}}Y.
\end{equation*}
Fix \begin{math}d_{0}\end{math} small.
We take \begin{math} \chi_{\mathrm{mom}} = 1 \end{math} near the
limiting free arc outside the contact disks of radius \begin{math}2d_{0}\end{math}, and zero on the
disks of radius \begin{math}d_{0}\end{math}, near the wall and the section, and outside the body box. At
zero the Jacobian of the two moments with respect to the two flow times is
\begin{equation*}
 \begin{pmatrix} - I_{*} & 0\\ 0 & I_{*} \end{pmatrix} + O\lparen d_{0}^{2}\rparen + o\lparen 1\rparen.
\end{equation*}
On \begin{math}D\end{math} the uncut fields are tangent to the wall and give the diagonal entries by
\begin{math} \mathopen{}\mathclose{ \left\lbrack Y, XY \right\rbrack } = - Y \end{math} and \begin{math}
\mathopen{}\mathclose{ \left\lbrack XY, Y
\right\rbrack } = Y \end{math}.
The cutoff costs one factor
\begin{math} O \mathopen{}\mathclose{ \left\lparen d_{0} \right\rparen } \end{math} from the length of the
omitted arcs in the
boundary integral
and another \begin{math} O \mathopen{}\mathclose{ \left\lparen d_{0} \right\rparen } \end{math} from either
test function, since the fields
remain bounded.
For fixed \begin{math}d_{0}\end{math} the reference area estimate and the gap bound give
an error \begin{math} o \mathopen{}\mathclose{ \left\lparen 1 \right\rparen } \end{math} on replacing
\begin{math}D\end{math} by
the prepared
body.
The implicit function theorem now gives two flow times of order \begin{math} O_{M} \lparen
h_{0}^{M} \rparen \end{math} for which \eqref{intro:fit} holds.

Applying the same maps to \begin{math}F\end{math} for the same times preserves the inclusion of the
patch in \begin{math}F\end{math}.
Only the patch is subject to the moment conditions.
The data and their
first derivatives at both exits, the front opening and the outflow are unchanged.
We have now fixed the initial boundary independently of \begin{math}T\end{math}.
We first
combine the estimates of Sections~\ref{sec:material} and~\ref{sec:coupled}
on the interval on which the bounds of Subsection~\ref{sec:bootstrap-summary}
hold.

\begin{proof}[Proof of Proposition~\ref{prop:continuation}\textup{(i)}]
In addition to \begin{math} Y_{T}, F_{T} \end{math} we use the spatial norm
\begin{equation*}
  G_{T}^{\mathrm{sp}} = \sup_{I} \frac{\mathcal{Y}_{G} \mathopen{}\mathclose{ \left\lparen I \right\rparen }
    }{sL^{N_{\mathrm{sp}}}},
  \qquad s = hL^{-B_{C}}.
\end{equation*}
We start with the contribution of the initial patch.
By Lemma~\ref{lem:initialfront},
\begin{equation}
  \label{front:startsize}
  \rho_{0} E_{F} \mathopen{}\mathclose{ \left\lparen \tau_{0} \right\rparen }^{ 1/2 }
  \leq P \mathopen{}\mathclose{ \left\lparen L_{0} \right\rparen } \mathopen{}\mathclose{ \left\lparen
    \rho_{0} h_{0} + \rho_{0}^{ 3 - \varepsilon }
    \right\rparen } + O \mathopen{}\mathclose{ \left\lparen h_{0}^{M} \right\rparen }.
\end{equation}
To obtain the initial bound \begin{math} h_{0}^{ 3/2 }P \lparen L_{0} \rparen \end{math} on \begin{math}
H, C, O \end{math}, recall that \begin{math} \phi = 0 \end{math} on the unchanged arc before we open the
gap.
In the regular charts opening the gap and restoring the moments gives an error \begin{math} O_{M}
\mathopen{}\mathclose{ \left\lparen h_{0}^{M} \right\rparen } \end{math} even after the fixed losses in
powers of \begin{math}\rho_{0}^{-1}\end{math}.
The completion of the reference patch contributes at most \begin{math} h_{0}^{
3/2 }P \mathopen{}\mathclose{ \left\lparen L_{0} \right\rparen } \end{math} to the two differentiated equations by
Lemma~\ref{lem:spatialsources}.
For spatial derivatives we apply \eqref{head:static}.

To compare the weights on successive intervals, observe that for fixed \begin{math}p\end{math} the
logarithmic derivative of \begin{math}sL^{p}\end{math} is \begin{math} O
\mathopen{}\mathclose{ \left\lparen h \right\rparen }
\end{math}.
Hence the weighted suprema over past intervals are bounded in all three norms.
After division
by \begin{math}s\end{math} the prescribed terms in \eqref{front:startsize} and \eqref{head:prescribed}
tend to zero uniformly, even after multiplication by the fixed powers of \begin{math}L\end{math}, since
\begin{math} b_{h} = \exp \mathopen{}\mathclose{ \left\lparen - \sqrt{L} \right\rparen } \end{math} and
\begin{math} \rho^{ 3 -
\varepsilon }/h =
O \lparen h^{ \lparen 1 - \varepsilon \rparen /2 } \rparen \end{math}.
Denote the resulting small terms by \begin{math}\epsilon_{\mathrm{err}}\end{math}. Since
\begin{math} P \mathopen{}\mathclose{ \left\lparen L \right\rparen } L^{ - J } = o
\mathopen{}\mathclose{ \left\lparen 1 \right\rparen } \end{math} and
\begin{math} h^{2} P \mathopen{}\mathclose{ \left\lparen L \right\rparen } /s = o
\mathopen{}\mathclose{ \left\lparen 1 \right\rparen } \end{math},
\eqref{head:static} and
\eqref{front:pointwise} give \begin{math} G_{T}^{\mathrm{sp}} \leq CY_{T} +
\epsilon_{\mathrm{err}} + o \mathopen{}\mathclose{ \left\lparen 1 \right\rparen } G_{T}^{\mathrm{sp}}
\end{math}.
For the wake we use
only the time integral of the Hessian bound.

We insert this bound in the two estimates at the join.
By \eqref{front:out}, \eqref{head:primary} and
\eqref{front:pointwise},
\begin{align*}
  F_{T}& \leq \epsilon_{\mathrm{err}} + o \mathopen{}\mathclose{ \left\lparen 1 \right\rparen }
    \mathopen{}\mathclose{ \left\lparen Y_{T} +
    G_{T}^{\mathrm{sp}} \right\rparen }, \\
  Y_{T}& \leq CF_{T} + \epsilon_{\mathrm{err}} + o \mathopen{}\mathclose{ \left\lparen 1 \right\rparen }
    \mathopen{}\mathclose{ \left\lparen Y_{T} +
  G_{T}^{\mathrm{sp}} \right\rparen }.
\end{align*}
In the first line \begin{math} D \mathopen{}\mathclose{ \left\lparen L \right\rparen } L^{ - 1/2 } \end{math} and
\begin{math} D \mathopen{}\mathclose{ \left\lparen L \right\rparen } L^{ - J + N_{\mathrm{sp}} } \end{math}
tend to zero.
In the second
\begin{math} D \mathopen{}\mathclose{ \left\lparen L \right\rparen } q \mathopen{}\mathclose{ \left\lparen L
\right\rparen } L^{ N_{\mathrm{sp}} } = o
\mathopen{}\mathclose{ \left\lparen 1 \right\rparen } \end{math}
by the choices of \begin{math} B_{G}, B_{F}, b_{h} \end{math}.
This includes \begin{math} P
\mathopen{}\mathclose{ \left\lparen
L \right\rparen } \sqrt{b_{h}} \mathopen{}\mathclose{ \left\lparen \mathcal{Y}_{G} \right\rparen
}_{\mathrm{past}} \end{math} in
Appendix~\ref{rev:release}.
In \begin{math} D \mathopen{}\mathclose{ \left\lparen L \right\rparen } q
\mathopen{}\mathclose{ \left\lparen L
\right\rparen } \mathcal{B}_{F} \end{math}
each coefficient in \begin{math} q \mathopen{}\mathclose{ \left\lparen L \right\rparen } \end{math} absorbs
the fixed logarithmic
losses of \eqref{front:pointwise}.

Substituting \begin{math} G_{T}^{\mathrm{sp}} \leq C \mathopen{}\mathclose{ \left\lparen Y_{T} +
\epsilon_{\mathrm{err}} \right\rparen } \end{math}
gives \eqref{selection:front}--\eqref{selection:head}.
Eliminate \begin{math}F_{T}\end{math} to
obtain \begin{math} \mathopen{}\mathclose{ \left\lparen 1 - \mathopen{}\mathclose{ \left\lparen 1 + C
\right\rparen } \theta_{0} \right\rparen } Y_{T}
\leq \mathopen{}\mathclose{ \left\lparen 1 + C
\right\rparen } \epsilon_{\mathrm{err}} \end{math}.
Hence \begin{math} Y_{T} < 1/2 \end{math} for small
\begin{math}h_{0}\end{math}, uniformly in \begin{math}T\end{math}.
Returning to the spatial
estimate we obtain
\begin{equation}
  \label{head:geometric}
  \mathcal{Y}_{G} \leq C hL^{ - B_{C} + N_{\mathrm{sp}} } < \tfrac{1}{2} hL^{ - B_{G} }.
\end{equation}
Equation \eqref{front:pointwise} improves the fine slope bound on the support of the front energy.
On the outer overlap \begin{math} Y \sim \rho \end{math}, use \begin{math} p_{v} = \partial_{Y}
\mathopen{}\mathclose{ \left\lparen v/Q \right\rparen } - a_{v} q_{\rho}^{\prime} \end{math} and \begin{math}
Q \sim \rho L \end{math}.
With the passive gap estimated by \eqref{mat:cohort} and \eqref{mat:upper-local} for
\begin{math} v = \phi, w \end{math} this estimates the slope norm there by \begin{math} P
\mathopen{}\mathclose{ \left\lparen L
\right\rparen } \mathcal{Y}_{G}/\rho + P \mathopen{}\mathclose{ \left\lparen L \right\rparen } \sqrt{L}
\mathopen{}\mathclose{ \left\lvert a_{v} \right\rvert } \end{math}.
Thus the fine bound also improves on the enlarged interval in \eqref{front:fineslope}. The
inequality \begin{math} B_{C} > B_{F} + C_{\mathrm{init}} \end{math} accounts for the fixed powers
implicit in these two uses of the front and spatial estimates.
This closes the geometric and
energy bounds on the same interval. Lemma~\ref{lem:rates} and \eqref{wake:energy} close the scale
and wake energy bounds.
\end{proof}

\subsubsection{Continuation and passage to infinite time}\label{selection:continuation}

As long as the section is transverse and the moment matrix is invertible,
the Euler flow from this patch determines the frame.
There is a difficulty in
choosing \begin{math}A_{R}\end{math}.
We prescribe its position at \begin{math}T\end{math}, but at this
stage we know
the bounds near the rear only up to a possible first exit.
We therefore extend
the velocity used to find \begin{math}A_{R}\end{math} beyond that exit.
\begin{proof}[Proof of Proposition~\ref{prop:continuation}\textup{(ii)}]
We continue the frame as long as the following conditions hold.
Write \begin{math} k = \lambda/h \end{math}. Fix
compact subintervals \begin{math} \mathopen{}\mathclose{ \left\lbrack v_{0}, v_{1} \right\rbrack } \end{math},
\begin{math} \mathopen{}\mathclose{ \left\lbrack k_{0}, k_{1} \right\rbrack } \end{math} of \begin{math}
\mathopen{}\mathclose{ \left\lparen 0, \infty
\right\rparen } \end{math}
containing \begin{math}c_{*}\end{math} and \begin{math}3c_{*}/4\end{math}, respectively, in their interiors.
Impose these bounds on
\begin{math} v, k \end{math} and a fixed upper bound on the inverse of the matrix of the two moment equations
in \begin{math} v, \lambda \end{math}.
The limiting matrix in Lemma~\ref{lem:rates} is invertible.
We take the
bound large enough to leave a strict margin under the estimates of that lemma.
We require the contour to cross \begin{math} X = - d_{*} \end{math} exactly twice, with outward
speed bounded away from zero at each crossing.
In the band \begin{math} \mathopen{}\mathclose{ \left\lvert X
+ d_{*} \right\rvert } < \delta_{T} \end{math} the
arcs must be separated vertically by at least \begin{math}\delta_{T}\end{math} and satisfy \begin{math}
\mathopen{}\mathclose{ \left\lvert dX/d \ell \right\rvert } \geq 1/2 \end{math}.

These conditions involve the physical contour and the frame alone.
We choose the
bounds so they hold strictly initially and whenever the estimates of Sections~\ref{sec:material}
and~\ref{sec:coupled} hold.
To choose \begin{math}\delta_{T}\end{math}, recall that on the body side the slopes are
\begin{math} o \mathopen{}\mathclose{ \left\lparen 1 \right\rparen } \end{math} and the separation is at least
\begin{math}ch\end{math} by \eqref{release:stationaryjets}, the spatial estimate and
\eqref{mat:left-speed}--\eqref{mat:left-height} with the subsequent slope bound.
On the wake side,
points within \begin{math}2\delta_{T}\end{math} of the section have travelled for at most
\begin{math}C\delta_{T}\end{math} since crossing or starting in the initial collar
(Lemma~\ref{lem:wakeinventory}).
The common modulus of continuity of the unit tangents in
Lemma~\ref{continuation:lemma} thus gives
\begin{math} \mathopen{}\mathclose{ \left\lvert dX/d \ell \right\rvert } > 3/4 \end{math} and strict
separation for small
\begin{math}\delta_{T}\end{math}.
We take half this width so that the bounds hold on the closed band.

Let \begin{math} \mathopen{}\mathclose{ \left\lbrack \tau_{0}, T_{*} \right\rbrack } \end{math}, \begin{math}
T_{*} \leq T
\end{math}, be the maximal initial interval with
these closed conditions.
To see that it contains its right endpoint, first bound the scales.
Since \begin{math} \mathopen{}\mathclose{ \left\lparen h^{-1} \right\rparen }^{\prime} = v + k \end{math}, we have
\begin{equation*}
  \mathopen{}\mathclose{ \left\lparen v_{0} + k_{0} \right\rparen } \mathopen{}\mathclose{ \left\lparen \tau -
    \tau_{0} \right\rparen }
  \leq \frac{1}{h \mathopen{}\mathclose{ \left\lparen \tau \right\rparen } } - \frac{1}{h_{0}}
  \leq \mathopen{}\mathclose{ \left\lparen v_{1} + k_{1} \right\rparen } \mathopen{}\mathclose{ \left\lparen
    \tau - \tau_{0} \right\rparen }.
\end{equation*}
For this fixed \begin{math}T\end{math}, \begin{math}h\end{math} stays bounded away from zero. Also
\begin{equation*}
  R_{0} \leq R \mathopen{}\mathclose{ \left\lparen \tau \right\rparen } \leq R_{0}
  \exp \mathopen{}\mathclose{ \left\lparen h_{0} v_{1} \mathopen{}\mathclose{ \left\lparen \tau - \tau_{0}
    \right\rparen } \right\rparen },
  \qquad \delta \mathopen{}\mathclose{ \left\lparen \tau \right\rparen } = h
    \mathopen{}\mathclose{ \left\lparen \tau \right\rparen } R \mathopen{}\mathclose{ \left\lparen
    \tau \right\rparen }.
\end{equation*}
The scales and the physical time \begin{math}t\end{math}, with \begin{math} dt/d \tau = 1/R \end{math}, therefore
have limits
at the endpoint. Lemma~\ref{continuation:lemma} gives continuity of the contour in \begin{math}C^{1}\end{math}.
The two arcs in the band stay separated and transverse. A third crossing at the endpoint
would also be transverse and so would have occurred earlier.
Thus the section traces and the
fluxes in the two moment equations have limits.
The bound on the inverse matrix then
gives limits for the two rates.
If all
the conditions are strict there, the implicit function theorem continues the frame.
Indeed, differentiating the two moments with respect to time gives the same matrix
up to the invertible change from the derivatives of the two scales to \begin{math} v, \lambda \end{math}.

If \begin{math} T_{*} < T \end{math}, extend \begin{math} v, k \end{math} by their endpoint values and integrate
\begin{math} \mathopen{}\mathclose{ \left\lparen h^{-1} \right\rparen }^{\prime} = v + k \end{math},
\begin{math} R^{\prime} = hvR \end{math},
\begin{math} \delta = hR \end{math} up to
\begin{math}T\end{math}.
Evaluate the physical velocity in
these coordinates and denote its horizontal component on the wall, including the
frame motion, by \begin{math}u^{\mathrm{aux}}\end{math}.
It agrees with \begin{math}u_{f}\end{math} up to
\begin{math}T_{*}\end{math}. Put
\begin{math} \ell = r_{J} \mathopen{}\mathclose{ \left\lparen h \right\rparen } /L_{h} \end{math} and \begin{math} q =
\mathopen{}\mathclose{ \left\lparen X + 1 \right\rparen } /\ell \end{math}.
The equation for \begin{math}q\end{math} is
\begin{math} q^{\prime} = L_{h} b \mathopen{}\mathclose{ \left\lparen \tau, q \right\rparen } \end{math}, where
\begin{equation*}
  b \mathopen{}\mathclose{ \left\lparen \tau, q \right\rparen } = \frac{u^{\mathrm{aux}}
    \mathopen{}\mathclose{ \left\lparen \tau, - 1 + \ell q
    \right\rparen } }{\ell L_{h}}
  - \frac{\ell^{\prime}}{\ell L_{h}}q.
\end{equation*}
On the interval where the full estimates hold we have \begin{math} \ell^{\prime}/\ell = O
\mathopen{}\mathclose{ \left\lparen h
\right\rparen } \end{math} by
Lemma~\ref{ref:sharp-parameter}.
Hence \eqref{mat:rear-field} gives \begin{math} \mathopen{}\mathclose{ \left\lvert b
\mathopen{}\mathclose{ \left\lparen \tau, 0 \right\rparen } \right\rvert } \leq C \end{math} and \begin{math}
0 < c_{\mathrm{b}} \leq
\partial_{q} b \leq C_{\mathrm{b}} \end{math}.
Choose \begin{math}K\end{math} large so that
\begin{math} \pm b \mathopen{}\mathclose{ \left\lparen \tau, \pm K \right\rparen } \geq \eta_{\mathrm{b}} > 0
\end{math}, then
\begin{math}h_{0}\end{math} small so that the tube lies in the diameter of
Lemma~\ref{lem:rearfield}.

For \begin{math} \mathopen{}\mathclose{ \left\lvert q \right\rvert } \leq K \end{math} project \begin{math} b
\mathopen{}\mathclose{ \left\lparen
\tau, q \right\rparen } \end{math} onto the interval
\begin{equation*}
  \mathopen{}\mathclose{ \left\lbrack \eta_{\mathrm{b}} - C_{\mathrm{b}} \mathopen{}\mathclose{ \left\lparen
    K - q \right\rparen }, \; -
    \eta_{\mathrm{b}} + C_{\mathrm{b}} \mathopen{}\mathclose{ \left\lparen K + q \right\rparen } \right\rbrack }
\end{equation*}
and call the resulting function \begin{math}b_{\mathrm{ext}}\end{math}.
The interval is nonempty since
\begin{math} KC_{\mathrm{b}} > \eta_{\mathrm{b}} \end{math}.
Whenever the preceding bounds hold, integration of
\begin{math} \partial_{q} b \leq C_{\mathrm{b}} \end{math} from the two endpoints shows that the projection leaves
\begin{math}b\end{math} unchanged.
For the fixed finite interval the physical patch stays a positive distance
from the symmetry line by Lemma~\ref{selection:flow}.
Its velocity is therefore smooth
in the space variable near the line.
In particular \begin{math}b_{\mathrm{ext}}\end{math} is continuous in
time and Lipschitz in \begin{math}q\end{math} on this compact strip.
No uniform bound on that Lipschitz
constant is needed.

Solve \begin{math} q^{\prime} = L_{h} b_{\mathrm{ext}} \mathopen{}\mathclose{ \left\lparen \tau, q
\right\rparen } \end{math} backwards from
\begin{math} q \mathopen{}\mathclose{ \left\lparen T \right\rparen } = 0 \end{math} and set
\begin{math} A_{R} = - 1 + \ell q \end{math}.
The signs at \begin{math} q = \pm K \end{math} keep the solution in
the strip. Thus
\begin{math} \mathopen{}\mathclose{ \left\lvert A_{R} + 1 \right\rvert } \leq K \ell \end{math} throughout,
and the physical
equation holds whenever the hypotheses
of Lemma~\ref{lem:rearfield} hold before \begin{math}T_{*}\end{math}.

We can now apply the estimates starting at \begin{math}\tau_{0}\end{math}. Indeed, as observed after
\eqref{mat:rear-inverse}, the lower boundary is initially flat on an interval containing both exits for
every \begin{math}A_{R}\end{math} in the tube.
Thus the initial estimates in part~\textup{(i)} hold for
the trajectory just chosen.

As long as the bounds of Subsection~\ref{sec:bootstrap-summary} hold, the rear field satisfies
\eqref{mat:rear-field}, so \begin{math}A_{R}\end{math} solves \eqref{mat:rear-inverse}.
On this interval
Section~\ref{sec:material} improves the estimates for the gap and the turn, and part~\textup{(i)} improves
those for the boundary, the scales and the wake.
By Lemma~\ref{continuation:lemma} we can continue the
contour and use the current identity up to \begin{math}T_{*}\end{math}.
The bounds defining \begin{math}T_{*}\end{math} are then strict at that time by Lemma~\ref{lem:rates} and
the section estimates above.
Hence \begin{math} T_{*} = T \end{math}.
\end{proof}

\begin{proof}[Completion of the proof of Theorem~\ref{thm:main}]
Let \begin{math} T = T_{n} \to \infty \end{math} in Proposition~\ref{prop:continuation}\textup{(ii)}. By
uniqueness of the Euler flow and local uniqueness for the moment equations, the physical solution and its
frame agree on overlapping intervals.
We need only pass to the limit in the rear trajectory. For
\begin{math} T_{n} \geq S \end{math} this trajectory solves the physical equation up to
\begin{math}S\end{math}, and the velocity bound in the tube gives equicontinuity. A diagonal subsequence
therefore
converges on compact intervals to a solution of \eqref{mat:rear-inverse}.

The expansion of the flow in the tube gives uniqueness of this limit. Indeed, for two such trajectories
the mean value theorem and \eqref{mat:rear-field} give
\begin{equation*}
  \frac{d}{d \tau} \mathopen{}\mathclose{ \left\lvert A_{R}^{ \mathopen{}\mathclose{ \left\lparen 1
    \right\rparen } } - A_{R}^{ \mathopen{}\mathclose{ \left\lparen 2
    \right\rparen } } \right\rvert }^{2}
  \geq 2cL_{h} \mathopen{}\mathclose{ \left\lparen \tau \right\rparen } \mathopen{}\mathclose{ \left\lvert
    A_{R}^{ \mathopen{}\mathclose{ \left\lparen 1 \right\rparen } } -
    A_{R}^{ \mathopen{}\mathclose{ \left\lparen 2 \right\rparen } } \right\rvert }^{2}.
\end{equation*}
Integrating from \begin{math}\tau\end{math} to \begin{math} s > \tau \end{math} and bounding the
separation at \begin{math}s\end{math} by the width of the tube, we obtain
\begin{equation*}
  \mathopen{}\mathclose{ \left\lvert A_{R}^{ \mathopen{}\mathclose{ \left\lparen 1 \right\rparen } }
    \mathopen{}\mathclose{ \left\lparen \tau \right\rparen } - A_{R}^{
    \mathopen{}\mathclose{ \left\lparen 2 \right\rparen } } \mathopen{}\mathclose{ \left\lparen \tau
      \right\rparen } \right\rvert }
  \leq 2K \ell \mathopen{}\mathclose{ \left\lparen s \right\rparen } \exp \mathopen{}\mathclose{ \left\lparen
    - c\int_{\tau}^{s}L_{h} \mathopen{}\mathclose{ \left\lparen u
    \right\rparen } \,du \right\rparen }.
\end{equation*}
Letting \begin{math} s \to \infty \end{math} we see that the trajectories coincide.

For the physical estimates on \begin{math} \mathopen{}\mathclose{ \left\lbrack \tau_{0}, S \right\rbrack }
\end{math} it suffices
to take any \begin{math} T_{n} \geq S \end{math}.
In particular, the support bound and \eqref{body:area}
give
\begin{equation*}
 \lVert f_{B} - \mathbf{1}_{D}\rVert_{1} \leq hP\lparen L\rparen, \qquad f_{B} = 0\quad\text{for }X > M.
\end{equation*}
The section is crossed only towards the wake. Lemma~\ref{lem:wakeheight} bounds
its height along the outgoing trajectories.
The separation estimate
\eqref{continuation:chords} keeps the patch above the wall at every finite time.

Since \begin{math}S\end{math} is arbitrary, \eqref{wake:errors} and the argument
leading to \eqref{wake:radius} give unbounded physical time and
\eqref{intro:radius}--\eqref{intro:width}.
The area bound above gives \eqref{intro:profile} since
\begin{math} hP \mathopen{}\mathclose{ \left\lparen L \right\rparen } \to0 \end{math}, and the height
estimate gives \eqref{intro:wake}.
Since
\begin{math} \int f_{B} \to \mathopen{}\mathclose{ \left\lvert D \right\rvert } \end{math}, the upper body
has volume per
unit angle
\begin{equation*}
  V_{B} \mathopen{}\mathclose{ \left\lparen t \right\rparen } = R \mathopen{}\mathclose{ \left\lparen t
    \right\rparen } \delta \mathopen{}\mathclose{ \left\lparen t
    \right\rparen }^{2} \int f_{B}
  = \frac{16C_{*} \mathopen{}\mathclose{ \left\lvert D \right\rvert } }{9c_{*}^{2}}\,t^{ - 2/3 } + o
    \mathopen{}\mathclose{ \left\lparen t^{ - 2/3 }
    \right\rparen }.
\end{equation*}
By incompressibility and one-way crossing the volume shed from \begin{math}t\end{math} to
\begin{math} \gamma t \end{math} is \begin{math} V_{B} \mathopen{}\mathclose{ \left\lparen t \right\rparen }
- V_{B} \mathopen{}\mathclose{ \left\lparen \gamma t
\right\rparen } \end{math}.
Finally, the wake lies behind the section and the body satisfies
\begin{math} X \leq M \end{math}.
By reflection the same radial bound holds for the
lower patch.
Since \begin{math} \mathopen{}\mathclose{ \left\lvert \omega \right\rvert } = r \end{math} on
the patches and
\begin{math}R^{2}\end{math} is the
weighted average in \eqref{intro:fit},
\begin{equation*}
  R \leq \mathopen{}\mathclose{ \left\lVert \omega \mathopen{}\mathclose{ \left\lparen t \right\rparen }
    \right\rVert }_{\infty} \leq R \sqrt{1 + 2hM}
    \leq R + M \delta.
\end{equation*}
Hence \begin{math} \mathopen{}\mathclose{ \left\lVert \omega \mathopen{}\mathclose{ \left\lparen t
\right\rparen } \right\rVert }_{\infty} = C_{*}t^{
4/3 } \mathopen{}\mathclose{ \left\lparen 1 + o \mathopen{}\mathclose{ \left\lparen 1 \right\rparen }
\right\rparen } \end{math}
by \eqref{intro:radius}.
For fixed \begin{math} 2 \leq p < \infty \end{math}
one also obtains
\begin{equation*}
  R^{ p + 1 } \delta^{2}
  \lesssim \int_{\mathbb{R}^{3}} \mathopen{}\mathclose{ \left\lvert \omega
    \mathopen{}\mathclose{ \left\lparen t \right\rparen } \right\rvert }^{p}\,dx
  \leq 2\pi \mathopen{}\mathclose{ \left\lVert \omega \mathopen{}\mathclose{ \left\lparen t \right\rparen }
    \right\rVert }_{\infty}^{ p - 2 }
    \mathcal{P}_{2} \mathopen{}\mathclose{ \left\lparen t \right\rparen }
  \lesssim t^{ \mathopen{}\mathclose{ \left\lparen 4p - 2 \right\rparen } /3 }
\end{equation*}
for large \begin{math}t\end{math}.
The first inequality follows by integration on the
heads, where \begin{math}r/R\end{math} tends uniformly to one.
The two end quantities
are of the same order by \eqref{intro:radius}--\eqref{intro:width}.
\end{proof}

\appendix

\section{The outflow section}\label{rev:release}

To compute the velocity on the body we continued its upper graph across the outflow section. In
Proposition~\ref{revwake:prop:field} we bound the error this introduces, up to two spatial derivatives.
The second derivative requires some care near the section.
We follow the curvature of the outgoing edge by
transport and use \eqref{guide:joined} to integrate the twice differentiated kernel.
\begin{proposition}\label{revwake:prop:field}
On an intrinsic time interval \begin{math}I\end{math} of length at most one with \begin{math} h \sim H
\end{math}, put \begin{math} L = \log \mathopen{}\mathclose{ \left\lparen e/H \right\rparen } \end{math} and
\begin{math} b = e^{
- \sqrt{L} } \end{math}.
Assume the bounds of Subsection~\ref{revwake:sec:emittedcurvature} on the
upstream graph, the outgoing speed, the lower gap and the separated volume.
Use the stationary graph
\eqref{release:stationaryjets} on both sides of the section.

Take the downstream coordinate to vanish at the section and observe the velocity at \begin{math} - \xi
\end{math} on the retained side.
Denote by \begin{math}U_{\mathrm{diff}}\end{math} the difference of the
velocities induced there by the actual and continued upper strips, restricting the source to \begin{math}
0 < y < b \mathopen{}\mathclose{ \left\lparen \tau \right\rparen } = b_{ h \mathopen{}\mathclose{ \left\lparen
\tau \right\rparen } } \end{math}.
We use
the continuation of Subsection~\ref{revwake:sec:completion}.
Since \begin{math} \log
\mathopen{}\mathclose{ \left\lparen e/h
\mathopen{}\mathclose{ \left\lparen \tau \right\rparen } \right\rparen } = L + O
\mathopen{}\mathclose{ \left\lparen 1 \right\rparen } \end{math}, we
have \begin{math} b \mathopen{}\mathclose{ \left\lparen \tau \right\rparen } /b = 1 + O
\mathopen{}\mathclose{ \left\lparen L^{ - 1/2 } \right\rparen }
\end{math}.
Set \begin{math} B_{I} = P \mathopen{}\mathclose{ \left\lparen L \right\rparen }
\mathopen{}\mathclose{ \left\lparen H + U_{\mathrm{past}}
+ I_{\mathrm{prep}} \right\rparen } \end{math} with the inputs of Lemma~\ref{lem:releasecurvature}.
For a
fixed small \begin{math} c > 0 \end{math} we have
\begin{align}
  \mathopen{}\mathclose{ \left\lVert \sup_{Y} \mathopen{}\mathclose{ \left\lvert \nabla^{2} U_{\mathrm{diff}}
    \mathopen{}\mathclose{ \left\lparen - \xi, Y \right\rparen }
    \right\rvert }
  \right\rVert }_{ L^{2} \mathopen{}\mathclose{ \left\lparen I \times \mathopen{}\mathclose{ \left\lparen 0, c
    \right\rparen } \right\rparen } }
  & \leq C B_{I} \sqrt{b}, \label{revwake:mainfield}\\
  \sup_{ \tau \in I } \mathopen{}\mathclose{ \left\lVert \nabla U_{\mathrm{diff}} \right\rVert }_{\infty}
  + b^{-1} \sup_{ \tau \in I } \mathopen{}\mathclose{ \left\lVert U_{\mathrm{diff}} \right\rVert }_{\infty}
  & \leq C B_{I} \sqrt{b}.\label{revwake:mainlow}
\end{align}
At heights comparable to \begin{math}H\end{math} the lower gap adds
\begin{math} O \mathopen{}\mathclose{ \left\lparen H^{ N_{\mathrm{gap}} - C } \right\rparen } \end{math}. Beyond
\begin{math} b \mathopen{}\mathclose{ \left\lparen \tau \right\rparen } \end{math} the local wake and
continuation contribute
\begin{math} O \mathopen{}\mathclose{ \left\lparen H^{ 3/2 } b^{ - N } \right\rparen } \end{math} and the
distant centered wake obeys
\eqref{wake:returns}.
In particular, for any fixed \begin{math}B_{0}\end{math}, all resulting
centered errors are \begin{math} o \mathopen{}\mathclose{ \left\lparen HL^{ - B_{0} } \right\rparen } \end{math}.
\end{proposition}

We follow a short piece of the edge as it crosses the section.
By contracting the interval at both ends we
can estimate its interior using only data carried into it by the flow.
\begin{lemma}\label{lem:coarsecollar}
On a passage of duration \begin{math} O \mathopen{}\mathclose{ \left\lparen b \right\rparen } \end{math} with
the scales of
Proposition~\ref{revwake:prop:field}, assume the upstream and prepared initial bounds and a
positive relative downstream speed \begin{math} c_{0} \leq B \leq c_{1} \end{math}. Let
\begin{math} \mathopen{}\mathclose{ \left\lparen l \mathopen{}\mathclose{ \left\lparen \tau \right\rparen }, r
\mathopen{}\mathclose{ \left\lparen \tau \right\rparen }
\right\rparen } \end{math} contract with
endpoint speeds \begin{math} c_{1} + \nu, c_{0} - \nu \end{math}, where
\begin{math} 0 < \nu < c_{0}/2 \end{math}.
Denote its initial width by
\begin{math}A_{*}\end{math} and suppose \begin{math} r \mathopen{}\mathclose{ \left\lparen \tau
\right\rparen } - l \mathopen{}\mathclose{ \left\lparen \tau
\right\rparen } \sim A_{*} \sim b \end{math} throughout the passage. Set
\begin{equation*}
  d = \min \mathopen{}\mathclose{ \left\lparen x - l, r - x \right\rparen }, \qquad W =
    \mathopen{}\mathclose{ \left\lparen d/A_{*} \right\rparen }^{2}, \qquad
  k = g_{ xx }, \qquad E = \int_{l}^{r} W^{2} k^{2}\,dx.
\end{equation*}
Under a provisional uniform slope bound and \begin{math} \sqrt{E} \leq H^{-3} \end{math}, the
passage adds at most \begin{math} C \mathopen{}\mathclose{ \left\lparen b^{ 3/2 }/H + \sqrt{b}
\right\rparen } \end{math} to
\begin{math}\sqrt{E}\end{math}.
On the interior traversed by the outgoing particles we have
\begin{math} g \sim h \end{math}, \begin{math} \mathopen{}\mathclose{ \left\lvert g_{x} \right\rvert } \leq C
\mathopen{}\mathclose{ \left\lparen hP
\mathopen{}\mathclose{ \left\lparen L \right\rparen } + bL \right\rparen } \end{math} and a bounded
entrance-to-exit time Jacobian.
\end{lemma}

\begin{proof}
At the section \begin{math} g \sim h \end{math}.
The bound \begin{math} \mathopen{}\mathclose{ \left\lvert
V^{Y} \right\rvert }
  \leq CY \log \mathopen{}\mathclose{ \left\lparen e/Y \right\rparen } \end{math} preserves this comparison and the
microscopic lower gap for times \begin{math} O \mathopen{}\mathclose{ \left\lparen b \right\rparen } \end{math}.

To cover \begin{math} \mathopen{}\mathclose{ \left\lbrack 0, 8b \mathopen{}\mathclose{ \left\lparen \tau
\right\rparen } \right\rbrack } \end{math} at
the observation time, follow the endpoints of \begin{math} \mathopen{}\mathclose{ \left\lparen - b, 12b
\right\rparen } \end{math}
backwards for \begin{math}Kb\end{math} time units, stopping at \begin{math}\tau_{0}\end{math} if reached earlier.
Choose \begin{math}K\end{math} with \begin{math} \mathopen{}\mathclose{ \left\lparen c_{0} - \nu \right\rparen } K > 12
\end{math}.
The initial interval then lies upstream unless
we reach \begin{math}\tau_{0}\end{math}, in which case we also use the prepared collar of
Subsection~\ref{wake:section}.
In both cases the initial norm
of \begin{math}k\end{math} is at most \begin{math} HP \mathopen{}\mathclose{ \left\lparen L \right\rparen }
\end{math} and
\begin{math} A_{*} \sim b \end{math}.

We use the curvature estimate following Lemma~\ref{rear:trace}, now with
\begin{math}W\end{math} in place of \begin{math}d^{4}\end{math}.
In this case both endpoints move. Writing
\begin{math} D_{\tau} = \partial_{\tau} + B\partial_{x} \end{math}, we have
\begin{equation*}
  D_{\tau} \mathopen{}\mathclose{ \left\lparen x - l \right\rparen } = B - c_{1} - \nu \leq - \nu, \qquad
  D_{\tau} \mathopen{}\mathclose{ \left\lparen r - x \right\rparen } = c_{0} - \nu - B \leq - \nu.
\end{equation*}
It follows that \begin{math} D_{\tau} \log W = 2D_{\tau}d/d \leq - 2\nu/d \end{math} almost
everywhere.
Since \begin{math}W\end{math} vanishes at both endpoints we obtain
\begin{equation*}
  \tfrac{1}{2} E^{\prime} = \int_{l}^{r} W^{2} k D_{\tau} k\,dx +
  \int_{l}^{r} W^{2} k^{2} \mathopen{}\mathclose{ \left\lparen \tfrac{1}{2} \partial_{x} B + 2D_{\tau} d/d
    \right\rparen } \,dx.
\end{equation*}
On cells of radius \begin{math} c \min \mathopen{}\mathclose{ \left\lparen d, H \right\rparen } \end{math}
the provisional curvature
bound gives a tangent oscillation at most
\begin{math} CH^{-3} \mathopen{}\mathclose{ \left\lparen A_{*}/d \right\rparen }^{2} \sqrt{s} \end{math}, so
tangent subtraction gives
\begin{math} \mathopen{}\mathclose{ \left\lvert \partial_{x} B \right\rvert } +
\mathopen{}\mathclose{ \left\lvert \nabla V \right\rvert } \leq C
\Lambda \end{math}, \begin{math} \Lambda = 1 + L +
\log \mathopen{}\mathclose{ \left\lparen A_{*}/d \right\rparen } \end{math}.
In \begin{math} D_{\tau} k =
\partial_{x}^{2} V^{Y} -
g_{x} \partial_{x}^{2} B - 2k \partial_{x} B \end{math} the local layer is bounded by
\begin{math} C \mathopen{}\mathclose{ \left\lVert k \right\rVert }_{2} \end{math} on the enlarged cell
after one transfer
as in Lemma~\ref{prelim:cauchy}(i), and the cutoff and outside sources cost
\begin{math} C \mathopen{}\mathclose{ \left\lparen H^{-1} + d^{-1} \right\rparen } \end{math} by
Lemma~\ref{refpatch:kernel}. Since
\begin{math} \mathopen{}\mathclose{ \left\lVert W \mathopen{}\mathclose{ \left\lparen H^{-1} + d^{-1}
\right\rparen } \right\rVert }_{2} \leq C \mathopen{}\mathclose{ \left\lparen
\sqrt{b}/H + 1/\sqrt{b} \right\rparen } \end{math},
\begin{equation*}
  \tfrac{1}{2} E^{\prime} + 2 \nu \int_{l}^{r} W^{2} k^{2}/d
  \leq C \int_{l}^{r} \Lambda W^{2} k^{2} + C \sqrt{E}\,\mathopen{}\mathclose{ \left\lparen \sqrt{b}/H +
    1/\sqrt{b} \right\rparen },
\end{equation*}
where the first integral on the right is absorbed on the left since
\begin{math} d \Lambda \leq C A_{*} \mathopen{}\mathclose{ \left\lparen 1 + L \right\rparen } = o
\mathopen{}\mathclose{ \left\lparen 1 \right\rparen }
\end{math}.
For any \begin{math} \epsilon > 0 \end{math} we then have
\begin{equation*}
  \frac{d}{d \tau} \sqrt{E + \epsilon}
  \leq C \mathopen{}\mathclose{ \left\lparen \frac{\sqrt{b}}{H} + \frac{1}{\sqrt{b}} \right\rparen }.
\end{equation*}
Integrating over a time \begin{math} O \mathopen{}\mathclose{ \left\lparen b \right\rparen } \end{math} and
letting \begin{math}\epsilon\end{math} tend to zero gives
an increment at most \begin{math} C \mathopen{}\mathclose{ \left\lparen b^{ 3/2 }/H + \sqrt{b}
\right\rparen } = o \mathopen{}\mathclose{ \left\lparen
H^{-3} \right\rparen } \end{math} in \begin{math}\sqrt{E}\end{math}.

It remains to integrate the velocity gradient along a trajectory. A particle arriving in \begin{math}
\mathopen{}\mathclose{ \left\lbrack 0, 8b \mathopen{}\mathclose{ \left\lparen \tau \right\rparen }
\right\rbrack } \end{math} satisfies \begin{math} d
\geq cb \end{math} at arrival and throughout the preceding passage, so the integral is \begin{math} O
\mathopen{}\mathclose{ \left\lparen bL \right\rparen } \end{math}.
The difficulty is that a particle stopped
earlier can be
arbitrarily close to an endpoint.

Let \begin{math}t\end{math} be the stopping time and \begin{math}\Delta\end{math} the time spent in the interval.
Since \begin{math} D_{\tau}d \leq - \nu \end{math}, along this trajectory
\begin{equation*}
  d \mathopen{}\mathclose{ \left\lparen u \right\rparen } \geq d \mathopen{}\mathclose{ \left\lparen t
    \right\rparen } + \nu \mathopen{}\mathclose{ \left\lparen t - u
    \right\rparen } \geq \nu \mathopen{}\mathclose{ \left\lparen t - u \right\rparen }, \qquad t - \Delta \leq u < t.
\end{equation*}
Consequently
\begin{align*}
  \int_{ t - \Delta }^{t} \Lambda\,du
  & \leq \mathopen{}\mathclose{ \left\lparen 1 + L \right\rparen } \Delta + \int_{0}^{\Delta} \log
    \frac{A_{*}}{\nu s}\,ds\\
  & = \mathopen{}\mathclose{ \left\lparen 1 + L \right\rparen } \Delta + \Delta
    \mathopen{}\mathclose{ \left\lparen 1 + \log \frac{A_{*}}{\nu\Delta} \right\rparen }
  \leq CbL.
\end{align*}
Since \begin{math} A_{*} \sim b \end{math} and \begin{math} 0 \leq \nu\Delta/A_{*}\leq1 \end{math}, the last
bound holds uniformly as \begin{math} d \mathopen{}\mathclose{ \left\lparen t \right\rparen } \end{math} tends to zero.

The tangent equation now gives the slope bound.
The spatial Jacobian is \begin{math} \exp
\mathopen{}\mathclose{ \left\lparen
\int_{ t - \Delta }^{t}\partial_{x}B\,du \right\rparen } = \exp \mathopen{}\mathclose{ \left\lparen O
\mathopen{}\mathclose{ \left\lparen bL
\right\rparen } \right\rparen } \end{math}.
For the time Jacobian we multiply this expression by the ratio
of the relative speeds at entry and exit.
Both speeds are bounded above and away from zero, which improves
the provisional bounds.
\end{proof}

\subsection{Slope and curvature of the outgoing upper edge}
\label{revwake:sec:emittedcurvature}

The curvature in the wake depends on the slope carried across the section.

Measure horizontal distance \begin{math}x\end{math} from the section, taking it positive
downstream.
For the upper edge \begin{math}g\end{math} set \begin{math} p = g_{x} \end{math} and
\begin{math} k = g_{ xx } \end{math}.
We shall use
the scales \begin{math} L \mathopen{}\mathclose{ \left\lparen \tau \right\rparen } = \log
\mathopen{}\mathclose{ \left\lparen e/h \mathopen{}\mathclose{ \left\lparen
\tau \right\rparen } \right\rparen } \end{math} and \begin{math} b \mathopen{}\mathclose{ \left\lparen \tau
\right\rparen } = e^{ -
\sqrt{L \mathopen{}\mathclose{ \left\lparen \tau
\right\rparen } } } \end{math}.

On the fixed upstream chart \begin{math} \mathopen{}\mathclose{ \left\lparen - 2c_{0}, 0 \right\rparen } \end{math} let
\begin{equation*}
  U_{I} = \operatorname*{ess\,sup}_{ \tau \in I }
  \mathopen{}\mathclose{ \left\lparen \mathopen{}\mathclose{ \left\lVert p \mathopen{}\mathclose{ \left\lparen
    \tau \right\rparen } \right\rVert }_{\infty} + \mathopen{}\mathclose{ \left\lVert k
  \mathopen{}\mathclose{ \left\lparen \tau \right\rparen } \right\rVert }_{2} \right\rparen }.
\end{equation*}
Since \begin{math} g \sim h \end{math} and \begin{math} h \sim H \end{math} on \begin{math}I\end{math},
recovery of the graph from the area
displacement gives \begin{math} U_{I} \leq HP \mathopen{}\mathclose{ \left\lparen L \right\rparen } \end{math}.
We keep
\begin{math}U_{I}\end{math} in the estimates below to
see how the traces depend on the upstream data.

On \begin{math} \mathopen{}\mathclose{ \left\lparen 0, 8b \mathopen{}\mathclose{ \left\lparen \tau
\right\rparen } \right\rparen } \end{math} we have, by
Lemmas~\ref{lem:coarsecollar}
and~\ref{prelim:cauchy}(ii),
\begin{equation*}
  g \sim h, \qquad \mathopen{}\mathclose{ \left\lvert p \right\rvert } \leq \varepsilon = CbL + U_{ I^{*} }, \qquad
  \mathopen{}\mathclose{ \left\lVert k \right\rVert }_{2} \leq h^{ - M_{0} }, \qquad
    \mathopen{}\mathclose{ \left\lvert D_{x} B \right\rvert } \leq CL.
\end{equation*}
Here the bound for \begin{math}k\end{math} is only polynomial in \begin{math}h^{-1}\end{math}.
We restrict
to \begin{math} \mathopen{}\mathclose{ \left\lparen 0, 2b \mathopen{}\mathclose{ \left\lparen \tau
\right\rparen } \right\rparen } \end{math} and use the
transport equation to improve this estimate
and bound both traces at \begin{math} x = 0 \end{math}.

\begin{lemma}\label{lem:releasecurvature}
Under the upstream, initial, and geometric bounds above, let
\begin{math}U_{\mathrm{past}}\end{math} be the past unit-interval envelope of
\begin{math}U_{I}\end{math}, with the slow time weight in Section~\ref{head:section}, and let
\begin{math}I_{\mathrm{prep}}\end{math} be the corresponding decayed prepared curvature and
slope norm in the initial downstream chart. Then
\begin{align}
  \sum_{ j = 0 }^{2}
  \mathopen{}\mathclose{ \left\lVert \partial_{x}^{j} g \right\rVert }_{ L^{2}
    \mathopen{}\mathclose{ \left\lparen I\,;\,L^{2} \mathopen{}\mathclose{ \left\lparen 0, 2b
  \mathopen{}\mathclose{ \left\lparen \tau \right\rparen } \right\rparen } \right\rparen } }&
  \leq P \mathopen{}\mathclose{ \left\lparen L \right\rparen } \sqrt{b}\,\mathopen{}\mathclose{ \left\lparen H
    + U_{\mathrm{past}} + I_{\mathrm{prep}}
    \right\rparen },
  \label{revwake:curv:physicalbulk}\\
  \mathopen{}\mathclose{ \left\lVert p \mathopen{}\mathclose{ \left\lparen \cdot, 0 \right\rparen }
    \right\rVert }_{ L^{2} \mathopen{}\mathclose{ \left\lparen I
    \right\rparen } } + \mathopen{}\mathclose{ \left\lVert k
  \mathopen{}\mathclose{ \left\lparen \cdot, 0 \right\rparen } \right\rVert }_{ L^{2}
    \mathopen{}\mathclose{ \left\lparen I \right\rparen } }&
  \leq P \mathopen{}\mathclose{ \left\lparen L \right\rparen } \mathopen{}\mathclose{ \left\lparen H +
    U_{\mathrm{past}} + I_{\mathrm{prep}} \right\rparen }.
  \label{revwake:curv:physicaltrace}
\end{align}
The fixed-time \begin{math}H^{2}\end{math} bound has the same right side without
\begin{math}\sqrt{b}\end{math} on any interval \begin{math}I\end{math} of length at most one.
The spacetime bound also holds on
\begin{math} \mathopen{}\mathclose{ \left\lparen - 2b \mathopen{}\mathclose{ \left\lparen \tau
\right\rparen }, 0 \right\rparen } \end{math}.
\end{lemma}
\begin{proof}
Write \begin{math} D_{\tau} = \partial_{\tau} + B \partial_{x} \end{math} and let
\begin{math}D_{x}\end{math} denote differentiation along the graph. Differentiating
\begin{math} g_{\tau} + Bg_{x} = V \end{math} produces
\begin{align*}
  D_{\tau} p & = D_{x} V - pD_{x} B, \\
  D_{\tau} k & = D_{x}^{2} V - pD_{x}^{2} B - 2kD_{x} B.
\end{align*}
In the two differences on the right, take the indicated derivatives of the velocities with
\begin{math} p \mathopen{}\mathclose{ \left\lparen x \right\rparen } \end{math} held fixed.
The same local
estimates enter both
equations.

\emph{The local curvature source.} Let \begin{math}J\end{math} be an observation interval and
\begin{math}J^{*}\end{math} its fixed enlargement, of length comparable to
\begin{math}D\end{math}, with a source cutoff \begin{math}\zeta\end{math} on
\begin{math}J^{*}\end{math} equal to one near \begin{math}J\end{math}.
Filling the lower gap
costs \begin{math} O \mathopen{}\mathclose{ \left\lparen h^{ N_{\mathrm{gap}} - C } \right\rparen }
\end{math} through two velocity
derivatives.
Integrating the filled planar strip by parts in the source gives three logarithms for
\begin{math} V - p \mathopen{}\mathclose{ \left\lparen x \right\rparen } B \end{math}, with arguments
\begin{math} z - w_{j} \end{math}, where
\begin{equation*}
  z = x + ig \mathopen{}\mathclose{ \left\lparen x \right\rparen }, \qquad \mathopen{}\mathclose{ \left\lparen
    w_{1}, w_{2}, w_{3} \right\rparen } =
    \mathopen{}\mathclose{ \left\lparen y + ig
  \mathopen{}\mathclose{ \left\lparen y \right\rparen }, y - ig \mathopen{}\mathclose{ \left\lparen y
    \right\rparen }, y \right\rparen },
\end{equation*}
and coefficients \begin{math}T_{j}\end{math} equal, up to a common constant, to
\begin{math} r - p \end{math}, \begin{math} - r - p \end{math} and \begin{math}2p\end{math},
\begin{math} r = p \mathopen{}\mathclose{ \left\lparen y \right\rparen } \end{math}.
The volume integral with
\begin{math}\zeta^{\prime}\end{math}, the separated strips and the wake cost
\begin{math} Ch^{ 3/2 } D^{ - k_{\mathrm{far}} } \end{math} through two velocity derivatives for a
fixed \begin{math} k_{\mathrm{far}} \geq 6 \end{math}, by odd reflection and
Lemma~\ref{lem:wakeheight}, and a separated body field adds bounded multiples of
\begin{math}p\end{math} and \begin{math}k\end{math}.
For each branch,
\begin{equation*}
  D_{x}^{2} \int \zeta T \log \mathopen{}\mathclose{ \left\lvert z - w_{j} \right\rvert } \,dy
  = \operatorname{Re} \mathopen{}\mathclose{ \left\lbrace z^{ \prime \prime } \int \frac{\zeta T}{z - w_{j}}\,dy
  + \mathopen{}\mathclose{ \left\lparen z^{\prime} \right\rparen }^{2} \int \frac{\zeta
    \mathopen{}\mathclose{ \left\lparen T/w_{j}^{\prime}
    \right\rparen }^{\prime} +
  \zeta^{\prime} T/w_{j}^{\prime}}{z - w_{j}}\,dy \right\rbrace },
\end{equation*}
and \begin{math} \mathopen{}\mathclose{ \left\lparen T/w_{j}^{\prime} \right\rparen }^{\prime} \end{math} is
\begin{math} k \mathopen{}\mathclose{ \left\lparen y \right\rparen } \end{math} times a bounded factor on the
two upper branches and
vanishes on the third, so Lemma~\ref{prelim:cauchy}(i) bounds the source curvature in
\begin{math} L^{2} \mathopen{}\mathclose{ \left\lparen J \right\rparen } \end{math} by \begin{math} C
\mathopen{}\mathclose{ \left\lVert k \right\rVert }_{
L^{2} \mathopen{}\mathclose{ \left\lparen J^{*} \right\rparen } } \end{math}.
The term with
\begin{math} z^{ \prime \prime } = ik \mathopen{}\mathclose{ \left\lparen x \right\rparen } \end{math} is a
multiplier on
\begin{math} k \mathopen{}\mathclose{ \left\lparen x \right\rparen } \end{math}, bounded by
\begin{math}CL\end{math} by tangent
subtraction when \begin{math} D \geq ch^{\nu} \end{math}; this includes
\begin{math} - 2kD_{x} B \end{math}.

On the support of \begin{math}\zeta^{\prime}\end{math}, replace all three denominators by
\begin{math} x - y \end{math}, with error \begin{math} O \mathopen{}\mathclose{ \left\lparen h/D^{2}
\right\rparen } \end{math}. Then
\begin{equation*}
  \operatorname{Re} \mathopen{}\mathclose{ \left\lbrack \mathopen{}\mathclose{ \left\lparen 1 + ip \right\rparen }^{2}
  \mathopen{}\mathclose{ \left\lparen \frac{r - p}{1 + ir} + \frac{-r - p}{1 - ir} + 2p \right\rparen } \right\rbrack }
  = \frac{2p \mathopen{}\mathclose{ \left\lparen 3 - p^{2} \right\rparen } r^{2}}{1 + r^{2}}.
\end{equation*}
Thus, writing \begin{math}A_{D}\end{math} for averaging absolute values over the cutoff
transition, the cutoff terms are bounded by
\begin{equation}
  \label{revwake:curv:cutnormal}
  C D^{-1} \mathopen{}\mathclose{ \left\lvert p \right\rvert } A_{D} \mathopen{}\mathclose{ \left\lparen r^{2}
    \right\rparen } + C hD^{-2}
  \mathopen{}\mathclose{ \left\lparen \mathopen{}\mathclose{ \left\lvert p \right\rvert } + A_{D}
    \mathopen{}\mathclose{ \left\lvert r \right\rvert } \right\rparen }.
\end{equation}
For the axisymmetric corrections use the local meridional
coordinate of Remark~\ref{rem:ring-lift}.
The two branches
have the same source factor.
Its derivatives are \begin{math} O \mathopen{}\mathclose{ \left\lparen h
\right\rparen } \end{math} and cost
\begin{math} ChL \mathopen{}\mathclose{ \left\lparen 1 + \mathopen{}\mathclose{ \left\lvert k \right\rvert }
\right\rparen } \end{math}.
The angular
remainder has integrable third derivative,
of order \begin{math} O \mathopen{}\mathclose{ \left\lparen h^{2}/ \mathopen{}\mathclose{ \left\lvert P - Q
\right\rvert }
\right\rparen } \end{math}.
The coarse \begin{math}L^{2}\end{math} bound for \begin{math}k\end{math} suffices here.

\emph{The weighted estimate downstream.} Set
\begin{math} d = 4b \mathopen{}\mathclose{ \left\lparen \tau \right\rparen } - x \end{math}, \begin{math}
W_{j} = \mathopen{}\mathclose{ \left\lparen d/
\mathopen{}\mathclose{ \left\lparen 4b
\mathopen{}\mathclose{ \left\lparen \tau \right\rparen } \right\rparen } \right\rparen }^{ m + j } \end{math}
for \begin{math} j =
1, 2 \end{math}, and
\begin{math} X_{j} \mathopen{}\mathclose{ \left\lparen I \right\rparen } = \mathopen{}\mathclose{ \left\lVert
W_{j} \partial_{x}^{j} g \right\rVert }_{ L^{2}
\mathopen{}\mathclose{ \left\lparen I;L^{2} \mathopen{}\mathclose{ \left\lparen 0, 4b
\mathopen{}\mathclose{ \left\lparen \tau \right\rparen } \right\rparen } \right\rparen } }
\end{math}, and write
\begin{math} D_{\tau} \partial_{x}^{j} g = c_{j} \partial_{x}^{j} g + S_{j} \end{math} with the
multipliers bounded by \begin{math}CL\end{math} collected in \begin{math}c_{j}\end{math}; fix
\begin{math} 0 < \nu < 1/ \mathopen{}\mathclose{ \left\lparen 4k_{\mathrm{far}} \right\rparen } \end{math}. On
\begin{math} d \geq Ch^{\nu} \end{math} we use intervals of length
\begin{math} D \sim d \end{math}, on which \begin{math}W_{j}\end{math} is comparable to a
constant, and sum the local bounds; at \begin{math} x = 0 \end{math} the enlargements meet
\begin{math} - Cb < x < 0 \end{math}, which costs \begin{math} C_{m} U_{I} \end{math}. In
\eqref{revwake:curv:cutnormal},
\begin{math} A_{D} \mathopen{}\mathclose{ \left\lparen r^{2} \right\rparen } \leq \varepsilon^{2} \end{math} and
\begin{math} W_{2}/D \leq CW_{1}/b \end{math}, while
\begin{math} hD^{-2} \leq Ch^{ 1 - 2 \nu } \end{math}, and separated sources cost
\begin{math} o \mathopen{}\mathclose{ \left\lparen h \right\rparen } \end{math}.
On \begin{math} d < Ch^{\nu}
\end{math} the coarse
estimates give a polynomial bound \begin{math} h^{ - M_{1} } \end{math}, which is made
\begin{math} \leq h^{2} \end{math} by the taper for \begin{math}m\end{math} large.
This gives
\begin{align}
  \mathopen{}\mathclose{ \left\lVert W_{1} S_{1} \right\rVert }_{ L^{2} \mathopen{}\mathclose{ \left\lparen I
    \times \mathopen{}\mathclose{ \left\lparen 0, 4b
  \mathopen{}\mathclose{ \left\lparen \tau \right\rparen } \right\rparen } \right\rparen } } & \leq C_{m} X_{1}
    \mathopen{}\mathclose{ \left\lparen I
    \right\rparen } + P \mathopen{}\mathclose{ \left\lparen L \right\rparen }
  \mathopen{}\mathclose{ \left\lparen H + U_{I} \right\rparen }, \notag\\
  \mathopen{}\mathclose{ \left\lVert W_{2} S_{2} \right\rVert }_{ L^{2} \mathopen{}\mathclose{ \left\lparen I
    \times \mathopen{}\mathclose{ \left\lparen 0, 4b
  \mathopen{}\mathclose{ \left\lparen \tau \right\rparen } \right\rparen } \right\rparen } } & \leq C_{m}
  X_{2} \mathopen{}\mathclose{ \left\lparen I \right\rparen } + C_{m} \mathopen{}\mathclose{ \left\lparen 1 +
    \varepsilon^{2}/b \right\rparen } X_{1}
    \mathopen{}\mathclose{ \left\lparen I \right\rparen }
  + P \mathopen{}\mathclose{ \left\lparen L \right\rparen } \mathopen{}\mathclose{ \left\lparen H + U_{I}
    \right\rparen }. \label{revwake:curv:localsources}
\end{align}
In particular, this estimate uses the taper only on intervals on which it is comparable to a
constant.

\emph{Passage from the upstream trace.} Integrating along characteristics, which cross in time at
most \begin{math}Cb\end{math} with bounded Jacobian since
\begin{math} \mathopen{}\mathclose{ \left\lvert D_{x} B \right\rvert } \leq CL \end{math} and
\begin{math} bL = o \mathopen{}\mathclose{ \left\lparen 1 \right\rparen } \end{math}, and using \begin{math}
\mathopen{}\mathclose{ \left\lvert
\int_{s}^{\tau} F \right\rvert }^{2} \leq Cb \int_{s}^{\tau} \mathopen{}\mathclose{ \left\lvert F
\right\rvert }^{2} \end{math}, we obtain
\begin{equation}
  \label{revwake:curv:transit}
  X_{j} \mathopen{}\mathclose{ \left\lparen I \right\rparen } \leq C
    \sqrt{b}\,\mathopen{}\mathclose{ \left\lbrace J_{j} \mathopen{}\mathclose{ \left\lparen I^{*}
    \right\rparen } + \mathcal{I}_{j} \right\rbrace }
  + Cb \mathopen{}\mathclose{ \left\lVert W_{j} S_{j} \right\rVert }_{ L^{2}
    \mathopen{}\mathclose{ \left\lparen I^{*} \times \mathopen{}\mathclose{ \left\lparen 0, 4b
  \mathopen{}\mathclose{ \left\lparen \tau \right\rparen } \right\rparen } \right\rparen } }, \qquad
  J_{j} \mathopen{}\mathclose{ \left\lparen I \right\rparen } = \mathopen{}\mathclose{ \left\lVert
    \partial_{x}^{j} g \mathopen{}\mathclose{ \left\lparen \cdot
, 0 \right\rparen } \right\rVert }_{ L^{2} \mathopen{}\mathclose{ \left\lparen I \right\rparen } },
\end{equation}
where \begin{math}I^{*}\end{math} includes the preceding \begin{math}Cb\end{math} time units
and \begin{math} \mathcal{I}_{j} \leq h_{0} P \mathopen{}\mathclose{ \left\lparen L_{0} \right\rparen }
\end{math} counts
characteristics starting in the prepared collar; at a fixed time the factors are
\begin{math}1\end{math} and \begin{math}\sqrt{b}\end{math}.

For \begin{math}J_{j}\end{math} use the local formulas on
\begin{math} \mathopen{}\mathclose{ \left\lbrack - c_{0}, 0 \right\rbrack } \end{math}.
Keep the source up to
\begin{math}b\end{math}
and cut off in \begin{math} \mathopen{}\mathclose{ \left\lbrack b, 2b \right\rbrack } \end{math}, where
\begin{math} W_{j} \geq c_{m} \end{math}.
Replacing \begin{math}D\end{math} by
\begin{math} b + \mathopen{}\mathclose{ \left\lvert x \right\rvert } \end{math} in \eqref{revwake:curv:cutnormal} gives
\begin{equation*}
  \mathopen{}\mathclose{ \left\lVert D_{\tau} \partial_{x}^{j} g \right\rVert }_{ L^{2}
    \mathopen{}\mathclose{ \left\lparen I \times \mathopen{}\mathclose{ \left\lparen - c_{0},
  0 \right\rparen } \right\rparen } }
  \leq P \mathopen{}\mathclose{ \left\lparen L \right\rparen } \mathopen{}\mathclose{ \left\lparen H + U_{I}
    \right\rparen } + C_{m} \mathopen{}\mathclose{ \left\lparen X_{1}
    \mathopen{}\mathclose{ \left\lparen I \right\rparen } + X_{2}
  \mathopen{}\mathclose{ \left\lparen I \right\rparen } \right\rparen }.
\end{equation*}
Test the transport equation with \begin{math} \eta \mathopen{}\mathclose{ \left\lparen x \right\rparen }
\partial_{x}^{j} g \end{math},
taking \begin{math} \eta = 0 \end{math} on the left and
\begin{math} \eta \mathopen{}\mathclose{ \left\lparen 0 \right\rparen } = 1 \end{math}.
The outgoing term is
nonnegative. Young's
inequality gives \begin{math} J_{1} \mathopen{}\mathclose{ \left\lparen I \right\rparen } + J_{2}
\mathopen{}\mathclose{ \left\lparen I \right\rparen }
\leq P \mathopen{}\mathclose{ \left\lparen L
\right\rparen } \mathopen{}\mathclose{ \left\lparen H + U_{I} \right\rparen } + C_{m}
\mathopen{}\mathclose{ \left\lparen X_{1} \mathopen{}\mathclose{ \left\lparen I
\right\rparen } + X_{2} \mathopen{}\mathclose{ \left\lparen I \right\rparen }
\right\rparen } \end{math}.

Insert the estimate for \begin{math} J_{1} + J_{2} \end{math} in \eqref{revwake:curv:transit}
and take the same weighted suprema on past unit intervals.
The terms on the right involving these suprema have coefficient
\begin{math} C_{m} \mathopen{}\mathclose{ \left\lparen \sqrt{b} + b + \varepsilon^{2} \right\rparen } = o
\mathopen{}\mathclose{ \left\lparen 1
\right\rparen } \end{math}, so we can absorb them and obtain
\eqref{revwake:curv:physicalbulk}.
With this bound in the
estimate for \begin{math} J_{1} + J_{2} \end{math} we get \eqref{revwake:curv:physicaltrace}.

For the fixed-time estimate downstream use the fixed-time factors
in the characteristic estimate above.
Upstream put
\begin{math} b_{*} = \sup_{ \tau \in I } b \mathopen{}\mathclose{ \left\lparen \tau \right\rparen } \end{math} and fix
\begin{math} x_{*} \in \mathopen{}\mathclose{ \left\lbrack - 2b_{*}, 0 \right\rbrack } \end{math}.
Repeat the proof of \eqref{revwake:curv:physicaltrace} on
\begin{math} \mathopen{}\mathclose{ \left\lbrack - c_{0}, x_{*} \right\rbrack } \end{math}, taking the same
cutoff, equal to one on
\begin{math} \mathopen{}\mathclose{ \left\lbrack - c_{0}/2, 0 \right\rbrack } \end{math}.
The transport
source has already been bounded on
\begin{math} \mathopen{}\mathclose{ \left\lbrack - c_{0}, 0 \right\rbrack } \end{math}, the initial energy is
at most \begin{math}
C U_{I}^{2} \end{math} and the
outgoing speed is bounded below.
Hence for \begin{math} j = 1, 2 \end{math},
\begin{equation*}
  \sup_{-2b_{*} \leq x_{*}\leq0}\int_{I} \mathopen{}\mathclose{ \left\lvert \partial_{x}^{j} g
    \mathopen{}\mathclose{ \left\lparen \tau, x_{*}
    \right\rparen } \right\rvert }^{2}\,d \tau
  \leq C B_{I}^{2}, \qquad
  \int_{I}\int_{ -2b \mathopen{}\mathclose{ \left\lparen \tau \right\rparen } }^{0}
    \mathopen{}\mathclose{ \left\lvert \partial_{x}^{j} g \right\rvert }^{2}\,dx\,d \tau
  \leq 2C b_{*} B_{I}^{2}.
\end{equation*}
In the second estimate we integrated the first in \begin{math}x_{*}\end{math}.
As \begin{math} b_{*} \leq Cb \end{math}, this gives the factor \begin{math}\sqrt{b}\end{math} in spacetime.
The bound for \begin{math}g\end{math} follows from its height.
At fixed time we only
use the upstream bound \begin{math}U_{I}\end{math} for the derivatives.
\end{proof}

\subsection{Continuation across the section}\label{revwake:sec:completion}

We now compare this edge with its continuation in the body equation.

For \begin{math} u = g - \bar{g}_{-} \end{math} on \begin{math} y < 0 \end{math} set \begin{math} \widehat{g}
  = \bar{g}_{+} + \mathcal{E}_{\mathrm{out}} u \end{math} on
\begin{math} 0 < y < \ell_{o} \end{math}, as in Subsection~\ref{head:section}.
The two traces at
zero agree in height and slope.
Since the dilations and cutoff are fixed, the joined displacement
satisfies, for \begin{math} j = 0, 1, 2 \end{math},
\begin{equation*}
  \mathopen{}\mathclose{ \left\lVert \mathcal{E}_{\mathrm{join}} u \right\rVert }_{ H^{j}
    \mathopen{}\mathclose{ \left\lparen - 2 \ell_{o}, \ell_{o}
    \right\rparen } }
  \leq C_{j} \mathopen{}\mathclose{ \left\lVert u \right\rVert }_{ H^{j} \mathopen{}\mathclose{ \left\lparen -
    2 \ell_{o}, 0 \right\rparen } }.
\end{equation*}
The length \begin{math} b \mathopen{}\mathclose{ \left\lparen \tau \right\rparen } \end{math} enters only in
the velocity integral and
the estimates for the actual edge. On
\begin{math} 0 < y < b \mathopen{}\mathclose{ \left\lparen \tau \right\rparen } < \ell_{o}/2 \end{math} the
cutoff is one.
For the
difference \begin{math} d = g - \widehat{g} \end{math}
in \eqref{guide:joined} we obtain
\begin{equation*}
  d^{ \prime \prime } \mathopen{}\mathclose{ \left\lparen y \right\rparen } = g^{ \prime \prime }
    \mathopen{}\mathclose{ \left\lparen y \right\rparen } -
    \bar{g}_{+}^{ \prime \prime } \mathopen{}\mathclose{ \left\lparen y \right\rparen } - 3u^{ \prime \prime
      } \mathopen{}\mathclose{ \left\lparen - y
    \right\rparen } + 8u^{ \prime \prime } \mathopen{}\mathclose{ \left\lparen - 2y \right\rparen }.
\end{equation*}
The upstream arguments lie in \begin{math} \mathopen{}\mathclose{ \left\lparen - 2b
\mathopen{}\mathclose{ \left\lparen \tau \right\rparen }, 0
\right\rparen } \end{math}.
Using the upstream and downstream bounds of Lemma~\ref{lem:releasecurvature} and
\eqref{release:stationaryjets} for the stationary terms gives
\begin{equation*}
  \mathopen{}\mathclose{ \left\lVert d^{ \prime \prime } \right\rVert }_{ L^{2}
    \mathopen{}\mathclose{ \left\lparen I\,;\,L^{2} \mathopen{}\mathclose{ \left\lparen 0, b
  \mathopen{}\mathclose{ \left\lparen \tau \right\rparen } \right\rparen } \right\rparen } } \leq C B_{I}
    \sqrt{b}, \qquad
  \sup_{ \tau \in I } \mathopen{}\mathclose{ \left\lVert d^{ \prime \prime }
    \mathopen{}\mathclose{ \left\lparen \tau \right\rparen } \right\rVert }_{ L^{2}
  \mathopen{}\mathclose{ \left\lparen 0, b \mathopen{}\mathclose{ \left\lparen \tau \right\rparen }
    \right\rparen } } \leq C B_{I}.
\end{equation*}
On the fixed upstream chart the coordinate changes and \eqref{release:stationaryjets} give
\begin{equation}
  \label{release:upstream-input}
  U_{I} \leq P \mathopen{}\mathclose{ \left\lparen L \right\rparen } \mathopen{}\mathclose{ \left\lbrace H +
    \mathcal{Y}_{G} \mathopen{}\mathclose{ \left\lparen I
    \right\rparen } \right\rbrace }.
\end{equation}
The coefficient of the geometric norm in the first estimate for
\begin{math} d^{ \prime \prime } \end{math} is therefore
\begin{math} P \mathopen{}\mathclose{ \left\lparen L \right\rparen } \sqrt{b} \end{math}.

\begin{proof}[Proof of Proposition~\ref{revwake:prop:field}]
Fix \begin{math}\tau\end{math} and put \begin{math} b_{1} = b \mathopen{}\mathclose{ \left\lparen \tau
\right\rparen } \end{math}.
Insert the integral in \eqref{guide:joined} into the estimates for the direct
and reflected kernels.
At horizontal distance \begin{math} \xi + y > 0 \end{math} we get
\begin{equation*}
  \sup_{Y} \mathopen{}\mathclose{ \left\lvert \nabla^{2} U_{\mathrm{diff}}
    \mathopen{}\mathclose{ \left\lparen - \xi, Y \right\rparen } \right\rvert }
  \leq C \int_{0}^{ b_{1} } \frac{\mathopen{}\mathclose{ \left\lvert d \mathopen{}\mathclose{ \left\lparen y
    \right\rparen } \right\rvert } }{\mathopen{}\mathclose{ \left\lparen \xi +
  y \right\rparen }^{3}}\,dy
  \leq C \int_{0}^{ b_{1} } \frac{\mathopen{}\mathclose{ \left\lvert d^{ \prime \prime }
    \mathopen{}\mathclose{ \left\lparen r \right\rparen } \right\rvert } }{2
  \mathopen{}\mathclose{ \left\lparen \xi + r \right\rparen } }\,dr,
\end{equation*}
since reversing the order of integration gives the inner integral \begin{math} \int_{r}^{\infty}
\mathopen{}\mathclose{ \left\lparen y - r \right\rparen } \mathopen{}\mathclose{ \left\lparen \xi + y
\right\rparen }^{-3}\,dy = 1/ \mathopen{}\mathclose{ \left\lparen 2
\mathopen{}\mathclose{ \left\lparen \xi + r \right\rparen } \right\rparen } \end{math}
as an upper bound.
Extend \begin{math} d^{ \prime \prime } \end{math} by zero outside
\begin{math} \mathopen{}\mathclose{ \left\lparen 0, b_{1} \right\rparen } \end{math}. Hilbert's integral inequality
(Subsection~\ref{prelim:section}) gives the \begin{math}L^{2}_{\xi}\end{math} bound
independently of \begin{math}b_{1}\end{math}.
Integration in time proves
\eqref{revwake:mainfield}.

For the gradient and the velocity the inner integrals are bounded respectively by
\begin{math} \log \mathopen{}\mathclose{ \left\lparen b_{1}/r \right\rparen } \end{math} and
\begin{math}b_{1}\end{math}. Their
\begin{math} L^{2} \mathopen{}\mathclose{ \left\lparen 0, b_{1} \right\rparen } \end{math} norms are
\begin{math}\sqrt{2b_{1}}\end{math} and \begin{math} b_{1}^{ 3/2 } \end{math}. Since
\begin{math} b_{1} \sim b \end{math}, the instantaneous curvature bound gives
\eqref{revwake:mainlow}.

For \begin{math} y \geq b_{1} \end{math} in the bounded outflow region we have horizontal separation
\begin{math}b_{1}\end{math}.
At source height \begin{math} Y^{\prime} = 0 \end{math} the velocity kernel
coincides with its
reflection.
Differentiating the difference in \begin{math}Y^{\prime}\end{math} gives a bound
\begin{math} Cb^{ -N } \end{math} even after the required differentiations at the target. Integrating
in the source height gives \begin{math} Cb^{ -N }Y^{\prime} \end{math}.

On the fixed collar the first height moment of the continued strip
is \begin{math} O \mathopen{}\mathclose{ \left\lparen H^{2} \right\rparen } \end{math}, by integration of
\begin{math}Y^{\prime}\end{math} over a height of order \begin{math}H\end{math}.
That of the actual wake is \begin{math} O \mathopen{}\mathclose{ \left\lparen H^{ 3/2 } \right\rparen } \end{math} by
\eqref{wake:roofinventory}.
Together they contribute at most
\begin{equation*}
  Cb^{ -N } \mathopen{}\mathclose{ \left\lparen H^{2} + H^{ 3/2 } \right\rparen } \leq CH^{ 3/2 }b^{ -N }.
\end{equation*}
This also applies where the cutoff varies.
Varying the continued height
by \begin{math}v\end{math} gives a boundary integral.
On this boundary \begin{math} Y^{\prime} \leq CH \end{math},
so the fixed extension bound and Cauchy--Schwarz give
\begin{math} CHb^{ -N } \mathopen{}\mathclose{ \left\lVert v \right\rVert }_{2} \end{math}.
Both estimates
allow any fixed
logarithmic loss since \begin{math} H^{ 1/2 }b^{ -N }L^{j}\to0 \end{math} for fixed \begin{math} N, j \end{math}.

At observation heights comparable to \begin{math}H\end{math} the vertical distance to the lower
gap is at least \begin{math}cH\end{math}, giving \begin{math} O \mathopen{}\mathclose{ \left\lparen
H^{N_{\mathrm{gap}} - C}
\right\rparen } \end{math}.
For the distant
centered field we use Lemma~\ref{lem:wakeheight}.
\end{proof}

\subsection{The three contour states on the continued graph}

The continuation need not move with the fluid.
We first estimate the velocity
due to this error of transport.
\begin{lemma}\label{lem:releasereturn}
On an interval \begin{math}I\end{math} of length at most one let
\begin{math} h \mathopen{}\mathclose{ \left\lparen \tau \right\rparen } \sim H \end{math},
\begin{math} L = \log \mathopen{}\mathclose{ \left\lparen e/H \right\rparen } \end{math} and
\begin{math} b = \sup_{ \tau \in I } b_{ h \mathopen{}\mathclose{ \left\lparen \tau \right\rparen } }
\end{math}, where \begin{math} b_{h}
  = \exp \mathopen{}\mathclose{ \left\lparen - \sqrt{\log \mathopen{}\mathclose{ \left\lparen e/h
    \right\rparen } } \right\rparen } \end{math}.
Use the
    joined continuation
above on a fixed outflow chart \begin{math} J = \mathopen{}\mathclose{ \left\lparen - d_{0}, 0
\right\rparen } \end{math} with
\begin{math} 2 \ell_{o} < d_{0} \end{math}. Suppose
\begin{math} v_{\tau} + cv_{x} = Bv + F \end{math} with
\begin{equation*}
  0 < c_{0} \leq c \mathopen{}\mathclose{ \left\lparen \tau, x \right\rparen } \leq P
    \mathopen{}\mathclose{ \left\lparen L \right\rparen }, \qquad
  \mathopen{}\mathclose{ \left\lVert c_{x} \mathopen{}\mathclose{ \left\lparen \tau \right\rparen }
    \right\rVert }_{\infty} + \mathopen{}\mathclose{ \left\lVert B
  \mathopen{}\mathclose{ \left\lparen \tau \right\rparen } \right\rVert }_{ L^{2}
    \mathopen{}\mathclose{ \left\lparen J \right\rparen } \to L^{2}
    \mathopen{}\mathclose{ \left\lparen J \right\rparen } } \leq P
  \mathopen{}\mathclose{ \left\lparen L \right\rparen }.
\end{equation*}
Then the additional source \begin{math}Tv\end{math} arising from differentiating the continued
layer obeys
\begin{equation*}
  \mathopen{}\mathclose{ \left\lVert T v \right\rVert }_{ L^{2} \mathopen{}\mathclose{ \left\lparen I \times J
    \right\rparen } }
  \leq P \mathopen{}\mathclose{ \left\lparen L \right\rparen } \mathopen{}\mathclose{ \left\lparen \sqrt{b} +
    H b^{ - N } \right\rparen }
  \mathopen{}\mathclose{ \left\lparen \mathopen{}\mathclose{ \left\lVert v \mathopen{}\mathclose{ \left\lparen
    \inf I \right\rparen } \right\rVert }_{2} + \mathopen{}\mathclose{ \left\lVert v
    \right\rVert }_{ L^{2}
  \mathopen{}\mathclose{ \left\lparen I \times J \right\rparen } }
  + \mathopen{}\mathclose{ \left\lVert F \right\rVert }_{ L^{2} \mathopen{}\mathclose{ \left\lparen I \times J
    \right\rparen } } \right\rparen }.
\end{equation*}
\end{lemma}
\begin{proof}
The two endpoint terms at zero cancel when we apply Lemma~\ref{prelim:cauchy}(i) to the joined
graph \begin{math} \mathcal{E}_{\mathrm{join}} u \end{math}. Thus
\begin{math} A:H^{2} \to H^{1} \end{math} and \begin{math} A:H^{1} \to L^{2} \end{math}, and hence
\begin{math} A^{2}:H^{2} \to L^{2} \end{math}, have norms bounded by
\begin{math} P \mathopen{}\mathclose{ \left\lparen L \right\rparen } \end{math}.

Consider \begin{math} T = D_{s} K_{ - + } \mathcal{E}_{\mathrm{out}} \end{math} and write
\begin{math} x = - X < 0 < y \end{math}.
Since \begin{math} \log \mathopen{}\mathclose{ \left\lparen e/h
\mathopen{}\mathclose{ \left\lparen \tau \right\rparen }
\right\rparen } = L + O \mathopen{}\mathclose{ \left\lparen 1 \right\rparen } \end{math}, we have
\begin{math} b_{ h \mathopen{}\mathclose{ \left\lparen \tau \right\rparen } } \sim b \end{math}. For
\begin{math} X + y < b_{ h \mathopen{}\mathclose{ \left\lparen \tau \right\rparen } } \end{math} the kernel
is bounded by
\begin{math} C/ \mathopen{}\mathclose{ \left\lparen X + y \right\rparen } \end{math}. Hilbert's inequality
(Subsection~\ref{prelim:section}) applies, and both arguments \begin{math} - y, - 2y \end{math} lie
in \begin{math} \mathopen{}\mathclose{ \left\lparen - 2b, 0 \right\rparen } \end{math}. For
\begin{math} X + y \geq b_{ h \mathopen{}\mathclose{ \left\lparen \tau \right\rparen } } \end{math} the
difference of the direct and
reflected kernels gains a factor \begin{math}H\end{math}.
We obtain
\begin{equation}
  \label{revwake:returnlinear}
  \mathopen{}\mathclose{ \left\lVert Tv \right\rVert }_{ L^{2}_{ \tau, x } }
  \leq C \mathopen{}\mathclose{ \left\lVert v \right\rVert }_{ L^{2} \mathopen{}\mathclose{ \left\lparen I
    \times \mathopen{}\mathclose{ \left\lparen - 2b, 0 \right\rparen }
    \right\rparen } } + C H
  b^{ - N } \mathopen{}\mathclose{ \left\lVert v \right\rVert }_{ L^{2}_{ \tau, x } }.
\end{equation}
Let \begin{math}\zeta\end{math} be a fixed smooth cutoff on \begin{math}J\end{math}, zero near
\begin{math} - d_{0} \end{math} and one on \begin{math} \mathopen{}\mathclose{ \left\lbrack - d_{0}/2, 0
\right\rbrack } \end{math},
with \begin{math} 0 \leq \zeta \leq 1 \end{math}.
For \begin{math} 0 \leq \theta \leq 1 \end{math}
put \begin{math} x_{\theta} = - 2 \mathopen{}\mathclose{ \left\lparen 1 - \theta \right\rparen } b
\end{math}.
We integrate
\begin{equation*}
  \partial_{\tau} \mathopen{}\mathclose{ \left\lparen \zeta \mathopen{}\mathclose{ \left\lvert v
    \right\rvert }^{2} \right\rparen } + \partial_{x}
    \mathopen{}\mathclose{ \left\lparen c \zeta
  \mathopen{}\mathclose{ \left\lvert v
  \right\rvert }^{2} \right\rparen }
  = \mathopen{}\mathclose{ \left\lparen \zeta c_{x} + c \zeta^{\prime} \right\rparen }
    \mathopen{}\mathclose{ \left\lvert v \right\rvert }^{2} + 2 \zeta \Re
  \mathopen{}\mathclose{ \left\lparen \bar{v} \mathopen{}\mathclose{ \left\lparen Bv + F \right\rparen }
    \right\rparen }
\end{equation*}
over \begin{math} - d_{0} < x < x_{\theta} \end{math} and \begin{math} \tau \in I \end{math}. The
upper speed bound controls \begin{math} c \zeta^{\prime} \end{math} on the fixed transition
interval.
At every section \begin{math}x_{\theta}\end{math} we have
\begin{math} \zeta = 1 \end{math} and \begin{math} c \geq c_{0} \end{math} for
\begin{math}H\end{math} sufficiently small.
Dropping the nonnegative final energy and estimating
\begin{math}Bv\end{math} on the whole chart gives, uniformly in \begin{math}\theta\end{math},
\begin{equation*}
  \int_{I} \mathopen{}\mathclose{ \left\lvert v \mathopen{}\mathclose{ \left\lparen \tau, x_{\theta}
    \right\rparen } \right\rvert }^{2}\,d \tau
  \leq P \mathopen{}\mathclose{ \left\lparen L \right\rparen } \mathopen{}\mathclose{ \left\lparen
    \mathopen{}\mathclose{ \left\lVert v \mathopen{}\mathclose{ \left\lparen \inf I \right\rparen }
    \right\rVert }_{2}^{2} +
  \mathopen{}\mathclose{ \left\lVert v \right\rVert }_{ L^{2} \mathopen{}\mathclose{ \left\lparen I \times J
    \right\rparen } }^{2} +
  \mathopen{}\mathclose{ \left\lVert F \right\rVert }_{ L^{2} \mathopen{}\mathclose{ \left\lparen I \times J
    \right\rparen } }^{2} \right\rparen }.
\end{equation*}
Integration in \begin{math}\theta\end{math} with Jacobian \begin{math}2b\end{math} gives the
factor \begin{math}\sqrt{b}\end{math} in the first term of \eqref{revwake:returnlinear}.
\end{proof}

We next use the continuation in the differentiated equations of Lemma~\ref{lem:stateequations}. We
need two derivatives of the exterior velocity, but only the second derivative requires integration
in time.

\begin{lemma}\label{lem:continuedoutflow}\label{revwake:tamerelease}
On a unit time interval, under the outflow geometry, joined continuation, and curvature and kernel
bounds of this appendix, write the graph operator in height coordinates (\begin{math} G = G_{0} +
u \end{math}, \begin{math} p = u_{x} \end{math}) as
\begin{math} N = B \mathopen{}\mathclose{ \left\lparen u \right\rparen } - c
\mathopen{}\mathclose{ \left\lparen u \right\rparen } p \end{math}.
Then for
\begin{math} b_{0} = B, c \end{math},
\begin{align}
  \mathopen{}\mathclose{ \left\lVert b_{0} \right\rVert }_{ H^{2} } & \leq P
    \mathopen{}\mathclose{ \left\lparen L \right\rparen }, &
  \mathopen{}\mathclose{ \left\lVert Db_{0} \mathopen{}\mathclose{ \left\lbrack v \right\rbrack }
    \right\rVert }_{ H^{j} } & \leq P \mathopen{}\mathclose{ \left\lparen L \right\rparen }
  \mathopen{}\mathclose{ \left\lVert v \right\rVert }_{ H^{j} } \quad \mathopen{}\mathclose{ \left\lparen j =
    0, 1 \right\rparen }, \notag\\
  \mathopen{}\mathclose{ \left\lVert D^{2} b_{0} \mathopen{}\mathclose{ \left\lbrack v_{1}, v_{2}
    \right\rbrack } \right\rVert }_{2}
  & \leq P \mathopen{}\mathclose{ \left\lparen L \right\rparen } H^{-1} \mathopen{}\mathclose{ \left\lVert
    v_{1} \right\rVert }_{ H^{1} }
  \mathopen{}\mathclose{ \left\lVert v_{2} \right\rVert }_{ H^{1} }.
  \label{revwake:velocitytame}
\end{align}
Let \begin{math} Y = \mathopen{}\mathclose{ \left\lVert u \right\rVert }_{ H^{2} } +
\mathopen{}\mathclose{ \left\lVert w \right\rVert }_{ H^{1}
} \leq 1 \end{math}.
For an exterior field \begin{math}U\end{math}, set
\begin{math} \delta_{1} = \mathopen{}\mathclose{ \left\lVert U \right\rVert }_{ C^{1} } \end{math},
\begin{math} \delta_{2}
  = \delta_{1} + \mathopen{}\mathclose{ \left\lVert \sup_{Y} \mathopen{}\mathclose{ \left\lvert \nabla^{2} U
    \right\rvert } \right\rVert }_{
L_{x}^{2} } \end{math}, and \begin{math} R = \mathopen{}\mathclose{ \left\lparen U^{Y} - G_{0}^{\prime}
U^{X} \right\rparen } \mathopen{}\mathclose{ \left\lparen x,
G_{0} \right\rparen } \end{math}.
In the notation of Lemma~\ref{lem:stateequations}, the exterior terms
satisfy
\begin{equation*}
  \mathopen{}\mathclose{ \left\lVert A^{2} R \right\rVert }_{2} + \mathopen{}\mathclose{ \left\lVert AC
    \right\rVert }_{2} + \mathopen{}\mathclose{ \left\lVert DC \mathopen{}\mathclose{ \left\lbrack
  w \right\rbrack } \right\rVert }_{2} +
  \mathopen{}\mathclose{ \left\lVert D^{2} \mathcal{T} \mathopen{}\mathclose{ \left\lbrack w, w
    \right\rbrack } \right\rVert }_{2} + \mathopen{}\mathclose{ \left\lVert
    D^{2} N \mathopen{}\mathclose{ \left\lbrack w
  + R, w \right\rbrack } \right\rVert }_{2}
  \leq P \mathopen{}\mathclose{ \left\lparen L \right\rparen } \mathopen{}\mathclose{ \left\lbrace \delta_{2}
    + \mathopen{}\mathclose{ \left\lparen Y + \delta_{1}
    \right\rparen } Y/H \right\rbrace }.
\end{equation*}
For the exterior field in Proposition~\ref{revwake:prop:field}, the prescribed part of the outflow
source has spacetime \begin{math}L^{2}\end{math} norm
\begin{math} o \mathopen{}\mathclose{ \left\lparen HL^{ - B_{0} } \right\rparen } \end{math} for every fixed
\begin{math}B_{0}\end{math}.
The internal quadratic term retains the bound
\begin{math} P \mathopen{}\mathclose{ \left\lparen L \right\rparen } Y^{2}/H \end{math}.
\end{lemma}
\begin{proof}
Applying Lemma~\ref{prelim:cauchy}(i) and the reflected kernel bound \begin{math}
C/\mathopen{}\mathclose{ \left\lparen \mathopen{}\mathclose{ \left\lvert
r \right\rvert } + H \right\rparen }^{2} \end{math} (of \begin{math}L^{1}\end{math} norm
\begin{math} O \mathopen{}\mathclose{ \left\lparen H^{-1} \right\rparen } \end{math}) to the extended displacements
\begin{math} \mathcal{E}_{\mathrm{join}} v \end{math} yields \eqref{revwake:velocitytame}.
To see which derivatives occur in the commutator, write
\begin{math} \mathcal{T} = F - dp \end{math}, where \begin{math} d = U^{X} \mathopen{}\mathclose{ \left\lparen x, G
\right\rparen } \end{math} and
\begin{math} F = \mathopen{}\mathclose{ \left\lparen U^{Y} - G_{0}^{\prime}U^{X} \right\rparen }
\mathopen{}\mathclose{ \left\lparen x, G \right\rparen }
- R \end{math}.
Subscripts \begin{math}x\end{math} on these functions
denote total derivatives.
With \begin{math} w = N \mathopen{}\mathclose{ \left\lparen u \right\rparen }
\end{math}, direct
differentiation gives
\begin{align*}
  \mathcal{C} = {}&DB \lbrack \mathcal{T} \rbrack - p\,Dc \lbrack \mathcal{T} \rbrack - DF \lbrack w
    \rbrack + p\,Dd \lbrack w \rbrack \\
  &{} - c F_{x} + d B_{x} + \lparen c d_{x} - d c_{x} \rparen p.
\end{align*}
The two terms \begin{math}cdp_{x}\end{math} cancel before a further differentiation.
Here \begin{math}D\end{math} differentiates in \begin{math}u\end{math} at fixed exterior field.
In the
layer terms use the joined extension, including the zero-trace
discrepancy of Remark~\ref{rem:ext-commutator}. Since
\begin{math} \mathopen{}\mathclose{ \left\lVert \mathcal{T} \right\rVert }_{H^{1}} \leq P
\mathopen{}\mathclose{ \left\lparen L \right\rparen }
\delta_{1} \end{math} and
\begin{math} \mathopen{}\mathclose{ \left\lVert R \right\rVert }_{H^{2}} + \mathopen{}\mathclose{ \left\lVert
F \right\rVert }_{H^{2}} + \mathopen{}\mathclose{ \left\lVert d \right\rVert }_{H^{2}} \leq P
\mathopen{}\mathclose{ \left\lparen L \right\rparen } \delta_{2} \end{math},
\eqref{revwake:velocitytame} gives
\begin{math} \mathopen{}\mathclose{ \left\lVert \mathcal{C} \right\rVert }_{H^{1}} \leq P
\mathopen{}\mathclose{ \left\lparen L \right\rparen }
\delta_{2} \end{math}.
In \begin{math} D \mathcal{C} \mathopen{}\mathclose{ \left\lbrack w \right\rbrack } \end{math} the terms with
two variations of
\begin{math} B, c \end{math}
cost at most \begin{math} P \mathopen{}\mathclose{ \left\lparen L \right\rparen } H^{-1}
\mathopen{}\mathclose{ \left\lVert w \right\rVert }_{H^{1}}
\mathopen{}\mathclose{ \left\lVert \mathcal{T} \right\rVert }_{H^{1}} \end{math}.
When differentiating \begin{math} DF \mathopen{}\mathclose{ \left\lbrack w \right\rbrack } \end{math} or
\begin{math} Dd
\mathopen{}\mathclose{ \left\lbrack w \right\rbrack } \end{math}, use
\begin{math} Dw \mathopen{}\mathclose{ \left\lbrack w \right\rbrack } = DN \mathopen{}\mathclose{ \left\lbrack
w \right\rbrack } \end{math} in
\begin{math}L^{2}\end{math} and put the two factors of \begin{math}w\end{math}
multiplying a second derivative of \begin{math}U\end{math} in \begin{math}L^{\infty}\end{math}.
A variation of \begin{math} F_{x}, d_{x} \end{math} uses the same second derivatives.
All remaining products use only one derivative of \begin{math}w\end{math}.
Finally \begin{math}A\end{math} maps \begin{math}H^{1}\end{math} to \begin{math}L^{2}\end{math} and
\begin{math}H^{2}\end{math} to \begin{math}H^{1}\end{math}
with bound \begin{math} P \mathopen{}\mathclose{ \left\lparen L \right\rparen } \end{math}, by
\eqref{revwake:velocitytame} and the product
rule.
Applying these estimates in Lemma~\ref{lem:stateequations}
gives the asserted bound. A spatially constant horizontal speed
\begin{math} \alpha \mathopen{}\mathclose{ \left\lparen \tau \right\rparen } \end{math} contributes at most
\begin{math} P \mathopen{}\mathclose{ \left\lparen L
\right\rparen } \mathopen{}\mathclose{ \left\lvert \alpha \right\rvert } \mathopen{}\mathclose{ \left\lparen H
+ Y + Y^{2}/H \right\rparen } \end{math}.
\begin{math} \mathopen{}\mathclose{ \left\lVert
g_{\tau} \right\rVert }_{ H^{1} } \leq HP \mathopen{}\mathclose{ \left\lparen L \right\rparen } \end{math}
implies \begin{math} \mathopen{}\mathclose{ \left\lVert
\partial_{\tau} K_{ - - } \right\rVert }_{ 2 \to 2 } \leq HP \mathopen{}\mathclose{ \left\lparen L
\right\rparen } \end{math} in the
strip energy.
The formula for \begin{math}\mathcal{D}\end{math} in Subsection~\ref{head:section}
gives the zero trace and the \begin{math}H^{1}\end{math} bound
\begin{math} C \mathopen{}\mathclose{ \left\lVert u \right\rVert }_{ H^{2} } \end{math} for the
continuation discrepancy.
Combining these estimates bounds the prescribed exterior source on a unit time interval by
\begin{math} P \mathopen{}\mathclose{ \left\lparen L \right\rparen } \mathopen{}\mathclose{ \left\lparen H
\sqrt{b} + H^{ 3/2 } b^{ - N } + H^{ N_{\mathrm{gap}} - C
} \right\rparen } = o \mathopen{}\mathclose{ \left\lparen HL^{ - B_{0} } \right\rparen } \end{math}.
The part
depending on the
upstream geometry
is at most \begin{math} P \mathopen{}\mathclose{ \left\lparen L \right\rparen } \sqrt{b}\,
\mathopen{}\mathclose{ \left\lparen \mathcal{Y}_{G}
\right\rparen }_{\mathrm{past}} \end{math} by \eqref{release:upstream-input}.
The prepared term obeys the
same estimate with its own decayed initial norm.
The mixed term
\begin{math} P \mathopen{}\mathclose{ \left\lparen L \right\rparen } \delta_{1} Y/H \end{math} has coefficient
\begin{math} o \mathopen{}\mathclose{ \left\lparen 1 \right\rparen } \end{math} for this field.
The term
\begin{math} P \mathopen{}\mathclose{ \left\lparen L \right\rparen } Y^{2}/H \end{math} is absorbed at the
bootstrap exponent of
Subsection~\ref{sec:parameter-choice}.
\end{proof}

\subsection{Separated observations of the continued outflow strip}
\label{revwake:sec:otherendpoints}

The front is separated from outflow uniformly in \begin{math}h\end{math}.
Reflection there gives
the following bounds for the outflow field \begin{math}U\end{math} for
\begin{math} j \leq 4 \end{math},
\begin{equation*}
  \mathopen{}\mathclose{ \left\lVert U \right\rVert }_{ C^{j} } \leq C_{j} H^{2}, \qquad
  \mathopen{}\mathclose{ \left\lVert D_{\mathrm{src}} U \mathopen{}\mathclose{ \left\lbrack v \right\rbrack }
    \right\rVert }_{ C^{j} } \leq C_{j} H
  \mathopen{}\mathclose{ \left\lVert v \right\rVert }_{ L^{2} \mathopen{}\mathclose{ \left\lparen O
    \right\rparen } }, \qquad
  \mathopen{}\mathclose{ \left\lVert D^{2}_{\mathrm{src}} U \mathopen{}\mathclose{ \left\lbrack v, w
    \right\rbrack } \right\rVert }_{ C^{j} } \leq C_{j}
  \mathopen{}\mathclose{ \left\lVert v \right\rVert }_{ L^{2} \mathopen{}\mathclose{ \left\lparen O
    \right\rparen } } \mathopen{}\mathclose{ \left\lVert
  w \right\rVert }_{ L^{2} \mathopen{}\mathclose{ \left\lparen O \right\rparen } }.
\end{equation*}
Subtracting the scalar value \begin{math} U^{X} \mathopen{}\mathclose{ \left\lparen A, 0 \right\rparen } \end{math} on
\begin{math} Y = 0 \end{math} leaves a centered front residual \begin{math}r\end{math}
satisfying \begin{math} \mathopen{}\mathclose{ \left\lvert r \right\rvert } \leq CMY \end{math} and
\begin{math} \mathopen{}\mathclose{ \left\lvert
r^{\prime} \right\rvert } + \mathopen{}\mathclose{ \left\lvert Yr^{ \prime \prime } \right\rvert } \leq CM
\mathopen{}\mathclose{ \left\lparen 1 +
\mathopen{}\mathclose{ \left\lvert Yg^{ \prime \prime } \right\rvert } + \mathopen{}\mathclose{ \left\lvert
Y^{2} g^{ \prime \prime \prime }
\right\rvert } \right\rparen } \end{math} (\begin{math} M = \mathopen{}\mathclose{ \left\lVert U
\right\rVert }_{ C^{2} } \end{math}),
which adds \begin{math} P \mathopen{}\mathclose{ \left\lparen L \right\rparen }
\mathopen{}\mathclose{ \left\lparen H^{2} + H \mathopen{}\mathclose{ \left\lVert w \right\rVert }_{ L^{2}
\mathopen{}\mathclose{ \left\lparen O \right\rparen } } \right\rparen } + P \mathopen{}\mathclose{ \left\lparen
L \right\rparen } H^{2} \mathopen{}\mathclose{ \left\lparen
X_{w} + X_{\phi} \right\rparen } \end{math}
to the spatial front equations of Appendix~\ref{rev:front} (with the last term absorbed).
For the
potential \begin{math}\Phi_{E}\end{math} of the continued outflow strip of height
\begin{math} H \sim h \end{math}, the reflected kernel and its target derivatives are
\begin{math} O \mathopen{}\mathclose{ \left\lparen Y^{\prime} \right\rparen } \end{math} on a main arc
\begin{math}\mathcal{H}\end{math} separated from the strip uniformly in
\begin{math}h\end{math}.
The first height moment is
\begin{math} O \mathopen{}\mathclose{ \left\lparen H^{2} \right\rparen } \end{math} and its variation is
bounded by \begin{math} CH
\mathopen{}\mathclose{ \left\lVert v \right\rVert }_{ L^{2} \mathopen{}\mathclose{ \left\lparen {\mathrm{reg}}
\right\rparen } } \end{math}. Hence
\begin{equation*}
  \mathopen{}\mathclose{ \left\lVert \Phi_{E} \right\rVert }_{ C^{2} \mathopen{}\mathclose{ \left\lparen
    \mathcal{H} \right\rparen } } \leq CH^{2}, \qquad
  \mathopen{}\mathclose{ \left\lVert D_{\mathrm{src}} \Phi_{E} \mathopen{}\mathclose{ \left\lbrack v
    \right\rbrack } \right\rVert }_{ C^{1}
  \mathopen{}\mathclose{ \left\lparen \mathcal{H} \right\rparen } }
  \leq CH \mathopen{}\mathclose{ \left\lVert v \right\rVert }_{ L^{2} \mathopen{}\mathclose{ \left\lparen
    {\mathrm{reg}} \right\rparen } },
\end{equation*}
also after subtracting the reference.
The resulting change in the dual pairings of the area
currents on \begin{math}\mathcal{H}\end{math} is bounded by \begin{math} P
\mathopen{}\mathclose{ \left\lparen L \right\rparen }
\mathopen{}\mathclose{ \left\lbrace H^{2} + \mathopen{}\mathclose{ \left\lparen H + H^{2}/\rho \right\rparen }
\mathcal{Y}_{G} \right\rbrace }
\end{math}. Recombining
\begin{math} \chi w \end{math} and \begin{math} \mathopen{}\mathclose{ \left\lparen 1 - \chi \right\rparen }
w \end{math} before
testing cancels the derivatives of the interior cutoff.

\section{The rear exits and the lower strip}\label{rev:rear}
\label{sec:rearwhitney}

The two paths out of the rear give two sets of initial data for the transport equations of
Section~\ref{sec:material}.
We prove the derivative bounds at both exits in Lemma~\ref{rear:trace}. Along
the lower passage we also need the velocity on the upper edge of a strip whose height can be arbitrarily
small. Lemma~\ref{lem:strip-traces} gives a uniform estimate.

\subsection{The two rear exits}
In coordinates centered at the rear trajectory put
\begin{equation*}
  y = \frac{x - A_{R}}{r_{J}}, \qquad g = \frac{b}{r_{J}}, \qquad
  p_{j} = \frac{g^{ \mathopen{}\mathclose{ \left\lparen j \right\rparen } }}{g}, \qquad L = \log
    \mathopen{}\mathclose{ \left\lparen e/h \right\rparen }.
\end{equation*}
Choose \begin{math} 2a < R < 3a \end{math} so that
\begin{math} \mathopen{}\mathclose{ \left\lvert y \right\rvert } < R \end{math} lies strictly in the
comparison semidisc
and the initial flat interval.
We can keep the same \begin{math}R\end{math} as for
\begin{math} y_{0} = \mathopen{}\mathclose{ \left\lparen x - A_{0} \right\rparen } /r_{J} \end{math} since
\eqref{mat:rear-inverse},
\eqref{mat:rear-field} and Lemma~\ref{ref:sharp-parameter} give
\begin{equation*}
  y - y_{0} = O \mathopen{}\mathclose{ \left\lparen L^{-1} \right\rparen }, \qquad
  \mathopen{}\mathclose{ \left\lvert A_{R}^{\prime} - A_{0}^{\prime} \right\rvert } \leq Cr_{J}, \qquad
  \mathopen{}\mathclose{ \left\lvert r_{J}^{\prime} \right\rvert } /r_{J} \leq Ch.
\end{equation*}
The change in normalized speed is \begin{math} O \mathopen{}\mathclose{ \left\lparen 1 \right\rparen }
\end{math}.
The outward speed at
either end is still comparable to \begin{math}L\end{math}, and the spatial derivatives of
\begin{math}g\end{math} are unchanged.

Take \begin{math} d = R - \mathopen{}\mathclose{ \left\lvert y \right\rvert } \end{math} near the faces and
freeze it in
the interior.
On cells of length \begin{math} c_{*} d \end{math} let
\begin{math} \mathopen{}\mathclose{ \left\lVert \cdot \right\rVert }_{\mathrm{av}} \end{math} denote the root mean
square.
We assume \begin{math} \mathopen{}\mathclose{ \left\lvert g_{y} \right\rvert } \leq 1/2 \end{math} and
\begin{equation}
  \label{rearwh:trial}
  \max \mathopen{}\mathclose{ \left\lbrace \max_{ 1 \leq j \leq 4 } d^{j} \mathopen{}\mathclose{ \left\lVert
    p_{j} \right\rVert }_{\mathrm{av}},
  \max_{ 2 \leq j \leq 4 } d^{ j - 1 } \mathopen{}\mathclose{ \left\lVert g^{
    \mathopen{}\mathclose{ \left\lparen j \right\rparen }
  } \right\rVert }_{\mathrm{av}} \right\rbrace } \leq M,
  \qquad M = h^{ - \kappa_{\mathrm{r}} }.
\end{equation}

On a cell keep \begin{math}d\end{math} fixed, set \begin{math} q_{j} = d^{j} p_{j} \end{math}
and differentiate with respect to \begin{math}y/d\end{math}. Then
\begin{equation*}
  q_{1}^{\prime} = q_{2} - q_{1}^{2} \leq \mathopen{}\mathclose{ \left\lvert q_{2} \right\rvert }, \qquad
  q_{j}^{\prime} = q_{ j + 1 } - q_{1} q_{j}, \quad j = 2, 3.
\end{equation*}
Fix an interior point of a smaller cell.
By \eqref{rearwh:trial} we can choose a point on either
side where \begin{math} \mathopen{}\mathclose{ \left\lvert q_{1} \right\rvert } \leq CM \end{math}.
Integrating the first
inequality from the left gives the upper bound and integrating from the right gives the lower
bound.
Thus \begin{math} \mathopen{}\mathclose{ \left\lVert q_{1} \right\rVert }_{\infty} \leq CM \end{math}. For
\begin{math} j = 2, 3 \end{math} the other identities give \begin{math} \mathopen{}\mathclose{ \left\lVert
q_{j}^{\prime} \right\rVert }_{1} \leq C \mathopen{}\mathclose{ \left\lparen M + M^{2} \right\rparen }
\end{math} in the scaled
variable.
The same bound holds for
\begin{math} \mathopen{}\mathclose{ \left\lVert q_{j} \right\rVert }_{\infty} \end{math}.
This gives the hypotheses of
Lemma~\ref{prelim:thingap} and, on fixed interior intervals, the relative slope bound in
Lemma~\ref{lem:rearfield}.

\begin{lemma}\label{lem:rearenergy}
Assume \eqref{rearwh:trial} and \begin{math} \mathopen{}\mathclose{ \left\lvert g_{y} \right\rvert } \leq
1/2 \end{math}
on the enlarged cells.
For fixed \begin{math}\kappa_{\mathrm{r}}\end{math} sufficiently small
and a sufficiently large height exponent, the cutoff energy satisfies \eqref{rear:energy}. On
fixed interior subintervals the normalized derivatives are
\begin{math} O \mathopen{}\mathclose{ \left\lparen L^{-1} \right\rparen } \end{math} in
\begin{math}L^{2}\end{math} (and in
\begin{math}L^{\infty}\end{math} through order three), and at \begin{math} y = \pm a \end{math}
their time traces satisfy \eqref{rear:outtraces}.
\end{lemma}
\begin{proof}
In \eqref{rear:kernel} denote the scaled variable \begin{math}y\end{math} by \begin{math}x\end{math}.
In units of \begin{math}r_{J}\end{math} we take \begin{math} b = g \end{math}, \begin{math} B_{x} = g
\mathopen{}\mathclose{ \left\lparen x \right\rparen } \end{math} and \begin{math} S = g
\mathopen{}\mathclose{ \left\lparen x - z \right\rparen }
\end{math}, with density \begin{math}p_{j}\end{math}.

On a fixed interior interval we localize at scale \begin{math} w = c_{a}/\mathopen{}\mathclose{ \left\lparen 1 + M
\right\rparen }^{2} \end{math}. For
\begin{math} \mathopen{}\mathclose{ \left\lvert z \right\rvert } < 2w \end{math} the bound on the relative slope gives
\begin{math} S/B_{x} = 1 + O \mathopen{}\mathclose{ \left\lparen M \mathopen{}\mathclose{ \left\lvert z
\right\rvert } \right\rparen } \end{math}, so
we freeze
the image at \begin{math} 2g \mathopen{}\mathclose{ \left\lparen x \right\rparen } \end{math}. Writing
\begin{math} \varepsilon =
\sup g \end{math} on this chart, we obtain from
Lemma~\ref{prelim:thingap} the following bound for the
principal operator
\begin{equation}
  \label{rear:cutoff}
  \mathopen{}\mathclose{ \left\lVert \mathopen{}\mathclose{ \left\lbrack \chi, T_{g} \right\rbrack } p
    \right\rVert }_{2} \leq C \varepsilon \mathopen{}\mathclose{ \left\lVert \chi^{\prime}
  \right\rVert }_{\infty} \mathopen{}\mathclose{ \left\lVert p
  \right\rVert }_{2},
\end{equation}
and the error from freezing and the remainders \begin{math} R_{2}, R_{3}, R_{4} \end{math} are
\begin{math} O_{L^{2}} \mathopen{}\mathclose{ \left\lparen \varepsilon \mathopen{}\mathclose{ \left\lparen 1
+ M \right\rparen }^{C} \right\rparen } \end{math}. For
separated volume sources use \eqref{rear:far}.
With \begin{math} k = hr_{J} \end{math},
Remark~\ref{rem:ring-lift} gives the ring term
\begin{math} \pm \mu \mathopen{}\mathclose{ \left\lparen x \right\rparen } T_{g} p_{j} \end{math} up to
\begin{math} O_{L^{2}} \mathopen{}\mathclose{ \left\lparen
\mathopen{}\mathclose{ \left\lparen k + k^{2} \mathopen{}\mathclose{ \left\lvert \log k \right\rvert }
\right\rparen } \mathopen{}\mathclose{ \left\lparen 1 + M
\right\rparen }^{C} \right\rparen } \end{math}.

We next compare the horizontal speeds on a fixed interior interval.
The estimates in the proof of
Lemma~\ref{lem:rearfield} apply to the separated sources.
For the local gap take a chart of radius
\begin{math}w\end{math} about \begin{math}x\end{math}.
The profile \begin{math} B
\mathopen{}\mathclose{ \left\lparen t
\right\rparen } = g \mathopen{}\mathclose{ \left\lparen x + wt \right\rparen } /g
\mathopen{}\mathclose{ \left\lparen x \right\rparen } \end{math} satisfies
\begin{math} B \sim 1 \end{math} and
\begin{math} \mathopen{}\mathclose{ \left\lvert B^{\prime} \right\rvert } \leq CMw \end{math}.
By \eqref{rearwh:trial},
on this unit chart \begin{math} \mathopen{}\mathclose{ \left\lVert B^{ \mathopen{}\mathclose{ \left\lparen j
\right\rparen } } \right\rVert }_{2} \leq
C M w^{ j - 1/2 } \end{math}
for \begin{math} 1 \leq j \leq 4 \end{math}. Lemma~\ref{lem:strip-traces} with
\begin{math} \theta = g \mathopen{}\mathclose{ \left\lparen x \right\rparen } /w \end{math} thus bounds the
derivative of the horizontal
velocity of the strip on its edge by
\begin{math} P \mathopen{}\mathclose{ \left\lparen M \right\rparen } \theta^{ 1/4 } = o
\mathopen{}\mathclose{ \left\lparen 1 \right\rparen } \end{math}.
The rest of the
local gap contributes at most \begin{math} C \varepsilon/w \end{math} by direct integration. For
the filled comparison patch, moving from the wall to the graph costs
\begin{math} O \mathopen{}\mathclose{ \left\lparen \varepsilon + M \varepsilon L \right\rparen } \end{math}
in the horizontal
derivative, by the interior bounds after subtraction of the quadratic potential in
Lemma~\ref{lem:rearfield}.
Thus \begin{math} U_{y} = \mathopen{}\mathclose{ \left\lparen U_{R} \right\rparen }_{y} + O
\mathopen{}\mathclose{ \left\lparen 1 \right\rparen } \end{math}.
By \eqref{mat:rear-field} we have \begin{math} j \mathopen{}\mathclose{ \left\lparen U_{R} \right\rparen
}_{y} - \frac{1}{2} U_{y} \geq
cL \end{math} for every \begin{math} j \geq 1 \end{math}.

Choose \begin{math}\chi\end{math} equal to one on the interval in question and on
\begin{math} \mathopen{}\mathclose{ \left\lbrack - a, a \right\rbrack } \end{math}, decreasing to zero
towards either exit.
Multiplying \eqref{rear:damping} by \begin{math}\chi^{2}p_{j}\end{math} and integrating by parts
we get
\begin{align*}
  \frac{1}{2} \frac{d}{d \tau} \int \chi^{2}p_{j}^{2}
  + \int \mathopen{}\mathclose{ \left\lparen j \mathopen{}\mathclose{ \left\lparen U_{R} \right\rparen }_{y}
    - \tfrac{1}{2}U_{y} \right\rparen } \chi^{2}p_{j}^{2}
  & = \int \chi^{2}p_{j} F_{j}
  + \int U \chi \chi^{\prime}p_{j}^{2}.
\end{align*}
The last integral is nonpositive, since the velocity points outwards
on the support of \begin{math}\chi^{\prime}\end{math}.
For \begin{math}\kappa_{\mathrm{r}}\end{math} small and
\begin{math}N_{\mathrm{gap}}\end{math} large the estimates above give
\begin{math} \mathopen{}\mathclose{ \left\lVert \chi F_{j} \right\rVert }_{2} \leq C
\mathopen{}\mathclose{ \left\lparen 1 + \sqrt{E} \right\rparen }
\end{math}.
Summing over \begin{math}j\end{math} we get
\begin{equation*}
  \tfrac{1}{2}E^{\prime} + cL E \leq C \sqrt{E} + CE.
\end{equation*}
For \begin{math}L\end{math} large we absorb \begin{math}CE\end{math} and apply Young's inequality to
\begin{math} C \sqrt{E} \end{math}.
This proves \eqref{rear:energy} with a smaller \begin{math}c\end{math}.

Since \begin{math} \mathopen{}\mathclose{ \left\lvert L^{\prime} \right\rvert } \leq Ch \end{math} we have
\begin{equation*}
  \mathopen{}\mathclose{ \left\lparen K L^{-2} \right\rparen }^{\prime} + cL
    \mathopen{}\mathclose{ \left\lparen KL^{-2} \right\rparen }
  = \frac{K}{L} \mathopen{}\mathclose{ \left\lparen c - \frac{2L^{\prime}}{L^{2}} \right\rparen }
  \geq \frac{cK}{2L}.
\end{equation*}
Choosing \begin{math}K\end{math} large and using \begin{math} E \mathopen{}\mathclose{ \left\lparen
\tau_{0} \right\rparen } = 0
\end{math} gives \begin{math} E \leq K L^{-2} \end{math}.
On the interval where \begin{math} \chi = 1 \end{math} we also have, for \begin{math} j \leq 3 \end{math},
\begin{equation*}
  \mathopen{}\mathclose{ \left\lVert p_{j}^{\prime} \right\rVert }_{1}
  \leq \mathopen{}\mathclose{ \left\lVert p_{ j + 1 } \right\rVert }_{1}
  + \mathopen{}\mathclose{ \left\lVert p_{1} \right\rVert }_{2} \mathopen{}\mathclose{ \left\lVert p_{j}
    \right\rVert }_{2} \leq C/L,
\end{equation*}
by the identity \begin{math} p_{j}^{\prime} = p_{ j + 1 } - p_{1}p_{j} \end{math}.
This gives the pointwise estimates.

For the traces we integrate once more over \begin{math} \mathopen{}\mathclose{ \left\lparen - a, a
\right\rparen } \end{math}, this time
without a cutoff.
Since \begin{math} \pm U \mathopen{}\mathclose{ \left\lparen s, \pm a
\right\rparen } \geq c_{a} L \mathopen{}\mathclose{ \left\lparen s \right\rparen } \end{math}, both endpoints
give a positive
boundary term.
We discard the interior damping and the
energy at the final time to get
\begin{equation*}
  \frac{1}{2} \int_{\tau}^{ \tau + 1 }
  \mathopen{}\mathclose{ \left\lbrack U p_{j}^{2} \right\rbrack }_{ -a }^{a}\,ds
  \leq \frac{1}{2} E \mathopen{}\mathclose{ \left\lparen \tau \right\rparen }
  + \int_{\tau}^{ \tau + 1 } \mathopen{}\mathclose{ \left\lVert \chi F_{j} \right\rVert }_{2}
  E^{ 1/2 }\,ds \leq \frac{C}{L \mathopen{}\mathclose{ \left\lparen \tau \right\rparen } }.
\end{equation*}
On the unit interval of integration \begin{math} L \mathopen{}\mathclose{ \left\lparen s \right\rparen } \sim
L \mathopen{}\mathclose{ \left\lparen \tau
\right\rparen } \end{math}.
We divide by \begin{math} L \mathopen{}\mathclose{ \left\lparen \tau
\right\rparen } \end{math}
and sum to obtain \eqref{rear:outtraces}.
\end{proof}

\begin{proof}[Proof of Lemma~\ref{rear:trace}]
To reach \begin{math} \mathopen{}\mathclose{ \left\lvert y \right\rvert } = R \end{math} we first estimate
the material derivatives in
\eqref{rearwh:trial} on each cell.
Let \begin{math} D = \partial_{\tau} + U \partial_{y} \end{math} and
\begin{math} F = Dv \end{math}, with
\begin{math} \mathopen{}\mathclose{ \left\lparen v, s \right\rparen } = \mathopen{}\mathclose{ \left\lparen
p_{j}, j \right\rparen } \end{math} for
\begin{math} 1 \leq j \leq 4 \end{math} or \begin{math} \mathopen{}\mathclose{ \left\lparen v, s
\right\rparen } = \mathopen{}\mathclose{ \left\lparen
g^{ \mathopen{}\mathclose{ \left\lparen j
\right\rparen } }, j - 1 \right\rparen } \end{math} for \begin{math} 2 \leq j \leq 4 \end{math}.
We claim that
for a fixed
polynomial \begin{math}P_{*}\end{math},
\begin{align}
  d^{s} \mathopen{}\mathclose{ \left\lVert F \right\rVert }_{\mathrm{av}} & \leq P_{*}
    \mathopen{}\mathclose{ \left\lparen M \right\rparen } \mathopen{}\mathclose{ \left\lparen 1 + L +
  \mathopen{}\mathclose{ \left\lvert \log d \right\rvert }
  \right\rparen }, \label{rearwh:rough}\\
  d^{s} \mathopen{}\mathclose{ \left\lVert F \right\rVert }_{\mathrm{av}} & \leq C_{1}
    \mathopen{}\mathclose{ \left\lbrace 1 + \mathopen{}\mathclose{ \left\lparen L +
    \mathopen{}\mathclose{ \left\lvert \log
  d \right\rvert }
  \right\rparen } A \mathopen{}\mathclose{ \left\lparen \tau \right\rparen } \right\rbrace } + o
    \mathopen{}\mathclose{ \left\lparen 1 \right\rparen },
  \qquad d \geq h^{ D_{\mathrm{rear}} }, \label{rearwh:thin}
\end{align}
where \begin{math} A \mathopen{}\mathclose{ \left\lparen \tau \right\rparen } \end{math} is one plus the
largest enlarged-cell average
on the left-hand side of \eqref{rearwh:trial}, and \begin{math} C_{1}, \deg P_{*} \end{math} are
independent of \begin{math}D_{\mathrm{rear}}\end{math}.

Work in length and velocity units of \begin{math}d\end{math}.
Outside radius
\begin{math}cd\end{math}, \begin{math} \mathopen{}\mathclose{ \left\lvert \nabla^{n} V \right\rvert } \leq C_{n} d^{ 1
  - n } \end{math} (\begin{math} n \geq 2 \end{math}) and \begin{math} C \mathopen{}\mathclose{ \left\lparen
    1 + \mathopen{}\mathclose{ \left\lvert
\log d \right\rvert } \right\rparen } \end{math} (\begin{math} n = 1 \end{math}), while horizontally
separated odd vertical fields satisfy \begin{math} \mathopen{}\mathclose{ \left\lvert \partial_{y}^{n}
V^{\mathrm{vert}}
\mathopen{}\mathclose{ \left\lparen y, B \right\rparen } \right\rvert } /B \leq C_{n} d^{ - n } \end{math}
(\begin{math} n \geq 1 \end{math}).
If \begin{math} G = g/d \leq 3 \end{math} on the cell, Lemma~\ref{prelim:thingap} at scale
\begin{math} w = c \mathopen{}\mathclose{ \left\lparen 1 + M \right\rparen }^{ - N } \end{math} yields
\eqref{rearwh:rough}; if
\begin{math} G > 3/2 \end{math}, localizing around the direct branch and applying
Lemma~\ref{prelim:cauchy}(i) and Remark~\ref{rem:ring-lift} (with the tangent half-circle
cancellation~\cite{BC} for the planar gradient) yields \eqref{rearwh:rough} independently of the
initial gap.

First take \begin{math}\kappa_{\mathrm{r}}\end{math} small enough to control the ring error below. Then
choose \begin{math} D_{\mathrm{rear}} > \kappa_{\mathrm{r}}\deg P_{*} \end{math} and finally take
\begin{math}N_{\mathrm{gap}}\end{math} sufficiently large.
On \begin{math} d \geq h^{D_{\mathrm{rear}}}
\end{math} we have \begin{math} G \leq \varepsilon/d \end{math},
where \begin{math} \varepsilon \leq h^{N_{\mathrm{gap}}}/r_{J} \end{math}.
The principal Cauchy integral is
bounded by \begin{math} CA \mathopen{}\mathclose{ \left\lparen \tau \right\rparen } \end{math}. The
nonlinear terms, the distant part of the gap and the ring error
together contribute at most
\begin{equation*}
  C \mathopen{}\mathclose{ \left\lparen 1 + M \right\rparen }^{C} \mathopen{}\mathclose{ \left\lparen
    \frac{\varepsilon}{d} +
  \mathopen{}\mathclose{ \left\lparen \frac{\varepsilon}{d} \right\rparen }^{2} w^{ - C } + hr_{J} \right\rparen } = o
    \mathopen{}\mathclose{ \left\lparen 1 \right\rparen }.
\end{equation*}
It remains to consider the separated field \begin{math} V^{Y} = ya \mathopen{}\mathclose{ \left\lparen x, y
\right\rparen }
\end{math}.
Here \begin{math} p_{j} \widehat{a} \end{math} cancels
upon differentiating the quotient defining \begin{math}p_{j}\end{math}.
We are left with
the bound \begin{math} C \mathopen{}\mathclose{ \left\lparen 1 + L + \mathopen{}\mathclose{ \left\lvert
\log d \right\rvert } \right\rparen } A \mathopen{}\mathclose{ \left\lparen \tau \right\rparen } + o
\mathopen{}\mathclose{ \left\lparen 1 \right\rparen }
\end{math}, which proves \eqref{rearwh:thin}.

To bound the gradient pointwise, take a shell of radius \begin{math}r\end{math} in the
enlarged cell.
By \eqref{rearwh:trial},
\begin{equation*}
 \mathopen{}\mathclose{ \left\lvert g_{y} \mathopen{}\mathclose{ \left\lparen y \right\rparen } - g_{y}
   \mathopen{}\mathclose{ \left\lparen t \right\rparen }\right\rvert }
 \leq \mathopen{}\mathclose{ \left\lvert y - t\right\rvert }^{1/2} \mathopen{}\mathclose{ \left\lVert
   g_{yy}\right\rVert }_{L^{2} \mathopen{}\mathclose{ \left\lparen J^{*}
   \right\rparen }}
 \leq CM \mathopen{}\mathclose{ \left\lparen r/d \right\rparen }^{1/2}
 \qquad\text{for } \mathopen{}\mathclose{ \left\lvert y - t\right\rvert }\leq r .
\end{equation*}
Subtract the direct and reflected tangent half-planes up to radius
\begin{math} r_{*} = cd \mathopen{}\mathclose{ \left\lparen 1 + M \right\rparen }^{-2} \end{math}.
Summing the errors on
\begin{math} r = 2^{ -j }r_{*} \end{math} gives
\begin{equation*}
  CM \mathopen{}\mathclose{ \left\lparen \frac{r_{*}}{d} \right\rparen }^{ 1/2 }\sum_{ j\geq0 }2^{ -j/2 }
  \leq \frac{CM}{1 + M} \leq C.
\end{equation*}

The planar gradient kernel has zero integral on a centered half-circle.
For a tangent line at distance \begin{math} a_{*} > 0 \end{math}, a circle of radius \begin{math} r < a_{*} \end{math}
is either entirely inside the half-plane or entirely outside it.
For \begin{math} r \geq a_{*} \end{math} the angular error is \begin{math} O \mathopen{}\mathclose{
\left\lparen a_{*}/r
\right\rparen } \end{math}, whose dyadic
sum is bounded independently of \begin{math}a_{*}\end{math}.
The larger shells cost \begin{math} C \mathopen{}\mathclose{ \left\lparen 1 +
\mathopen{}\mathclose{ \left\lvert \log r_{*} \right\rvert }
\right\rparen } \end{math}.
By \eqref{mat:rear-field} and Remark~\ref{rem:ring-lift} the remaining
field, frame and ring terms cost \begin{math}CL\end{math}. Since
\begin{math} \log \mathopen{}\mathclose{ \left\lparen 1 + M \right\rparen } = O
\mathopen{}\mathclose{ \left\lparen L \right\rparen } \end{math}, either
one-sided trace satisfies
\begin{equation}
  \label{rearwh:gradient}
  \mathopen{}\mathclose{ \left\lvert \nabla U_{\mathrm{sp}} \right\rvert } +
    \mathopen{}\mathclose{ \left\lvert \nabla V_{\mathrm{sp}} \right\rvert }
  \leq C \mathopen{}\mathclose{ \left\lparen 1 + L + \mathopen{}\mathclose{ \left\lvert \log
  d \right\rvert } \right\rparen },
\end{equation}
where \begin{math} \mathopen{}\mathclose{ \left\lparen U_{\mathrm{sp}}, V_{\mathrm{sp}} \right\rparen }
\end{math} is the spatial
velocity in the normalized rear chart before evaluation on the graph.
In particular the estimate
is uniform in the height of the gap.
It remains to integrate \eqref{rearwh:rough} and \eqref{rearwh:thin} along the flow.
Let \begin{math}J\end{math} be a cell of length \begin{math}c_{*}d\end{math} at distance \begin{math} d
< d_{0} \end{math} from either
face.
Follow \begin{math}J\end{math} backwards until its center is at distance \begin{math}d_{0}\end{math} or we
reach the initial time.
Since the outward speed is comparable to \begin{math}L\end{math}, at
backward time \begin{math}\sigma\end{math} the points of the cell are at distances
\begin{equation*}
  d_{\sigma} \sim d + L \sigma, \qquad 0 \leq \sigma \leq Cd_{0}/L.
\end{equation*}
On restricting a root mean square bound from scale \begin{math}d_{\sigma}\end{math} to
scale \begin{math}d\end{math} we lose a factor \begin{math} \mathopen{}\mathclose{ \left\lparen
d_{\sigma}/d \right\rparen }^{
1/2 } \end{math}.
There is no weight
to offset this loss for the slope \begin{math} p = g_{y} \end{math}.

We estimate \begin{math}p\end{math} along each trajectory. Differentiate
\begin{math} g_{\tau} + U_{\mathrm{sp}} \mathopen{}\mathclose{ \left\lparen y, g \right\rparen } g_{y} =
V_{\mathrm{sp}}
\mathopen{}\mathclose{ \left\lparen y, g \right\rparen } \end{math} to get
\begin{align*}
  Dp& = \mathopen{}\mathclose{ \left\lparen V_{\mathrm{sp}} \right\rparen }_{y} +
    \mathopen{}\mathclose{ \left\lparen V_{\mathrm{sp}} \right\rparen }_{Y}p
  - \mathopen{}\mathclose{ \left\lparen \mathopen{}\mathclose{ \left\lparen U_{\mathrm{sp}} \right\rparen
    }_{y} + \mathopen{}\mathclose{ \left\lparen U_{\mathrm{sp}} \right\rparen }_{Y}p \right\rparen } p\\
  & = \mathopen{}\mathclose{ \left\lparen V_{\mathrm{sp}} \right\rparen }_{y} +
    \mathopen{}\mathclose{ \left\lparen \mathopen{}\mathclose{ \left\lparen V_{\mathrm{sp}}
    \right\rparen }_{Y}
  - \mathopen{}\mathclose{ \left\lparen U_{\mathrm{sp}} \right\rparen }_{y} \right\rparen } p -
    \mathopen{}\mathclose{ \left\lparen U_{\mathrm{sp}}
    \right\rparen }_{Y}p^{2}.
\end{align*}
Here we take partial derivatives before restricting to the graph.
The tangential derivative is the same from either side.
As long as
\begin{math} \mathopen{}\mathclose{ \left\lvert p \right\rvert } \leq 1/2 \end{math},
\eqref{rearwh:gradient} bounds the
change in \begin{math}p\end{math} by
\begin{align*}
  C\int_{0}^{Cd_{0}/L} \mathopen{}\mathclose{ \left\lparen 1 + L + \mathopen{}\mathclose{ \left\lvert \log
    \mathopen{}\mathclose{ \left\lparen d + cL \sigma \right\rparen }
    \right\rvert } \right\rparen } \,d \sigma
  & \leq Cd_{0} + \frac{C}{L}\int_{0}^{Cd_{0}} \mathopen{}\mathclose{ \left\lvert \log t \right\rvert } \,dt\\
  & \leq Cd_{0} + \frac{Cd_{0}}{L} \mathopen{}\mathclose{ \left\lparen 1 + \mathopen{}\mathclose{ \left\lvert
    \log d_{0} \right\rvert } \right\rparen }.
\end{align*}
If we reach the initial time, \begin{math} p = 0 \end{math} on the flat segment.
If we stop
in the overlap, \begin{math} p = gp_{1} = o \mathopen{}\mathclose{ \left\lparen 1 \right\rparen } \end{math} by
Lemma~\ref{lem:rearenergy}. Taking
\begin{math}d_{0}\end{math} small and then \begin{math}\tau_{0}\end{math} large we have
\begin{math} \mathopen{}\mathclose{ \left\lvert p \right\rvert } \leq1/4 \end{math} up to both exits.

The same integral bounds the logarithm of the horizontal Jacobian in absolute value.
Thus the
transported length stays comparable to \begin{math}d\end{math}.
The derivatives vanish initially
on the flat segment.
If we stop in the overlap instead, Lemma~\ref{lem:rearenergy} gives the
bounds there on scale \begin{math}d_{0}\end{math}.
For every pair
\begin{math} \mathopen{}\mathclose{ \left\lparen v, s \right\rparen } \end{math} in \eqref{rearwh:rough} the
weight absorbs the
loss on restriction, since
\begin{equation*}
  \mathopen{}\mathclose{ \left\lparen \frac{d}{d_{\sigma}} \right\rparen }^{s}
  \mathopen{}\mathclose{ \left\lparen \frac{d_{\sigma}}{d} \right\rparen }^{ 1/2 }
  = \mathopen{}\mathclose{ \left\lparen \frac{d}{d_{\sigma}} \right\rparen }^{ s - 1/2 } \leq C, \qquad s \geq1.
\end{equation*}
In the region \begin{math} d_{\sigma} \leq Ch^{D_{\mathrm{rear}}} \end{math}, \eqref{rearwh:rough}
costs at most \begin{math} C \mathopen{}\mathclose{ \left\lparen 1 + D_{\mathrm{rear}} \right\rparen }
h^{D_{\mathrm{rear}}} P_{*}
\mathopen{}\mathclose{ \left\lparen M \right\rparen } \end{math}.
This is \begin{math} o
\mathopen{}\mathclose{ \left\lparen 1 \right\rparen } \end{math} for
\begin{math} D_{\mathrm{rear}} > \kappa_{\mathrm{r}} \deg P_{*} \end{math}. Use
\eqref{rearwh:thin} on the rest of the trajectory.
The preceding integral bound gives
\begin{equation*}
  \sup_{\tau} A \mathopen{}\mathclose{ \left\lparen \tau \right\rparen } \leq C_{ d_{0} } + C \sup_{\tau}
    \mathopen{}\mathclose{ \left\lparen d_{0} +
  \frac{d_{0} \mathopen{}\mathclose{ \left\lparen 1 + \mathopen{}\mathclose{ \left\lvert \log d_{0}
    \right\rvert } \right\rparen } }{L
  \mathopen{}\mathclose{ \left\lparen \tau \right\rparen } } \right\rparen } \sup_{\tau} A
    \mathopen{}\mathclose{ \left\lparen \tau \right\rparen }.
\end{equation*}
This closes \eqref{rearwh:trial} for the same choices of \begin{math}d_{0}\end{math} and
\begin{math}\tau_{0}\end{math} and completes the proof of Lemma~\ref{rear:trace}.
\end{proof}

\subsection{Velocity on the upper edge of a strip}\label{app:strip-traces}

For both lower passages we divide the vertical velocity by the height scale before
differentiating.
This keeps the direct and reflected integrals together as the height decreases.

\begin{lemma}\label{lem:strip-traces}
On a unit chart of the body away from the axis take fixed intervals
\begin{math} I \subset I^{*} \end{math}, with \begin{math}\overline{I}\end{math} in the interior
of \begin{math}I^{*}\end{math}.
Use a horizontal length \begin{math}l\end{math} and write the
area coordinates as \begin{math} \mathopen{}\mathclose{ \left\lparen x_{*} + ly, lz \right\rparen }
\end{math}, with either horizontal
orientation.
Suppose the corresponding meridional coordinates, after translation along the wall
and division by \begin{math}l\end{math}, are \begin{math} \mathopen{}\mathclose{ \left\lparen A
\mathopen{}\mathclose{ \left\lparen y \right\rparen },
c \mathopen{}\mathclose{ \left\lparen y
\right\rparen } z \right\rparen } \end{math}, with
\begin{math} \mathopen{}\mathclose{ \left\lvert A^{\prime} \right\rvert }, c \sim 1 \end{math} and uniformly smooth
coefficients.
Let \begin{math} \zeta \in C^{\infty}_{c} \mathopen{}\mathclose{ \left\lparen I^{*}
\right\rparen } \end{math} equal one
near \begin{math}\overline{I}\end{math}.
Use as source the strip
\begin{equation*}
  \zeta \mathopen{}\mathclose{ \left\lparen t \right\rparen } \mathbf{1}_{ 0 < z < \theta B
    \mathopen{}\mathclose{ \left\lparen t \right\rparen } }, \qquad
  0 < \theta \leq 1, \qquad B \sim 1, \qquad \mathopen{}\mathclose{ \left\lvert B^{\prime} \right\rvert } \leq C.
\end{equation*}
Write \begin{math} \mathopen{}\mathclose{ \left\lparen lU, l \theta V \right\rparen } \end{math} for its two
velocity components on
\begin{math} z = \theta B \mathopen{}\mathclose{ \left\lparen y \right\rparen } \end{math} in the area chart,
omitting the motion of
the chart.
Assume \begin{math} B \in H^{m} \mathopen{}\mathclose{ \left\lparen I^{*} \right\rparen }
\end{math} at the order being
estimated.
Put \begin{math} N = 1 + \log \mathopen{}\mathclose{ \left\lparen e +
\mathopen{}\mathclose{ \left\lVert B \right\rVert }_{ H^{2} \mathopen{}\mathclose{ \left\lparen
I^{*} \right\rparen } } \right\rparen } \end{math}.
For \begin{math} 2 \leq m \leq 4 \end{math},
\begin{align*}
  \mathopen{}\mathclose{ \left\lVert U \right\rVert }_{\infty} + \mathopen{}\mathclose{ \left\lVert V
    \right\rVert }_{\infty} & \leq C, \qquad
  \mathopen{}\mathclose{ \left\lVert U^{\prime} \right\rVert }_{\infty} \leq C
    \mathopen{}\mathclose{ \left\lparen 1 + \theta N \right\rparen }, \qquad
  \mathopen{}\mathclose{ \left\lVert V^{\prime} \right\rVert }_{\infty} \leq CN, \\
  \mathopen{}\mathclose{ \left\lVert U \right\rVert }_{ H^{m} \mathopen{}\mathclose{ \left\lparen I
    \right\rparen } } + \mathopen{}\mathclose{ \left\lVert V \right\rVert }_{ H^{m}
  \mathopen{}\mathclose{ \left\lparen I \right\rparen } }
  & \leq C_{m} \mathopen{}\mathclose{ \left\lparen 1 + \theta N \right\rparen }
    \mathopen{}\mathclose{ \left\lparen 1 + \mathopen{}\mathclose{ \left\lVert B^{
    \mathopen{}\mathclose{ \left\lparen
    m \right\rparen }
  } \right\rVert }_{ L^{2} \mathopen{}\mathclose{ \left\lparen I^{*} \right\rparen } } \right\rparen }.
\end{align*}
Suprema on the left are over \begin{math}I\end{math}.
If in addition \begin{math} \mathopen{}\mathclose{ \left\lVert B
\right\rVert }_{ H^{4} \mathopen{}\mathclose{ \left\lparen I^{*} \right\rparen } } \leq M \end{math},
\begin{math} M \geq 1 \end{math},
then, with \begin{math} \nu = 1/4 \end{math} and a fixed polynomial \begin{math}P\end{math},
\begin{align*}
  \mathopen{}\mathclose{ \left\lVert U \right\rVert }_{ H^{4} \mathopen{}\mathclose{ \left\lparen I
    \right\rparen } } + \mathopen{}\mathclose{ \left\lVert V \right\rVert }_{ W^{ 1, \infty
  } \mathopen{}\mathclose{ \left\lparen I \right\rparen } } & \leq P \mathopen{}\mathclose{ \left\lparen M
    \right\rparen } \theta^{\nu}, \\
  \mathopen{}\mathclose{ \left\lVert V^{ \mathopen{}\mathclose{ \left\lparen j \right\rparen } }
    \right\rVert }_{ L^{2} \mathopen{}\mathclose{ \left\lparen I \right\rparen } } & \leq C
  \mathopen{}\mathclose{ \left\lVert B^{ \mathopen{}\mathclose{ \left\lparen j \right\rparen } }
    \right\rVert }_{ L^{2} \mathopen{}\mathclose{ \left\lparen I^{*} \right\rparen } }
  + P \mathopen{}\mathclose{ \left\lparen M \right\rparen } \theta^{\nu}, \qquad 1 \leq j \leq 4.
\end{align*}
The constant multiplying the last source norm is independent of \begin{math}M\end{math}. The
same small bound \begin{math} P \mathopen{}\mathclose{ \left\lparen M \right\rparen } \theta^{\nu} \end{math} holds in
\begin{math} H^{3} \mathopen{}\mathclose{ \left\lparen I \right\rparen } \end{math} for the horizontal
velocity averaged from the wall
to the edge and divided by \begin{math}l\end{math}.
\end{lemma}

\begin{proof}
Write \begin{math} H = cB \end{math}, \begin{math} w = \zeta/c \end{math},
\begin{math} \gamma_{\lambda} = A + i \lambda \theta H \end{math},
\begin{math} - 1 \leq \lambda \leq 1 \end{math}.
In the meridional variables
\begin{math} \mathopen{}\mathclose{ \left\lparen \xi, R \right\rparen } \end{math} the potential divided by
\begin{math}l^{2}\end{math} is
\begin{equation*}
  \Phi \mathopen{}\mathclose{ \left\lparen \xi, R \right\rparen } = \int w \mathopen{}\mathclose{ \left\lparen
    t \right\rparen } \int_{0}^{ \theta H
    \mathopen{}\mathclose{ \left\lparen t \right\rparen } }
  \mathopen{}\mathclose{ \left\lbrace K \mathopen{}\mathclose{ \left\lparen \xi, A
    \mathopen{}\mathclose{ \left\lparen t \right\rparen }, R - Z \right\rparen } - K
    \mathopen{}\mathclose{ \left\lparen \xi, A \mathopen{}\mathclose{ \left\lparen t \right\rparen }, R +
  Z \right\rparen } \right\rbrace } \,dZ\,dt.
\end{equation*}
Here \begin{math} K = a \mathopen{}\mathclose{ \left\lparen \xi, \xi^{\prime}, q \right\rparen } \log
\mathopen{}\mathclose{ \left\lvert \xi - \xi^{\prime} +
iq \right\rvert } + a_{0} \mathopen{}\mathclose{ \left\lparen \xi, \xi^{\prime}, q \right\rparen } \end{math}
with smooth uniformly
bounded coefficients, including their derivatives of any fixed order on the chart. Indeed, in
\eqref{angular-kernel:split} use the convergent power series and power series times
\begin{math} \log t \end{math} of \eqref{angular-kernel:expansion} with argument \begin{math}
\mathopen{}\mathclose{ \left\lparen
hl \right\rparen }^{2} \mathopen{}\mathclose{ \left\lparen \mathopen{}\mathclose{ \left\lparen \xi -
\xi^{\prime} \right\rparen }^{2} + q^{2}
\right\rparen } / \mathopen{}\mathclose{ \left\lparen \mu
\mu^{\prime} \right\rparen } \end{math}.
The constant logarithm of the scale in the leading term cancels
under reflection.
All other such logarithms carry at least
\begin{math} \mathopen{}\mathclose{ \left\lparen hl \right\rparen }^{2} \end{math}.
This also proves the
assertion for the planar
kernel by retaining its first term.

Evaluate at \begin{math} \mathopen{}\mathclose{ \left\lparen A \mathopen{}\mathclose{ \left\lparen y
\right\rparen }, \theta H \mathopen{}\mathclose{ \left\lparen y
\right\rparen } \right\rparen } \end{math}
and put \begin{math} K_{\lambda} = K \mathopen{}\mathclose{ \left\lparen A
\mathopen{}\mathclose{ \left\lparen y \right\rparen }, A \mathopen{}\mathclose{ \left\lparen t
\right\rparen }, \theta \mathopen{}\mathclose{ \left\lparen
H \mathopen{}\mathclose{ \left\lparen y \right\rparen } - \lambda H \mathopen{}\mathclose{ \left\lparen t
\right\rparen } \right\rparen } \right\rparen }
\end{math}, \begin{math} \dot{K} =
\mathopen{}\mathclose{ \left\lparen \partial_{\xi} + \partial_{ \xi^{\prime} } \right\rparen } K \end{math}.
Up to a common sign,
\begin{equation*}
  U = c \Phi_{R}, \qquad V = - A^{\prime} \Phi_{\xi}/\theta - c^{\prime} B \Phi_{R}.
\end{equation*}
Integration in \begin{math}Z\end{math}, and integration by parts in \begin{math}t\end{math} at
fixed \begin{math}Z\end{math}, respectively, give
\begin{align*}
  \Phi_{R} & = \int w \mathopen{}\mathclose{ \left\lparen 2K_{0} - K_{1} - K_{-1} \right\rparen } \,dt, \\
  \theta^{-1} \Phi_{\xi}
  & = \int \mathopen{}\mathclose{ \left\lparen w/A^{\prime} \right\rparen } H^{\prime}
    \mathopen{}\mathclose{ \left\lparen t \right\rparen }
    \mathopen{}\mathclose{ \left\lparen K_{1} - K_{-1} \right\rparen } \,dt\\
  &\quad + \int_{0}^{1}\!\int H \mathopen{}\mathclose{ \left\lparen t \right\rparen }
  \mathopen{}\mathclose{ \left\lbrace \mathopen{}\mathclose{ \left\lparen w/A^{\prime}
    \right\rparen }^{\prime} \mathopen{}\mathclose{ \left\lparen K_{\lambda} - K_{ -
    \lambda } \right\rparen }
  + w \mathopen{}\mathclose{ \left\lparen \dot{K}_{\lambda} - \dot{K}_{ - \lambda } \right\rparen }
    \right\rbrace } \,dt\,d \lambda.
\end{align*}
To see where the first integral in \begin{math}\Phi_{\xi}/\theta\end{math} comes from, keep
\begin{math}Z\end{math} fixed
when taking the derivative in \begin{math}t\end{math}. Then
\begin{equation*}
  \partial_{\xi} K = - \frac{1}{A^{\prime} \mathopen{}\mathclose{ \left\lparen t \right\rparen }
    }\partial_{t} K + \dot{K}.
\end{equation*}
The two derivatives in \begin{math}\dot{K}\end{math} cancel on the logarithm, so that only the
coefficients are differentiated there.
On integrating by parts we have to
differentiate the upper limit \begin{math} \theta H \mathopen{}\mathclose{ \left\lparen t \right\rparen }
\end{math} of the inner
integral.
This gives
the factor \begin{math} H^{\prime} \mathopen{}\mathclose{ \left\lparen t \right\rparen } \end{math} after
division by \begin{math}\theta\end{math}.
For the average we
make the change \begin{math} Z = \lambda \theta H \mathopen{}\mathclose{ \left\lparen t \right\rparen } \end{math} in
\begin{math} \Phi \mathopen{}\mathclose{ \left\lparen A \mathopen{}\mathclose{ \left\lparen y \right\rparen },
\theta H \mathopen{}\mathclose{ \left\lparen y \right\rparen }
\right\rparen } /\mathopen{}\mathclose{ \left\lparen \theta B \mathopen{}\mathclose{ \left\lparen y
\right\rparen } \right\rparen } \end{math}.
These computations can first be made with a regularized logarithm.
Indeed, \begin{math} \mathopen{}\mathclose{ \left\lvert A \mathopen{}\mathclose{ \left\lparen y
\right\rparen } - A \mathopen{}\mathclose{ \left\lparen t \right\rparen }
\right\rvert } \gtrsim
\mathopen{}\mathclose{ \left\lvert y - t \right\rvert } \end{math}, so the logarithms are bounded in absolute
value by \begin{math} C \mathopen{}\mathclose{ \left\lparen 1 + \mathopen{}\mathclose{ \left\lvert \log
\mathopen{}\mathclose{ \left\lvert y - t \right\rvert } \right\rvert } \right\rparen } \end{math}
on the chart.

We separate the smooth factors by expanding them in Fourier
series on a fixed box.
After one differentiation of the logarithm
we have the real part of \begin{math} \gamma_{1}^{\prime} C_{ 1 \lambda } \end{math} acting on the density.

If the density contains \begin{math}H^{\prime}\end{math} we get the bound \begin{math}CN\end{math} directly from
Lemma~\ref{prelim:cauchy}(ii).
In the other terms we write \begin{math} A^{\prime}\,dt
  = d\gamma_{\lambda} - i \lambda \theta H^{\prime}\,dt \end{math}.
Freezing the multiplier in the first term gives a logarithmic
primitive.
The second term costs \begin{math} C \theta N \end{math}.
This proves the first line.

For the higher derivatives we use Lemma~\ref{prelim:cauchy}(i) up to
either trace.
In transferring one derivative we get
\begin{equation*}
  T_{\lambda}a = \mathopen{}\mathclose{ \left\lparen \frac{a}{\gamma_{\lambda}^{\prime}} \right\rparen }^{\prime}
  = \frac{a^{\prime}}{\gamma_{\lambda}^{\prime}}
  - \frac{a\gamma_{\lambda}^{ \prime\prime }}{\mathopen{}\mathclose{ \left\lparen \gamma_{\lambda}^{\prime}
    \right\rparen }^{2}}.
\end{equation*}
Since \begin{math} \mathopen{}\mathclose{ \left\lvert \gamma_{\lambda}^{\prime} \right\rvert } \geq
\mathopen{}\mathclose{ \left\lvert A^{\prime} \right\rvert } \end{math}, the denominators are bounded away
from zero uniformly in \begin{math}\lambda\end{math}.
At most \begin{math} m - 1 \end{math} derivatives fall on the
tangents and the density together.
We use
\begin{equation*}
  \mathopen{}\mathclose{ \left\lVert B^{ \mathopen{}\mathclose{ \left\lparen 1 + r \right\rparen } }
    \right\rVert }_{ 2 \mathopen{}\mathclose{ \left\lparen m - 1 \right\rparen } /r }
  \leq C_{m} \mathopen{}\mathclose{ \left\lparen 1 + \mathopen{}\mathclose{ \left\lVert B^{
    \mathopen{}\mathclose{ \left\lparen m \right\rparen } } \right\rVert }_{2}
    \right\rparen }^{ r/\mathopen{}\mathclose{ \left\lparen m - 1 \right\rparen } },
  \qquad 1 \leq r \leq m - 1.
\end{equation*}
Indeed, for factors with orders \begin{math} 1 + r_{1}, \ldots, 1 + r_{k} \end{math} we have
\begin{math} \sum_{j}r_{j} \leq m - 1 \end{math}, so
\begin{equation*}
  \sum_{ j = 1 }^{k} \frac{r_{j}}{2 \mathopen{}\mathclose{ \left\lparen m - 1 \right\rparen } } \leq \frac{1}{2},
  \qquad
  \prod_{ j = 1 }^{k} \mathopen{}\mathclose{ \left\lparen 1 + \mathopen{}\mathclose{ \left\lVert B^{
    \mathopen{}\mathclose{ \left\lparen m \right\rparen } } \right\rVert }_{2} \right\rparen
      }^{r_{j}/\mathopen{}\mathclose{ \left\lparen m - 1 \right\rparen } }
  \leq 1 + \mathopen{}\mathclose{ \left\lVert B^{ \mathopen{}\mathclose{ \left\lparen m \right\rparen } }
    \right\rVert }_{2}.
\end{equation*}
Thus H\"older's inequality and the \begin{math}L^{p}\end{math} bound for the Cauchy integral
give at most linear dependence on the highest norm.

It remains to consider the term in which all \begin{math} m - 1 \end{math} derivatives act
on the target.
Here we need a supremum bound on the integral.
The highest derivative comes from \begin{math}\gamma_{1}^{\prime}\end{math} or from a coefficient
depending on \begin{math} \theta H \mathopen{}\mathclose{ \left\lparen y \right\rparen } \end{math}, and in
either case has a
factor \begin{math}\theta\end{math}.
The bound
\begin{math}CN\end{math} for the integral thus adds only \begin{math} C \theta N \end{math} to the coefficient of the
highest norm.
This proves the \begin{math}H^{m}\end{math} estimate.

To compare two values of \begin{math}\lambda\end{math}, set \begin{math} \theta = 0 \end{math}
in the smooth factors, the numerators involving graph derivatives and the coefficients arising in
integration by parts.
The error is at most \begin{math} \theta P \mathopen{}\mathclose{ \left\lparen M
\right\rparen } \end{math} by
the estimates just proved.
Keep \begin{math}\theta\end{math} in the kernels.
For logarithms,
splitting at \begin{math} \mathopen{}\mathclose{ \left\lvert t - y \right\rvert } = \theta \end{math} gives
\begin{math} O \mathopen{}\mathclose{ \left\lparen \theta \log \mathopen{}\mathclose{ \left\lparen e/\theta
\right\rparen } \right\rparen } \end{math} in
\begin{math}L^{1}_{t}\end{math}.
For the Cauchy kernels the remaining multipliers are real. We
estimate the real parts on real densities of unit \begin{math}H^{1}\end{math} norm.

For fixed \begin{math}y\end{math} use \begin{math} u = A \mathopen{}\mathclose{ \left\lparen y
\right\rparen } - A \mathopen{}\mathclose{ \left\lparen
t \right\rparen } \end{math} as integration variable and put
\begin{equation*}
  e_{0} = \theta \mathopen{}\mathclose{ \left\lparen 1 - \lambda \right\rparen } H
    \mathopen{}\mathclose{ \left\lparen y \right\rparen }, \qquad
  p = \frac{\lambda \theta H^{\prime} \mathopen{}\mathclose{ \left\lparen y \right\rparen } }{A^{\prime}
    \mathopen{}\mathclose{ \left\lparen y \right\rparen } }.
\end{equation*}
Since \begin{math}A\end{math} is smooth and \begin{math} \mathopen{}\mathclose{ \left\lvert A^{\prime}
\right\rvert } \sim1 \end{math},
we have \begin{math} y - t = u/A^{\prime} \mathopen{}\mathclose{ \left\lparen y \right\rparen } + O
\mathopen{}\mathclose{ \left\lparen u^{2}
\right\rparen } \end{math}. Hence
\begin{align*}
  H \mathopen{}\mathclose{ \left\lparen y \right\rparen } - H \mathopen{}\mathclose{ \left\lparen t
    \right\rparen } & = \frac{H^{\prime} \mathopen{}\mathclose{ \left\lparen y
    \right\rparen } }{A^{\prime} \mathopen{}\mathclose{ \left\lparen y \right\rparen } }u + O
      \mathopen{}\mathclose{ \left\lparen M \mathopen{}\mathclose{ \left\lvert u
    \right\rvert }^{ 3/2 } \right\rparen }, \\
  \gamma_{1} \mathopen{}\mathclose{ \left\lparen y \right\rparen } - \gamma_{\lambda}
    \mathopen{}\mathclose{ \left\lparen t \right\rparen }
  & = u + i e_{0} + i \lambda \theta \mathopen{}\mathclose{ \left\lparen H
    \mathopen{}\mathclose{ \left\lparen y \right\rparen } - H \mathopen{}\mathclose{ \left\lparen t
    \right\rparen } \right\rparen } \\
  & = \mathopen{}\mathclose{ \left\lparen 1 + ip \right\rparen } u + i e_{0} + O
    \mathopen{}\mathclose{ \left\lparen M \theta \mathopen{}\mathclose{ \left\lvert u \right\rvert }^{ 3/2
      } \right\rparen }.
\end{align*}
Both denominators have real part \begin{math}u\end{math}.
In each, the imaginary part differs
from \begin{math}e_{0}\end{math} by at most \begin{math} C \theta \mathopen{}\mathclose{ \left\lvert u \right\rvert }
\end{math}, by the slope
bound.
Thus both moduli are at least \begin{math} c \mathopen{}\mathclose{ \left\lparen
\mathopen{}\mathclose{ \left\lvert u \right\rvert } + e_{0}
\right\rparen } \end{math}.
With these lower bounds on the denominators we can subtract
the reciprocals to get
\begin{equation*}
  \mathopen{}\mathclose{ \left\lvert \frac{1}{\gamma_{1} \mathopen{}\mathclose{ \left\lparen y \right\rparen }
    - \gamma_{\lambda} \mathopen{}\mathclose{ \left\lparen t \right\rparen } }
  - \frac{1}{\mathopen{}\mathclose{ \left\lparen 1 + ip \right\rparen } u + i e_{0}} \right\rvert }
  \leq \frac{CM \theta \mathopen{}\mathclose{ \left\lvert u \right\rvert }^{ 3/2 }}
  {\mathopen{}\mathclose{ \left\lparen \mathopen{}\mathclose{ \left\lvert u \right\rvert } + e_{0} \right\rparen }^{2}}
  \leq CM \theta \mathopen{}\mathclose{ \left\lvert u \right\rvert }^{ -1/2 }.
\end{equation*}
The majorant on the right is integrable independently of \begin{math}e_{0}\end{math}.

To see the effect of dropping the slope \begin{math}p\end{math} we write
\begin{equation*}
  \frac{1}{\mathopen{}\mathclose{ \left\lparen 1 + ip \right\rparen } u + i e_{0}} - \frac{1}{u + i e_{0}}
  = \frac{-ipu}{\mathopen{}\mathclose{ \left\lparen \mathopen{}\mathclose{ \left\lparen 1 + ip \right\rparen }
    u + i e_{0} \right\rparen } \mathopen{}\mathclose{ \left\lparen
    u + i e_{0} \right\rparen } }.
\end{equation*}
First let \begin{math} e_{0} > 0 \end{math}.
On \begin{math} \mathopen{}\mathclose{ \left\lvert u
\right\rvert } \leq e_{0}
\end{math} we can integrate the absolute value of
the difference, at a cost of at most
\begin{equation*}
  \frac{C \theta}{e_{0}^{2}}\int_{-e_{0}}^{e_{0}} \mathopen{}\mathclose{ \left\lvert u \right\rvert } \,du
  \leq C \theta.
\end{equation*}
For \begin{math} \mathopen{}\mathclose{ \left\lvert u \right\rvert } > e_{0} \end{math} we single out the odd
term and write the
difference as
\begin{equation*}
  - \frac{ip}{1 + ip}\,\frac{1}{u}
  + O \mathopen{}\mathclose{ \left\lparen \frac{\theta e_{0}}{u^{2}} \right\rparen }.
\end{equation*}
The error has integral in absolute value at most \begin{math} C \theta \end{math}, since \begin{math}
e_{0}\int_{e_{0}}^{\infty}u^{-2}\,du = 1 \end{math}.

Include the smooth Jacobian in the density and subtract the
value of this density at zero. Indeed, on a fixed symmetric
interval the constant integrates to zero against \begin{math}1/u\end{math}, also
after removal of \begin{math} \mathopen{}\mathclose{ \left\lbrack - e_{0}, e_{0} \right\rbrack } \end{math}.

By the \begin{math}H^{1}\end{math} estimate the density left after subtraction is \begin{math} O
\mathopen{}\mathclose{ \left\lparen \mathopen{}\mathclose{ \left\lvert u \right\rvert }^{ 1/2 }
\right\rparen } \end{math}.
We are thus left to integrate at most \begin{math} C \theta \mathopen{}\mathclose{ \left\lvert u
\right\rvert }^{ -1/2 }
\end{math}.
For \begin{math} e_{0} = 0 \end{math} the same
subtraction gives the bound \begin{math} O \mathopen{}\mathclose{ \left\lparen \theta \right\rparen }
\end{math} in principal value.

For the last kernel we compare its real part with \begin{math}1/u\end{math} by writing
\begin{equation*}
  \Re \mathopen{}\mathclose{ \left\lparen u + i e_{0} \right\rparen }^{-1} - 1/u = -
    e_{0}^{2}/\mathopen{}\mathclose{ \left\lbrace u \mathopen{}\mathclose{ \left\lparen u^{2} +
  e_{0}^{2} \right\rparen } \right\rbrace }.
\end{equation*}
We can again subtract the density at zero by oddness.
For \begin{math} e_{0} > 0 \end{math}
the integral on the symmetric interval is then bounded by
\begin{equation*}
  C\int_{0}^{e_{0}}u^{ -1/2 }\,du
  + C e_{0}^{2}\int_{e_{0}}^{\infty}u^{ -5/2 }\,du
  \leq C \sqrt{e_{0}}.
\end{equation*}
Outside this interval we have the bound \begin{math} C e_{0}^{2} \end{math}.

For \begin{math} e_{0} = 0 \end{math} the two principal values coincide.
With the real factors
frozen, the one-sided jump has real part \begin{math} O \mathopen{}\mathclose{ \left\lparen \theta
\right\rparen } \end{math}.
Since \begin{math} 0 \leq e_{0} \leq C \theta \end{math} we can
bound all these errors, including the logarithmic one above,
by \begin{math} P \mathopen{}\mathclose{ \left\lparen M \right\rparen } \theta^{\nu} \end{math} with
\begin{math} \nu = 1/4 \end{math}.

All frozen densities for \begin{math}\Phi_{R}\end{math} through order four and
\begin{math}\Phi/\theta\end{math} through order three have \begin{math}H^{1}\end{math} norm
bounded by \begin{math} P \mathopen{}\mathclose{ \left\lparen M \right\rparen } \end{math}. After
\begin{math}j\end{math} derivatives
of \begin{math}\Phi_{\xi}/\theta\end{math} only the term with \begin{math} j - 1 \end{math}
transfers onto \begin{math}H^{\prime}\end{math} requires the \begin{math}L^{2}\end{math}
bound.
Its top density is \begin{math} c \mathopen{}\mathclose{ \left\lparen t \right\rparen } B^{
\mathopen{}\mathclose{ \left\lparen j \right\rparen }
} \mathopen{}\mathclose{ \left\lparen t \right\rparen } \end{math} with
multipliers bounded independently of \begin{math}M\end{math}. Lemma~\ref{prelim:cauchy}(i) gives
the stated coefficient.
Approximation by smooth positive graphs and weak lower semicontinuity
finish the proof.
\end{proof}

\section{The two front graphs}\label{rev:front}
\label{sec:front-dec}

The two graphs at the front may coincide.
To apply
Proposition~\ref{front:estimate} we need estimates that remain uniform
as their separation tends to zero.
We recover spatial derivatives of
both graphs from \begin{math} \phi, w, z \end{math} at fixed time, then estimate the adjoining
arc and the initial values used in Proposition~\ref{prop:continuation}.

Write \begin{math} L = L_{\rho} \end{math} and \begin{math} \Lambda \mathopen{}\mathclose{ \left\lparen Y
\right\rparen } = L_{ \max
\mathopen{}\mathclose{ \left\lparen r_{c}, Y \right\rparen } } \end{math}.
We set
\begin{math} \mathsf{D}_{Y} = Y \partial_{Y} \end{math}, \begin{math} m = \rho^{ 2 \varepsilon }
Y^{ 1 - 2 \varepsilon } \Lambda \end{math} (\begin{math} 0 < \varepsilon < 1/2 \end{math}), and
\begin{math} \mathopen{}\mathclose{ \left\lVert u \right\rVert }_{j} = \mathopen{}\mathclose{ \left\lVert
\Lambda^{j} u \right\rVert }_{ L^{2}
\mathopen{}\mathclose{ \left\lparen m\,dY \right\rparen } } \end{math}.

\paragraph{Matching the front graphs.}
We make this comparison at a fixed time, after computing the velocities
and the states in the original charts.
Only the interpolation below uses the
matched graphs.
All time derivatives in \eqref{fd:chain} and
\eqref{front:clock} act on the original graphs and their indicated changes of
coordinates.
Let \begin{math} b_{+} = g_{F} - g_{f}\geq0 \end{math}.
By \eqref{mat:turn-small} we may use
the two matching
heights
\begin{equation*}
  s_{1} = r_{c}^{ 2/3 }, \qquad s = r_{c}^{ 1/3 }, \qquad
  r_{c} \ll s_{1} \ll s \ll r_{J} \ll \rho
\end{equation*}
We leave the graphs unchanged up to \begin{math}s_{1}\end{math} and prescribe them above
\begin{math}2s_{1}\end{math} by \begin{math} g_{ f, b } = g_{0} \end{math} and \begin{math} g_{F,
b} = g_{0} + \chi_{\mathrm{gap}} \mathopen{}\mathclose{ \left\lparen Y \right\rparen } b_{+} \end{math}. Here
\begin{math}\chi_{\mathrm{gap}}\end{math} equals one below \begin{math}\rho/8\end{math} and zero above
\begin{math}\rho/4\end{math}.
A common shear joins the two pairs on \begin{math} \mathopen{}\mathclose{ \left\lparen s_{1}, 2s_{1}
\right\rparen } \end{math}.

On the segment from this pair to the actual graphs the gap is
\begin{math} \mathopen{}\mathclose{ \left\lparen \theta + \mathopen{}\mathclose{ \left\lparen 1 - \theta
\right\rparen } \chi_{\mathrm{gap}}
\right\rparen } b_{+} \geq 0 \end{math} for \begin{math} 0 \leq \theta \leq 1 \end{math}.
If we raise the
passive graph by a positive constant
the gap becomes strictly positive and its variation with respect
to \begin{math}\theta\end{math} stays the same.
We can now apply the fundamental theorem
of calculus.
We keep the lift fixed until we have transferred
the tangential derivatives, then let it tend to zero. At
coincidence the limit is the exterior trace by
Lemma~\ref{prelim:exterior-limit}.

Set \begin{math} q \mathopen{}\mathclose{ \left\lparen y \right\rparen } = b_{+}
\mathopen{}\mathclose{ \left\lparen dy \right\rparen } /d \end{math}. On
\begin{math} Y \sim d \geq s \end{math} we interpolate between \eqref{mat:cohort} and
\eqref{mat:upper-local} to obtain
\begin{equation*}
  \mathopen{}\mathclose{ \left\lVert q \right\rVert }_{\infty} \leq C \mathopen{}\mathclose{ \left\lparen
    r_{c}/d \right\rparen }^{ 3/2 }, \qquad
  \mathopen{}\mathclose{ \left\lVert q \right\rVert }_{ H^{3} } \leq CL_{d}^{N}
    \mathopen{}\mathclose{ \left\lparen r_{c}/d \right\rparen }^{ 3/8 }.
\end{equation*}
The first height moment of this source is \begin{math} O \mathopen{}\mathclose{ \left\lparen s_{1}^{3}
\right\rparen } \end{math}.
By reflection its
contribution and that of the lower strip satisfy
\begin{equation*}
  d^{ j - 1 } \mathopen{}\mathclose{ \left\lvert \nabla^{j} E \right\rvert } \leq C_{j}
    \mathopen{}\mathclose{ \left\lbrace \mathopen{}\mathclose{ \left\lparen s_{1}/d
    \right\rparen }^{3} +
  \mathopen{}\mathclose{ \left\lparen r_{c}/d \right\rparen }^{2} \right\rbrace }.
\end{equation*}
Below \begin{math}2s\end{math} we integrate the bounds \begin{math} P \mathopen{}\mathclose{ \left\lparen
L_{c} \right\rparen }
\end{math} for the scaled derivatives.
This gives \begin{math} C \rho^{\varepsilon} s^{ 1 -
\varepsilon } P \mathopen{}\mathclose{ \left\lparen L_{c} \right\rparen } \end{math}.
At \begin{math} y_{0}
\sim r_{c} \end{math}
the Hardy lift contributes at most \begin{math} C \rho^{\varepsilon}
r_{c}^{ - \varepsilon } L_{c}^{ j + 1/2 } \mathopen{}\mathclose{ \left\lvert A \right\rvert } \end{math},
where \begin{math} \mathopen{}\mathclose{ \left\lvert A \right\rvert } \leq Cr_{c} P
\mathopen{}\mathclose{ \left\lparen L_{c} \right\rparen }
\end{math}.
Combining these bounds with \eqref{mat:turn-input}
we obtain \begin{math} T_{\mu} = C \rho^{ - M } r_{c}^{\nu}
\mathopen{}\mathclose{ \left\lparen 1 + L_{c} \right\rparen }^{M} = O \mathopen{}\mathclose{ \left\lparen
h^{2} \right\rparen } \end{math} in
Lemma~\ref{lem:quadcut}.

\paragraph{Difference equations and spatial recovery.}
Translate the base graphs by the common displacement along \begin{math} Y = 0 \end{math}. On
\begin{math} J = \mathopen{}\mathclose{ \left\lparen s, \rho \right\rparen } \end{math} (\begin{math} s =
r_{c}^{ 1/3 } \end{math}),
set \begin{math} e_{i} = g_{i} - g_{ i, b } \end{math},
\begin{math} p_{i} = e_{i}^{\prime} \end{math},
\begin{math} U_{i} = V^{Y} \mathopen{}\mathclose{ \left\lparen g_{i}, Y \right\rparen } \end{math},
\begin{math} \delta U_{i} = U_{i} - U_{ i, b } \end{math},
\begin{math} M_{i} = \nabla V \mathopen{}\mathclose{ \left\lparen g_{i}, Y \right\rparen } \end{math}, and
\begin{math} H \mathopen{}\mathclose{ \left\lparen t, M
\right\rparen } = V^{X}_{Y} + \mathopen{}\mathclose{ \left\lparen V^{X}_{X} - V^{Y}_{Y} \right\rparen } t -
V^{Y}_{X} t^{2} \end{math}. The
differentiated normal-velocity difference is
\begin{equation}
  \label{front:F1}
  f_{i} = - U_{i} p_{i}^{\prime} - g_{ i, b }^{ \prime \prime } \delta U_{i}
  + H \mathopen{}\mathclose{ \left\lparen g_{i}^{\prime}, M_{i} \right\rparen } - H
    \mathopen{}\mathclose{ \left\lparen g_{ i, b }^{\prime}, M_{ i, b }
    \right\rparen },
\end{equation}
where \begin{math} H \mathopen{}\mathclose{ \left\lparen g_{i}^{\prime}, S_{\Lambda} \right\rparen } - H
\mathopen{}\mathclose{ \left\lparen g_{ i, b }^{\prime},
S_{\Lambda} \right\rparen } = - 2 \kappa_{\mathrm{f}} \Lambda p_{i} \end{math} for \begin{math} S_{\Lambda}
  = \mathrm{diag} \mathopen{}\mathclose{ \left\lparen - \kappa_{\mathrm{f}} \Lambda, \kappa_{\mathrm{f}}
    \Lambda \right\rparen } \end{math},
while \begin{math} U_{i}/Y, \mathopen{}\mathclose{ \left\lparen U_{i} \right\rparen }_{Y} =
\kappa_{\mathrm{f}} \Lambda + O \mathopen{}\mathclose{ \left\lparen A
\right\rparen } \end{math} and \begin{math} \mathopen{}\mathclose{ \left\lvert M_{i} - S_{\Lambda}
\right\rvert } \leq CA \end{math}
by Section~\ref{sec:material}.

On a shell \begin{math} Y = dy \end{math}, set
\begin{math} g_{ i, \theta } = g_{ i, b } + \theta e_{i} \end{math}, \begin{math} \gamma_{ i,
\theta } \mathopen{}\mathclose{ \left\lparen y \right\rparen } = g_{ i, \theta }
\mathopen{}\mathclose{ \left\lparen dy \right\rparen } /d + iy \end{math}, and
\begin{math} u_{i} \mathopen{}\mathclose{ \left\lparen y \right\rparen } = e_{i}
\mathopen{}\mathclose{ \left\lparen dy \right\rparen } /d \end{math}.
We split the
tangent-measure Cauchy difference into the transform of \begin{math} b_{f} - b_{b} \end{math} (a
smooth multiplier times \begin{math}p_{f}\end{math}) and the variation of the transform acting
on the base tangent density \begin{math}b_{b}\end{math}, which integrates by parts to the
\begin{math}\theta\end{math}-integral of
\begin{equation}
  \label{front:F2}
  \mathcal{J}_{ if, \theta } \mathopen{}\mathclose{ \left\lparen y \right\rparen } = - \int
  b_{b}^{\prime} \mathopen{}\mathclose{ \left\lparen z \right\rparen } \frac{u_{f}
    \mathopen{}\mathclose{ \left\lparen z \right\rparen } - u_{i}
  \mathopen{}\mathclose{ \left\lparen y \right\rparen } }{\gamma_{ f, \theta }
    \mathopen{}\mathclose{ \left\lparen z \right\rparen } - \gamma_{ i, \theta }
  \mathopen{}\mathclose{ \left\lparen y \right\rparen } }\,dz,
\end{equation}
since the endpoint terms at each interior join cancel.
We turn
to the remainder in \eqref{front:F1}, which we need to estimate
on each of the two graphs.

\begin{lemma}\label{lem:frontrecovery}
Under the common geometric and reference controls, write \begin{math}R_{i}\end{math} for the
remainder in \eqref{front:F1} after extracting \begin{math} - U_{i} p_{i}^{\prime} - 2
\kappa_{\mathrm{f}} \Lambda p_{i} \end{math}. Then
\begin{equation}
  \label{front:F3}
  \begin{aligned}
  \mathopen{}\mathclose{ \left\lVert R \right\rVert }_{ j, J } & \leq C \mathopen{}\mathclose{ \left\lVert A
    \mathopen{}\mathclose{ \left\lparen p, e/Y \right\rparen }
    \right\rVert }_{ j, J
  } + D_{j}, \\
  \mathopen{}\mathclose{ \left\lVert \mathsf{D}_{Y} R \right\rVert }_{ j, J } & \leq C
    \mathopen{}\mathclose{ \left\lVert \mathopen{}\mathclose{ \left\lparen 1 +
  \Lambda \right\rparen } \mathopen{}\mathclose{ \left\lparen p, \mathsf{D}_{Y}
  p, e/Y \right\rparen } \right\rVert }_{ j, J } + D_{j}^{ \mathopen{}\mathclose{ \left\lparen 1 \right\rparen } },
  \end{aligned}
\end{equation}
where \begin{math} A = 1 + \log^{2} \mathopen{}\mathclose{ \left\lparen e + \Lambda \right\rparen } \end{math} and
\begin{math} D_{j}, D_{j}^{ \mathopen{}\mathclose{ \left\lparen 1 \right\rparen } } \end{math} collect the
adjoining active source,
separated volume, microscopic, and reference data.
We deduce that for \begin{math} f_{i} = - U_{i}
p_{i}^{\prime} - 2 \kappa_{\mathrm{f}} \Lambda p_{i} + R_{i} \end{math},
\begin{equation}
  \label{front:F4}
  \mathopen{}\mathclose{ \left\lVert \mathopen{}\mathclose{ \left\lparen p, \mathsf{D}_{Y} p, e/Y
    \right\rparen } \right\rVert }_{ j + 1, J }
  \leq C_{j}(\mathopen{}\mathclose{ \left\lVert f \right\rVert }_{ j, J } + D_{j} + \text{endpoint lift and current}),
\end{equation}
and for \begin{math} j = 3/2 \end{math} commuting with \begin{math}\mathsf{D}_{Y}\end{math}
gives
\begin{equation*}
  \mathopen{}\mathclose{ \left\lVert \mathopen{}\mathclose{ \left\lparen e/Y, p, \mathsf{D}_{Y} p,
    \mathsf{D}_{Y}^{2} p \right\rparen } \right\rVert }_{ 5/2, J } +
    L^{3} \mathopen{}\mathclose{ \left\lvert a_{\phi} \right\rvert }
  \leq C \mathopen{}\mathclose{ \left\lparen \mathopen{}\mathclose{ \left\lVert
    \mathopen{}\mathclose{ \left\lparen p_{w}, \mathsf{D}_{Y} p_{w} \right\rparen } \right\rVert }_{ 3/2, J } + L^{2}
    \mathopen{}\mathclose{ \left\lvert
    a_{w} \right\rvert } + \text{data} \right\rparen }.
\end{equation*}
\end{lemma}
\begin{proof}
For the terms of \eqref{front:F2} on comparable shells, the \begin{math}u_{f}\end{math} term is
bounded by \begin{math} C \mathopen{}\mathclose{ \left\lVert u_{f} \right\rVert }_{2} \end{math}.
In parallel, pulling
\begin{math} u_{i} \mathopen{}\mathclose{ \left\lparen y \right\rparen } \end{math} outside the transform
contributes at most
\begin{math} CA \mathopen{}\mathclose{ \left\lVert u_{i} \right\rVert }_{2} \end{math} (since the scaled
base derivatives
are bounded and subtracting the tangent constant via Lemma~\ref{prelim:cauchy}(ii) contributes at
most \begin{math} C \mathopen{}\mathclose{ \left\lparen 1 + \log L_{d} \right\rparen } \end{math}).

\smallskip
We transfer the kernel derivative in \eqref{front:F2} to the source by
Lemma~\ref{prelim:cauchy}(i): in the \begin{math}u_{f}\end{math} term, differentiating
\begin{math} u_{f} b_{b}^{\prime}/\gamma_{ f, \theta }^{\prime} \end{math} produces
\begin{math}p_{f}\end{math} and a base curvature plus a bounded multiplier times \begin{math} \theta
\partial_{y} \mathopen{}\mathclose{ \left\lbrack p_{f} \mathopen{}\mathclose{ \left\lparen dy \right\rparen }
\right\rbrack } \end{math} (placed in
\begin{math}L^{2}\end{math}, with the remaining centered \begin{math}u_{f}\end{math} in
\begin{math}L^{\infty}\end{math}) for one
\begin{math} \mathsf{D}_{Y} = y \partial_{y} \end{math} derivative.
The same
\begin{math}L^{2}\end{math} estimate applies to the \begin{math}u_{i}\end{math} term and to
\begin{math} b_{f} - b_{b} \end{math}, uniformly at exterior coincidence by
Lemma~\ref{front:cauchy}.

For the vertical component we differentiate along each graph.
The chain rule gives
\begin{equation*}
  \mathsf{D}_{Y} \mathopen{}\mathclose{ \left\lparen \delta U_{i}/Y \right\rparen } =
    \mathopen{}\mathclose{ \left\lparen M_{i} - M_{ i, b }
    \right\rparen }^{Y} \cdot
  \mathopen{}\mathclose{ \left\lparen g_{i}^{\prime}, 1 \right\rparen }
  + p_{i}\,\partial_{X} V_{b}^{Y} \mathopen{}\mathclose{ \left\lparen g_{ i, b }, Y \right\rparen } - \delta U_{i}/Y,
\end{equation*}
so the differentiated remainder involves only \begin{math} p, \mathsf{D}_{Y} p, e/Y \end{math}.

\smallskip
For \begin{math} S < Y/2 \end{math} reflection gives a positive power of \begin{math}S/Y\end{math}.
On larger shells we bound the difference of velocity gradients by
\begin{equation*}
  C\int_{Y}^{Y_{*}} \mathopen{}\mathclose{ \left\lvert \frac{e_{f} \mathopen{}\mathclose{ \left\lparen S
    \right\rparen } }{S} \right\rvert } \frac{dS}{S}.
\end{equation*}
In \begin{math} L^{2} \mathopen{}\mathclose{ \left\lparen m\,dY \right\rparen } \end{math} the ratio of the
two shell weights gives
\begin{math} \mathopen{}\mathclose{ \left\lparen Y/S \right\rparen }^{ 1 - \varepsilon } \end{math} up to a
polynomial in
\begin{math} \log \mathopen{}\mathclose{ \left\lparen S/Y \right\rparen } \end{math}.
Writing \begin{math}S\sim2^{j}Y\end{math} we can sum since, for each fixed \begin{math}N\end{math},
\begin{equation*}
  \sum_{ j\geq1 }2^{ -j \mathopen{}\mathclose{ \left\lparen 1 - \varepsilon \right\rparen } }
    \mathopen{}\mathclose{ \left\lparen 1 + j \right\rparen }^{N} < \infty.
\end{equation*}
For the other separated kernels we use \eqref{upper:kernel}.
By Remark~\ref{rem:ring-lift} the ring terms gain \begin{math}hd\end{math} locally
and \begin{math}hS\end{math} on larger shells.
This proves \eqref{front:F3}.

\smallskip
For the translation \begin{math}a\end{math} along \begin{math} Y = 0 \end{math}, pulling back by
\begin{math}\Xi_{a}\end{math} implies damping \begin{math} \lambda_{A} \geq cL \end{math} by
\eqref{front:lambda}, the active slope functional is bounded by \begin{math} C_{\varepsilon} L^{
  - 1/2 } \mathopen{}\mathclose{ \left\lVert p_{f} \right\rVert }_{\mathcal{P}} \end{math} by
    Lemma~\ref{front:wall} (with
the front transition region and thin lower branch adding at most
\begin{math} Cr_{c} P_{1} \mathopen{}\mathclose{ \left\lparen L_{c} \right\rparen } \end{math}), and
\begin{math}B_{\rho}\end{math}
satisfies \eqref{front:Bbound} (with \begin{math} \mathopen{}\mathclose{ \left\lVert \mathsf{D}_{Y} B_{\rho}
\right\rVert }_{j}
  \leq C_{j} L^{ j + 3/2 } \end{math}), whence \begin{math} L^{ j + 3/2 } \mathopen{}\mathclose{ \left\lvert
    a \right\rvert }
  \leq CL^{ j + 1/2 } \mathopen{}\mathclose{ \left\lparen \mathopen{}\mathclose{ \left\lvert b \right\rvert }
    + \mathopen{}\mathclose{ \left\lvert f_{A} \right\rvert } \right\rparen }
  + CL^{-1} \mathopen{}\mathclose{ \left\lVert \Lambda^{ j + 1 } p \right\rVert }_{\mathcal{P}} \end{math}. Testing
\begin{math} f_{i} = - U_{i} p_{i}^{\prime} - 2 \kappa_{\mathrm{f}} \Lambda p_{i} + R_{i} \end{math}
against \begin{math} - m \Lambda^{ 2j + 1 } p_{i} \end{math} yields damping \begin{math}
\mathopen{}\mathclose{ \left\lparen 1
  + \varepsilon \right\rparen } \kappa_{\mathrm{f}}
\Lambda +
O_{j} \mathopen{}\mathclose{ \left\lparen A \right\rparen } \end{math} with a favorable sign at the upper
endpoint; absorbing
\eqref{front:F3} via Hardy's inequality gives \eqref{front:F4} (and recovers
\begin{math} \mathsf{D}_{Y} p_{i} \end{math} from
\begin{math} v_{i} = U_{i}/Y \sim \Lambda \end{math}). Applying
\begin{math}\mathsf{D}_{Y}\end{math} once more gives
\begin{equation*}
  v_{i} \mathsf{D}_{Y}^{2} p_{i} = -\mathsf{D}_{Y} f_{i} - \mathopen{}\mathclose{ \left\lparen \mathsf{D}_{Y}
  v_{i} + 2 \kappa_{\mathrm{f}} \Lambda \right\rparen } \mathsf{D}_{Y} p_{i}
  - 2 \kappa_{\mathrm{f}} \mathopen{}\mathclose{ \left\lparen \mathsf{D}_{Y} \Lambda \right\rparen } p_{i} +
    \mathsf{D}_{Y} R_{i},
\end{equation*}
which at \begin{math} j = 3/2 \end{math} yields the stated bound on \begin{math} \mathopen{}\mathclose{ \left\lVert
\mathopen{}\mathclose{ \left\lparen e/Y, p, \mathsf{D}_{Y} p, \mathsf{D}_{Y}^{2} p \right\rparen }
\right\rVert }_{ 5/2, J } + L^{3}
\mathopen{}\mathclose{ \left\lvert a_{\phi} \right\rvert } \end{math}.
\end{proof}

Applying Lemma~\ref{lem:frontrecovery} to the linearized equation
\begin{math} z = D \mathcal{N}_{h} \mathopen{}\mathclose{ \left\lparen \phi \right\rparen } w \end{math} and to
\begin{math} w = \mathcal{N}_{h} \mathopen{}\mathclose{ \left\lparen \phi \right\rparen } \end{math} recovers
the spatial norms of both
lower front states \begin{math} \mathopen{}\mathclose{ \left\lparen \phi, w \right\rparen } \end{math} in
terms of the top state
\begin{math}z\end{math}.

\begin{lemma}\label{lem:spatial}
For the front graphs under the geometric bounds above, set
\begin{align*}
  X_{w} & = \mathopen{}\mathclose{ \left\lVert \mathopen{}\mathclose{ \left\lparen \eta_{w}/Y, p_{w},
    \mathsf{D}_{Y} p_{w} \right\rparen } \right\rVert }_{ 3/2 } +
  L^{2} \mathopen{}\mathclose{ \left\lvert
  a_{w} \right\rvert }, \\
  X_{\phi} & = \mathopen{}\mathclose{ \left\lVert \mathopen{}\mathclose{ \left\lparen \eta_{\phi}/Y,
    p_{\phi}, \mathsf{D}_{Y}
  p_{\phi}, \mathsf{D}_{Y}^{2} p_{\phi} \right\rparen } \right\rVert }_{ 5/2 } + L^{3}
  \mathopen{}\mathclose{ \left\lvert a_{\phi} \right\rvert }.
\end{align*}
Then
\begin{equation*}
  X_{w} + X_{\phi} \leq C \mathopen{}\mathclose{ \left\lbrace \mathopen{}\mathclose{ \left\lVert
    \sqrt{\Lambda} p_{z} \right\rVert }_{\mathcal{P}}
  + L \mathopen{}\mathclose{ \left\lvert a_{z} \right\rvert } + \mathcal{D}_{1} + \mathcal{D}_{2} \right\rbrace },
\end{equation*}
where \begin{math} \mathcal{D}_{1}, \mathcal{D}_{2} \end{math} include the adjoining and original
endpoint data of the two spatial equations.
\end{lemma}
\begin{proof}
Linearizing \begin{math} w = N \mathopen{}\mathclose{ \left\lparen \phi \right\rparen } \end{math} at the
front graph in direction
\begin{math} d_{i} = w_{i}/Q_{i} \end{math} gives
\begin{equation*}
  \partial_{Y} \delta N_{i} \mathopen{}\mathclose{ \left\lbrack d \right\rbrack } = - U_{i} d_{i}^{ \prime \prime }
  + \mathopen{}\mathclose{ \left\lparen J_{ XX } - J_{ YY } - 2q_{i} J_{ YX } \right\rparen } d_{i}^{\prime}
  + H \mathopen{}\mathclose{ \left\lparen q_{i}, \delta J_{i} \right\rparen } - q_{i}^{\prime} \delta U_{i},
\end{equation*}
with \begin{math} q_{i} = g_{i}^{\prime} \end{math},
\begin{math} J_{i} = \nabla V \mathopen{}\mathclose{ \left\lparen g_{i}, Y \right\rparen } \end{math}, and
leading damping \begin{math} -
2 \kappa_{\mathrm{f}} \Lambda + O \mathopen{}\mathclose{ \left\lparen 1 + \log^{2} \Lambda \right\rparen }
\end{math}.
We give the
estimate of both terms containing the curvature of the actual graph.
Use \begin{math} \mathopen{}\mathclose{ \left\lVert
u \right\rVert }_{ j, J } = \mathopen{}\mathclose{ \left\lVert \Lambda^{j} u \right\rVert }_{ L^{2}
\mathopen{}\mathclose{ \left\lparen m\,dY;J \right\rparen }
} \end{math}, also with the weight \begin{math}W\end{math} below. Put
\begin{math} Y = \ell y \end{math} and \begin{math} u_{i} \mathopen{}\mathclose{ \left\lparen y
\right\rparen } = \eta_{ w, i } \mathopen{}\mathclose{ \left\lparen
\ell y \right\rparen } /\ell \end{math}, removing the common translation on shells where
\begin{math} q_{\rho} = 1 \end{math}.
All cutoffs in the next calculation are smooth on enlarged
divided intervals.

We first estimate \begin{math} H \mathopen{}\mathclose{ \left\lparen q_{i}, \delta J_{i} \right\rparen } \end{math}. In
\eqref{front:F2} we have
to evaluate the tangent density on the actual graph. Write
\begin{math} b_{f}^{\prime} = b_{b}^{\prime} + b_{\mathrm{err}}^{\prime} \end{math}.
Apart from the smooth metric terms and the prescribed data, the chain
rule gives
\begin{equation*}
  \mathopen{}\mathclose{ \left\lvert b_{\mathrm{err}}^{\prime} \right\rvert }
  \leq C \mathopen{}\mathclose{ \left\lparen \mathopen{}\mathclose{ \left\lvert \mathsf{D}_{Y}p_{ \phi, f }
    \right\rvert }
  + \mathopen{}\mathclose{ \left\lvert p_{ \phi, f } \right\rvert } \right\rparen }.
\end{equation*}
The estimate for \begin{math}b_{b}^{\prime}\end{math} is the one in \eqref{front:F3}.
In the error we can subtract the same constant \begin{math}a\end{math} from
both velocities provided we keep the two terms together.
Indeed, up to bounded tangent factors,
\begin{align*}
  &u_{i}C_{ if } \mathopen{}\mathclose{ \left\lparen b_{\mathrm{err}}^{\prime} \right\rparen } - C_{ if }
    \mathopen{}\mathclose{ \left\lparen
    u_{f}b_{\mathrm{err}}^{\prime} \right\rparen } \\
  &\qquad = \mathopen{}\mathclose{ \left\lparen u_{i} - a \right\rparen } C_{ if }
    \mathopen{}\mathclose{ \left\lparen b_{\mathrm{err}}^{\prime} \right\rparen }
  - C_{ if } \mathopen{}\mathclose{ \left\lparen \mathopen{}\mathclose{ \left\lparen u_{f} - a \right\rparen }
    b_{\mathrm{err}}^{\prime} \right\rparen }.
\end{align*}
We may therefore subtract the common translation throughout the shell.
As in the outer interpolation,
\begin{math}V_{\ell}\end{math} includes \begin{math} C \mathopen{}\mathclose{ \left\lvert a_{w} \right\rvert } /\rho
\end{math} on the cutoff annulus.
By Lemma~\ref{prelim:cauchy}(i) each term on the right is bounded in
\begin{math} L^{2} \mathopen{}\mathclose{ \left\lparen dy \right\rparen } \end{math} by \begin{math}
CV_{\ell} \mathopen{}\mathclose{ \left\lVert
b_{\mathrm{err}}^{\prime} \right\rVert }_{2} \end{math}, uniformly up to exterior coincidence.
When we
return to the measure on the shell, we divide the factor \begin{math} \Lambda^{ 1/2 } \end{math} by the
weight \begin{math} \Lambda^{ 5/2 } \end{math} in \begin{math}X_{\phi}\end{math}.
This leaves
\begin{math}CV_{\ell}/\Lambda_{\ell}^{2}\end{math}.

Separated shells are summed as in the proof of Lemma~\ref{lem:front-linear}, differentiating the
original kernel before any source transfer. A source shell of height
\begin{math} S > 2 \ell \end{math} contributes \begin{math}C\end{math} times the divided size of
the source direction and its slope plus \begin{math} C \ell/S \end{math} times the target size,
and for \begin{math} S < \ell/2 \end{math} all coefficients carry the factor
\begin{math}S/\ell\end{math}.
With the measure ratio \begin{math} \mathopen{}\mathclose{ \left\lparen
\ell/S \right\rparen }^{ 1 -
\varepsilon } \mathopen{}\mathclose{ \left\lparen \Lambda_{\ell}/\Lambda_{S} \right\rparen }^{ 1/2 }
\end{math} and the weight ratio,
at most \begin{math} C \mathopen{}\mathclose{ \left\lparen S/\ell \right\rparen }^{\alpha} \end{math} for
larger sources, the
off-diagonal sums are convolutions with
\begin{equation*}
  C \mathopen{}\mathclose{ \left\lparen 1 + \mathopen{}\mathclose{ \left\lvert \log
    \mathopen{}\mathclose{ \left\lparen S/\ell \right\rparen } \right\rvert } \right\rparen }^{N}
  \begin{cases}
  \mathopen{}\mathclose{ \left\lparen S/\ell \right\rparen }^{\varepsilon}, &S < \ell/2, \\
  \mathopen{}\mathclose{ \left\lparen \ell/S \right\rparen }^{ 1 - \varepsilon - \alpha }, &S > 2 \ell,
  \end{cases}
\end{equation*}
and are lower order in \begin{math}X_{w}\end{math}, the exterior data going into
\begin{math}\mathcal{D}_{1}\end{math}.

In the product \begin{math} - q_{i}^{\prime} \delta U_{i} \end{math} write
\begin{equation*}
  q_{i}^{\prime} = g_{ i, b }^{ \prime\prime } + \partial_{Y}p_{ \phi, i }.
\end{equation*}
We include the prescribed cutoff curvature in the first term.
For this
term the undifferentiated velocity estimate in \eqref{front:F3} suffices.
For the second one we need the following bound in a centered direction
at the front,
\begin{equation*}
  \frac{\mathopen{}\mathclose{ \left\lVert \delta U_{i} \right\rVert }_{ \infty, \ell }}{\ell}
  \leq C \mathopen{}\mathclose{ \left\lbrace V_{\ell} \mathopen{}\mathclose{ \left\lparen \Lambda_{\ell} +
    \mathcal{L}_{\ell} \right\rparen }
  + \sum_{ S > 2 \ell }V_{S}
  + \sum_{ S < \ell/2 } \frac{S}{\ell}V_{S} \right\rbrace }.
\end{equation*}
The first term comes from tangent subtraction.
On larger shells we use
oddness of the vertical velocity at the wall and on smaller ones the
preceding length estimate.

Use \begin{math} V_{S} \leq \Delta\Lambda_{S} \end{math} first on the larger shells.
Each contributes at most
\begin{math}\Delta\Lambda_{\ell}\end{math} and at the front we have at most
\begin{math}C\Lambda_{\ell}\end{math} of them.
On the
smaller shells \begin{math} S\sim2^{ -j } \ell \end{math} we use \begin{math} \Lambda_{S} \leq
\Lambda_{\ell} + Cj \end{math} and obtain
\begin{equation*}
  \sum_{ S < \ell/2 } \frac{S}{\ell}V_{S}
  \leq C\Delta\sum_{ j\geq1 }2^{ -j } \mathopen{}\mathclose{ \left\lparen \Lambda_{\ell} + j \right\rparen }
  \leq C\Delta\Lambda_{\ell}.
\end{equation*}
Thus \begin{math}C\Delta\Lambda_{\ell}^{2}\end{math} bounds both sums.
The regular data next to the front
and the cutoff of the common translation contribute \begin{math} o \mathopen{}\mathclose{ \left\lparen 1
\right\rparen } \end{math}.
Including the microscopic errors in \begin{math}T_{\mu}\end{math}, we find that the
coefficient of \begin{math}X_{\phi}\end{math} is \begin{math} C\Delta + o
\mathopen{}\mathclose{ \left\lparen 1 \right\rparen }
\end{math}.
The same holds with the weight \begin{math}W\end{math}.

No curvature trace is required at the endpoints, since the source is joined before transferring
and the lower extension and incoming trace are those of \eqref{front:primitive} and
\eqref{mat:turn-input}.
For the scalar equation the first variation of \eqref{front:wallmap} is
bounded by \begin{math} C \int \mathopen{}\mathclose{ \left\lvert \eta_{w} \right\rvert } \,dY/Y \end{math}, and since
\begin{math} c_{R} \leq CW \end{math}, \eqref{front:wallbound} gives
\begin{equation*}
  c_{R} \int_{ y_{0} }^{\rho} \mathopen{}\mathclose{ \left\lvert \eta_{w} \right\rvert } \,dY/Y
  \leq C L^{ - 1/2 } \mathopen{}\mathclose{ \left\lVert Wp_{w} \right\rVert }_{\mathcal{P}}
  + Cc_{R} \mathopen{}\mathclose{ \left\lvert A_{w} \right\rvert } \log \mathopen{}\mathclose{ \left\lparen
    \rho/y_{0} \right\rparen },
\end{equation*}
so the scalar estimate at \begin{math} j = 1/2 \end{math} uses at most
\begin{math} O \mathopen{}\mathclose{ \left\lparen L^{-1} \right\rparen } X_{w} \end{math} besides its
forcing.
In the unweighted case
set \begin{math} W = c_{R} = 1 \end{math}.

Testing as in \eqref{front:F4} at \begin{math} j = 1/2 \end{math} and absorbing the lower order
terms now gives
\begin{equation*}
  X_{w} \leq C \mathopen{}\mathclose{ \left\lparen \mathopen{}\mathclose{ \left\lVert \sqrt{\Lambda} p_{z}
    \right\rVert }_{\mathcal{P}} + L \mathopen{}\mathclose{ \left\lvert
  a_{z} \right\rvert } + \mathcal{D}_{1} \right\rparen }
  + \mathopen{}\mathclose{ \left\lparen C \Delta + o \mathopen{}\mathclose{ \left\lparen 1 \right\rparen }
    \right\rparen } X_{\phi}.
\end{equation*}
The same bound holds with all norms weighted as just specified.
Substitute \begin{math} X_{\phi}
  \leq C \mathopen{}\mathclose{ \left\lparen X_{w} + \mathcal{D}_{2} \right\rparen } \end{math} from
    \eqref{front:F4} at
\begin{math} j = 3/2 \end{math}.
Choose the exit slope \begin{math}m_{0}\end{math} small and
then the initial time large as in the estimate for \begin{math}\Delta\end{math}.
The last term
is absorbed.
\end{proof}

\subsection{The adjoining main arc}

We want the estimate near \begin{math} Y = 0 \end{math} to depend only weakly on the main arc at
\begin{math} Y = \rho \end{math}.
Choose \begin{math} 0 < \alpha < \min \mathopen{}\mathclose{ \left\lparen
\varepsilon, 1/2 -
\varepsilon \right\rparen } \end{math}, set
\begin{math} R_{\mathrm{loc}} = \rho L^{ - K_{\mathrm{loc}} } \end{math}, and take a decreasing
weight with two bounded logarithmic derivatives such that
\begin{equation*}
  W \mathopen{}\mathclose{ \left\lparen Y \right\rparen } \sim
  \begin{cases}
  1, & Y \leq R_{\mathrm{loc}}, \\
  \mathopen{}\mathclose{ \left\lparen R_{\mathrm{loc}}/Y \right\rparen }^{\alpha}, &R_{\mathrm{loc}} < Y < \rho, \\
  c_{R} = \mathopen{}\mathclose{ \left\lparen R_{\mathrm{loc}}/\rho \right\rparen }^{\alpha}, &Y \geq \rho.
  \end{cases}
\end{equation*}
The Hardy and Cauchy bounds remain uniform for \begin{math}mW^{2}\end{math}, and
\begin{math} - U \partial_{Y} \log W \geq 0 \end{math}.
Hence \eqref{front:F3}--\eqref{front:F4}
and Lemma~\ref{lem:spatial} hold with weight \begin{math}W\end{math} and scalar term
\begin{math} c_{R} \mathopen{}\mathclose{ \left\lvert a \right\rvert } \end{math}.

\emph{The spatial equations on \begin{math} s < Y < \rho \end{math}.}
Write \begin{math} X_{w} \mathopen{}\mathclose{ \left\lparen W \right\rparen }, X_{\phi}
\mathopen{}\mathclose{ \left\lparen W \right\rparen } \end{math}
for the quantities of
Lemma~\ref{lem:spatial} with this weight.
On this interval
\begin{math} \chi = 1 \end{math}, so the datum in the first equation satisfies
\begin{equation*}
  \mathopen{}\mathclose{ \left\lVert W \sqrt{\Lambda}\,p_{z} \right\rVert }_{\mathcal{P} \lparen s, \rho
    \rparen } + c_{R} L
    \mathopen{}\mathclose{ \left\lvert a_{z} \right\rvert }
  \leq C\big \lparen \mathopen{}\mathclose{ \left\lVert \chi \sqrt{\Lambda}\,p_{z}
    \right\rVert }_{\mathcal{P}} + L \mathopen{}\mathclose{ \left\lvert a_{z} \right\rvert } \big \rparen.
\end{equation*}
The upper boundary term in \eqref{front:F4} has the favorable sign.
The lower current and the lifts at \begin{math}s\end{math} cost \begin{math}CT_{\mu}\end{math} by the
matching estimates above.
We record the remaining data since
we only control the area norm of \begin{math}z\end{math} on the main arc.

On \begin{math} \rho < Y < 2 \rho \end{math} write
\begin{math} \eta_{v} = v/Q - a_{v} q_{\rho} \end{math}.
For \begin{math} v = \phi, w \end{math} put
\begin{math} j_{\phi} = 2 \end{math},
\begin{math} j_{w} = 1 \end{math}.
On this collar \begin{math} m \sim Q \sim \rho L \end{math},
\begin{math} ds = dY/Q \end{math} in the area coordinate, and the main-arc weight is
bounded below. Thus
\begin{equation*}
  \sum_{ j = 0 }^{j_{v}} \mathopen{}\mathclose{ \left\lVert \mathopen{}\mathclose{ \left\lparen
    \mathsf{D}_{Y} \right\rparen }^{j}\eta_{v} \right\rVert }_{L^{2} \mathopen{}\mathclose{ \left\lparen
      m\,dY \right\rparen } }
  \leq P_{1} \mathopen{}\mathclose{ \left\lparen L \right\rparen } \mathcal{Y}_{G} + C \rho \sqrt{L}\,
    \mathopen{}\mathclose{ \left\lvert a_{v} \right\rvert } + C \rho T_{\mu}.
\end{equation*}
On the arc we have \begin{math} \mathsf{D}_{Y} = \mathopen{}\mathclose{ \left\lparen Y/Q \right\rparen }
\partial_{s} \end{math}.
Both \begin{math} \rho L/Q \end{math} and its first two scaled derivatives are bounded by a fixed power of
\begin{math}L\end{math}, and we rescale to estimate the terms from \begin{math}q_{\rho}\end{math}. On
the comparison graph we must also account for the gap.
Its velocity is the difference of the graph speeds
taken with exterior traces, as in \eqref{front:F1}--\eqref{front:F2}.
Interpolating between
\eqref{mat:cohort} and \eqref{mat:upper-local} gives \begin{math} O \mathopen{}\mathclose{ \left\lparen P
\mathopen{}\mathclose{ \left\lparen L
\right\rparen } \mathopen{}\mathclose{ \left\lparen r_{c}/\rho \right\rparen }^{ 3/8 } \right\rparen }
\end{math} for the scaled
\begin{math}H^{3}\end{math} norm of the gap.
By \eqref{front:F3} and \eqref{mat:turn-small} the speed
difference and its first scaled derivative thus contribute at most \begin{math}CT_{\mu}\end{math} to the
slope estimates.

Use a smooth partition on the joined arcs before transferring a
source derivative.
For adjacent sources the preceding collar estimate
divided by \begin{math}\rho\end{math} bounds the scaled inputs in \eqref{front:F3}
for \begin{math} w, \phi \end{math}, and in its commuted version for \begin{math}\phi\end{math}, up to a
polynomial in \begin{math}L\end{math}.
There is no cut at \begin{math} Y = \rho \end{math} in the layer.
A derivative of the partition costs \begin{math}C/\rho\end{math} in place of one
source derivative.
On the enlarged collar the weight is \begin{math} O \mathopen{}\mathclose{ \left\lparen
c_{R} \right\rparen } \end{math}.
For a target shell \begin{math} \ell < \rho/2 \end{math} the same factor follows by summing
\begin{equation*}
  c_{R}\sum_{ \ell < \rho/2 }
  \mathopen{}\mathclose{ \left\lparen \ell/\rho \right\rparen }^{ 1 - \varepsilon - \alpha }
    \mathopen{}\mathclose{ \left\lparen 1 + \mathopen{}\mathclose{ \left\lvert \log
    \mathopen{}\mathclose{ \left\lparen \ell/\rho \right\rparen } \right\rvert } \right\rparen }^{N}
  \leq C_{N} c_{R}
\end{equation*}
over dyadic \begin{math}\ell\end{math}, using the separated kernels in
\eqref{mht:rawglobal} and \begin{math} W \mathopen{}\mathclose{ \left\lparen \ell \right\rparen } /W
\mathopen{}\mathclose{ \left\lparen \rho
\right\rparen } \leq C \mathopen{}\mathclose{ \left\lparen \rho/\ell \right\rparen }^{\alpha} \end{math}.
Here \begin{math}N\end{math} is fixed.
For the quadratic layer use one source factor
in the collar norm above and the other in the scaled supremum norm,
bounded by the fine slope estimate and the primitive inequality.
Terms containing only target derivatives are already in the weighted
spatial norms by the separated-shell estimate following
\eqref{mht:rawlocal}.
In the wall equation the collar is multiplied by
\begin{math}c_{R}\end{math} directly.
Thus the adjoining parts of
\begin{math} \mathcal{D}_{1}, \mathcal{D}_{2}, \mathcal{E}_{\mathrm{ends}} \end{math} together
cost at most
\begin{equation*}
  c_{R} P_{0} \lparen L \rparen \big \lparen \mathcal{Y}_{G}/\rho + \mathfrak{D}^{ 1/2 }\big \rparen + CT_{\mu}.
\end{equation*}
The degree of \begin{math}P_{0}\end{math} is independent of \begin{math}K_{\mathrm{loc}}\end{math}.
In obtaining this bound we used \begin{math} \sqrt{L} \mathopen{}\mathclose{ \left\lvert a_{v} \right\rvert } \leq
L^{ -1/2 }\mathfrak{D}^{ 1/2 } \end{math}.
The prescribed data enter as in
\eqref{fd:sourcebudget}.
Substitute the estimate for \begin{math} X_{\phi}
\mathopen{}\mathclose{ \left\lparen W \right\rparen } \end{math}
in that for \begin{math} X_{w} \mathopen{}\mathclose{ \left\lparen W \right\rparen } \end{math} and absorb
the coefficient
\begin{math} C\Delta + o \mathopen{}\mathclose{ \left\lparen 1 \right\rparen } \end{math}.
This gives the spatial estimate used in Lemma~\ref{lem:quadcut}.

\emph{The outer shells.}
Let \begin{math}P\end{math} be the sum for \begin{math} v = \phi, w \end{math} of the slope norms on the
enlarged interval, the lifts \begin{math}T_{v}\end{math} and \begin{math} \sqrt{L}
\mathopen{}\mathclose{ \left\lvert a_{v}
\right\rvert } \end{math}.
On \begin{math} Y < \rho \end{math} use \begin{math} \chi = 1 \end{math}, and above
\begin{math}\rho\end{math} use the collar
estimate.
This gives
\begin{equation*}
  P \leq C L^{ -1/2 }\mathfrak{D}^{ 1/2 }
  + P_{1} \mathopen{}\mathclose{ \left\lparen L \right\rparen } \mathcal{Y}_{G}/\rho + CT_{\mu}, \qquad
  P \leq C \rho L^{-B_{F}}.
\end{equation*}
The second inequality uses \eqref{front:fineslope} and the provisional
front energy bound. Put
\begin{equation*}
  A_{d} = \frac{CP}{\rho^{\varepsilon} d^{ 1 - \varepsilon } \sqrt{L_{d}}},
  \qquad A_{*} = \frac{CL^{K_{\mathrm{loc}}}P}{\rho \sqrt{L}}.
\end{equation*}
For \begin{math} R_{\mathrm{loc}}/2 \leq d \leq 2 \rho \end{math}, the \begin{math}H^{1}\end{math} norm of
\begin{math} \eta_{v} \mathopen{}\mathclose{ \left\lparen d\, \cdot \right\rparen } /d \end{math} on a unit
chart is at most
\begin{math} A_{d} \leq C A_{*} \end{math},
by \eqref{front:hardy} and the slope norm.
This also bounds the
cutoff of the common translation on its transition annulus.
Interpolation with the coarse \begin{math}H^{4}\end{math} graph and \begin{math}H^{3}\end{math} direction
bounds gives \begin{math} P_{2} \mathopen{}\mathclose{ \left\lparen L \right\rparen } A_{*}^{ 1/3 } \end{math} for the
\begin{math}H^{3}\end{math} graph displacement
and \begin{math} P_{2} \mathopen{}\mathclose{ \left\lparen L \right\rparen } A_{*}^{ 1/2 } \end{math} for the
\begin{math}H^{2}\end{math} direction.
On these shells
\begin{math} L_{d} \leq C L \end{math}.

Here one can estimate \eqref{mht:expanded} on the full enlarged
chart before multiplying by \begin{math}\chi\end{math}.
In unit coordinates the terms
containing \begin{math} \eta^{ \prime \prime } \end{math} cost \begin{math} P_{3} \mathopen{}\mathclose{ \left\lparen L
\right\rparen } A_{*}^{ 3/2 } \end{math}.
For example,
in the first term of \eqref{mht:expanded}, write
\begin{math} C d_{\eta} = \eta_{i} C1 - C\eta_{f} \end{math}.
The \begin{math}H^{1}\end{math} bound for each direction controls its \begin{math}C^{\alpha}\end{math}
norm for \begin{math} 0 < \alpha < 1/2 \end{math}, so the trace estimate in
Lemma~\ref{prelim:cauchy} gives
\begin{math} \mathopen{}\mathclose{ \left\lVert C d_{\eta} \right\rVert }_{\infty} \leq P_{3}
\mathopen{}\mathclose{ \left\lparen L \right\rparen }
A_{*} \end{math}.
For the term containing a second source derivative use the
\begin{math}L^{2}\end{math} Cauchy bound, taking out the undifferentiated target
or keeping the undifferentiated source in the density.
For the products of first derivatives use
\begin{math} \mathopen{}\mathclose{ \left\lVert \eta^{\prime} \right\rVert }_{4}^{2} \leq C
\mathopen{}\mathclose{ \left\lVert \eta \right\rVert }_{\infty}
  \lparen \mathopen{}\mathclose{ \left\lVert \eta^{ \prime \prime } \right\rVert }_{2} +
    \mathopen{}\mathclose{ \left\lVert \eta \right\rVert }_{H^{1}} \rparen \end{math} on the enlarged chart.
The terms with derivatives of the graph coefficients
\begin{math} \beta_{f}, \gamma_{i} \end{math} have two factors of the direction. A third
derivative of the graph is multiplied by two undifferentiated
directions, a second derivative by at most one first derivative
of a direction.
The coarse graph bound therefore suffices.
All these estimates hold for the exterior limit by
Lemma~\ref{prelim:cauchy}.

For clarity, the same count can be made in \eqref{nsl:onecut}.
In unit coordinates the size of \begin{math} \mathopen{}\mathclose{ \left\lbrack \chi, C_{ if }
\right\rbrack } u \end{math} in supremum norm
is at most \begin{math} C \mathopen{}\mathclose{ \left\lVert u \right\rVert }_{1} \end{math}. Hence
\begin{math} \eta_{i}^{ \prime \prime } \mathopen{}\mathclose{ \left\lbrack \chi, C_{ if } \right\rbrack }
\eta_{f} \end{math}
costs \begin{math} P_{3} \mathopen{}\mathclose{ \left\lparen L \right\rparen } A_{*}^{ 3/2 } \end{math}.
For \begin{math} \eta_{i} \mathopen{}\mathclose{ \left\lbrack \chi, C_{ if } \right\rbrack } \eta_{f}^{
\prime \prime } \end{math} and
\begin{math} \mathopen{}\mathclose{ \left\lbrack \chi, C_{ if } \right\rbrack }
\mathopen{}\mathclose{ \left\lparen \eta_{f}^{2} \right\rparen }^{ \prime
\prime } \end{math}, part (iii) of
Lemma~\ref{prelim:cauchy} gives \begin{math} C A_{*}^{2} \end{math}.
The mixed product with \begin{math}\eta_{i}^{\prime}\end{math} and
\begin{math} \mathopen{}\mathclose{ \left\lbrack \chi, C_{ if } \right\rbrack } \eta_{f}^{\prime} \end{math}
has the same bound.

For \begin{math} S < d/2 \end{math}, the primitive estimate gives
\begin{math} \sup_{ Y \sim S } \mathopen{}\mathclose{ \left\lvert \eta_{f}
\mathopen{}\mathclose{ \left\lparen Y \right\rparen } \right\rvert } /d \leq
C A_{d} \mathopen{}\mathclose{ \left\lparen S/d \right\rparen }^{\varepsilon} \end{math}.
Use the factor \begin{math}S/d\end{math} from reflection in the differentiated
kernel and sum.
For \begin{math} 2d < S < 3 \rho/2 \end{math} use \begin{math} A_{S} \leq C A_{*} \end{math} and
the large-source bounds following \eqref{mht:rawlocal}.
There are
at most \begin{math} C \mathopen{}\mathclose{ \left\lparen 1 + K_{\mathrm{loc}} \log L \right\rparen }
\end{math} such shells.
In the wall
Hessian \eqref{front:wallhessian} the portion above
\begin{math}R_{\mathrm{loc}}\end{math} costs \begin{math} C \rho A_{*}^{2} \end{math} and the part below is
bounded by \eqref{front:walltame} with the inner weight.
Rescaling and summing the slope estimates gives, for any fixed
\begin{math} 0 < \gamma < 1/3 \end{math}, since \begin{math}A_{*}\leq1\end{math},
\begin{equation*}
  C \rho P_{4} \lparen L \rparen A_{*}^{ 1 + \gamma }
  \leq P_{6} \lparen L \rparen A_{*}^{\gamma}
  \big \lparen \mathfrak{D}^{ 1/2 } + \mathcal{Y}_{G}/\rho + T_{\mu}\big \rparen.
\end{equation*}
Here \begin{math}P_{6}\end{math} includes \begin{math}P_{1}\end{math} and the loss
\begin{math}L^{K_{\mathrm{loc}}}\end{math}.
Its degree is fixed before \begin{math} B_{F}, B_{G} \end{math} are chosen.

For a source at height \begin{math}S\end{math}, we have
\begin{math} W \mathopen{}\mathclose{ \left\lparen Y \right\rparen } /W \mathopen{}\mathclose{ \left\lparen S
\right\rparen } \leq C \end{math} below the target and
\begin{math} W \mathopen{}\mathclose{ \left\lparen Y \right\rparen } /W \mathopen{}\mathclose{ \left\lparen S
\right\rparen } \leq C \mathopen{}\mathclose{ \left\lparen S/Y
\right\rparen }^{\alpha} \end{math}
above it.
Here \begin{math}\alpha\end{math} is smaller than the decay exponent of the separated
kernel.
Let \begin{math} u \mathopen{}\mathclose{ \left\lparen S \right\rparen } \end{math} denote the
supremum of the centered
direction on shell \begin{math}S\end{math} divided by \begin{math}S\end{math}. Below
\begin{math}R_{\mathrm{loc}}\end{math}, the shell bound \begin{math}V_{S}\end{math} gives
\begin{math} \mathopen{}\mathclose{ \left\lvert u \mathopen{}\mathclose{ \left\lparen S \right\rparen }
\right\rvert } /\Lambda_{S} \leq C \Delta + o
\mathopen{}\mathclose{ \left\lparen 1
\right\rparen } \end{math} (with the front transition region absorbed into
\begin{math}T_{\mu}\end{math}).
On the other hand, on
\begin{math} S \geq R_{\mathrm{loc}} \end{math} the \begin{math}H^{1}\end{math} bound above
produces \begin{math} \mathopen{}\mathclose{ \left\lvert u \mathopen{}\mathclose{ \left\lparen S
\right\rparen } \right\rvert } /\Lambda_{S} \leq
CA_{*}/L \end{math}.
Under the fine bootstrap \begin{math} P \lesssim \rho L^{ - B_{F} } \end{math} (which includes
\eqref{front:fineslope}, the scalar on \begin{math} Y = 0 \end{math} on the overlap, and the
adjoining \begin{math}H^{1}\end{math} input), we have \begin{math} A_{*}/
\mathopen{}\mathclose{ \left\lparen Lc_{R} \right\rparen }
  \lesssim L^{ \mathopen{}\mathclose{ \left\lparen 1 + \alpha \right\rparen } K_{\mathrm{loc}} - B_{F} - 3/2
    } = o \mathopen{}\mathclose{ \left\lparen 1
    \right\rparen } \end{math},
so the two ratios are bounded by \begin{math}\delta_{u}\end{math} and
\begin{math} \delta_{u} c_{R} \end{math}, respectively, with \begin{math} \delta_{u} = O
\mathopen{}\mathclose{ \left\lparen
\Delta \right\rparen } + o \mathopen{}\mathclose{ \left\lparen 1 \right\rparen } \end{math}.
Setting \begin{math} y = \log
\mathopen{}\mathclose{ \left\lparen \rho/\max
\mathopen{}\mathclose{ \left\lparen Y, y_{0} \right\rparen } \right\rparen } \end{math} and
\begin{math} T = K_{\mathrm{loc}} \log L \end{math}, splitting at
\begin{math}R_{\mathrm{loc}}\end{math} leads to, for \begin{math} j = 1, 2 \end{math},
\begin{align*}
  \int_{ \max \mathopen{}\mathclose{ \left\lparen Y, y_{0} \right\rparen } }^{\rho} \mathopen{}\mathclose{
    \left\lvert u
  \mathopen{}\mathclose{ \left\lparen S \right\rparen } \right\rvert }^{j}\,\frac{dS}{S}
  & \leq C \delta_{u}^{j} \mathopen{}\mathclose{ \left\lbrack
  c_{R}^{j} \int_{0}^{ \min \mathopen{}\mathclose{ \left\lparen y, T \right\rparen } }
    \mathopen{}\mathclose{ \left\lparen L + t \right\rparen }^{j}\,dt
  + \int_{ \min \mathopen{}\mathclose{ \left\lparen y, T \right\rparen } }^{y}
    \mathopen{}\mathclose{ \left\lparen L + t \right\rparen }^{j}\,dt \right\rbrack } \\
  & \leq C \delta_{u}^{j} \Lambda_{Y}^{ j + 1 } W \mathopen{}\mathclose{ \left\lparen Y \right\rparen },
\end{align*}
since \begin{math} W \mathopen{}\mathclose{ \left\lparen Y \right\rparen } \gtrsim c_{R} \end{math} above
\begin{math}R_{\mathrm{loc}}\end{math} (where the second integral vanishes) and
\begin{math} W \mathopen{}\mathclose{ \left\lparen Y \right\rparen } \sim 1 \end{math} below
\begin{math}R_{\mathrm{loc}}\end{math}.
The common translation along \begin{math} Y = 0 \end{math} cancels below
\begin{math}\rho\end{math} (its transition is included in \begin{math}A_{*}\end{math}), and
the separated continued outflow strip of height \begin{math} O \mathopen{}\mathclose{ \left\lparen h
\right\rparen } \end{math}
contributes \begin{math} o \mathopen{}\mathclose{ \left\lparen \mathcal{Y}/\mathopen{}\mathclose{ \left\lparen \rho
\sqrt{L}
\right\rparen } \right\rparen } \end{math}, completing the proof of Lemma~\ref{lem:quadcut}.

\subsection{Initial values at the front}
The initial gap is much smaller than \begin{math}\rho_{0}\end{math}.
To use this fact in the front
estimate we need a positive power of \begin{math}r_{0}\end{math} to survive two differentiations of the
equation.

\begin{lemma}\label{lem:initialfront}
At \begin{math}\tau_{0}\end{math} (\begin{math} \rho = \rho_{0} \end{math},
\begin{math} h = h_{0} \sim \rho^{2} \end{math},
\begin{math} r_{0} = r_{c} \mathopen{}\mathclose{ \left\lparen \tau_{0} \right\rparen } \end{math}) there exist fixed
\begin{math} N, \alpha > 0 \end{math} and a polynomial \begin{math}P\end{math} such that
\begin{equation*}
  \sum_{ v = \phi, w, z } \mathopen{}\mathclose{ \left\lparen \mathopen{}\mathclose{ \left\lVert \chi p_{v}
  \mathopen{}\mathclose{ \left\lparen \tau_{0} \right\rparen } \right\rVert }_{\mathcal{P}}
  + \sqrt{L}\,\mathopen{}\mathclose{ \left\lvert a_{v} \mathopen{}\mathclose{ \left\lparen \tau_{0}
    \right\rparen } \right\rvert } \right\rparen }
  \leq P \mathopen{}\mathclose{ \left\lparen L \right\rparen } \mathopen{}\mathclose{ \left\lbrace h + \rho^{
    2 - \varepsilon } \right\rbrace }
  + C \rho^{ - N } r_{0}^{\alpha} P \mathopen{}\mathclose{ \left\lparen L_{ r_{0} } \right\rparen }.
\end{equation*}
\end{lemma}
\begin{proof}
To estimate the initial displacement, take \begin{math} s = \rho^{2} \end{math} and \begin{math} s_{0} =
r_{0}^{ 2/3 }\ll s \end{math}.
We open the gap as in Section~\ref{sec:material}.
Neither of the two flows
restoring the moments in Subsection~\ref{sec:parameter-choice} moves any point in the front charts. Thus
the comparison point on the wall stays at its reference position and \begin{math} a_{\phi}
\mathopen{}\mathclose{ \left\lparen
\tau_{0} \right\rparen } = 0 \end{math}.
On the matching branch the graphs differ by \begin{math} O
\mathopen{}\mathclose{ \left\lparen r_{0}^{2}/Y \right\rparen } \end{math} and, for \begin{math} Y \geq
Cs_{0} \end{math}, their
slopes differ by at most \begin{math}Cr_{0}^{2}/Y^{2}\end{math} even where the gap tapers off.

Below \begin{math}Cs\end{math} we use the coarse slope bound \begin{math} C \rho^{\varepsilon} s^{ 1 -
\varepsilon } P \mathopen{}\mathclose{ \left\lparen L_{s} \right\rparen } \end{math}.
The microscopic
matching shells and the
lift in \eqref{front:primitive} contribute at most \begin{math} C \rho^{   - N } r_{0}^{\alpha} P
\mathopen{}\mathclose{ \left\lparen L_{ r_{0} } \right\rparen } \end{math}.
Above \begin{math}s\end{math} we integrate the
estimate for the taper against the weight, obtaining at most \begin{math} C \rho^{ 2 \varepsilon }
r_{0}^{4} s^{ - 2 - 2 \varepsilon } P \mathopen{}\mathclose{ \left\lparen L_{s} \right\rparen } \end{math}
for the squared norm.
This proves the assertion for \begin{math}\phi\end{math}.

For \begin{math}w/Q\end{math} and \begin{math}z/Q\end{math} the coarse derivative bounds below
\begin{math}s\end{math} sum to \begin{math} C \rho^{\varepsilon} s^{ 1 - \varepsilon } P
\mathopen{}\mathclose{ \left\lparen
L_{s} \right\rparen } + C \rho^{\varepsilon} r_{0}^{ 1 - \varepsilon } P \mathopen{}\mathclose{
\left\lparen L_{ r_{0} }
\right\rparen } \end{math}.
At \begin{math} Y \sim \rho \end{math} the reference residual bounds
\begin{math}w/Q\end{math} in scaled \begin{math}C^{2}\end{math} by \begin{math} M = hP
\mathopen{}\mathclose{ \left\lparen L
\right\rparen } \end{math}, apart from the microscopic gap error.
Below \begin{math}\rho/8\end{math} we
subtract the common horizontal velocity on the wall.
The area error on each outer shell of radius
\begin{math}R\end{math} is at most \begin{math} hP \mathopen{}\mathclose{ \left\lparen L \right\rparen } R
\end{math}. Summing
gives \begin{math} \mathopen{}\mathclose{ \left\lvert a_{w} \right\rvert } \leq M \end{math} and \begin{math}
\mathopen{}\mathclose{ \left\lvert
r^{j} \partial_{Y}^{j} \mathopen{}\mathclose{ \left\lparen w/Q - a_{w} \right\rparen } \right\rvert } \leq CM
\mathopen{}\mathclose{ \left\lparen
r/\rho \right\rparen } P \mathopen{}\mathclose{ \left\lparen L \right\rparen } \end{math} for \begin{math}
0 \leq j \leq 2
\end{math} on \begin{math} s \leq r \leq \rho/8 \end{math}, with an additional error \begin{math} C \rho^{
- N } r_{0}^{\alpha} P \mathopen{}\mathclose{ \left\lparen L_{ r_{0} } \right\rparen } \end{math} from the
tapered part of the
gap.

In \begin{math} z = D \mathcal{N}_{h} \mathopen{}\mathclose{ \left\lparen \phi \right\rparen }
\mathopen{}\mathclose{ \left\lbrack w \right\rbrack }
\end{math} we now use Lemma~\ref{prelim:cauchy}(i), reflection and the initial value of
\begin{math}w\end{math} on the main arc.
Both \begin{math} z/Q - a_{z} \end{math} and \begin{math}a_{z}\end{math} are
bounded by \begin{math} P \mathopen{}\mathclose{ \left\lparen L \right\rparen } M \end{math} plus the
microscopic gap term.
Integration in height using \eqref{ssr:radial} proves the estimate.
\end{proof}

With \eqref{front:startsize} supplied by Lemma~\ref{lem:initialfront} we can apply
Lemma~\ref{lem:frontenergy} to the initial data, using \eqref{nsl:final} and \eqref{fd:sourcebudget} for
the sources.
As in Proposition~\ref{front:estimate} we recover the lower interval by
\eqref{front:small-cut}.
The choices in Subsection~\ref{sec:parameter-choice} give \begin{math} \sup_{I}
E_{F}^{ 1/2 } \leq \frac{1}{2} \rho L^{ - B_{F} } \end{math} on the initial interval and decay faster than
\begin{math} \rho L^{ - B_{F} } \end{math} thereafter.
This improves the assumed bounds at the front.

\mleftright
\section*{Acknowledgements}

The research of M.~del Pino is supported by the Royal Society Research
Professorship grant RP-R1-180114 and by the ERC/UKRI Horizon Europe grant
ASYMEVOL, EP/Z000394/1. The research of J.~Wei is partially supported by
GRF of RGC of Hong Kong entitled ``On critical and supercritical Fujita
equation''. R.~Juneman wishes to thank the Institute of Mathematical
Sciences at CUHK for the excellent working environment.

\section*{AI methodology}

Work on this problem began in 2019. Several attempts using other
dipoles were unsuccessful, and in 2022 we turned to the Sadovskii
dipole. The basic model for the present construction was already in
place when del Pino, Musso and Wei submitted their Sadovskii
nondegeneracy result~\cite{DMW} to arXiv on 11 September 2026. They
developed that result with this application in mind.

The authors devised the construction and the proof strategy. We used
ChatGPT (OpenAI) to work out and check intermediate arguments, to draft
and revise parts of the proofs and exposition, including the fixed-time
recovery argument in Lemma~\ref{ledger:geometry}, and to check
calculations. In revising the paper we also used ChatGPT to examine
the proof and work out details of the estimates at the front and at
the outflow section. We used Claude (Anthropic) in additional audits of the
manuscript, including its use of the Sadovskii nondegeneracy theorem.
The authors take responsibility for the mathematical claims, the proofs
and the final text.

\end{document}